\documentclass{uqpreprint}
\usepackage{amssymb}
\usepackage{amsmath}

\usepackage[longnamesfirst]{natbib}
\usepackage{har2nat}
\setcitestyle{comma,aysep={}}
\shortcites{%
cohen2012capturing,da2021basics,lamboni2013derivative,%
luthen2023global,romor2022kernel,yuan2023efficient,%
beaglehole2024average,zhu2023catapults,barshan2011supervised,%
teng2023level,bakry2008simple,cui2014likelihood,%
spantini2015optimal,uribe2021cross,ehre2022sequential,%
izmailov2020subspace,chen2019projected,bui2012extreme,%
flath2011fast,o2024derivative,comer2015adaptive,%
pillaud2020statistical,bittracher2018transition,cortesi2020forward,%
isaac2015scalable,beskos2018multilevel,polette2024change,%
uribe2020bayesian,nguyen2010reduced,zahm2020gradient,%
chen2024coupled,zanger2024sequential,flock2024continuous,%
flock2024certified,zahm2022certified,bigoni2022nonlinear,%
lam2020multifidelity,li2024sharp,baptista2024learning,%
lasserre2021minimizing,brennan2020greedy,ji2018shared,%
lelievre2024optimizing,kapteyn2026tumortwin,khristenko2019analysis,%
porcu2024matern,song2019derivative,kolehmainen2012sparsity,%
hristache2001structure,xia2002adaptive,ma2020support,%
yang2016enhancing,breaz2026new,tsilifis2019compressive,%
martin2012stochastic,petra2014computational,bui2013computational,%
beskos2008mcmc,cotter2013mcmc,detommaso2018stein,cao2026lazydino,
ehre2023certified,beskos2017geometric,zhou2017hybrid,luo2026dimension,%
duane1987hybrid,brofos2022adaptation,scheffels2026likelihood,
metropolis1953equation,dolgov2020approximation,papamakarios2021normalizing,%
chen2025coupled,cui2026subspace,teckentrup2013further,calvetti2018bayes,
saibaba2019efficient,qian2022model,flock2024local,dodwell2015hierarchical,
lykkegaard2023multilevel,peters2007atmospheric,lamminpaa2019accelerated,
forget2015ecco,gilletchaulet2012greenland,recinos2023framework,
lukaczyk2014active,cheung2011bayesian,kirk2014modeling,hinrichs2014curse,
lu2021learning,li2021fourier,kovachki2023neural,bhattacharya2021model,%
olearyroseberry2022derivative,olearyroseberry2024derivative,
trivedi2014consistent,radhakrishnan2024mechanism,adamczak2011sharp,
romor2023multifidelity,wang2023stochastic,tyagi2026multiscale,
agapiou2014analysis,leprovost2022low,alger2024point,alger2019scalable,
ambartsumyan2020hierarchical,hartland2023hierarchical,aida1994logarithmic,
spantini2017goal,giraldi2018optimal,kalligiannaki2015geometry,
foster2019variational,alexanderian2016fast,goreinov2010find,
maio2026multi,gruhlke2026gradient,irrgeher2016approximation,
grana2019uncertainty,aigner2025stochastic,gruber2021nonlinear,
bridges2019active,vohra2019active,seshadri2020supporting%
}

\usepackage[T1]{fontenc}
\usepackage{newtxtext} %Times
\usepackage{newtxmath} %Times math
\DeclareSymbolFont{CMlargesymbols}{OMX}{cmex}{m}{n} %CM big ( )
\DeclareMathDelimiter{(}{\mathopen} {operators}{"28}{CMlargesymbols}{"00}
\DeclareMathDelimiter{)}{\mathclose}{operators}{"29}{CMlargesymbols}{"01}
\DeclareMathAlphabet\mathcal{OMS}{cmsy}{m}{n} %CM mathcal
\SetMathAlphabet\mathcal{bold}{OMS}{cmsy}{b}{n} %CM bold mathcal
\usepackage[twoside,
	paperheight=247mm,
	paperwidth=174mm,
	marginratio={3:5,2:3},
	left=18mm,
	top=20mm]{geometry}
\usepackage{amssymb,amsmath}
\numberwithin{figure}{section}
\numberwithin{table}{section}
\usepackage[cmyk]{xcolor}
\usepackage{graphics,graphicx}
\usepackage{subcaption}

\usepackage[UKenglish]{babel}
\newcommand{\ignore}[1]{}
\allowdisplaybreaks
\usepackage{longtable,booktabs}
\usepackage[shortlabels]{enumitem}

\newtheorem{theorem}{Theorem}[section]
\newtheorem{lemma}[theorem]{Lemma}
\newtheorem{proposition}[theorem]{Proposition}
\newtheorem{corollary}[theorem]{Corollary}
\newtheorem{definition}[theorem]{Definition}
\newtheorem{remark}[theorem]{Remark}
\newtheorem{example}[theorem]{Example}
\newtheorem{assumption}[theorem]{Assumption}

\usepackage{refcount}
\newtheorem{examplepart}{Example}

\newenvironment{proofof}[1]{\par\medskip\noindent\textit{Proof of #1.}\ }{\hfill$\square$\par\medskip}

\DeclareMathOperator*{\supp}{supp}
\DeclareMathOperator*{\range}{range}
\DeclareMathOperator*{\argmin}{argmin}
\DeclareMathOperator*{\argmax}{argmax}
\DeclareMathOperator{\Ent}{Ent}
\DeclareMathOperator{\Var}{Var}
\DeclareMathOperator{\Cov}{Cov}
\DeclareMathOperator{\trace}{trace}
\DeclareMathOperator{\diag}{diag}

\DeclareMathOperator{\rank}{rank}
\DeclareMathOperator{\linearspan}{span}
\DeclareMathOperator{\E}{\mathbb E}
\DeclareMathOperator{\dom}{Dom}
\DeclareMathOperator{\dkl}{\mathcal D_{\mathrm{KL}}}
\DeclareMathOperator*{\esssup}{ess\,sup}
\DeclareMathOperator*{\essinf}{ess\,inf}
\renewcommand{\R}{\mathbb{R}}

\renewcommand{\d}{\mathrm{d}}

\newcommand{\Cp}{C_\mathrm{P}}
\newcommand{\Cls}{C_\mathrm{LS}}
\newcommand{\e}{\mathrm{e}}

\newcommand{\vecb}{\mathsf{b}}
\newcommand{\vecg}{\mathsf{g}}
\newcommand{\vecm}{\mathsf{m}}
\newcommand{\vecs}{\mathsf{s}}
\newcommand{\vecr}{\mathsf{r}}

\newcommand{\matA}{\mathsf{A}}
\newcommand{\matB}{\mathsf{B}}
\newcommand{\matC}{\mathsf{C}}
\newcommand{\matD}{\mathsf{D}}
\newcommand{\matE}{\mathsf{E}}
\newcommand{\matG}{\mathsf{G}}
\newcommand{\matH}{\mathsf{H}}
\newcommand{\matI}{\mathsf{I}}
\newcommand{\matJ}{\mathsf{J}}
\newcommand{\matK}{\mathsf{K}}
\newcommand{\matL}{\mathsf{L}}
\newcommand{\matM}{\mathsf{M}}

\newcommand{\matT}{\mathsf{T}}
\newcommand{\matU}{\mathsf{U}}
\newcommand{\matV}{\mathsf{V}}
\newcommand{\matW}{\mathsf{W}}
\newcommand{\matQ}{\mathsf{Q}}
\newcommand{\matP}{\mathsf{P}}
\newcommand{\matO}{\mathsf{O}}
\newcommand{\matR}{\mathsf{R}}
\newcommand{\matS}{\mathsf{S}}
\newcommand{\matZ}{\mathsf{Z}}

\newcommand{\diffusion}{\mathcal L}
\newcommand{\matLambda}{\mathsf \Lambda}

\usepackage{algpseudocode}
\usepackage[ruled,vlined,linesnumbered]{algorithm2e}

\usepackage[colorinlistoftodos,prependcaption,textsize=footnotesize,textwidth=0.85in]{todonotes}

\title[Derivative-based dimension reduction]{Derivative-based dimension reduction for uncertainty quantification}

\author[Cui and Zahm]{Tiangang Cui\\
School of Mathematics and Statistics, University of Sydney,\\
NSW 2006, Australia.\\
E-mail: {tiangang.cui@sydney.edu.au} \and
Olivier Zahm\\
Universit\'e Grenoble Alpes, Inria, CNRS, Grenoble INP, LJK, \\
38400, Grenoble, France.\\
E-mail: {olivier.zahm@inria.fr}}

\begin{document}

\label{firstpage}

\maketitle

\bigskip\medskip

\begin{abstract}
Over the past two decades, uncertainty quantification has developed into a discipline for assessing the reliability of predictions made by computer models.
It involves two fundamental tasks: propagating uncertainty in the model parameters to quantities of interest, and solving inverse problems to reduce this uncertainty using observational data.
In large-scale applications, the high parameter dimension makes both tasks computationally challenging.
In many cases, however, the quantities of interest and the observations depend mostly on low-dimensional parameter features, owing to the smoothing properties of the underlying models and the limited information carried by the data.
This article provides a unified analysis of such low-dimensional structure.
Derivative information is used to identify the features, and functional inequalities, such as the Poincar\'e and logarithmic Sobolev inequalities, yield error certificates for the reduced problem formulated on these features.
These certificates determine the features and their dimension for a prescribed accuracy.
For forward uncertainty quantification, the analysis recovers derivative-based global sensitivity measures and the active subspace method; for Bayesian inverse problems, it yields the likelihood-informed subspace method, including data-free feature identification and accelerated posterior sampling; and for experimental design, it provides computable bounds on mutual information that guide the selection and compression of data, as well as the joint reduction of data and parameter dimensions.
\end{abstract}

\tableofcontents

\newpage
\section{Introduction}
\label{sec:intro}

Across modern science and engineering, computer models play an ever-expanding role in simulating complex systems, predicting their behavior beyond available observations, and supporting decision-making.
These models often depend on hidden input parameters that are seldom known precisely, such as material coefficients, initial and boundary conditions, and source terms. 
Model predictions and the decisions they inform are only trustworthy when this uncertainty is properly accounted for. This gives rise to two complementary tasks.
\emph{Forward uncertainty quantification} characterizes how uncertainty in the input parameters propagates to quantities of interest, such as summary statistics, failure probabilities, or risk measures. \emph{Statistical inversion}, often treated in the Bayesian framework, proceeds in the opposite direction, using indirect and noisy observations of the system state to constrain and reduce uncertainty in the parameters.

Carrying out either task runs directly into a compounding dimensionality barrier.
In realistic physical systems, such as atmospheric dynamics, turbulent flows, and multiscale materials, both the model states and the uncertain inputs are discretized fields over space and/or time.
As a result, every model evaluation is an expensive large-scale simulation, while the uncertain parameter space is itself high-dimensional.
For example, global seismic inversion can involve over a million parameters describing the Earth's wave speed, with each simulation computing 630 million state variables~\citep{bui2012extreme}.
Standard algorithms scale poorly with this parameter dimension. In forward uncertainty quantification, conventional quadrature requires a number of model evaluations that grows exponentially with the dimension~\citep{bungartz2004sparse,hinrichs2014curse}. In statistical inversion, classical Markov chain Monte Carlo requires increasingly many evaluations as the dimension grows~\citep{roberts1997weak,roberts1998optimal}. Surrogate models can reduce the cost per evaluation, but they face the same dimensionality barrier unless the input--output map possesses exploitable structure~\citep{cohen2015approximation}.

The purpose of this article is to provide a unified analysis of the intrinsic parameter dimensionality in forward uncertainty quantification and statistical inversion.
The resulting framework uses \emph{derivative information} to identify low-dimensional features in high-dimensional parameter spaces.
Conventional algorithms can then be applied in the feature space to alleviate the dimensionality barrier.
This approach follows one of the guiding principles of scientific computing: exploiting intrinsic low-dimensional structure to make high-dimensional problems tractable. This principle is at the heart of some of the most important algorithms in the field, including the singular value decomposition~\citep{eckart1936approximation,golub1965calculating}, Krylov methods~\citep{hestenes1952methods}, fast multipole~\citep{greengard1987fast}, and hierarchical matrices~\citep{hackbusch1999sparse}.
Our framework extends this principle to nonlinear uncertainty quantification problems through the lens of functional inequalities~\citep{bakry2014analysis}.

Such low-dimensional structure in the parameter space arises naturally in computer models of complex systems, largely because these models smooth out their inputs.
For example, diffusion and dissipation damp fine-scale variations in coefficients and initial conditions~\citep{engl1996regularization,temam1997infinite}; the macroscopic behavior of multiscale materials depends mainly on their effective, homogenized properties~\citep{pavliotis2008multiscale}; integral operators in computed tomography and atmospheric remote sensing are compact~\citep{natterer2001mathematics,rodgers2000inverse}; and in radar and sonar, scattered waves carry only finitely many effective degrees of freedom of the object~\citep{bucci1989degrees,colton2019inverse}.
As a result, only certain features of the inputs leave an imprint on the model states.
In forward uncertainty quantification, quantities of interest amplify this effect, as they are typically low-dimensional functionals of the state, such as the accumulated rainfall in a weather forecast or the drag on an aircraft wing.
In the simplest case of a linear model $\matA u = x$, where $\matA$ is an invertible linear operator, $u$ is the state, and $x$ is the input, a scalar quantity of interest $f(x) = \ell^\top u$ satisfies $f(x) = (\matA^{-\top}\ell)^\top x$. In this setting, $f$ depends on the input only through the single adjoint direction $\matA^{-\top}\ell$.
Furthermore, the input distribution imposes additional regularity. Whenever it satisfies a functional inequality such as the Poincar\'e inequality, the variability of a quantity of interest over the input space is controlled by its derivatives. It is this regularity that turns derivative information into a tool for feature identification.

Statistical inverse problems share these smoothing mechanisms.
Like quantities of interest, the data are finitely many functionals of the state and are further corrupted by measurement noise.
As a consequence, the data can stably determine only a limited number of parameter combinations, while the remaining directions are either unidentifiable or too sensitive to noise.
This is the origin of the ill-posedness of inverse problems~\citep{engl1996regularization}.
The corresponding low-dimensional structure has long been recognized, appearing as the rapid singular-value decay of forward operators in regularization theory~\citep{hansen1998rank}, preconditioned singular value decompositions in atmospheric remote sensing~\citep{rodgers2000inverse}, and low-rank Hessian approximations for error-covariance estimation in variational data assimilation~\citep{thacker1989role,le2002second}.
In the Bayesian formulation, the prior distribution imposes additional regularity on the parameters to restore well-posedness~\citep{kaipio2006statistical,stuart2010inverse}. In this setting, the posterior typically departs from the prior only along a low-dimensional subspace and approximately coincides with it on the complement~\citep{flath2011fast,petra2014computational,cui2014likelihood,spantini2015optimal}. Whenever the prior satisfies a functional inequality such as the logarithmic Sobolev inequality, the discrepancy between the posterior and its low-dimensional approximation is likewise controlled by derivatives of the likelihood, bringing inverse problems into the same derivative-based framework.

We exploit the low-dimensional structure by combining a \emph{feature map}, which maps the high-dimensional inputs to a small number of features, with a \emph{profile function} that depends on those features alone. 
In forward uncertainty quantification, the profile approximates the quantity of interest. In statistical inversion, it updates the prior along the features while retaining the prior on the complement.
To identify these features, we form a \emph{diagnostic matrix} by averaging outer products of gradients---computed via adjoint methods or automatic differentiation---over the input distribution in forward problems or over the posterior in inverse problems.
Functional inequalities such as the Poincar\'e inequality and the logarithmic Sobolev inequality can then bound the approximation error of the profile by the part of the diagnostic matrix not captured by the features. 
Minimizing this bound selects the features, and the bound itself determines the feature dimension needed for a prescribed accuracy and certifies the reduction.

The rest of this article is divided into five parts. Section~\ref{sec:examples} describes the formulation of forward uncertainty quantification and statistical inverse problems, states our modeling assumptions, and introduces several model problems. For selected problems, we verify these assumptions and demonstrate the computation of derivatives using adjoint methods.

Section~\ref{sec:forward} develops feature identification for forward uncertainty quantification.
Starting from coordinate selection using derivative-based global sensitivity measures, we discuss how Poincar\'e inequalities and their weighted variants yield error certificates.
Generalizing coordinate selection to linear feature maps leads to the \emph{active subspace} method, which we further extend to vector-valued quantities of interest and coupled input--output dimension reduction.
We also analyze how approximating the active subspace matrix using gradient samples and surrogate models affects the resulting error certificates.
In addition, we investigate the tightness of these certificates and establish conditions under which the active subspace method yields quasi-optimal approximations.
We conclude this section by discussing several nonlinear extensions of the active subspace method.

Section~\ref{sec:inverse} turns to statistical inverse problems. Motivated by the linear--Gaussian case, which shows how ill-posedness, prior regularity, and measurement noise jointly determine the optimal features, we generalize feature identification and error certification to nonlinear problems by applying the logarithmic Sobolev inequality to the likelihood function. This leads to the \emph{likelihood-informed subspace} method. Through a connection to global sensitivity analysis, we also extend the certificates to other divergences and to heavy-tailed priors.
Unlike in forward uncertainty quantification, the posterior distribution of an inverse problem typically has no tractable form for direct sampling. We therefore demonstrate how the identified features can accelerate posterior sampling, and how they can in turn be constructed adaptively during sampling.
In addition, we discuss further extensions, including data-free feature identification---which computes the features before any data are observed so that they can be reused in an amortized setting---and dimensional improvements of the logarithmic Sobolev inequality that tighten the error certificate for Gaussian priors.

Section~\ref{sec:mutual} extends the dimensional improvements of the logarithmic Sobolev inequality to the joint space of the quantity of interest and the data. By doing so, it provides computationally cheap surrogates for guiding experimental design, which leads to more informative data for parameter inference and, in the goal-oriented setting, to reduced posterior uncertainty in the quantities of interest.
The same framework also enables the joint reduction of the data and parameter dimensions in the amortized setting.

Most of the error certificates in this article rely on either the Poincar\'e inequality or the logarithmic Sobolev inequality. Section~\ref{sec:func_ineq} provides a review of both inequalities through the framework of Markov diffusion semigroups.

\newpage
% !TEX root = main.tex

\section{Problem formulation and model problems}\label{sec:examples}

%%%%%%%%%%%%%%%%%%%%%%%%%%%%%%%%%%%%%%%%

\providecommand{\covmat}{\matC}
\providecommand{\precmat}{\matQ}
\providecommand{\qoi}{\mathcal F}
\providecommand{\vqoi}{\mathcal F}
\providecommand{\sqoi}{f}
\providecommand{\pto}{\mathcal G}
\providecommand{\linear}{\mathcal J}
\providecommand{\diagnostic}{\matH}
\providecommand{\fisher}{\mathcal I}
\providecommand{\likefisher}{\fisher_\psi}
\newcommand{\obscov}{\covmat_{\smash{\mathrm{obs}}}}

Throughout this article, we denote by $x\in\mathcal X\subseteq\R^d$ the model parameters and by $X$ the corresponding random vector.
In forward uncertainty quantification, we assign a probability measure $\mu$ on $\mathcal X$ to describe the parameter uncertainty, so that $X\sim\mu$, and propagate it through the model to characterize statistics of quantities of interest.
For example, one may want to compute the mean and variance of the total exposure of a city to an airborne contaminant released from an uncertain source, the probability that groundwater discharge from an aquifer into a river exceeds a regulatory threshold, or the value at risk of the peak number of infections predicted by an epidemic model. 
We represent such a quantity of interest as either a scalar-valued function $\sqoi:\mathcal X\to\R$ or a vector-valued function $\vqoi:\mathcal X\to \mathcal P \subseteq  \R^p$.
We write the expectation and variance of $f$ with respect to $\mu$ as $\mu(f)=\E_{X\sim\mu}[f(X)]=\int_{\mathcal X}f\,\d\mu$ and $\Var_\mu(f)=\mu(f^2)-\mu(f)^2$, respectively.

The input measure $\mu$ in forward uncertainty quantification is typically an analytically tractable distribution constructed from expert judgment, physical constraints, and regularity assumptions. Statistical inversion reduces this uncertainty using measured data. Formulated as a Bayesian inverse problem, it treats $\mu$ as a prior measure $\mu_0$ and updates it to a posterior measure conditioned on observations of the system~\citep{tarantola2005inverse,kaipio2006statistical,stuart2010inverse}.
We denote the random observation vector by $Y$, taking values in $\mathcal Y\subseteq\R^q$, and its realization by $y\in\mathcal Y$. Because the data typically measure responses of the system state rather than the parameters directly, we model the measurement process via a parameter-to-observable map $\pto:\mathcal X\to\mathcal Y$ and a conditional density $\rho_{Y|X}(y\mid x)$. This density accounts for measurement noise and model discrepancy, and depends on $x$ only through the predicted observables $\pto(x)$.
Viewed as a function of $x$ for fixed $y$, $\rho_{Y|X}(y\mid x)=\exp(-\psi(x;y))$ defines the likelihood function, with negative log-likelihood $\psi(x;y)$. Bayes' rule then gives the posterior measure
\[
\mu^y(\d x) = \frac{\rho_{Y|X}(y\mid x)}{\rho_Y(y)}\,\mu_0(\d x),
\qquad
\rho_Y(y)=\int_{\mathcal X}\rho_{Y|X}(y\mid x)\,\mu_0(\d x),
\]
where the normalizing constant $\rho_Y(y)$ is the prior predictive density of the data evaluated at $y$.
The posterior measure $\mu^y$ characterizes the parameter uncertainty given the observed data, and propagating it to quantities of interest yields data-informed predictions and risk measures.

In this section, we first state the assumptions imposed throughout the article on the derivatives of the quantities of interest and the likelihood function.
We then introduce a linear model problem with a Gaussian input distribution, for which the low-dimensional structure of both the forward and inverse problems can be characterized analytically.
Next, we present a Darcy flow model in which the quantities of interest and the parameter-to-observable map depend nonlinearly on the uncertain parameters. Because this example is representative of a broad class of uncertainty quantification problems governed by partial differential equations (PDEs) and shares features with many more complex applications, we verify our assumptions on it and demonstrate how to compute the required derivatives using adjoint methods.
Along the way, we discuss several prior distributions with different tail behaviors, which serve as representative cases for the functional inequalities used in this article. We also introduce a range of observation models and verify the corresponding assumptions.
Finally, we consider a general class of dynamical systems governed by ordinary differential equations (ODEs), covering diverse applications such as epidemiology and mathematical biology. For completeness, we present adjoint techniques for computing the derivatives of the quantities of interest and the parameter-to-observable map in this setting as well.

\subsection{Derivatives and assumptions}

The dimension reduction methods discussed in this paper are based on derivatives of the quantity of interest and the likelihood function. Here, we collect the assumptions on these derivatives that are used throughout.

\begin{definition}[Prior-induced metrics]\label{def:prior_metrics}
Suppose that the prior distribution is associated with a symmetric positive definite matrix $\precmat_0 \in \mathbb R^{d \times d}$ that defines the weighted inner product $\langle v, w\rangle_{\precmat_{\smash{0}}} = v^\top \precmat_{\smash{0}} w$ and the corresponding norm $\|v\|_{\precmat_{\smash{0}}} = \langle v, v\rangle_{\precmat_{\smash{0}}}^{1/2}$ on $\mathbb R^d$.
More generally, we write $\|v\|_{\matA}=(v^\top\matA v)^{1/2}$ for any symmetric positive definite matrix $\matA$.
We define its dual norm by 
\[
\|w\|_{\smash{\precmat_0^{-1}}}=\sup_{\|v\|_{\precmat_0}\leq1}v^\top w=\big(w^\top\precmat_0^{-1}w\big)^{1/2},
\qquad w\in\mathbb R^d.
\]
Consider a function $h:\mathbb R^d\to\mathbb R$. Its directional derivative along a direction $v\in\mathbb R^d$ is given by the linear functional $v\mapsto\nabla h(x)^\top v$.
If we measure the size of the input variable by $\|\cdot\|_{\precmat_{\smash{0}}}$, then the gradient $\nabla h$ is naturally measured in the dual norm,
\[
\big\|\nabla h(x)\big\|_{\smash{\precmat_0^{-1}}} = \big\|\precmat_{\smash{0}}^{-1/2}\nabla h(x)\big\|_2,
\]
where $\|\cdot\|_2$ is the Euclidean norm, which we also write as $\|\cdot\|$ when no confusion arises.
For matrices, we denote by $\|\cdot\|_{\mathrm{F}}$ the Frobenius norm, and by $\|\cdot\|_{\mathrm{sp}}$ the spectral norm, that is, the operator norm induced by $\|\cdot\|_2$.
Viewing the Hessian $\nabla^2 h(x)$ as a map from $(\mathbb R^d,\|\cdot\|_{\precmat_0})$ to its dual, we measure it with the operator norm
\[
\big\| \nabla^2 h(x) \big\|_{\precmat_{0}\to\precmat_{\smash{0}}^{-1}}=\sup_{\|v\|_{\precmat_{\smash{0}}}\leq1}\big\|\nabla^2 h(x)\,v\big\|_{\smash{\precmat_{\smash{0}}^{-1}}}=\big\|\precmat_0^{-1/2} \nabla^2 h(x) \,\precmat_0^{-1/2}\big\|_{\mathrm{sp}}.
\]
Similarly, for a vector-valued function $h:\mathbb R^d\to\mathbb R^p$ with Jacobian $\linear_h(x)\in\mathbb R^{p\times d}$, we measure the Jacobian by
\[
\big\|\linear_h(x)\big\|_{\precmat_0\to2}=\sup_{\|v\|_{\precmat_0}\leq1} \big \|\linear_h(x)\,v \big \|_2=\big\|\linear_h(x)\,\precmat_0^{-1/2}\big\|_{\mathrm{sp}}.
\]
\end{definition}

The matrix $\precmat_0$ generally depends on the prior and the functional inequalities used by dimension reduction methods. For Gaussian priors and some related random field priors (see the examples later in this section), it is natural to use the prior precision, that is, the inverse of the prior covariance. Beyond this, we defer the discussion of $\precmat_0$ until the corresponding functional inequalities are introduced.

\begin{assumption}
\label{ass:qoi_assumption}
Assume that the quantity of interest $\vqoi: \mathcal X \to \mathbb R^p$ is continuously differentiable. 
We introduce a function $M:\mathbb R^d\to[0,\infty)$, which is Lipschitz continuous with respect to $\|\cdot\|_{\precmat_0}$ with constant $L_M$, to measure the size of $x\in \mathcal X$.
With a constant $C$ independent of $x$, we consider the following conditions on $\vqoi$:
\begin{alignat*}{3}
&\text{(Q1) \emph{Gradient growth:}}\qquad && \|\nabla\vqoi_i(x)\|_{\smash{\precmat_{\smash{0}}^{-1}}}\leq C\e^{M(x)}, \qquad && \;\; i=1,\ldots,p.
\end{alignat*}
\end{assumption}

%\todo[inline]{Again, I think $...\leq C\e^{M \|x\|}$ is enough/simpler/equivalent, where $C,M\geq0$ two constant.}

The function $M(x)$ measures the size of the parameter $x$ in the growth conditions. For a parameter of fixed dimension, the choice $M(x)= c\,\|x\|_{\precmat_{\smash{0}}}$ for some $c > 0$ is often sufficient, which gives $L_M = c$. 
For a parameter $x$ representing the coefficients of a discretized infinite-dimensional random field, see Sections~\ref{sec:ex:transport} and~\ref{sec:ex:darcy} for examples; $M(x)$ needs to be chosen more carefully. 
It should ensure the growth condition~(Q1), while keeping the expectation of $M(X)$ under the relevant measures, such as the prior and the posterior, bounded independently of the discretization dimension.
This is important because the bounds on the moment matrices used by feature selection methods in later sections depend on this expectation.
An example of such a choice is given in Section~\ref{sec:ex:darcy}.

We now derive the gradient and Hessian of the negative log-likelihood $\psi(x; y)$ and the likelihood Fisher information. 

\begin{definition}[Likelihood derivatives]\label{def:like_derivatives}
Because $\psi(x; y)$ depends on the parameter only through the predicted observable $\eta=\pto(x)\in\mathbb R^q$, we write it as
\[
\psi(x;y)=\psi\big(\pto(x);y\big), 
\]
for a function $\psi(\eta;y)$ of the predicted observable and the data. Let
\[
\linear_\pto(x) = [\nabla \pto_1(x), \ldots, \nabla \pto_q(x)]^\top\in\mathbb R^{q\times d}
\]
be the Jacobian of $\pto$, and define the gradient and the Hessian of $\psi$ with respect to the predicted observable,
\begin{equation}\label{eq:psi_derivatives}
\vecg_\psi(\eta; y) = \nabla_\eta\psi(\eta;y)\in\mathbb R^q,
\qquad
\matD_\psi(\eta; y) = \nabla_\eta^2\psi(\eta;y)\in\mathbb R^{q\times q}.
\end{equation}
With $\eta = \pto(x)$, the chain rule gives the likelihood score and the Hessian of the negative log-likelihood
\begin{align}
\nabla\psi(x;y)& =\linear_\pto(x)^\top \vecg_\psi(\eta;y), \label{eq:grad}\\
\nabla^2\psi(x;y)&=\linear_\pto(x)^\top \matD_\psi(\eta;y)\,\linear_\pto(x)+\sum_{i=1}^q[\vecg_\psi(\eta; y)]_i\,\nabla^2\pto_i(x). \label{eq:hessian}
\end{align}
The conditional distribution of $Y$ given $X=x$ depends on $x$ only through $\eta$, so we write it as $Y\mid\eta$. 
Write $x x^\top = x^{\otimes 2}$. By~\eqref{eq:grad}, the likelihood Fisher information matrix, $\likefisher(x)=\E_{Y\mid X=x}[\nabla\psi(x;Y)^{\otimes2}]$, takes the form
\begin{equation}\label{eq:fisher}
\likefisher(x)=\linear_\pto(x)^\top\matLambda_\psi(\eta)\,\linear_\pto(x),
\qquad
\matLambda_\psi(\eta)=\E_{Y\mid \eta}\big[\vecg_\psi(\eta;Y)^{\otimes2}\big],
\end{equation}
where $\matLambda_\psi \in \mathbb R^{q \times q}$ is the likelihood Fisher information with respect to the predicted observable. 
\end{definition}

\begin{remark}
Under mild conditions, the gradient $\vecg_\psi(\eta;Y)$ has zero mean under $Y\mid\eta$, and the information identity $\matLambda_\psi(\eta)=\E_{Y\mid\eta}[\matD_\psi(\eta;Y)]$ holds, so that the second-order term in~\eqref{eq:hessian} vanishes in expectation and the likelihood Fisher information can also be expressed as $\likefisher(x)=\E_{Y\mid X=x}[\nabla^2\psi(x;Y)]$. In many high-dimensional applications, especially those involving differential equations, operating with the Hessian $\nabla^2\psi(x;y)$ is often more expensive than operating with $\likefisher(x)$, so the likelihood Fisher information is often used as an approximation to the Hessian.
\end{remark}

\begin{assumption}
\label{ass:observation_assumption}
Assume that $\pto$ and $\psi(\cdot\,;y)$ are continuously differentiable up to the order required by the conditions below. 
With a constant $C$ independent of $x$ and with the function $M$ of Assumption~\ref{ass:qoi_assumption}, we consider the following conditions on $\pto$:
\begin{alignat*}{3}
&\text{(M1) \emph{Gradient growth:}}\qquad && \|\nabla\pto_i(x)\|_{\smash{\precmat_{\smash{0}}^{-1}}}\leq C\e^{M(x)},  && \qquad i=1,\ldots,q,\\
&\text{(M2) \emph{Hessian growth:}} \qquad && \|\nabla^2\pto_i(x)\|_{\precmat_0\to\precmat_{\smash{0}}^{-1}} \leq C\e^{M(x)}, && \qquad i=1,\ldots,q.
\end{alignat*}
Define $\rho_{Y|X}(y \mid \eta) = \e^{-\psi(\eta; y)}$. For fixed observed data $y$, with a constant $C_{\psi,y}$ independent of $\eta$, we consider the following conditions on $\psi(\cdot\,; y)$:
\begin{alignat*}{3}
&\text{(L1) \emph{Weighted score bound:}} && \rho_{Y|X}(y \mid \eta)\,\big(1 + \|\vecg_\psi(\eta;y)\|_2^4\big)\leq C_{\psi,y}, && \;\; \eta\in\mathbb R^q,\\
&\text{(L2) \emph{Weighted Hessian bound:}\quad} && \rho_{Y|X}(y \mid \eta)\,\big(1 + \|\matD_\psi(\eta;y)\|_{\mathrm{sp}}^2\big)\leq C_{\psi,y}, && \;\; \eta\in\mathbb R^q, \\
&\text{(L3) \emph{Weighted Fisher bound:}} && \rho_{Y|X}(y \mid \eta)\,\big(1 + \|\matLambda_\psi(\eta)\|_{\mathrm{sp}}^2\big)\leq C_{\psi,y}, && \;\; \eta\in\mathbb R^q.
\end{alignat*}
Finally, with a constant $C_{\matLambda}$, we consider the following condition on the likelihood Fisher information $\matLambda_\psi$:
\begin{alignat*}{3}
&\text{(F1) \emph{Fisher bound:}\qquad} && \|\matLambda_\psi(\eta)\|_{\mathrm{sp}}^2 \leq C_{\matLambda}, && \qquad \eta\in\mathbb R^q.
\end{alignat*}
\end{assumption}

%The above assumption controls the growth of the derivatives of both $\pto$ and $\psi$. 
%
Assumption~\ref{ass:qoi_assumption} and conditions (M1) and (M2) of Assumption~\ref{ass:observation_assumption} control the growth of the derivatives of the quantity of interest $\vqoi$ (or $\sqoi$) and the parameter-to-observable map $\pto$. Since $\vqoi$ and $\pto$ are often functionals of model states governed by the same underlying differential equation, we use the same function $M(x)$ and the same constant $C$ in these growth conditions.
In Section~\ref{sec:ex:darcy}, we verify these conditions on an elliptic PDE example.

Conditions (L1)--(L3) of Assumption~\ref{ass:observation_assumption} bound the likelihood and control $\vecg_\psi$, $\matD_\psi$, and $\matLambda_\psi$ weighted by the likelihood, so $\vecg_\psi$, $\matD_\psi$, and $\matLambda_\psi$ may be unbounded, as long as the likelihood decays sufficiently fast where they grow. The last condition (F1) is much stronger, as it establishes a uniform control on $\matLambda_\psi$. In later parts of this section, we verify these conditions for several observation models.

\subsection{Contaminant transport with uncertain initial conditions}\label{sec:ex:transport}

We first consider a linear problem: an advection-diffusion equation driven by uncertain initial conditions. 
Let $\Omega\subset\mathbb R^s$, $s \in\{1, 2, 3\}$, denote the spatial domain, and let $r \in \Omega$ denote the spatial coordinate. The evolution of contaminant concentration $u: \Omega \times [0,T] \to \mathbb R$ can be described by the PDE
\begin{equation}\label{eq:transport_model}
\begin{aligned}
 \partial_t u-\kappa\Delta u + v\cdot\nabla u &=0,  &&\text{in }\Omega\times[0,T],\\
 u(\cdot,0)&=u_0, &&\text{in }\Omega,\\
\end{aligned}
\end{equation}
subject to suitable boundary conditions on $\partial \Omega$, where $v$ is a prescribed velocity field, and $\kappa>0$ is a known diffusion coefficient. The uncertain parameter is the initial concentration field $u_0$.
We represent it as a finite-dimensional expansion
\begin{equation}\label{eq:transport_parameter}
 u_0(r;x)= \sum_{j=1}^d x_j\,\phi_j(r),
 \qquad x\in\mathbb R^d,
\end{equation}
where $\{\phi_j\}_{j=1}^d$ is a set of linearly independent basis functions. The corresponding random initial condition is denoted by $u_0(r;X)$, whose uncertainty is determined by the prior distribution of the coefficient vector $X$.
For a given initial condition $u_0(r;x)$, we write the solution of \eqref{eq:transport_model} as $u(r, t ;x)$. Since the evolution equation is linear, we can express the solution as 
\begin{equation}\label{eq:transport_solution}
u(r,t; x) = \sum_{j=1}^d  x_j  u_j(r,t) ,
\end{equation}
where $u_j$ solves \eqref{eq:transport_model} with initial condition $\phi_j$. 
To solve for each $u_j$,~\eqref{eq:transport_model} can be discretized using a stabilized numerical scheme, for example, the streamline upwind Petrov--Galerkin finite element method.

\subsubsection{Prior modeling}\label{sec:gaussian}

We construct the coefficient prior by first modelling the initial condition before discretization as a Gaussian random field, denoted by $\widetilde u_0$. Its discretization as in~\eqref{eq:transport_parameter} defines the finite-dimensional random field $u_0(\cdot;X)$, in which the resulting coefficient vector $X$ follows a multivariate Gaussian prior
\[
 X \sim \mu_0 = \mathcal N(\vecm_0, \covmat_0),%\qquad \vecm_0 \in \mathbb R^{d}, \qquad \covmat_0 \in \mathbb R^{d \times d},
 \]
where $\vecm_0\in\mathbb R^d$ is the mean vector and $\covmat_0\in\mathbb R^{d\times d}$ is the symmetric positive definite covariance matrix. There are several ways to construct this Gaussian prior.

\paragraph{(a) Gaussian process prior.}
Let $\bar u_0$ be the mean function. Gaussian processes \cite{williams2006gaussian} describe the covariance between the field values at locations $r$ and $r'$ using a kernel function 
\[
k(r, r') = \E\left[ \big(\widetilde u_0(r) - \bar u_0(r)\big) \big(\widetilde u_0(r') - \bar u_0(r')\big) \right].
\]
For example, the Mat\'ern covariance kernel 
\begin{equation}\label{eq:matern_kernel}
 k(r,r')
 =
 \zeta^2 \, \frac{2^{1-\nu}}{\Gamma(\nu)} \Big(\frac{\|r-r'\|}{\ell}\Big)^\nu  K_\nu\Big(\frac{\|r-r'\|}{\ell}\Big),
\end{equation}
has marginal variance $\zeta^2$, a length scale $\ell$ that controls the decay of spatial correlations, and a smoothness parameter $\nu>0$ that controls spatial regularity. Here $\Gamma$ is the gamma function and $K_\nu$ is the modified Bessel function of the second kind. 
We assume that $\bar u_0$ and $k(r, r')$ are chosen such that $\E\big[\|\widetilde u_0\|_{\smash{L^2(\Omega)}}^2\big] < \infty$, so its realizations belong to $L^2(\Omega)$ almost surely.
We define the random coefficient vector $X$ via the $L^2(\Omega)$-projection: % of $\widetilde u_0$ onto the span of $\{\phi_j\}_{j=1}^d$:
\[
X = \argmin_{x \in \mathbb R^d} \int_\Omega \Big\|\widetilde u_0(r) - \sum_{j=1}^d x_j\phi_j(r) \Big\|^2 \,\d r.
%X = \argmin_{x \in \mathbb R^d} \Big\|\widetilde u_0(r) - \sum_{j=1}^d x_j\phi_j(r) \Big\|_{L^2(\Omega)}^2 .
\]
Define the mass matrix $\matM \in \mathbb R^{d\times d}$ and the kernel matrix $ \matK \in \mathbb R^{d\times d}$ by
\begin{equation}\label{eq:GP_prior_matrices}
\matM_{ij} =\int_\Omega\phi_i(r)\phi_j(r)\,\d r,
\quad \matK_{ij}=\int_\Omega\int_\Omega \phi_i(r)k(r,r')\phi_j(r')\,\d r'\,\d r.
\end{equation}
Also define the vector $\vecb \in \mathbb R^{d}$ by $\vecb_j =\int_\Omega\bar u_0(r)\phi_j(r)\,\d r$. 
The projection coefficients are Gaussian, as they are linear functionals of a Gaussian field, and hence the normal equation for the projection yields a Gaussian prior for $X$:
\begin{equation}\label{eq:transport_gp_prior}
X\sim\mu_0=\mathcal N(\vecm_0,\covmat_0),
\qquad \vecm_0 = \matM^{-1} \vecb,
\qquad \covmat_0 = \matM^{-1} \matK^{}\, \matM^{-1}.
\end{equation}

\paragraph{(b) Karhunen--Lo\`eve expansion.}
A particular choice of basis in \eqref{eq:transport_parameter} is provided by the Karhunen--Lo\`eve expansion. Let $\{\phi_j\}_{j\geq1}$ be orthonormal eigenfunctions of the covariance kernel:
\begin{equation*}%\label{eq:kl_eigenproblem}
 \int_\Omega k(r,r')\phi_j(r')\,\d r' = \gamma_j\phi_j^{}(r),
 \qquad
 \int_\Omega\phi_i(r)\phi_j(r)\,\d r = \mathbf 1_{\{i=j\}},
\end{equation*}
where $\mathbf 1_{\{i=j\}}$ is the Kronecker delta, and the eigenvalues are ordered as $\gamma_1\geq\gamma_2\geq\cdots>0$. Then, the Gaussian field has the expansion
\begin{equation}\label{eq:kl_expansion}
 \widetilde u_0(r) =  \bar u_0(r) + \sum_{j=1}^\infty \xi_j\,\sqrt{\gamma_j}\,\phi_j(r), %\qquad \phi_j = \sqrt{\gamma_j}\phi_j, 
 \qquad \xi_j\overset{\mathrm{i.i.d.}}{\sim}\mathcal N(0,1).
\end{equation}
Choosing the first $d$ eigenfunctions as the basis in \eqref{eq:transport_parameter} gives the prior 
%$X \sim \mu_0 = \mathcal N(0, \matI_d)$.
\begin{equation}\label{eq:kl_truncation}
X \sim \mu_0 = \mathcal N\big(\vecm_0, \diag(\gamma_1, \ldots, \gamma_d)\big), \qquad \vecm_{0,j} = \int_\Omega\bar u_0(r)\phi_j(r)\,\d r.
\end{equation}

\paragraph{(c) Gaussian Markov random field.}
The covariance kernel describes spatial dependence through an integral operator. When the kernel is the Green's function of a suitable differential operator, the inverse of the corresponding covariance, often referred to as the precision, can be represented by such a differential operator \cite{whittle1954stationary,brown2020semivariogram,lindgren2022spde}. 
An appropriate discretization of such a differential operator yields a precision matrix $\precmat_0$, which provides an alternative representation of the Gaussian prior as 
\[
\mathcal N\big(\vecm_0, \covmat_0\big), \qquad \covmat_0^{} = \precmat_0^{-1}.
\]
In particular, the Mat\'ern kernel \eqref{eq:matern_kernel} corresponds to the precision operator
\begin{equation}\label{eq:matern_spde}
\tau \,(\ell^{-2}-\Delta)^{\beta},
\qquad \beta=\nu+\frac{s}{2},
\qquad \tau = \frac{\ell^{2\nu}\Gamma(\nu)}{\zeta^2(4\pi)^{s/2}\Gamma(\beta)},
\end{equation}
subject to appropriate boundary conditions \citep{lindgren2011explicit,khristenko2019analysis}. Here $s$ is the spatial dimension.
For integer-valued $\beta$, discretizing the precision operator using locally supported basis functions $\{\phi_j\}_{j=1}^d$, such as finite element basis functions, often yields a sparse precision matrix $\precmat_0$. Exploiting this sparsity can reduce the computational cost of operations such as density evaluation and sampling random fields, compared with computations based on the dense covariance matrix $\covmat_0$. We refer the reader to \citet{lindgren2022spde} and \citet{porcu2024matern} for further details.

\subsubsection{Quantities of interest and observation model}

A common quantity of interest is the total exposure to the contaminant in a subdomain of interest, $\Omega' \subseteq \Omega$, over time. Its discretized form is 
\begin{equation}\label{eq:transport_qoi}
\sqoi(x) = \int_0^T \int_{\Omega'} u(r, t; x) \, \d r \, \d t = \sum_{j = 1}^d x_j b_j, \quad b_j = \int_0^T \int_{\Omega'} u_j(r, t) \, \d r \, \d t.
\end{equation}
Thus, we have $\sqoi(x) = b^\top x$, where $b=(b_1,\ldots,b_d)^\top$. 

Moreover, we consider noisy concentration observations at selected sensor locations $r_i$ and times $t_i>0$. The corresponding predicted concentrations define the parameter-to-observable map
\begin{equation*}%\label{eq:transport_observation}
 \pto(x) =\bigl(u(r_1,t_1;x),\ldots,u(r_q,t_q;x)\bigr)^\top.
\end{equation*}
Again, by linearity, its discretization can be expressed as a matrix-vector product:
\begin{equation}\label{eq:transport_observation}
\pto(x)= \pto x, \quad \pto\in\mathbb R^{q\times d}, \quad \pto_{ij}=u_j(r_i,t_i).
\end{equation}

We assume that the observations are subject to additive Gaussian noise, independent of $X$, which defines the stochastic observation model
\begin{equation}\label{eq:transport_statistical_model}
 %X\sim\mu=\mathcal N\big(\vecm_0,\covmat_0\big),
 %\qquad
 Y = \pto X + \xi_\mathrm{obs}, \qquad  \xi_\mathrm{obs} \sim \mathcal N\big(0,\obscov\big),
 %
 %\mathcal N\big(\pto x,\obscov\big),
\end{equation}
or equivalently, $Y \mid X \sim  \mathcal N\big(\pto X,\obscov\big)$, where $\obscov$ is symmetric positive definite.
In the setup of Definition~\ref{def:like_derivatives}, this observation model defines the negative log-likelihood $\psi(\eta;y)$ of the predicted observable $\eta=\pto(x)$ as follows.

\begin{example}[Gaussian observations]\label{ex:gaussian_model}
The model $Y \mid \eta \sim \mathcal N(\eta, \obscov)$ gives
\[
\psi(\eta;y)=\frac12\big\|y-\eta\big\|_{\obscov^{-1}}^2 + c_\mathrm{obs},
\qquad c_\mathrm{obs} = \frac12\log\det\obscov + \frac{q}2\log(2\pi),
\]
where $c_\mathrm{obs}$ is independent of $\eta$. The gradient, Hessian, and Fisher information of $\psi(\cdot\,;y)$ with respect to $\eta$ are
\[
\vecg_\psi = - \obscov^{-1}(y - \eta),
\qquad
\matD_\psi = \matLambda_\psi = \obscov^{-1}.
\]
\end{example}

\begin{proposition}
The Gaussian observation model satisfies (L1)--(L3) and (F1) of Assumption~\ref{ass:observation_assumption}.
\end{proposition}

\begin{proof}
Denote by $\rho_{Y|X}(y \mid \eta) = \exp\big( - \frac12 \|y-\eta\|_{\smash{\obscov^{-1}}}^2 -c_\mathrm{obs}\big)$ the Gaussian likelihood. It satisfies $\rho_{Y|X}(y \mid \eta) \leq \e^{-c_\mathrm{obs}}$. Since the Gaussian decay in $\eta$ dominates the polynomial growth of $\|\vecg_\psi(\eta;y)\|_2^4$, there exists a constant $C_{\psi,y} < \infty$ such that
\[
\rho_{Y|X}(y \mid \eta) \big(1 + \|\vecg_\psi(\eta;y)\|_2^4\big) \leq C_{\psi,y}
\qquad\text{for all } \eta\in\mathbb R^q,
\]
and thus (L1) holds. Moreover, (L2), (L3), and (F1) hold, as the likelihood is bounded and $\matD_\psi$ and $\matLambda_\psi$ are constant.
\end{proof}

Because the quantity of interest $\sqoi$ and the parameter-to-observable map $\pto$ are linear, they satisfy the growth conditions (Q1), (M1) and (M2) in Assumptions~\ref{ass:qoi_assumption} and~\ref{ass:observation_assumption} with $M(x) = 0$.

\subsubsection{Posterior inference}

Consider a zero-mean prior. The discretized Gaussian process prior and the Gaussian observation model~\eqref{eq:transport_statistical_model} together give the statistical models
\[
X\sim\mathcal N(0,\covmat_0),
\qquad
Y\mid X\sim \mathcal N(\pto X,\obscov).
\]
The joint distribution of $(X,Y)$ is Gaussian:
\[
\begin{bmatrix} X \\ Y \end{bmatrix}
\sim
\mathcal N\left(
\begin{bmatrix} 0\\ 0 \end{bmatrix},
\begin{bmatrix}
\covmat_0 & \covmat_0\pto^\top\\
\pto\covmat_0 & \covmat_Y
\end{bmatrix}
\right),
\qquad
\covmat_Y=\pto\covmat_0\pto^\top+\obscov,
\]
where the marginal distribution of $Y$, or the prior predictive distribution of data, is $\mu_Y=\mathcal N(0,\covmat_Y)$.
Gaussian conditioning therefore yields the posterior $\mu^y=\mathcal N(\vecm(y),\covmat)$, with covariance matrix and mean vector given by 
\begin{equation}\label{eq:linear_posterior_cov}
\covmat = \covmat_0-\covmat_0\pto^\top\covmat_{\smash{Y}}^{-1}\pto\covmat_0,
\qquad
\vecm(y) = \covmat_0\pto^\top\covmat_{\smash{Y}}^{-1} y .
\end{equation}
Equivalently, applying the Woodbury identity leads to the precision form of the posterior, $\mu^y = \mathcal N\big(\vecm(y), \precmat^{-1}\big)$ with
\begin{equation}\label{eq:linear_posterior_prec_sec2}
\precmat=\precmat_0 +\likefisher,\qquad\vecm(y) = \precmat^{-1}\pto^\top\obscov^{-1}y,
\end{equation}
where $\precmat_0^{} = \covmat_{0}^{-1}$ is the prior precision matrix, and 
\[
\likefisher = \pto^\top\obscov^{-1}\pto = \E_{Y | X = x} \big[ \nabla_x \psi(x; Y)^{\otimes 2} \big]
\]
is the likelihood Fisher information, or equivalently, the Hessian of the negative log-likelihood. Note that the posterior covariance and likelihood Fisher information do not depend on the data in the linear-Gaussian setting.

\subsubsection{An example with an explicit solution}\label{sec:adv_example_soln}

Consider the advection--diffusion equation~\eqref{eq:transport_model} on $\Omega=(0,1)$ with periodic boundary conditions and velocity $v=1$. 
For the unknown initial condition,  we use a zero-mean Mat\'ern prior with precision operator~\eqref{eq:matern_spde}, periodic boundary conditions, scaling $\tau=1$, smoothness $\nu>0$, and length scale $\ell=1$.

We discretize the initial condition using $d=2n+1$ normalized Fourier basis functions
\begin{equation*}%\label{eq:fourier_basis}
 \phi_1(r)=1,
 \quad \phi_{2j}(r)=\sqrt{2}\cos(\omega_j r),
 \quad \phi_{2j+1}(r)=\sqrt{2}\sin(\omega_j r),
 \quad j=1,\ldots,n,
\end{equation*}
with $\omega_j=2\pi j$. Write the initial condition as $u_0(r;x)=\sum_{k=1}^d x_k\phi_k(r)$. The Fourier basis functions are eigenfunctions of the prior covariance, with eigenvalues 
\[
\gamma_1 = 1,
  \qquad\gamma_{2j} =\gamma_{2j+1} = (1+4\pi^2j^2)^{-(\nu+\frac12)}, \quad j = 1, \ldots, n.
\]
Thus, the coefficient vector $X$ has the prior $\mathcal N( 0, \covmat_0)$, with $\covmat_0 = \diag( \gamma_1,\ldots, \gamma_{d})$.
% \[
% X\sim \mathcal N\big( 0, \precmat_0^{-1}\big), \qquad   \mathcal Q_0^{} = \diag\big( \gamma_1^{-1},\ldots, \gamma_{d}^{-1}\big),
% \]
For a given $x$, the solution of the advection--diffusion equation is
\begin{equation}\label{eq:soln_adv}
u(r,t;x) =
x_1+
\sum_{j=1}^n \e^{-\omega_j^2 \kappa t}
\big(x_{2j}\phi_{2j}(r-t) + x_{2j+1}\phi_{2j+1}(r-t)\big).
\end{equation}
% \sqrt{2}\sum_{j=1}^n \e^{-\omega_j^2 \kappa t}
% %
% \Big[x_{2j}\cos\big(\omega_j(r-t)\big) +x_{2j+1}\sin\big(\omega_j(r-t)\big)\Big].
%
Thus, advection translates each Fourier mode and diffusion damps its amplitude at a frequency-dependent rate. 

We are interested in the average exposure to the contaminant over the right half of the domain $[1/2, 1]$ at the time $t_\ast = 3/2$. This defines the quantity of interest
\begin{equation*}
  \sqoi(x)
  =
  2\int_{1/2}^{1}u(r,t_\ast;x)\,\d r, 
\end{equation*}
in which only the constant mode and the odd-frequency sine modes in~\eqref{eq:soln_adv} contribute to the integral. Thus, the quantity of interest can be expressed as $\sqoi(x)=b^\top x$, where the coefficient vector $b\in\mathbb R^d$ has entries
\[
  b_1=1,\qquad b_{2j}=0,\qquad
  b_{2j+1} =
  \begin{cases}
    \displaystyle
    \frac{2\sqrt{2}}{\pi j}
    \e^{-4\pi^2\kappa t_\ast j^2},
    & j\ \mathrm{odd},\\[6pt]
    0, & j\ \mathrm{even},
  \end{cases}
  \qquad j=1,\ldots,n.
\]
Thus, the quantity of interest in this case is a linear combination of selected coordinates of the initial coefficient vector $x$.

Suppose that $q=d$ observations are collected at a common time $t_\mathrm{obs}>0$, at the evenly spaced locations $r_i=(i-1)/d$, $i=1,\ldots,d$. Define a matrix $\matB\in\mathbb R^{d \times d}$ by evaluating the shifted Fourier basis functions at these locations:
\[
\matB_{i,k}=\phi_k(r_i-t_\mathrm{obs}),\qquad i,k=1,\ldots,d.
\]
Discrete orthogonality gives $\matB^\top \matB=d\,\matI_d$. The parameter-to-observable map has the factorized representation 
\[
\pto = \matB \widehat\pto, \qquad \widehat\pto=\diag(a_1,\ldots,a_d)
\]
where
\[
 a_1=1,\quad a_{2j}=a_{2j+1}=\e^{-4 \pi^2 \kappa t_\mathrm{obs} j^2},\quad j = 1, \ldots, n,
\]
are the damping factors of the initial Fourier coefficients.

We choose the observation noise covariance $\obscov=d\,\sigma^2 \matI_d$ with $\sigma>0$. This way, transforming the observation model $Y = \pto X + \xi_\mathrm{obs}$ into the shifted Fourier basis gives an equivalent diagonalized model
\[
 \hat Y = \matB^{-1}Y=\widehat{\pto}X+\hat\xi_\mathrm{obs},
 \qquad
 \hat\xi_\mathrm{obs} = \matB^{-1}\xi_\mathrm{obs}  \sim\mathcal N(0,\sigma^2 \matI_d).
\]
%Thus, the scaling factor $d$ keeps the noise variance in each Fourier coordinate independent of  the discretization dimension $d$. 
%
For observed data $y$, the corresponding Fourier coefficients are $\hat y=\matB^{-1}y$.
Since the damping coefficients $a_k$ decay exponentially in $k^2$, direct inversion of the parameter-to-observable map, $\big(\pto^{-1} y \big)_k = \hat y_k / a_k$, exponentially amplifies perturbations in the high-frequency data, making the inverse problem ill-conditioned.

In the Bayesian framework, the prior precision and the likelihood Fisher information are both diagonal in this example, with
\[
\likefisher = \frac1{\sigma^2}\widehat\pto^\top\widehat\pto = \diag\big((a_1/\sigma)^2,\ldots,(a_d/\sigma)^2\big).
\]
Thus, the posterior precision takes the form
\begin{equation}\label{eq:linear_fourier_prec}
 \precmat=\precmat_0+\likefisher
 =
 \diag\bigg(\frac{1 + \lambda_1}{\gamma_1},\ldots,\frac{1 + \lambda_d}{\gamma_d}\bigg),
 \qquad
 \lambda_k = \frac{\gamma_k^{} a_k^2}{\sigma^2},
\end{equation}
and the posterior mean is
\[
\vecm(y) = \frac1{\sigma^2}\precmat^{-1}\,\widehat\pto^\top\hat y,
 \qquad
\vecm_k(y) = \frac{ \lambda_k }{1  + \lambda_k}\,\frac{\hat y_k}{a_k} = \frac{ \gamma_k a_k}{\sigma^2(1  + \lambda_k)}\,\hat y_k, 
 \quad k=1,\ldots,d.
\]
Coordinates with either small prior variance $\gamma_k$ or strong damping $a_k$ are suppressed, which regularizes the inversion by limiting the influence of high-frequency data perturbations.
Moreover, the relative variance reduction in each $X_k$ satisfies
\[
\frac{\Var_{\mu_0}[X_k] - \Var_{\mu^y}[X_k]}{\Var_{\mu_0}[X_k]} = \frac{\gamma_k - \gamma_k \big(1 + \lambda_k \big)^{-1} }{\gamma_k}= \frac{\lambda_k}{1 + \lambda_k} \in (0, 1),
\]
which tends to zero exponentially in $k^2$. %, as the likelihood Fisher information eigenvalues decay exponentially while the prior eigenvalues decay algebraically.
The observations therefore produce very little relative variance reduction in the high-frequency modes. Substantial relative variance reduction occurs in coordinates where $\lambda_k$ takes a significant value.

\subsection{Stationary Darcy flow with unknown diffusion field}\label{sec:ex:darcy}

We then introduce stationary Darcy flow governed by Poisson's equation. It is a typical prototype problem used in uncertainty quantification with a quantity of interest and a parameter-to-observable map that depend nonlinearly on the parameter.
%\subsubsection{Problem setup}
%
Let $\Omega\subset\mathbb R^s$, $s\in\{1, 2,3\}$, be a bounded physical domain, with boundary $\partial \Omega$ partitioned into $\partial \Omega_{\rm D}$ and $\partial \Omega_{\rm N}$. The pressure field $u:\Omega\to\R$ of a Darcy flow is given by the solution to a parametrized PDE, 
\begin{equation}\label{eq:intro_PDE}
  \begin{aligned}
   - \nabla \cdot(\kappa \nabla u) & = g, && \text{in}\quad\; \Omega ,\\
  u & = h_{\mathrm D}, && \text{on } \; \partial\Omega_{\mathrm D} ,\\
  \kappa\nabla u\cdot n&=h_{\mathrm N},  &&\text{on }\; \partial \Omega_{\rm N},
  \end{aligned}
\end{equation}
where $n$ is the outward unit normal, $g$ is the forcing term, and $h_{(\cdot)}$ specifies the boundary condition. The system~\eqref{eq:intro_PDE} is driven by the uncertain diffusion field $\kappa: \Omega \to \mathbb R_{>0}$, which must be positive to make the PDE well-posed. 
We therefore represent $\kappa$ as a positive, invertible link function applied to a latent field $\omega: \Omega \to \mathbb R$. Unless stated otherwise, we use the exponential link $\kappa=\exp(\omega)$, or equivalently, $\omega=\log\kappa$. 
%Other choices include the softplus link $\kappa = \log(1+\exp(\omega))$.
%
We parametrize the latent field as
\begin{equation}\label{eq:diffusion_parameter}
 \omega(r;x)=\omega_0(r) + \sum_{j=1}^d x_j\phi_j(r), \qquad x\in\mathbb R^d,
\end{equation}
with a fixed mean function $\omega_0$. 
We denote the pressure field corresponding to a given parameter $x$ by $u(r;x)$. The PDE~\eqref{eq:intro_PDE} is typically solved numerically, for example, by finite element or finite volume methods.

\subsubsection{Other random field priors}\label{sec:other_prior}

The Gaussian process prior (cf. Section~\ref{sec:gaussian}) is a common choice for modelling the latent field $\omega: \Omega \to \mathbb R$. A bounded alternative to the Gaussian prior represented by its Karhunen--Lo\`eve expansion is obtained by replacing the standard Gaussian distribution of each coefficient with a uniform distribution of unit variance:
\begin{equation}\label{eq:kl_expansion_uniform}
  \omega(r; x) = \omega_0(r) + \sum_{j=1}^d x_j\,\sqrt{\gamma_j}\,\phi_j(r), \quad
  x_j\overset{\mathrm{i.i.d.}}{\sim}\mathrm{uniform}[-\sqrt3,\sqrt3],
\end{equation}
where $(\gamma_j,\phi_j)$ are the eigenpairs of the covariance operator.
Although $\omega$ is then no longer Gaussian, it has the same covariance function as the original Gaussian field. If, in addition, $\sum_{j}\sqrt{\gamma_j}\,\|\phi_j\|_{L^\infty}<\infty$, then $\log\kappa$ is uniformly bounded. This choice is common in the numerical analysis literature because it ensures uniform ellipticity of PDEs with exponential-type coefficients, such as the Darcy problem~\eqref{eq:intro_PDE}. See \citet{babuvska2007stochastic, chkifa2015breaking, cohen2015approximation} for examples. 

In addition to Gaussian fields, Besov priors, which use wavelet bases for representing localized features such as narrow high-diffusivity channels, have also been developed for modelling random fields \cite{saksman2009discretization,dashti2012besov,kolehmainen2012sparsity}.
%
%
%s use eigenfunctions adapted to a global description of the covariance, so representing localized features, such as narrow high-diffusivity channels, may require many basis functions. Wavelet bases, which are localized in both space and scale, may represent such features more efficiently. This motivates the development of Besov priors \cite{saksman2009discretization,dashti2012besov}.
%
Let $\{\phi_{j,k}\}$ be an orthonormal wavelet basis, where $j\ge 0$ indexes the resolution level and $k\in\tau_j$ indexes location. The cardinality of $\tau_j$ is proportional to $2^{js}$. In this setup, the scaling functions are absorbed into level $j=0$.
Then, a Besov prior on the latent field is defined through the truncated expansion
\begin{equation}\label{eq:besov}
  \omega(r; x) = \omega_0(r) + \zeta^2 \sum_{j=0}^{J}2^{-j(\beta+s/2-s/a)} \sum_{k\in\tau_j}x_{j,k}\,\phi_{j,k}(r),
  %\quad \gamma_j = 2^{-j(\beta+s/2-s/\alpha)},
\end{equation}
where $\beta>0$ controls regularity and $\zeta>0$ controls amplitude. The coefficient vector $x=(x_{j,k})\in\mathbb{R}^d$, with $d=\sum_{j=0}^{J}|\tau_j|$, has independent entries with common density
\[
  \rho_a(z) \propto \exp\Big(-\frac{|z|^a}{a}\Big),
  \qquad 1 \le a<\infty.
\]
For $a=2$ the prior is Gaussian; for $a=1$ the coefficients are Laplace distributed. 

\subsubsection{Quantities of interest and observation models}
For the Darcy flow problem, examples of quantities of interest include the mean pressure over a subdomain,
\begin{equation}\label{eq:intro_QoI_a}
 \sqoi(x) = \frac{1}{|\Omega'|} \int_{\Omega'}u(r;x)\,\d r, \qquad \Omega' \subseteq\Omega,
\end{equation}
and the total outward Darcy flux through a portion of the Dirichlet boundary,
\begin{equation}\label{eq:intro_QoI_b}
 \sqoi(x) = -\int_{\partial\Omega''} \kappa(r;x)\nabla u(r;x)\cdot n(r)\,\d S(r),\qquad \partial\Omega''\subset\partial\Omega_{\rm D},
\end{equation}
where $\d S$ denotes surface measure. 
Although the PDE~\eqref{eq:intro_PDE} is linear in its state $u$, the state $u$ depends nonlinearly on the parameter $x$. It therefore defines nonlinear quantities of interest. %% $F:\R^d\to\R$: 
%
%given $x\in\R^d$, we solve \eqref{eq:intro_PDE} for the state $u(\cdot;x)$ and then evaluate the QoI $F(x)$.

We consider pressure observations taken as averages over localized subdomains $(\Omega_i)_{i=1}^q$. This defines the corresponding observation functionals
\[
\ell_i(u(x))=\frac{1}{|\Omega_i|}\int_{\Omega_i}u(r; x)\,\d r,
\qquad i=1,\ldots,q,
\]
and the parameter-to-observable map
\begin{equation}\label{eq:intro_pto}
\pto(x)=\big(\ell_1(u(x)),\ldots,\ell_q(u(x))\big)^\top.
\end{equation}
Similar to quantities of interest, the map $\pto: \mathbb R^d \to \mathbb R^q$ is also nonlinear.

The Gaussian model (cf. Example~\ref{ex:gaussian_model}) is commonly used in  PDE-constrained inverse problems, but it has limitations in modelling complex real-world measurement processes. For example, its quadratic penalty in $\psi(\eta; y)$ makes the score $\vecg_\psi$ grow linearly in the residual, so an outlier can dominate the score and bias the resulting posterior estimates.
We therefore also consider more general observation models for sensor failures, binary measurements, counting data, and other types of observations.
We introduce three additional likelihood functions below under the setup of Definition~\ref{def:like_derivatives}. To simplify the discussion, we assume that observations are conditionally independent across $q$ sensors given $X=x$, so that the negative log-likelihood takes the form
\[
\psi(x;y)=\sum_{i=1}^q\psi_i\big(\pto_i(x);y_i\big)
\]
for functions $\psi_i(\eta_i;y_i)$ that depend on a single predicted observable $\eta_i=\pto_i(x)$ and a single data point $y_i$.
For each likelihood, we report $\psi_i$ up to some additive constant independent of the component-wise predicted observable $\eta_i = \pto_i(x)$, and the corresponding $\vecg_\psi$, $\matD_\psi$, and $\matLambda_\psi$. 

%Throughout, $r_i=y_i-\eta_i$ denotes the component-wise residual.

\begin{example}[Student's $t$ observations] \label{ex:t_model}
To account for outliers, the Gaussian observation model can be replaced by Student's $t$ distributions, $Y_i \mid \eta_i \sim t_\nu(\eta_i, \sigma_i)$, where $\nu$ is the number of degrees of freedom and $\sigma_i > 0$ is a scale parameter. This gives 
\[
\psi_i(\eta_i;y_i)=\frac{1+\nu}{2}\log\big(1+r_{\smash{i}}^2\big), \qquad r_i = \frac{y_i-\eta_i}{\sqrt{\nu} \sigma_i},
\]   
up to some constant independent of $y_i$ and $\eta_i$, where $r_i$ is the scaled residual. The gradient, Hessian and Fisher information are 
\[
[\vecg_\psi]_i = -\frac{1+\nu}{\sqrt{\nu} \sigma_i} \frac{r_i}{1 + r_{\smash{i}}^2 },
\qquad
[\matD_\psi]_{ii} = \frac{1+\nu}{\nu \sigma_{\smash{i}}^2} \frac{1 - r_{\smash{i}}^2}{(1 + r_{\smash{i}}^2)^2},
\qquad
[\matLambda_\psi]_{ii}=\frac{1+\nu}{(3 +\nu)\sigma_{\smash{i}}^2} \,.
\]
\end{example}

\begin{remark}
In Student's $t$ observation model, the score downweights large residuals and satisfies $|[\vecg_\psi]_i|\leq\frac{1+\nu}{2\sqrt\nu\,\sigma_i}$, which makes the likelihood robust to outliers. It recovers the Gaussian model in the limit $\nu\to\infty$, with its scale parameter $\sigma_i$ becoming the standard deviation.
Unlike the Gaussian case, $\matD_\psi$ of Student's $t$ model is indefinite when $|r_i| > 1$, whereas $\matLambda_\psi$ is always positive definite.
\end{remark}

\begin{example}[Binomial observations with logistic links] \label{ex:bino_model} Suppose that each sensor only reports how many of $n_i$ repeated measurements exceed a threshold $c_i$. The observation model is
\[
Y_i \mid \eta_i \sim \operatorname{Bin}\big(n_i, \varsigma(z_i)\big),
\qquad
z_i=\frac{\eta_i-c_i}{\sigma_i},
\qquad
\varsigma(z)=\frac{1}{1+\e^{-z}},
\]
where the scale $\sigma_i>0$ controls how sharply the exceedance probability changes as the predicted observable $\eta_i$ crosses the threshold. This gives $\psi_i(\eta_i;y_i)=n_i\log(1+\e^{z_i})-y_iz_i$, and
\[
[\vecg_\psi]_i=\frac{n_i\varsigma(z_i)-y_i}{\sigma_i},
\qquad
[\matD_\psi]_{ii}=[\matLambda_\psi]_{ii}=\frac{n_i\varsigma(z_i)\big(1-\varsigma(z_i)\big)}{\sigma_{\smash{i}}^2}.
\]
The case $n_i=1$ corresponds to binary observations.
\end{example}

\begin{example}[Poisson observations] \label{ex:poisson_model}
For counting data $y_i \in \mathbb N_0$ with no natural upper bound, for example, the number of events recorded at a sensor over time, the Poisson observation model $Y_i\mid\eta_i\sim\operatorname{Poisson}(z_i)$ with rate $z_i=\e^{\eta_i/\sigma_i}$ and a scale parameter $\sigma_i>0$ gives
\[
  \psi_i(\eta_i;y_i)=\e^{\eta_i/\sigma_i}-y_i\frac{\eta_i}{\sigma_i}+\log(y_i!),
\]
and
\[
[\vecg_\psi]_i=\frac{\e^{\eta_i/\sigma_i}-y_i}{\sigma_i},
\qquad
[\matD_\psi]_{ii}=[\matLambda_\psi]_{ii}=\frac{\e^{\eta_i/\sigma_i}}{\sigma_{\smash{i}}^2}.
\]
The likelihood Fisher information grows with the rate $\e^{\eta_i/\sigma_i}$, so sensors with large expected counts are more informative.
\end{example}

\begin{proposition}\label{prop:observation_models}
The observation models in Examples~\ref{ex:t_model},~\ref{ex:bino_model} and~\ref{ex:poisson_model} satisfy the following conditions of Assumption~\ref{ass:observation_assumption}:
\begin{enumerate}[label=(\roman*)]
\item\label{it:student} the Student's $t$ model satisfies (L1)--(L3) and (F1);
\item\label{it:binomial} the binomial model satisfies (L1)--(L3) and (F1);
\item\label{it:poisson} the Poisson model satisfies (L1)--(L3), but not (F1).
\end{enumerate}
\end{proposition}

\begin{proof}
Since the observations are conditionally independent, we have $\psi(\eta;y)=\sum_{i=1}^q\psi_i(\eta_i;y_i)$, so that
\[
\vecg_\psi = \big(\partial_{\eta_1}\psi_1(\eta_1;y_1), \ldots, \partial_{\eta_q}\psi_q(\eta_q;y_q) \big)^\top.
\]
For (L1), it is therefore sufficient to verify that, for every $i$ and every possible observation $y_i$,
\begin{equation}\label{eq:scalar_observation_envelope}
\sup_{\eta_i\in\mathbb R} \e^{-\psi_i(\eta_i;y_i)} \big( 1 + |\partial_{\eta_i}\psi_i(\eta_i;y_i)|^4 \big)<\infty.
\end{equation}
Since $\matD_\psi$ and $\matLambda_\psi$ are diagonal with entries depending on $\eta_i$ only, (L2), (L3), and (F1) reduce to scalar conditions analogous to~\eqref{eq:scalar_observation_envelope}. In the following, with a slight abuse of notation, we suppress the observation index.

\paragraph{(i) Student's $t$ observations.} 
Let $r = (y - \eta)/(\sqrt{\nu} \sigma)$ be the scaled residual. For a fixed number of degrees of freedom $\nu>0$ and scale $\sigma>0$, we have
\[
\psi(\eta;y) = \frac{1+\nu}{2} \log \big( 1+r^2 \big),
\qquad
|\partial_\eta\psi| = \frac{1+\nu}{\sqrt{\nu} \sigma} \frac{|r|}{1 + r^2 } \leq\frac{1+\nu}{2\sqrt{\nu}\,\sigma}.
\]
Since the unnormalized likelihood satisfies $\e^{-\psi}\leq1$, \eqref{eq:scalar_observation_envelope} holds for every $\nu>0$. Moreover, $|\partial_\eta^2\psi| \leq \frac{1+\nu}{\nu \sigma^2}$ and $\matLambda_\psi(\eta)=\frac{1+\nu}{(3+\nu)\sigma^2}$ are bounded, so (L2), (L3), and (F1) hold.

\paragraph{(ii) Binomial observations with logistic links.}
Let $y\in\{0,\ldots,n\}$, set $z=(\eta-c)/\sigma$, and write $p=\frac{1}{1+\e^{-z}}$. Then the unnormalized likelihood satisfies
\[
\e^{-\psi(\eta;y)} =\frac{\e^{yz}}{(1+\e^z)^n} = p^y(1-p)^{n-y}\leq1,
\quad
|\partial_\eta\psi| =\frac{|np-y|}{\sigma}\leq\frac n\sigma,
\]
and hence~\eqref{eq:scalar_observation_envelope} holds. Moreover, $\partial_\eta^2\psi=\matLambda_\psi(\eta)=\frac{np(1-p)}{\sigma^2}\leq\frac{n}{4\sigma^2}$, so (L2), (L3), and (F1) hold.

\paragraph{(iii) Poisson observations.}
Let $y\in\mathbb N_0$ and set $z=\e^{\eta/\sigma} \in (0,\infty)$. We then have $\psi(\eta;y)= z-y\log z$ up to some constant independent of $\eta$, and $\partial_\eta\psi=\frac{z-y}{\sigma}$. Therefore,
\[
\e^{-\psi(\eta;y)} \left(1+|\partial_\eta\psi|^4\right) = \e^{-z}\,z^y \Big(1+\frac{|z-y|^4}{\sigma^4}\Big).
\]
This expression is continuous in $z\in(0,\infty)$, bounded as $z\to 0_+$, and decays to zero as $z\to\infty$, so~\eqref{eq:scalar_observation_envelope} holds. Since $\partial_\eta^2\psi=\matLambda_\psi(\eta)=z/\sigma^2$, the same argument applied to $\e^{-z}z^y(1+z^2/\sigma^4)$ shows that (L2) and (L3) hold. However, $\matLambda_\psi(\eta)$ is unbounded, so (F1) does not hold.
\end{proof}

We then verify the remaining growth conditions of Assumptions~\ref{ass:qoi_assumption} and~\ref{ass:observation_assumption} for the quantities of interest and the parameter-to-observable map defined here, under simplified boundary conditions and a mild condition on the parametrization of the latent random field $\omega$. 

%{\color{blue} remove $M(x)$. can't}

\begin{assumption}\label{ass:parameter}
Consider the parameter discretization~\eqref{eq:diffusion_parameter} with $\omega_0\in L^\infty(\Omega)$ and $\phi_j\in L^\infty(\Omega)$ for $j=1,\ldots,d$, and let $\precmat_0$ be a symmetric positive definite matrix, for example, the prior precision. Then there exists a constant $C_\phi$ such that
\[
\Big\|\sum_{j=1}^d x_j\phi_{j}\Big\|_{L^\infty(\Omega)} \leq C_\phi\|x\|_{\precmat_0}, \qquad x\in\mathbb R^d,
\]
and we assume that $C_\phi$ can be chosen independently of $d$.
\end{assumption}

\begin{remark}\label{rem:prior_discretization}
Define the function $M(x)$ in Assumptions~\ref{ass:qoi_assumption} and~\ref{ass:observation_assumption} by $M(x) = \|\omega(\cdot\,;x)\|_{L^\infty(\Omega)}$. It is Lipschitz continuous with respect to $\|\cdot\|_{\precmat_0}$ with constant $L_M=C_\phi$. Indeed, by the reverse triangle inequality and Assumption~\ref{ass:parameter},
\[
|M(x)-M(x')| 
\leq\big\|\omega(\cdot\,;x)-\omega(\cdot\,;x')\big\|_{L^\infty(\Omega)}
=\Big\|\sum_{j=1}^d(x_j-x'_j)\,\phi_j\Big\|_{L^\infty(\Omega)}\!
\leq C_\phi\,\|x-x'\|_{\precmat_0}
\]
for all $x,x'\in\mathbb R^d$.
By the duality of the $\precmat_0$-weighted norms, the smallest constant $C_\phi$  satisfies
\[
C_\phi^2=\sup_{\|x\|_{\precmat_0}\leq1} \Big\|\sum_{j=1}^d x_j\phi_j\Big\|_{L^\infty(\Omega)}^2
=
\esssup_{r\in\Omega} \sum_{i,j=1}^d \phi_i(r) \big[\precmat_0^{-1}\big]_{ij} \phi_j(r).
\]
When $\precmat_0^{-1}=\covmat_0$ is the prior covariance of the coefficients, the right-hand side is $\esssup_{r\in\Omega}\Var_{\mu_0} [\omega(r; X)]$, so $C_\phi$ is the largest pointwise prior standard deviation of the latent field $\omega$.
Since this is a property of the prior field, $C_\phi$ remains bounded as $d$ increases for many parametrizations.
For the Karhunen--Lo\`eve basis~\eqref{eq:kl_expansion} truncated to $d$ terms, we have $C_{\smash{\phi}}^2\leq\operatorname*{ess\,sup}_{r\in\Omega}k(r,r)$.
For a nonnegative nodal finite element basis with $\sum_j\phi_j\leq1$, such as the piecewise linear Lagrange basis, $C^2_{\smash{\phi}} = \max_{1\leq j\leq d}[\precmat_{\smash{0}}^{-1}]_{jj}$, which is the largest marginal prior variance of the coefficients $X_j$.
The interpretation of $C_\phi$ as the largest pointwise standard deviation also holds for non-Gaussian priors with finite second moments.
%, including the priors in Section~\ref{sec:other_prior}.
\end{remark}

\begin{lemma}\label{lem:darcy_growth}
Consider the PDE~\eqref{eq:intro_PDE} on a bounded Lipschitz domain $\Omega\subset\mathbb R^s$ with the homogeneous Dirichlet boundary condition $u=0$ on $\partial\Omega$, and let $\mathcal U = H_0^1(\Omega)$ be the solution space.
Suppose that the latent field parametrization satisfies Assumption~\ref{ass:parameter}.
Let $g, \ell \in \mathcal U^\ast$, and let $u(x)\in \mathcal U$ be the weak solution of~\eqref{eq:intro_PDE}.
Then $f(x) = \ell(u(x))$ is at least twice continuously differentiable, and there exists a constant $C$, independent of $x$ and $d$, such that
\[
|f(x)|, \; \|\nabla f(x)\|_{\precmat_{\smash{0}}^{-1}}, \; \|\nabla^2 f(x)\|_{\precmat_{\smash{0}}\to\precmat_{\smash{0}}^{-1}} \leq C \e^{\|\omega(\cdot\,;x)\|_{L^\infty}}.
\]
\end{lemma}

\begin{proof}
We equip $\mathcal U$ with the norm $\|w\|_{\mathcal U}=\|\nabla w\|_{L^2(\Omega)}$, and its dual space $\mathcal U^*$ with the corresponding dual norm
\[
\|\ell\|_{\mathcal U^\ast}
= \sup_{\substack{w\in \mathcal U\\ w\neq0}}\frac{|\langle\ell,w\rangle|}{\|\nabla w\|_{L^2(\Omega)}}.
\]
For a diffusion field $\kappa \in L^\infty(\Omega)$, let $A(\kappa):\mathcal U \to \mathcal U^\ast$ be the operator defined by
\[
\langle A(\kappa)v,w\rangle=\int_\Omega\kappa\nabla v\cdot\nabla w\,\d r,
\qquad\text{for all } v, w \in  \mathcal U ,
\]
so that $u(x)=A(\kappa(x))^{-1}g$ is the weak solution. The map $\kappa\mapsto A(\kappa)$ is linear and bounded, since  $\|A(\kappa)\|_{\mathcal U\to\mathcal U^\ast} \leq \|\kappa\|_{L^\infty(\Omega)}$.
For a coefficient vector $x \in \mathbb R^d$, consider perturbations $h, k \in \mathbb R^d$ and write 
\[
\omega(x)= \omega_0 + \sum_{j=1}^d x_j\phi_j, 
\qquad \delta_h=\sum_{j=1}^d h_j\phi_j,
\qquad \delta_k=\sum_{j=1}^d k_j\phi_j.
\] 
The coefficient map $x\mapsto\kappa(x) = \e^{\omega(x)}$ is twice continuously differentiable, with the Fr\'echet derivatives
\[
\mathcal D\kappa(x)[h]=\kappa(x)\delta_h,
\qquad
\mathcal D^2\kappa(x)[h,k]=\kappa(x)\delta_h\delta_k.
\]
The chain rule therefore gives the Fr\'echet derivatives of the map $x \to A(\kappa(x))$,
\[
\mathcal D(A\circ\kappa)(x)[h] = A(\kappa(x)\delta_h),
\qquad
\mathcal D^2(A\circ\kappa)(x)[h,k] = A(\kappa(x)\delta_h\delta_k).
\]
The diffusion field $\kappa(r; x) = \e^{\omega(r; x)}$ satisfies
\[
\essinf_{r \in \Omega} \kappa(r; x) \geq \e^{-M(x)},
\qquad
\esssup_{r \in \Omega} \kappa(r; x) \leq \e^{M(x)},
\qquad M(x)= \|\omega(\cdot\,; x)\|_{L^\infty}.
\]
By Assumption~\ref{ass:parameter}, $M(x)<\infty$ for every $x\in\mathbb R^d$, so that $A(\kappa(x))$ is bounded and coercive, and the Lax--Milgram lemma gives that $A(\kappa(x))$ is invertible with a bounded inverse.
Because the map $x\mapsto A(\kappa(x))$ is twice continuously differentiable, and operator inversion is smooth on the set of bounded invertible operators, the solution map $x\mapsto u(x)=A(\kappa(x))^{-1}g$ is also twice continuously differentiable. 
Boundedness and linearity of $\ell$ then imply that the same differentiability holds for $f(x)=\ell(u(x))$.

Denote the Fr\'echet derivatives of the solution map by $u_h = \mathcal Du(x)[h]$ and $u_{hk} = \mathcal D^2 u(x) [h,k]$. Differentiating the equation $A(\kappa) u = g$ gives
\begin{align}
A(\kappa)u_h & = -A(\kappa\delta_h)u, \label{eq:derivative_darcy_1st} \\
A(\kappa)u_{hk} & = -A(\kappa\delta_h)u_k - A(\kappa\delta_k)u_h - A(\kappa\delta_h\delta_k)u.\label{eq:derivative_darcy_2nd}
\end{align}
To bound $u_h$ and $u_{hk}$, for a given $\kappa(x)$, we introduce the weighted energy norm
\[
\|w\|_{\kappa} = \bigg(\int_\Omega\kappa(x)\nabla w \cdot \nabla w\,\d r\bigg)^{1/2}.
\]
For every $\delta\in L^\infty(\Omega)$, and for all $v, w \in  \mathcal U$, we have
\[
|\langle A(\kappa\delta)v,w\rangle| \leq \|\delta\|_{L^\infty(\Omega)}\, \|v\|_\kappa \, \|w\|_\kappa.
\]
Testing~\eqref{eq:derivative_darcy_1st} with $w=u_h$ and using the above inequality, we obtain 
\[
\|u_h\|_\kappa \leq \|\delta_h\|_{L^\infty(\Omega)}\|u\|_\kappa,
\]
and similarly, testing~\eqref{eq:derivative_darcy_2nd} with $w=u_{hk}$, we obtain 
\[
\begin{aligned}
\|u_{hk}\|_\kappa
&\leq \|\delta_h\|_{L^\infty(\Omega)}\|u_k\|_\kappa + \|\delta_k\|_{L^\infty(\Omega)}\|u_h\|_\kappa + \|\delta_h\delta_k\|_{L^\infty(\Omega)}\|u\|_\kappa\\
& \leq3 \|\delta_h\|_{L^\infty(\Omega)}\|\delta_k\|_{L^\infty(\Omega)}\|u\|_\kappa.
\end{aligned}
\]
In addition, the lower bound $\kappa(x)\geq\e^{-M(x)}$ gives $\|u\|_{\mathcal U}\leq\e^{M(x)/2}\|u\|_\kappa$, so testing $A(\kappa(x))u = g$ with $u$ yields
\[
\|u\|_\kappa^2 = \langle g,u\rangle \leq \|g\|_{\mathcal U^\ast}\|u\|_{\mathcal U}
\leq \e^{M(x)/2}\|g\|_{\mathcal U^\ast}\|u\|_\kappa,
\]
and hence $\|u\|_\kappa\leq\e^{M(x)/2}\|g\|_{\mathcal U^\ast}$.
Converting back to the norm of the solution space $\mathcal U$, together with the linearity and boundedness of $\ell$, we then obtain 
\[
\begin{aligned}
|f(x)| & \leq \|\ell\|_{\mathcal U^\ast} \|u\|_{\mathcal U}  \leq C'\e^{M(x)}, \\
|\mathcal D f(x)[h]| & \leq \|\ell\|_{\mathcal U^\ast} \|u_h\|_{\mathcal U}  \leq C'\e^{M(x)}\|\delta_h\|_{L^\infty(\Omega)}, \\
|\mathcal D^2 f(x)[h,k]| & \leq \|\ell\|_{\mathcal U^\ast} \|u_{hk}\|_{\mathcal U}  \leq 3C'\e^{M(x)}\|\delta_h\|_{L^\infty(\Omega)}\|\delta_k\|_{L^\infty(\Omega)},
\end{aligned}
\]
with $C'=\|\ell\|_{\mathcal U^\ast}\|g\|_{\mathcal U^\ast}$. 

We measure parameter perturbations in the norm $\|\cdot\|_{\precmat_0}$. Measuring the gradient $\nabla f(x)$ in the corresponding dual norm and using $\mathcal Df(x)[h]=\nabla f(x)^\top h$ gives
\[
\|\nabla f(x)\|_{\smash{\precmat_0^{-1}}} = \sup_{\|h\|_{\precmat_0}\leq1}|\mathcal Df(x)[h]|.
\]
Similarly, viewing the Hessian as a map from the parameter space to its dual and using  $\mathcal D^2f(x)[h,k]=h^\top\nabla^2f(x)\,k$ gives
\[
\|\nabla^2 f(x)\|_{\precmat_0\to\precmat_{\smash{0}}^{-1}} = \sup_{\|h\|_{\precmat_0},\|k\|_{\precmat_0}\leq1}|\mathcal D^2f(x)[h,k]|.
\]
Applying Assumption~\ref{ass:parameter}, we then obtain 
\[
\|\nabla f(x)\|_{\smash{\precmat_0^{-1}}} \leq C'C_\phi\e^{M(x)},
\quad
\|\nabla^2 f(x)\|_{\precmat_0\to\precmat_{\smash{0}}^{-1}}  \leq3C'C_\phi^2\e^{M(x)}.
\]
Taking $C=C'\max\{1,3C_\phi^2\}$ concludes the proof.
\end{proof}

\begin{remark}
Since the quantity of interest~\eqref{eq:intro_QoI_a} and each component $\pto_i$ of the parameter-to-observable map~\eqref{eq:intro_pto} are bounded linear functionals of the solution $u$, Lemma~\ref{lem:darcy_growth} verifies conditions~(Q1), (M1), (M2) of Assumptions~\ref{ass:qoi_assumption} and~\ref{ass:observation_assumption} for~\eqref{eq:intro_QoI_a} and~\eqref{eq:intro_pto}.
The quantity of interest~\eqref{eq:intro_QoI_b} is not of the form $\ell(u(x))$ for a fixed linear functional $\ell\in\mathcal U^\ast$, as it also depends on $\kappa(x)$. Nevertheless, as shown by~\citet[Section~3.4]{teckentrup2013further}, it still satisfies the bounds of Lemma~\ref{lem:darcy_growth} if $g\in L^2(\Omega)$. 
%
% $g\in U^*$ is only defined for $\chi \in H^1_0$, which is not the case. 
%
By the divergence theorem,
\[
\sqoi(x)=\int_\Omega g\,\chi\,\d r-\int_\Omega\kappa\,\nabla u\cdot\nabla\chi\,\d r
\]
for any $\chi\in H^1(\Omega)$ with $\chi=1$ on $\partial\Omega''$ and $\chi=0$ on $\partial\Omega\setminus\partial\Omega''$. 
The quantity of interest $\sqoi$ and its derivatives can then be expressed through the solutions of~\eqref{eq:derivative_darcy_1st} and~\eqref{eq:derivative_darcy_2nd}. One can apply a similar argument as in the proof of Lemma~\ref{lem:darcy_growth} to show that they satisfy the same bounds.
\end{remark}

\begin{remark}
Stating the bound in terms of the latent field $\omega(\cdot\,;x)$ rather than the coefficients $x$ is important for the dimension robustness of our analysis in later sections, since the moments of $M(X) = \|\omega(\cdot\,;X)\|_{L^\infty}$ can be bounded independently of the dimension $d$, whereas those of norms of $X$ generally grow with $d$.
\end{remark}

The upper bound $C \e^{M(x)}$ on the parameter-to-observable map is one of the conditions used by \citet{stuart2010inverse} to establish the well-posedness of Bayesian inverse problems in function spaces. 
The additional bounds on the gradient and Hessian in Lemma~\ref{lem:darcy_growth}  have the same exponential growth, because, by~\eqref{eq:derivative_darcy_1st} and~\eqref{eq:derivative_darcy_2nd}, the derivatives of $u(x)$ are governed by the same operator $A(\kappa)$. 
%with right-hand sides controlled by the solution and its lower-order derivatives. 
%
Analogous derivative bounds may hold for other PDE-constrained inverse problems with parameter-to-observable maps satisfying similar growth conditions, such as the examples in Section~3 of~\citet{stuart2010inverse}.
Moreover, the exponential growth of the bound in the parameter size $M(x)$ comes from the exponential link function used to ensure positivity, and thus can possibly be suppressed with other link functions. For instance, letting $\kappa = \kappa_\ast + \e^{\omega}$ with $\kappa_\ast > 0$ makes all quantities of Lemma~\ref{lem:darcy_growth} uniformly bounded in $x$. 

\subsubsection{Adjoint-based derivatives}\label{sec:darcy_adjoint}
The derivative equations~\eqref{eq:derivative_darcy_1st} and~\eqref{eq:derivative_darcy_2nd} also show how the gradient and the action of the Hessian of the negative log-likelihood can be computed using additional PDE solves.
The number of PDE solves per gradient or Hessian action is independent of the parameter dimension $d$ and of the number of observables $q$.

We consider $q$ observables $\eta_i(x)=\ell_i(u(x))$ with $\ell_i\in\mathcal U^\ast$ for $i=1,\ldots,q$. As in Definition~\ref{def:like_derivatives}, we write the negative log-likelihood as $\psi(x;y)=\psi(\eta(x);y)$, and denote by $\vecg_\psi=\nabla_\eta\psi$ and $\matD_\psi=\nabla_\eta^2\psi$ its derivatives with respect to the observables.
For the gradient, we solve the original PDE $A(\kappa)u=g$ and the adjoint equation
\begin{equation}\label{eq:adjoint}
A(\kappa)^\ast v=\textstyle\sum_{i=1}^q[\vecg_\psi]_i\,\ell_i.
\end{equation}
By the chain rule, the derivative of $\psi$ in a direction $h\in\mathbb R^d$ can be expressed as
\[
\mathcal D\psi(x;y)[h]
=\sum_{i=1}^q[\vecg_\psi]_i\,\ell_i(u_h)
=\langle A(\kappa)^\ast v,u_h\rangle
=\langle v,A(\kappa)u_h\rangle
=-\langle v,A(\kappa\delta_h)u\rangle,
\]
where the last equality uses the first-order derivative equation~\eqref{eq:derivative_darcy_1st}. Taking $h$ to be the coordinate directions, so that $\delta_h=\phi_j$, each element of $\nabla\psi(x;y)$ is
\[
\frac{\partial\psi}{\partial x_j}(x;y)=-\int_\Omega\kappa\,\phi_j\,\nabla u\cdot\nabla v\,\d r,
\qquad j=1,\ldots,d.
\]

For the action of the Hessian on a direction $k\in\mathbb R^d$, the chain rule gives, for every direction $h\in\mathbb R^d$,
\[
\mathcal D^2\psi(x;y)[h,k]
=\sum_{i=1}^q[\vecg_\psi]_i\,\ell_i(u_{hk})+\sum_{i=1}^q[\matD_\psi\linear_\pto k]_i\,\ell_i(u_h),
\qquad
(\linear_\pto k)_i=\ell_i(u_k),
\]
where, by~\eqref{eq:derivative_darcy_1st}, $u_k$ solves the incremental forward PDE 
\begin{equation}\label{eq:incremental_forward}
A(\kappa)u_k=-A(\kappa\delta_k)u .
\end{equation} 
As for the gradient, the adjoint solution $v$ and the second-order derivative equation~\eqref{eq:derivative_darcy_2nd} turn the first sum into 
\[
\sum_{i=1}^q[\vecg_\psi]_i\,\ell_i(u_{hk}) = -\langle v,A(\kappa\delta_h)u_k+A(\kappa\delta_k)u_h+A(\kappa\delta_h\delta_k)u\rangle
\]
Collecting terms involving $u_h$, we have
\[
\begin{aligned}
\mathcal D^2\psi(x;y)[h,k] =
& -\langle v,A(\kappa\delta_h)u_k\rangle-\langle v,A(\kappa\delta_h\delta_k)u\rangle \\
& +\big[-\langle A(\kappa\delta_k)^\ast v,u_h\rangle+\textstyle\sum_{i=1}^q[\matD_\psi\linear_\pto k]_i\,\ell_i(u_h)\big].
\end{aligned}
\]
We then define the incremental adjoint solution $v_k$ by
\begin{equation}\label{eq:incremental_adjoint}
A(\kappa)^\ast v_k=-A(\kappa\delta_k)^\ast v+\textstyle\sum_{i=1}^q[\matD_\psi\linear_\pto k]_i\,\ell_i,
\end{equation}
so that the $u_h$-dependent term in the bracket equals 
\[
\langle A(\kappa)^\ast v_k,u_h\rangle=\langle v_k,A(\kappa)u_h\rangle=-\langle v_k,A(\kappa\delta_h)u\rangle
\]
by the first-order derivative equation~\eqref{eq:derivative_darcy_1st}. This gives
\[
\mathcal D^2\psi(x;y)[h,k]
=-\langle v,A(\kappa\delta_h)u_k\rangle-\langle v_k,A(\kappa\delta_h)u\rangle-\langle v,A(\kappa\delta_h\delta_k)u\rangle,
\]
in which $h$ enters only through $\delta_h$. Taking $h$ to be the coordinate directions, so that $\delta_h=\phi_j$, the Hessian action is therefore
\[
\big(\nabla^2\psi(x;y)\,k\big)_j=-\int_\Omega\kappa\,\phi_j\Big(\nabla u_k\cdot\nabla v+\nabla u\cdot\nabla v_k+\delta_k\,\nabla u\cdot\nabla v\Big)\,\d r,
\quad j=1,\ldots,d.
\]

In this way, each gradient requires the original PDE solve and the adjoint solve~\eqref{eq:adjoint}. In addition to these, each Hessian action requires an incremental forward PDE solve~\eqref{eq:incremental_forward} and an incremental adjoint solve~\eqref{eq:incremental_adjoint}.
The solutions of the original PDE and the adjoint equation~\eqref{eq:adjoint} can be computed once at each parameter $x$ and reused for all Hessian actions at $x$. 
Furthermore, all four problems involve the same operator $A(\kappa)$ or its adjoint, so that a factorization or a preconditioner of $A(\kappa)$ can be shared among them.

\subsubsection{Posterior inference}

For any combination of the observation models and priors discussed above, the posterior takes the form
\[
\mu^y (\d x) = \frac{1}{\rho_Y(y)} \exp\big(- \psi(x; y)\big)\, \mu_0(\d x),
\qquad
\rho_Y(y) = \int_{\mathcal X} \exp\big(- \psi(x; y)\big)\, \mu_0(\d x).
\]
Unlike in the linear-Gaussian case, there is in general no closed-form expression for drawing samples from $\mu^y$ or for computing its statistics, and the normalizing constant $\rho_Y(y)$ cannot be evaluated in closed form either. Posterior inference algorithms must therefore rely only on pointwise evaluations of the unnormalized posterior density.

Using a Gaussian prior $\mu_0 = \mathcal N(0,\precmat_0^{-1})$ as an example, we demonstrate some of the options. A starting point is the maximum \textit{a posteriori} (MAP) estimate,
\[
  x_\mathrm{MAP} = \operatorname*{arg\,min}_{x\in\mathcal X}\,\mathcal L(x), 
  \qquad   \mathcal L(x) = \psi(x; y)  + \frac12\big\|x\big\|_{\precmat_0}^2.
\]
One can use Newton--conjugate-gradient methods and their variants, for example, with trust-region or line-search globalization, to find the MAP estimate~\cite{nocedal1999numerical}, for which one needs the gradient  and the Hessian
\begin{equation}\label{eq:neg_log_grad}
\nabla \mathcal L(x) =  \nabla\psi(x; y) + \precmat_0 x,
\qquad 
\nabla^2\mathcal L(x) = \nabla^2 \psi(x; y) + \precmat_0.
\end{equation}
As the examples of observation models show, the Hessian of the negative log-likelihood $\nabla^2 \psi(x; y)$ may be indefinite, so one often replaces it with the likelihood Fisher information $\likefisher(x)$, which is positive semidefinite and is also known as the Gauss--Newton approximation of the Hessian.
% takes the form
% \begin{equation}\label{eq:fisher_info}
%   \likefisher(x)
%   = \mathbb E_{Y\mid X=x}\big[\nabla_x^2 \psi(x;Y)\big]
%   %= \mathbb E_{Y\mid X=x}\big[\nabla_x\psi(x;Y)\,\nabla_x\psi(x;Y)^\top\big]
%   = \linear(x)^\top\obscov^{-1}\linear(x),
% \end{equation}
% one can also drop the second-order terms in $\nabla^2 \psi(x; y)$ to approximate it by the likelihood Fisher information:
% \[
% \nabla^2 \psi(x; y) \approx \likefisher(x).
% \]
Note that this approximation is exact when $\pto$ is linear and the observation model is Gaussian. In that case, $\nabla^2\mathcal L$ is the posterior precision, and $x_\mathrm{MAP}$ coincides with the posterior mean.

These derivatives provide some of the key ingredients for characterizing the posterior. For example, the Laplace approximation replaces $\mu^y$ by a Gaussian centered at the MAP estimate,
\begin{equation}\label{eq:laplace}
  \mu^y \approx \mathcal N\big(x_\mathrm{MAP},\,(\nabla^2 \psi(x_\mathrm{MAP}; y) + \precmat_0)^{-1}\big),
\end{equation}
where the Hessian $\nabla^2 \psi(x_\mathrm{MAP}; y)$ is often replaced by the likelihood Fisher information $\likefisher(x_\mathrm{MAP})$.
Furthermore, Markov chain Monte Carlo (MCMC) methods, such as the Metropolis-adjusted Langevin algorithm~\cite{roberts1996exponential}, stochastic Newton~\cite{martin2012stochastic,petra2014computational}, and manifold MCMC~\cite{girolami2011riemann}, use these derivatives to design efficient proposal distributions for sampling the posterior.

%\subsection{Ordinary differential equations}\label{sec:ode}

\subsection{Dynamical systems}\label{sec:ex:ode}

We can also consider dynamical systems governed by systems of ODEs, in which both the velocity field and the initial condition are uncertain. The state $u(t)\in\mathbb R^s$ evolves according to
\begin{equation}\label{eq:ode_model}
\frac{\d u}{\d t}=V\big(u(t),t;x_V\big),\quad t\in(0,T],
\qquad
u(0)=u_0,
\end{equation}
where the velocity field $V:\mathbb R^s\times[0,T]\times\mathbb R^{d_V}\to\mathbb R^s$ depends on an unknown parameter $x_V\in\mathbb R^{d_V}$, and the initial condition $u_0\in\mathbb R^s$ is also unknown. We collect them into the parameter $x=(x_V,u_0)\in\mathbb R^d$ with $d=d_V+s$, and denote the solution of~\eqref{eq:ode_model} by $u(t;x)$.

We observe the system at times $0<t_1<\cdots<t_{n_T}\leq T$ through an observation operator $L:\mathbb R^s\to\mathbb R^{n_L}$. This defines the parameter-to-observable map
\begin{equation}\label{eq:ode_pto}
\pto(x)=\big(L(u(t_1;x)),\ldots,L(u(t_{n_T};x))\big)\in\mathbb R^q,
\qquad q=n_L\,n_T.
\end{equation}
We assume that the observed data $Y=\pto(X)+\xi_\mathrm{obs}$ are subject to additive noise, for instance the Gaussian noise of Example~\ref{ex:gaussian_model} or the Student's $t$ noise of Example~\ref{ex:t_model}. This defines the negative log-likelihood $\psi(\eta;y)$ as in Definition~\ref{def:like_derivatives}. 
A typical quantity of interest is a forecast of the system at a future time $T_\ast>t_{n_T}$,
\begin{equation}\label{eq:ode_qoi}
\sqoi(x)=Q\big(u(T_\ast;x)\big),
\end{equation}
for a function $Q:\mathbb R^s\to\mathbb R$.

For the prior, we consider a product-form distribution $\mu_0=\bigotimes_{j=1}^d\mu_{0,j}$, in which each component $\mu_{0,j}$ follows, for instance, a Gaussian or a uniform distribution. We then choose the diagonal matrix
\[
\precmat_0=\diag\big(\Var_{\mu_{0,1}}[X_1]^{-1},\ldots,\Var_{\mu_{0,d}}[X_d]^{-1}\big)
\]
to define the prior-induced metrics in Definition~\ref{def:prior_metrics}. Since the dimension $d$ is fixed, these metrics are equivalent to the Euclidean ones.
We also take $M(x)=c\|x\|_{\precmat_0}$ for some $c\geq0$ in the growth conditions of Assumptions~\ref{ass:qoi_assumption} and~\ref{ass:observation_assumption}. Such growth conditions can be verified by Gr\"onwall's inequality~\citep{hartman2002ordinary} when the velocity field $V$ is sufficiently regular.

\begin{example}[Compartmental SIR model]\label{ex:sir}
Consider the spatial susceptible--infectious--removed model, in which a population is divided into $K$ connected compartments, for instance regions of a country; see~\citet[Section~5]{cui2024deep} for an example. Denote by $S_k(t)$, $I_k(t)$ and $R_k(t)$ the numbers of susceptible, infectious and removed individuals in the $k$th compartment. With infection rates $\theta_k$, recovery rates $\nu_k$, and the index set $\mathscr n (k)$ of the neighbors of the $k$th compartment, the dynamics are
\[
\begin{aligned}
\frac{\d S_k}{\d t}&=-\theta_kS_kI_k+\frac12\sum_{j\in\mathscr n(k)}(S_j-S_k),\\
\frac{\d I_k}{\d t}&=\theta_kS_kI_k-\nu_kI_k+\frac12\sum_{j\in\mathscr n(k)}(I_j-I_k),\\
\frac{\d R_k}{\d t}&=\nu_kI_k+\frac12\sum_{j\in\mathscr n(k)}(R_j-R_k),
\end{aligned}
\qquad k=1,\ldots,K.
\]
This fits the setup~\eqref{eq:ode_model} with the state $u=(S_1,I_1,R_1,\ldots,S_K,I_K,R_K)\in\mathbb R^{3K}$, the velocity parameter $x_V=(\theta_1,\nu_1,\ldots,\theta_K,\nu_K)\in\mathbb R^{2K}$, and, if the initial numbers of individuals are uncertain, the initial condition $u_0=u(0)$. The observations may consist of the numbers of infectious individuals at selected compartments, corrupted by Gaussian noise, so that the observation function $L$ extracts the corresponding components $I_k$ of the state. A quantity of interest may be the number of infectious individuals in a compartment at a future time, $\sqoi(x)=I_k(T_\ast;x)$.
\end{example}

\begin{remark}[Adjoint-based derivatives]
As in Section~\ref{sec:darcy_adjoint}, the gradient of the negative log-likelihood $\psi$ can be computed using tangent linear and adjoint models.
Denote by $\matA(t)=\partial_uV(u(t;x),t;x_V)\in\mathbb R^{s\times s}$ and $\matB(t)=\partial_{x_V}V(u(t;x),t;x_V)\in\mathbb R^{s\times d_V}$ the derivatives of the velocity field along the solution $u(t;x)$. For a direction $k=(k_V,k_0)\in\mathbb R^d$, the derivative $u_k(t)=\mathcal Du(t;x)[k]$ of the solution solves the tangent linear model
\begin{equation}\label{eq:ode_tangent}
\frac{\d u_k}{\d t}=\matA(t)\,u_k+\matB(t)\,k_V,
\qquad
u_k(0)=k_0,
\end{equation}
which gives the action of the Jacobian of the parameter-to-observable map at the cost of one linear solve.
Denote by $\vecg_{\psi,i}\in\mathbb R^{n_L}$ the block of $\vecg_\psi=\nabla_\eta\psi$ associated with the observation time $t_i$. The derivative of $\psi$ in the direction $k$ is
\[
\mathcal D\psi(x;y)[k]=\sum_{i=1}^{n_T}\vecg_{\psi,i}^\top\,\partial_uL\big(u(t_i;x)\big)\,u_k(t_i),
\]
which involves the solution of~\eqref{eq:ode_tangent} for each direction $k$. To avoid solving the tangent linear model multiple times, we use the adjoint state $\lambda(t)\in\mathbb R^s$ that solves
\begin{equation}\label{eq:ode_adjoint}
\frac{\d\lambda}{\d t}=-\matA(t)^\top\lambda,
\qquad
\lambda(t_i^-)=\lambda(t_i^+)+\partial_uL\big(u(t_i;x)\big)^\top\vecg_{\psi,i},
\end{equation}
on $(0,T)$, backward in time from the terminal condition $\lambda(T)=0$. Between the observation times, $\lambda$ propagates the sensitivities backward along the linearized dynamics, and at each observation time $t_i$, it jumps by the sensitivity $\partial_uL(u(t_i;x))^\top\vecg_{\psi,i}$ of $\psi$ with respect to the state $u(t_i;x)$. In this way, $\lambda(t)$ accumulates the contributions of all observations made after time $t$.
Testing~\eqref{eq:ode_tangent} with $\lambda$ and applying integration by parts, we obtain
\[
\mathcal D\psi(x;y)[k]=\lambda(0)^\top k_0+\int_0^T\lambda(t)^\top\matB(t)\,k_V\,\d t
\]
for every direction $k$, and hence
\begin{equation}\label{eq:ode_gradient}
\nabla\psi(x;y)=
\begin{bmatrix}
\int_0^T\matB(t)^\top\lambda(t)\,\d t\\[2pt]
\lambda(0)
\end{bmatrix},
\end{equation}
where the first block corresponds to the parameter $x_V$ of the velocity field and the second block corresponds to the initial condition $u_0$. 
\end{remark}

Using the adjoint models, each gradient requires one solve of~\eqref{eq:ode_model} forward in time and one solve of the adjoint equation~\eqref{eq:ode_adjoint} backward in time. The gradient of the quantity of interest~\eqref{eq:ode_qoi} follows in the same way, with the adjoint model solved on $[0,T_\ast]$ with the terminal condition $\lambda(T_\ast)=\nabla Q(u(T_\ast;x))$ and no jumps.
As in Section~\ref{sec:darcy_adjoint}, the action of the Hessian requires an additional incremental tangent linear solve and an additional incremental adjoint solve.
Furthermore, for time-dependent PDEs, the gradient and the action of the Hessian of $\psi$ can be computed by combining the techniques discussed here and in Section~\ref{sec:darcy_adjoint}.

The system~\eqref{eq:ode_model} also has a discrete analogue. After a time discretization with an explicit scheme, the state follows the recursion $u_{\ell+1}=\Phi_\ell(u_\ell;x_V)$, for example with $\Phi_\ell(u;x_V)=u+\Delta t\,V(u,t_\ell;x_V)$ for the explicit Euler scheme. 
The map from the parameter to the state is then a composition of the steps $\Phi_\ell$, and its Jacobian is a product of the Jacobians of the individual steps. 
Evaluating this product from right to left gives the discrete tangent linear model, which is the analogue of~\eqref{eq:ode_tangent}. 
Evaluating it from left to right gives the discrete adjoint model, which is the analogue of~\eqref{eq:ode_adjoint}. 
These correspond to the forward and reverse modes of automatic differentiation, respectively. Differentiating the discrete recursion, rather than discretizing the continuous adjoint model~\eqref{eq:ode_adjoint}, gives the exact gradient of the computed quantity. The same compositional structure arises in deep neural networks, where the reverse mode is known as backpropagation.

\subsection{Discussion}

The model problems in this section share essential features with many large-scale applications, where the uncertain inputs are random fields or random vectors and each model evaluation requires solving differential or integral equations.
Accordingly, the assumptions and adjoint derivative computations developed above carry over to a wide range of problems.
The linear problem serves as a prototype for estimating sources and sinks of atmospheric trace gases from in situ and satellite observations~\citep{peters2007atmospheric,bousserez2018optimal,lamminpaa2019accelerated}; when nonlinear reaction terms are added to the advection--diffusion equation, the same structure also models patient-specific tumor growth and treatment response~\citep{kapteyn2026tumortwin}.
The Darcy flow problem is representative of a broad class of elliptic and parabolic PDE problems, including electrical impedance and optical diffusion tomography~\citep{cheney1999electrical,borcea2002electrical,arridge2009optical}, subsurface reservoir modeling~\citep{christie2006uncertainty,oliver2008inverse,cui2011bayesian}, ice-sheet modeling to project sea-level rise~\citep{gilletchaulet2012greenland,petra2014computational,isaac2015scalable,recinos2023framework}, and uncertainty quantification for multiscale composite materials~\citep{clement2013uncertainty,grigo2019bayesian,wang2023stochastic,pyrialakos2025efficient,tyagi2026multiscale}.
Similarly, predictive models of combustion chemistry~\citep{wang2015combustion,vohra2019active} and discretized global ocean circulation models~\citep{forget2015ecco,kalmikov2014hessian,loose2021leveraging} take the form of the dynamical systems considered here, often at a much larger scale.

The analysis and methods developed in this article also extend beyond these classes to more challenging hyperbolic-dominated problems.
Examples include imaging the Earth's interior from seismic data~\citep{martin2012stochastic,bui2013computational}, forecasting tsunami waves in real time from seafloor pressure measurements~\citep{henneking2026goal}, and quantifying uncertainty in hypersonic reentry vehicles~\citep{west2014multistep,cortesi2020forward} as well as wings and turbomachinery~\citep{lukaczyk2014active,seshadri2020supporting}.
Across many of the applications cited above, the efficacy of derivative-based dimension-reduction techniques has already been demonstrated in practice. We anticipate that the systematic development of these techniques will play an important role in accelerating uncertainty quantification across a broader range of challenging applications.

Although the analysis in this article is presented in a finite-dimensional setting, we aim to keep the error certificates and associated computational techniques robust with respect to dimension. In particular, when the parameters are discretizations of random fields, the certificates are controlled by bounds independent of the discretization dimension, and the efficiency estimates of the resulting algorithms do not depend explicitly on the dimension.

The inverse problem setting presented in this section does not include hierarchical models, in which the prior is itself parameterized by hyperparameters such as the variance or correlation length of a Gaussian process prior. Dimensionality is a central barrier in this setting as well. For linear problems, the Gibbs sampler that alternates between the parameters and hyperparameters~\citep{bardsley2012mcmc} slows down as the discretization is refined~\citep{agapiou2014analysis}, and the parameterization of the hierarchy strongly affects sampling efficiency~\citep{papaspiliopoulos2007general}.
A common remedy is to marginalize over the high-dimensional parameters so that the sampling effort is concentrated on the hyperparameters~\citep{fox2016fast}. In high dimensions, this marginalization can be accelerated using low-rank approximations~\citep{brown2018low,saibaba2019efficient}, extended to nonlinear problems via optimization-based schemes~\citep{bardsley2021optimization}, or evaluated via Laplace approximations~\citep{rue2009approximate}. We expect the analysis and dimension-reduction techniques developed in this article to be valuable in the hierarchical setting as well.

\newpage
% !TEX root = main.tex
% \todo[inline]{Make sure that, in the intro, the notion of "forward UQ" (and inverse UQ) is defined \\ Also, the ``PDE-based'' examples should/can go in the introduction as well?}

\section{Active subspace for forward uncertainty quantification}\label{sec:forward}

%\red{
%[USE ``approximation error'' for $e$, and ``reconstruction error'' for $\mathcal{R}$. Put the corresponding changes in \red{...}. TC: I did it, please check if they are right. I left those for the PCA to reconstruction error ]
%}

We frame dimension reduction for forward uncertainty quantification as a function approximation problem.
Given a high-dimensional function $f:\mathcal{X}\rightarrow\R $ with $\mathcal{X}\subseteq\R^d, d\gg1$, we aim to find a \emph{feature map} $\varphi:\mathcal{X}\rightarrow \R^m$ which reduces the number of input variables from $d$ to a \emph{latent dimension} $m\ll d$ such that $ h\circ \varphi(x) $ approximates $f$ well for some \emph{profile} (or \emph{link}) function $h:\R^m\rightarrow\R$.
This perspective on dimension reduction implicitly relies on a two-step strategy, where the latent dimension $m$ and the feature map $\varphi$ are identified in a first step and then, in a second step, the link function $h$ is determined by approximating $f(x)$ as a function of the variable $\theta=\varphi(x)\in\R^m$.

\begin{figure}
    \centering
    % First subfigure
    \begin{subfigure}{0.3\textwidth}
        \centering
        \includegraphics[width=\textwidth]{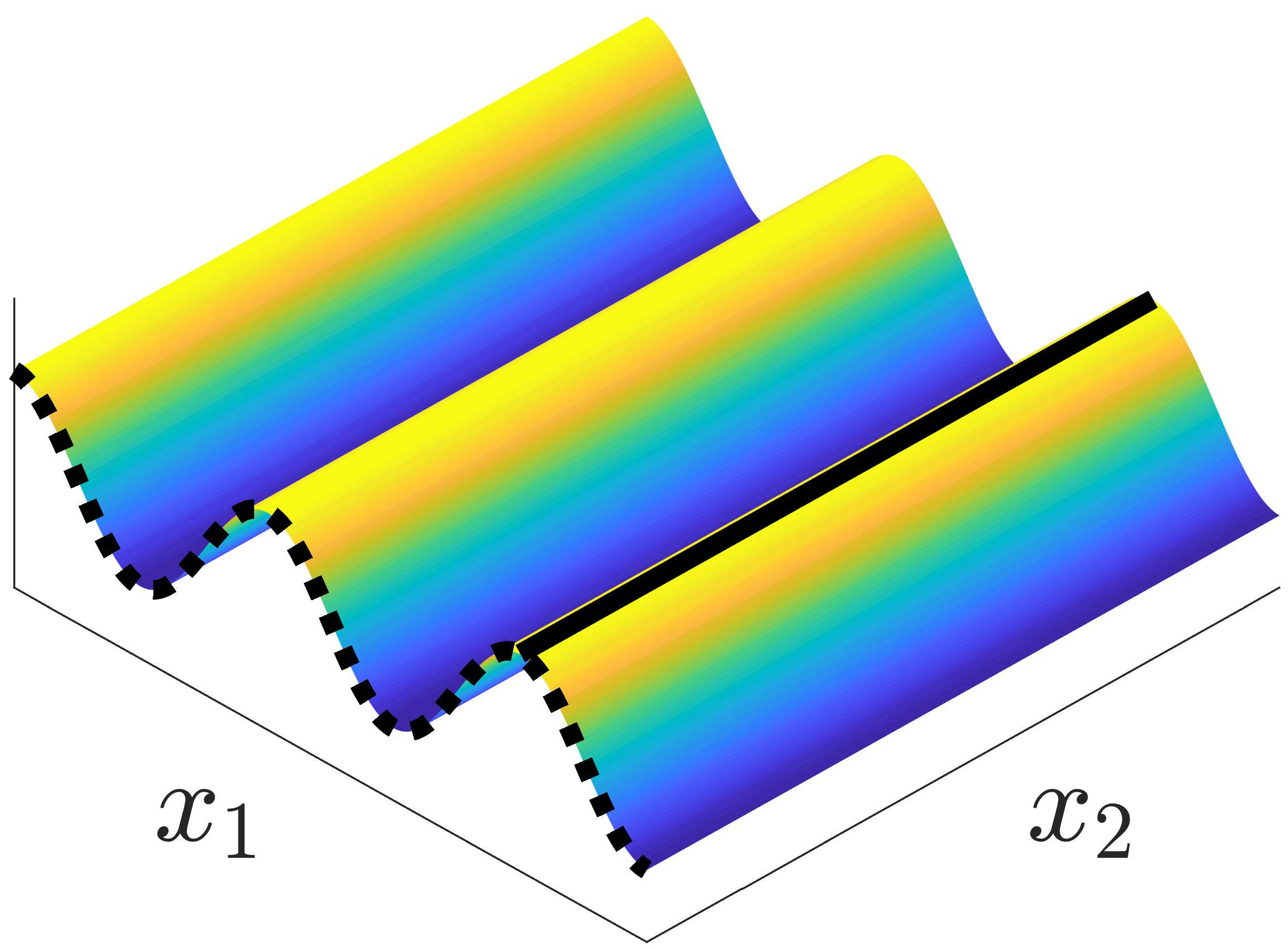}
        \caption{\centering  Coordinate selection  $\varphi(x)=x_\tau$ }
        \label{fig:intro_regression_a}
    \end{subfigure}
    \hfill
    % Second subfigure
    \begin{subfigure}{0.3\textwidth}
        \centering
        \includegraphics[width=\textwidth]{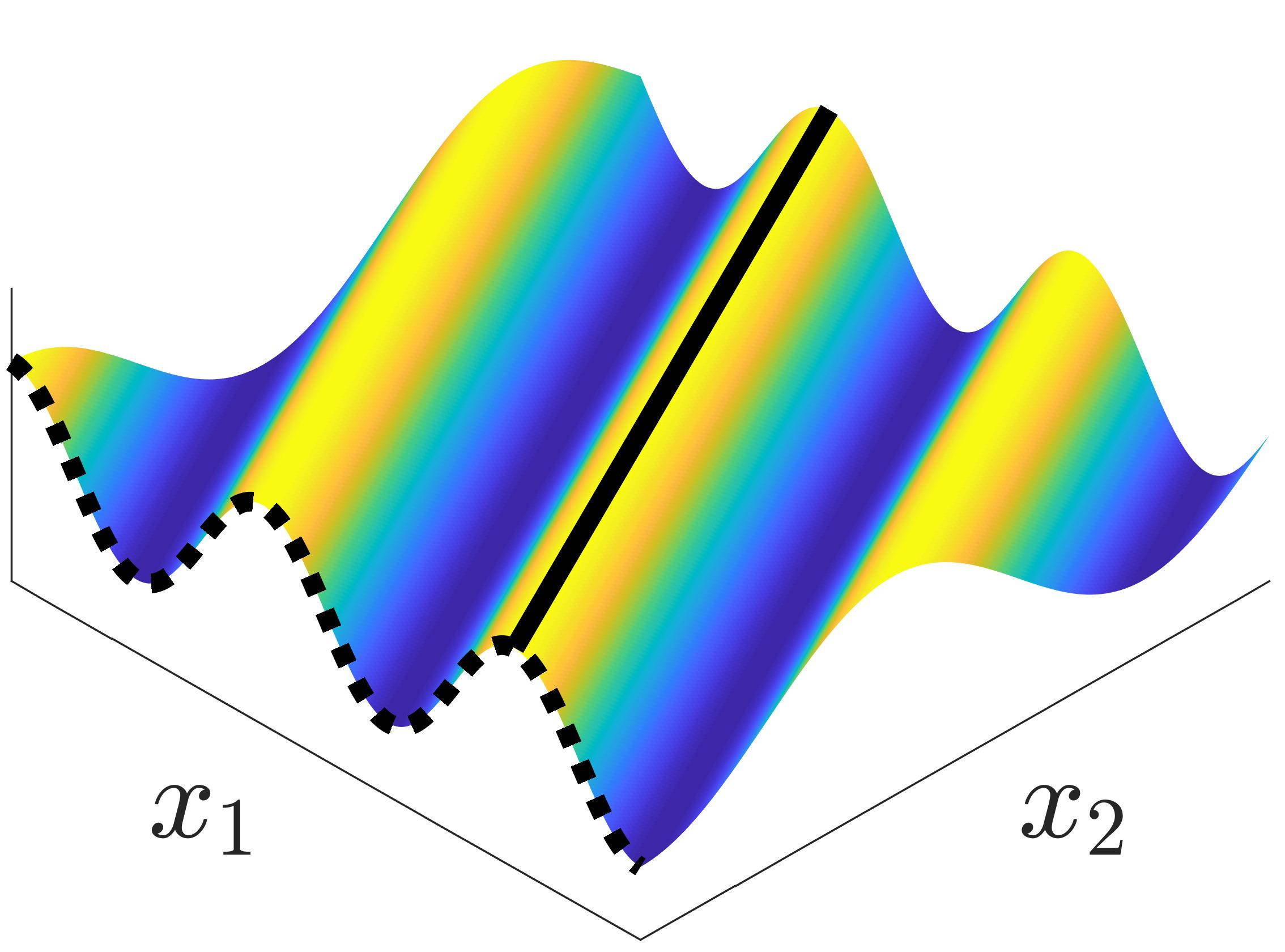}
        \caption{\centering  Linear feature  $\varphi(x)=\matV_m^\top x$}
        \label{fig:intro_regression_b}
    \end{subfigure}
    \hfill
    % Third subfigure
    \begin{subfigure}{0.3\textwidth}
        \centering
        \includegraphics[width=\textwidth]{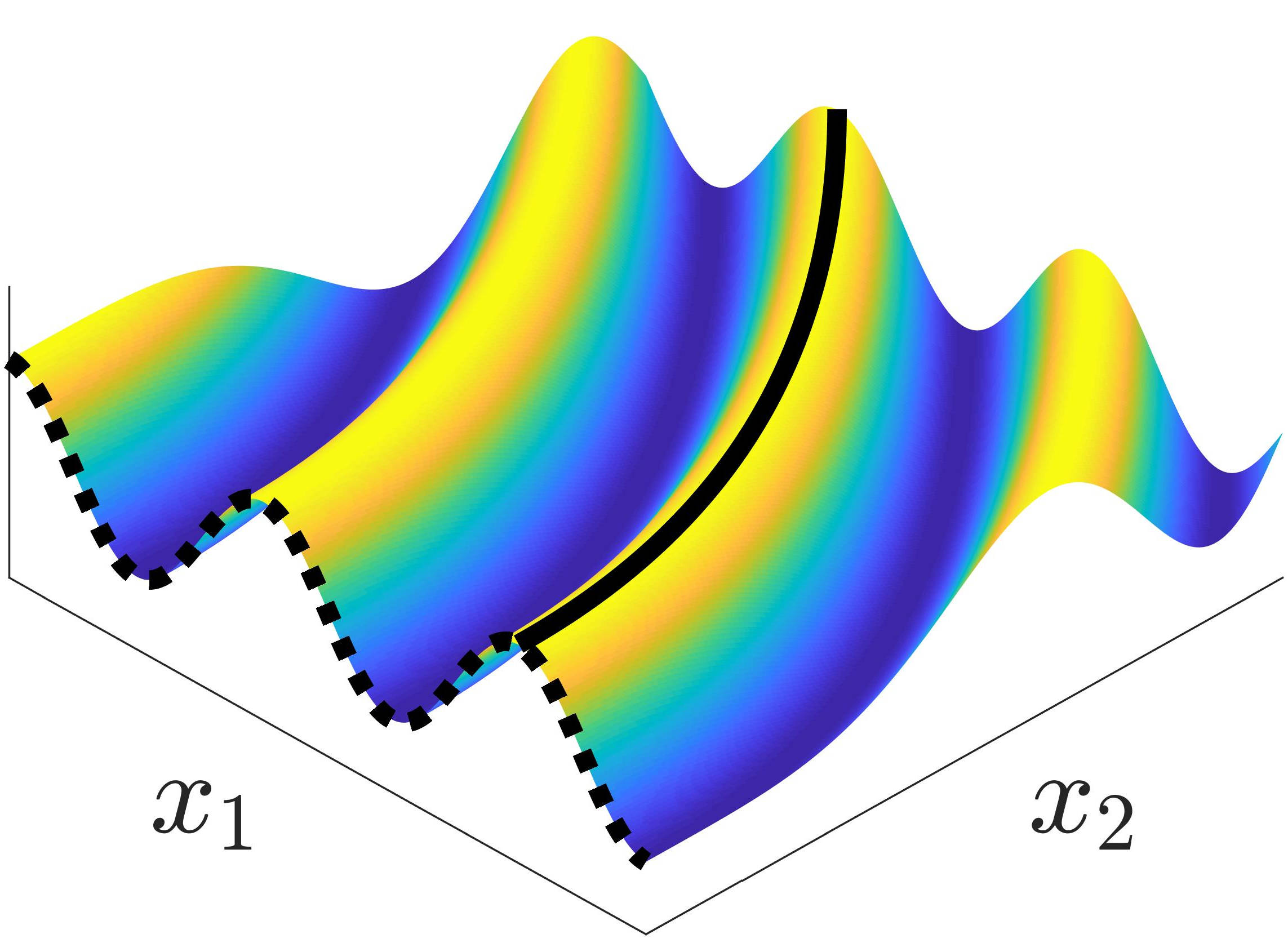}
        \caption{\centering  Nonlinear feature  $\varphi=\matV_m^\top\Psi(x)$}
        \label{fig:intro_regression_c}
    \end{subfigure}

    \caption{Classification of feature maps. The plots represent the function $x\mapsto h\circ \varphi(x)$ with  $h(z)=\sin(z)$ and with (a) a coordinate selection feature map $\varphi(x)=x_\tau$ for some $\tau\subseteq\{1,\hdots,d\}$ with $\#\tau=m$, (b) a linear feature map $\varphi(x)=\matV_m^\top x$ with some $\matV_m\in\R^{d\times m}$ or (c) a nonlinear feature $\varphi(x)=\matV_m^\top \Psi(x)$, with $\matV_m\in\R^{K\times m}$ and some nonlinear function $\Psi:\R^d\rightarrow\R^K$ and $m \leq K$.}
    \label{fig:intro_regression}
\end{figure}

We formulate this as an approximation problem in $L^2$: given a probability measure $\mu$ such that $\supp(\mu)=\mathcal{X}$ and a tolerance $\varepsilon>0$, we aim to identify $\varphi$ such that
\begin{equation}\label{eq:intro_L2tolerance}
 \E\left[ \left( f(X) - h\circ\varphi(X) \right)^2\right] \leq \varepsilon ,\quad X\sim\mu ,
\end{equation}
for some $h$.
As stated, this problem admits the trivial solution $\{ \varphi(x)=f(x), m=1 , h(\theta)=\theta \}$ which yields $f = h\circ\varphi$.
In order to have a well-posed formulation of the dimension reduction task, one has to restrict the class of feature maps to a set of computationally tractable functions.
We consider
\begin{equation}\label{eq:VarphiInVm}
 \varphi \in \mathcal{V}_m \subset\{\text{functions from $\mathcal{X}\subseteq\R^d$ to $\R^m$}\},
%  \begin{split}
% \varphi $\in \mathcal{V}_m \subset\{\text{functions from $\mathcal{X}\subset\R^d$ to $\R^m$}\},
% \\
% f &\in \{\text{functions from $\R^m$ to $\R$}\} ,
%  \end{split}
\end{equation}
where $\mathcal{V}_m$ is a prescribed set of feature maps, such as those illustrated in Figure \ref{fig:intro_regression}.
In contrast, we impose no restriction on the profile function $h$, as the underlying idea is that $h$ will be constructed in a second step after $m$ and $\varphi$ have been determined.
In other words, the identification of $m$ and $\varphi$ is performed independently of the structure of $h$: although this choice can be questioned, it constitutes a working assumption throughout this section.
Regarding \eqref{eq:intro_L2tolerance}, the largest function space one can take for $h$ is $L^2_{\varphi_\sharp\mu}$, where $\varphi_\sharp\mu$ denotes the pushforward of $\mu$ under $\varphi$, that is, the law of $\varphi(X)$. This leads us to define the \emph{approximation error}
\begin{equation}\label{eq:residual_intro}
 e(\varphi,f) := \inf_{h\in L^2_{\varphi_\sharp\mu}} \E[ ( f(X) - h\circ\varphi( X) )^2] = \E[ \Var( f(X)\mid \varphi(X) )],
\end{equation}
where the second equality follows from the fact that the infimum is achieved by the conditional expectation $h(\theta) = \E[f(X)\mid \varphi(X)=\theta]$.
Finally, the problem of finding the optimal latent dimension $m$ and feature map $\varphi$ can be formulated as
\begin{equation}\label{eq:DRproblem_formal_description}
 \min\left\{ m \leq d \text{ such that } \exists \varphi \in \mathcal{V}_m : e(\varphi,f)\leq \varepsilon \right\} .
\end{equation}
The difficulty in solving \eqref{eq:DRproblem_formal_description} is that it requires being able to (a) evaluate $e(\varphi,f)$ via the computation of the conditional expectation, (b) optimize $\varphi\mapsto e(\varphi,f)$ over $\varphi\in\mathcal{V}_m$ and (c) increase $m \leftarrow m+1$ until the condition $e(\varphi,f)\leq\varepsilon$ is met.

To avoid this naive and costly approach, we instead consider a strategy that bounds $e(\varphi,f)$ by a surrogate $\mathcal{R}(\varphi,f)$ which is computationally more favorable to evaluate and to minimize over $\varphi \in \mathcal{V}_m$. We focus on gradient-based methods, which leverage the partial derivatives of $f$. To motivate these approaches, let us first note that if $f$ can be written exactly as a composition $f = h \circ \varphi$, then the chain rule gives
\begin{gather}
  f(x) = h\circ\varphi(x) \nonumber\\
  \Downarrow \nonumber\\
 \nabla f(x) = \linear_{\!\varphi}(x)^\top \, \nabla h ( \varphi(x) )\\
 \Downarrow \nonumber\\
 \nabla f(x) \in \range(\linear_{\!\varphi}(x)^\top)\nonumber .
\end{gather}
The last characterization involves only $\varphi$ and no longer depends on $h$.
This observation naturally suggests defining the gradient \emph{reconstruction error} $\mathcal{R}(\varphi,f)$ informally as
$$
 \mathcal{R}(\varphi,f) = \text{``some distance of $\nabla f$ to $\range(\linear_{\smash{\!\varphi}}^\top)$''} .
$$
Therefore, minimizing $\mathcal{R}(\varphi,f)$ over $\varphi\in\mathcal{V}_m$ will somehow align, at every point, the Jacobian of $\varphi$ with the gradient of $f$.
The challenge is then to show that such a functional $\mathcal{R}$ exists and provides a bound $e(\varphi,f) \leq \mathcal{R}(\varphi,f)$ holding uniformly over $\varphi \in \mathcal{V}_m$.
Next, we classify the commonly used sets of features $\mathcal{V}_m$.

%\begin{itemize}
%\item

\textbullet\;\;\emph{Coordinate selection} is the simplest and the most interpretable way to build the feature map. The goal is to identify a set of indices $\tau\subseteq\{1,\hdots,d\}$ with $\#\tau=m$ such that $\varphi(x)=x_\tau=(x_i)_{i\in\tau}$ extracts the most relevant components of $x$ to explain $f(x)$, see Figure \ref{fig:intro_regression_a}. Selecting the coordinates that best explain the model output (in some meaningful statistical sense) is at the heart of global sensitivity analysis (GSA) \cite{da2021basics,saltelli2008global}.
Since the introduction of the Morris method \cite{morris1991factorial}, which relies on finite differences, derivative-based global sensitivity measures (DGSM) have frequently been employed for efficient screening of the components \cite{lamboni2013derivative,luthen2023global,heredia2024one,kucherenko2010new}.

\textbullet\;\;\emph{Linear feature maps} take the form $\varphi(x) = \matV_m^\top x$ for some matrix $\matV_m \in \R^{d \times m}$ to be determined, see Figure \ref{fig:intro_regression_b}. The resulting approximation class $\{x \mapsto h(\matV_m^\top x) : \matV_m \in \R^{d \times m}, h: \R^m \to \R \}$, called the class of \emph{ridge functions} \cite{pinkus2015ridge}, has gained increasing attention in approximation theory \cite{cohen2012capturing, fornasier2012learning}, statistics \cite{cha1994partial,fukumizu2009kernel,adragni2009sufficient, li2018sufficient, li1991sliced, cook1991sliced}, and in machine learning \cite{bietti2023learning,bach2017breaking}, to cite just a few.
To the best of our knowledge, gradient-based methods for linear feature learning were first proposed in \citet{samarov1993exploring}. Based on similar concepts, the active subspace (AS) method \cite{constantine2014active,constantine2015active,zahm2020gradient} proposes to build $\matV_m=[v_1,\hdots,v_m]$ as the matrix containing the eigenvectors $v_i$ associated with the $m$ largest eigenvalues of the following matrix
\begin{equation}\label{eq:intro_H}
 \matH(f) = \E\left[\nabla f(X)\nabla f(X)^\top \right] , \quad X\sim\mu .
\end{equation}
The rationale is that the dominant eigenvectors of $\matH(f)$ correspond to the directions in which the gradient of $f$ is largest; therefore, they span the subspace where $f$ exhibits the most variation.
When gradients of $f$ are not directly available, a common approach consists in taking gradients of a precomputed surrogate for $f$, see \emph{e.g.} \cite{fukumizu2014gradient,hristache2001structure,hristache2001direct,wycoff2021sequential}.
Recent works in machine learning have rediscovered the usefulness of the above matrix $\matH(f)$ for analyzing neural networks, referring now to it as the Average Gradient Outer Product (AGOP) \cite{yuan2023efficient,beaglehole2024average,zhu2023catapults,beaglehole2024feature}.

\textbullet\;\;\emph{Nonlinear feature maps} generally take the form of $\varphi(x) = \matV_m^\top \Psi(x)$ where $\Psi:\R^d\rightarrow\R^K$ is a nonlinear function and $\matV_m\in\R^{K\times m}$ a matrix, see Figure \ref{fig:intro_regression_c}. Most of the time, the construction of such a feature map is done by applying linear dimension reduction techniques for constructing $\matV_m$ (whether gradient-based or not) after embedding the original problem into a higher-dimensional space $K\gg d$ with an \emph{ad hoc} mapping $\Psi$. Kernel-based methods implicitly define $\Psi(x)=[\Psi_1(x),\Psi_2(x),\hdots]$ by first choosing a kernel $\kappa(\cdot,\cdot)$ and then identifying $\Psi$ through the decomposition $\kappa(x, y) = \sum_{i=1}^\infty \lambda_i\Psi_i(x) \Psi_i(y)$, as given by Mercer's theorem.
Kernel supervised principal component analysis (PCA)~\cite{barshan2011supervised}, kernel partial least squares (PLS)~\cite{rosipal2001kernel,wold1989nonlinear} (or related work~\cite{lataniotis2020extending}), and kernel-based AS~\cite{romor2022kernel} are a few notable instances of kernel-based nonlinear extensions. Non-kernel-based nonlinear extensions have also been explored, for instance using polynomial bases \cite{papaioannou2019pls,bigoni2022nonlinear,nouy2026surrogate} or neural networks \cite{zhang2019learning,teng2023level} for constructing nonlinear features $\varphi$.

%\end{itemize}

\subsection{Coordinate selection: from local derivatives to global sensitivities}\label{sec:coordinateSeclection}

Coordinate selection corresponds to the following set of features
\begin{equation}
 \mathcal{V}_m =  \{ \varphi: x \mapsto x_\tau, \tau\subseteq\{1,\hdots,d\},\#\tau = m \} .
\end{equation}
The partial derivative  $\partial_i f$ of a scalar-valued continuously differentiable function $f\in\mathcal{C}^1(\mathcal{X};\R)$ provides a notion of local sensitivity of $f$ via the first-order Taylor expansion around a point $x$: $f(x+\varepsilon e_i) = f(x) + \varepsilon \partial_i f(x) +\mathcal{O}(\varepsilon^2)$. The larger $|\partial_i f(x)|$ is, the more sensitive $f$ is with respect to its $i$-th input variable locally around $x$. The fundamental theorem of calculus links the local derivative $\partial_i f$ to the global variations of $f$ via
\begin{equation}\label{eq:theorem_calculus_Sensitivity}
 f(x+ \delta e_i) = f(x) + \int_{t=0}^\delta \partial_i f(x+t e_i) \d t,
\end{equation}
for any $x\in\mathcal{X}$ and $\delta\in\R$ such that the segment $[x,x+\delta e_i]$ is included in $\mathcal{X}$. In particular, when $\mathcal{X}$ is convex, Equation \eqref{eq:theorem_calculus_Sensitivity} tells us that if the partial derivative $\partial_i f$ vanishes, then $f$ becomes essentially a function of $d-1$ variables, that is:
$$
 \partial_i f(x) = 0
 \quad \overset{\eqref{eq:theorem_calculus_Sensitivity}}{\Leftrightarrow} \quad
 f(x) = h(x_{-\{i\}}) ,
$$
where $x_{-\{i\}} = (x_j)_{j\neq i}$ and $h(x_{-\{i\}}) :=f(x_1,\hdots,x_{i-1},x_i^0,x_{i+1},\hdots,x_d)$ for any $x^0\in\mathcal{X}$. The natural question is whether this local-to-global principle survives when the exact condition $\partial_i f(x)=0$ is relaxed to some quantitative assumption $\partial_i f(x)\approx 0$. The Poincaré inequality, which bounds the variance of a function by the norm of its gradients, allows us to address this question.

\begin{definition}[Poincar\'e inequality]\label{def:PI}
For a probability measure $\mu$ with $\supp(\mu)=\mathcal{X}\subseteq\R^d$, we denote by $\Cp(\mu)\geq0$ the smallest constant such that the Poincaré inequality
\begin{equation}\label{eq:PI_general}
\Var(f(X))\leq \Cp(\mu) \E[\| \nabla f(X) \|_2^2] ,
\end{equation}
holds for every function $f:\mathcal{X}\to\R$ such that $f(X)$ and $\nabla f(X)$ are square-integrable, where $X\sim\mu$.
\end{definition}

A more in-depth discussion of the Poincaré constant is given in Section~\ref{sec:PoincareConstants} and Section~\ref{sec:func_ineq}.
The following preliminary result shows that the mean squared error between $f$ and a function $h$ of $m\leq d$ variables can be controlled by the $L^2_\mu$-norms of the partial derivatives of $f$.

\begin{proposition}\label{prop:Poincare_Bound_basic}
% Assume $\mu = \mu_1\otimes\cdots\otimes\mu_d$ is a product measure on $\mathcal{X}=\mathcal{X}_1\times\cdots\times\mathcal{X}_d$. Then, for any smooth enough function $f:\mathcal{X}\to\R$ and any subset $\tau\subseteq\{1,\hdots,d\}$ with $\#\tau=m$, we have
Assume $\mu = \mu_1\otimes\cdots\otimes\mu_d$ is a product measure on $\mathcal{X}=\mathcal{X}_1\times\cdots\times\mathcal{X}_d$. Let $X\sim\mu$ and $f:\mathcal{X}\to\R$ be such that $f(X)$ and $\nabla f(X)$ are square-integrable. Then, for every subset $\tau\subseteq\{1,\hdots,d\}$ with $\#\tau=m$, we have
\begin{equation}\label{eq:Poincare_Bound_basic}
 \inf_{\substack{ h:\R^{m}\to\R,  \\ \text{measurable}}} \E\left[ ( f(X) - h( X_{\tau}) )^2\right]
 \leq
 \sum_{i\notin\tau} \Cp(\mu_{i}) \E\left[  \partial_i f(X) ^2\right] .
\end{equation}
\end{proposition}
\begin{proof}
 First, we show that the independence assumption $\mu = \mu_1\otimes\cdots\otimes\mu_d$ allows us to refine the Poincaré inequality \eqref{eq:PI_general} to
 \begin{equation}\label{eq:PI_independence}
  \Var(u(X))\leq \sum_{i=1}^d \Cp(\mu_i) \E\left[ \partial_i u(X)^2\right] ,
 \end{equation}
 which yields the so-called \emph{tensorization property} $\Cp(\mu)=\max_{1\leq i \leq d}\Cp(\mu_i)$ of the Poincaré inequality; see Proposition~\ref{prop:tensorization} for a general version.  For simplicity, we prove \eqref{eq:PI_independence} for $d=2$; the case $d>2$ follows by induction. For $u(X)=u(X_1,X_2)$, the independence between $X_1$ and $X_2$ allows us to write $v(x_2):=\E[ u(X_1,X_2)\mid X_2=x_2] = \E[u(X_1,x_2)]$ so that $v'(x_2)=\E[ \partial_2 u(X_1,x_2)]$. Then, by the law of total variance, we have
 \begin{align*}
  \Var( u(X_1,X_2) )
  &= \E[  \Var( u(X_1,X_2)\mid X_2)   ]  + \Var( v(X_2)  )  \\
  (\text{Poincaré})\quad&\leq \E[ \Cp(\mu_{1})\E[ \partial_1 u(X_1,X_2)^2\mid X_2 ]  ]  + \Cp(\mu_2) \E[ v'(X_2) ^2 ]   \\
  &= \Cp(\mu_{1})  \E[ \partial_1 u(X_1,X_2)^2 ]  + \Cp(\mu_2) \E[  \E[ \partial_2 u(X_1,X_2)\mid X_2]^2 ]  \\
  (\text{Jensen})\quad&\leq \Cp(\mu_{1})  \E[ \partial_1 u(X_1,X_2)^2 ] + \Cp(\mu_2) \E[ \partial_2 u(X_1,X_2)^2 ] ,
 \end{align*}
 which is \eqref{eq:PI_independence}.
 To show \eqref{eq:Poincare_Bound_basic}, recall that the function $h$ realizing the infimum is the conditional expectation $h(x_{\tau})=\E[f(X)\mid X_{\tau}=x_{\tau}]$. Therefore, we have
 \begin{align*}
  \inf_{\substack{ h:\R^{m}\to\R,  \\ \text{measurable}}} \E\left[ ( f(X) - h( X_{\tau}) )^2\right]
  &\overset{\eqref{eq:residual_intro}}{=} \E[ \Var( f(X)\mid X_\tau )]  \\
  &\leq \E\left[ \sum_{i\notin \tau} \Cp(\mu_i) \E[ \partial_i f(X)^2\mid X_\tau] \right]  \\
  &= \sum_{i\notin \tau} \Cp(\mu_i)  \E[ \partial_i f(X)^2 ],
 \end{align*}
 where we used inequality \eqref{eq:PI_independence} to bound $\Var( f(X)\mid X_\tau=x_\tau )=\Var(u(X_{-\tau}))$ where $u(X_{-\tau})=f(x_\tau,X_{-\tau})$. This concludes the proof.
%TC: remoed this: $\Var( f(X)|X_\tau=x_\tau )=\Var(u(X_\tau))$ where $u(X_\tau)=f(X_\tau,x_{-\tau})$. This concludes the proof.
\end{proof}

Relation \eqref{eq:Poincare_Bound_basic} bounds the approximation error $e(\tau,f):=\min_h \E[(f(X)-h(X_\tau))^2]$ by a sum of positive terms over $i \notin \tau$, namely
$$
 e(\tau,f) \overset{\eqref{eq:Poincare_Bound_basic}}{\leq} \mathcal{R}(\tau,f) := \sum_{i\notin\tau} \Cp(\mu_{i}) \E[  \partial_i f(X) ^2].
$$
In contrast to minimizing $\tau\mapsto e(\tau,f)$ subject to $\#\tau=m$, which amounts to solving an expensive combinatorial optimization problem, minimizing $\tau\mapsto\mathcal{R}(\tau,f)$ admits a closed-form solution because $\mathcal{R}(\tau,f)$ can be written as a sum over $i\notin\tau$. Let $\sigma=(\sigma(1),\ldots,\sigma(d))$ denote a permutation that sorts $(\Cp(\mu_{i}) \E[\partial_{i} f(X)^2])_{1\leq i \leq d}$ in decreasing order. We have
$$
 \tau_m=\{\sigma(1),\hdots,\sigma(m)\}\in \argmin_{\substack{ \tau\subseteq\{1,\hdots,d\} \\ \#\tau=m}} \mathcal{R}(\tau,f).
$$
How does this solution $\tau_m$ compare to the minimizer $\tau_m^\star$ of $\tau\mapsto e(\tau,f)$, $\#\tau=m$? Without further assumptions on $f$, one cannot guarantee anything beyond $e(\tau_m^\star,f)\leq e(\tau_m,f)\leq \mathcal{R}(\tau_m,f)$. If $\mathcal{R}(\tau_m,f)$ decays rapidly with $m$, one can then ensure that $e(\tau_m,f)\leq \varepsilon$ for some $m\ll d$.

Numerically, evaluating the surrogate $\mathcal{R}(\tau,f)$ requires computing the Poincaré constants $\Cp(\mu_1),\hdots,\Cp(\mu_d)$ and the $L^2$-norms $\E[  \partial_1 f(X) ^2],\hdots,\E[  \partial_d f(X) ^2]$. While the latter are easily accessible via Monte Carlo estimators (see Section~\ref{sec:AS_approx}), computing the Poincaré constants is more challenging. This is the purpose of the next subsection.

\begin{remark}[Sobol' indices and DGSM]\label{rmk:Sobol_DGSM}
It is worth emphasizing the strong connection with GSA, which consists in defining and computing sensitivity indices that quantify the impact of every input variable (or block of input variables) on the output of a model $f$. The total and the closed Sobol' indices are among the most widely used, defined respectively as
$$
T(\tau) := \frac{\E[\Var(f(X)\mid X_{-\tau})]}{\Var(f(X))}
\quad \text{and} \quad
S(\tau) := \frac{\Var(\E[f(X)\mid X_{\tau}])}{\Var(f(X))}.
$$
Intuitively, $T(\tau)\in[0,1]$ quantifies the fraction of the total variance caused by $X_\tau$, measured via the variance of $f(X)$ that remains after freezing $X_{-\tau}$, while $S(\tau)\in[0,1]$ quantifies the fraction of the variance of $f(X)$ that is explained by the variables in $X_\tau$ alone, measured as the variance of the conditional expectation $\E[f(X)\mid X_{\tau}]$. Small $T(\tau)$ means $X_\tau$ is irrelevant for explaining the output variance, while large $S(\tau)$ means $X_\tau$ is an explanatory variable.
Assuming $\mu=\mu_1\otimes\cdots\otimes\mu_d$ is a product measure, a direct application of \eqref{eq:Poincare_Bound_basic} yields the following bounds:
% and \eqref{eq:residual_intro}
% Since $\inf_{f} \E[ ( f(X) - f( X_{\tau}) )^2] = \E[ \Var( f(X)|X_\tau )] $
\begin{equation*}\label{eq:Sobol_bounds}
 T(\tau) \leq \sum_{i\in\tau} \frac{\Cp(\mu_i)\E[\partial_i f(X)^2]}{\Var(f(X))}
 \quad \text{and} \quad
 S(\tau) \geq 1- \sum_{i\notin\tau} \frac{\Cp(\mu_i)\E[\partial_i f(X)^2]}{\Var(f(X))} ,
\end{equation*}
for any $\tau \subseteq \{1,\dots,d\}$.
Since \citet{sobol2009}, it has been well established in the GSA literature that DGSM, defined as $\nu_i = \E[\partial_i f(X)^2]$, provides upper bounds on the total Sobol' indices. While the literature has predominantly focused on total Sobol' indices associated with singleton sets, \emph{i.e.}, $T(\tau)$ with $\#\tau=1$, the above bounds apply more generally to closed indices and to $\#\tau>1$.

\end{remark}

\subsection{Estimating, computing, and improving Poincaré constants}\label{sec:PoincareConstants}

Estimating the Poincaré constant is a longstanding problem due to its importance in many areas of mathematics. Here, we review a few established results that will be useful for our study of dimension reduction.
Table \ref{tab:PoincareConstants} summarizes several well-known estimates of Poincaré constants. For certain densities, the Poincaré constant is known exactly, but in general, one only has access to a bound on it. For dimension reduction purposes, precise estimates are often needed.

\subsubsection{Estimating and computing Poincaré constants}\label{sec:PoincareConstants_estimating}

%\todo{changes: Curvature is $\alpha$ in the above but $\rho$ in Section 6. $\alpha$ is also the order of the $\alpha$-divergence in Section 4. \\ The Muckenhoupt entry in the table reads "$A/2\le\Cp\le4A$", while Section 6 uses $B^{\mathrm P}$.\\unit ball result is not right, contridict the hypercube case}

\begin{table}[]
\centering \footnotesize
\begin{tabular}{ll}
\toprule
 Probability measure & Poincaré constant  \\\midrule
 Standard Gaussian $\mu=\mathcal{N}(0,\matI_d)$ &   $\Cp(\mu) = 1$   \\
 General Gaussian $\mu=\mathcal{N}(\vecm,\covmat)$ &   $\Cp(\mu) = \lambda_{\max}(\covmat)$   \\
 Product Laplace $\d\mu(x)\propto\exp(-(|x_1|+\hdots+|x_d|)/\ell)\d x$ &   $\Cp(\mu) = 4\ell^2$   \\
 Uniform on a hypercube $\mu=\mathcal{U}([0,\delta]^d)$ &   $\Cp(\mu) = \delta^2/\pi^2$   \\
% Uniform on the unit ball $\mu=\mathcal{U}( \{x\in\R^d,\|x\|_2\leq 1\})$ &   $\Cp(\mu) = 1/(d\pi^2)$   \\
 Product measure $\mu=\mu_1\otimes\cdots\otimes\mu_d$ & $\Cp(\mu) = \max_i\{\Cp(\mu_i)\}$\\
 Measure $\mu$ with disjoint support & $\Cp(\mu) = \infty$ \\ \midrule
 Any measure $\mu$ with finite second moments & $\Cp(\mu) \geq  \lambda_{\max}(\Cov(\mu))$\\
 Uniform on a compact convex domain $\mathcal{X}\subset\R^d$, $\mu=\mathcal{U}(\mathcal{X})$ &   $\Cp(\mu) \leq \text{diam}(\mathcal{X})^2/\pi^2$   \\
 Bakry--Émery theorem: $\mu$ with $\gamma$-strongly log-concave density & $\Cp(\mu) \leq 1/\gamma$\\
 Holley--Stroock lemma: $\mu,\nu$ such that $h_-\leq \frac{\d\nu}{\d\mu}(x)\leq h_+$  & $\Cp(\nu) \leq \frac{h_+}{h_-} \Cp(\mu)$\\
 Muckenhoupt criterion in dimension $d=1$: $\mu$ with density $\rho$ & $\frac12 B^{\mathrm P}\leq \Cp(\mu)\leq 4B^{\mathrm P}$ \\
%  $A=\max\{A_+,A_-\}$, $A_+=\sup_{x\geq m}(\int_{-\infty}^x \rho(t)\d t)(\int_{-\infty}^x \tfrac{1}{\rho(t)}\d t)$& \\
& for some $B^{\mathrm P}$ depending on $\rho$\\
\bottomrule
\end{tabular}
\caption{A few well-known results on Poincaré constants. See Section~\ref{sec:func_ineq} for more details.}
\label{tab:PoincareConstants}
\end{table}

Numerical computation of the Poincaré constant is also possible via the variational characterization (which is equivalent to Definition \ref{def:PI}) given by the infimum of a Rayleigh quotient:

\begin{equation}\label{eq:SpectralGap}
 \frac{1}{\Cp(\mu)} = \inf_{\substack{ f\in H^1_\mu  \\ \text{s.t. }\int f\d\mu=0}} \frac{\E[\|\nabla f(X)\|_2^2]}{\E[f(X)^2]} .
\end{equation}
Here, $H^1_\mu = \{f\in L^2_\mu \text{ such that } \E_\mu[\|\nabla f\|_2^2]<\infty \}$ denotes the largest function space such that the Poincaré inequality \eqref{eq:PI_general} makes sense.
The quantity in \eqref{eq:SpectralGap} can be interpreted as the first nontrivial eigenvalue of the \emph{diffusion operator} $\diffusion:L^2_\mu\rightarrow L^2_\mu$ defined by $\int (-\diffusion u) v \d\mu := \int \nabla u^\top \nabla v\d\mu $ for all $u,v\in L^2_\mu$. See Section~\ref{sec:diffusion} for more details. Estimating the eigenvalues of such diffusion operators is a classical problem in functional analysis \cite{allaire2007numerical}, the standard setting being when $\mu$ is the uniform measure on a compact domain in $\R^d$. One natural approach is to replace $H^1_\mu$ in \eqref{eq:SpectralGap} with a finite-dimensional space, such as a finite element space \cite{sebestova2014two,roustant2017poincare} or a reproducing kernel Hilbert space \cite{pillaud2020statistical}, to cite just a few.

\subsubsection{Improving Poincaré constants via Riemannian metrics}\label{sec:PoincareConstants_improving}
% \paragraph{Weighted Poincaré inequalities.}

We propose a change of perspective on the Poincaré constant: rather than trying to compute or estimate $\Cp(\mu)$, we may instead ask whether the bound \eqref{eq:Poincare_Bound_basic} can be modified or improved.
Indeed, the key ingredient in the proof of Proposition \ref{prop:Poincare_Bound_basic} is to control the variance $\Var(f(X))$ by \emph{some $L^2$-norm} of the gradient of $f$. There is, however, no reason for the norm of the gradient to be measured using the Euclidean norm $\|\cdot\|_2$.
For instance, the celebrated Brascamp--Lieb inequality \cite{brascamp1976extensions} states that for any strictly log-concave probability measure $\d\mu\propto \exp(-V(x))\d x$ with $\nabla^2V(x)\succ0$ and $\mathcal{X}=\supp(\mu)$ convex, it holds that
\begin{equation}\label{eq:BL_Section21}
 \Var(f(X))\leq \E\left[\nabla f(X)^\top \left(\nabla^2 V(X)\right)^{-1}\nabla f(X)\right] ,
\end{equation}
for any smooth enough function $f:\mathcal{X}\rightarrow \R$, where $X\sim\mu$; see Theorem~\ref{thm:BL} for a proof.
Here, the field $x\mapsto(\nabla^2 V(x))^{-1}$ of symmetric positive definite (SPD) matrices can be interpreted as a Riemannian metric on $\R^d$, or a weight, which determines how the norm of the gradient of $f$ is measured. The following proposition introduces an alternative choice of metric that does not require $\mu$ to be log-concave. Despite its remarkable simplicity, the resulting weighted Poincaré inequality appears to be new and, to the best of our knowledge, has not been previously reported in the literature.

\begin{proposition}[A weighted Poincaré inequality]\label{prop:W_linear}
 Let $\mu$ be any probability density on $\R^d$ with finite second moments such that $\mathcal{X}=\supp(\mu)$ is convex.
 Let $X\sim\mu$, $Y\sim\mu$ and $T\sim \mathcal{U}([0,1])$ be three independent random variables. We define
 \begin{align}
  \Xi &= (1-T)X + T Y \label{eq:Xi_linear}\\
  \matW_\mu(x) &= \frac{\rho(x)}{2\mu(x)}\E\left[ (Y-X)(Y-X)^\top \big| \Xi=x \right] ,  \label{eq:W_linear}
 \end{align}
 where $\rho$ denotes the probability density of $\Xi$.
 Let $f:\mathcal{X}\to\R$ be continuously differentiable, with $f(X)$ and $\matW_\mu(X)^{1/2}\nabla f(X)$ square-integrable. Then
 \begin{equation}\label{eq:Poincare_W}
  \Var( f(X) )
  \leq
  \E\left[ \nabla f(X)^\top  \matW_\mu(X)  \nabla f(X)\right] ,
 \end{equation}
 with equality for any affine function $f$.
\end{proposition}

\begin{proof}
 For any $x,y\in \mathcal{X}$, the fundamental theorem of calculus applied to $t\mapsto f( (1-t)x+ty )$ gives
\begin{equation*}\label{eq:theorem_calculus}
  f(y) -f(x) = \int_{t=0}^1 \frac{\d }{\d t} \big\{ f( (1-t)x+ty ) \big\} \d t  =   \int_{t=0}^1  (y-x)^\top \nabla f( (1-t)x+ty )\d t .
\end{equation*}
Then, using Jensen's inequality, we can write
\begin{align*}
 \Var(f(X))
 &= \frac{1}{2}\E\left[\left(f(Y)-f(X) \right)^2\right] \\
 &= \frac{1}{2}\E\left[\left( \int_{t=0}^1 (Y-X)^\top \nabla f( (1-t)X+tY ) \d t \right)^2\right] \\
 &\leq \frac{1}{2}\E\left[ \int_{t=0}^1 \left( (Y-X)^\top \nabla f( (1-t)X+tY ) \right)^2\d t \right] \\
 &= \frac{1}{2}\E\left[  \left( (Y-X)^\top \nabla f(\Xi) \right)^2 \right] \\
 &= \frac{1}{2}\E\left[ \nabla f(\Xi)^\top \E\left[ (Y-X)(Y-X)^\top \big| \Xi \right]  \nabla f(\Xi)\right],
\end{align*}
where, in the last step, we used the tower property of conditional expectations.
Since $\supp(\mu)$ is convex, $X$ and $\Xi$ have the same support. Therefore, applying an importance-weighting change of measure to the above expectation yields \eqref{eq:Poincare_W}.
Finally, we note that for any affine function $f$, the gradient $\nabla f$ is constant so that the Jensen inequality above becomes an equality, and we deduce $\Var(f(X)) = \E[ \nabla f(X)^\top \matW_\mu(X) \nabla f(X)]$. This concludes the proof.
\end{proof}

\begin{remark}[$\matW_\mu$ in \eqref{eq:W_linear} is an \emph{optimal} Riemannian metric]\label{rmk:Optimal_W_linear}
Can we define a notion of \emph{optimal metric}, parametrized by a matrix field $\matW:x\mapsto \matW(x)\succeq0$, for measuring the norm of the gradient in the Poincaré inequality? To address this natural question, let $\Cp(\mu,\matW)\geq0$ denote the smallest Poincaré constant such that
\begin{equation}\label{eq:PI_Riemannian}
  \Var(f(X)) \leq \Cp(\mu,\matW) \E\left[\nabla f(X)^\top \matW(X)\nabla f(X)\right],
\end{equation}
holds for any sufficiently regular $f:\mathcal{X}\rightarrow\R$, where $X\sim\mu$ and $\mathcal{X}=\supp(\mu)$. A naive idea is to define an optimal metric $\matW$ as one that minimizes the Poincaré constant $\Cp(\mu,\matW)$. This optimization problem is, however, ill-posed without a normalization constraint on $\matW$. Indeed, $\Cp(\mu,\alpha \matW) = \frac{1}{\alpha}\Cp(\mu,\matW)$ by definition, so that letting $\alpha\to\infty$ trivially drives the Poincaré constant to zero. The scaling of $\matW$ must therefore be fixed before optimizing the Poincaré constant. A natural normalization, proposed in \citet{cui2024optimal}, is to restrict the comparison to metrics $\matW$ having the \emph{same average trace} $\int \trace(\matW)\d\mu = (\text{constant})$.
Alternative normalizations have also been considered in \citet{lelievre2024optimizing}.
It turns out that $\matW_\mu$ defined in \eqref{eq:W_linear} is an optimal metric in the sense that
\begin{equation}\label{eq:Optimal_W_linear}
 1\overset{\eqref{eq:Poincare_W}}{=}
 \Cp(\mu,\matW_\mu)
 \leq \Cp(\mu,\matW) ,
\end{equation}
for any field $\matW$ of SPD matrices such that $\int \trace(\matW)\d\mu =  \int \trace(\matW_\mu)\d\mu$.
This result is a direct application of \citet[Theorem 3.1]{cui2024optimal}, but for completeness, let us give a short proof.
Since equality in \eqref{eq:Poincare_W} holds for affine functions, Proposition \ref{prop:W_linear} yields $\Cp(\mu,\matW_\mu)=1$ and $\int \matW_\mu\d\mu=\Cov(X)$. In particular, $\int \trace(\matW_\mu)\d\mu=\frac{1}{2}\trace\E[(Y-X)(Y-X)^\top]=\trace(\Cov(X))$. Now, for any $\matW$ satisfying the same normalization, namely $\int\trace(\matW)\d\mu=\trace(\Cov(X))$, applying \eqref{eq:PI_Riemannian} to $f(x)=e_i^\top x$ and summing over $i=1,\ldots,d$ yields $\trace(\Cov(X)) \leq \Cp(\mu,\matW)\int\trace(\matW)\d\mu =\Cp(\mu,\matW)\trace(\Cov(X))$. This shows $1\leq\Cp(\mu,\matW)$, which is \eqref{eq:Optimal_W_linear}.
% Therefore, $\Cp(\mu,\matW)\geq1=\Cp(\mu,\matW_\mu)$, which is \eqref{eq:Optimal_W_linear}.

\end{remark}

\begin{remark}[$\matW_\mu$ in \eqref{eq:W_linear} is a positive Stein kernel]\label{rmk:SteinKernel}
 Stein kernels are fundamental objects in probability and statistics, with important applications to central limit theorems, concentration inequalities, etc.; see \cite{courtade2019existence,fathi2019stein}. For a probability measure $\mu$ on $\mathcal{X}\subseteq\R^d$ with finite second moments, a matrix-valued function $\matW_\mu:\mathcal{X}\to\R^{d\times d}$ (not necessarily SPD) is a \emph{Stein kernel} if
 \begin{equation}\label{eq:SteinKernel}
    \E\left[ \matW_\mu(X) \nabla u(X) \right] = \E\left[(X-\E[X]) u(X)\right] ,
 \end{equation}
 holds for any sufficiently regular function $u:\mathcal{X}\rightarrow\R$, where $X\sim\mu$.
 Interestingly, the field $\matW_\mu$ of SPD matrices defined in \eqref{eq:W_linear} (assuming $\mathcal{X}$ is convex) turns out to be a Stein kernel for $\mu$.
 Indeed, following \citet[Theorem 3.2]{cui2024optimal}, taking $f(x)=\alpha^\top x + h u(x)$ in \eqref{eq:Poincare_W} and doing a Taylor expansion when $h\rightarrow0$ yields \eqref{eq:SteinKernel}.  Stein kernels are known to be unique in dimension $d=1$, see \cite{saumard2019weighted}, and they admit the following closed-form expression:
 \begin{equation}\label{eq:W_linear_1D}
  \matW_{\mu}(\xi) = \frac{1}{\mu(\xi)}\int_{x=\xi}^\infty (x-\E[X]) \d\mu(x),
 \end{equation}
 for all $\xi\in\mathcal{X}$. Expression \eqref{eq:W_linear_1D} can be formally recovered from \eqref{eq:SteinKernel} by taking $u(x)=\mathbf{1}_{[\xi, \infty)}(x)$, the Heaviside function whose derivative is the Dirac delta $u'(x)=\delta_\xi(x)$ in the distributional sense (this argument can be made rigorous with a standard mollification procedure).
\end{remark}

The following proposition generalizes Proposition \ref{prop:Poincare_Bound_basic} to the use of weighted Poincaré inequalities \eqref{eq:Poincare_W}, and also provides a lower bound on the approximation error.

\begin{proposition}\label{prop:Poincare_Bound_basic_WEIGHTED}
Assume that $\mu = \mu_1\otimes\cdots\otimes\mu_d$ is a product measure on $\R^d$, where each $\mu_i$ has a convex support on $\R$ and finite second moments. Let $\matW_{\mu_i}$ be the Stein kernel of $\mu_i$ as in \eqref{eq:W_linear_1D}. Let $X\sim\mu$ and let $f:\mathcal{X}\to\R$ be continuously differentiable, with $f(X)$ and $\matW_{\mu_i}(X_i)^{1/2}\,\partial_i f(X)$ square-integrable for every $i=1,\hdots,d$. Then, for every subset $\tau\subseteq\{1,\hdots,d\}$ with $\#\tau=m$, we have
\begin{align}
 \inf_{\substack{ h:\R^{m}\to\R,  \\ \text{measurable}}} \E\left[ ( f(X) - h( X_{\tau}) )^2\right]
 &\leq
 \sum_{i\notin\tau} \E\left[ \matW_{\mu_i}(X_i) \partial_i f(X)^2\right] ,
 \label{eq:Poincare_Bound_basic_WEIGHTED} \\
 \inf_{\substack{ h:\R^{m}\to\R,  \\ \text{measurable}}} \E\left[ ( f(X) - h( X_{\tau}) )^2\right]
 &\geq
 \sum_{i\notin\tau} \frac{\E\left[ \matW_{\mu_i}(X_i) \partial_i f(X)\right]^2}{\Var(X_i)} ,
 \label{eq:Poincare_Bound_basic_WEIGHTED_LB}
\end{align}
with equality when $f$ is of the form $f(x)=\alpha^\top x + g(x_\tau)$ for some $\alpha\in\R^d$ and some $g:\R^{m}\rightarrow\R$.
\end{proposition}

\begin{proof}
 The proof of \eqref{eq:Poincare_Bound_basic_WEIGHTED} follows the exact same arguments as that of Proposition \ref{prop:Poincare_Bound_basic}: the independence assumption $\mu=\mu_1\otimes\cdots\otimes\mu_d$ allows us to refine the inequality \eqref{eq:Poincare_W} to $\Var(u(X))\leq \sum_{i=1}^d \E[ \matW_{\mu_i}(X_i) \partial_i u(X)^2]$, and applying it in \eqref{eq:residual_intro} with $\varphi(X)=X_\tau$ to bound $\Var( f(X)\mid X_\tau=x_\tau )=\Var(u(X_{-\tau}))$ where $u(X_{-\tau}):=f(x_{\tau},X_{-\tau})$ yields \eqref{eq:Poincare_Bound_basic_WEIGHTED}.

 To show \eqref{eq:Poincare_Bound_basic_WEIGHTED_LB}, we first show that the independence assumption $\mu=\mu_1\otimes\cdots\otimes\mu_d$ yields
 \begin{equation}\label{eq:CramerW_independence}
  \Var(u(X)) \geq \sum_{i=1}^d \frac{\E\left[ \matW_{\mu_i}(X_i) \partial_i u(X)\right]^2}{\Var(X_i)} ,
 \end{equation}
 for any smooth enough function $u$.
%  \red{for every continuously differentiable function $u:\mathcal{X}\to\R$ such that $u(X)$ and $\sqrt{\matW_{\mu_i}(X_i)}\,\partial_i u(X)$ are square-integrable for every $i=1,\hdots,d$.}
 First, we show \eqref{eq:CramerW_independence} for $d=1$ by applying the Cauchy--Schwarz inequality to the Stein identity \eqref{eq:SteinKernel} as follows
 \begin{equation}\label{eq:tmp150837255}
  \E\left[ \matW_\mu(X) \nabla u(X) \right]^2
  \overset{\eqref{eq:SteinKernel}}{=} \E\left[ (X-\E[X])(u(X)-\E[u(X)])\right]^2
  \leq \Var(X)\Var(u(X)).
 \end{equation}
 Second, for $d=2$, the independence between $X_1$ and $X_2$ allows us to write $v(x_2):=\E[ u(X_1,X_2)\mid X_2=x_2] = \E[u(X_1,x_2)]$ so that $v'(x_2)=\E[ \partial_2 u(X_1,x_2)]$. Then, by the law of total variance, we have
 \begin{align*}
  \Var( u(X_1,X_2) )
  &= \E[  \Var( u(X_1,X_2)\mid X_2)   ]  + \Var( v(X_2)  )  \\
  \eqref{eq:tmp150837255}\quad&\geq \E\left[ \frac{\E[ \matW_{\mu_1}(X_1) \partial_1 u(X_1,X_2)\mid X_2 ]^2}{\Var(X_1)} \right]  + \frac{\E[ \matW_{\mu_2}(X_2)v'(X_2)]^2}{\Var(X_2)}    \\
  (\text{Jensen})\quad&\geq  \frac{\E\left[\E[ \matW_{\mu_1}(X_1) \partial_1 u(X_1,X_2)\mid X_2 ]\right]^2}{\Var(X_1)}   + \frac{\E[ \matW_{\mu_2}(X_2)v'(X_2)]^2}{\Var(X_2)} \\
  &=  \frac{\E[ \matW_{\mu_1}(X_1) \partial_1 u(X_1,X_2)]^2}{\Var(X_1)}   + \frac{\E[ \matW_{\mu_2}(X_2)\partial_2u(X_1,X_2)]^2}{\Var(X_2)}.
 \end{align*}
 Third, a straightforward induction establishes \eqref{eq:CramerW_independence} for any $d>2$.
 To show \eqref{eq:Poincare_Bound_basic_WEIGHTED_LB}, we simply apply \eqref{eq:CramerW_independence} and Jensen's inequality to \eqref{eq:residual_intro} with $\varphi(X)=X_\tau$ to bound $\Var( f(X)\mid X_\tau=x_\tau )=\Var(u(X_{-\tau}))$ where $u(X_{-\tau}):=f(x_{\tau},X_{-\tau})$.
 Finally, when $f$ takes the form $f(x)=\alpha^\top x + g(x_\tau)$, we have that $\partial_i f$ is constant whenever $i\notin \tau$. Thus, because $\E[\matW_{\mu_i}(X_i)]=\Var(X_i)$, we have that the right-hand sides of \eqref{eq:Poincare_Bound_basic_WEIGHTED} and \eqref{eq:Poincare_Bound_basic_WEIGHTED_LB} become identical, so equality holds.
\end{proof}

Going back to the dimension reduction problem, Proposition \ref{prop:Poincare_Bound_basic_WEIGHTED} now allows us to bound the approximation error $e(\tau,f):=\min_h \E[(f(X)-h(X_\tau))^2]$ by
$$
 e(\tau,f) \overset{\eqref{eq:Poincare_Bound_basic_WEIGHTED}}{\leq} \mathcal{R}(\tau,f) := \sum_{i\notin\tau} \E\left[ \matW_{\mu_i}(X_i) \partial_i f(X) ^2\right].
$$
Compared to the bound on $e(\tau,f)$ obtained in the previous subsection, this bound does not require the computation of any Poincaré constant and can be readily estimated using Monte Carlo methods. This only requires evaluating the partial derivatives $\partial_i f$ and the Stein kernels $\matW_{\mu_i}$. Table \ref{tab:SteinKernel_D1} provides a non-exhaustive list of one-dimensional probability measures for which $\matW_{\mu_i}$ admits a simple expression.
\begin{table}[]
\centering \footnotesize
\begin{tabular}{llll}
\toprule
 Measure $\mu$ & Density  $\rho=\frac{\d\mu}{\d x}$ & Support & Stein kernel \\\midrule

 Gaussian ($m\in\R,\sigma>0$)
 & $ \rho(x)\propto
 \exp\left(-\tfrac{(x-m)^2}{2\sigma^2}\right)$
 & $\mathbb{R}$
 & $\displaystyle \matW_\mu(x)=\sigma^2$ \\

 Gamma ($\alpha,\theta >0$)
 & $\rho(x)\propto x^{\alpha-1}\e^{-x/\theta}$
 & $\R_{\geq0}$
 & $\displaystyle \matW_\mu(x)=\theta x$ \\

 Exponential ($\lambda>0$)
 & $\rho(x)\propto \e^{-\lambda x}$
 & $\R_{\geq0}$
 & $\displaystyle \matW_\mu(x)=\tfrac{x}{\lambda}$ \\

 Laplace ($m\in\R,s>0$)
 & $\rho(x)\propto
 \exp\!\left(-\tfrac{|x-m|}{s}\right)$
 & $\mathbb{R}$
 & $\displaystyle \matW_\mu(x)=s^2+s|x-m|$ \\

 Beta ($\alpha,\beta>0$)
 & $\rho(x)\propto x^{\alpha-1}(1-x)^{\beta-1}$
 & $[0,1]$
 & $\displaystyle \matW_\mu(x)=\tfrac{x(1-x)}{\alpha+\beta}$ \\

 Uniform ($a\leq b$)
 & $\rho(x)=\tfrac{1}{b-a}$
 & $[a,b]$
 & $\displaystyle \matW_\mu(x)=\tfrac{(x-a)(b-x)}{2}$ \\

 Student ($\nu>1$)
 & $\rho(x)\propto
 (1+\tfrac{x^2}{\nu})^{-\tfrac{\nu+1}{2}}$
 & $\mathbb{R}$
 & $\displaystyle \matW_\mu(x)=\tfrac{\nu+x^2}{\nu-1}$ \\

 Inverse Gamma ($\alpha>1,\beta>0$)
 & $\rho(x)\propto
 x^{-\alpha-1}\e^{-\beta/x}$
 & $\R_{\geq0}$
 & $\displaystyle \matW_\mu(x)=\tfrac{x^2}{\alpha-1}$ \\

\bottomrule
\end{tabular}
\caption{A few one-dimensional probability densities with explicit Stein kernels.}
\label{tab:SteinKernel_D1}
\end{table}

\begin{remark}[Two-sided bounds on Sobol' indices using weighted DGSM]\;\;\;\;\label{rmk:Sobol_DGSM_weighted}
Continuing Remark \ref{rmk:Sobol_DGSM}, a direct application of \eqref{eq:Poincare_Bound_basic_WEIGHTED} allows us to bound the total and the closed Sobol' indices as follows
\begin{equation*}\label{eq:Sobol_bounds_weighted}
 T(\tau) \leq \sum_{i\in\tau} \frac{\E[ \matW_{\mu_i}(X_i)\partial_i f(X)^2]}{\Var(f(X))}
 \quad \text{and} \quad
 S(\tau) \geq 1- \sum_{i\notin\tau} \frac{\E[\matW_{\mu_i}(X_i)\partial_i f(X)^2]}{\Var(f(X))} ,
\end{equation*}
for any $\tau \subseteq \{1,\dots,d\}$, where $X\sim\mu$ with $\mu=\mu_1\otimes\cdots\otimes\mu_d$ being a product measure.
Let us note that the above bound on the total indices $T(\tau)$ was previously derived in \citet{song2019derivative} for first-order subsets $\#\tau=1$. In addition, \citet{heredia2024one} derives similar bounds on total indices using alternative weights $\matW_\mu$ ($\neq$ Stein kernel) that are specifically constructed so that equality in \eqref{eq:PI_Riemannian} is attained for a prescribed function (not necessarily linear as in Proposition \ref{prop:W_linear}).

In addition, the lower bound \eqref{eq:Poincare_Bound_basic_WEIGHTED_LB} on the approximation error also allows us to obtain the following bounds on the total and the closed Sobol' indices
\begin{equation*}
 T(\tau) \geq \sum_{i\in\tau} \frac{\E[ \matW_{\mu_i}(X_i)\partial_i f(X)]^2}{\Var(X_i)\Var(f(X))}
 \quad \text{and} \quad
 S(\tau) \leq 1- \sum_{i\notin\tau} \frac{\E[\matW_{\mu_i}(X_i)\partial_i f(X)]^2}{\Var(X_i)\Var(f(X))} .
\end{equation*}
Let us mention that similar bounds on total indices $T(\tau)$ of order $\#\tau=1$ were previously derived in \citet{kucherenko2016derivative,roustant2020parseval} and \citet{heredia2024one}.
\end{remark}

\subsection{Linear feature maps: the active subspace method}\label{sec:ActiveSubspace}

In this subsection, we consider the set of linear feature maps
$$
 \mathcal{V}_m = \left\{ \varphi: x\mapsto \matV_m^\top x :  \matV_m\in\R^{d\times m}
 , \mathrm{rank}(\matV_m)=m
 \right\} .
$$
Compared with the previous subsections, in which we heavily relied on the independence between the input coordinates, considering arbitrary projections $\matV_m^\top X$ makes the analysis more involved, as independence is generally not preserved under general projections. A notable exception is the standard Gaussian distribution, for which orthogonal projections onto complementary subspaces remain independent: this observation motivates the following proposition, which was first established in \citet{zahm2020gradient}.

\begin{proposition}[Active subspace bound in Gaussian space]\label{prop:ASBound_Gaussian}\!\!
 Consider a Gaussian random vector  $X\sim\mu=\mathcal{N}(\vecm,\covmat)$ with mean $\vecm\in\R^d$ and covariance $\covmat\succ0$. Let $f:\R^d\to\R$ be continuously differentiable, with $f(X)$ and $\nabla f(X)$ square-integrable. Then, for every rank-$m$ matrix $\matV_m\in\R^{d\times m}$ with $m\leq d$, we have
 \begin{equation}\label{eq:ASBound_Gaussian}
  \inf_{\substack{ h:\R^{m}\to\R,  \\ \text{measurable}}} \E\left[ ( f(X) - h( \matV_m^\top X ) )^2\right]
  \leq \E\Big[ \big\| \big(\matI_d- \Pi^{\covmat}_{\range(\matV_m)} \big)\nabla f(X) \big\|_{\covmat}^2 \Big] ,
 \end{equation}
 where $\Pi^{\covmat}_{\range(\matV_m)} = \matV_m (\matV_m^\top \covmat \matV_m)^{-1}\matV_m^\top \covmat $ denotes the $\covmat$-orthogonal projector onto $\range(\matV_m)$ such that $\Pi^{\covmat}_{\range(\matV_m)} u = \argmin_{v\in\range(\matV_m)}\|u-v\|_{\covmat}$ for all $u\in\R^d$.
\end{proposition}

\begin{proof}
 Denote by $\covmat^{1/2}\succ 0$ the positive square root of $\covmat$.
 Let $Y=\covmat^{-1/2}(X-\vecm)  \sim \mathcal{N}(0,\matI_d)$ and let $\matU_m = \covmat^{1/2} \matV_m ( \matV_m^\top \covmat \matV_m )^{-1/2}$ such that $\matU_m^\top \matU_m=\matI_m$. Denoting by $\matU_\perp$ any matrix such that $[\matU_m,\matU_\perp]\in\R^{d\times d}$ is an orthogonal matrix, we can decompose $Y$ as $Y=\matU_m Y_m+\matU_\perp Y_\perp$, where $Y_m=\matU_m^\top Y \sim \mathcal{N}(0,\matI_m)$ and $Y_\perp=\matU_\perp^\top Y \sim \mathcal{N}(0,\matI_{d-m})$ are independent.
 Then, the function $g$ defined by $g(y)=f(\vecm+\covmat^{1/2}y)$ satisfies $g(Y)=f(X)$ and $\nabla g(Y)=\covmat^{1/2}\nabla f(X)$ so that
  \begin{align*}
  \inf_{\substack{ h:\R^{m}\to\R,  \\ \text{measurable}}} \E\left[ ( f(X) - h( \matV_m^\top X ) )^2\right]
  &=\inf_{\substack{ h:\R^{m}\to\R,  \\ \text{measurable}}} \E\left[ ( g(Y) - h( \matU_m^\top Y ) )^2\right] \\
  &=\E\left[ \Var(g(\matU_m Y_m + \matU_\perp Y_\perp)\mid Y_m ) \right] \nonumber\\
\text{(Gaussian Poincaré)}\quad&\leq \E\left[ \E\left[ \| \matU_\perp^\top \nabla g( \matU_m Y_m + \matU_\perp Y_\perp ) \|_2^2\mid Y_m \right]\right] \nonumber\\
&= \E\left[ \| (\matI_d - \matU_m \matU_m^\top )\nabla g( Y ) \|_2^2 \right] \\
  &=  \E\big[ \big\| \big(\matI_d- \Pi^{\covmat}_{\range(\matV_m)} \big)\nabla f(X) \big\|_{\covmat}^2 \big],
  \end{align*}
 where we applied the Gaussian Poincaré inequality (cf.~Section~\ref{sec:poincare_ineq}), $\Var(u(Y_\perp))\leq\E[\|\nabla u(Y_\perp)\|_2^2]$, to $u(Y_\perp)=g(\matU_m y_m + \matU_\perp Y_\perp)$. This concludes the proof.
\end{proof}

Proposition \ref{prop:ASBound_Gaussian} provides a bound on the approximation error
\[
e(\matV_m,f):=\inf_h \E[(f(X)-h(\matV_m^\top X))^2] ,
\]
which depends on $\matV_m$ only through the subspace $\range(\matV_m)\subseteq\R^d$. Using elementary algebraic manipulations, this bound can be written as
\begin{equation}\label{eq:ASBound_Gaussian_EvsR}
 e(\matV_m,f)
 \overset{\eqref{eq:ASBound_Gaussian}}{\leq}
 \mathcal{R}_{\covmat}(\matV_m, \matH(f)) :=
%  \trace\left(  \covmat \matH(f) \right) - \trace\left(  \covmat \Pi^{\covmat}_{\range(\matV_m)}  \matH(f) \right) ,
 \trace\left(  \covmat \left(\matI_d-\Pi^{\covmat}_{\range(\matV_m)} \right) \matH(f) \right) ,
\end{equation}
where $\matH(f)\in\R^{d\times d}$ is the \emph{active subspace matrix} of $f$ defined by
\begin{equation}\label{eq:H_ActiveSubspace}
 \matH(f) := \E\left[\nabla f(X) \nabla f(X)^\top \right] , \quad X\sim\mu.
\end{equation}
The subspace $\range(\matV_m)$ minimizing this bound is called the \emph{active subspace}.

\begin{remark}[Active or inactive subspaces?]\label{rem:active_inactive}\!\!\!\!\!
%As noted in \citet{zahm2020gradient}, 
The term \emph{active subspace} is somewhat misleading. Indeed, the approximation error satisfies $e(\matV_m,f)=e(\matV_m',f)$ whenever $\ker(\matV_m^\top)=\ker({\matV_m'}^\top)$, so that the error depends on $\matV_m$ only through its \emph{inactive subspace} $\ker(\matV_m^\top)$. Minimizing the error, or an upper bound on it, therefore amounts to identifying this inactive subspace.
This interpretation also applies to the bound $\mathcal{R}_{\covmat}(\matV_m,\matH(f))$. Although Equation \eqref{eq:ASBound_Gaussian_EvsR} expresses the bound in terms of $\range(\matV_m)$, its dependence on the inactive subspace becomes explicit through the identity
$$
\matI_d-\Pi^{\covmat}_{\range(\matV_m)}
=
\Pi^{\covmat}_{\covmat^{-1}\ker(\matV_m^\top)}.
$$
The \emph{active subspace} can then be defined as the orthogonal complement of the inactive subspace, but this definition builds on an arbitrary choice of metric. For instance, under the Euclidean metric, the active subspace is $\ker(\matV_m^\top)^\perp=\range(\matV_m)$. A natural choice in our setting is the inverse-covariance metric $\covmat^{-1}$, which gives
$$
\text{Active subspace}
:=
\ker(\matV_m^\top)^{\perp_{(\covmat^{-1})}}
=
\range(\covmat\matV_m).
$$
While ``active subspace'' is now established terminology, the method primarily seeks to identify the \emph{inactive subspace} $\ker(\matV_m^\top)$, and the \emph{active subspace} is then defined as its orthogonal complement with respect to an arbitrary metric.
\end{remark}

We now minimize $\matV_m\mapsto\mathcal{R}_\covmat(\matV_m, \matH(f))$ over the set of rank-$m$ matrices. Without loss of generality, we assume that the columns of $\matV_m$ are $\covmat$-orthogonal, meaning $\matV_m^\top\covmat\matV_m=\matI_m$. In that case, minimizing $\mathcal{R}_\covmat(\matV_m, \matH(f))=\trace(  \covmat \matH(f) ) - \trace(  \covmat \matV_m\matV_m^\top \covmat  \matH(f) )$ is equivalent to maximizing $\matV_m\mapsto \trace(  \matV_m^\top (\covmat  \matH(f) \covmat) \matV_m )$.
By the variational characterization of eigenvalues (see \emph{e.g.} Corollary 4.3.39 in \citet{horn2012matrix}), the solution
% a solution to  $\min\{\mathcal{R}(\matV_m,\matH(f)) | \matV_m \in\R^{d\times m} \text{ s.t. } \matV_m^\top\covmat\matV_m=\matI_m\}$
is given by \(\matV_m=[v_1,\hdots,v_m]\), where the $v_i$ are eigenvectors associated with the $m$ largest eigenvalues of the following generalized eigenvalue problem
\begin{equation}\label{eq:AS_eigenvalue_v}
 \Big(\covmat  \matH(f) \covmat \Big) v_i = \lambda_i \covmat v_i, \quad
 \text{with}\begin{cases}
 \lambda_1\geq\lambda_2\geq\hdots \geq0 , \\
 v_i^\top \covmat v_j = \delta_{i,j} .
 \end{cases}
\end{equation}
With this choice of $\matV_m$, the bound \eqref{eq:ASBound_Gaussian_EvsR} becomes
$
 e(\matV_m,f) \leq  \sum_{i=m+1}^d \lambda_i
$.
To ensure $e(\matV_m,f)\leq\varepsilon$, it then suffices to choose $m=m(\varepsilon)$ as the smallest integer such that $\sum_{i=m(\varepsilon)+1}^d\lambda_i\leq\varepsilon$. In particular, when the eigenvalues $(\lambda_i)_{i\leq d}$ decay rapidly, the resulting effective dimension $m(\varepsilon)$ can be much smaller than the ambient dimension: $m(\varepsilon)\ll d$. In that sense, the active subspace matrix $\matH(f)$ can be viewed as a diagnostic tool for determining whether $f$ has a low effective dimension.

Solving the generalized eigenvalue problem \eqref{eq:AS_eigenvalue_v} directly can be numerically unstable when $\covmat$ has a rapidly decaying spectrum, as is often the case in high-dimensional problems, such as the discretized random-field priors in Section~\ref{sec:examples}.
A more stable algorithm can be obtained by considering a factorization of the covariance
$$
 \covmat=\matS\matS^\top,
$$
for some matrix $\matS$ (not necessarily square).
When $\covmat$ is available explicitly, one may compute the positive square root $\matS=\covmat^{1/2}$ or the Cholesky factor $\matS=\matL$ of $\covmat=\matL\matL^\top$.
One can also use an approximate factorization $\covmat\approx\matS\matS^\top$. For example, a truncated Karhunen--Loève decomposition (see Section~\ref{sec:ex:transport}) yields a factor $\matS\in\R^{d\times r}$ with fewer columns $r\leq d$. Alternatively, if $\mu$ is centered and independent samples $X_1,\hdots,X_N$ are available, the choice $\matS=N^{-1/2}[X_1,\hdots,X_N]\in\R^{d\times N}$ yields the empirical covariance $\covmat\approx  \matS\matS^\top =N^{-1}\sum_{i=1}^N X_iX_i^\top$.
%
% For example, one may compute the positive square root $\matS=\covmat^{1/2}$, or eventually the Cholesky factorization of $\matC= \matL\matL^\top$. Approximations $\covmat\approx\matS\matS^\top$ can also be obtained either via the \red{truncated Karhunen-Loève decomposition $\matC \approx \matC_{d'}$ (remember example??)} or, given independent samples $X_1,\hdots,X_N$ from $\mu$ (assuming it is centered), one can use $\matS=N^{-1/2}[X_1,\hdots,X_N]\in\R^{d\times N}$ to obtain a sample-based approximation $\covmat\approx\matS\matS^\top$.
With the change of variable $u=\matS^\top v$, we transform the generalized eigenvalue problem \eqref{eq:AS_eigenvalue_v} into the following (standard) eigenvalue problem
\begin{equation}\label{eq:AS_eigenvalue}
 \Big(\matS^\top \matH(f) \matS \Big) u_i = \lambda_i u_i, \quad
 \text{with}\begin{cases}
 \lambda_1\geq\lambda_2\geq\hdots \geq0 , \\
 u_i^\top u_j = \delta_{i,j} .
 \end{cases}
\end{equation}
Solving \eqref{eq:AS_eigenvalue} is numerically more stable than \eqref{eq:AS_eigenvalue_v}.
The matrix $\matV_m$ can be assembled via $\matV_m=\matS^{-1}[u_1,\hdots,u_m]$ when $\matS$ is invertible; otherwise, one can set $\matV_m=\matH(f)\matS[\lambda_1^{-1}u_1,\hdots,\lambda_m^{-1}u_m]$.
This procedure is summarized in Algorithm \ref{alg:AS}.

\begin{algorithm}[t]
\caption{Active subspace method}
\label{alg:AS}

\KwIn{AS matrix $\matH\in\R^{d\times d}_{\succeq0}$,
metric $\covmat\in \R^{d\times d}_{\succ0}$,
tolerance $\varepsilon\geq0$}
\KwOut{Matrix $\matV_m\in\R^{d\times m}$ with smallest $m\leq d$
such that $\mathcal{R}_{\covmat}(\matV_m,\matH)\leq\varepsilon$
\vspace{0.3cm}}

% \textbf{Algorithm} \nolinkurl{ActiveSubspace}$(\matH,\covmat,\varepsilon,m_{\max})$
\textbf{Algorithm} \nolinkurl{ActiveSubspace}$(\matH,\covmat,\varepsilon)$

% Compute the positive square root $\matS$ of $\covmat$
Assume a factorization $\covmat=\matS\matS^\top$ or compute $\matS=\covmat^{1/2}$

Compute the eigenpairs $(u_i,\lambda_i)$ with $\lambda_1\geq\lambda_2\geq\hdots\geq0$ and $u_i^\top u_j=\delta_{i,j}$ such that
$$\left( \matS^\top \matH\matS  \right)u_i=\lambda_i u_i$$

% Set $m(\varepsilon)= \min\{ j\leq d: \sum_{i=j+1}^{d}\lambda_i\leq\varepsilon\}$ and $m=\min\{m_{\max},m(\varepsilon)\}$
Set $m = \min\{ j\leq d: \sum_{i=j+1}^{d}\lambda_i\leq\varepsilon\}$

Set $\matV_m=\matS^{-1}[u_1,\ldots,u_m]$ or, to avoid the inversion of $\matS$, compute
$$\matV_m=\matH\matS[ \lambda_1^{-1} u_1,\ldots,\lambda_m^{-1} u_m]$$

\Return{$\matV_m$}
\end{algorithm}

\begin{remark}[Active subspace as PCA on gradients]\label{rmk:ASasGradientPCA}\;\;
The active subspace method is equivalent to performing an uncentered PCA on the random vector $\matS^\top\nabla f(X)$.
Indeed, uncentered PCA consists in finding a rank-$m$ matrix $\matP_m\in\R^{d\times d}$ that minimizes the reconstruction error $\E[\|Y- \matP_m Y\|_2^2]$, and the solution is the orthogonal projector $\matP_m=\matU_m \matU_m^\top$ with $\matU_m$ containing the dominant eigenvectors of $\E[YY^\top]$.
 This corresponds exactly to the eigenvalue problem \eqref{eq:AS_eigenvalue} with $Y= \matS^\top \nabla f(X)$, for which $\E[YY^\top] = \matS^\top \matH(f) \matS$.
%  This is precisely the optimization problem underlying the active subspace method with $Y=\covmat^{1/2}\nabla f(X)$.
%  Indeed, uncentered PCA consists in finding a matrix $\matU_m\in\R^{d\times m}$ with orthonormal columns that minimizes the reconstruction error $\E[\|Y- \matU_mU_m^\top Y\|^2]$. This is precisely the optimization problem underlying the active subspace method with $Y=\covmat^{1/2}\nabla f(X)$.
\end{remark}

\begin{remark}[Active subspace as supervised PCA on $X$]\label{rmk:ASasPCA}\!\!\!\!
 The PCA of the random vector $X\sim\mu$ taking values in $\R^d$ amounts to determining a rank-$m$ matrix $\matP_m\in\R^{d\times d}$ that minimizes the reconstruction error $\E[\|(X-\E[X])- \matP_m (X-\E[X])\|_2^2]$. An optimal solution is the orthogonal projector $\matP_m=\matU_m \matU_m^\top$, where $\matU_m=[u_1,\ldots,u_m]\in\R^{d\times m}$ contains the eigenvectors associated with the $m$ largest eigenvalues of the covariance matrix $\covmat=\Cov(X)$, \emph{i.e.} $\covmat u_i=\lambda_i u_i$. Consider now replacing the Euclidean norm $\|\cdot\|_2$ with the weighted norm $\|\cdot\|_{\matH(f)}$, with $\matH(f)$ being the active subspace matrix defined in \eqref{eq:H_ActiveSubspace}.
 Using basic algebraic manipulations, we can write
 $$
  \E\left[\|(X-\E[X])-\matP_m (X-\E[X])\|_{\matH(f)}^2\right] = \E\left[\|\nabla f(X)-\matP_m^\top \nabla f(X)\|_{\covmat}^2\right] ,
 $$
 Hence, minimizing this reconstruction error is equivalent to minimizing the AS bound \eqref{eq:ASBound_Gaussian}.
 In that sense, the active subspace method can be interpreted as a form of \emph{supervised} PCA, in which the metric induced by $\matH(f)$ incorporates information about the function $f$ into the norm $\|\cdot\|_{\matH(f)}$.
\end{remark}

We next extend Proposition \ref{prop:ASBound_Gaussian} to non-Gaussian measures $\mu$. %, following the original proof in \citet{zahm2022certified}.

\begin{proposition}[Active subspace bound for non-Gaussian measures]\label{prop:ASBound}\!\!\!\!\!
Let $X\sim\mu$ where $\mu$ is a probability measure with convex support $\mathcal{X}=\supp(\mu)\subseteq\R^d$
such that there exist constants $0<\alpha\leq\beta<\infty$ and an SPD matrix $\Sigma\succ0$ such that $\mu$ has a density of the form
 \begin{equation}\label{eq:ASBound_mu}
  \frac{\d\mu(x)}{\d x}\propto \exp(-V(x)-\Psi(x))
  \quad\text{with}\quad
  \begin{cases}
    \nabla^2 V(x) \succeq \Sigma^{-1} & \forall x\in\mathcal{X}, \\
   \alpha\leq\Psi(x)\leq\beta & \forall x\in\mathcal{X},
  \end{cases}
 \end{equation}
 for some smooth strongly convex potential $V:\mathcal{X}\rightarrow\R$ and some measurable $\Psi:\mathcal{X}\rightarrow\R$ with bounded oscillation.
 Let $f:\mathcal{X}\to\R$ be continuously differentiable, with $f(X)$ and $\nabla f(X)$ square-integrable. Then, for every rank-$m$ matrix $\matV_m\in\R^{d\times m}$ with $m\leq d$, we have
 \begin{equation}\label{eq:ASBound}
  \inf_{\substack{ h:\R^{m}\to\R,  \\ \text{measurable}}} \E\left[ ( f(X) - h( \matV_m^\top X ) )^2\right]
  \leq   \Omega \E\left[ \left\| \left(\matI_d- \Pi_{\range(\matV_m)}^\Sigma \right)\nabla f(X) \right\|_{\Sigma}^2 \right] ,
 \end{equation}
 where
 $\Pi^{\Sigma}_{\range(\matV_m)} = \matV_m (\matV_m^\top \Sigma \matV_m)^{-1}\matV_m^\top \Sigma $
 and
 $\Omega=\exp(\beta-\alpha)$.

\end{proposition}
\begin{proof}
 We provide only a sketch of the proof here; a detailed proof can be found in \citet{zahm2022certified}.
 The first step is to establish the result for the strongly log-concave measure $\d\nu(x)\propto\exp(-V(x))\d x$. The proof closely follows the arguments of Proposition \ref{prop:ASBound_Gaussian}, replacing the Gaussian Poincaré inequality with the Bakry--\'Emery criterion (Theorem~\ref{thm:poincare} and Remark~\ref{rem:preconditioned_Langevin}). The key argument is that, for $Y\sim\nu$, the density of $Y_\perp=\matU_\perp^\top Y$ remains strongly log-concave after conditioning on $Y_m=\matU_m^\top Y$.
 The second step uses the same perturbation argument as in Proposition~\ref{prop:Phi_perturbation} to compare integrals of nonnegative functions with respect to $\mu$ and $\nu$. With the notation $e_\mu(\matV_m,f)=\inf_{h} \E[ ( f(X) - h( \matV_m^\top X ) )^2]$ and $\mathcal{R}_\mu(\matV_m,f)=\E[ \| (\matI_d- \Pi_{\range(\matV_m)}^\Sigma )\nabla f(X) \|_{\Sigma}^2 ]$, we have
 $$e_\mu(\matV_m,f) \leq \exp(-\alpha) e_\nu(\matV_m,f) \leq \exp(-\alpha) \mathcal{R}_\nu(\matV_m,f) \leq \exp(\beta-\alpha) \mathcal{R}_\mu(\matV_m,f), $$
 for all $\matV_m$, which concludes the proof.
\end{proof}

In the notation of Definition~\ref{def:prior_metrics}, the metric $\Sigma$ plays the role of $\precmat_{\smash{0}}^{-1}$, so that gradients are measured in $\|\cdot\|_\Sigma$ and inputs in $\|\cdot\|_{\Sigma^{-1}}$. The bound \eqref{eq:ASBound} allows us to generalize \eqref{eq:ASBound_Gaussian_EvsR} to non-Gaussian measures $\mu$ at the cost of an extra multiplicative factor $\Omega=\exp(\beta-\alpha)$:
\begin{equation}\label{eq:ASBound_EvsR}
 e(\matV_m,f) \leq \Omega ~\mathcal{R}_{\Sigma}(\matV_m, \matH(f)).
\end{equation}
Although this $\Omega$ may not be the smallest constant for this bound to hold for any $f$ and $\matV_m$ (see Remark \ref{rmk:subspace_Poincare} below), it gives an explicit and tractable expression via the definition \eqref{eq:ASBound_mu} of $\beta$ and $\alpha$. Importantly, this additional factor $\Omega$ does not alter the optimization procedure: a subspace satisfying the prescribed error tolerance $e(\matV_m,f)\leq\varepsilon$ can still be obtained by calling $\texttt{ActiveSubspace}(\matH(f),\Sigma,\varepsilon/\Omega)$; see Algorithm \ref{alg:AS}.

\begin{figure}
    \centering
   \includegraphics[width=\textwidth]{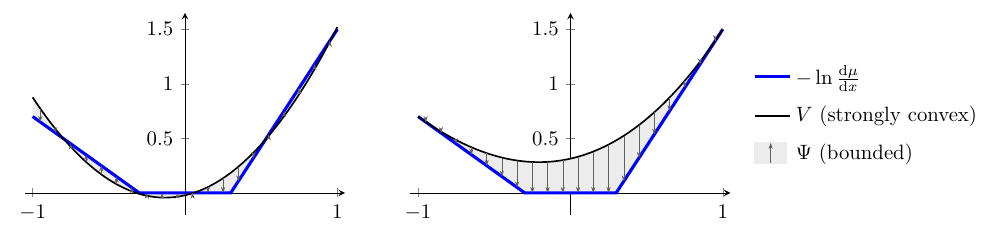}
    \caption{Given a probability measure $\mu$, the factorization of its density $\tfrac{\d\mu}{\d x}(x)\propto\exp(-V(x)-\Psi(x))$ as in \eqref{eq:ASBound_mu} (if it exists) is not unique.
    }
    \label{fig:pertubation_of_convex}
\end{figure}

\begin{remark}[Choosing $\Sigma$ in Proposition \ref{prop:ASBound}]\;\;
Proposition \ref{prop:ASBound} does not provide a constructive procedure for identifying the matrix $\Sigma$. Indeed, the decomposition $\tfrac{\d\mu}{\d x}(x)\propto\exp(-V(x)-\Psi(x))$ in \eqref{eq:ASBound_mu}, when it exists, is not unique, see Figure \ref{fig:pertubation_of_convex}. As a practical default, we recommend choosing $\Sigma$ as the covariance matrix $\covmat=\Cov(X)$ of $X\sim\mu$, that is,
$$
\Sigma=\covmat.
$$
This choice is primarily motivated by the Gaussian setting of Proposition \ref{prop:ASBound_Gaussian}. It is also consistent with the optimal metric $\matW_\mu(X)$ for the Poincaré inequality, whose expectation equals the covariance matrix $\E[\matW_\mu(X)]=\covmat$; see Remark \ref{rmk:Optimal_W_linear}. (Let us note here that, for the moment, we have no analogue of Proposition \ref{prop:Poincare_Bound_basic_WEIGHTED} which would characterize an $X$-dependent metric that would be \emph{optimal} for the active subspace bound \eqref{eq:ASBound} to hold simultaneously for all matrices $\matV_m$).

\end{remark}

\begin{example}[Active subspace with uniform measure]
Let $\mu=\mathrm{uniform}(\mathcal{X})$ be the uniform measure on a compact convex set $\mathcal{X}\subset\R^d$. Denote by $\vecm=\E[X]$ and $\covmat=\Cov(X)$ the mean and covariance of $X\sim\mu$. The density of $\mu$ can be written as $\tfrac{\d\mu}{\d x}(x)\propto\exp(-V(x)-\Psi(x))$ on $x\in\mathcal{X}$, where
$$
V(x)=\frac{\lambda}{2}\|x-\vecm\|_{\covmat^{-1}}^2,
\qquad
\Psi(x)=-V(x),
$$
for any $\lambda>0$. One can easily show that with $\lambda=2/\mathrm{diam}_{\covmat^{-1}}(\mathcal{X})$, where
$
\mathrm{diam}_{\covmat^{-1}}(\mathcal{X}) = \sup_{x,y\in\mathcal{X}}\|x-y\|_{\covmat^{-1}}
$
is the diameter of $\mathcal{X}$ in the inverse-covariance metric; we minimize the active subspace bound \eqref{eq:ASBound}, which hence becomes
$$
e(\matV_m,f)
\leq
\left( \frac{\exp(1)\mathrm{diam}_{\covmat^{-1}}(\mathcal{X})^2}{2} \right)
\mathcal{R}_{\covmat}(\matV_m,\matH(f)).
$$
\end{example}

\begin{figure}
    \centering
   \includegraphics[width=0.9\textwidth]{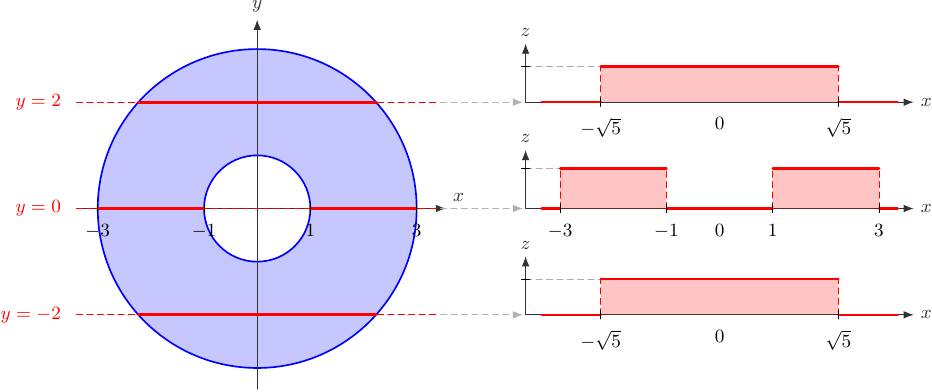}
    \caption{Measures with nonconvex support cannot be used in the active subspace.
    Left: uniform measure $\mu$ on $\mathcal{X}=\{(x,y):1\le x^2+y^2\le9\}\subset\R^2$
    yields $\Cp^{\mathrm{sub}}(\mu,\Sigma)=\infty$. Right: densities of the conditional measures $\mu(\cdot\mid Y=2),\mu(\cdot\mid Y=0)$ and $\mu(\cdot\mid Y=-2)$. Since $\mu(\cdot\mid Y=0)$ has \textbf{disjoint support}, $\Cp(\mu(\cdot\mid Y=0))=+\infty$, and hence $\Cp^{\mathrm{sub}}(\mu,\Sigma)=\infty$.
    }
    \label{fig:nonconvex_support}
\end{figure}

\begin{remark}[Subspace Poincaré constant]\label{rmk:subspace_Poincare}
The smallest constant $\Omega=\Omega^\star$ for which \eqref{eq:ASBound} holds uniformly over all dimensions $0\leq m<d$, all rank-$m$ matrices $\matV_m\in\R^{d\times m}$, and all sufficiently smooth functions $f$ can be shown to be $\Omega^\star=\Cp^{\mathrm{sub}}(\mu,\Sigma)$ where
$$
\Cp^{\mathrm{sub}}(\mu,\Sigma) = \sup_{0\leq m<d}
\sup_{\substack{\matV_m\in\R^{d\times m}\\
                \rank(\matV_m)=m}}
\operatorname*{ess\,sup}_{Z\sim(\matV_m^\top)_\#\mu}
\Cp\left(\mu(\cdot|\matV_m^\top X=Z),\Sigma\right),
$$
is called the \emph{subspace Poincaré constant}.
Here, $\mu(\cdot|\matV_m^\top X=z)$ denotes the conditional law of $X$ on the fiber $\{x:\matV_m^\top x=z\}$, and $\Cp(\cdot,\Sigma)$ is the Poincaré constant in the metric induced by $\Sigma$, as in Remark \ref{rmk:Optimal_W_linear}.
Although this characterization does not generally make $\Cp^{\mathrm{sub}}(\mu,\Sigma)$ easy to compute, it reveals the importance of the geometry of the support $\mathcal{X}$ of $\mu$.
If $\mathcal{X}$ is nonconvex, then there exists a fiber $\{x:\matV_m^\top x=z\}$ along which the conditional measure $\mu(\cdot|\matV_m^\top X=z)$ has disjoint support (see an illustration in Figure \ref{fig:nonconvex_support}),
and the corresponding conditional Poincaré constant is therefore infinite (cf.~Table~\ref{tab:PoincareConstants}): a function that is constant on each connected component of the support has zero gradient but positive variance.
\end{remark}

% \paragraph{Vector-valued outputs and coupled dimension reduction.}

We end this subsection with an application of the active subspace method to vector-valued functions.
For a given smooth function $\mathcal{F}:\mathcal{X}\to\R^p$, its Jacobian at $x\in\mathcal{X}$ is denoted by
% \red{For a continuously differentiable function $\mathcal{F}:\mathcal{X}\to\R^p$, we denote its Jacobian at $x\in\mathcal{X}$ by}
$$
 \linear_{\!\mathcal{F}}(x)=
 \begin{pmatrix}
  \partial_{1}\mathcal{F}_1(x) & \cdots & \partial_{d}\mathcal{F}_1(x) \\
  \vdots & \ddots & \vdots \\
  \partial_{1}\mathcal{F}_p(x) & \cdots & \partial_{d}\mathcal{F}_p(x)
 \end{pmatrix}
 \in\R^{p\times d}.
$$
Following \citet{zahm2020gradient}, the result in Proposition~\ref{prop:ASBound} generalizes to vector-valued functions.

\begin{corollary}[Active subspace for vector-valued models]\label{cor:AS_vector_valued}
Let $\matM\in\R^{p\times p}$ be symmetric positive definite and write $\|\cdot\|_{\matM}=\sqrt{(\cdot)^\top\matM (\cdot)}$.
Suppose $X\sim\mu$ satisfies the assumptions of Proposition~\ref{prop:ASBound} with parameters $\Sigma$ and $\Omega$. Let $\mathcal{F}:\mathcal{X}\to\R^p$ be continuously differentiable, with $\mathcal{F}(X)$ and its Jacobian $\linear_{\!\mathcal{F}}(X)$ square-integrable. Then, for every rank-$m$ matrix $\matV_m\in\R^{d\times m}$,
\begin{equation}\label{eq:AS_ext_vector}
 e_{\matM}(\matV_m,\mathcal{F})
 \leq \Omega\,\mathcal{R}_{\Sigma}\big(\matV_m,\matH_{\matM}(\mathcal{F})\big),
\end{equation}
where
\begin{align*}
 e_{\matM}(\matV_m,\mathcal{F})
 &=\inf_{\substack{h:\R^m\to\R^p\\ \text{measurable}}}
 \E\!\left[\|\mathcal{F}(X)-h(\matV_m^\top X)\|_{\matM}^2\right],\\
 \mathcal{R}_{\Sigma}\big(\matV_m,\matH_{\matM}(\mathcal{F})\big)
 &=\trace\!\left(\Sigma\bigl(\matI_d-\Pi^{\Sigma}_{\range(\matV_m)}\bigr)
 \matH_{\matM}(\mathcal{F})\right),
\end{align*}
and the vector-valued AS matrix is
\begin{equation}\label{eq:H_vectorValued}
 \matH_{\matM}(\mathcal{F})=\E\left[\linear_{\!\mathcal{F}}(X)^\top \,\matM\, \linear_{\!\mathcal{F}}(X)\right].
\end{equation}
\end{corollary}

\begin{proof}
The error can be decomposed as  $e_{\matM}(\matV_m,\mathcal{F})=\sum_{i=1}^p e(\matV_m,f_i)$ where $f_i(x)=[\matM^{1/2}\mathcal{F}(x)]_i$. Applying the scalar bound \eqref{eq:ASBound} to each $f_i$ and summing over $i=1,\hdots,p$ gives \eqref{eq:AS_ext_vector}, since $\sum_{i=1}^p\matH(f_i)=\matH_{\matM}(\mathcal{F})$ and $\mathcal{R}_{\Sigma}$ is linear in its second argument.
\end{proof}

The active subspace method for vector-valued functions consists in computing the matrix $\matH_{\matM}(\mathcal{F})$ as in \eqref{eq:H_vectorValued} and then applying Algorithm \ref{alg:AS}.
When the output dimension $p$ is large, we may also seek an $s$-dimensional output subspace $\range(\matU_s)\subset\R^p$, $\matU_s\in\R^{p\times s}$,  that accurately captures the solution manifold $\mathcal{F}(\mathcal{X})=\{\mathcal{F}(x):x\in\mathcal{X}\}$.
This is a central task in projection-based model order reduction (MOR), where the proper orthogonal decomposition (POD) and the reduced basis method are two standard approaches to constructing an output basis $\matU_s\in\R^{p\times s}$ from snapshots of $\mathcal{F}$~\cite{benner2015survey}.
These output dimension reduction methods, however, are blind to input dimension reduction.
The following corollary, based on the work of~\citet{chen2025coupled}, shows how the Jacobian of $\mathcal{F}$ can be used to select the input and output subspaces jointly.

\begin{corollary}[Coupled input--output dimension reduction]\label{cor:AS_input_output}\!\!\!\!
Assume that the hypotheses of Corollary~\ref{cor:AS_vector_valued} hold.
Then for every rank-$m$ matrix $\matV_m\in\R^{d\times m}$ and every rank-$s$ matrix $\matU_s\in\R^{p\times s}$  we have
\begin{equation}\label{eq:AS_ext_coupled}
 e_{\matM}(\matV_m,\matU_s,\mathcal{F})
 \leq \Omega\,\mathcal{R}_{\Sigma,\matM}(\matV_m,\matU_s,\mathcal{F}),
\end{equation}
where
\begin{align}
 e_{\matM}(\matV_m,\matU_s,\mathcal{F})
 &=\inf_{\substack{h:\R^m\to\R^s \\  v_\perp\in\R^p }} \label{eq:AS_input_output}
 \E\left[
 \big\|\mathcal{F}(X)-\left(\matU_s h(\matV_m^\top X)+v_\perp\right)\big\|_{\matM}^2
 \right],\\
 \mathcal{R}_{\Sigma,\matM}(\matV_m,\matU_s,\mathcal{F})
 &=\trace\!\left(\Sigma\bigl(\matI_d-\Pi^{\Sigma}_{\range(\matV_m)}\bigr) \matH_{\matM}(\mathcal{F},\matU_s)\right),\\
%
%   \mathcal{R}_{\Sigma,\matM}(\matV_m,\matU_s,\mathcal{F})
%  &=\trace\!\left(\Sigma\bigl(\matI_d-\Pi^{\Sigma}_{\range(\matV_m)}\bigr) \matH_{\matM}(\mathcal{F},\matU_s)\right) \nonumber\\
%  &\qquad\; +\trace\!\left(\Sigma\bigl(\matH_{\matM}(\mathcal{F})-\matH_{\matM}(\mathcal{F},\matU_s)\bigr)\right)
%
 \matH_{\matM}(\mathcal{F},\matU_s) & = \E\left[\linear_{\!\mathcal{F}}(X)^\top \,  \Big(\matM \, \Pi^{\matM}_{\range(\matU_s)}\Big)  \, \linear_{\!\mathcal{F}}(X)\right]. \label{eq:H_coupled}
\end{align}
% and
% \begin{equation}\label{eq:H_coupled}
%  \matH_{\matM}(\mathcal{F},\matU_s) = \E\left[\linear_{\!\mathcal{F}}(X)^\top \,  \Big(\matM \, \Pi^{\matM}_{\range(\matU_s)}\Big)  \, \linear_{\!\mathcal{F}}(X)\right]
% \end{equation}
\end{corollary}

\begin{proof}
The result follows from applying Corollary \ref{cor:AS_vector_valued} by replacing $\matM $ with $\matM \, \Pi^{\matM}_{\range(\matU_s)}$.
%Since $\Pi^{\matM}_{\range(\matU_s)}$ is an $\matM$-orthogonal projector, the error splits into the error of $\Pi^{\matM}_{\range(\matU_s)}\mathcal F$ and that of $(\matI_p-\Pi^{\matM}_{\range(\matU_s)})\mathcal F$. Applying Corollary~\ref{cor:AS_vector_valued} to the former with $\matM\Pi^{\matM}_{\range(\matU_s)}$ in place of $\matM$, and to the latter with $\matM(\matI_p-\Pi^{\matM}_{\range(\matU_s)})$ in place of $\matM$ and without input features, gives the result.
\end{proof}

% is the output diagnostic matrix.
% Thus, applying Algorithm~\ref{alg:AS} with diagnostic matrix $\matH_{\Sigma}(\mathcal{F},\matV_s)$ permits to identify the output basis $\matU_s$ for a given input basis $\matV_s$. When both bases $\matV_m$ and $\matU_s$ are unknown, the coupled method proposed in \cite{chen2025coupled} alternates between these basis identification $\matV_m^{k} \rightarrow \matU_s^{k} \rightarrow \matV_m^{k+1}\rightarrow\hdots$, where each update applies Algorithm~\ref{alg:AS} with the appropriate diganostic matrix.

Corollary~\ref{cor:AS_input_output} can be used to select an input basis $\matV_m$ for a prescribed output basis $\matU_s$, or vice versa. For example, suppose that $\matU_s$ has $\matM$-orthonormal columns and defines the outputs of interest $Y_s:=\matU_s^\top\mathcal{F}(X)$. Applying Algorithm~\ref{alg:AS} with the diagnostic matrix $\matH_{\matM}(\mathcal{F},\matU_s)$ from \eqref{eq:H_coupled} selects the input features $\matV_m^\top X$ that minimize the AS bound for predicting $Y_s$. Conversely, if the input features $\matV_m^\top X$ are prescribed, we can identify output directions that are sensitive to the retained inputs.
To see this, we note that basic algebraic manipulations give
$$
\begin{aligned}
 \mathcal{R}_{\Sigma,\matM}(\matV_m,\matU_s,\mathcal{F})
 &=
 \mathcal{R}_{\Sigma}\bigl(\matV_m,\matH_{\matM}(\mathcal{F})\bigr)
 +
 \trace\!\left(
   \matM\bigl(\matI_p-\Pi^{\matM}_{\range(\matU_s)}\bigr)
   \matH_{\Sigma}(\mathcal{F},\matV_m)
 \right) ,
\end{aligned}
$$
where
$$
 \matH_{\Sigma}(\mathcal{F},\matV_m)
 =
 \E\!\left[
   \linear_{\!\mathcal{F}}(X)\,\left(\Sigma\Pi^{\Sigma}_{\range(\matV_m)} \right) \,
   \linear_{\!\mathcal{F}}(X)^\top
 \right],
$$
is the output diagnostic matrix.
In this expression of $\mathcal{R}_{\Sigma,\matM}(\matV_m,\matU_s,\mathcal{F})$, only the second term depends on $\matU_s$. Thus, for fixed $\matV_m$, we obtain an output basis that minimizes the bound by applying Algorithm~\ref{alg:AS} with diagnostic matrix $\matH_{\Sigma}(\mathcal{F},\matV_m)$ and metric $\matM$.
When both bases $\matV_m$ and $\matU_s$ are unknown, the coupled method of \citet[Algorithm~1]{chen2025coupled} alternates between the optimizations $\matV_m^{k} \rightarrow \matU_s^{k} \rightarrow \matV_m^{k+1}\rightarrow\hdots$,  where each update minimizes the bound over one subspace while holding the other fixed.

\subsection{Approximating the active subspace matrix}\label{sec:AS_approx}

In practice, the AS method requires computing the diagnostic matrix $\matH(f)=\E[\nabla f(X)\nabla f(X)^\top]$.
Two complementary strategies are commonly employed: a sample-based approximation and a surrogate-based approximation.

First, the \emph{empirical active subspace} replaces the expectation in $\matH(f)$ with the sample-based estimate
\begin{equation}\label{eq:H_ActiveSubspaceEmpirical}
     \widehat{\matH}_N(f) = \frac{1}{N}\sum_{i=1}^{N}
    \nabla f(X^{(i)})\nabla f(X^{(i)})^\top,
\end{equation}
where $X^{(1)},\hdots,X^{(N)}$ are independent copies of $X\sim\mu$.
%Under Assumption \ref{ass:qoi_assumption}, this estimator is well defined.
%
Condition~(Q1) of Assumption~\ref{ass:qoi_assumption} controls the moments of this estimator. With $\Sigma=\precmat_{\smash{0}}^{-1}$, it gives $\|\Sigma^{1/2}\nabla f(x)\|_2\leq C\e^{M(x)}$, so that $\matH(f)$ and the fourth moment $\E[\|\Sigma^{1/2}\nabla f(X)\|_2^4]$ used below are finite whenever $\E[\e^{4M(X)}]<\infty$.
For $\mu$ satisfying the Poincar\'e inequality, this holds for every Lipschitz function $M$ if the tails of $\mu$ are lighter than exponential (cf.~Remark~\ref{rem:exp_integrability_tail}), whereas exponential tails require a restriction on the Lipschitz constant $L_M$ of $M$ (cf.~Proposition~\ref{prop:PI_exp_integrability}).
The central question is how many samples $N$ are needed either (i) to ensure that the estimated AS approximates the true AS or (ii), more pragmatically, to nearly minimize the AS bound in \eqref{eq:ASBound}.
These two distinct objectives also arise in the non-asymptotic analysis of \emph{empirical PCA} (see Remarks~\ref{rmk:ASasGradientPCA} and~\ref{rmk:ASasPCA}), where they correspond to the eigenspace recovery \cite{yu2015useful} and to the control of the reconstruction error \cite{reiss2020nonasymptotic}, respectively.
Regarding (i), non-asymptotic bounds on the distance between the true and estimated AS are established in~\citet{constantine2014computing} and refined in~\citet{holodnak2018probabilistic}. These results require a spectral gap $\lambda_m>\lambda_{m+1}$: without this separation, the true AS is not even uniquely defined, as the eigenvalue problem~\eqref{eq:AS_eigenvalue} has no unique $m$-dimensional dominant eigenspace.
Regarding (ii), such a spectral gap is not necessary because the objective is to control the value of the AS bound rather than to identify a particular minimizing subspace. An early analysis was proposed in \citet[Proposition~3.1]{zahm2022certified} in the context of Bayesian inverse problems (see Section \ref{sec:inverse}). Under a sub-Gaussianity assumption on $\nabla f(X)$, their argument yields multiplicative quasi-optimality of the empirical
reconstruction criterion with high probability. More recently, \citet{nobile2026sample} introduces an importance-sampling estimator of $\matH(f)$, with a sampling density and corresponding weights depending on a regularized inverse Christoffel function associated with $\nabla f(X)$. The resulting analysis yields quasi-optimality bounds that improve sample-complexity estimates and also motivate the use of importance sampling to estimate $\matH(f)$.

Second, the \emph{surrogate-based active subspace} replaces $f$ by a differentiable surrogate $\widetilde f$ and approximates $\matH(f)$ by
\begin{equation}\label{eq:H_ActiveSubspaceSurrogate}
    \matH(\widetilde f) = \E \left[\nabla\widetilde f(X) \nabla\widetilde f(X)^\top\right] .
\end{equation}
Typically, $\widetilde f=\widetilde f_K$ is fitted to $K$ function evaluations $\{(X^{(i)},f(X^{(i)}))\}_{i=1}^{K}$ using, for example, sparse polynomial chaos expansions~\cite{navaneeth2022surrogate,yang2016enhancing}, radial-basis-function kernel regression~\cite{ma2020support}, or Gaussian-process models \cite{namura2017kriging,palar2017exploiting,wycoff2021sequential,breaz2026new}.
This approach is particularly attractive when gradients are expensive or unavailable, as with simulation codes lacking adjoint sensitivities or automatic differentiation, or when only a collection of input--output observations $\{(X^{(i)},Y^{(i)})\}_{i=1}^{K}$ is available, for which the function $f$ is implicitly defined as $f(x)=\E[Y|X=x]$.

However, this raises a ``chicken-and-egg'' problem: the AS is sought to facilitate surrogate construction, yet (sufficiently accurate) surrogate gradients are needed to estimate the AS via \eqref{eq:H_ActiveSubspaceSurrogate}.
For polynomial surrogates, \citet{yang2016enhancing} alternates between sparse polynomial fitting and AS-based coordinate rotations, while the related approach of \citet{tsilifis2019compressive} alternates between sparse fitting and direct optimization of the input projection.
For GP surrogates, \citet{breaz2026new} iteratively updates the AS and refits the surrogate in the resulting coordinates, whereas \citet{wycoff2021sequential} develops sequential sampling strategies that select new evaluation points to improve AS estimation (and not necessarily the surrogate itself). Related developments use GP-based sensitivity estimates to rotate and rescale inputs before constructing local surrogates~\cite{wycoff2022sensitivity}, or combine additive and AS-based GP models to capture complementary structures in high-dimensional functions~\cite{binois2024combining}.

It is worth mentioning here the gradient-based kernel dimension reduction (gKDR) developed independently around the same time as the early AS literature in \citet{fukumizu2014gradient}. For a scalar response $Y\in\R$ and a linear kernel on the output space, gKDR reduces to the empirical AS with diagnostic matrix $\widehat{\matH}_N(\widetilde f_K)$ formed from the gradients of a kernel ridge regression surrogate $\widetilde f_K$ evaluated at the same $N=K$ training points.

Combining the empirical and surrogate-based approaches described above naturally leads to the \emph{multifidelity active subspace}. The idea is to use inexpensive low-fidelity gradients $\nabla\widetilde f$ to reduce the number of high-fidelity gradient evaluations $\nabla f$ needed to estimate $\matH(f)$. An early formulation~\cite{lam2020multifidelity} exploits the identity $\matH(f)=\matH(\widetilde f)  +\E[\nabla f(X)\nabla f(X)^\top  -\nabla\widetilde f(X)\nabla\widetilde f(X)^\top ]$ to construct the unbiased control-variate estimator
\begin{equation}\label{eq:H_ActiveSubspaceMultifidelity}
  \widehat{\matH}_{N,M}^{\mathrm{MF}}(f,\widetilde f)
  =\widehat{\matH}_N(\widetilde f)
  + \frac{1}{M}\sum_{i=1}^{M}\left\{ \nabla f({X'}^{(i)})\nabla f({X'}^{(i)})^\top
        -\nabla\widetilde f({X'}^{(i)}) \nabla\widetilde f({X'}^{(i)})^\top
    \right\},
\end{equation}
where $\widehat{\matH}_N(\widetilde f)$ is defined as in \eqref{eq:H_ActiveSubspaceEmpirical}, and ${X'}^{(1)},\ldots,{X'}^{(M)}$ are independent samples from $\mu$, independent of those used in $\widehat{\matH}_N(\widetilde f)$. This estimator requires $M$ high-fidelity and $N+M$ low-fidelity gradient evaluations. Choosing $N$ and $M$ therefore involves balancing evaluation costs and variance contributions to minimize the estimation error of $\matH(f)$ for a given computational budget.
\citet{lam2020multifidelity} establish non-asymptotic controls on the AS bound (point (ii) above), with sample complexity governed by the effective rank of $\matH(f)$ and the accuracy of the low-fidelity gradients.
More recently, \citet{nobile2026multilevel} develop a multilevel strategy: rather than estimating a single AS matrix through a multifidelity correction, the authors construct separate active subspaces for successive model differences and combine polynomial approximations built in each subspace.

Whether $\matH(f)$ is approximated using \eqref{eq:H_ActiveSubspaceEmpirical}, \eqref{eq:H_ActiveSubspaceSurrogate}, or \eqref{eq:H_ActiveSubspaceMultifidelity}, the following lemma bounds the loss of optimality caused by minimizing the resulting approximate AS bound.

\begin{lemma}[Quasi-optimality bounds]\label{lem:QuasiOptimality_hatH}
    Let $\Sigma,\matH,\widehat\matH\in\R^{d\times d}$ be three symmetric matrices with $\Sigma\succ0$ and $\matH,\widehat\matH\succeq0$. For any $1\leq m<d$, we consider
    \begin{equation}\label{eq:QuasiOptimality_hatVm}
     \widehat\matV_m
    \in
    \argmin_{\matV_m\in\R^{d\times m}}
    \mathcal{R}_{\Sigma}(\matV_m,\widehat\matH)
    \qquad\text{and}\qquad
    \matV_m^\star
    \in
    \argmin_{\matV_m\in\R^{d\times m}}
    \mathcal{R}_{\Sigma}(\matV_m,\matH),
    \end{equation}
    where we recall that $\mathcal{R}_{\Sigma}(\matV_m,\matH)=\trace(\Sigma\matH)-\trace(\Sigma\Pi^{\Sigma}_{\range(\matV_m)}\matH)$, with $\Pi^{\Sigma}_{\range(\matV_m)}=\matV_m(\matV_m^\top\Sigma\matV_m)^{-1}\matV_m^\top\Sigma$ being the $\Sigma$-orthogonal projector onto $\range(\matV_m)$.
    Let
    \begin{align*}
    \mathcal{E}_{\mathrm{F}}
    &=
    \|\Sigma^{1/2}(\matH-\widehat\matH)\Sigma^{1/2}\|_{\mathrm{F}},\\
    \mathcal{E}_{\mathrm{sp}}
    &=
    \|\Sigma^{1/2}(\matH-\widehat\matH)\Sigma^{1/2}\|_{\mathrm{sp}},\\
    \mathcal{E}_{\mathrm{sp}}'  &=    \|\matH^{-1/2}(\matH-\widehat\matH)\matH^{-1/2}\|_{\mathrm{sp}} \\
    \mathcal{E}_{\mathrm{sp}}'(\lambda)  &=    \| \matH_\lambda^{-1/2}(\matH-\widehat\matH)\matH_\lambda^{-1/2}\|_{\mathrm{sp}} ,
    \end{align*}
    where $\matH_\lambda= \matH+\lambda\Sigma^{-1}$ for some parameter $\lambda\geq0$. For $\mathcal{E}_{\mathrm{sp}}'=\mathcal{E}_{\mathrm{sp}}'(0)$ to be well defined, we shall assume that $\matH$ is invertible.
    %Here, $\|\matA\|_\mathrm{F}=\trace(\matA\matA^\top)^{1/2}$ is the Fobenius norm and $\|\matA\|_\mathrm{sp} = \sup\{\|\matA v\|_2 :  v\in\R^d, \|v\|_2=1\}$ the spectral norm.
    Then the following inequalities hold
    \begin{align}
    \mathcal{R}_{\Sigma}(\widehat\matV_m,\matH) &\leq \mathcal{R}_{\Sigma}(\matV_m^\star,\matH) +2\sqrt{m}\mathcal{E}_{\mathrm{F}}, \label{eq:QuasiOptimality_F}\\
    \mathcal{R}_{\Sigma}(\widehat\matV_m,\matH)  &\leq \mathcal{R}_{\Sigma}(\matV_m^\star,\matH)  +2m\mathcal{E}_{\mathrm{sp}}, \label{eq:QuasiOptimality_SP}\\
    \mathcal{R}_{\Sigma}(\widehat\matV_m,\matH) &\leq \left(\frac{1+\mathcal{E}_{\mathrm{sp}     }'}{1-\mathcal{E}_{\mathrm{sp}     }'}\right) \mathcal{R}_{\Sigma}(\matV_m^\star,\matH), \label{eq:QuasiOptimality_SP_CDR} \\
    \mathcal{R}_{\Sigma}(\widehat\matV_m,\matH) &\leq \left( \frac{1+2\mathcal{E}_{\mathrm{sp}}'(\lambda)}{1-4\mathcal{E}_{\mathrm{sp}}'(\lambda)} \right) \mathcal{R}_{\Sigma}(\matV_m^\star,\matH)
+ \frac{6\mathcal{E}_{\mathrm{sp}}'(\lambda)}{1-4\mathcal{E}_{\mathrm{sp}}'(\lambda)}\,m\lambda,  \label{eq:QuasiOptimality_Fabio}
    \end{align}
    where, for \eqref{eq:QuasiOptimality_SP_CDR}, we assume  $\mathcal{E}_{\mathrm{sp}     }'<1$ and, for
    \eqref{eq:QuasiOptimality_Fabio}, we assume
    $\mathcal{E}_{\mathrm{sp}}'(\lambda)<1/4$.

\end{lemma}

The proof is given at the end of this section. Lemma \ref{lem:QuasiOptimality_hatH} gives four quasi-optimality estimates based on different measures of the error in approximating $\matH(f)$.
This list is not exhaustive; see, for example, \citet[Proposition~2.2]{reiss2020nonasymptotic}, which includes a quasi-optimality estimate that exploits a spectral gap $\lambda_m>\lambda_{m+1}$.
In the rest of this subsection, we focus on the Monte Carlo estimator $\widehat\matH_N(f)$ defined in \eqref{eq:H_ActiveSubspaceEmpirical}. To simplify the notation, we write
$$
g(X)=\Sigma^{1/2}\nabla f(X),
\qquad
\matA=\E[g(X)g(X)^\top]
=\Sigma^{1/2}\matH(f)\Sigma^{1/2}.
$$

Controlling the Frobenius error $\mathcal{E}_{\mathrm{F}}$ is convenient for Monte Carlo estimation. As noted in \citet{cui2022unified}, independence of the samples gives $\E[\mathcal{E}_{\mathrm{F}}^2]=V_{\mathrm{F}}/N$, where
$V_{\mathrm{F}}=\E[\|g(X)g(X)^\top-\matA\|_{\mathrm{F}}^2]
=\E[\|g(X)\|_2^4]-\|\matA\|_{\mathrm{F}}^2$.
Combining \eqref{eq:QuasiOptimality_F} with the Cauchy--Schwarz inequality $\E[\mathcal{E}_{\mathrm{F}}]\leq \E[\mathcal{E}_{\mathrm{F}}^2]^{1/2}$ therefore yields
$$
\E\!\left[
\mathcal{R}_{\Sigma}(\widehat\matV_m,\matH(f))
\right]
\leq
\mathcal{R}_{\Sigma}(\matV_m^\star,\matH(f))
+
2\sqrt{\frac{mV_{\mathrm{F}}}{N}},
$$
where the expectation is taken over the samples in \eqref{eq:H_ActiveSubspaceEmpirical}; see \citet[Theorem~4.2]{cui2022unified}. Thus, the expected excess AS bound decays as $N^{-1/2}$ whenever $\E[\|g(X)\|_2^4]<\infty$.
For $\mathcal{R}_m^\star:=\mathcal{R}_{\Sigma}(\matV_m^\star,\matH(f))>0$ and $\delta>0$, it suffices to take $N\geq4mV_{\mathrm{F}}/(\delta^2(\mathcal{R}_m^\star)^2)$ to guarantee
$\E[\mathcal{R}_{\Sigma}(\widehat\matV_m,\matH(f))]
\leq(1+\delta)\mathcal{R}_m^\star$.
For example, under the fourth-moment bound
$\E[\|g(X)\|_2^4]\leq\kappa\,\E[\|g(X)\|_2^2]^2$,
we have $V_{\mathrm{F}}\leq\kappa\,\trace(\matA)^2$, so
\begin{equation}\label{eq:AS_Nsample_F}
N\geq
\frac{4\kappa m}{\delta^2}
\left(
\frac{\trace(\matA)}
{\mathcal{R}_m^\star}
\right)^2 ,
\end{equation}
is sufficient to guarantee $\E[\mathcal{R}_{\Sigma}(\widehat\matV_m,\matH(f))] \leq(1+\delta)\mathcal{R}_m^\star$. However, this sample size can be prohibitively large when $\mathcal{R}_m^\star$ is small compared with $\trace(\matA)$, which typically occurs when the spectrum of $\matA$ decays rapidly. In that case, this estimate may overstate the number of samples $N$ needed for the AS method to achieve quasi-optimality.

Controlling the spectral error $\mathcal{E}_{\mathrm{sp}}$ is a classical approach to analyzing sample covariance estimators; see, for example, \citet{vershynin2012close,adamczak2011sharp,koltchinskii2017concentration}.
A typical assumption is that $\|g(X)\|_2\leq L$ almost surely for $L<\infty$. Then, for any $\delta>0$, and any $0<\eta<1$, the matrix Bernstein inequality \cite[Theorem~6.1.1]{tropp2015introduction}, combined with \eqref{eq:QuasiOptimality_SP}, allows us to show that it suffices to take
\begin{equation}\label{eq:AS_Nsample_sp}
N\geq
\frac{L^2\log(2d/\eta)}{\delta^2}
\max\left\{
\frac{32m^2\|\matA\|_{\mathrm{sp}}}
{(\mathcal{R}_m^\star)^2},
\frac{8m\delta}{3\mathcal{R}_m^\star}
\right\} ,
\end{equation}
in order to ensure
$$
\mathbb{P}\left\{
\mathcal{R}_{\Sigma}(\widehat\matV_m,\matH(f))
\leq(1+\delta)\mathcal{R}_m^\star
\right\}
\geq1-\eta.
$$
Intrinsic-dimension refinements can further replace the dimension $d$ in \eqref{eq:AS_Nsample_sp} by the \emph{intrinsic dimension} $d_{\mathrm{eff}}=\trace(\matA)/\|\matA\|_{\mathrm{sp}}$, see \citet[Section~2.1, Theorem~2.1 and Corollary~2.2]{holodnak2018probabilistic}.
Such concentration arguments are used in \citet{constantine2014computing} and~\citet{holodnak2018probabilistic} to analyze empirical AS matrices and their eigenspaces. Nevertheless, this additive estimate can still demand many samples when $\mathcal{R}_m^\star$ is small.

Controlling the \emph{relative} spectral error $\mathcal{E}_{\mathrm{sp}}'$ directly yields the multiplicative quasi-optimality guarantee \eqref{eq:QuasiOptimality_SP_CDR}.
This approach was developed in \citet{zahm2022certified} for Bayesian inverse problems, see Section \ref{sec:inverse} below, but also applies in the context of active subspaces. Assume that $\matA$ is invertible and that there exists a constant $G>0$ such that
$
\|u^\top g(X)\|_{\psi_2}
\leq
G\sqrt{u^\top\matA u}
\text{ for all }u\in\R^d,
$
where $\|Z\|_{\psi_2}:=\sup_{p\geq1}(\E[|Z|^p])^{1/p}/\sqrt{p}$ denotes the sub-Gaussian norm.
This assumption controls the tails of every directional component relative to its second moment, enabling concentration of the empirical matrix relative to $\matA$; see \citet[Theorem~5.39]{vershynin2012introduction}.
In particular, for any $0<\delta,\eta<1$, \citet[Proposition~3.1]{zahm2022certified} yields
$$
\mathbb{P}\left\{
\mathcal{R}_{\Sigma}(\widehat\matV_m,\matH(f))
\leq
\frac{1+\delta}{1-\delta}\mathcal{R}_m^\star
\right\}
\geq1-\eta,
$$
provided
\begin{equation}\label{eq:AS_Nsample_spPrime}
N\geq
\Omega d\,\frac{G^4\log(2/\eta)}{\delta^2},
\end{equation}
where $\Omega>0$ is numerical constant.
Compared to \eqref{eq:AS_Nsample_F} and \eqref{eq:AS_Nsample_sp}, the condition \eqref{eq:AS_Nsample_spPrime} has no explicit dependence on $\mathcal{R}_m^\star$ and therefore does not deteriorate as $\mathcal{R}_m^\star$ becomes small.
However, $N$ necessarily scales linearly with the ambient dimension $d$.
This is consistent with the fact that, for $\mathcal{E}_{\mathrm{sp}}' = \|\matI_d-\matH^{-1/2}\widehat\matH_N(f)\matH^{-1/2}\|_{\mathrm{sp}}<1$ to hold, one needs at least $\widehat\matH_N(f)$ to be full rank, which imposes $N\geq d$ samples.
Thus, this approach does not apply when only $N\ll d$ samples are available.

Controlling the \emph{regularized} relative spectral error $\mathcal{E}_{\mathrm{sp}}'(\lambda)$ was recently proposed in \citet{nobile2026sample}, where the authors establish multiplicative quasi-optimality guarantees that can hold with $N\ll d$.
Compared with controlling the unregularized relative error $\mathcal{E}_{\mathrm{sp}}'$, the regularization allows larger approximation errors of $\matH(f)$ in directions associated with eigenvalues below $\lambda$. The first key idea is to choose $\lambda=\lambda_m:=\mathcal{R}_m^\star/m$, in which case \eqref{eq:QuasiOptimality_Fabio} becomes
\begin{equation}\label{eq:QuasiOptimality_Fabio_Lambdam}
\mathcal{R}_{\Sigma}(\widehat\matV_m,\matH(f))
\leq
\frac{1+8\mathcal{E}_{\mathrm{sp}}'(\lambda_m)}
     {1-4\mathcal{E}_{\mathrm{sp}}'(\lambda_m)}
\mathcal{R}_m^\star.
\end{equation}
Therefore it suffices to construct an estimator for $\matH(f)$ that satisfies $\mathcal{E}_{\mathrm{sp}}'(\lambda_m)\leq\delta/16$ to obtain the quasi-optimality factor $(1+\delta)/(1-\delta)$.
The second key idea is to use importance sampling to estimate $\matH(f)$. Given an importance measure $\rho\gg\mu$, define the importance weight $w=\d\mu/\d\rho$ and the unbiased estimator
$$
\widehat{\matH}_N^w(f)
=
\frac1N\sum_{i=1}^N
w(Y^{(i)})
\nabla f(Y^{(i)})\nabla f(Y^{(i)})^\top,
\qquad
Y^{(1)},\hdots,Y^{(N)}
\overset{\mathrm{iid}}{\sim}\rho.
$$
Under the assumption that $w(Y)\|(\matA+\lambda_m\matI_d)^{-1/2}g(Y)\|_2^2\leq L_{\lambda_m}^w$ almost surely for $Y\sim\rho$, the matrix Bernstein inequality in \citet[Lemma~3.1]{nobile2026sample} shows that, for any $0<\delta,\eta<1$, the condition
\begin{equation}\label{eq:AS_Nsample_spPrime_Fabio}
N\geq
\Omega\,
\frac{\max\{1,L_{\lambda_m}^w\}}{\delta^2}
\log\!\left(\frac{2(1+2m)}{\eta}\right)
\end{equation}
ensures $\mathcal{E}_{\mathrm{sp}}'(\lambda_m)\leq\delta/16$ with probability at least $1-\eta$, where $\Omega>0$ is a sufficiently large universal numerical constant.
Consequently, the AS computed from $\widehat{\matH}_N^w(f)$ satisfies $\mathcal{R}_{\Sigma}(\widehat\matV_m,\matH(f))
\leq\frac{1+\delta}{1-\delta}\mathcal{R}_m^\star$ with the same probability.

Note that the sufficient sample size \eqref{eq:AS_Nsample_spPrime_Fabio} depends on the importance weights through $L_{\lambda_m}^w$. For ordinary Monte Carlo ($w=1$), the assumption $\|g(X)\|_2\leq L$ allows us to take $L_{\lambda_m}^w=mL^2/\mathcal{R}_m^\star$, which can still lead to a large sample requirement when $\mathcal{R}_m^\star$ is small.
By contrast, the importance measure
$$
\d\rho_{\lambda_m}^\star(y)
=
\frac{\|(\matA+\lambda_m\matI_d)^{-1/2}g(y)\|_2^2}
{Z(\lambda_m)}
\,\d\mu(y),
$$
with $Z(\lambda_m)=\E[\|(\matA+\lambda_m\matI_d)^{-1/2}g(X)\|_2^2] =\trace(\matA(\matA+\lambda_m\matI_d)^{-1})$, is an optimal choice in the sense that the corresponding weight $w^\star_{\lambda_m}$ minimizes $L_{\lambda_m}^w$.
Indeed, with this choice,
$w^\star_{\lambda_m}(Y)\|(\matA+\lambda_m\matI_d)^{-1/2}g(Y)\|_2^2=Z(\lambda_m)$ is almost surely constant, so one may take $L_{\lambda_m}^{w^\star}=Z(\lambda_m)\leq2m$.
It therefore suffices to take
$$
N\geq
\frac{2\Omega m}{\delta^2}
\log\!\left(\frac{2(1+2m)}{\eta}\right).
$$
This sample requirement is independent of the ambient dimension $d$ and of $\mathcal{R}_m^\star$.
Although the ideal importance measure $\rho_{\lambda_m}^\star$ depends on the unknown $\matA$ and $\lambda_m$, which limits its practical use, it provides a benchmark for alternatives to plain Monte Carlo estimates of $\matH(f)$ and opens the way to further research on practical, adaptive sampling strategies.

\begin{proofof}{Lemma \ref{lem:QuasiOptimality_hatH}}
For any $\matV_m\in\R^{d\times m}$, we let $\matU_m=\Sigma^{1/2}\matV_m(\matV_m^\top\Sigma\matV_m)^{\dagger/2}$.
By construction, $\matU_m$ has orthonormal columns, $\matU_m^\top\matU_m=\matI_m$, and we have
$$
\mathcal{R}_{\Sigma}(\matV_m,\matH)
=
\trace\bigl((\matI_d-\matU_m\matU_m^\top)\matA\bigr),
\qquad
\matA=\Sigma^{1/2}\matH\Sigma^{1/2}.
$$
Define $\matU_m^\star$ and $\widehat\matU_m$ similarly from $\matV_m^\star$ and $\widehat\matV_m$, and let
$$
\Pi^\star=\matU_m^\star(\matU_m^\star)^\top,
\qquad
\widehat\Pi=\widehat\matU_m(\widehat\matU_m)^\top,
\qquad
\matE=\Sigma^{1/2}(\matH-\widehat\matH)\Sigma^{1/2}.
$$
By \eqref{eq:QuasiOptimality_hatVm}, we have
\begin{equation}\label{eq:QuasiOptimality_comparison}
0\leq \mathcal{R}_{\Sigma}(\widehat\matV_m,\matH)
-\mathcal{R}_{\Sigma}(\matV_m^\star,\matH)
\leq\trace((\Pi^\star-\widehat\Pi)\matE).
\end{equation}
%
%\todo{this list is changed as descriptions paragraph-by-paragraph.}
%
%\begin{itemize}
%\item
To show \eqref{eq:QuasiOptimality_F}, a Cauchy--Schwarz inequality gives
\[
|\trace((\Pi^\star-\widehat\Pi)\matE)|
\leq
(\|\Pi^\star\|_{\mathrm F}+\|\widehat\Pi\|_{\mathrm F})
\|\matE\|_{\mathrm F}
=2\sqrt m\,\mathcal{E}_{\mathrm F}.
\]
Together with \eqref{eq:QuasiOptimality_comparison}, this yields \eqref{eq:QuasiOptimality_F}.
Inequality \eqref{eq:QuasiOptimality_SP} is shown similarly via
\begin{align*}
|\trace((\Pi^\star-\widehat\Pi)\matE)|
&\leq|\trace(\Pi^\star\matE)|
     +|\trace(\widehat\Pi\matE)|\\
&\leq
\|\matE\|_{\mathrm{sp}}
\bigl(\trace(\Pi^\star)+\trace(\widehat\Pi)\bigr)
=2m\mathcal{E}_{\mathrm{sp}},
\end{align*}
where the last inequality follows from $-\|\matE\|_{\mathrm{sp}}\matI_d \preceq\matE\preceq \|\matE\|_{\mathrm{sp}}\matI_d$.

To show \eqref{eq:QuasiOptimality_SP_CDR},
the definition of $\mathcal{E}_{\mathrm{sp}     }'$ gives
$
(1-\mathcal{E}_{\mathrm{sp}     }')\matH
\preceq\widehat\matH
\preceq(1+\mathcal{E}_{\mathrm{sp}     }')\matH,
$
which implies
$$
(1-\mathcal{E}_{\mathrm{sp}     }')
\mathcal{R}_{\Sigma}(\matV_m,\matH)
\leq\mathcal{R}_{\Sigma}(\matV_m,\widehat\matH)
\leq(1+\mathcal{E}_{\mathrm{sp}     }')
\mathcal{R}_{\Sigma}(\matV_m,\matH).
$$
for any $\matV_m$. Assuming $\mathcal{E}_{\mathrm{sp}     }'<1$ gives
$$
  \mathcal{R}_{\Sigma}(\widehat\matV_m,\matH)
     \leq \frac{\mathcal{R}_{\Sigma}(\widehat\matV_m,\widehat\matH)}      {1-\mathcal{E}_{\mathrm{sp}     }'}
     \leq\frac{\mathcal{R}_{\Sigma}(\matV_m^\star,\widehat\matH)}  {1-\mathcal{E}_{\mathrm{sp}     }'}
     \leq \frac{1+\mathcal{E}_{\mathrm{sp}     }'}
     {1-\mathcal{E}_{\mathrm{sp}     }'} \mathcal{R}_{\Sigma}(\matV_m^\star,\matH),
$$
which proves \eqref{eq:QuasiOptimality_SP_CDR}.

To show \eqref{eq:QuasiOptimality_Fabio}, consider the
eigendecomposition $\matA=\sum_{i=1}^d\lambda_i u_i u_i^\top$
and define
\[
\Pi_\lambda
=\sum_{\substack{i\in\{1,\ldots,d\}\\ \text{s.t. }\lambda_i>\lambda}}
u_i u_i^\top,
\quad
\Pi_\lambda^\perp=\matI_d-\Pi_\lambda,
\quad
\matA_{>\lambda}=\Pi_\lambda\matA\Pi_\lambda
=\sum_{\substack{i\in\{1,\ldots,d\}\\ \text{s.t. }\lambda_i>\lambda}}
\lambda_i u_i u_i^\top.
\]
Expanding
$\matE=(\Pi_\lambda+\Pi_\lambda^\perp)
\matE(\Pi_\lambda+\Pi_\lambda^\perp)$
and using that $\Pi^\star = \sum_{i=1}^m u_iu_i^\top$ commutes with
$\Pi_\lambda$ and $\Pi_\lambda^\perp$ gives
\begin{align*}
&|\trace((\Pi^\star-\widehat\Pi)\matE)| \\
&=\left|
\trace\left((\Pi^\star-\widehat\Pi)
(\Pi_\lambda\matE\Pi_\lambda
+\Pi_\lambda^\perp\matE\Pi_\lambda^\perp)\right)
-2\trace\left(\widehat\Pi\Pi_\lambda\matE\Pi_\lambda^\perp\right)
\right| \\
&\leq \underbrace{|\trace((\Pi^\star-\widehat\Pi)\Pi_\lambda\matE\Pi_\lambda)|}_{(a)} +
 \underbrace{|\trace((\Pi^\star-\widehat\Pi) \Pi_\lambda^\perp\matE\Pi_\lambda^\perp)| }_{(b)} +\underbrace{2|\trace(\widehat\Pi\Pi_\lambda\matE\Pi_\lambda^\perp)|}_{(c)}.
\end{align*}
Next we bound these three terms separately. For the first term $(a)$, since $\Sigma^{1/2}\matH_\lambda\Sigma^{1/2} =\matA+\lambda\matI_d$, we have by definition of $\mathcal{E}_{\mathrm{sp}}'(\lambda)$ that
\[
-\mathcal{E}_{\mathrm{sp}}'(\lambda)
 (\matA+\lambda\matI_d)
\preceq\matE\preceq
\mathcal{E}_{\mathrm{sp}}'(\lambda)
 (\matA+\lambda\matI_d).
\]
By construction, we have $\matA_{>\lambda}\succeq \lambda\Pi_\lambda$ so that $\Pi_\lambda(\matA+\lambda\matI_d)\Pi_\lambda \preceq2\matA_{>\lambda}$ and then
\[
-2\mathcal{E}_{\mathrm{sp}}'(\lambda)\matA_{>\lambda}
\preceq\Pi_\lambda\matE\Pi_\lambda
\preceq2\mathcal{E}_{\mathrm{sp}}'(\lambda)\matA_{>\lambda}.
\]
Taking traces against $(\matI_d-\Pi^\star)$ and $(\matI_d-\widehat\Pi)$, and using
$\matA_{>\lambda}\preceq\matA$, yields
\[
\begin{aligned}
(a)
&\leq2\mathcal{E}_{\mathrm{sp}}'(\lambda)
\bigl(\trace((\matI_d-\Pi^\star)\matA_{>\lambda})
     +\trace((\matI_d-\widehat\Pi)\matA_{>\lambda})\bigr)\\
&\leq2\mathcal{E}_{\mathrm{sp}}'(\lambda)
\bigl(\trace((\matI_d-\Pi^\star)\matA)
     +\trace((\matI_d-\widehat\Pi)\matA)\bigr)\\
&=2\mathcal{E}_{\mathrm{sp}}'(\lambda)
\bigl(\mathcal{R}_{\Sigma}(\matV_m^\star,\matH)
     +\mathcal{R}_{\Sigma}(\widehat\matV_m,\matH)\bigr).
\end{aligned}
\]
For the second term $(b)$, using
$\Pi_\lambda^\perp(\matA+\lambda\matI_d)\Pi_\lambda^\perp
\preceq2\lambda\Pi_\lambda^\perp$ gives $\|\Pi_\lambda^\perp\matE\Pi_\lambda^\perp\|_{\mathrm{sp}} \leq2\lambda\mathcal{E}_{\mathrm{sp}}'(\lambda)$.
Consequently,
\[
\begin{aligned}
(b)
&\leq2\lambda\mathcal{E}_{\mathrm{sp}}'(\lambda)
\bigl(\trace(\Pi^\star\Pi_\lambda^\perp)
     +\trace(\widehat\Pi\Pi_\lambda^\perp)\bigr)
     \leq4m\lambda\mathcal{E}_{\mathrm{sp}}'(\lambda).
\end{aligned}
\]
For the third term $(c)$, we write
\begin{align*}
(c)
&=2\left|\trace\left(
\left(\Pi_\lambda^\perp\widehat\Pi\matA_{>\lambda}^{1/2}\right)
\left(\matA_{>\lambda}^{\dagger/2} \Pi_\lambda\matE\Pi_\lambda^\perp\right)
\right)\right|\\
&\leq2
\|\Pi_\lambda^\perp\widehat\Pi
  \matA_{>\lambda}^{1/2}\|_*
\|\matA_{>\lambda}^{\dagger/2}
  \Pi_\lambda\matE\Pi_\lambda^\perp\|_{\mathrm{sp}}\\
&\leq2\sqrt m\,
\|\Pi_\lambda^\perp\widehat\Pi
  \matA_{>\lambda}^{1/2}\|_{\mathrm F}
\|\matA_{>\lambda}^{\dagger/2}
  \Pi_\lambda\matE\Pi_\lambda^\perp\|_{\mathrm{sp}},
\end{align*}
where we first used the matrix inequality $|\trace(BC)|\leq\|B\|_{*}\|C\|_{\mathrm{sp}}$, with $\|\cdot\|_*$ the nuclear norm, and then the inequality $\|B\|_{*} \leq \sqrt{\rank(B)}\|B\|_{\mathrm F}$.
To bound the first factor, since
$\Pi_\lambda^\perp\matA_{>\lambda}^{1/2}=0$, we have
\begin{align*}
\|\Pi_\lambda^\perp\widehat\Pi
  \matA_{>\lambda}^{1/2}\|_{\mathrm F}
=\|\Pi_\lambda^\perp(\widehat\Pi-\matI_d)
    \matA_{>\lambda}^{1/2}\|_{\mathrm F}
\leq\|(\matI_d-\widehat\Pi)
       \matA^{1/2}\|_{\mathrm F}
&=\sqrt{\mathcal{R}_{\Sigma}(\widehat\matV_m,\matH)}.
\end{align*}
To bound the second factor, the relation $\mathcal{E}_{\mathrm{sp}}'(\lambda) = \|(\matA+\lambda\matI_d)^{-1/2}  \matE(\matA+\lambda\matI_d)^{-1/2}\|_{\mathrm{sp}}$ gives
\begin{align*}
\|\matA_{>\lambda}^{\dagger/2}
  \Pi_\lambda\matE\Pi_\lambda^\perp\|_{\mathrm{sp}}
&=\left\|
\left(\matA_{>\lambda}^{\dagger/2}\Pi_\lambda
      (\matA+\lambda\matI_d)^{1/2}\right)
\left((\matA+\lambda\matI_d)^{-1/2}
      \matE \Pi_\lambda^\perp\right)
\right\|_{\mathrm{sp}}\\
&\leq\left\|
\matA_{>\lambda}^{\dagger/2}\Pi_\lambda
      (\matA+\lambda\matI_d)^{1/2}
\right\|_{\mathrm{sp}}
\left\|
\left((\matA+\lambda\matI_d)^{-1/2}
      \matE \Pi_\lambda^\perp\right)
\right\|_{\mathrm{sp}}\\
&\leq
\|\matA_{>\lambda}^{\dagger/2}\Pi_\lambda
  (\matA+\lambda\matI_d)^{1/2}\|_{\mathrm{sp}}\,
\mathcal{E}_{\mathrm{sp}}'(\lambda)\,
\|(\matA+\lambda\matI_d)^{1/2}
  \Pi_\lambda^\perp\|_{\mathrm{sp}}\\
&\leq\sqrt2\,\mathcal{E}_{\mathrm{sp}}'(\lambda)\sqrt{2\lambda}
=2\sqrt\lambda\,\mathcal{E}_{\mathrm{sp}}'(\lambda).
\end{align*}
Putting all these together gives
\[
(c)\leq4\mathcal{E}_{\mathrm{sp}}'(\lambda)
\sqrt{m\lambda\,
      \mathcal{R}_{\Sigma}(\widehat\matV_m,\matH)}.
\]
Combining these three bounds for $(a)$, $(b)$ and $(c)$ yields
\begin{align*}
|\trace((\Pi^\star-\widehat\Pi)\matE)|
&\leq
2\mathcal{E}_{\mathrm{sp}}'(\lambda)
\bigl(\mathcal{R}_{\Sigma}(\matV_m^\star,\matH)
     +\mathcal{R}_{\Sigma}(\widehat\matV_m,\matH)\bigr)
+4m\lambda\mathcal{E}_{\mathrm{sp}}'(\lambda)\\
&\quad+
4\mathcal{E}_{\mathrm{sp}}'(\lambda)
\sqrt{m\lambda\,
      \mathcal{R}_{\Sigma}(\widehat\matV_m,\matH)}\\
&\leq
4\mathcal{E}_{\mathrm{sp}}'(\lambda)
  \mathcal{R}_{\Sigma}(\widehat\matV_m,\matH)
+2\mathcal{E}_{\mathrm{sp}}'(\lambda)
  \mathcal{R}_{\Sigma}(\matV_m^\star,\matH)
+6m\lambda\mathcal{E}_{\mathrm{sp}}'(\lambda),
\end{align*}
where the last inequality follows from $2\sqrt{xy}\leq x+y$ with $x=m\lambda$ and $y=\mathcal{R}_{\Sigma}(\widehat\matV_m,\matH)$.
By \eqref{eq:QuasiOptimality_comparison}, we obtain
$$
(1-4\mathcal{E}_{\mathrm{sp}}'(\lambda))
 \mathcal{R}_{\Sigma}(\widehat\matV_m,\matH)
 \leq
(1+2\mathcal{E}_{\mathrm{sp}}'(\lambda))
 \mathcal{R}_{\Sigma}(\matV_m^\star,\matH)
+6m\lambda\mathcal{E}_{\mathrm{sp}}'(\lambda),
$$
which, since $\mathcal{E}_{\mathrm{sp}}'(\lambda)<1/4$, gives \eqref{eq:QuasiOptimality_Fabio}.
\end{proofof}

\subsection{Tightness of the active subspace bound and quasi-optimality}\label{sec:AS_improved_bounds}

The active subspace method consists in minimizing an upper bound on the error of approximating $f(x)$ by its best ridge approximation $h(\matV_m^\top x)$. A natural question is to identify the functions $f$ for which this bound is sufficiently sharp to guarantee the quasi-optimality of the AS method.
Recall that the AS bound takes the form
\begin{equation}\label{eq:subspace_Poincare}
 e(\matV_m,f)\leq \Cp^{\mathrm{sub}}(\mu,\Sigma)\,
 \mathcal{R}_\Sigma(\matV_m,\matH(f)),
\end{equation}
where $\Cp^{\mathrm{sub}}(\mu,\Sigma)$ denotes the smallest constant for which this inequality holds for every smooth function $f$ and every matrix $\matV_m\in\R^{d\times m}$, with $0\leq m<d$ (cf.~Remark~\ref{rmk:subspace_Poincare}).
To guarantee quasi-optimality for a given $f$, it suffices to establish a \emph{reverse subspace Poincaré inequality} of the form
\begin{equation}\label{eq:reverse_subspace_Poincare}
 \mathcal{R}_\Sigma(\matV_m,\matH(f))\leq \kappa e(\matV_m,f) ,
\end{equation}
for any $\matV_m$.
Denoting by $\matV_m^{\mathrm{AS}}$ a matrix that minimizes $\matV_m\mapsto \mathcal{R}_\Sigma(\matV_m,\matH(f))$ over all rank-$m$ matrices, the inequalities \eqref{eq:subspace_Poincare} and \eqref{eq:reverse_subspace_Poincare} yield the quasi-optimality bound
\begin{equation}\label{eq:AS_class_quasi_optimality}
 e(\matV_m^{\mathrm{AS}},f)  \leq \kappa\,\Cp^{\mathrm{sub}}(\mu,\Sigma)\inf_{\matV_m}e(\matV_m,f).
\end{equation}
However, the reverse subspace Poincaré inequality \eqref{eq:reverse_subspace_Poincare} cannot hold uniformly over all functions $f\in H^1_\mu$ for some finite constant $\kappa$ independent of $f$.
Indeed, for $m=0$, \eqref{eq:reverse_subspace_Poincare} reduces to $\E[\|\nabla f(X)\|_\Sigma^2]\leq \kappa\Var(f(X))$, which fails for rapidly oscillating functions $f$ whose gradients can be arbitrarily large while $\Var_\mu(f)=1$.
It can, however, hold uniformly over suitable classes of functions.

\begin{definition}[Active subspace approximation class]\label{def:reverse_subspace_Poincare}
Let $X\sim\mu$ be a random vector in $\R^d$ and let $\Sigma\succ0$. For $\kappa\geq1/\Cp^{\mathrm{sub}}(\mu,\Sigma)$, we denote by $\mathcal{A}_\kappa(\mu,\Sigma)$ the set of all functions $f\in H^1_\mu$ which satisfy the \emph{reverse subspace Poincaré inequality}  \eqref{eq:reverse_subspace_Poincare}
for every matrix $\matV_m\in\R^{d\times m}$ with $0\leq m<d$.
\end{definition}

By construction, the AS method applied to any function $f\in \mathcal{A}_\kappa(\mu,\Sigma)$ yields the quasi-optimal result \eqref{eq:AS_class_quasi_optimality}.
The next remark illustrates what can go wrong when $f\notin \mathcal{A}_\kappa(\mu,\Sigma)$.

\begin{figure}
    \centering
   \includegraphics[width=\textwidth]{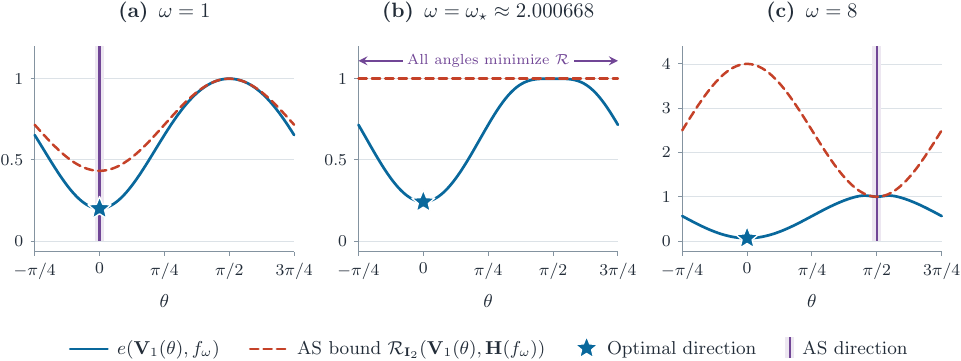}
    \caption{Approximation error (blue) and AS bound (red) for the oscillatory function $f_\omega$ of Remark~\ref{rmk:AS_wrong_direction}. The AS method selects (a) the optimal direction when $\omega<\omega_\star$, (b) becomes indifferent to all directions when $\omega=\omega_\star$ and (c) selects the worst direction when $\omega>\omega_\star$.}
    \label{fig:AS_angle_critical}
\end{figure}

\begin{remark}[When minimizing the AS bound selects the wrong direction]\label{rmk:AS_wrong_direction}
As noted in~\citet{zahm2020gradient}, a small-amplitude oscillation can dominate the gradient while contributing very little to the variance of the output. For example, let $X\sim\mu=\mathcal{N}(0,\matI_2)$, so that $\Cp^{\mathrm{sub}}(\mu,\matI_2)=1$, and consider
$$
 f_\omega(x_1,x_2)=x_1+\omega^{-1/2}\cos(\omega x_2),
$$
for some $\omega>0$.
For any direction $\matV_1(\theta)=(\cos\theta,\sin\theta)^\top$, a direct calculation gives
\begin{align*}
 e(\matV_1(\theta),f_\omega)
 &=\sin^2\theta+
 \frac{\exp(-\omega^2)}{\omega}
 \left(\cosh(\omega^2)-\cosh(\omega^2\sin^2\theta)\right),\\
 \mathcal{R}_{\matI_2}(\matV_1(\theta),\matH(f_\omega))
 &=\sin^2\theta+
 \frac{\omega}{2}(1-\exp(-2\omega^2))\cos^2\theta.
\end{align*}
These two quantities are plotted in Figure~\ref{fig:AS_angle_critical}.
Since the approximation error $e(\matV_1(\theta),f_\omega)$ is concave in $\sin^2\theta$, one readily checks that $\theta=0$ is optimal for every $\omega>0$.
However, the AS method selects this direction only for $\omega<\omega_\star$, where $\omega_\star\approx2.000668$ is the unique solution of
$$
 \frac{\omega_\star}{2}(1-\exp(-2\omega_\star^2))=1.
$$
At $\omega=\omega_\star$, the AS bound is constant with respect to $\theta$, so all directions are equally optimal with respect to this bound. For $\omega>\omega_\star$, the AS method selects $\theta=\pi/2$, which corresponds to the worst value of the approximation error $e(\matV_1(\theta),f_\omega)$.
Furthermore, the smallest constant $\kappa_\omega$ such that $f_\omega\in\mathcal{A}_{\kappa_\omega}(\mu,\matI_2)$ is given by
$$
 \kappa_\omega
 =\sup_{\theta}
 \frac{\mathcal{R}_{\matI_2}(\matV_1(\theta),\matH(f_\omega))}
 {e(\matV_1(\theta),f_\omega)}
 =\omega^2\frac{1+\exp(-\omega^2)}{1-\exp(-\omega^2)},
$$
which scales as $\kappa_\omega=\mathcal{O}(\omega^2)$ as $\omega\rightarrow\infty$.
This illustrates how the quasi-optimality guarantee \eqref{eq:AS_class_quasi_optimality} can deteriorate as the frequency of the oscillations increases.
\end{remark}

Next we discuss function spaces contained in the approximation class $\mathcal{A}_\kappa(\mu,\Sigma)$.

\begin{proposition}[Linear spaces in the AS approximation class]\label{prop:AS_linear_spaces}
Let $\mu$ be a probability distribution such that the embedding $H^1_\mu\hookrightarrow L^2_\mu$ is compact. In particular, this is satisfied under the assumptions of Proposition~\ref{prop:ASBound}.
Then, for every linear subspace $S\subseteq H^1_\mu$, we have
$$
 S\subseteq\mathcal{A}_\kappa(\mu,\Sigma)
 \quad\text{for some }\kappa<\infty
 \qquad\Leftrightarrow\qquad
 \dim(S)<\infty.
$$
\end{proposition}

\begin{proof}
Because the embedding $H^1_\mu\hookrightarrow L^2_\mu$ is compact, we have that every bounded sequence in $H^1_\mu$ admits a subsequence that converges strongly in $L^2_\mu$.
First, suppose that $S\subseteq\mathcal{A}_\kappa(\mu,\Sigma)$ for some finite $\kappa$.
Taking $m=0$ in \eqref{eq:reverse_subspace_Poincare} gives
$$
 \E[\|\nabla f(X)\|_\Sigma^2]
 \leq\kappa\Var(f(X))
 \leq\kappa\|f\|_{L^2_\mu}^2,
$$
for all $f\in S$.
Thus, every sequence in $S$ that is bounded in $L^2_\mu$ is also bounded in $H^1_\mu$ and, by compactness of the embedding $H^1_\mu\hookrightarrow L^2_\mu$, this sequence admits a subsequence that converges strongly in $L^2_\mu$. This implies that $S$ is finite-dimensional (otherwise it would contain an $L^2_\mu$-orthonormal sequence, which admits no convergent subsequence).

Conversely, suppose that $S$ is finite-dimensional.
For every $\matV_m$, let $\matT=\Sigma^{1/2}(\matI_d-\Pi^\Sigma_{\range(\matV_m)})$, so that
$$
 \matT\matV_m=0,
 \qquad
 \mathcal{R}_\Sigma(\matV_m,\matH(f))=\|\matT\nabla f\|_{L^2_\mu}^2.
$$
We proceed by contradiction.
If no finite $\kappa$ exists, there exists a sequence of functions $f_n\in S$, matrices $\matV^{(n)}_m$ with associated $\matT_n$, and smooth profiles $h_n$ such that
$$
 \|\matT_n\nabla f_n\|_{L^2_\mu}=1,
 \qquad
 \|r_n\|_{L^2_\mu} \rightarrow 0 ,
$$
where $r_n(x)=f_n(x)-h_n((\matV^{(n)}_m)^\top x)$.
Since $S$ is finite-dimensional, the sequence $(\matT_n\nabla f_n)_{n\geq1}$ lies in a finite-dimensional space and thus admits a subsequence converging in $L^2_\mu$ to some $g$ with $\|g\|_{L^2_\mu}=1$.
However, since $\matT_n\nabla f_n=\matT_n\nabla r_n$, integration by parts gives $\int g\,\phi\,\d x  =-\lim_{n\to\infty}\matT_n\int r_n\nabla\phi\,\d x=0$ for every continuously differentiable function $\phi$ with compact support.
Hence $g=0$ almost surely, contradicting $\|g\|_{L^2_\mu}=1$.
\end{proof}

Proposition~\ref{prop:AS_linear_spaces} shows that any linear space of functions contained in $\mathcal{A}_\kappa(\mu,\Sigma)$ for some finite $\kappa$ must be finite-dimensional. The next proposition identifies the smallest $\kappa$ for the space of polynomials with bounded total degree, assuming the input distribution $\mu$ is Gaussian.

\begin{proposition}[Reverse subspace Poincaré inequality for polynomials]\label{prop:AS_polynomials}
Let $\mu=\mathcal{N}(\vecm,\covmat)$ with $\vecm\in\R^d$ and $\covmat\succ0$. For any $p\in\mathbb{N}$, we consider the space of polynomials of total degree at most $p$ defined by
$$
 \mathcal{S}_p
 =\mathrm{span}\left\{x\mapsto x_1^{\alpha_1}\cdots x_d^{\alpha_d}:
 \alpha\in\mathbb{N}^d \text{ such that } \alpha_1+\cdots+\alpha_d\leq p \right\} .
$$
Then $\mathcal{S}_p\subseteq\mathcal{A}_\kappa(\mu,\covmat)$ with $\kappa=p$ being the smallest admissible constant.
As a consequence, since $\Cp^{\mathrm{sub}}(\mu,\covmat)=1$, we have that for any function $f\in\mathcal{S}_p$, any minimizer $\matV_m^{\mathrm{AS}}$ of $\matV_m\mapsto \mathcal{R}_{\covmat}(\matV_m,\matH(f))$ is quasi-optimal in the sense of
\begin{equation}\label{eq:AS_polynomials}
 e(\matV_m^{\mathrm{AS}},f)\leq p\inf_{\matV_m}e(\matV_m,f).
\end{equation}
\end{proposition}

\begin{proof}
Let $f\in\mathcal{S}_p$ and fix a rank-$m$ matrix $\matV_m$.
Up to an affine change of variables, which preserves the polynomial degree, we may assume that $X\sim\mathcal{N}(0,\matI_d)$ and that $\matV_m$ has orthonormal columns.
Completing $\matV_m$ into an orthogonal matrix $[\matV_m,\matV_\perp]\in\R^{d\times d}$, we write
$
 X=\matV_m Z+\matV_\perp Y,
$
where $Z=\matV_m^\top X$ and $Y=\matV_\perp^\top X$ are independent standard Gaussian vectors.
For any fixed $z\in\R^m$, the function $y\mapsto f(\matV_m z+\matV_\perp y)$ is a polynomial of degree at most $p$. Following \citet{verdiere2025mollified}, expanding this function in the orthonormal basis of multivariate Hermite polynomials $(H_\alpha)_{\alpha}$ gives
$$
 f(\matV_m z+\matV_\perp y)
 =\sum_{|\alpha|\leq p}f_\alpha(z)H_\alpha(y).
$$
By orthonormality and the differentiation formula
$\partial_i H_\alpha=\sqrt{\alpha_i}H_{\alpha-e_i}$ for $\alpha_i\geq1$, we obtain
\begin{align*}
 e(\matV_m,f)
 &=\E[\Var(f(X)\mid Z)]
 =\sum_{1\leq|\alpha|\leq p}\E[f_\alpha(Z)^2],\\
 \mathcal{R}_{\matI_d}(\matV_m,\matH(f))
 &=\E[\|\matV_\perp^\top\nabla f(X)\|_2^2]
 =\sum_{1\leq|\alpha|\leq p}|\alpha|\,\E[f_\alpha(Z)^2].
\end{align*}
Since $1\leq|\alpha|\leq p$, we immediately deduce that
$$
 e(\matV_m,f)
 \leq\mathcal{R}_{\matI_d}(\matV_m,\matH(f))
 \leq p\,e(\matV_m,f),
$$
with equality for $f(X)=H_p(Y_1)$.
This shows $\mathcal{S}_p\subseteq\mathcal{A}_\kappa(\mu,\covmat)$ with $\kappa=p$ being the smallest admissible constant.
Finally, the quasi-optimality guarantee \eqref{eq:AS_polynomials} follows from \eqref{eq:AS_class_quasi_optimality}.
\end{proof}

Proposition~\ref{prop:AS_linear_spaces} rules out any infinite-dimensional linear space, regardless of the smoothness of its functions, while Proposition~\ref{prop:AS_polynomials} provides an explicit and sharp value of $\kappa$ for polynomials of bounded degree with Gaussian inputs. In the next proposition, we show that realizations of a Gaussian process with a smooth kernel can belong to $\mathcal{A}_\kappa(\mu,\Sigma)$ with high probability, even when the associated function space is infinite-dimensional.

\begin{proposition}[Gaussian processes with a squared-exponential kernel]\label{prop:AS_GP_SE}\!\!\!\!\!
Let $X\sim\mu=\mathcal{N}(0,\matI_d)$ and $f$ be a centered Gaussian process (independent of $X$) with covariance kernel $K(x,y)=\exp(-\|x-y\|_2^2/(2\ell^2))$ for some $\ell>0$. Then, for any $0<\eta<1$, we have
\begin{equation}\label{eq:AS_GP_SE}
 \mathbb{P}\left\{f\in\mathcal{A}_{\kappa_\eta}(\mu,\matI_d) \right\} \geq1-\eta ,
\end{equation}
where
\begin{equation}\label{eq:AS_GP_SE_kappa}
 \kappa_\eta=
 \frac{\log\!\big(16d^2(\ell^2+2)^2/\eta^3\big)
       +\tfrac d2\log(2+4/\ell^2)}
      {\log(1+\ell^2/4)}.
\end{equation}
\end{proposition}

\begin{proof}
As in the proof of Proposition~\ref{prop:AS_polynomials}, we expand $f$ in the orthonormal basis of multivariate Hermite polynomials,
$f(x)=\sum_{\alpha\in\mathbb{N}^d}f_\alpha H_\alpha(x)$, where $f_\alpha=\E_X[f(X)H_\alpha(X)]$.
Following \citet{irrgeher2016approximation}, we quantify the decay of the (random) Hermite coefficients $f_\alpha$ using the weighted Hermite norm
$$
 \|f\|_{\mathcal{H}_b}^2 = \sum_{\alpha\in\mathbb{N}^d}b^{|\alpha|}f_\alpha^2, \qquad |\alpha| = \alpha_1+\cdots+\alpha_d ,
$$
for some $b>1$. Finiteness of this norm ensures exponential decay of the contribution of high-degree terms, since
$\sum_{|\alpha|>p}f_\alpha^2\leq b^{-(p+1)}\|f\|_{\mathcal{H}_b}^2$.
Consider the mean Hessian matrix $\matB(f)=\E_X[\nabla^2 f(X)]$. Applying Gaussian integration by parts twice, we can express $\matB(f)$ in terms of the Hermite coefficients of total degree two as
$$
 \matB(f)
 =\E_X[f(X)(XX^\top-\matI_d)]
 =
 \begin{pmatrix}
  \sqrt{2}\,f_{2e_1} & \cdots & f_{e_1+e_d}\\
  \vdots & \ddots & \vdots\\
  f_{e_d+e_1} & \cdots & \sqrt{2}\,f_{2e_d}
 \end{pmatrix}.
$$
In particular, $\|\matB(f)\|_{\mathrm F}^2=2\sum_{|\alpha|=2}f_\alpha^2$.

Next, we show how to apply $\|f\|_{\mathcal{H}_b}^2$ and $\matB(f)$ can be used to bound the ratio $\mathcal{R}_{\matI_d}(\matV_m,\matH(f)) / e(\matV_m,f)$ uniformly over $\matV_m$.
Up to a rotation of the coordinate system and a change of basis within $\range(\matV_m)$, we may assume that $\matV_m=[e_1,\hdots,e_m]$.
Writing $|\alpha_{>m}|=\alpha_{m+1}+\cdots+\alpha_d$ for the polynomial degree in the discarded variables, we have
$$
 e(\matV_m,f)=\sum_{|\alpha_{>m}|>0}f_\alpha^2,
 \qquad\text{and}\qquad
 \mathcal{R}_{\matI_d}(\matV_m,\matH(f))
 =\sum_{|\alpha_{>m}|>0}|\alpha_{>m}|f_\alpha^2.
$$
Since $X_d$ is a discarded variable, all the Hermite coefficients appearing in the last column of $\matB(f)$ contribute to the approximation error. Thus,
$$
 \sigma_{\min}(\matB(f))^2
 \leq\|\matB(f)e_d\|_2^2
 =\sum_{|\alpha|=2}\alpha_d f_\alpha^2
 \leq 2\,e(\matV_m,f).
$$
Note that
$\tfrac{\mathcal{R}_{\matI_d}(\matV_m,\matH(f))}{e(\matV_m,f)}
=\sum_{|\alpha_{>m}|>0}w_\alpha|\alpha_{>m}|$
is a weighted average of $|\alpha_{>m}|$ with weights $w_\alpha=f_\alpha^2/e(\matV_m,f)$. Hence, Jensen's inequality applied to $t\mapsto b^t$ gives
\begin{equation}\label{eq:AS_GP_SE_ratio}
 b^{\frac{\mathcal{R}_{\matI_d}(\matV_m,\matH(f))}{e(\matV_m,f)}}
 \leq\sum_{|\alpha_{>m}|>0}w_\alpha b^{|\alpha_{>m}|}
 \leq\frac{\|f\|_{\mathcal{H}_b}^2}{e(\matV_m,f)}
 \leq\frac{2\|f\|_{\mathcal{H}_b}^2}{\sigma_{\min}(\matB(f))^2},
\end{equation}
where we used $|\alpha_{>m}|\leq|\alpha|$ and the preceding lower bound on $e(\matV_m,f)$.
Importantly, both $\|f\|_{\mathcal{H}_b}^2$ and the singular values of $\matB(f)$ are invariant under rotations, so the right-hand side of \eqref{eq:AS_GP_SE_ratio} is independent of $\matV_m$.

It remains to bound $\|f\|_{\mathcal{H}_b}^2$ from above and $\sigma_{\min}(\matB(f))$ from below with high probability. To do this, consider the function $F(b):= \E_f[\|f\|_{\mathcal{H}_b}^2]$.
Using Mehler's formula and the Gaussian form of the kernel $K$ allows us to write
$$
 F(b) = \E[K(X,bX+\sqrt{1-b^2}X')] = \sum_{\alpha\in\mathbb{N}^d}b^{|\alpha|}\E_f[f_\alpha^2]
 =\left(1+\frac{2(1-b)}{\ell^2}\right)^{-d/2},
$$
for any $0\leq b<1+\frac{\ell^2}{2}$, where $X'$ is an independent copy of $X$.
First, choosing $b=1+\ell^2/4$ gives $\E_f[\|f\|_{\mathcal{H}_b}^2]=2^{d/2}$, so that Markov's inequality yields
$$
 \mathbb{P}\left\{
 \|f\|_{\mathcal{H}_b}^2\leq\frac{2^{1+d/2}}{\eta}
 \right\}\geq1-\frac{\eta}{2}.
$$
Second, to bound $\sigma_{\min}(\matB(f))$ from below, we denote by
$Z(f)=\trace(\matB(f))/d$ the average eigenvalue of $\matB(f)$.
Since $K(x,y)=k(x-y)$, we have
$$
 \partial_{x_i}^2\partial_{y_j}^2 K(x,y)
 =\partial_{x_i}\partial_{x_j}\partial_{y_i}\partial_{y_j}K(x,y)
 =\partial_i^2\partial_j^2 k(x-y),
$$
which gives $\E_f[\matB_{ii}(f)\matB_{jj}(f)]=\E_f[\matB_{ij}(f)^2]$ after integration against $\mu(\d x)\mu(\d y)$.
Summing over $i,j$ and recalling that $\E_f[Z(f)]=0$, we obtain
\begin{align*}
 \sigma^2:=\Var_f(Z(f))
 &=\frac{\E_f[\trace(\matB(f))^2]}{d^2}
 =\frac{\E_f[\|\matB(f)\|_{\mathrm F}^2]}{d^2}
 =\frac{2}{d^2}\sum_{|\alpha|=2}\E_f[f_\alpha^2]\\
 &=\frac{F''(0)}{d^2}
 =\frac{d+2}{d(\ell^2+2)^2}
 \left(1+\frac{2}{\ell^2}\right)^{-d/2}.
\end{align*}
Let $\matB_0(f)=\matB(f)-Z(f)\matI_d$ and denote its probability distribution by $\nu$.
By rotational invariance of $K$ and $\mu$, the matrix $\E_f[Z(f)\matB(f)]$ is proportional to the identity. Taking traces shows that $\E_f[Z(f)\matB(f)]=\sigma^2\matI_d$, so that $Z(f)$ and
$\matB_0(f)$ are independent (being jointly Gaussian and uncorrelated).
Conditionally on $\matB_0(f)=\matA$, the eigenvalues of $\matB(f)$
are therefore given by $\lambda_i(\matA)+Z(f)$, where
$Z(f)\sim\mathcal{N}(0,\sigma^2)$.
Consequently, for any $t>0$, we have
\begin{align*}
 \mathbb{P}\left\{\sigma_{\min}(\matB(f))\leq t\right\}
 &=\int\mathbb{P}\left\{
 \sigma_{\min}(\matB(f))\leq t
 \mid\matB_0(f)=\matA\right\}\nu(\d\matA)\\
 &=\int\mathbb{P}\left\{
 \min_{1\leq i\leq d}|\lambda_i(\matA)+Z(f)|\leq t
 \right\}\nu(\d\matA)\\
 &\leq\int\sum_{i=1}^d
 \mathbb{P}\left\{|\lambda_i(\matA)+Z(f)|\leq t\right\}\nu(\d\matA)\\
 &\leq\frac{2dt}{\sigma\sqrt{2\pi}}
 \leq\frac{dt}{\sigma},
\end{align*}
where we used the union bound and the fact that the density of
$Z(f)$ is bounded by $1/(\sigma\sqrt{2\pi})$.
Taking $t=\eta\sigma/(2d)$ and combining the two probability estimates using a union bound, we obtain, with probability at least $1-\eta$,
$$
 \frac{2\|f\|_{\mathcal{H}_b}^2}{\sigma_{\min}(\matB(f))^2}
 \leq\frac{16d^2(\ell^2+2)^2}{\eta^3}
 \left(2+\frac{4}{\ell^2}\right)^{d/2}
 =b^{\kappa_\eta}.
$$
Combining this estimate with \eqref{eq:AS_GP_SE_ratio} gives
$\mathcal{R}_{\matI_d}(\matV_m,\matH(f))\leq\kappa_\eta e(\matV_m,f)$
simultaneously for all $\matV_m$, which concludes the proof.
\end{proof}

\begin{remark}[The modified active subspace]\label{rmk:AS_modified}\!\!\!\!\!
For $X\sim\mathcal{N}(0,\matI_d)$, the mean gradient $b_f=\E[\nabla f(X)]=\E[Xf(X)]$ collects the Hermite coefficients of degree one, just as the mean Hessian $\matB(f)$ in the proof of Proposition~\ref{prop:AS_GP_SE} collects those of degree two.
The \emph{modified active subspace} method of~\citet{lee2019modified} increases the relative weight of the linear part of $f$ by replacing $\matH(f)$ with
$$
 \matH_{\mathrm{mod}}(f)=\tfrac12\bigl(\matH(f)+b_f b_f^\top\bigr).
$$
If $f$ is quadratic, then $\nabla f(x)=b_f+\matB(f)x$, so the modification replaces $b_f b_f^\top+\matB(f)^2$ by $b_f b_f^\top+\tfrac12\matB(f)^2$.
The factor $1/2$ corrects the double counting of quadratic terms involving only discarded variables.
In addition, we have
$$
 e(\matV_m,f)
 =\mathcal{R}_{\matI_d}(\matV_m,\matH_{\mathrm{mod}}(f))
 +\tfrac12\|(\matI_d-\Pi_{\range(\matV_m)}^{\matI_d})\matB(f)\Pi_{\range(\matV_m)}^{\matI_d}\|_{\mathrm F}^2.
$$
Thus, for quadratic functions, the modified criterion is exact if and only if the retained and discarded variables do not interact via $\matB(f)$.
\end{remark}

\begin{remark}[The mollified active subspace]\label{rmk:AS_mollified}
As the Hermite expansion in the proof above shows, high-degree terms can strongly influence the AS bound even when they contribute little to the approximation error. To reduce their influence, the \emph{mollified active subspace} method proposed in~\citet{verdiere2025mollified} smooths $f$ using a Gaussian mollifier,
$$
 f_\sigma(x)=\E_Z[f(x+\sigma Z)],
 \qquad Z\sim\mathcal{N}(0,\matI_d),
$$
for some parameter $\sigma\geq0$.
The directions are then selected using $\matH(f_\sigma)$, while the ridge profile is fitted to $f$ itself.
As an example, for the function $f_\omega(x_1,x_2) =x_1+\omega^{-1/2}\cos(\omega x_2)$ of Remark~\ref{rmk:AS_wrong_direction}, we obtain
$$
 f_{\omega,\sigma}(x)
 =x_1+\frac{\exp(-\sigma^2\omega^2/2)}{\sqrt{\omega}}
 \cos(\omega x_2),
$$
so that the contribution of the oscillatory variable $x_2$ is mitigated and the AS performance is restored.
\end{remark}

\subsection{Centered active subspace: ridge corrections to best affine approximations}
\label{sec:AS_best_affine}

The active subspace matrix $\matH(f)$ is the second moment of the gradient. It differs from the covariance matrix of the gradient by a rank-one term
$$
 \Cov(\nabla f(X)) = \matH(f) - \E[\nabla f(X)]\E[\nabla f(X)]^\top.
$$
In this subsection, we show how this covariance matrix allows us to control the approximation error of $f$ by an affine function plus a ridge correction.
For any matrix $\matV_m\in\R^{d\times m}$, we consider
\begin{equation}\label{eq:bestAffine_ridge}
 e^{\mathrm{aff}}(\matV_m,f)
 =\inf_{\substack{\alpha\in\R^d,\, b\in\R\\ h:\R^m\to\R}}
 \E\!\left[\Bigl(f(X)-\bigl(\alpha^\top X+b+h(\matV_m^\top X)\bigr)\Bigr)^2\right],
\end{equation}

When the goal is to approximate the function $f$, a natural first step is to construct an affine approximation, which can be fitted with relatively few evaluations of $f$. Even if $f$ depends nonlinearly on all inputs, a few linear combinations $\matV_m^\top X$ of $X$ may suffice to accurately capture the nonlinear residual.
Minimizing $e^{\mathrm{aff}}(\matV_m,f)$, or an upper bound on it, therefore provides a way to identify the input directions along which a nonlinear correction is most likely to improve the affine approximation.
Let us note that for $m=1$, this approximation takes the form of a \emph{partially linear single-index model}~\cite{lian2016separation}.

The following proposition extends the bound of Proposition~\ref{prop:ASBound} from $e(\matV_m,f)$ to $e^{\mathrm{aff}}(\matV_m,f)$.

\begin{proposition}[Centered active subspace bound]\label{prop:bestAffine_ridge_scalar}
Under the assumptions of Proposition~\ref{prop:ASBound}, we have
\begin{equation}\label{eq:bestAffine_ridge_scalar}
 e^{\mathrm{aff}}(\matV_m,f)
 \leq \Omega\,\mathcal{R}_\Sigma\bigl(\matV_m,\Cov(\nabla f(X))\bigr)
\end{equation}
for every matrix $\matV_m\in\R^{d\times m}$ with $1\leq m<d$.
\end{proposition}

\begin{proof}
Since $\min_{h:\R^m\to\R}  \E[ (f(X)-\alpha^\top X-b )^2 ] = \E[\Var(f(X)-\alpha^\top X|\matV_m^\top X)]$, Proposition \ref{prop:ASBound} allows us to write
\begin{align*}
 e^{\mathrm{aff}}(\matV_m,f)
 &=\min_{\alpha\in\R^d} \E[\Var(f(X)-\alpha^\top X|\matV_m^\top X)] \\
 &\leq \E[\Var(f(X)-\E[\nabla f(X)]^\top X|\matV_m^\top X)]\\
 &\leq\Omega\, \mathcal{R}_\Sigma\bigl(\matV_m, \matH(g) \bigr),
\end{align*}
where $g(x)=f(x)-\E[\nabla f(X)]^\top x$. Because $\matH(g) = \Cov(\nabla f(X))$, we deduce \eqref{eq:bestAffine_ridge_scalar}.
\end{proof}

Proposition \ref{prop:bestAffine_ridge_scalar} shows that the AS method with $\Cov(\nabla f(X))$ instead of $\matH(f)$ selects the matrix $\matV_m$ for a \emph{ridge correction to the best affine approximation}.
This can be generalized to a vector-valued function $\mathcal{F}:\mathcal{X}\to\R^p$ by considering
% , we seek a common set of $m$ features for all $p$ outputs. With the output metric $\matM\succ0$ of Corollary~\ref{cor:AS_vector_valued}, we define
\begin{equation}\label{eq:bestAffine_ridge_vector}
 e^{\mathrm{aff}}_{\matM}(\matV_m,\mathcal{F})
 =\inf_{\substack{\matA\in\R^{p\times d},\, b\in\R^p\\ h:\R^m\to\R^p}}
 \E\!\left[\Bigl\|\mathcal{F}(X)-\bigl(\matA X+b+h(\matV_m^\top X)\bigr)\Bigr\|_{\matM}^2\right],
\end{equation}
for some SPD matrix $\matM\in\R^{p\times p}$. Consider the covariance of the Jacobian of $\mathcal{F}$
\begin{align}
%  \Cov( \Jac\mathcal{F}(X)^\top  M^{1/2})
 \matH_{\matM}^{\mathrm{c}}(\mathcal{F})
 &=\E\!\left[\big(\linear_{\!\mathcal{F}}(X)-\overline{\linear}_{\!\!\mathcal{F}}\big)^\top\matM\big(\linear_{\!\mathcal{F}}(X)-\overline{\linear}_{\!\!\mathcal{F}}\big)\right] \nonumber \\
 &=\matH_{\matM}(\mathcal{F})-\overline{\linear}_{\!\!\mathcal{F}}^\top\matM\overline{\linear}_{\!\!\mathcal{F}}  , \label{eq:bestAffine_centered}
\end{align}
where $\overline{\linear}_{\!\!\mathcal{F}}=\E[\linear_{\!\mathcal{F}}(X)]$ is the mean Jacobian.
% For $\matM=\matI_p$, this is the sum of the $p$ gradient covariance matrices $\Cov(\nabla\mathcal F_i(X))$.

\begin{proposition}[Active subspace bound for the ridge correction]\label{prop:bestAffine_ridge}\!\!
Under the assumptions of Corollary~\ref{cor:AS_vector_valued}, for any matrix $\matV_m\in\R^{d\times m}$ with $1\leq m<d$, we have
\begin{equation}\label{eq:bestAffine_ridge_bound}
 e^{\mathrm{aff}}_{\matM}(\matV_m,\mathcal{F})
 \leq\Omega\,\mathcal{R}_{\Sigma}
 \bigl(\matV_m,\matH_{\matM}^{\mathrm{c}}(\mathcal{F})\bigr).
\end{equation}
\end{proposition}

\begin{proof}
The proof follows by applying Proposition~\ref{prop:bestAffine_ridge_scalar} component-wise, as in the proof of Corollary~\ref{cor:AS_vector_valued}.
\end{proof}

\begin{remark}[Recovering the least-squares slope with a variable metric]\label{rmk:bestAffine_W}\;\;\;\;\;\;
Consider the best affine approximation of $\mathcal{F}$, corresponding to the particular case $m=0$ in \eqref{eq:bestAffine_ridge_vector}. Writing $\vecm=\E[X]$ and assuming $\covmat=\Cov(X)\succ0$, this approximation is given by
$$
 \mathcal{F}_{\mathrm{aff}}^\star(x)
 =\E[\mathcal{F}(X)]+\matA^\star(x-\vecm),
 \qquad
 \matA^\star=\Cov(\mathcal{F}(X),X)\covmat^{-1}.
$$
Interestingly, $\matA^\star$ can also be expressed in terms of the Jacobian of $\mathcal{F}$ and the optimal metric $\matW_\mu(X)$ introduced in Proposition~\ref{prop:W_linear}. Indeed, since $\matW_\mu$ is a Stein kernel, applying the Stein identity \eqref{eq:SteinKernel} component-wise to $\mathcal{F}$ gives
$$
 \matA^\star
 =\E\!\left[\linear_{\!\mathcal{F}}(X)\matW_\mu(X)\right]\covmat^{-1}
 =\E\!\left[\linear_{\!\mathcal{F}}(X)\matW_\mu(X)\right]
 \E[\matW_\mu(X)]^{-1},
$$
where we used $\E[\matW_\mu(X)]=\covmat$.
In other words, the least-squares slope can be recovered as a \emph{weighted mean Jacobian} of $\mathcal{F}$.
\end{remark}

\subsection{Towards nonlinear dimension reduction}\label{sec:AS_extensions}

We now discuss different ways to extend the active subspace method to nonlinear feature maps. As in \eqref{eq:VarphiInVm}, we seek an approximation of $f$ of the form $h(\varphi(x))$, where, for some $m<d$, the feature map
$$
 \varphi=(\varphi_1,\hdots,\varphi_m)^\top:\mathcal X\to\R^m ,
$$
is to be chosen from a prescribed class $\mathcal V_m$.

\paragraph{Problem formulations.}

There are two common choices for $\mathcal V_m$. The first is to seek each component of $\varphi$ as a linear combination of prescribed continuously differentiable functions $\Psi=(\Psi_1,\hdots,\Psi_K)^\top$ for some $K\geq m$, that is,
\begin{equation}\label{eq:nonlinearFeature_Psi}
 \mathcal V_m(\Psi)
 =\left\{x\mapsto\matV_m^\top\Psi(x)
          \ \big|\ \matV_m\in\R^{K\times m}\right\}.
\end{equation}
Examples include polynomial bases~\cite{bigoni2022nonlinear,nouy2026surrogate} and random Fourier features associated with a kernel~\cite{romor2022kernel}. In particular, taking $\Psi(x)=x$ and $K=d$ recovers the class of linear features.

The second is to seek $\varphi$ as the first $m$ components of a diffeomorphism $\mathcal T:\mathcal{X}\rightarrow \mathcal T(\mathcal{X})$, that is,
\begin{equation}\label{eq:nonlinearFeature_Diff}
 \mathcal V_m^{\mathrm{diffeo}}
 =\left\{x\mapsto\bigl(\mathcal T_1(x),\hdots,\mathcal T_m(x)\bigr)^\top
          \ \big|\ \mathcal T\in\mathcal D\right\},
\end{equation}
where $\mathcal D$ is a set of diffeomorphisms from $\mathcal X=\supp(\mu)$ onto a \emph{convex feature space} $\mathcal T(\mathcal{X})\subseteq\R^d$.
In practice, the diffeomorphisms $\mathcal T\in\mathcal D$ are often parametrized by invertible neural networks built by composing elementary triangular transformations, as is common in the normalizing flow literature~\cite{dinh2017density,papamakarios2021normalizing,baptista2024representation}.
The motivation for this choice is to seek a transformation $\mathcal T$ such that $f\circ\mathcal T^{-1}$ varies little in the last $d-m$ coordinates~\cite{zhang2019learning,gruber2021nonlinear}. In other words, the idea is to optimize over a nonlinear transformation while keeping the coordinate selection fixed. This idea also underlies the Poincaré bounds in~\citet{verdiere2025Diffeomorphism} and has been used in multifidelity regression~\cite{romor2023multifidelity}. A related approach learns both the map and an approximate inverse~\cite{teng2023level}.
Let us note that, when $\mathcal X$ is convex, one recovers the class of linear feature maps by taking $\mathcal{D}=\{x\mapsto \matT x : \matT\in\R^{d\times d}, \text{ invertible}\}$.

\begin{example}[Quadratic feature]\label{ex:AS_quadratic_feature}
Let $X\sim\mathcal{N}(0,\matI_2)$ and consider
$$
 f(x)=\cos(x_1^2-x_2^2).
$$
In this case, even the best single linear feature leaves most of the variance of $f(X)$ unexplained. However, using the quadratic basis $\Psi_{\mathrm{quad}}(x)=(1,x_1,x_2,x_1^2,x_1x_2,x_2^2)^\top$, we obtain an exact representation $f=h\circ\varphi$ by taking $\varphi:x\mapsto x_1^2-x_2^2$ in $\mathcal{V}_1(\Psi_{\mathrm{quad}})$ and $h(z)=\cos z$.
Such an exact representation is impossible with $\varphi\in\mathcal V_1^{\mathrm{diffeo}}$. Indeed, near the origin, the level set $f(x)=1$ consists of two intersecting lines $x_1=\pm x_2$. A diffeomorphism cannot transform these intersecting lines into parallel vertical slices, as required for $f\circ \mathcal T^{-1}$ to depend only on its first coordinate.
\end{example}

For either choice of the feature class, the question is now how to select $\varphi$ so that the gradient of $f$ is as ``aligned'' as possible with the Jacobian of $\varphi$.
Indeed, if $f=h\circ\varphi$ for some differentiable profile $h$, the chain rule gives
$$
 \nabla f(x)=\linear_{\!\varphi}(x)^\top\nabla h(\varphi(x))
 \in\range\bigl(\linear_{\!\varphi}(x)^\top\bigr).
$$
To quantify this alignment, let $\matW(x)\in\R^{d\times d}$ be an arbitrary position-dependent symmetric positive definite matrix and consider the gradient reconstruction error
\begin{equation}\label{eq:AS_nonlinear_loss}
 \begin{aligned}
 \mathcal R_{\matW}(\varphi,f)
 &=\E\!\left[\min_{\alpha\in\R^m}
    \big\|\nabla f(X)-\linear_{\!\varphi}(X)^\top\alpha\big\|_{\matW(X)}^2\right]\\
 &=\E\!\left[
    \left\|\left(\matI_d-
     \Pi^{\matW(X)}_{\range(\linear_{\!\varphi}(X)^\top)}\right)
     \nabla f(X)\right\|_{\matW(X)}^2\right].
 \end{aligned}
\end{equation}
For $\varphi(x)=\matV_m^\top x$ and $\matW(x)=\Sigma$, we recover the linear AS criterion $\mathcal R_\Sigma(\matV_m,\matH(f))$.

We now generalize the AS bound of Proposition~\ref{prop:ASBound} to nonlinear feature maps. Recall from \eqref{eq:residual_intro} that, for a given feature map $\varphi:\mathcal X\to\R^m$, the approximation error is given by
$$
 e(\varphi,f)
 =\inf_{h:\R^m\to\R}
 \E\!\left[\bigl(f(X)-h(\varphi(X))\bigr)^2\right]
 =\E\!\left[\Var(f(X)\mid\varphi(X))\right],
$$
where the infimum is taken over all measurable profiles $h$.
For each $z\in\varphi(\mathcal X)$, we denote by $\mu_{\varphi,z}$ the conditional distribution of $X$ given $\varphi(X)=z$, supported on the level set
$$
 \varphi^{-1}(\{z\})=\{x\in\mathcal X:\varphi(x)=z\}.
$$
As in the linear case, the key idea is to apply a Poincaré inequality to each conditional distribution $\mu_{\varphi,z}$.
To this end, we equip each regular level set $\varphi^{-1}(\{z\})$ with the Riemannian metric induced by $\matW(x)^{-1}$.
The corresponding Riemannian gradient of a continuously differentiable function $u$ on $\varphi^{-1}(\{z\})$ is given by
$$
 \nabla_{\varphi,z}u(x)
 =\matW(x)\left(\matI_d-
 \Pi^{\matW(x)}_{\range(\linear_{\!\varphi}(x)^\top)}
 \right)\nabla u(x).
$$
We then denote by $\Cp(\mu_{\varphi,z},\matW)$ the smallest constant such that
$$
 \Var_{\mu_{\varphi,z}}(u)
 \leq \Cp(\mu_{\varphi,z},\matW)\,\E_{\mu_{\varphi,z}}\!\left[
 \|\nabla_{\varphi,z}u(X)\|_{\matW(X)^{-1}}^2
 \right] ,
$$
for every sufficiently smooth function $u$ on $\varphi^{-1}(\{z\})$.

\begin{proposition}[Active subspace bound for nonlinear features]\label{prop:AS_nonlinear_scalar}
Let $X\sim\mu$ and let $\matW(x)$ be a continuous field of symmetric positive definite matrices.
Assume that every $\varphi\in\mathcal V_m$ is continuously differentiable with $\rank(\linear_{\!\varphi}(x))=m$ for all $x\in\mathcal X$, and that
\begin{equation}\label{eq:AS_nonlinear_constant}
 \Cp^{\mathcal V_m}(\mu,\matW)
 :=\sup_{\varphi\in\mathcal V_m}
   \sup_{z\in\varphi(\mathcal X)}
   \Cp(\mu_{\varphi,z},\matW)<\infty.
\end{equation}
Then, for every $\varphi\in\mathcal V_m$ and every continuously differentiable function $f$ such that $f(X)$ and $\matW(X)^{1/2}\nabla f(X)$ are square-integrable, we have
\begin{equation}\label{eq:AS_nonlinear_scalar}
 e(\varphi,f)
 \leq \Cp^{\mathcal V_m}(\mu,\matW)\,
 \mathcal R_{\matW}(\varphi,f).
\end{equation}
\end{proposition}

\begin{proof}
By construction, for any $x\in\varphi^{-1}(\{z\})$, we have
$$
 \|\nabla_{\varphi,z}f(x)\|_{\matW(x)^{-1}}^2
 =
 \left\|\left(\matI_d-
 \Pi^{\matW(x)}_{\range(\linear_{\!\varphi}(x)^\top)}
 \right)\nabla f(x)\right\|_{\matW(x)}^2.
$$
Applying the Poincaré inequality on each level set
$\varphi^{-1}(\{z\})$ and averaging over $z\sim\varphi_\sharp\mu$
therefore gives
\begin{align*}
 e(\varphi,f)
 =\int_{\R^m}\Var_{\mu_{\varphi,z}}(f)\,
    (\varphi_\sharp\mu)(\d z)
    \leq \Cp^{\mathcal V_m}(\mu,\matW)\,
 \mathcal R_{\matW}(\varphi,f),
\end{align*}
which concludes the proof.
\end{proof}

% Here, $\Cp(\mu_{\varphi,z},\matW)$ denotes the Poincaré constant of the conditional distribution $\mu_{\varphi,z}$, that is, the smallest constant $C=C(\varphi,z)$ such that
% $$
%  \Var_{\mu_{\varphi,z}}(u)
%  \leq C\int_{\varphi^{-1}(\{z\})}
%    \min_{\alpha\in\R^m}
%    \big\|\nabla u(x)-\linear_{\!\varphi}(x)^\top\alpha\big\|_{\matW(x)}^2
%    \,\mu_{\varphi,z}(\d x)
% $$
% for every continuously differentiable function $u$ on $\varphi^{-1}(\{z\})$ for which the above quantities are finite.
% \end{proposition}
%
% \begin{proof}
% Applying the Poincaré inequality to the restriction of $f$ to each level set $\varphi^{-1}(\{z\})$ and averaging over $z\sim\varphi_\sharp\mu$ gives
% \begin{align*}
%  e(\varphi,f)
%  &=\int_{\R^m}\Var_{\mu_{\varphi,z}}(f)\,
%     (\varphi_\sharp\mu)(\d z)\\
%  &\leq \Cp^{\mathcal V_m}(\mu,\matW)\,
%  \E\!\left[\min_{\alpha\in\R^m}
%  \big\|\nabla f(X)-\linear_{\!\varphi}(X)^\top\alpha
%  \big\|_{\matW(X)}^2\right],
% \end{align*}
% which is precisely \eqref{eq:AS_nonlinear_scalar}.
% \end{proof}

The following proposition, due to~\citet{bigoni2022nonlinear}, gives a necessary condition for the Poincaré constant $\Cp^{\mathcal V_m}(\mu,\matW)$ to be finite.
Recall that a smooth manifold is \emph{connected} if and only if any two of its points can be joined by a continuous path lying entirely within the manifold.

\begin{proposition}[Connected level sets]\label{prop:AS_connected_levels}
Suppose that the regularity assumptions of Proposition~\ref{prop:AS_nonlinear_scalar} hold and that each conditional distribution $\mu_{\varphi,z}$ has full support on $\varphi^{-1}(\{z\})$. Then
$$
 \Cp^{\mathcal V_m}(\mu,\matW)<\infty
 \quad\Rightarrow\quad
 \left\{
 \begin{gathered}
   \varphi^{-1}(\{z\})\text{ is connected for every }\varphi\in\mathcal V_m\\[-1pt]
   \text{and every }z\in\varphi(\mathcal X).
 \end{gathered}\right\}
$$
\end{proposition}

\begin{proof}
Suppose that a level set $\varphi^{-1}(\{z\})$ is disconnected and write it as the union of two disjoint, nonempty, relatively open subsets $A$ and $B$.
The indicator function $u=\mathbf{1}_A$ is locally constant on the level set, so its tangential gradient vanishes everywhere. However, since $\mu_{\varphi,z}$ has full support, we have
$
 \Var_{\mu_{\varphi,z}}(u)
 =\mu_{\varphi,z}(A)\mu_{\varphi,z}(B)>0.
$
It follows that $\Cp(\mu_{\varphi,z},\matW)=\infty$, which concludes the proof.
\end{proof}

\begin{figure}
 \centering
 \includegraphics[width=0.82\linewidth]{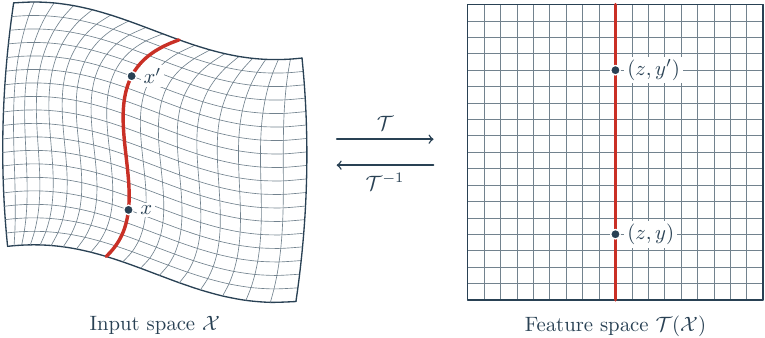}
%  \caption{The fixed projection $(z,y)\mapsto z$ is constant along the red
%  segment in $T(\mathcal{X})$. Applying $T^{-1}$ to this segment gives a path
%  from $x$ to $x'$ on the level set $\varphi^{-1}(\{z\})$.}
 \caption{Diffeomorphism-based feature maps: the red path joining $x$ and $x'$ along a level set of $\varphi$ in input space (left) becomes a straight line segment in feature space (right).}
 \label{fig:AS_level_sets}
\end{figure}

Working with diffeomorphism-based feature maps $\varphi\in\mathcal V_m^{\mathrm{diffeo}}$ is convenient because they have connected level sets by construction. Indeed, if $x,x'\in\varphi^{-1}(\{z\})$, then $\mathcal T(x)$ and $\mathcal T(x')$ have the same first $m$ coordinates, and since $\mathcal T(\mathcal{X})$ is convex by assumption, the path
$$
 \gamma(t)=\mathcal T^{-1}\bigl((1-t)\mathcal T(x)+t \mathcal T(x')\bigr),\qquad 0\leq t\leq1,
$$
smoothly joins $x$ to $x'$ within $\varphi^{-1}(\{z\})$, as illustrated in Figure~\ref{fig:AS_level_sets}.

Two natural choices of the metric $\matW$ give rise to the two approaches proposed in~\citet{verdiere2025Diffeomorphism}.
First, with $\matW=\matI_d$, we apply the Poincaré inequality directly on the curved level sets $\varphi^{-1}(\{z\})$ in the \emph{input space} $\mathcal X$ (Figure~\ref{fig:AS_level_sets}, left), as in~\citet[Proposition~2.9]{bigoni2022nonlinear}.
Since only the tangential component of $\nabla f$ contributes to $\mathcal R_{\matI_d}(\varphi,f)$, any reparametrization of the features that preserves their level sets leaves it unchanged.
In particular, we have $\mathcal R_{\matI_d}(g\circ\varphi,f)=\mathcal R_{\matI_d}(\varphi,f)$ for any diffeomorphism $g:\R^m\to\R^m$.

Alternatively, choosing $\matW(x)=\matW_{\mathcal T}(x):=(\linear_{\mathcal T}(x)^\top\linear_{\mathcal T}(x))^{-1}$ amounts to applying the Poincaré inequality in the \emph{feature space} $\mathcal T(\mathcal X)$ (Figure~\ref{fig:AS_level_sets}, right).
Indeed, writing $Z=\mathcal T(X)=(Z_m,Z_\perp)$ with $Z_m=\varphi(X)$, a direct application of the chain rule gives
\begin{equation}\label{eq:AS_ext_feature_space}
 \mathcal R_{\matW_{\mathcal T}}(\varphi,f)
 =\E\!\left[\|\nabla_\perp(f\circ \mathcal T^{-1})(Z)\|_2^2\right]
 =\E\!\left[\left\|
 \bigl(\linear_{\mathcal T}(X)^{-\top}\nabla f(X)\bigr)_\perp
 \right\|_2^2\right],
\end{equation}
where $(v)_\perp=(v_{m+1},\hdots,v_d)^\top$ denotes the last $d-m$ components of a vector $v\in\R^d$.
In other words, we apply the linear AS method to $f\circ \mathcal T^{-1}$ (or the coordinate selection methods from Section~\ref{sec:coordinateSeclection}), keeping the linear reduction $\matV_m=[e_1,\hdots,e_m]$ fixed and optimizing over the nonlinear transformation $\mathcal T$.

A major difficulty with this approach is that $\mathcal R_{\matW_{\mathcal T}}(\varphi,f)$ depends on the \emph{scale} of $\mathcal T$.
Indeed, replacing $\mathcal T$ by $\alpha \mathcal T$ multiplies $\mathcal R_{\matW_{\mathcal T}}(\varphi,f)$ by $\alpha^{-2}$ while leaving the approximation error $e(\varphi,f)$ unchanged.
To avoid the trivial solution $\alpha\to\infty$, \citet{verdiere2025Diffeomorphism} propose to penalize the gradient reconstruction error with the Kullback--Leibler divergence and solve
\begin{equation}\label{eq:Diffeo_KLpenalize}
 \min_{\mathcal T\in\mathcal D} \left\{
 \mathcal R_{\matW_{\mathcal T}}(\varphi,f)
 + \lambda D_{\mathrm{KL}}\bigl(\mathcal T_\sharp\mu\,\|\,\mathcal N(0,\matI_d)\bigr) \right\},
\end{equation}
where $\lambda>0$ is a regularization parameter.
The motivation is that, if $\mathcal T_\sharp\mu=\mathcal N(0,\matI_d)$, all conditional Poincaré constants in feature space are equal to one.
This ideal case is the prior transformation of Section~\ref{sec:inverse_discussion}, where the prior is the pushforward of a standard Gaussian under a known diffeomorphism.
By forcing $\mathcal T_\sharp\mu$ to be close to the standard Gaussian distribution, one may therefore hope to have $\Cp^{\mathrm{sub}}(\mathcal T_\sharp\mu,\matI_d)\approx1$. This penalization remains heuristic, however, since a small Kullback--Leibler divergence alone provides no control over Poincaré constants. More generally, controlling the Poincaré constants of the conditional measures on the manifolds $\varphi^{-1}(\{z\})$, uniformly over both $z$ and $\varphi$, remains an open problem.

\begin{remark}[Vector-valued functions and autoencoders]\label{rmk:AS_nonlinear_autoencoder}\!\!\!\!
As in the linear setting of Corollary~\ref{cor:AS_vector_valued}, the extension to vector-valued functions $\mathcal F:\mathcal X\to\R^p$ follows by applying \eqref{eq:AS_nonlinear_scalar} componentwise with a common feature map $\varphi$ and summing the resulting bounds.
As observed in~\citet[Section~5.2]{verdiere2025Diffeomorphism}, taking $\mathcal F(x)=x$ yields precisely the \emph{autoencoder} problem
$$
 X\approx h\bigl(\varphi_1(X),\hdots,\varphi_m(X)\bigr),
$$
where $\varphi$ plays the role of the encoder and $h$ the one of the decoder.
Interestingly, the input-space reconstruction error $\sum_{i=1}^d\mathcal R_{\matI_d}(\varphi,\mathcal F_i)=d-m$ is constant for every full-rank encoder and therefore cannot guide the choice of $\varphi$.
The penalized feature-space approach in \eqref{eq:Diffeo_KLpenalize}, however, leads, after dividing the objective by $\lambda>0$, to the optimization problem
$$
 \min_{\mathcal T\in\mathcal D}\left\{
 D_{\mathrm{KL}}\bigl(\mathcal T_\sharp\mu\,\|\,\mathcal N(0,\matI_d)\bigr)
 +\frac{1}{\lambda}
 \E\!\left[\|\nabla_\perp \mathcal T^{-1}(Z)\|_{\mathrm F}^2\right]
 \right\},
$$
where $Z=\mathcal T(X)$ and $\nabla_\perp$ acts componentwise on $\mathcal T^{-1}$, so that
$$
 \|\nabla_\perp \mathcal T^{-1}(Z)\|_{\mathrm F}^2
 =\sum_{i=1}^d\|\nabla_\perp (\mathcal T^{-1})_i(Z)\|_2^2
 =\left\|\bigl(\linear_{\mathcal T}(X)^{-\top}\bigr)_\perp\right\|_{\mathrm F}^2,
$$
where $(\cdot)_\perp$ acts columnwise on matrices, retaining only their last $d-m$ rows.
This suggests an alternative interpretation of the method.
We seek to learn a \emph{normalizing flow} $\mathcal T$ (that is, a diffeomorphism such that $\mathcal T(X)\approx \mathcal{N}(0,\matI_d)$) while penalizing the sensitivity of $\mathcal T^{-1}$ to its last $d-m$ coordinates.
This encourages $\mathcal T$ to concentrate the information needed to reconstruct $X$ in its first $m$ coordinates.
Moreover, if $\mathcal T_\sharp\mu=\mathcal N(0,\matI_d)$, the conditional Poincaré constants in feature space are all equal to one.
Since $Z_\perp$ is then independent of $Z_m$, the optimal decoder is simply
$$
 h_\star(z)=\E[X\mid Z_m=z]
 =\E_{Y\sim\mathcal N(0,\matI_{d-m})}[\mathcal T^{-1}(z,Y)].
$$
Thus, in this ideal setting, the decoder is obtained directly from the learned normalizing flow by averaging over the discarded coordinates, without any additional training.
\end{remark}

\paragraph{Minimizing the reconstruction error.}

Regardless of the choice of feature map class $\mathcal V_m$ or metric $\matW$, minimizing the reconstruction error $\mathcal R_{\matW}(\varphi,f)$ over $\varphi\in\mathcal V_m$ remains challenging.
Indeed, one of the most attractive properties of the (linear) AS method presented in Section~\ref{sec:ActiveSubspace} is that minimizing the reconstruction error reduces to solving an eigenvalue problem. This property is generally lost when considering nonlinear features, even when $\varphi(x)=\matV_m^\top\Psi(x)$ depends linearly on the unknown coefficients $\matV_m$.

For diffeomorphism-based feature maps, the optimization is typically performed using standard machine learning algorithms, such as stochastic gradient descent~\cite{zhang2019learning,gruber2021nonlinear,verdiere2025Diffeomorphism}.
For polynomial features, a dedicated quasi-Newton algorithm is proposed in \citet{bigoni2022nonlinear}, which interestingly reduces to a power iteration in the linear setting. While these iterative methods have proved effective in practice, the resulting features are generally more difficult to characterize, and their quality may depend on the initialization.

In this section, we focus on feature maps $\varphi\in\mathcal V_m(\Psi)$ in the form of $\varphi(x)=\matV_m^\top\Psi(x)$ and discuss two approaches for finding $\matV_m$ that recover much of the simplicity of the linear AS method.
Both introduce a surrogate for the reconstruction error $\mathcal R_{\matW}(\varphi,f)$ in~\eqref{eq:AS_nonlinear_scalar} that can be minimized by solving one or more eigenvalue problems.

\begin{proposition}[An upper bound on the reconstruction error]\label{prop:AS_nonlinear_Psi}\!\!\!\!\!\!
Let $\Psi:\mathcal X\to\R^K$ be continuously differentiable with $\linear_{\Psi}(x)$ of full column rank for every $x\in\mathcal X$.
Consider the metric
$$
 \matW_\Psi(x)=\bigl(\linear_{\Psi}(x)^\top
 \linear_{\Psi}(x)\bigr)^{-1}.
$$
Then, for every feature map $\varphi=\matV_m^\top\Psi\in\mathcal V_m(\Psi)$, we have
\begin{equation}\label{eq:AS_nonlinear_Psi}
 \mathcal R_{\matW_\Psi}(\varphi,f)
 \leq \mathcal R_{\matI_K}\bigl(\matV_m,\matH_\Psi(f)\bigr),
\end{equation}
where
$$
 \matH_\Psi(f)=\E[g_\Psi(X)g_\Psi(X)^\top],
 \qquad
 g_\Psi(x)=\bigl(\linear_{\Psi}(x)^\dagger\bigr)^\top\nabla f(x),
$$
with $\dagger$ denoting the Moore--Penrose pseudoinverse and $g_\Psi(X)$ assumed to be square-integrable.
\end{proposition}

\begin{proof}
Writing $\matJ=\linear_{\Psi}(x)$ and recalling that $\matJ^\top g_\Psi(x)=\nabla f(x)$, we have, for every $\alpha\in\R^m$,
\begin{align*}
 \|\nabla f(x)-\matJ^\top\matV_m\alpha\|_{\matW_\Psi(x)}
 &=\|\matJ\matJ^\dagger(g_\Psi(x)-\matV_m\alpha)\|_2
 \leq\|g_\Psi(x)-\matV_m\alpha\|_2,
\end{align*}
since $\matJ\matJ^\dagger$ is an orthogonal projector.
Squaring, minimizing over $\alpha$ and taking expectations yields
$$
 \mathcal R_{\matW_\Psi}(\varphi,f)
 \leq\E\!\left[\min_{\alpha\in\R^m}
 \|g_\Psi(X)-\matV_m\alpha\|_2^2\right]
 =\mathcal R_{\matI_K}\bigl(\matV_m,\matH_\Psi(f)\bigr),
$$
which shows the result. 
\end{proof}

The advantage of \eqref{eq:AS_nonlinear_Psi} is that its right-hand side can be minimized by simply applying Algorithm~\ref{alg:AS} with diagnostic matrix $\matH_\Psi(f)$ and metric $\matI_K$.
This is precisely the approach adopted in~\citet{romor2022kernel} in the context of \emph{kernel active subspaces}, where $\Psi$ is chosen as the feature map of a user-defined kernel $k$, so that $k(x,y)=\Psi(x)^\top\Psi(y)$ (possibly even with $K=\infty$, in which case $\Psi(x)^\top\Psi(y)$ denotes the inner product in the corresponding Hilbert space). In this setting, $g_\Psi(x)$ can be interpreted as the \emph{gradient in feature space}, namely the vector of smallest Euclidean norm satisfying $\linear_{\Psi}(x)^\top g=\nabla f(x)$.

An important limitation of this approach is that the upper bound in \eqref{eq:AS_nonlinear_Psi} may remain strictly positive even when the reconstruction error $\mathcal R_{\matW_\Psi}(\varphi,f)$ can be made zero.
In other words:
$$
 \min_{\varphi\in\mathcal V_m(\Psi)}
 \mathcal R_{\matW_\Psi}(\varphi,f)=0
 \qquad\nRightarrow\qquad
 \min_{\matV_m\in\R^{K\times m}}
 \mathcal R_{\matI_K}\bigl(\matV_m,\matH_\Psi(f)\bigr)=0.
$$
Indeed, for the first minimum to vanish, it suffices that the equation
$\linear_{\Psi}(x)^\top g=\nabla f(x)$ admit \emph{some} solution in a common $m$-dimensional subspace of $\R^K$ for almost every $x$.
For the second minimum to vanish, however, the \emph{minimum-norm solutions} $g_\Psi(x)$ must themselves lie in a common $m$-dimensional subspace, which is a strictly stronger requirement.

%
% The approach proposed in~\cite{nouy2026surrogate} also reduces the construction of nonlinear features to solving eigenvalue problems, while preserving the minimizers whenever the original loss can be made zero.
% %
% For simplicity, consider a single feature ($m=1$) where $\varphi(x)=v^\top\Psi(x)$ with $\nabla\varphi(X)\neq0$ almost surely.
% For $\matW=\matI_d$, the reconstruction error criterion \eqref{eq:AS_nonlinear_loss} reads
% $$
%  \mathcal R_{\matI_d}(\varphi,f)
%  =\E\!\left[
%  \frac{\|\nabla f(X)\|_2^2\|\nabla\varphi(X)\|_2^2
%        -\bigl(\nabla f(X)^\top\nabla\varphi(X)\bigr)^2}
%       {\|\nabla\varphi(X)\|_2^2}\right].
% $$
% Since $\nabla\varphi(X)=\linear_{\Psi}(X)^\top v$, both the numerator and the denominator are quadratic in $v$.
% The idea in~\cite{nouy2026surrogate} is to minimize the \emph{expected numerator} [WHAT???].
% [Why not: ] The idea in~\cite{nouy2026surrogate} is to minimize the quadratic surrogate
% \begin{align*}
%  \widetilde{\mathcal R}(\varphi,f)
%  &= [GIVE THE INTERMETIDATE EXPRESSION] =\frac{v^\top\matA v}{v^\top\matR v},
% \end{align*}
% where
% \begin{align*}
%  \matA
%  &=\E\!\left[\linear_{\Psi}(X)
%  \bigl(\|\nabla f(X)\|_2^2\matI_d
%  -\nabla f(X)\nabla f(X)^\top\bigr)
%  \linear_{\Psi}(X)^\top\right],\\
%  R
%  &=\E\!\left[\linear_{\Psi}(X)
%  \linear_{\Psi}(X)^\top\right].
% \end{align*}
% Assuming $R\succ0$, minimizing this surrogate under the constraint $v^\top Rv=1$ amounts to selecting a generalized eigenvector of $\matA v=\lambda Rv$ associated with the \emph{smallest} eigenvalue.

% \paragraph{A generalized Rayleigh quotient.}
The approach proposed in~\citet{nouy2026surrogate} also reduces the construction of nonlinear features to solving eigenvalue problems, while preserving the minimizers whenever the reconstruction error can be made zero.
Taking a single feature $\varphi(x)=v^\top\Psi(x)$ with $v\in\R^K$ and $\nabla\varphi(x)\neq0$ as an example, the reconstruction error $\mathcal R_{\matI_d}(\varphi,f)$ is the expectation of a ratio of two quadratic forms in $v$, and the idea is to replace it by the \emph{ratio of the expectations}.
%
%The idea can be interpreted as replacing the \emph{expectation of the ratio} above by the \emph{ratio of the expectations}.
This gives the \emph{generalized Rayleigh quotient} surrogate
\begin{align*}
 \widetilde{\mathcal R}(\varphi,f)
 &=\frac{\E\!\left[\|\nabla f(X)\|_2^2\|\nabla\varphi(X)\|_2^2
       -\bigl(\nabla f(X)^\top\nabla\varphi(X)\bigr)^2\right]}
      {\E\!\left[\|\nabla\varphi(X)\|_2^2\right]}
 =\frac{v^\top\matA v}{v^\top\matG v},
\end{align*}
where
\begin{align*}
 \matA
 &=\E\!\left[\linear_{\Psi}(X)
 \bigl(\|\nabla f(X)\|_2^2\matI_d
 -\nabla f(X)\nabla f(X)^\top\bigr)
 \linear_{\Psi}(X)^\top\right],\\
 \matG
 &=\E\!\left[\linear_{\Psi}(X)
 \linear_{\Psi}(X)^\top\right].
\end{align*}
Assuming $\matG\succ0$, minimizing this generalized Rayleigh quotient amounts to selecting a generalized eigenvector of $\matA v=\lambda\matG v$ associated with the \emph{smallest} eigenvalue.
An immediate advantage of this approach is that, 
$$
 \widetilde{\mathcal R}(\varphi,f)=0
 \quad\Leftrightarrow\quad
 \mathcal R_{\matI_d}(\varphi,f)=0.
$$
The following proposition quantifies this relationship for polynomial features.

\begin{proposition}[Quasi-optimality for polynomial features]\label{prop:AS_quadratic_surrogate}
Let $X$ be uniformly distributed on a convex body in $\R^d$ and assume that $\|\nabla f(X)\|_2\leq1$ almost surely.
Suppose that the components of $\Psi$ are polynomials of total degree at most $p\geq2$, and consider the normalized feature class
$$
 \mathcal V_1=\left\{x\mapsto v^\top\Psi(x):
 v\in\R^K,\quad v^\top\matG v=1\right\}.
$$
Then there exist constants $c_{d,p},C_{d,p}>0$ such that, for every $\varphi\in\mathcal V_1$,
\begin{equation}\label{eq:AS_quadratic_surrogate}
 c_{d,p}\,\widetilde{\mathcal R}(\varphi,f)
 \leq\mathcal R_{\matI_d}(\varphi,f)
 \leq C_{d,p}\,\widetilde{\mathcal R}(\varphi,f)^{\frac{1}{2p-1}}.
\end{equation}
Consequently, any minimizer $\widetilde\varphi$ of $\widetilde{\mathcal R}(\cdot,f)$ over $\mathcal V_1$ satisfies the quasi-optimality bound
\begin{equation}\label{eq:AS_quadratic_quasioptimality}
 \mathcal R_{\matI_d}(\widetilde\varphi,f)
 \leq C_{d,p}\left(
 \frac{1}{c_{d,p}}
 \min_{\varphi\in\mathcal V_1}\mathcal R_{\matI_d}(\varphi,f)
 \right)^{\frac{1}{2p-1}}.
\end{equation}
\end{proposition}

\begin{proof}
Since $v^\top\matG v=\E[\|\nabla\varphi(X)\|_2^2]=1$, the two-sided bound \eqref{eq:AS_quadratic_surrogate} follows directly from~\citet[Corollary~4.8]{nouy2026surrogate}.
The quasi-optimality bound follows by applying the upper bound to $\widetilde\varphi$ and minimizing the lower bound over $\mathcal V_1$.
\end{proof}

More recently, this approach has been extended in~\citet{pasco2026gradient} to \emph{collective dimension reduction}, where one seeks a common feature map $\varphi$ for an entire family of functions,
$$
 f(x,y)\approx h(\varphi(x),y).
$$
This can be viewed as an infinite-dimensional extension of the vector-valued setting, where the output $\mathcal F(x)=f(x,\cdot)$ takes values in the Hilbert space $L^2_\nu(\mathcal Y)$, with $\nu$ denoting the distribution of $Y$.
Interestingly, in this setting, all $m$ features can be constructed \emph{simultaneously} by solving a single generalized eigenvalue problem; see~\citet[Proposition~2.16]{pasco2026gradient}.

\paragraph{The dimension augmentation trick.}

One limitation of diffeomorphism-based feature maps is their restricted expressiveness, even when the class of diffeomorphisms $\mathcal D$ is very rich.
Recall, for instance, Example~\ref{ex:AS_quadratic_feature}, where the function $f(x)=\cos(x_1^2-x_2^2)$ admits an exact representation using the single feature $\varphi(x)=x_1^2-x_2^2$, yet this feature cannot be the first component of a diffeomorphism.

A particularly elegant idea proposed in~\citet{verdiere2025Diffeomorphism} is to artificially increase the input dimension of $f:\mathcal X\to\R$ while keeping the number of features fixed.
More precisely, we augment the input $X$ with an independent random vector $\Xi\sim\mathcal N(0,\matI_k)$ and consider the function
$$
 \overline{f}:\mathcal X\times\R^k\to\R,
 \qquad
 \overline{f}(x,\xi)=f(x).
$$
We then seek a diffeomorphism $\overline{\mathcal T}$ of the augmented input space $\mathcal X\times\R^k$ of dimension $d+k$, whose first $m$ components define the feature map
$$
 \overline{\varphi}(x,\xi)
 =\bigl(\overline{\mathcal T}_1(x,\xi),\hdots,
        \overline{\mathcal T}_m(x,\xi)\bigr)^\top.
$$
Both the input-space and feature-space approaches described above can be applied directly to $\overline{f}$.
Moreover, since
$$
 \nabla\overline{f}(x,\xi)
 =\begin{pmatrix}\nabla f(x)\\0_k\end{pmatrix},
$$
dimension augmentation requires no additional evaluations of $f$ or its gradient.

\begin{figure}
 \centering
 \includegraphics[width=0.90\linewidth]{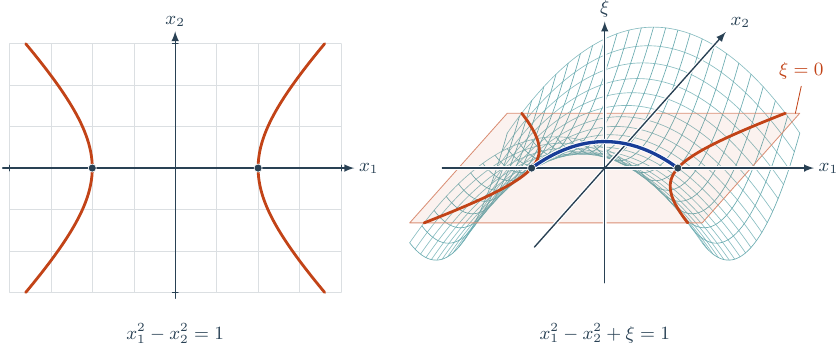}
 \caption{The two branches of the hyperbola (left) are connected
 by the blue path on the augmented level set (right).}
 \label{fig:AS_augmentation}
\end{figure}

To appreciate the gain in expressiveness, consider any continuously differentiable map $a:\R^d\to\R^m$ (for instance, $a(x)=x_1^2-x_2^2$ as in Example~\ref{ex:AS_quadratic_feature}). We observe that, taking $k=m$, for any $\varepsilon>0$, the transformation
$$
 \overline{\mathcal T}_\varepsilon(x,\xi)
 =\begin{pmatrix}a(x)+\varepsilon\xi\\x\end{pmatrix},
 \qquad
 \overline{\mathcal T}_\varepsilon^{-1}(z,y)
 =\begin{pmatrix}y\\(z-a(y))/\varepsilon\end{pmatrix},
$$
is a diffeomorphism of $\R^{d+m}$ whose first $m$ components are $\overline{\varphi}_\varepsilon(x,\xi)=a(x) +\varepsilon\xi$. Thus, up to a small noise term, any continuously differentiable map can be represented by the first $m$ components of a diffeomorphism; see Figure~\ref{fig:AS_augmentation}.

The price to pay for this gain in expressiveness is that we no longer approximate $f(x)$ by a deterministic function $h(\varphi(x))$, but by a random variable
$
 f(x)\approx h(\overline{\varphi}(x,\Xi)).
$
A deterministic approximation can nevertheless be recovered by averaging over the auxiliary variables,
$$
 \widehat f(x)=\E_\Xi[h(\overline{\varphi}(x,\Xi))].
$$

\subsection{A brief history of the active subspace method}\label{sec:AS_history}

An early statistical precursor of the active subspace method is the work \cite{samarov1993exploring}, which proposes several average derivative functionals to identify projection directions in regression. The term \emph{active subspace} first appears in Russi's doctoral thesis~\cite{russi2010uncertainty} and was later popularized in \citet{constantine2014active,constantine2015active}. Using Gaussian Poincaré inequalities, \citet{zahm2020gradient} established active subspace bounds for arbitrary input reduction matrices $\matV_m$ and extended these bounds to vector-valued functions.
\citet{zahm2022certified} first introduces the notion of \emph{subspace Poincaré inequality} and generalizes the AS bound to the class of non-Gaussian measures satisfying \eqref{eq:ASBound_mu}.
When the conditional Poincaré constants are unbounded but have a finite moment, \citet{teixeira2020generalized} obtained a weaker AS bound involving an $\ell^p$-norm of the discarded eigenvalues of $\matH(f)$.

The AS method naturally extends to function-valued inputs ($d=\infty$) and to function-valued outputs ($p=\infty$) under suitable regularity and summability assumptions. For function-valued input $f:\mathcal{V}\to\R$, a natural setting is to assume that $\mathcal{V}$ is a \emph{separable} Hilbert space, see, for instance, \citet{kundu2025active,nobile2026sample,cao2025derivative} and \citet{luo2026dimension}.
Separability ensures the existence of a countable orthonormal basis $\{u_i\}_{i\geq1}$, so each input $u\in\mathcal{V}$ can be written as $u=\sum_{i=1}^{\infty}x_i u_i$, where $x_i=\langle u,u_i\rangle_{\mathcal{V}}$. Thus, $f(u)$ can be formally viewed as $f(x_1,x_2,\hdots)$ and the AS method seeks a few linear combinations of these coefficients that capture most of the variation in $f(u)$. For function-valued output $\mathcal{F}:\R^d\to\mathcal{U}$, suppose that $\mathcal{F}(X)$ is square-integrable in the Hilbert space $\mathcal{U}$. Then, its Karhunen--Loève expansion reads $\mathcal{F}(X)=\E[\mathcal{F}(X)]+\sum_{i=1}^\infty f_i(X)v_i$, where the $v_i$ are orthonormal eigenvectors of the covariance operator of $\mathcal{F}(X)$. One can then identify a separate input AS for each retained coefficient $f_i$, as in \citet{guy2020distributed} and~\citet{demo2019nonintrusive}, or apply the vector-valued AS method of~\citet{zahm2020gradient,ji2018shared,musayeva2024shared} to $(f_1,\ldots,f_s)$ to obtain a common shared input subspace.

Operator learning aims to approximate maps $\mathcal{F}:\mathcal{V}\to\mathcal{U}$ between function spaces~\cite{lu2021learning,li2021fourier,kovachki2023neural}.
When $\mathcal{V}$ and $\mathcal{U}$ are Hilbert spaces, one approach is to project the inputs and outputs onto finite-dimensional subspaces with bases $\matV_m$ and $\matU_s$, respectively. A neural network then learns a map $h:\R^m\to\R^s$ from the input coordinates to the output coordinates, as in~\eqref{eq:AS_input_output}.
PCA-Net constructs the two bases separately by applying PCA to the random input $v$ and its output $\mathcal{F}(v)$~\cite{bhattacharya2021model,lanthaler2023operator}. In the centered formulation, $\matV_m$ and $\matU_s$ span the leading eigenspaces of $\Cov(v)$ and $\Cov(\mathcal{F}(v))$, respectively~\cite[Section~2.5.1]{luo2026dimension}.
Because input PCA ranks directions solely by their variance in $v$, this input reduction is blind to the operator $\mathcal{F}$ to be learned.
The projected neural network in~\citet{olearyroseberry2022derivative} accounts for the sensitivity of $\mathcal{F}$ by using the vector-valued AS method to select the input basis. It obtains the output POD basis by applying uncentered PCA to the output snapshots.
The reduced-basis formulation of the derivative-informed neural operator (DINO) also uses derivative information to train $h$, fitting both the reduced output values and the projected Jacobians of $\mathcal{F}$~\cite{olearyroseberry2024derivative}.
The coupled method in~\citet{chen2025coupled} selects $\matV_m$ and $\matU_s$ by minimizing \emph{jointly} the active subspace bound~\eqref{eq:AS_ext_coupled} over both bases.

The covariance matrix $\Cov(\nabla f(X))$ discussed in Section \ref{sec:AS_best_affine} has previously been considered in the context of linear inverse problems~\cite{nguyen2022dias} and statistical classification~\cite{chakravarti2023model}. To the best of our knowledge, its interpretation as a diagnostic matrix for bounding the error of an affine approximation enriched with a low-dimensional ridge correction is new.

Several approaches have been proposed to extend the active subspace method to \emph{nonlinear dimension reduction}, as discussed in Section~\ref{sec:AS_extensions}.
An early attempt is the \emph{active manifold} method of~\citet{bridges2019active}, which replaces a one-dimensional active subspace by a curve following the normalized gradient of $f$.
A related geometric extension to functions defined on Riemannian manifolds was developed in~\citet{grey2026riemannian}.
Another line of research aims at learning nonlinear feature maps $\varphi:\mathcal X\to\R^m$ along whose level sets $f$ varies little.
The \emph{nonlinear level set learning} method uses invertible neural networks to learn such features~\cite{zhang2019learning,gruber2021nonlinear}, whereas \emph{kernel active subspaces} apply the linear AS method in the feature space of a kernel~\cite{romor2022kernel}.
A theoretical foundation for nonlinear feature learning was established in~\citet{bigoni2022nonlinear} using Poincaré inequalities on the level sets of $\varphi$.
This approach was subsequently developed for diffeomorphism-based feature maps, together with a dimension augmentation strategy to increase their expressiveness~\cite{verdiere2025Diffeomorphism}.
More recently, tractable surrogates for these Poincaré bounds have been proposed to reduce the construction of nonlinear features to solving generalized eigenvalue problems~\cite{nouy2026surrogate,pasco2026gradient}.

The active subspace has also been used for quasi-Monte Carlo integration. For Gaussian integrals, \citet{liu2023preintegration} integrate out the leading eigenvector direction of $\matH(f)$ in closed form, which improves the regularity of the remaining integrand for quasi-Monte Carlo. Since this one-dimensional integral may not have a closed form, \citet{liu2024conditional} computes the active subspace under constraints that guarantee such a closed form.
The active subspace diagnostic matrix $\matH(f)$ also appears in the machine learning literature. For instance, \citet{trivedi2014consistent} estimates $\matH(f)$, which they call the \emph{expected gradient outer product}, and uses it to give greater weight to input directions along which $f$ varies more strongly in nonparametric regression and classification.
For multiclass classification, \citet{trivedi2020expected} estimates $\matH_{\matM}(\mathcal{F})$ for the vector of class probabilities and uses it, under the name \emph{expected Jacobian outer product}, to define a distance for nearest-neighbor classification. Its empirical counterpart, $\frac1N\sum_{i=1}^N \linear_{\!\mathcal{F}}(X^{(i)})^\top\linear_{\!\mathcal{F}}(X^{(i)})$, is also rebaptized the \emph{average gradient outer product} (AGOP) and \citet{radhakrishnan2024mechanism} uses it to update the input metric of a kernel predictor, whereas \citet{beaglehole2024average} computes it with respect to successive layers to study deep neural collapse.

\newpage

\section{Likelihood-informed subspace for inverse problems}\label{sec:inverse}

\providecommand{\alike}{\ell}
\providecommand{\apost}{\widetilde\mu}

\providecommand{\alikekl}{\alike_{{\scriptscriptstyle \mathrm{marg}}}}
\providecommand{\alikeh}{\alike_{{\scriptscriptstyle 1/2}}}
\providecommand{\apostkl}[1]{\apost_{\smash{#1,\scriptscriptstyle \mathrm{marg}}}}
\providecommand{\aposth}[1]{\apost_{\smash{#1,\scriptscriptstyle 1/2}}}

\providecommand{\complementN}{K}

\providecommand{\mcalike}[1]{\hat\alike_{{\scriptscriptstyle #1, \complementN}}}
\providecommand{\mcalikekl}{\mcalike{\mathrm{marg}}}
\providecommand{\mcalikeh}{\mcalike{1/2}}

\providecommand{\sualike}{\hat\alike_{{\scriptscriptstyle \mathrm{sur}}}}
\providecommand{\suapost}[1]{\widehat\mu_{\smash{#1, \scriptscriptstyle \mathrm{sur}}}}

\providecommand{\mcevidence}[2]{\widehat\rho_{\smash{#1,\scriptscriptstyle #2, \complementN}}}
\providecommand{\mcapost}[2]{\widehat\mu_{\smash{#1,\scriptscriptstyle #2, \complementN}}}

\providecommand{\dhs}{\mathcal D_{\mathrm{H}^2}}
\providecommand{\dkl}{\mathcal D_\mathrm{KL}}

\providecommand{\sqrtfrac}[2]{\sqrt{\frac{\smash{#1}\vphantom{x}}{\smash{#2}}}}

\providecommand{\info}{\mathfrak I}

\providecommand{\nullstates}[1]{\theta_\perp^{\smash{\scriptscriptstyle (#1)}}}
\providecommand{\nullstatesp}[1]{\theta_\perp^{\smash{\prime\scriptscriptstyle (#1)}}}

\providecommand{\refmm}{\mu_{\smash{\scriptscriptstyle \mathrm{mm}}}}
\providecommand{\refmmsub}[1]{\mu_{\smash{\scriptscriptstyle \mathrm{mm}, #1}}}
\providecommand{\apostmm}[1]{\widetilde\pi_{\smash{#1}}}

\providecommand{\fullstates}[1]{x^{\smash{(#1)}}}

\SetKwProg{Fn}{Function}{:}{end}

\begin{figure}[h]
    \centering
    \includegraphics[width=0.7\textwidth]{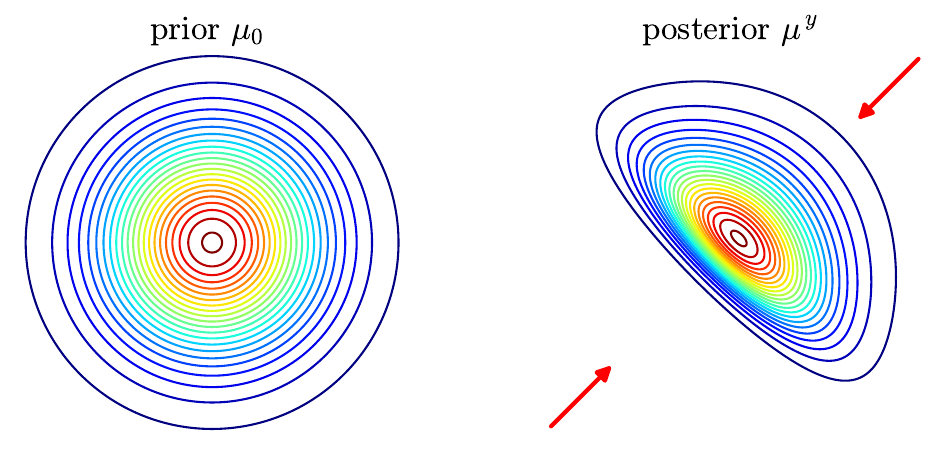}
    \caption{Contours of a prior $\mu_0=\mathcal N(0,\matI_2)$ (left) and the posterior $\mu^y$ (right) for a nonlinear likelihood that depends on the parameter only through the direction indicated by the arrows. The posterior departs from the prior only along this data-informed direction and coincides with it on the orthogonal complement.}
    \label{fig:prior_to_posterior}
\end{figure}

As demonstrated by the advection--diffusion example in Section~\ref{sec:adv_example_soln}, diffusion-induced energy dissipation smooths out high-frequency oscillations, so they are nearly invisible in the observed data. This makes the inverse problem ill-posed.
The same property is shared by many inverse problems. In Darcy flow, the smoothing properties of the elliptic PDE and the limited sensor coverage restrict which features of the diffusion field can be resolved from the data. In a dynamical system, different parameter combinations may produce almost indistinguishable trajectories.
Bayesian inversion, or any other inversion method, makes the parameter estimation robust to perturbations in the data by recovering the directions of the unknown parameters that are informed by the data, while relying on regularization in the remaining directions.
This structure suggests a computational opportunity: a high-dimensional posterior may differ substantially from its prior along only a relatively small number of parameter directions informed by the data.
See Figure~\ref{fig:prior_to_posterior} for an illustration.
In this section, we exploit this possibly low-dimensional update from prior to posterior to build accurate posterior approximations and to design dimension-robust sampling algorithms.

Since the prior-to-posterior update is determined by the likelihood function $\rho_{Y|X}(y\mid x)$, our aim is to identify a \emph{likelihood-informed} feature map $\varphi(x)=\matV_m^\top x$, given by a rank-$m$ matrix $\matV_m\in\mathbb R^{d\times m}$, that reduces the input dimension of the likelihood.
The range of $\matV_m$ is the \emph{likelihood-informed subspace} introduced by \citet{cui2014likelihood}, which is motivated by the low-rank structure of the likelihood Hessian exploited in \citet{flath2011fast} and \citet{martin2012stochastic}.
In the feature coordinates $\theta_\tau=\varphi(x)$, $\tau=\{1,\ldots,m\}$, this defines the
\emph{feature posterior}
\begin{equation}\label{eq:posterior_encoding}
  \apost_\tau^y(\d\theta_\tau)
  = \frac{\alike^y(\theta_\tau)}{\rho_\tau(y)}\,\mu_{0,\tau}(\d\theta_\tau),
  \qquad
  \rho_\tau(y) = \int_{\mathbb R^m}\alike^y(\theta_\tau)\,\mu_{0,\tau}(\d\theta_\tau),
\end{equation}
where $\mu_{0,\tau}=\varphi_\sharp\,\mu_0$ is the prior of $\Theta_\tau=\varphi(X)$. The feature posterior encodes uncertainty only in the features, but not uncertainty among parameters that share the same features.
To recover the posterior uncertainty in the full parameter space, we use the conditional prior $\mu_0(\d x\mid\theta_\tau)$ of $X$ given $\Theta_\tau=\theta_\tau$, which is supported on the fiber $F_\varphi(\theta_\tau) = \{x:\varphi(x)=\theta_\tau\}$ and satisfies
\begin{equation}\label{eq:cond_prior}
  \mu_0(\d x) = \int_{\mathbb R^m}\mu_0(\d x\mid\theta_\tau)\,
  \mu_{0,\tau}(\d\theta_\tau).
\end{equation}
Decoding the feature posterior with the conditional prior yields the
full-space approximation
\begin{equation}\label{eq:posterior_decoding}
  \apost_\varphi^y(\d x)
  = \int_{\mathbb R^m}\mu_0(\d x\mid\theta_\tau)\,\apost_\tau^y(\d\theta_\tau)
  = \frac{\alike^y\circ\varphi(x)}{\rho_\tau(y)}\,\mu_0(\d x).
\end{equation}

Following the route set up in the previous section, we address two questions in constructing the approximation~\eqref{eq:posterior_decoding}: how to choose an optimal likelihood profile for a given feature map, and how to identify the feature map using derivative information of the likelihood, such as its gradient and Hessian. Throughout, we consider instances of the following $\Phi$-divergence~\cite{ali1966general,csiszar1967information} to measure the approximation error.

\begin{definition}[$\Phi$-divergence]\label{def:phi-div}
Let $\mu_1$ and $\mu_2$ be probability measures with $\mu_1\ll\mu_2$. Let $\Phi:[0,\infty)\to\mathbb R \cup \{\infty\}$ be convex with $\Phi(1)=0$, where $\Phi(0)=\lim_{t\to0}\Phi(t)$. The $\Phi$-divergence of $\mu_1$ from $\mu_2$ is
\[
\mathcal D_\Phi(\mu_1\,\|\,\mu_2)
=
\int \Phi\left(\frac{\d\mu_1}{\d\mu_2}\right)\,\d\mu_2.
\]
We exclude affine generators $\Phi(t)=c(t-1)$, for which
$\mathcal D_\Phi\equiv0$.
Jensen's inequality gives $\mathcal D_\Phi(\mu_1\,\|\,\mu_2)\ge\Phi(1)=0$.
\end{definition}

\begin{table}[htbp]
\centering \footnotesize
\begin{tabular}{lll}
\toprule
Divergence \hspace{5em} & \quad\; $\Phi(t)$ \hspace{4em} & $\mathcal D_\Phi(\mu_1\,\|\,\mu_2)$ \\
\midrule
Forward KL & $\;\;\;\;\; t\log t$ & $\dkl(\mu_1\,\|\,\mu_2)$ \\
Reverse KL & $\;\;\;\; -\log t$ & $\dkl(\mu_2\,\|\,\mu_1)$ \\
Squared Hellinger & $\frac12(\sqrt t-1)^2$ & $\dhs(\mu_1 \,,\, \mu_2)$ \\
TV distance & $\;\;\,\frac12|t-1|$ & $\mathcal D_{\mathrm{TV}}(\mu_1 \,,\,\mu_2)$ \\
$\chi^2$ & $\;\;\;\;\,(t-1)^2$ & $\mathcal D_{\chi^2}(\mu_1\,\|\,\mu_2)$ \\
\bottomrule
\end{tabular}
\caption{Examples of $\Phi$-divergences. For the Kullback--Leibler (KL) divergences, we use the conventions $0\log0=0$ and $-\log0=+\infty$. Note that the squared Hellinger divergence and the total variation (TV) distance are symmetric.}
\label{tab:phi_divergences}
\end{table}

Common examples of $\Phi$-divergences are given in Table~\ref{tab:phi_divergences}.
They play different roles in posterior inference. 
The KL divergence is used to guide many variational inference algorithms~\citep{jordan1999introduction,minka2001expectation,wainwright2008graphical,blei2017variational}, and its expectation over the data (the mutual information) is widely used as a criterion in experimental design~\citep{lindley1956measure,huan2024optimal};
the squared Hellinger divergence is commonly used to quantify errors in density estimation~\citep{lecam1973convergence} and in posterior expectations~\citep{stuart2010inverse}; and the $\chi^2$ divergence governs the variance of importance sampling estimators~\citep{kong1992note,liu1996metropolized,cornebise2008adaptive}.

In this section, we begin with linear-Gaussian inverse problems to illustrate how the combined effect of ill-posedness and prior regularity can be exploited to construct a linear feature map that leads to an optimal posterior approximation.
We then discuss the generalization to nonlinear inverse problems, where the logarithmic Sobolev inequality (LSI) is used to bound the posterior approximation error and to guide the identification of feature maps.
We further extend these error certificates beyond the LSI to priors with heavier tails, and sharpen them for Gaussian priors using the dimensional LSI.
We also present amortized, data-free extensions that construct the feature map before the data are observed, and relate them to the dimension reduction of the parameter-to-observable map with respect to the prior uncertainty, as discussed in Section~\ref{sec:forward}.
The posterior approximation~\eqref{eq:posterior_decoding} leads to dimension-robust inverse problem solvers. One can concentrate computational effort on sampling the feature posterior $\apost^y_\tau$---for instance by applying Markov chain Monte Carlo methods~\cite{metropolis1953equation,hastings1970monte,tierney1994markov,liu2001monte} or measure transport methods~\cite{el2012bayesian,tabak2013family,liu2016stein,dolgov2020approximation,papamakarios2021normalizing,cui2022deep}---and then map the resulting feature samples to full-space parameter samples by drawing from the conditional prior. We illustrate this algorithmic design principle with sequential Monte Carlo (SMC) and MCMC algorithms, and show that, combined with a suitable correction step, they yield exact posterior samples with little or no additional computational effort.

\subsection{Feature coordinates, fibers, and posterior approximation class}

We first introduce common notation used in this section. 
For each value $\theta_\tau$ of the feature coordinates, the approximate posterior~\eqref{eq:posterior_decoding} replaces the conditional posterior on each fiber $F_\varphi(\theta_\tau) = \{x:\varphi(x)=\theta_\tau\}$ by the conditional prior. Therefore, as in the forward uncertainty quantification of Section~\ref{sec:forward}, the approximation errors in this section depend on the feature matrix $\matV_m$ only through the inactive subspace $\ker(\matV_m^\top)$ (cf.~Remark~\ref{rem:active_inactive}). For the analysis, it is convenient to complete the features with complementary coordinates that parametrize these fibers.

\begin{definition}[Feature coordinates]\label{def:feature_coordinates}
For a rank-$m$ feature matrix $\matV_m\in\mathbb R^{d\times m}$ and the resulting feature map $\varphi(x)=\matV_m^\top x$, choose $\matV_\perp\in\mathbb R^{d\times(d-m)}$ such that $\matV=[\matV_m,\matV_\perp]$ is invertible, and let $\matU=[\matU_m,\matU_\perp]=\matV^{-\top}$ be the dual basis. The feature and complement coordinates $\theta_\tau=\matV_m^\top x$ and $\theta_\perp=\matV_\perp^\top x$ satisfy
\begin{equation}\label{eq:feature_coordinates}
x = x(\theta_\tau, \theta_\perp) = \matU_m\theta_\tau+\matU_\perp\theta_\perp,
\end{equation}
where $\matU_\perp$ is a basis of $\ker(\matV_m^\top)$, so that each fiber $F_\varphi(\theta_\tau)$ is parametrized by $\theta_\perp$.
The feature map is \emph{prior-separating}\label{def:prior_separating} if $\matV_\perp$ can be chosen such that the coordinates $\Theta_\tau=\matV_m^\top X$ and $\Theta_\perp=\matV_\perp^\top X$ are independent under the prior, i.e., $\mu_0=\mu_{0,\tau}\otimes\mu_{0,\perp}$ in the coordinates $(\theta_\tau,\theta_\perp)$.
\end{definition}

\begin{example}[Gaussian priors]
\label{ex:separating_gaussian}
%Following the common convention of inverse problems, whenever the prior is Gaussian, we write it as $\mu_0=\mathcal N(0,\precmat_{\smash{0}}^{-1})$ in terms of its precision matrix $\precmat_{\smash{0}} = \covmat_{\smash{0}}^{-1}$.
%
Consider a Gaussian prior $\mu_0=\mathcal N(0,\precmat_{\smash{0}}^{-1})$ defined in terms of its precision matrix $\precmat_{\smash{0}} = \covmat_{\smash{0}}^{-1}$.
For any rank-$m$ feature matrix $\matV_m$, we can choose a $\precmat_{\smash{0}}$-orthonormal basis $\matU_\perp$ of $\ker(\matV_m^\top)$, that is, $\matU_\perp^\top\precmat_{\smash{0}}\matU_\perp^{}=\matI_{d-m}$, and set $\matV_\perp=\precmat_{\smash{0}}\matU_\perp$.
Since $[\matV_m,\matV_\perp]^{\top}[\matU_m,\matU_\perp] = \matI_d$, the dual basis is given by $[\matU_m,\matU_\perp]$ with $\matU_m=\covmat_{\smash{0}}\matV_m(\matV_m^\top\covmat_{\smash{0}}\matV_m)^{-1}$.
The coordinates $\Theta_\tau=\matV_m^\top X$ and $\Theta_\perp=\matV_\perp^\top X$ are jointly Gaussian under the prior, with the cross-covariance
\[
\matV_m^\top\covmat_{\smash{0}}\matV_\perp^{}=\matV_m^\top\covmat_{\smash{0}}\precmat_{\smash{0}}\matU_\perp^{}=\matV_m^\top\matU_\perp^{}=0,
\]
so they are independent under the prior. Furthermore, $\Theta_\perp\sim\mathcal N(0,\matI_{d-m})$ as $\matV_\perp^\top\covmat_{\smash{0}}\matV_\perp^{}=\matU_\perp^\top\precmat_{\smash{0}}\matU_\perp^{}=\matI_{d-m}$.
Thus, every linear feature map is prior-separating for a Gaussian prior. If, in addition, $\matV_m^\top\covmat_{\smash{0}}\matV_m^{}=\matI_m$, then $(\Theta_\tau,\Theta_\perp)\sim\mathcal N(0,\matI_d)$.
\end{example}

\begin{example}[Product-form priors]
\label{ex:separating_product}
Consider product-form priors $\mu_0(\d x)=\prod_{i=1}^d\rho_i(x_i)\,\d x_i$, as for the uniform Karhunen--Lo\`eve coefficients~\eqref{eq:kl_expansion_uniform} or the Laplace coefficients of the Besov prior~\eqref{eq:besov} with $a=1$.
Choose an index set $\tau\subset\{1,\ldots,d\}$ with $|\tau|=m$, for instance the leading $m$ Karhunen--Lo\`eve modes or the coarsest wavelet levels.
Let $\matV_m$ consist of the canonical basis vectors $e_i$ with $i\in \tau$, and let $\matV_\perp$ consist of the remaining canonical basis vectors. Then $\Theta_\tau$ and $\Theta_\perp$ are independent, so the feature map is prior-separating. Unlike in the Gaussian case, general rotations destroy separation for non-Gaussian coordinates by the Darmois--Skitovich theorem, so prior-separating feature maps are essentially coordinate selections.
\end{example}

\begin{definition}[Posterior approximation class]\;\;
\label{def:posterior_approximation_class}
We call a likelihood profile $(\theta_\tau,y)\mapsto\alike^y(\theta_\tau)$ \emph{admissible} if it is positive, jointly measurable in $(\theta_\tau,y)$, and integrable with respect to the prior, i.e., $\rho_\tau(y)<\infty$. For a rank-$m$ feature matrix $\matV_m$, we denote by $\mathscr A(\matV_m)$ the class of posterior approximations~\eqref{eq:posterior_decoding} obtained from all admissible likelihood profiles.
\end{definition}

\begin{remark}\label{rem:class_invariance}
The class $\mathscr A(\matV_m)$ depends on $\matV_m$ only through $\range(\matV_m)$, or equivalently through the inactive subspace $\ker(\matV_m^\top)$. Indeed, for any invertible $\matS\in\mathbb R^{m\times m}$, the feature map of $\tilde \matV_m = \matV_m \matS$ is $\tilde \varphi(\cdot) = \matS^\top \varphi(\cdot)$, so every likelihood profile $\alike^y$ for $\matV_m$ corresponds to the profile $\tilde\alike^y=\alike^y\circ \matS^{-\top}$ for $\tilde \matV_m$, with
\[
  \tilde\alike^y\circ\tilde\varphi(x)
  = \alike^y\big(\matS^{-\top}\matS^\top \matV_m^\top \,x\big)
  = \alike^y\circ\varphi(x).
\]
Thus, $\mathscr A(\matV_m \matS)=\mathscr A(\matV_m)$, and the feature matrix can be normalized without loss of generality, for instance such that $\matV_m^\top\covmat_{\smash{0}}\matV_m^{}=\matI_m^{}$ for a Gaussian prior.
\end{remark}

\begin{remark}[Computation with the feature coordinates]\label{rem:projector}
The dual basis $\matU_m$ satisfies $\matV_m^\top\matU_m^{}=\matI_m$, so that $\Pi=\matU_m^{}\matV_m^\top$ is a projector onto $\range(\matU_m)$ along $\ker(\matV_m^\top)$. The complementary component $x_\perp=\matU_\perp\theta_\perp$ can then be represented in the original coordinates as $x_\perp=(\matI_d-\Pi)\,x$, so that $x=\matU_m\theta_\tau+x_\perp$.
For a Gaussian prior and the dual basis of Example~\ref{ex:separating_gaussian}, the components $\matV_m^\top X$ and $(\matI_d-\Pi)X$ are independent under the prior, so that a draw from the complementary prior can be obtained by $(\matI_d-\Pi)Z$ with $Z\sim\mu_0$. 
Both operations require only prior samples and multiplications with the rank-$m$ matrices $\matV_m$ and $\matU_m$. For coordinate selection with product priors, the projector sets the selected coordinates to zero, and the complement is drawn from the priors of the unselected coordinates.
\end{remark}

As shown in Remark~\ref{rem:projector}, the high-dimensional complementary bases $\matV_\perp$ and $\matU_\perp$ never need to be formed in practice. They are introduced only for deriving and stating the error certificates.
Identifying the feature map requires only the feature matrix $\matV_m$, and computing the posterior approximations additionally requires the dual basis $\matU_m$.
Furthermore, the certificates do not depend on the choice of $\matV_\perp$, as they depend on $\matV_m$ only through $\ker(\matV_m^\top)$. We use the feature coordinates and these conventions throughout this section without reintroducing them.

\subsection{Linear-Gaussian inverse problems}

Recall that the statistical models of a linear-Gaussian inverse problem with a centered prior are
\[
X\sim\mathcal N(0,\covmat_{\smash{0}}),
\qquad
Y\mid X\sim \mathcal N(\pto X,\obscov),
\]
which yield the posterior distribution $\mu^y=\mathcal N(\vecm(y),\covmat)$ with
\[
\covmat = \covmat_{\smash{0}}-\covmat_{\smash{0}}\pto^\top\covmat_{\smash{Y}}^{-1}\pto\covmat_{\smash{0}},
\qquad
\vecm(y) = \covmat_{\smash{0}}\pto^\top\covmat_{\smash{Y}}^{-1} y ,
\]
where $\covmat_{\smash{Y}} = \pto\covmat_{\smash{0}}\pto^\top + \obscov$ is the covariance of the prior predictive distribution of data $\mu_Y = \mathcal N (0, \covmat_{\smash{Y}})$.
Equivalently, the posterior precision and mean can be expressed as
\begin{equation}\label{eq:linear_posterior_prec}
\precmat=\precmat_{\smash{0}} +\likefisher, \qquad \likefisher = \pto^\top\obscov^{-1}\pto,\qquad \vecm(y) = \precmat^{-1}\pto^\top\obscov^{-1}y,
\end{equation}
where $\precmat_{\smash{0}}^{} = \covmat_{0}^{-1}$ is the prior precision matrix and $\likefisher$ is the likelihood Fisher information.
However, these simple formulas cannot be applied directly to high-dimensional inverse problems. When the unknown parameter is the discretization of a spatially distributed field, the discretized dimension $d$ can range from $10^4$ to $10^7$ or more.
The resulting posterior covariance and precision matrices are usually dense, so their storage complexity scales as $\mathcal O(d^2)$ and the computational complexity of direct factorization scales as $\mathcal O(d^3)$. This makes basic posterior computations, such as sampling and computing variances, practically infeasible.
The key observation that makes the problem computationally tractable is that the likelihood Fisher information $\likefisher$ often has rapidly decaying eigenvalues (cf.\ Section~\ref{sec:adv_example_soln} for an example). Thus, its low-rank factorizations~\cite{flath2011fast, bui2012extreme,bui2013computational} can be computed efficiently by Lanczos or randomized methods with only $\mathcal O(m)$ matrix-vector products with the likelihood Fisher information~\cite{lanczos1950iteration,saad2011numerical,halko2011finding,martinsson2020randomized}, where $m \ll d$ and is often independent of the discretization dimension.

The eigenvalue decay of the likelihood Fisher information can be further accelerated by
prior preconditioning~\cite{martin2012stochastic,bui2013computational,spantini2015optimal}, in which the eigenpairs of the preconditioned Fisher information, $\covmat_{\smash{0}} \likefisher$, are given by the generalized eigenvalue problem
\begin{equation}\label{eq:generalized_eigen}
  \likefisher u_k=\lambda_k\precmat_{\smash{0}} u_k,
  \qquad \lambda_1\geq\cdots\geq\lambda_d\geq0.
\end{equation}
We orthonormalize the eigenvectors in the $\precmat_{\smash{0}}$-weighted inner product, so that the prior precision and the likelihood Fisher information are simultaneously diagonalized:
\[
  u_i^\top \precmat_{\smash{0}} u_j^{} = \delta_{ij},
  \qquad
  u_i^\top \likefisher u_j^{} = \lambda_i\,\delta_{ij}.
\]
Here, the generalized eigenvalues play exactly the same role as the factors $\lambda_k$ in the posterior precision of the one-dimensional advection-diffusion example; see~\eqref{eq:linear_fourier_prec}. %In that example, the Fourier basis gives the eigenvectors up to normalization.
In that example, each factor $\lambda_k$ combines three effects: prior regularization through the covariance eigenvalue $\gamma_k$, the ill-posedness of the parameter-to-observable map through the damping factor $a_k$, and the observational uncertainty through the noise level $\sigma$. For general linear-Gaussian inverse problems, the generalized eigenvalues capture the same interplay.
Next, we show how these generalized eigenpairs $(\lambda_k, u_k)$ lead to an optimal posterior approximation.

\begin{definition}[Weighted SVD]\label{def:weighted_SVD}
Let $r$ denote the rank of $\pto$. The eigenpairs $(\lambda_k,u_k)$ of~\eqref{eq:generalized_eigen} yield a weighted singular value decomposition (SVD) of the parameter-to-observable map:
\begin{equation*}%\label{eq:linear_svd}
  \pto
  =\sum_{i=1}^{r}\sqrt{\lambda_i^{}}\, w_i^{} u_i^\top \precmat_{\smash{0}},
  \qquad
  w_i^{}=\frac1{\sqrt{\lambda_i}}\,\pto u_i\in\mathbb R^q,
  \qquad
  w_i^\top\obscov^{-1}w_j^{} = \delta_{ij}.
\end{equation*}
\end{definition}

\begin{remark}\label{rem:separation}
Complete $\{w_1,\ldots,w_r\}$ to a $\obscov^{-1}$-orthonormal basis $\{w_1,\ldots,w_q\}$ of $\mathbb R^q$, and define the parameter and data coordinates $\Theta_i=u_i^\top\precmat_{\smash{0}}X$ and $\hat Y_i=w_i^\top\obscov^{-1}Y$. Then, the observation process separates into independent channels
\[
\Theta_i\sim\mathcal N(0,1),
\qquad
\hat Y_i\mid\Theta_i\sim\mathcal N\big(\sqrt{\lambda_i}\,\Theta_i,1\big),
\qquad i=1,\ldots,r.
\]
Given observed data $\hat y_i=w_i^\top\obscov^{-1}y$, the posterior of each channel is
\[
\Theta_i\mid\hat Y_i=\hat y_i
\sim\mathcal N\Big(\frac{\sqrt{\lambda_i}}{1+\lambda_i}\,\hat y_i,\;\frac{1}{1+\lambda_i}\Big),
\qquad i=1,\ldots,r.
\]
When $r<q$, the remaining data coordinates $\hat Y_{>r}\sim\mathcal N(0,\matI_{q-r})$ are independent of $X$, and when $r<d$, the remaining parameter coordinates $\Theta_{>r}\sim\mathcal N(0,\matI_{d-r})$ are unobserved, so their posterior coincides with the prior.
Then, the relative variance reduction in each $\Theta_i$ satisfies
\[
\frac{\Var_{\mu_0}[\Theta_i] - \Var_{\mu^y}[\Theta_i]}{\Var_{\mu_0}[\Theta_i]} = \frac{\lambda_i}{1 + \lambda_i} \in [0, 1),
\qquad
i = 1, \ldots, d.
\]
\end{remark}

Since the relative variance reduction is increasing in $\lambda_i$, the generalized eigenvalues rank the coordinates $\Theta_i$ by how strongly the data reduce their uncertainty relative to the prior.
The eigenvectors $(u_i)_{i = 1}^m$ corresponding to the $m$ largest generalized eigenvalues therefore identify the directions most informed by the likelihood relative to the prior in the original parameter space.
If $m$ is chosen such that the remaining eigenvalues $(\lambda_i)_{i >m}$ are small, the posterior is nearly indistinguishable from the prior in the complementary directions
$(u_i)_{i >m}$.
We collect the leading eigenvectors in a basis matrix $\matU_m=[u_1,\ldots,u_m]\in\mathbb R^{d\times m}$. We complete $\matU_m$ with $\matU_\perp=[u_{m+1},\ldots,u_d]\in\mathbb R^{d\times(d-m)}$ to the $\precmat_{\smash{0}}$-orthonormal basis $\matU=[\matU_m,\matU_\perp]$.

Collecting the first $m$ coordinates $\Theta_i=u_i^\top\precmat_{\smash{0}}X$ and the remaining ones separately gives the \emph{likelihood-informed feature map} and its \emph{complementary map}
\[
  \varphi_\diamond(x) = (\matV_m^\diamond)^\top x,
  \quad
  \varphi_\perp(x) = (\matV_\perp^\diamond)^\top x,
  \quad
  (\matV_m^\diamond)^\top = \matU_m^\top \precmat_{\smash{0}},
  \quad
  (\matV_\perp^\diamond)^\top = \matU_\perp^\top \precmat_{\smash{0}}.
\]
We denote the resulting feature and complement coordinates by $\Theta_\tau^{}=(\matV_m^\diamond)^\top X$ and $\Theta_\perp^{}=(\matV_\perp^\diamond)^\top X$. Since $\matU_\perp$ is a $\precmat_{\smash{0}}$-orthonormal basis of $\ker((\matV_m^\diamond)^\top)$ and $\matV_\perp^\diamond=\precmat_{\smash{0}}\matU_\perp^{}$, these are the feature coordinates of Example~\ref{ex:separating_gaussian}, so that $\Theta_\tau$ and $\Theta_\perp$ are independent standard Gaussian vectors under the prior, with the dual basis $[\matV_m^\diamond,\matV_\perp^\diamond]^{-\top}=[\matU_m,\matU_\perp]$.
The parameter can be reconstructed from these coordinates by
\begin{equation}\label{eq:parameter_factorization}
  X = x(\Theta_\tau,\Theta_\perp) = \matU_m\Theta_\tau+\matU_\perp\Theta_\perp,
\end{equation}
and the posterior becomes
\[
\mu^y(\d\theta_\tau,\d\theta_\perp)
= \frac{\rho_{Y|X}(y\mid \matU_m\theta_\tau+\matU_\perp\theta_\perp)}{\rho_Y(y)}\,\mu_{0,\tau}(\d\theta_\tau)\,\mu_{0,\perp}(\d\theta_\perp),
\]
where $\rho_Y(y)$ is the density of the prior predictive distribution $\mu_Y$
evaluated at $y$.

Since the discarded generalized eigenvalues $(\lambda_i)_{i>m}$ are small, the likelihood depends only weakly on $\theta_\perp$ relative to the prior. We can therefore approximate the likelihood by a function of $\theta_\tau$ alone, fixing $\theta_\perp$ at its prior mean, $\theta_\perp=0$.
This gives the \emph{conditional likelihood profile}
\begin{equation}\label{eq:conditional_likelihood}
  \alike_{\smash{\perp=0}}^y(\theta_\tau) = \rho_{Y|X}(y\mid \matU_m \theta_\tau).
\end{equation}
With this profile, the feature posterior~\eqref{eq:posterior_encoding} and the full-space posterior approximation are
\[
\apost_{\smash{\tau,\perp=0}}^y(\d \theta_\tau)  = \frac{\alike_{\smash{\perp=0}}^y(\theta_\tau)}{\rho_{\tau}(y)} \mu_{0,\tau}(\d \theta_\tau),
\qquad
\apost^y_{\smash{\varphi_\diamond, \perp=0}}(\d x) = x_\sharp\,\big( \apost_{\smash{\tau,\perp=0}}^y \otimes \mu_{0,\perp}\big).
\]
A sample from the full-space approximation $\apost^y_{\smash{\varphi_\diamond, \perp=0}}$ is generated by independently drawing $\Theta_\tau\sim\apost_{\smash{\tau,\perp=0}}^y$ and $\Theta_\perp\sim\mu_{0,\perp}$, and then setting $X = x(\Theta_\tau,\Theta_\perp)$.

\begin{proposition}\label{prop:post_approx}
Consider the linear-Gaussian inverse problem with $X\sim\mu_0=\mathcal N\big(0,\precmat_{\smash{0}}^{-1}\big)$ and $Y\mid X\sim\mathcal N(\pto X,\obscov)$.
Let $(\lambda_i,u_i)_{i=1}^m$ be the leading generalized eigenpairs of~\eqref{eq:generalized_eigen}, with $\lambda_1\geq\cdots\geq\lambda_m>0$, and let $w_i$ be the corresponding left singular vectors as in Definition~\ref{def:weighted_SVD}.
Then the approximate posterior obtained from the
feature map $\varphi_\diamond$ and the conditional likelihood profile~\eqref{eq:conditional_likelihood} is Gaussian, $\apost^y_{\smash{\varphi_\diamond, \perp=0}}=\mathcal N\big(\widetilde \vecm(y),\widetilde\covmat\big)$, with
\begin{equation}\label{eq:post_approx_mean_cov}
  \widetilde \vecm(y) = \sum_{i=1}^m \frac{\sqrt{\lambda_i}}{1+\lambda_i}\,\hat y_i\,u_i,
  \quad
  \widetilde\covmat = \covmat_{\smash{0}} - \sum_{i=1}^m \frac{\lambda_i}{1+\lambda_i}\,u_i^{} u_i^\top,
  \quad \hat y_i = w_i^\top\obscov^{-1}y.
\end{equation}
\end{proposition}

\begin{proof}
Let $r = \rank(\pto)$. By the observation channel separation in Remark~\ref{rem:separation}, the likelihood factorizes as
\[
  \rho_{Y|X}(y\mid x) \propto \prod_{i=1}^{r}\ell_i(\theta_i),
  \qquad
  \ell_i(\theta_i)=\exp\Big(-\frac12\big(\hat y_i-\sqrt{\lambda_i}\,\theta_i\big)^2\Big),
\]
with $\theta_i=u_i^\top\precmat_{\smash{0}}x$.
Fixing $\theta_\perp=0$ turns the terms $\ell_i(\theta_i)$ with $i>m$ into functions depending only on $y$, so the conditional likelihood profile is proportional to $\prod_{i=1}^m\ell_i(\theta_i)$, which effectively truncates the last $r - m$ observation channels.
The feature posterior is therefore the product of the channel posteriors in Remark~\ref{rem:separation} for $i\le m$, while $\Theta_i\sim\mathcal N(0,1)$ for $i>m$ under the approximation. Transforming back with~\eqref{eq:parameter_factorization} gives the mean $\widetilde \vecm(y)$ and the covariance
\[
  \widetilde\covmat
  = \sum_{i=1}^m \frac{1}{1+\lambda_i}\,u_i^{} u_i^\top + \sum_{i=m+1}^d u_i^{} u_i^\top
  = \covmat_{\smash{0}} - \sum_{i=1}^m \frac{\lambda_i}{1+\lambda_i}\,u_i^{} u_i^\top,
\]
where the last equality uses $\matU \matU^\top=\covmat_{\smash{0}}$, which follows from
$\matU^\top\precmat_{\smash{0}}\matU=\matI_d$.
\end{proof}

\begin{remark}
Computing the posterior covariance $\widetilde\covmat$ and mean $\widetilde \vecm(y)$ in Proposition~\ref{prop:post_approx} requires only the leading $m$ generalized eigenpairs $(\lambda_i,u_i)_{i = 1}^m$, whereas the complementary eigenvectors $(u_i)_{i>m}$ are never formed.
\end{remark}

\begin{remark}[Approximation error]\label{rem:linear_error}
The forward KL error of the approximation in Proposition~\ref{prop:post_approx} has a closed form. 
Recall that the forward KL divergence between two Gaussian measures on $\mathbb R^d$ is
\begin{equation}\label{eq:gaussian_KL}
\begin{aligned}
\dkl\big(\mathcal N(\vecm_1,\covmat_1)\,\big\|\,\mathcal N(\vecm_2,\covmat_2)\big) \hspace{-0.31\textwidth}  & \\
& = \frac12\Big(\trace\big(\covmat_2^{-1}\covmat_1^{}\big)-d+\|\vecm_1-\vecm_2\|_{\covmat_2^{-1}}^2-\log\det(\covmat_2^{-1}\covmat_1^{})\Big).
\end{aligned}
\end{equation}
By Remark~\ref{rem:separation}, both $\mu^y$ and $\apost^y_{\smash{\varphi_\diamond,\perp=0}}$ are products over the channels $\Theta_i$. They agree for $i\leq m$. For $i>m$, the posterior $\mathcal N\big((1+\lambda_i)^{-1}\sqrt{\lambda_i}\,\hat y_i,(1+\lambda_i)^{-1}\big)$ is replaced by the prior $\mathcal N(0,1)$ in the approximation for each channel. This gives the forward KL error
\begin{equation}\label{eq:linear_KL_error}
\dkl\big(\mu^y\,\big\|\,\apost^y_{\smash{\varphi_\diamond,\perp=0}}\big)
=\frac12\sum_{i=m+1}^d\Big(\log(1+\lambda_i)-\frac{\lambda_i}{1+\lambda_i}+\frac{\lambda_i\,\hat y_i^2}{(1+\lambda_i)^2}\Big),
\end{equation}
where the first two terms account for the difference in the variance and the last term for the difference in the mean.
Since $\hat Y_i\sim\mathcal N(0,1+\lambda_i)$ under the prior predictive distribution, we have $\E_{Y\sim\mu_Y}[\hat Y_i^2]=1+\lambda_i$, so that the expected KL error becomes
\begin{equation}\label{eq:linear_KL_error_df}
\E_{Y\sim\mu_Y}\Big[\dkl\big(\mu^Y\,\big\|\,\apost^Y_{\smash{\varphi_\diamond,\perp=0}}\big)\Big]
=\frac12\sum_{i=m+1}^d\log(1+\lambda_i),
\end{equation}
which depends only on the discarded eigenvalues. By Theorem~\ref{thm:linear_f_optimality} below, this is the smallest expected KL error over all data-independent rank-$m$ feature maps and admissible likelihood profiles.
Other $\Phi$-divergences can be computed in the same way from the Gaussian channels, with more involved expressions.
\end{remark}

At the heart of Proposition~\ref{prop:post_approx}, the posterior is approximated by a likelihood-informed low-rank update that captures the difference between the prior and the posterior. 
\citet{spantini2015optimal} established several optimality properties of this approximation.
The approximate covariance $\widetilde\covmat$ in~\eqref{eq:post_approx_mean_cov} is optimal over the approximation class
\[
\mathscr C_m = \big\{\widehat\covmat=\covmat_{\smash{0}} - \matB \matB^\top : \matB\in\mathbb R^{d\times m},\;\widehat\covmat\succ0\big\},
\]
under a class of spectral losses defined through the generalized eigenvalues of the matrix pencil $(\widehat\covmat,\covmat)$. The class of loss functions includes the forward and reverse KL and squared Hellinger divergences between Gaussian measures with a common mean.
The approximate mean $\widetilde \vecm(y)$ in~\eqref{eq:post_approx_mean_cov} is optimal among linear maps of the data of rank at most $m$,
\[
\mathscr M_m = \big\{\widehat \vecm(y) = \matA y : \matA\in\mathbb R^{d\times q},\; \rank(\matA)\le m\big\},
\]
under the Bayes risk
\(
\E_{X,Y} [\|\matA Y-X\|_{\smash{\covmat^{-1}}}^2]
=
d+ \E_{Y\sim\mu_Y}[\|\matA Y-\vecm(Y)\|_{\smash{\covmat^{-1}}}^2].
\)
%where $\mu_Y$ is the prior predictive distribution of data.
%
A direct combination of these results shows that the approximation~\eqref{eq:post_approx_mean_cov} minimizes the reverse KL divergence, averaged over $\mu_Y$, over the product class $\{\mathcal N(\widehat \vecm(y),\widehat\covmat):\widehat \vecm(y) \in \mathscr M_m , \widehat\covmat\in\mathscr C_m\}$. These results are extended to the infinite-dimensional linear-Gaussian setting by \citet{carere2026covariance,carere2027mean}.

The same principle is used extensively for designing accelerated solvers of linear inverse problems.
\citet{chung2014efficient,chung2017optimal} construct optimal low-rank regularized inverse operators that minimize the Bayes risk. These give rank-constrained approximations of the posterior mean as a linear map of the data, and can be learned from training data when the parameter-to-observable map is not available explicitly.
From the perspective of iterative solvers, \citet{calvetti2005priorconditioners} and \citet{calvetti2018bayes} show that preconditioning Krylov subspace methods with a factor of the prior precision restricts the iterates to subspaces informed by both the prior and the data.
In hierarchical linear models, where the prior and noise variances are also unknown, low-rank approximations as in Proposition~\ref{prop:post_approx} are used to accelerate MCMC for sampling the joint posterior of the parameter and the hyperparameters~\citep{brown2018low,saibaba2019efficient}.

Control-theoretic model reduction offers another perspective on this type of low-rank update for linear dynamical systems with unknown initial conditions.
Hessian-based model reduction~\citep{bashir2008hessian} uses the dominant eigenvectors of the Hessian as initial conditions to construct reduced models, and \citet{lieberman2013hessian} show that the Hessian coincides with the observability Gramian, so that these reduced models serve both inversion and prediction.
\citet{lieberman2013goal} identify the parameter modes that are both informed by the data and required for predicting a quantity of interest, which leads to a dimensionally optimal subspace for goal-oriented inference.
\citet{qian2022model} interpret the prior covariance and the likelihood Fisher information as the reachability and observability Gramians, so that balanced truncation yields a reduced dynamical system, whose posterior covariance approximations are near-optimal in the form of Proposition~\ref{prop:post_approx}.

%To set the stage for dimension reduction in general nonlinear inverse problems,

Instead of treating the posterior mean and covariance separately, the classes $\mathscr A(\matV_m)$ of Definition~\ref{def:posterior_approximation_class} approximate the entire posterior through a common feature map. We now show that the approximation in Proposition~\ref{prop:post_approx} is optimal over all these classes $\mathscr A(\matV_m)$ with respect to every $\Phi$-divergence, for all rank-$m$ feature matrices.
The following data-processing inequality for $\Phi$-divergences is useful in the proof of optimality.

\begin{lemma}[Data-processing inequality]\label{lem:data_processing}
Let $\mu'$ and $\mu$ be probability measures on some state space $E$. Suppose $\mu'$ is absolutely continuous with respect to $\mu$, that is, $\mu'\ll\mu$. Let $\mathcal T:E\to F$ be a
measurable map. Then
\[
  \mathcal D_\Phi(\mathcal T_\sharp\,\mu'\,\|\,\mathcal T_\sharp\,\mu)\leq\mathcal D_\Phi(\mu'\,\|\,\mu),
\]
with equality if $\mathcal T$ is invertible.
\end{lemma}

\begin{proof}
We follow the proof in~\citet{liese2006divergences}. Define the density ratio $R=\d\mu'/\d\mu$, so that
\(
  \mathcal D_\Phi(\mu'\,\|\,\mu)=\E_{X \sim \mu}[\Phi(R(X))],
\)
and $\E_{X \sim \mu}[h(X)\,R(X)]=\E_{X'\sim \mu'}[h(X')]$ for every bounded measurable function $h$ on $E$.
Define the conditional expectation of the density ratio given the transformed variable as $R_{\mathcal T}(z)=\E_{X \sim \mu}[R(X)\mid {\mathcal T}(X) = z]$. For every bounded measurable function $h$ on $F$, we have
\begin{align*}
  \E_{Z' \sim {\mathcal T}_\sharp\mu'}[h(Z')]
  & = \E_{X\sim\mu}\big[h({\mathcal T}(X))\,R(X)\big] \\
  & = \E_{X\sim\mu}\Big[h({\mathcal T}(X))\,\E_{X\sim\mu}\big[R(X)\mid {\mathcal T}(X)\big]\Big] \\
  & = \E_{Z\sim {\mathcal T}_\sharp\mu}\big[h(Z)\,R_{\mathcal T}(Z)\big].
\end{align*}
Thus, $R_{\mathcal T}$ is the density ratio of ${\mathcal T}_\sharp\mu'$ with respect to $\mathcal T_\sharp\mu$.
Pushing forward both measures under ${\mathcal T}$ replaces the density ratio $R$ by its $\mu$-weighted average over the fiber  $\{x: {\mathcal T}(x) = z\}$. Since $\Phi$ is convex, Jensen's inequality gives
\begin{align*}
  \mathcal D_\Phi({\mathcal T}_\sharp\mu'\,\|\,{\mathcal T}_\sharp\mu)
  & = \E_{X\sim\mu}\big[\Phi\big(R_{\mathcal T}({\mathcal T}(X))\big)\big] \\
  & \leq \E_{X\sim\mu}\big[\E_{X\sim\mu}[\Phi(R(X))\mid {\mathcal T}(X)]\big] \\
  & = \E_{X\sim\mu}\big[\Phi(R(X))\big] = \mathcal D_\Phi(\mu'\,\|\,\mu).
\end{align*}
Since applying the same invertible map to both arguments leaves the $\Phi$-divergence unchanged, equality is attained when ${\mathcal T}$ is invertible.
\end{proof}

\begin{theorem}\label{thm:linear_f_optimality}
Consider a linear-Gaussian inverse problem and its rank-$m$ posterior approximation $\apost_{\smash{\varphi_\diamond, \perp=0}}^y$ of Proposition~\ref{prop:post_approx}, with $1\leq m\leq\rank(\pto)$.
Then, for every $\Phi$ as in Definition~\ref{def:phi-div}, every rank-$m$ feature matrix $\matV_m\in\mathbb R^{d\times m}$ chosen independently of data, and every posterior approximation $\apost_\varphi^y\in\mathscr A(\matV_m)$, we have
\begin{equation}\label{eq:linear_f_optimality}
\E_{Y\sim\mu_Y}\left[\mathcal D_\Phi\big(\mu^Y\,\|\,\apost^Y_{\smash{\varphi_\diamond, \perp=0}}\big)\right]
\leq
\E_{Y\sim\mu_Y}\left[\mathcal D_\Phi\big(\mu^Y\,\|\,\apost_\varphi^Y\big)\right].
\end{equation}
That is, $\apost^Y_{\smash{\varphi_\diamond, \perp=0}}$ is optimal over all choices of the linear feature map and all admissible likelihood profiles.
\end{theorem}

%and recall that $\lambda_k=0$ for $k>r$

\begin{proof}
Let $r = \rank(\pto)$, $n=d-m$ be the dimension of complement coordinates, and $h = \min(n,q)$. If $m=r$, the approximation $\apost^y_{\smash{\varphi_\diamond, \perp=0}}$ is exact, so it is sufficient to consider $m<r$.
%
%\paragraph{Step 1: prior normalization.}
%
By Remark~\ref{rem:class_invariance}, $\mathscr A(\matV_m)=\mathscr A(\matV_m\matS)$ for any invertible $\matS\in\mathbb R^{m\times m}$, so taking $\matS=(\matV_m^\top\covmat_{\smash{0}}\matV_m)^{-1/2}$ we may assume $\matV_m^\top\covmat_{\smash{0}}\matV_m^{}=\matI_m$ without loss of generality.
By Example~\ref{ex:separating_gaussian}, we can then choose $\matV_\perp\in\mathbb R^{d\times n}$ such that the coordinates $\Theta_\tau=\matV_m^\top X$ and $\Theta_\perp=\matV_\perp^\top X$ satisfy $(\Theta_\tau,\Theta_\perp)\sim\mathcal N(0,\matI_d)$ under the prior.
Since applying the same invertible change of coordinates to both arguments leaves the $\Phi$-divergence unchanged, working with the coordinates $(\Theta_\tau, \Theta_\perp)$ does not affect the divergences below.

%\paragraph{Step 1: marginal lower bound.}
Define the exact and approximate joint laws of $(\Theta_\tau, \Theta_\perp,Y)$ by
\[
\begin{aligned}
\mathbb P(\d \theta_\tau, \d \theta_\perp,\d y) & = \mu^y(\d \theta_\tau, \d \theta_\perp)\,\mu_Y(\d y),\\
\mathbb Q(\d \theta_\tau, \d \theta_\perp,\d y) & = \apost_\varphi^y(\d \theta_\tau, \d \theta_\perp)\,\mu_Y(\d y).
\end{aligned}
\]
Since both laws share the data marginal $\mu_Y$, the right-hand side of~\eqref{eq:linear_f_optimality} is the $\Phi$-divergence between the exact and approximate joint laws of $(X,Y)$. That is,
\[
\E_{Y\sim\mu_Y}[\mathcal D_\Phi(\mu^Y\,\|\,\apost_\varphi^Y)] = \mathcal D_\Phi(\mathbb P\,\|\,\mathbb Q).
\]
Under $\mathbb P$, the law of $(\Theta_\perp,Y)$ is
\[
\mathbb P_{\perp,Y}=\mathcal N\left(0,\begin{bmatrix} \matI_n & \matV_{\smash{\perp}}^\top\covmat_{\smash{0}}\pto^\top\\ \pto\covmat_{\smash{0}}\matV_\perp & \covmat_{\smash{Y}}\end{bmatrix}\right),
\qquad  \covmat_{\smash{Y}}=\pto\covmat_{\smash{0}}\pto^\top+\obscov.
\]
Under $\mathbb Q$, prior separation gives $\Theta_\perp\sim\mu_{0,\perp}$ independently of $Y$, so the law of $(\Theta_\perp,Y)$ is
\[
\mathbb Q_{\perp,Y} = \mu_{0,\perp}\otimes\mu_Y=\mathcal N\left(0,\begin{bmatrix} \matI_n & 0\\ 0 & \covmat_{\smash{Y}}\end{bmatrix}\right).
\]
Applying Lemma~\ref{lem:data_processing} to the marginal map $(\theta_\tau, \theta_\perp,y)\mapsto(\theta_\perp,y)$ gives
\begin{equation}\label{eq:marginal_lb}
\mathcal D_\Phi(\mathbb P\,\|\,\mathbb Q) \geq
\mathcal D_\Phi\big(\mathbb P_{\perp,Y}\,\big\|\,\mu_{0,\perp}\otimes\mu_Y\big) .
\end{equation}
The right-hand side measures the dependence between the discarded coordinates $\Theta_\perp$ and the data $Y$ under the exact law $\mathbb P$. It does not depend on the feature posterior approximation $\apost_\tau^y$.
Denote the marginal posteriors of $\Theta_\tau$ and $\Theta_\perp$ by $\mu_\tau^y$ and $\mu_\perp^y$, respectively.
The bound is attained if $\Theta_\tau$ and $\Theta_\perp$ are independent under the posterior, i.e., $\mu^y=\mu_\tau^y\otimes\mu_\perp^y$, and the feature posterior preserves the exact posterior marginal, i.e., $\apost_\tau^y=\mu_\tau^y$.
Our proof is based on assessing the gap between $\mathcal D_\Phi(\mathbb P\,\|\,\mathbb Q)$ and its lower bound~\eqref{eq:marginal_lb}.

Applying data whitening $\tilde Y=\covmat_{\smash{Y}}^{-1/2}Y$ then gives
\[
\mathbb P_{\perp,\tilde Y} = \mathcal N\left(0, \, \begin{bmatrix} \matI_n & \matB_\matV\\ \matB_\matV^\top & \matI_q\end{bmatrix} \right),
\quad \mathbb Q_{\perp,\tilde Y} = \mathcal N(0,\matI_{n+q}),
\quad
\matB_\matV=\matV_{\smash{\perp}}^\top\covmat_{\smash{0}}\pto^\top\covmat_{\smash{Y}}^{-1/2} .%\in \mathbb R^{n \times q},
\]
%and $\mathbb Q_{\perp,\tilde Y} = \mathcal N(0,I_{n+q})$.
%
Let $\matB_\matV^{} = \matO_1^{} \matZ \matO_2^\top$ be an SVD with orthogonal $\matO_1\in\mathbb R^{n\times n}$ and $\matO_2\in\mathbb R^{q\times q}$, and singular values $z_1\geq\cdots\geq z_h\geq0$.
The unitary map $(\theta_\perp,\tilde y)\mapsto(\matO_1^\top \theta_\perp,\matO_2^\top\tilde y)$ leaves $\mathcal N(0,\matI_{n+q})$ unchanged and, after reordering the coordinates, transforms $\mathbb P_{\perp,\tilde Y}$ into $\widetilde{\mathbb P}_{2h}\otimes \mathcal N(0,\matI_{|n-q|})$, where
\[
%\widetilde{\mathbb P}_{2h}\otimes \mathcal N\big(0,I_{|n-q|}\big),
%
\widetilde{\mathbb P}_{2h}( z_1,\ldots, z_h) = \bigotimes_{i=1}^{h}\mathcal N\bigg(0,\begin{bmatrix}1& z_i \\  z_i &1\end{bmatrix}\bigg)
\]
is the product of $h$ centered bivariate Gaussians with correlations  $ z_i$.
The data whitening and the unitary map leave the $\Phi$-divergence unchanged. Furthermore, the remaining $|n-q|$ coordinates can be dropped, as they are independent of the others and identically distributed under both laws. The lower bound therefore becomes
\begin{align}\label{eq:phi_canonical}
  \mathcal D_\Phi\big(\mathbb P_{\perp,Y}\big\|\mu_{0,\perp}\!\otimes\!\mu_Y\big)
  = \mathcal D_\Phi\big(\widetilde{\mathbb P}_{2h}( z_1{,}{.}{.}{.}, z_h) \big\|\mathcal N(0,\matI_{2h})\big)
  =: e_\Phi( z_1{,}{.}{.}{.}, z_h).
\end{align}

%\paragraph{Step 2: bound minimization.}

We then want to minimize the lower bound $e_\Phi$ for all admissible singular values $(z_i)_{i = 1}^h$. 
The function $e_\Phi$ is nondecreasing in each argument. To verify this, we start with the identity
\[
e_\Phi( z_1{,}{.}{.}{.}, z_h) = \mathcal D_\Phi\big(\widetilde{\mathbb P}_{2h}( z_1{,}{.}{.}{.}, z_h) \otimes \mathcal N(0,1)\,\big\|\,\mathcal N(0,\matI_{2h+1})\big),
\]
obtained by appending one extra standard Gaussian coordinate to both arguments of the $\Phi$-divergence.
Let $(a_1, b_1, \ldots, a_h, b_h, z)$ be the coordinates of the augmented measures. For $0\leq s\leq1$ and a fixed index $j$, define the map $\mathcal T:\mathbb R^{2h+1}\to\mathbb R^{2h}$ by
\[
\mathcal T(a_1, b_1, \ldots, a_h, b_h, z) = \big(a_1, b_1, \ldots, a_j,\, s b_j + \sqrt{1-s^2}\, z,\, \ldots, a_h, b_h\big),
\]
which replaces $b_j$ by $s b_j + \sqrt{1-s^2}\, z$ and drops $z$.
The pushforward of $\mathcal N(0,\matI_{2h+1})$ under $\mathcal T$ is $\mathcal N(0,\matI_{2h})$, whereas the pushforward of $\widetilde{\mathbb P}_{2h}( z_1{,}{.}{.}{.}, z_h) \otimes \mathcal N(0,1)$ under $\mathcal T$ is $\widetilde{\mathbb P}_{2h}( z_1{,}{.}{.}{.}, s  z_j {,}{.}{.}{.},  z_h)$, as the map $\mathcal T$ leaves bivariate Gaussians indexed by $i \neq j$ unchanged and changes the correlation of the $j$-th one to $s  z_j$. Again, by Lemma~\ref{lem:data_processing}, we have
\[
\mathcal D_\Phi\big(\widetilde{\mathbb P}_{2h}( z_1{,}{.}{.}{.}, z_j{,}{.}{.}{.}, z_h) \,\big\|\,\mathcal N(0,\matI_{2h})\big)
\geq \mathcal D_\Phi\big(\widetilde{\mathbb P}_{2h}( z_1{,}{.}{.}{.},s z_j{,}{.}{.}{.}, z_h) \,\big\|\,\mathcal N(0,\matI_{2h})\big)
\]
for every $s \in [0,1]$. This shows the claimed monotonicity of $e_\Phi$.

The $ z_i^2$ are the leading eigenvalues of
\[
\matB_{\smash{\matV}}^{} \matB_{\smash{\matV}}^{\smash{\top}}
= \matV_\perp^\top\covmat_{\smash{0}}\pto^\top\covmat_{\smash{Y}}^{-1}\pto\covmat_{\smash{0}}\matV_\perp
= \matE_{\smash{\perp}}^\top \matM \matE_\perp^{},
\]
where $\matM = \covmat_{\smash{0}}^{1/2}\pto^\top\covmat_{\smash{Y}}^{-1}\pto\covmat_{\smash{0}}^{1/2}$ and $ \matE_\perp=\covmat_{\smash{0}}^{1/2}\matV_\perp$ satisfies $\matE_{\smash{\perp}}^\top \matE_\perp^{}  = \matV_\perp^\top\covmat_{\smash{0}} \matV_\perp^{} = \matI_n$. Using the weighted SVD as in Definition~\ref{def:weighted_SVD}, one can verify that
\[
\matM\big(\precmat_{\smash{0}}^{1/2}u_i\big)=\zeta_i \big(\precmat_{\smash{0}}^{1/2}u_i\big),
\qquad
\zeta_i=\frac{\lambda_i}{1+\lambda_i},
\]
where the $(\lambda_i, u_i)$ are eigenpairs of~\eqref{eq:generalized_eigen}, and $1>\zeta_1\geq\cdots\geq\zeta_d\geq0$, with $\zeta_i=0$ for $i>r$.
% %
% By the Cauchy interlacing theorem,
% \begin{equation}\label{eq:interlacing}
%   \zeta_i\geq z_i^2\geq\zeta_{m+i}, \qquad i=1,\ldots,h.
% \end{equation}
By the Cauchy interlacing theorem, we have $\zeta_i\geq z_i^2\geq\zeta_{m+i}$ for $i=1,\ldots,h$. Combining these singular value bounds with the monotonicity of $e_\Phi$, \eqref{eq:marginal_lb}, and \eqref{eq:phi_canonical}, and dropping terms equal to zero (with $ z_i^2 = \zeta_{m+i} = 0$), we obtain the minimal lower bound
\begin{equation}\label{eq:universal_lower_bound}
  \E_{Y\sim\mu_Y}\left[\mathcal D_\Phi\big(\mu^Y\,\|\,\apost_\varphi^Y\big)\right]
  \geq
  e_\Phi\left(\sqrt{\zeta_{m+1}},\ldots,\sqrt{\zeta_r}\right)
\end{equation}
for every rank-$m$ matrix $\matV_m$ and every $\apost_\varphi^y\in\mathscr A(\matV_m)$. Here $r-m\leq h$, since $r\leq\min(d,q)$.

%\paragraph{Conclusion.}

Consider the approximation $\apost^y_{\smash{\varphi_\diamond, \perp=0}}$ of Proposition~\ref{prop:post_approx} with the likelihood-informed feature matrix $\matV_m^\diamond = \precmat_{\smash{0}} \matU_m$. Since the generalized eigenbasis~\eqref{eq:generalized_eigen} separates both the prior and the posterior (cf. Remark~\ref{rem:separation}), the lower bound in~\eqref{eq:marginal_lb} is attained by the approximation $\apost^Y_{\smash{\varphi_\diamond, \perp=0}}$. This gives
\[
\E_{Y\sim\mu_Y}\left[\mathcal D_\Phi\big(\mu^Y\,\|\,\apost^Y_{\smash{\varphi_\diamond, \perp=0}}\big)\right]
= \mathcal D_\Phi\left(\mathbb P_{\perp,Y}\,\middle\|\,\mu_{0,\perp}\otimes\mu_Y\right).
\]
One can verify that $\matB_\matV = (\matV_\perp^\diamond)^\top\covmat_{\smash{0}}\pto^\top\covmat_{\smash{Y}}^{-1/2}$ satisfies $\matB_\matV^{} \matB_\matV^\top=\diag(\zeta_{m+1},\ldots,\zeta_d)$, and thus $ z_i^2=\zeta_{m+i}$. By~\eqref{eq:phi_canonical},
\[
  %\E_{Y\sim\mu_Y}\left[\mathcal D_\Phi\big(\mu^Y\,\|\,\pi^Y_{\varphi_\diamond}\big)\right]
  \mathcal D_\Phi\left(\mathbb P_{\perp,Y}\,\middle\|\,\mu_{0,\perp}\otimes\mu_Y\right)
  = e_\Phi\left(\sqrt{\zeta_{m+1}},\ldots,\sqrt{\zeta_r}\right).
\]
Thus $\apost^Y_{\smash{\varphi_\diamond, \perp=0}}$ attains the lower bound~\eqref{eq:universal_lower_bound}, which concludes the proof.
\end{proof}

\begin{remark}
For $\varphi(x)=\matV_m^\top x$ with $\matV_m^\top\covmat_{\smash{0}}\matV_m=\matI_m$, consider members of $\mathscr A(\matV_m)$ with feature posterior $\mathcal N(\matK y,\matP)$, where $\matK\in\mathbb R^{m\times q}$ and $0\prec \matP\preceq \matI_m$. The corresponding full posterior approximations take the form
\[
\apost_{\varphi}^y
= \mathcal N\big(\covmat_{\smash{0}}\matV_m \matK y,\;
  \covmat_{\smash{0}}+\covmat_{\smash{0}}\matV_m(\matP-\matI_m)\matV_m^\top\covmat_{\smash{0}}\big).
\]
As $\matV_m$, $\matK$, and $\matP$ vary, the approximate covariances and mean maps separately cover the classes $\mathscr C_m$ and $\mathscr M_m$ of~\citet{spantini2015optimal}.
However, since each full posterior approximation couples the mean and covariance updates through the common subspace $\linearspan(\covmat_{\smash{0}}\matV_m)$, this Gaussian subclass is generally a strict subset of the product class $\{\mathcal N(\widehat \vecm(y),\widehat\covmat):\widehat \vecm(y) \in \mathscr M_m , \widehat\covmat\in\mathscr C_m\}$.
Allowing arbitrary admissible likelihood profiles in $\mathscr A(\matV_m)$ accommodates non-Gaussian feature posteriors, providing a natural extension to nonlinear inverse problems beyond the linear-Gaussian setting of~\citet{spantini2015optimal}.
\end{remark}

\subsection{KL-guided approximation for nonlinear inversion}

%
%$\alikekl^y$, $\alikeh^y$

In the linear-Gaussian case, the optimal posterior approximation is obtained by solving the generalized eigenvalue problem~\eqref{eq:generalized_eigen}, where the optimal feature map is defined by the leading eigenvectors, and the likelihood profile is obtained by discarding complement coordinates.
In this part, we consider its certified generalization to nonlinear inverse problems introduced in \citet{zahm2022certified}, where the approximation error is measured by the forward KL divergence
\[
\dkl\big(\mu_1 \,\big\|\, \mu_2 \big) = \int \log \frac{\d \mu_1}{\d \mu_2} \, \d \mu_1.
\]

The construction is separated into two steps.
We first fix the feature map and identify the KL-optimal likelihood profile,
\begin{equation}\label{eq:KL_optimal_profile}
\alikekl^y(\theta_\tau)
= \E_{X\sim\mu_0}\left[\rho_{Y|X}(y\mid X)\,\middle|\,  \varphi(X)=\theta_\tau \right],
%
%= \int_{\mathcal X} \rho_{Y|X}(y\mid x)\, \mu_0(\d x\mid\theta_\tau).
\end{equation}
which is the conditional expectation of the likelihood under the prior. We then identify the feature map using this likelihood profile.
In principle, one could minimize the resulting loss function
\begin{equation}\label{eq:KL_objective}
e_\mathrm{KL}(\varphi; y) = \dkl\big( \mu^y \,\big\|\, \apostkl{\varphi}^y\big), \qquad \apostkl{\varphi}^y (\d x)\propto \alikekl^y\big(\varphi(x)\big)\,\mu_0(\d x),
\end{equation}
over the feature map directly, but this is computationally infeasible.
Evaluating the profile $\alikekl^y(\theta_\tau)$ requires a conditional expectation, and evaluating the KL divergence for each fixed feature map requires expectations under the full posterior, which is itself the task that dimension reduction aims to make tractable.
Furthermore, optimizing over the feature map requires many such evaluations, and the loss function $e_\mathrm{KL}(\varphi;y)$ may be nonconvex.
We therefore minimize an upper bound on the KL divergence instead. The bound is determined by the \emph{diagnostic matrix}
\begin{equation}\label{eq:diagnostic_score}
\diagnostic(y) = \E_{X\sim \mu^y} \big[ (\nabla \psi(X; y) )^{\otimes 2} \big],
\end{equation}
which is constructed from the score function. The matrix $\diagnostic(y)$ plays the role of the likelihood Fisher information $\likefisher$ in the linear case. The minimizer of this bound is obtained from a computationally tractable generalized eigenvalue problem analogous to~\eqref{eq:generalized_eigen} and comes with an explicit error certificate.

\subsubsection{KL-optimal likelihood profile}

\begin{lemma}\label{lem:KL_optimal_profile}
Let $\mu_{0,\tau}=\varphi_\sharp\mu_0$ denote the prior distribution of the features $\Theta_\tau=\varphi(X)$. Each feature variable $\theta_\tau\in\varphi(\mathcal X)$ is associated with a fiber
\[
F_\varphi(\theta_\tau) =\{x\in\mathcal X:\varphi(x)=\theta_\tau\}.
\]
The marginal likelihood profile~\eqref{eq:KL_optimal_profile} has the following properties.
\begin{enumerate}
\item[(i)] It preserves the normalizing constant of the posterior,
\[
\int_{\varphi(\mathcal X)}\alikekl^y(\theta_\tau)\,\mu_{0,\tau}(\d\theta_\tau)= \rho_Y(y),
\]
so that $\apostkl{\varphi}^y(\d x) = \frac{1}{\rho_Y(y)}\,  \alikekl^y(\varphi(x))\,\mu_0(\d x)$ is a probability measure.

\item[(ii)] The associated feature posterior
\[
\apostkl{\tau}^y(\d \theta_\tau) = \frac{1}{\rho_Y(y)} \, \alikekl^y(\theta_\tau) \, \mu_{0,\tau}(\d \theta_\tau)
\]
is the exact marginal posterior, that is, $\apostkl{\tau}^y = \varphi_\sharp\mu^y =: \mu_\tau^y$. Furthermore, the conditional posterior on the fiber $F_\varphi(\theta_\tau)$ is given by
\[
\mu^y(\d x\mid\theta_\tau) = R^y(x; \theta_\tau) \,\mu_0(\d x\mid\theta_\tau),
%
%=\frac{g(x;y)}{\bar g(\theta_\tau;y)}\,\mu_0(\d x\mid\theta_\tau) .
\qquad R^y(x; \theta_\tau) = \frac{\rho_{Y|X}(y\mid x)}{\alikekl^y(\theta_\tau)}.
\]

\item[(iii)] The loss function~\eqref{eq:KL_objective} can be expressed as the fiber-wise KL divergence of the conditional posterior from the conditional prior averaged over the marginal posterior,
\begin{equation}\label{eq:kl_error_factor}
\dkl \big(\mu^y \,\|\, \apostkl{\varphi}^y\big)
=\int_{\varphi(\mathcal X)} \dkl\big( \mu^y(\cdot \mid \theta_\tau) \,\|\, \mu_{0}(\cdot \mid \theta_\tau ) \big) \, \mu_\tau^y(\d \theta_\tau) .
\end{equation}

\item[(iv)] For every approximate posterior of the form $\apost_\varphi^y(\d x)\propto\alike^y(\varphi(x))\,\mu_0(\d x)$ with an admissible likelihood profile  $\alike^y$,
\begin{equation}\label{eq:KL_profile_decomposition}
\dkl^{} (\mu^y\,\|\,\apost_\varphi^y)
=
\dkl^{} (\mu^y\,\|\,\apostkl{\varphi}^y)
+
\dkl^{} (\apostkl{\varphi}^y\,\|\,\apost_\varphi^y),
\end{equation}
and thus $\apostkl{\varphi}^y$ is the KL-optimal approximation for a fixed feature map.

\end{enumerate}
\end{lemma}

\begin{proof}
By the tower property,
\begin{align*}
\int_{\varphi(\mathcal X)}\alikekl^y \,\d\mu_{0,\tau} & = \E_{X\sim\mu_0}\Big[\E_{X\sim\mu_0}\big[\rho_{Y|X}(y \mid X) \,\big|\, \varphi(X)\big]\Big] \\
& = \E_{X\sim\mu_0}[\rho_{Y|X}(y \mid X)] = \rho_Y(y),
\end{align*}
which proves (i).
For every Borel set $A\subseteq \varphi(\mathcal X)$, disintegrating the prior along the fibers gives
\begin{align*}
\varphi_\sharp\mu^y(A) & = \frac1{\rho_Y(y)} \int_{\varphi^{-1}(A)}\rho_{Y|X}(y \mid x)\,\d\mu_0 \\
& = \frac1{\rho_Y(y)} \int_A\bigg(\int_{F_\varphi(\theta_\tau)}\rho_{Y|X}(y \mid x)\,\d\mu_0(\cdot\mid\theta_\tau)\bigg)\mu_{0,\tau}(\d\theta_\tau) \\
& = \frac1{\rho_Y(y)}  \int_A \alikekl^y  \,\d\mu_{0,\tau},
\end{align*}
so the feature posterior is the exact marginal posterior. This also shows that $R^y(x; \theta_\tau)$ is the density of the conditional posterior $\mu^y(\cdot\mid\theta_\tau)$ with respect to the conditional prior $\mu_0(\cdot\mid\theta_\tau)$ on the fiber $F_\varphi(\theta_\tau)$. This concludes (ii).

Since $R^y(x; \theta_\tau)$ also gives the density of the  posterior $\mu^y$ with respect to the full-space approximation $\apostkl{\varphi}^y$, disintegrating the prior along the fibers gives
\begin{align*}
\dkl \big(\mu^y \,\|\, \apostkl{\varphi}^y\big) \hspace{-0.18\textwidth} & \nonumber \\
&= \int_{\varphi(\mathcal X)} \bigg( \int_{F_\varphi(\theta_\tau)} \log R^y(x; \theta_\tau)\, \frac{\rho_{Y|X}(y \mid x)}{\rho_Y(y)}\, \mu_{0} (\d x \mid \theta_\tau) \bigg) \mu_{0,\tau}(\d \theta_\tau) \nonumber \\
&= \int_{\varphi(\mathcal X)} \bigg( \int_{F_\varphi(\theta_\tau)} \log R^y(x; \theta_\tau)\, R^y(x; \theta_\tau)\, \mu_{0} (\d x \mid \theta_\tau)\bigg) \frac{\alikekl^y(\theta_\tau)}{\rho_Y(y)}\, \mu_{0,\tau}(\d \theta_\tau), %\nonumber \\
%
%&= \int_{\varphi(\mathcal X)} \dkl\big( \mu^y(\cdot \mid \theta_\tau) \,\|\, \mu_{0}(\cdot \mid \theta_\tau ) \big) \, \mu_\tau^y(\d \theta_\tau),
\end{align*}
where the inner integral is $\dkl(\mu^y(\cdot \mid \theta_\tau)\,\|\,\mu_{0}(\cdot \mid \theta_\tau ))$ and the outer measure is $\mu^y_\tau$ by (ii). This proves (iii).

For (iv), we consider a general admissible likelihood profile $\alike^y$, and write $\bar g = \alike^y/\E_{\mu_0}[\alike^y\circ\varphi]$ to absorb the normalizing constant of the induced approximate posterior, so that $\apost_\varphi^y(\d x) = \bar g(\varphi(x))\,\mu_0(\d x)$. We then have
\begin{align*}
\dkl \big(\mu^y \,\|\, \apost_\varphi^y\big) %& = \int_{\mathcal X} \log\frac{\d\mu^y}{\d\apost_\varphi^y}(x) \, \mu^y(\d x) \\
& = \int_{\mathcal X} \log \frac{\rho_{Y|X}(y\mid x)}{\alikekl^y(\varphi(x))} \, \mu^y(\d x) + \int_{\mathcal X} \log\frac{\alikekl^y(\varphi(x))}{\rho_Y(y)\, \bar g(\varphi(x))} \, \mu^y(\d x) \\
& = \dkl \big(\mu^y \,\|\, \apostkl{\varphi}^y\big) + \int_{\varphi(\mathcal X)} \log\frac{\alikekl^y(\theta_\tau)}{\rho_Y(y)\, \bar g(\theta_\tau)} \, \mu_\tau^y(\d \theta_\tau).
\end{align*}
The last term is the same as $\dkl(\apostkl{\varphi}^y\,\|\,\apost_\varphi^y)$, because both approximations coincide with the conditional prior on the fibers.
Since the KL divergence is nonnegative, $\apostkl{\varphi}^y$ minimizes $\dkl(\mu^y\,\|\,\apost_\varphi^y)$ over all such approximations.
\end{proof}

\subsubsection{Bound-optimal feature selection}

By Lemma~\ref{lem:KL_optimal_profile}, the KL-optimal approximate posterior $\apostkl{\varphi}^y$ is exact in the feature space, and its error stems from replacing the conditional posterior on each fiber by the conditional prior.
We aim to bound the total error by combining bounds on fiber-wise errors using the logarithmic Sobolev inequality (LSI).

\begin{assumption}[Gaussian dominance]\label{ass:gaussian_dominance}
Suppose the prior $\mu_0$ is supported on a convex set $\mathcal X$ with Lebesgue density
\[
\rho_0(x)\propto\exp\big(-V(x)-\Psi(x)\big),
\]
where $V$ is twice continuously differentiable. We assume there exists a symmetric positive definite matrix $\precmat_{\smash{0}} \in \mathbb R^{d \times d}$ such that $\nabla^2V(x)\succeq\precmat_{\smash{0}}$ for all $x\in\mathcal X$, and the essential oscillation of $\Psi$ is bounded, that is,
\[
\operatorname{osc}(\Psi) = \esssup_{x\in\mathcal X} \Psi(x) - \essinf_{x\in\mathcal X} \Psi(x) < \infty.
\]
The prior is therefore a bounded perturbation of a strongly log-concave measure with sub-Gaussian tails.
\end{assumption}

\begin{proposition}[Logarithmic Sobolev inequality]\label{prop:LSI_sec4}
Suppose that the prior $\mu_0$ satisfies Assumption~\ref{ass:gaussian_dominance}, and $\mu_g \ll \mu_0$ is a probability measure with a sufficiently smooth density $g = \frac{\d \mu_g}{\d \mu_0}: \mathcal X \to \mathbb R_{> 0}$. Then
\begin{equation}\label{eq:LSI_convex}
\dkl(\mu_g\,\|\,\mu_0) \leq  \frac12\, \Cls(\mu_0) \int_{\mathcal X} g \,\big\|\nabla \log g\big\|_{\smash{\precmat_{\smash{0}}^{-1}}}^2\,\d\mu_0,
\end{equation}
where $\Cls(\mu_0)$ denotes the smallest constant for which this inequality holds, and satisfies $\Cls(\mu_0) \leq \e^{\operatorname{osc}(\Psi)}$.
\end{proposition}

\begin{proof}
For a normalized, positive density $g$, the KL divergence $\dkl(\mu_g\,\|\,\mu_0)$ is the same as the entropy of $g$ with respect to $\mu_0$, that is,
\[
\dkl(\mu_g\,\|\,\mu_0) = \Ent_{\mu_0}(g)  = \int_{\mathcal X} g\log g\,\d\mu_0 - \mu_0(g) \log\mu_0(g),
\]
which is precisely the quantity bounded by the LSI. 
When $g$ is sufficiently smooth, the bound follows from the LSI (Theorem~\ref{thm:LSI}) for the preconditioned Langevin semigroup with $\matW=\precmat_{\smash{0}}^{-1}$ (cf. Remark~\ref{rem:preconditioned_Langevin}) combined with its stability under bounded perturbation (Proposition~\ref{prop:Phi_perturbation}).
\end{proof}

\begin{remark}[Densities with zeros]\label{rem:LSI_zeros}
The right-hand side of the LSI~\eqref{eq:LSI_convex} involves $\nabla\log g$, which is undefined where $g=0$. Since
\[
g\,\|\nabla\log g\|_{\smash{\precmat_{\smash{0}}^{-1}}}^2=4\,\|\nabla\sqrt g\|_{\smash{\precmat_{\smash{0}}^{-1}}}^2
\]
wherever $g>0$, the inequality extends to every nonnegative $g$ with $\mu_0(g) = 1$ for which $\sqrt g$ is sufficiently smooth, in the form
\[
\dkl(\mu_g\,\|\,\mu_0)\leq 2\,\Cls(\mu_0) \int_{\mathcal X}\|\nabla\sqrt g\|_{\smash{\precmat_{\smash{0}}^{-1}}}^2\,\d\mu_0.
\]
This can be verified by applying the inequality to the positive normalized densities $h_\varepsilon=(g+\varepsilon)/(1+\varepsilon)$ for $\varepsilon>0$ and taking the limit $\varepsilon\to0$. The inequality holds for  every $\varepsilon > 0$, while the left-hand side $\dkl(\mu_{h_\varepsilon}\,\|\,\mu_0)$ converges to $\dkl(\mu_g\,\|\,\mu_0)$ and the integrand of the right-hand side satisfies
\[
\frac1{1+\varepsilon}\|\nabla\sqrt{g+\varepsilon}\|_{\smash{\precmat_{\smash{0}}^{-1}}}^2
= \frac{\|\nabla g\|_{\smash{\precmat_{\smash{0}}^{-1}}}^2}{4(g+\varepsilon)(1+\varepsilon)}
\leq \frac{g}{g+\varepsilon}\,\|\nabla\sqrt g\|_{\smash{\precmat_{\smash{0}}^{-1}}}^2
\leq\|\nabla\sqrt g\|_{\smash{\precmat_{\smash{0}}^{-1}}}^2.
\]
\end{remark}

%Since the KL-optimal approximate posterior $\apostkl{\varphi}^y$ only differs from the exact posterior along $\ker(\matV_m^\top)$, which is the uninformed subspace we attempt to discard, we adapt the above assumption on the prior and the LSI to $\ker(\matV_m^\top)$.

\begin{theorem}[KL error certificate]\label{thm:nonlinear_KL_bound}
Suppose the prior $\mu_0$ satisfies Assumption~\ref{ass:gaussian_dominance}. Let $\matU_\perp$ be a basis of $\ker(\matV_m^\top)$ for a given feature map $\varphi(x)=\matV_m^\top x$. Suppose further that the negative log-likelihood $\psi(\cdot\,;y)$ is sufficiently smooth and the diagnostic matrix $\diagnostic(y)$ is finite. Then
\begin{equation}\label{eq:nonlinear_KL_bound}
\dkl \big(\mu^y \,\|\, \apostkl{\varphi}^y\big)
\leq \frac12\, \e^{\operatorname{osc}(\Psi)}\, \mathcal R_{\precmat_{\smash{0}}^{-1}}\big(\matV_m,\diagnostic(y)\big),
\end{equation}
where
\begin{equation}
\mathcal R_{\precmat_{\smash{0}}^{-1}}\big(\matV_m,\diagnostic(y)\big)
= \trace\Big((\matU_\perp^\top\precmat_{\smash{0}}\matU_\perp^{})^{-1}\matU_\perp^\top\diagnostic(y) \matU_\perp^{}\Big).
\end{equation}
The residual $\mathcal R_{\precmat_{\smash{0}}^{-1}}\big(\matV_m,\diagnostic(y)\big)$, which is the AS bound of Section~\ref{sec:forward} with $\Sigma=\precmat_{\smash{0}}^{-1}$, is independent of the choice of basis $\matU_\perp$.
\end{theorem}

\begin{proof}
We use the feature coordinates of Definition~\ref{def:feature_coordinates} and parametrize each fiber $F_\varphi(\theta_\tau)$ as $x=\matU_m\theta_\tau+\matU_\perp\theta_\perp$ with $\theta_\perp$ in the convex set $\mathcal X_\perp(\theta_\tau)=\{\theta_\perp: \matU_m\theta_\tau+\matU_\perp\theta_\perp\in\mathcal X\}$.
In this parametrization, the conditional prior has the density
\[
\mu_0(\d \theta_\perp\mid\theta_\tau)\propto\exp\big(-V(\matU_m\theta_\tau+\matU_\perp\theta_\perp)-\Psi(\matU_m\theta_\tau+\matU_\perp\theta_\perp)\big)\,\d\theta_\perp.
\]
Let the dimension of $\ker(\matV_m^\top)$ be $n$ and define the symmetric positive definite matrix $\precmat_\perp = \matU_\perp^\top \precmat_{\smash{0}} \matU_\perp^{}$. By Assumption~\ref{ass:gaussian_dominance}, writing each direction $v\in\ker(\matV_m^\top)$ as $v=\matU_\perp z$ with $z \in \mathbb R^n$, the Hessian of $\theta_\perp\mapsto V(\matU_m\theta_\tau+\matU_\perp\theta_\perp)$ satisfies
\begin{equation}\label{eq:fiber_curvature}
z^\top\nabla_{\theta_\perp}^2 V(\matU_m\theta_\tau+\matU_\perp\theta_\perp)\,z
= v^\top\nabla^2V(\matU_m\theta_\tau+\matU_\perp\theta_\perp)\,v
\geq v^\top\precmat_{\smash{0}}\,v
= z^\top\precmat_\perp z
\end{equation}
for all $\theta_\tau\in\varphi(\mathcal X)$, $\theta_\perp\in\mathcal X_\perp(\theta_\tau)$, and $z\in\mathbb R^n$.
Furthermore, the fiber-wise essential oscillation satisfies the uniform bound
\begin{equation}\label{eq:fiber_osc}
\operatorname{osc}_\varphi(\Psi) = \sup_{\theta_\tau \in \varphi(\mathcal X)}  \big( \esssup_{x\in F_\varphi(\theta_\tau)}\Psi(x) - \essinf_{x\in F_\varphi(\theta_\tau)}\Psi(x) \big) \leq \operatorname{osc}(\Psi),
\end{equation}
as each fiber $F_\varphi(\theta_\tau)$ is a subset of $\mathcal X$.

Since $\alikekl^y(\theta_\tau)$ does not depend on $\theta_\perp$, the density of the conditional posterior with respect to the conditional prior satisfies
\[
\nabla_{\theta_\perp}\log\frac{\d\mu^y(\cdot\mid\theta_\tau)}{\d\mu_0(\cdot\mid\theta_\tau)}(\theta_\perp) = -\matU_\perp^\top\nabla\psi(x;y),
\qquad x=\matU_m\theta_\tau+\matU_\perp\theta_\perp.
\]
Applying the LSI~\eqref{eq:LSI_convex} on each $\mathcal X_\perp(\theta_\tau)$ with $\precmat_\perp$ gives
\begin{equation}\label{eq:fiber_lsi}
\dkl\big( \mu^y(\cdot \mid \theta_\tau) \,\|\, \mu_{0}(\cdot \mid \theta_\tau ) \big)
\leq\frac{\e^{\operatorname{osc}_\varphi(\Psi)}}{2}\int\big\|\matU_\perp^\top\nabla\psi(x;y)\big\|_{\smash{\precmat_\perp^{-1}}}^2\,\mu^y(\d x\mid\theta_\tau).
\end{equation}
Integrating over $\mu^y_\tau$ and using~\eqref{eq:kl_error_factor} yields
\begin{align*}
\dkl\big(\mu^y\,\|\,\apostkl{\varphi}^y\big)
& \leq \frac12 \, \e^{\operatorname{osc}_\varphi(\Psi)}\,\E_{X\sim\mu^y}\Big[\big\|\matU_\perp^\top\nabla\psi(X;y)\big\|_{\smash{\precmat_\perp^{-1}}}^2\Big] \\
& = \frac12 \, \e^{\operatorname{osc}_\varphi(\Psi)}\,\trace\big(\big(\matU_\perp^\top \precmat_{\smash{0}} \matU_\perp^{}\big)^{-1} \matU_\perp^\top \diagnostic(y) \matU_\perp^{}\big).
\end{align*}
Finally, any other basis of $\ker(\matV_m^\top)$ is of the form $\matU_\perp \matA$ with an invertible matrix $\matA$, and the cyclic property of the trace gives
\[
\trace\big(\big(\matA^\top \matU_\perp^\top \precmat_{\smash{0}} \matU_\perp^{} \matA \big)^{-1}  \matA^\top \matU_\perp^\top \diagnostic(y) \matU_\perp^{}  \matA\big)
= \trace\big(\big(\matU_\perp^\top \precmat_{\smash{0}} \matU_\perp^{}\big)^{-1} \matU_\perp^\top \diagnostic(y) \matU_\perp^{}\big).
\]
Using $\operatorname{osc}_\varphi(\Psi) \leq \operatorname{osc}(\Psi)$ concludes the proof.
\end{proof}

\begin{example}\label{ex:Gaussian_LSI}
Consider the Gaussian prior $\mu_0=\mathcal N(0,\precmat_{\smash{0}}^{-1})$ with a nonsingular precision matrix. By taking $V(x) =\frac12 x^\top \precmat_{\smash{0}} x $ and $\Psi = 0$, one can verify that it satisfies Assumption~\ref{ass:gaussian_dominance} and hence the LSI. In this case, the KL-optimal approximate posterior satisfies
\[
\dkl \big(\mu^y \,\|\, \apostkl{\varphi}^y\big) \leq\frac{1}{2} \mathcal R_{\precmat_{\smash{0}}^{-1}}\big(\matV_m,\diagnostic(y)\big).
\]
%
%The constant $\Cls(\mu_0) =1$ follows from Proposition~\ref{prop:LSI_sec4}.
%
\end{example}

\begin{example}\label{ex:uniform_LSI}
The uniform prior on a bounded convex set $\mathcal X$ satisfies Assumption~\ref{ass:gaussian_dominance} and hence the LSI. Let $D=\sup_{x,x'\in\mathcal X}\|x-x'\|$ be the diameter of $\mathcal X$, and let $B(x_0,r)$ be the minimum enclosing ball of $\mathcal X$, with center $x_0$ and radius $r\leq D/\sqrt2$ by Jung's theorem~\cite{jung1901ueber}.
Writing the density as $\exp(-V-\Psi)$ on $\mathcal X$ with $V(x)=\|x-x_0\|^2/r^2$ and $\Psi=-V$, we have $\nabla^2V=2r^{-2}\matI_d\succeq4D^{-2}\matI_d$ and $\operatorname{osc}(\Psi)\leq1$.
Thus, the LSI holds with $\precmat_{\smash{0}} = 4D^{-2}\matI_d$ and $\Cls(\mu_0)\leq\e$. In this case, the KL-optimal approximate posterior satisfies
\[
\dkl \big(\mu^y \,\|\, \apostkl{\varphi}^y\big) \leq\frac{\e}{2} \, \mathcal R_{\precmat_{\smash{0}}^{-1}}\big(\matV_m,\diagnostic(y)\big).
\]
\end{example}

\begin{example}
Recall that the Besov prior~\eqref{eq:besov} has density proportional to $\exp(-\sum_{i=1}^d|x_i|^a/a)$.
It does not satisfy the LSI for $a< 2$, and hence Theorem~\ref{thm:nonlinear_KL_bound}; see Example~\ref{ex:power_dist} for further discussion.
\end{example}

The residual bound in Theorem~\ref{thm:nonlinear_KL_bound} provides an error certificate for any linear feature map $\varphi = \matV_m^\top x$. The following are some possible choices.

\begin{example}[Prior-based feature maps]\label{ex:prior_feature_map}
Consider the Karhunen--Lo\`eve expansion of the Gaussian prior~\eqref{eq:kl_truncation}, which defines a diagonal prior precision matrix $\precmat_{\smash{0}} = \diag(\gamma_1^{-1}, \ldots ,\gamma_d^{-1})$.
Its leading $m$ terms give the feature matrix $\matV_m=[e_1,\ldots,e_m]$ that selects the coordinates with the largest prior variances, where $e_k$ denotes the $k$-th canonical basis vector, and $\matU_\perp=[e_{m+1},\ldots,e_d]$ is a basis of $\ker(\matV_m^\top)$.
Theorem~\ref{thm:nonlinear_KL_bound} gives the certificate
\[
\dkl\big(\mu^y\,\|\,\apostkl{\varphi}^y\big)\leq\frac12\sum_{k=m+1}^d\gamma_k\,\big[\diagnostic(y)\big]_{kk}.
\]
\end{example}

\begin{example}[Coordinate selection]\label{ex:coordinate_selection}
Let $\tau\subset\{1,\ldots,d\}$ with $|\tau|=m$, and let $\tau^c = \{1,\ldots,d\} \setminus \tau$. Let the columns of $\matV_m$ be the canonical basis vectors $(e_k)_{k\in \tau}$, so that the feature map $\varphi(x)=(x_k)_{k\in \tau}$ selects a subset of the parameter coordinates.
The remaining canonical basis vectors $(e_k)_{k\in \tau^c}$ form a basis $\matU_\perp$ of $\ker(\matV_m^\top)$, and the residual becomes
\[
\mathcal R_{\precmat_{\smash{0}}^{-1}}\big(\matV_m,\diagnostic(y)\big) = \trace\big(  [\precmat_{\smash{0}}]_{\tau^c}^{-1} [\diagnostic(y)]_{\tau^c}^{} \big)
\]
where $[\matA]_{\tau^c}$ denotes the submatrix of $\matA$ with rows and columns in $\tau^c$.
Expressing $[\precmat_{\smash{0}}]_{\tau^c}^{-1}$ as a Schur complement of the prior covariance $\covmat_{\smash{0}}$, the residual can be written as
\[
\mathcal R_{\precmat_{\smash{0}}^{-1}}\big(\matV_m,\diagnostic(y)\big)
= \trace(\covmat_{\smash{0}}\diagnostic(y))
- \trace\big([\covmat_{\smash{0}}]_\tau^{-1}[\covmat_{\smash{0}}\diagnostic(y)\covmat_{\smash{0}}]_\tau^{}\big),
\]
so that minimizing the residual is equivalent to maximizing the second term over $\tau$.
In general, such a maximization is a combinatorial problem, which can be approached by methods such as the greedy algorithm.
For diagonal $\precmat_{\smash{0}}$, which is the case for the Karhunen--Lo\`eve expansion and the Besov prior ($a\geq2$), the residual reduces to
\[
\mathcal R_{\precmat_{\smash{0}}^{-1}}\big(\matV_m,\diagnostic(y)\big) = \sum_{k \in \tau^c}  \big[ \precmat_{\smash{0}}\big]_{kk}^{-1} \big[\diagnostic(y)\big]_{kk},
\]
which can be minimized by choosing $\tau$ corresponding to the $m$ largest values of $[\precmat_{\smash{0}}]_{kk}^{-1}[\diagnostic(y)]^{}_{kk}$.
Note that, for the Karhunen--Lo\`eve expansion, the resulting features generally differ from the leading $m$ Karhunen--Lo\`eve terms, since the selection here also uses the diagnostic matrix $\diagnostic(y)$.
\end{example}

\begin{proposition}[Bound-optimal feature map]\label{prop:optimal_feature_map}
Let $(\lambda_k,u_k)$ be the generalized eigenpairs
\[
\diagnostic(y) u_k=\lambda_k\precmat_{\smash{0}} u_k, \qquad \lambda_1\geq\cdots\geq\lambda_d\geq0, \qquad u_i^\top\precmat_{\smash{0}}^{} u_j^{} =\delta_{ij},
\]
and let $\matU_m=[u_1,\ldots,u_m]$. Then, for every linear feature map $\varphi(x) = \matV_m^\top x$ defined by the matrix $\matV_m\in\mathbb R^{d\times m}$, the residual in Theorem~\ref{thm:nonlinear_KL_bound} satisfies
\[
\mathcal R_{\precmat_{\smash{0}}^{-1}}\big(\matV_m,\diagnostic(y)\big)\geq\sum_{k=m+1}^d\lambda_k.
\]
Equality is attained by the \emph{bound-optimal} feature map $\varphi_\star(x) = (\matV_m^\star)^\top x$ with the feature matrix $\matV_m^\star =\precmat_{\smash{0}}\matU_m$, and the corresponding approximate posterior satisfies
\[
\dkl\big(\mu^y\,\big\|\,\apostkl{\varphi_\star}^y\big) \leq \frac12\, \e^{\operatorname{osc}(\Psi)} \sum_{k=m+1}^d\lambda_k.
\]
\end{proposition}

\begin{proof}
Let $n=\dim\ker(\matV_m^\top)\geq d-m$. Since the residual is independent of the choice of basis, we may choose a $\precmat_{\smash{0}}$-orthonormal basis $\matU_\perp \in\mathbb R^{d\times n}$ of $\ker(\matV_m^\top)$, with $\matU_\perp^\top \precmat_{\smash{0}} \matU_\perp^{} = \matI_n$, so that
\[
\mathcal R_{\precmat_{\smash{0}}^{-1}}\big(\matV_m,\diagnostic(y)\big)=\trace\big(\matU_\perp^\top \diagnostic(y) \matU_\perp^{} \big)=\trace\big(\matZ^\top \bar\diagnostic(y) \matZ \big),
\]
where $\matZ = \precmat_{\smash{0}}^{1/2} \matU_\perp$ has orthonormal columns and $\bar\diagnostic(y) = \precmat_{\smash{0}}^{-1/2}\diagnostic(y)\precmat_{\smash{0}}^{-1/2}$.
% \[
% \matZ = \precmat_{\smash{0}}^{1/2} \matU_\perp, \qquad
% \bar\diagnostic(y) = \precmat_{\smash{0}}^{-1/2}\diagnostic(y)\precmat_{\smash{0}}^{-1/2},
% \]
% where $\matZ$ has orthonormal columns.
The eigenvalues of $\bar\diagnostic(y)$ are the generalized eigenvalues $\lambda_k$, with eigenvectors $\precmat_{\smash{0}}^{1/2}u_k$.
Since $\bar\diagnostic(y)$ is positive semidefinite by construction, the Eckart--Young theorem gives that $\trace(\matZ^\top\bar \diagnostic(y) \matZ)$ is at least the sum of the $n$ smallest eigenvalues of $\bar\diagnostic(y)$, which is lower bounded by $\sum_{k=m+1}^d\lambda_k$ as $n\geq d-m$.
Equality holds if $\matZ = \precmat_{\smash{0}}^{1/2}[u_{m+1},\ldots,u_d]$, or equivalently, if $\ker(\matV_m^\top)=\linearspan\{u_{m+1},\ldots,u_d\}$. This holds for $\matV_m^\star=\precmat_{\smash{0}}\matU_m$. The bound on the KL divergence then follows from Theorem~\ref{thm:nonlinear_KL_bound}.
\end{proof}

\begin{remark}[Complementary Gaussian dominance]\label{rem:subspace_gaussian_dominance}
As shown in the proof of Theorem~\ref{thm:nonlinear_KL_bound}, its validity only requires a weaker version of Assumption~\ref{ass:gaussian_dominance}, since the LSI is only applied along the fibers of the feature map. Namely, the curvature condition only needs to hold in the directions of $\ker(\matV_m^\top)$,
\[
v^\top\nabla^2V(x)\,v\geq v^\top\precmat_{\smash{0}}\,v\quad\text{for all }x\in\mathcal X,\ v\in\ker(\matV_m^\top),
\]
and the essential oscillation of $\Psi$ only needs to be bounded along the fibers, $\operatorname{osc}_\varphi(\Psi)<\infty$.
When the feature map is optimized over a set of candidates, these conditions only need to hold uniformly over that set. Let $\mathcal V_m\subset\mathbb R^{d\times m}$ be a class of rank-$m$ feature matrices. Then it is sufficient that the curvature condition holds for all $v\in\bigcup_{\matV_m\in\mathcal V_m}\ker(\matV_m^\top)$, and that $\operatorname{osc}_\varphi(\Psi)$ is bounded uniformly over the feature maps $\varphi(x)=\matV_m^\top x$ with $\matV_m\in\mathcal V_m$.
\end{remark}

We may extend the applicability of the LSI by restricting the class of admissible feature maps, as illustrated in the following example.

\begin{figure}
    \centering
    \includegraphics[width=0.9\textwidth]{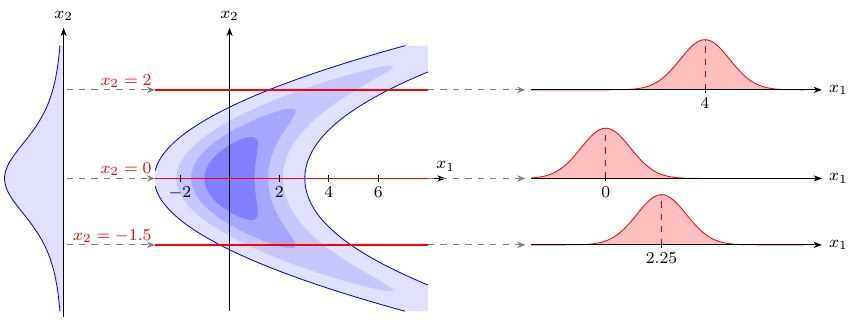}
    \caption{A banana-shaped prior with a heavy-tailed marginal. Left: the law of $X_2$ is a Student's $t$ distribution with $\nu=3$ degrees of freedom. Middle: the prior density, with $X_1\mid X_2\sim\mathcal N(X_{\smash{2}}^2,1)$, and three fibers of $\varphi(x)=x_2$. Right: the Gaussian conditional densities on these fibers.}
    \label{fig:banana}
\end{figure}

\begin{example}[Banana-shaped density]\label{ex:banana}
Consider the prior under which $X_2$ follows a Student's $t$ distribution and $X_1\mid X_2\sim\mathcal N(X_{\smash{2}}^2,1)$; see Figure~\ref{fig:banana}. 
Every fiber of the feature map $\varphi(x)=x_2$ follows the Gaussian measure $\mathcal N(x_{\smash{2}}^2,1)$, and thus the subspace inequality holds with $\e^{\operatorname{osc}_\varphi(\Psi)}=1$.
However, the prior satisfies neither the full-space LSI nor the Poincar\'e inequality. For functions of $x_2$ alone, both inequalities reduce to those of the marginal law of $X_2$, which fail because of the polynomial tails of the Student's $t$ distribution; see Section~\ref{sec:comparison} for further discussion.
\end{example}

Assumption~\ref{ass:gaussian_dominance} implies the LSI not only for the prior but also for its conditional measures on every fiber, which is what the proof of Theorem~\ref{thm:nonlinear_KL_bound} requires. For more general priors, in particular those with bounded but nonconvex support, the LSI of the prior alone may not be sufficient for Theorem~\ref{thm:nonlinear_KL_bound} to hold, since the inequality may fail along the fibers of the feature map. See the following for an illustration.

\begin{example}[Ring-shaped density]
Consider the uniform prior $\mu_0$ on the ring-shaped domain $\{x\in\mathbb R^2: 1\leq\|x\|\leq3\}$ shown in Figure~\ref{fig:nonconvex_support}, and the feature map $\varphi(x)=x_2$. Since the domain is bounded, connected, and has a Lipschitz boundary, $\mu_0$ satisfies the full-space LSI.
However, for $|x_2|<1$, the fiber of $\varphi$ consists of two disjoint segments, one on each side of the hole, as for the conditional measure at $x_2=0$ in Figure~\ref{fig:nonconvex_support}.
Let $\eta$ be a smooth function with $\eta(x_2)=1$ for $|x_2|\leq\frac12$ and $\eta(x_2)=0$ for $|x_2|\geq1$, and consider the likelihood $\rho_{Y|X}(y\mid x)\propto g(x)=1+\frac12\operatorname{sign}(x_1)\,\eta(x_2)$, which is smooth and positive on the ring.
The derivative $\partial_{x_1}\psi(x;y)=-\partial_{x_1}\log g(x)$ along the fibers vanishes everywhere, so the bound in Theorem~\ref{thm:nonlinear_KL_bound} would be zero, whereas $\dkl(\mu^y\,\|\,\apostkl{\varphi}^y)>0$, since $g$ takes different values on the two segments of every fiber with $|x_2|\leq\frac12$. Therefore, Theorem~\ref{thm:nonlinear_KL_bound} does not hold in this case.
\end{example}

\subsubsection{Moment bounds for the diagnostic matrix}

Theorem~\ref{thm:nonlinear_KL_bound} and the diagnostic matrix $\diagnostic(y)$ provide a path to constructing posterior approximations, but turning it into a practical algorithm requires several additional steps.
First, the diagnostic matrix $\diagnostic(y)$ needs to be approximated via the Monte Carlo estimate
\begin{equation}\label{eq:diag_y_MC}
\widehat\diagnostic_N(y) = \frac1N \sum_{i = 1}^N \nabla\psi(X^{(i)};y)^{\otimes 2},
\qquad 
X^{(1)}, \ldots, X^{(N)} \sim \mu^y.
\end{equation}
Unlike in forward uncertainty quantification, where samples from the underlying probability measure are readily available, computing $\widehat\diagnostic_N(y)$ requires sampling the posterior, which is also our ultimate goal. Thus, we need to design adaptive algorithms that sample the posterior and construct the feature map simultaneously.
Second, evaluating the marginal likelihood profile~\eqref{eq:KL_optimal_profile} requires a conditional expectation, which should be computed by  Monte Carlo integration in practice, so we need to understand the sample size requirement for accurately approximating the likelihood profile.
Finally, the diagnostic matrix $\diagnostic(y)$ and its Monte Carlo estimates $\widehat\diagnostic_N(y)$ are only meaningful if the score $\nabla\psi$ has sufficiently many finite moments under the posterior. 
Finite second moments are needed for $\diagnostic(y)$ to be finite, and finite fourth moments are necessary for $\widehat\diagnostic_N(y)$ to satisfy a central limit theorem.
For independent samples, $\widehat\diagnostic_N(y)$ is unbiased, and its error in the prior-whitened Frobenius norm satisfies
\[
\E\Big[\big\|\precmat_{\smash{0}}^{-1/2}\big(\widehat\diagnostic_N(y)-\diagnostic(y)\big)\precmat_{\smash{0}}^{-1/2}\big\|_\mathrm F^2\Big]
\leq\frac1N\,\E_{X\sim\mu^y}\Big[\big\|\nabla\psi(X;y)\big\|_{\precmat_{\smash{0}}^{-1}}^4\Big].
\]
This bounds the Frobenius error $\E[\mathcal E_{\mathrm F}^2]$ of Lemma~\ref{lem:QuasiOptimality_hatH} with $\Sigma=\precmat_{\smash{0}}^{-1}$, so that the quasi-optimality analysis of Section~\ref{sec:forward} applies to feature maps estimated from posterior samples.
For correlated samples, such as those generated by MCMC, $N$ is replaced by an effective sample size.
We leave the adaptive posterior sampling algorithms for building $\widehat\diagnostic_N(y)$ and the approximation of the likelihood profile to Section~\ref{sec:sampling}. Here we establish bounds on the fourth moments of the score $\nabla\psi$, which also imply bounds on its second moments.

\begin{lemma}\label{lem:score_moments_LSI}
Suppose that conditions~(M1) and (L1) of Assumption~\ref{ass:observation_assumption} hold and that the prior $\mu_0$ satisfies the LSI~\eqref{eq:LSI_convex}. Then,
\[
\E_{X\sim\mu^y}\Big[\big\|\nabla\psi(X;y)\big\|_{\precmat_{\smash{0}}^{-1}}^4\Big] \leq \frac{q^2C^4C_{\psi,y}}{\rho_Y(y)}\exp\Big(4\,\mu_0(M)+ 8\,\Cls(\mu_0)\,L_M^2\Big) < \infty,
\]
where $C$, $L_M$, and $C_{\psi,y}$ are the constants defined in Assumption~\ref{ass:observation_assumption}. Consequently, the diagnostic matrix $\diagnostic(y)$ is finite, and $\nabla\psi^{\otimes 2}$ has finite second moments.
\end{lemma}

\begin{proof}
With $\eta = \pto(x)$, recall that the score can be written as $\nabla\psi(x;y) =\linear_\pto(x)^\top \vecg_\psi(\eta;y)$.
By condition~(M1) of Assumption~\ref{ass:observation_assumption}, the linearized parameter-to-observable map satisfies $\|\linear_\pto(x)\|_{\precmat_{\smash{0}}\to 2} = \|\linear_\pto(x)\,\precmat_{\smash{0}}^{-1/2}\|_{\mathrm{sp}} \leq\sqrt q\,C\e^{M(x)}$, where $M:\mathbb R^d\to[0,\infty)$ is Lipschitz  with respect to $\|\cdot\|_{\precmat_{\smash{0}}}$ with constant $L_M$.
This gives
\[
\| \nabla\psi(x;y)\|_{\precmat_{\smash{0}}^{-1}} \leq\sqrt q\,C\e^{M(x)}\|\vecg_\psi(\pto(x);y)\| .
\]
Thus, the fourth moment of $\nabla\psi(x;y)$ under the posterior satisfies
\begin{align}
\E_{X\sim\mu^y}\Big[\big\|\nabla\psi(X;y)\big\|_{\precmat_{\smash{0}}^{-1}}^4\Big]
& \leq \frac{q^2C^4}{\rho_Y(y)}\int_{\mathcal X}\e^{4M(x)}\rho_{Y|X}(y\mid\pto(x))\,\|\vecg_\psi(\pto(x);y)\|^4\,\mu_0(\d x) \nonumber \\
& \leq \frac{q^2C^4C_{\psi,y}}{\rho_Y(y)}\int_{\mathcal X} \e^{4M(x)} \,\mu_0(\d x),\label{eq:fourth_moment_bound}
\end{align}
where the last inequality follows from condition~(L1) of Assumption~\ref{ass:observation_assumption}.
Since $M$ is $L_M$-Lipschitz with respect to $\|\cdot\|_{\precmat_{\smash{0}}}$, the rescaled function $M/L_M$ satisfies $\Gamma(M/L_M)\leq1$ for the carr\'e du champ $\Gamma(f)=\|\nabla f\|^2_{\smash{\precmat_{\smash{0}}^{-1}}}$ of the LSI~\eqref{eq:LSI_convex} (cf.~Remark~\ref{rem:exp_integrability_metric}). Applying Proposition~\ref{prop:LSI_exp_integrability} to $M/L_M$ then gives
\[
\E_{X\sim\mu_0}\big[\e^{tM(X)}\big]\leq\exp\Big(t\,\mu_0(M)+\tfrac12\,\Cls(\mu_0)\,L_M^2\,t^2\Big) < \infty
\]
for every $t\geq0$. Using $t = 4$ concludes the result.
\end{proof}

\begin{remark}
Under the LSI, the fourth moments of the score, and hence its second moments, are finite for every Lipschitz function $M$, and their bound depends on $M$ only through $\mu_0(M)$ and the Lipschitz constant $L_M$.
When $x$ contains the coefficients of a discretized latent field, such as~\eqref{eq:diffusion_parameter} in the Darcy flow example, we have $M(x)=\|\omega(\cdot\,;x)\|_{L^\infty(\Omega)}$, so that $\mu_0(M)$ is the expected supremum of the prior latent field (cf. Remark~\ref{rem:prior_discretization}). In addition, the Lipschitz constant $L_M=C_\phi$ is independent of the dimension $d$ using an appropriate discretization, and the expected supremum remains bounded as $d\to\infty$ if the limiting prior random field has continuous sample paths~\cite{fernique1970integrabilite}.
\end{remark}

\begin{remark}
The bound in Lemma~\ref{lem:score_moments_LSI} depends on the data dimension. For high-dimensional data, such as functional observations, this dimension dependence may be removed by equipping the data space with an appropriately weighted norm, for example, the norm weighted by the inverse of the observation covariance.
However, the well-posedness of the posterior should be carefully analyzed in such situations before performing any dimension reduction.
\end{remark}

The moment bound of Lemma~\ref{lem:score_moments_LSI} controls the effect of estimating the feature maps from samples. Let $\widehat\matV_m$ minimize the certificate $\mathcal R_{\precmat_{\smash{0}}^{-1}}(\cdot\,,\widehat\diagnostic_N(y))$ computed from the sample-based diagnostic matrix~\eqref{eq:diag_y_MC}. 
Applying Lemma~\ref{lem:QuasiOptimality_hatH} and the Monte Carlo error bound above (assuming independent posterior samples), we obtain
\[
\E\Big[\mathcal R_{\precmat_{\smash{0}}^{-1}}\big(\widehat\matV_m,\diagnostic(y)\big)\Big]
\leq
\mathcal R_{\precmat_{\smash{0}}^{-1}}\big(\matV_m^\star,\diagnostic(y)\big)
+ 2\sqrt{\frac{m}{N}\,\E_{X\sim\mu^y}\Big[\big\|\nabla\psi(X;y)\big\|_{\precmat_{\smash{0}}^{-1}}^4\Big]},
\]
where the fourth moment is finite by Lemma~\ref{lem:score_moments_LSI}. The certificate of the estimated feature map therefore approaches the optimal one at the Monte Carlo rate.

\subsubsection{Comparison with the linear-Gaussian case}\label{sec:KL_linear_comparison}

We now revisit the linear-Gaussian inverse problem and compare the KL-guided construction with the optimal approximation of Proposition~\ref{prop:post_approx}.
For a feature map $\varphi(x)=\matV_m^\top x$, we use the prior-separating feature coordinates of Example~\ref{ex:separating_gaussian} with a $\precmat_{\smash{0}}$-orthonormal basis $\matU_\perp$ of $\ker(\matV_m^\top)$, so that, under the prior, $\Theta_\perp\sim\mathcal N(0,\matI_{d-m})$ is independent of $\Theta_\tau$.

\paragraph{Likelihood profiles.} For fixed feature coordinates $\Theta_\tau=\theta_\tau$, the observation model can be written as $Y=\pto\matU_m\theta_\tau+\pto\matU_\perp\Theta_\perp+\xi_\mathrm{obs}$, with independent $\Theta_\perp\sim\mathcal N(0,\matI_{d-m})$ and $\xi_\mathrm{obs}\sim\mathcal N(0,\obscov)$. This is an observation model for $\theta_\tau$ with the inflated noise covariance $\obscov+\pto^{}\matU_\perp^{}\matU_\perp^\top\pto^\top$. It yields the marginal likelihood profile~\eqref{eq:KL_optimal_profile}
\[
\begin{aligned}
\alikekl^y(\theta_\tau)
&=\E_{\Theta_\perp\sim\mathcal N(0,\matI_{d-m})}\Big[\rho_{Y|X}\big(y\mid\matU_m\theta_\tau+\matU_\perp\Theta_\perp\big)\Big]\\
&\propto\exp\Big(-\frac12\big\|y-\pto\matU_m\theta_\tau\big\|^2_{(\obscov+\pto^{}\matU_\perp^{}\matU_\perp^\top\pto^\top)^{-1}}\Big).
\end{aligned}
\]
The conditional likelihood profile~\eqref{eq:conditional_likelihood} has the same form with the noise covariance $\obscov$.
In this way, the marginal profile accounts for the discarded complement by inflating the noise covariance, while the conditional profile ignores it.
For the feature map
\[
\varphi_\diamond(x)=(\matV_m^\diamond)^\top x,
\qquad
\matV_m^\diamond=\precmat_{\smash{0}}[u_1,\ldots,u_m],
\]
defined by the leading eigenvectors of the pencil $(\likefisher,\precmat_{\smash{0}})$ in~\eqref{eq:generalized_eigen}, the inflation in the noise covariance is $\pto^{}\matU_\perp^{}\matU_\perp^\top\pto^\top=\sum_{i>m}\lambda_i^{} w_i^{}w_i^\top$ by Remark~\ref{rem:separation}. Thus, the inflation acts only on the data channels $i>m$ and is independent of the feature coordinates $\theta_\tau$.
In this case, the two likelihood profiles differ by a factor depending only on $y$, so that they define the same approximate posterior, i.e., $\apostkl{\varphi_\diamond}^y=\apost^y_{\smash{\varphi_\diamond,\perp=0}}$.
For other feature maps and nonlinear problems in general, these two profiles are different, and the marginal profile gives the smaller KL error by Lemma~\ref{lem:KL_optimal_profile}.

\paragraph{Diagnostic matrix.}
The score vector $\nabla\psi(x;y)=\pto^\top\obscov^{-1}(\pto x-y)$ is affine in $x$. Under the posterior $\mu^y=\mathcal N(\vecm(y),\covmat)$, its covariance is $\likefisher\covmat\likefisher$ and its mean is $\nabla\psi(\vecm(y);y)=-\precmat_{\smash{0}}\vecm(y)$, so that the diagnostic matrix is
\[
\diagnostic(y)=\likefisher\covmat\likefisher+\precmat_{\smash{0}}\vecm(y)\vecm(y)^\top\precmat_{\smash{0}}.
\]
In the basis defined by the eigenvectors $\matU=[u_1,\ldots,u_d]$ of the pencil $(\likefisher, \precmat_{\smash{0}})$, we have
\begin{equation}\label{eq:linear_diagnostic_LIS}
u_i^\top\likefisher\covmat\likefisher u_j^{}=\frac{\lambda_i^2}{1+\lambda_i}\,\delta_{ij},
\qquad
u_i^\top\precmat_{\smash{0}}\vecm(y)=a_i,
\qquad
a_i=\frac{\sqrt{\lambda_i}}{1+\lambda_i}\,\hat y_i,
\end{equation}
where $a_i$ is the posterior mean of the channel $\Theta_i$ in Remark~\ref{rem:separation}.
Since $\matU^\top\precmat_{\smash{0}}\matU=\matI_d$, the bound-optimal feature map of Proposition~\ref{prop:optimal_feature_map} is
\[
\varphi_\star(x)=(\matV_m^\star)^\top x,
\qquad
\matV_m^\star=\precmat_{\smash{0}}\matU[z_1,\ldots,z_m],
\]
where $z_1,\ldots,z_m$ are the leading eigenvectors of
\[
\matU^\top\diagnostic(y)\,\matU=\mathrm{diag}\Big(\frac{\lambda_1^2}{1+\lambda_1},\ldots,\frac{\lambda_d^2}{1+\lambda_d}\Big)+a\,a^\top,
\qquad a=(a_1,\ldots,a_d)^\top.
\]
Without the rank-one term, these eigenvectors are the first $m$ coordinate vectors, and the bound-optimal feature map $\varphi_\star$ is identical to the feature map $\varphi_\diamond$.
The rank-one term rotates them toward the posterior mean.

\paragraph{Feature maps.}
For the feature map $\varphi_\diamond$, we can take $\matU_\perp=[u_{m+1},\ldots,u_d]$. Then, Theorem~\ref{thm:nonlinear_KL_bound} with $\operatorname{osc}(\Psi)=0$ gives the certificate
\[
\frac12\,\mathcal R_{\precmat_{\smash{0}}^{-1}}\big(\varphi_\diamond,\diagnostic(y)\big)=\frac12\sum_{i=m+1}^d\Big(\frac{\lambda_i^2}{1+\lambda_i}+a_i^2\Big).
\]
Compared with the exact error~\eqref{eq:linear_KL_error}, in which the last term equals $a_i^2$, the certificate captures the mean contribution and overestimates the variance contribution by $\frac12\sum_{i>m}\big(\lambda_i-\log(1+\lambda_i)\big)\geq0$.
This gap reflects the fact that the LSI captures the mean shift exactly but overestimates the variance change.
It can be removed by the dimensional improvement of the LSI discussed in Section~\ref{sec:dimensional}.

We can add the mean direction $\precmat_{\smash{0}}\vecm(y)$ to $\varphi_\diamond$ as one extra feature, which yields the feature map
\[
\varphi(x)=\matV_{m+1}^\top x,
\qquad
\matV_{m+1}=[\matV_m^\diamond,\precmat_{\smash{0}}\vecm(y)].
\]
This makes the mean of the marginal approximation $\apostkl{\varphi}^y$ exact, and reduces the error certificate to at most $\frac12\sum_{i>m}\lambda_i^2/(1+\lambda_i)$.
Such data-dependent feature maps can give smaller errors than $\varphi_\diamond$ for particular data sets, while the remaining features are those of the optimal approximation of~\citet{spantini2015optimal}.
The discussion here is not a contradiction of the optimality of $\varphi_\diamond$ in Theorem~\ref{thm:linear_f_optimality}, which compares data-independent feature maps in expectation over the data. In fact, for linear-Gaussian inverse problems, averaging over the data gives $\E_{Y\sim\mu_Y}[\diagnostic(Y)]=\likefisher$, and the generalized eigenvectors of this averaged matrix define $\varphi_\diamond$.
For general nonlinear inverse problems, feature selection based on the data-averaged diagnostic matrix is developed in Section~\ref{sec:data_free}, and the dimensional improvement of the error certificates is discussed in Section~\ref{sec:dimensional}.

\subsubsection{Other diagnostic matrices}
In the early development of dimension reduction methods for inverse problems, various other diagnostic matrices have been proposed. Most of these are derived from heuristics, with the common idea that the dominant eigenvectors of the diagnostic matrix span the relevant features.

\paragraph{Likelihood Fisher-based diagnostics.}

Before its use in Bayesian sampling and posterior approximation, the low-rank structure of the Hessian of the negative log-likelihood had already been exploited in inverse problems and related fields. For instance, this is the underpinning principle used by Newton--conjugate gradient and Gauss--Newton--Krylov methods for regularized inversion, in which early termination of the inner iterations acts as regularization~\citep{hanke1997regularizing,hansen1998rank}.
In variational data assimilation, where the cost function is the negative log-posterior, the inverse Hessian of the cost function was used to approximate the covariance of the analysis step~\citep{thacker1989role}. The leading eigenvectors of the Hessian (obtained as a by-product of the Lanczos or conjugate gradient minimization) were used to construct low-rank approximations of this covariance~\citep{fisher1995estimating,le2002second}.
\citet{martin2012stochastic} used low-rank approximations of the Hessian to build local Gaussian proposals for MCMC sampling. Each proposal is centered at the Newton step from the current state, with the inverse local Hessian of the negative log-posterior as its covariance.
Inspired by these developments, the likelihood-informed subspace of~\citet{cui2014likelihood} initially used the Hessian of the negative log-likelihood averaged over the posterior,
\begin{equation}\label{eq:diag_post_hessian}
  \matK(y) = \E_{X\sim\mu^y}\big[ \nabla^2 \psi(X;y) \big].
\end{equation}
However, the Hessian $\nabla^2\psi(x;y)$ may have negative eigenvalues, which are difficult to interpret for feature identification. The authors therefore proposed to use the likelihood Fisher information averaged over the posterior:
\begin{equation}\label{eq:diag_post_fisher}
  \diagnostic_{\likefisher}(y) = \E_{X \sim \mu^y}\big[ \likefisher(X) \big].
\end{equation}
The moments of $\likefisher(x)$ can be controlled under condition~(L3) of Assumption~\ref{ass:observation_assumption}, as in Lemma~\ref{lem:score_moments_LSI}.
The leading eigenvectors of $\diagnostic_{\likefisher}(y)$ are then used to identify the feature map, as in Proposition~\ref{prop:optimal_feature_map}. This diagnostic matrix was later used by~\citet{cui2016dimension} to build function-space MCMC transition kernels, by~\citet{cui2016scalable} for model order reduction, by~\citet{chen2019projected} and \citet{wang2022projected} to accelerate measure transport, and by~\citet{cui2024multilevel} to build multilevel MCMC proposals.

To avoid posterior sampling in building the averaged Fisher information $\diagnostic_{\likefisher}(y)$, \citet{cui2016scalable} also proposed other reference measures, such as the Laplace approximation of the posterior or the prior.
Replacing the posterior by the prior in~\eqref{eq:diag_post_fisher} gives the data-free diagnostic matrix $\diagnostic_\mathrm{df}=\E_{X\sim\mu_0}[\likefisher(X)]$ of Section~\ref{sec:data_free}, which certifies the KL error averaged over the data.
For a fixed data set, however, since $\diagnostic_{\likefisher}(y)$ and $\diagnostic(y)$ are not ordered in general, no error certificate of the form of Theorem~\ref{thm:nonlinear_KL_bound} based directly on $\diagnostic_{\likefisher}(y)$ is known without additional assumptions. Thus, $\diagnostic_{\likefisher}(y)$ can only serve as a proxy for the diagnostic matrix in Theorem~\ref{thm:nonlinear_KL_bound}.

\paragraph{Score-based diagnostics under the prior.}
The active subspace methods of~\citet{constantine2016accelerating} and~\citet{cortesi2020forward} use the score averaged over the prior,
\begin{equation}\label{eq:diag_prior_score}
  \diagnostic_{0}(y) = \E_{X\sim\mu_0}\big[ \nabla\psi(X; y)^{\otimes 2} \big].
\end{equation}
This diagnostic matrix can be estimated from prior samples, although it still requires the observed data, as they enter through the score.
Since $\diagnostic(y)=\E_{X\sim\mu_0}[\rho_{Y|X}(y\mid X)\,\nabla\psi(X;y)^{\otimes2}]/\rho_Y(y)$, the diagnostic matrix $\diagnostic(y)$ is the likelihood-weighted counterpart of $\diagnostic_0(y)$, and the two can differ substantially when the posterior concentrates in a small region of the prior support. 
In particular, $\diagnostic(y)\preceq(C_{\psi,y}/\rho_Y(y))\,\diagnostic_0(y)$ under Assumption~\ref{ass:observation_assumption}, so that an error certificate based on $\diagnostic_0(y)$ follows from Theorem~\ref{thm:nonlinear_KL_bound}, but with a constant that depends on the evidence $\rho_Y(y)$ and increases as the posterior concentrates.
Furthermore, the conditions of Assumption~\ref{ass:observation_assumption} control the score only weighted by the likelihood, so that additional conditions are needed to ensure finite moments of the score under the prior. 

\paragraph{Covariance-based diagnostics.}
Another class of methods uses second moments of the parameter instead of derivatives of the likelihood. Computing the leading eigenvectors of the prior covariance $\covmat_0$ gives the truncated Karhunen--Lo\`eve expansion of the prior~\citep{marzouk2009dimensionality,nguyen2011reduced}, or its principal component analysis when the covariance is estimated from samples~\citep{gerbrands1981relationships}. For a matrix $\matU_m\in\mathbb R^{d\times m}$ with orthonormal columns, this is equivalent to minimizing the reconstruction error $\E[\|X-\matU_m^{}\matU_m^\top X\|^2]$~\citep{reiss2020nonasymptotic}, but the resulting features contain no information about the likelihood, as in Example~\ref{ex:prior_feature_map}.
Similarly, the leading eigenvectors of the posterior covariance $\covmat(y)=\Cov_{X\sim\mu^y}(X)$~\citep{polette2024change,uribe2020bayesian} capture most of the posterior variance, but not the update from the prior to the posterior.
To capture this update, one may consider the generalized eigenvalue problem of the pencil $(\covmat(y)^{-1},\precmat_{\smash{0}})$, as in~\citet{beskos2018multilevel} and~\citet{spantini2015optimal}. We further discuss this option in Section~\ref{sec:dimensional} with a refined version of the LSI. 

\subsection{Error certificates beyond the logarithmic Sobolev inequality} 

As shown by Proposition~\ref{prop:LSI_exp_integrability} and Muckenhoupt's criterion (cf.~Theorem~\ref{thm:Muckenhoupt_LSI}), the LSI holds only for measures with sub-Gaussian tails.
To extend the certified dimension reduction framework to prior measures with heavier tails, we now follow the variance-based approach of \citet{cui2022unified}, which interprets feature selection for Bayesian inverse problems as a sensitivity analysis task for the function
\[
f(x)=\sqrt{\smash{\rho_{Y|X}(y\mid x)/\rho_Y(y)}\vphantom{X}},
\qquad X\sim\mu_0.
\]
On the one hand, we relate the \emph{expected conditional variance} of $f$,
\begin{equation}\label{eq:cond_var}
e_\mathrm{var}(\varphi; y)
= \frac{1}{\rho_Y(y)}\,\E_{X\sim\mu_0}\Big[ \Var_{X\sim\mu_0}\Big( \sqrt{\smash{\rho_{Y|X}(y\mid X)}\vphantom{X}} \,\Big|\, \varphi(X) \Big) \Big]\in[0,1],
\end{equation}
to various instances of the $\Phi$-divergence, in particular the squared Hellinger divergence, which is useful in Section~\ref{sec:sampling} for analyzing the efficiency of posterior sampling methods accelerated by feature maps.
On the other hand, we construct error certificates and establish moment bounds for the score using the Poincar\'e inequality, which extends the applicability of the framework to priors with sub-exponential tails.

\subsubsection{Variance-based error certificate}

We first use the argument of \citet{li2024principal} to construct the optimal likelihood profiles under the Amari $\alpha$-divergences, which form a subclass of the $\Phi$-divergences, and show that the forward-KL optimal marginal likelihood profile discussed previously is quasi-optimal for $\alpha \in (0,1)$.
We then show that the Amari $\alpha$-divergences for $\alpha\in(0,1)$ are bounded from above and below by monotone functions of the squared Hellinger divergence. This provides two-sided bounds on the $\alpha$-divergence errors of approximate posteriors via the expected conditional variance of the square root of the likelihood function. As a result, we can cast the posterior approximation as a global sensitivity analysis task, in which the Poincar\'e inequality provides the error certificate.

\begin{definition}[Amari $\alpha$-divergence]\label{def:alpha_divergence}
For $\alpha\in\mathbb R$, define the convex function $\Phi_\alpha:[0,\infty)\to\mathbb R$ by
\[
\Phi_\alpha(t)=
\begin{cases}
\dfrac{t^\alpha-1-\alpha(t-1)}{\alpha(\alpha-1)}, & \alpha\notin\{0,1\},\\[6pt]
-\log t+t-1, & \alpha=0,\\[3pt]
\;t\log t-t+1, & \alpha=1,
\end{cases}
\]
where the cases $\alpha\in\{0,1\}$ are the pointwise limits of the first expression. Then, the Amari $\alpha$-divergence is the $\Phi$-divergence (cf. Definition~\ref{def:phi-div}) with $\Phi_\alpha$. For example, considering two probability measures $\mu_1 \ll \mu_0$ and $\mu_2 \ll \mu_0$, for $\alpha\notin\{0,1\}$, the $\alpha$-divergence of $\mu_1$ from $\mu_2$ is
\[
\mathcal D_\alpha(\mu_1 \,\|\,\mu_2) = \frac{1}{\alpha (1 - \alpha )}\bigg(1 - \int_{\mathcal X} \bigg(\frac{\d \mu_1}{\d \mu_0}\bigg)^\alpha \bigg(\frac{\d \mu_2}{\d \mu_0}\bigg)^{1-\alpha} \d \mu_0 \bigg).
\]
% \[
% \mathcal D_\alpha(\mu^y\,\|\,\apost^y_\varphi)=\frac{1}{\alpha(\alpha-1)}\bigg(\int_{\mathcal X}\Big(\frac{\d\mu^y}{\d\apost^y_\varphi}\Big)^{\alpha}\d\apost^y_\varphi - 1\bigg).
% \]
\end{definition}

The family of $\alpha$-divergences contains several commonly used $\Phi$-divergences.
%
%For $\alpha=2$, it is proportional to the $\chi^2$-divergence: $\mathcal D_2(\mu^y\,\|\,\apost^y_\varphi)=\frac12\mathcal D_{\chi^2}(\mu^y\,\|\,\apost^y_\varphi)$. For $\alpha=1$, it is the forward KL divergence, and for $\alpha=0$, it is the reverse KL divergence.
%
For $\alpha=2$, it is proportional to the $\chi^2$-divergence; for $\alpha=1$, it is the forward KL divergence; and for $\alpha=0$, it is the reverse KL divergence.
For $\alpha=\frac12$, it is proportional to the squared Hellinger divergence,
\[
\mathcal D_{1/2}(\mu_1 \,\|\,\mu_2) = 4\, \dhs\big(\mu_1, \mu_2\big)
= 4 \bigg( 1 -  \int_{\mathcal X} \sqrtfrac{\d \mu_1}{\d \mu_0} \sqrtfrac{\d \mu_2}{\d \mu_0}\d \mu_0 \bigg),
\]
which is the only symmetric member of the family.
Furthermore, the $\alpha$-divergences satisfy the duality relation $\mathcal D_\alpha(\mu_1\,\|\,\mu_2)=\mathcal D_{1-\alpha}(\mu_2\,\|\,\mu_1)$ whenever both divergences are well-defined. This relates the forward and reverse KL divergences, and makes $\alpha=\frac12$ the self-dual case.

\begin{lemma}[$\alpha$-optimal approximation]\label{lem:alpha_pythagoras}
For a feature map $\varphi$ and $\alpha\in\mathbb R$, define the \emph{power likelihood profile}
\[
\alike_\alpha^y(\theta_\tau)=
\begin{cases}
\E_{X\sim\mu_0}\big[\rho_{Y|X}(y\mid X)^\alpha\,\big|\,\varphi(X)=\theta_\tau\big]^{1/\alpha}, & \alpha\neq0,\\[3pt]
\exp\Big(\E_{X\sim\mu_0}\big[\log\rho_{Y|X}(y\mid X)\,\big|\,\varphi(X)=\theta_\tau\big]\Big), & \alpha=0,
\end{cases}
\]
and the associated approximate posterior
\[
\apost_{\varphi,\alpha}^y(\d x)=\frac{\alike_\alpha^y(\varphi(x))}{\rho_{\varphi,\alpha}(y)}\,\mu_0(\d x),
\qquad
\rho_{\varphi,\alpha}(y)=\int_{\varphi(\mathcal X)}\alike_\alpha^y(\theta_\tau)\,\mu_{0,\tau}(\d\theta_\tau).
\]
Suppose $\rho_{\varphi,\alpha}(y)$ is positive and finite and define by $R_{\varphi,\alpha} = \frac{\rho_{\varphi,\alpha}(y)}{\rho_Y(y)}$ the \emph{evidence ratio}. Then, for $\alpha \neq 1$, the  approximation error of $\apost_{\varphi,\alpha}^y$ is given by
\begin{equation}\label{eq:normalizing_constant_error}
\mathcal D_\alpha\big(\mu^y\,\|\,\apost_{\varphi,\alpha}^y\big) =
\begin{cases}
\dfrac{1 - (R_{\varphi,\alpha})^{\alpha}}{\alpha(1 - \alpha)}, & \alpha \notin \{0,1\} ,\\[3pt]
-\log R_{\varphi,0}, & \alpha = 0.
\end{cases}
\end{equation}
% \begin{equation}\label{eq:normalizing_constant_error}
% \mathcal D_\alpha\big(\mu^y\,\|\,\apost_{\varphi,\alpha}^y\big) =
% \begin{cases}
% \log\dfrac{\rho_Y(y)}{\rho_{\varphi,0}(y)}, & \alpha = 0, \\[10pt]
% \dfrac{1}{\alpha(1 - \alpha)}\bigg(1 - \bigg(\dfrac{\rho_{\varphi,\alpha}(y)}{\rho_Y(y)}\bigg)^{\alpha}\bigg), & \alpha \notin \{0,1\} .
% \end{cases}
% \end{equation}
Furthermore, for every $\alpha \in \mathbb R$, every approximate posterior of the form $\apost_\varphi^y(\d x)\propto\alike^y(\varphi(x))\,\mu_0(\d x)$ with an admissible likelihood profile $\alike^y$ satisfies
\begin{equation}\label{eq:alpha_pythagoras}
\mathcal D_\alpha\big(\mu^y\,\|\,\apost_\varphi^y\big)
=\mathcal D_\alpha\big(\mu^y\,\|\,\apost_{\varphi,\alpha}^y\big)
+ (R_{\varphi,\alpha})^{\alpha}\,\mathcal D_\alpha\big(\apost_{\varphi,\alpha}^y\,\|\,\apost_\varphi^y\big),
\end{equation}
so that the approximation $\apost_{\varphi,\alpha}^y$ is optimal for the corresponding $\alpha$-divergence.
\end{lemma}

\begin{proof}
Let $\rho_\varphi(y)=\mu_{0,\tau}(\alike^y)$ be the normalizing constant of $\apost_\varphi^y$.
%
%\emph{(i) and (ii) for $\alpha\notin\{0,1\}$.}
%
We first consider the case $\alpha\notin\{0,1\}$.
Since
\(
\E_{X\sim\mu_0}[\rho_{Y|X}(y\mid X)^\alpha\mid\varphi(X)=\theta_\tau]=\alike_\alpha^y(\theta_\tau)^\alpha,
\)
and $\d \apost_\varphi^y / \d \mu_0$ is constant on each fiber, disintegrating the prior gives
% \[
% \int_{\mathcal X}\Big(\frac{\d\mu^y}{\d\apost^y_\varphi}\Big)^{\alpha}\d\apost^y_\varphi  = \bigg(\frac{\rho_{\varphi,\alpha}(y)}{\rho_Y(y)} \bigg)^\alpha \int_{\varphi(\mathcal X)}  \bigg(\frac{\alike_\alpha^y}{\rho_{\varphi,\alpha}(y)} \bigg)^\alpha \bigg(\frac{\alike^y}{\rho_\varphi(y)}\bigg)^{1-\alpha} \d\mu_{0,\tau}
% \]
\begin{equation}\label{eq:dalpha}
\begin{aligned}
\mathcal D_\alpha(\mu^y\,\|\,\apost_\varphi^y)
& = \frac1{\alpha(1 - \alpha)} \bigg(1 - \int_{\varphi(\mathcal X)}  \bigg(\frac{\alike_\alpha^y}{\rho_Y(y)} \bigg)^\alpha \bigg(\frac{\alike^y}{\rho_\varphi(y)}\bigg)^{1-\alpha} \d\mu_{0,\tau} \bigg)\\
& = \frac{1 - (R_{\varphi,\alpha})^\alpha\, I_\alpha^{} (\alike^y) }{\alpha(1 - \alpha)},
\end{aligned}
\end{equation}
where
\[
I_\alpha(\alike^y) = \int_{\varphi(\mathcal X)}  \bigg(\frac{\alike_\alpha^y}{\rho_{\varphi,\alpha}(y)} \bigg)^\alpha \bigg(\frac{\alike^y}{\rho_\varphi(y)}\bigg)^{1-\alpha} \d\mu_{0,\tau}.
\]
As $I_\alpha(\alike_\alpha^y) = 1$, we have
\[
\mathcal D_\alpha(\mu^y\,\|\,\apost_{\varphi,\alpha}^y) = \frac{1 - (R_{\varphi,\alpha})^\alpha }{\alpha(1 - \alpha)},
\]
which gives~\eqref{eq:normalizing_constant_error}.
In addition, because both $\apost_{\varphi,\alpha}^y$ and $\apost_\varphi^y$ follow the conditional prior on the fibers, their divergence satisfies
\[
\mathcal D_\alpha(\apost_{\varphi,\alpha}^y\,\|\,\apost_\varphi^y) = \frac{1 - I_\alpha(\alike^y)}{\alpha(1 - \alpha)}.
\]
Combining the above identities gives~\eqref{eq:alpha_pythagoras}.
For $\alpha=1$, the result follows directly from Lemma~\ref{lem:KL_optimal_profile}.
For $\alpha=0$, the Amari divergence is the reverse KL divergence,
%Following a similar procedure as in the derivation of~\eqref{eq:dalpha}, we obtain
% \[
% \mathcal D_0\big(\mu^y\,\|\,\apost_\varphi^y\big) = \mathcal D_0\big(\mu^y\,\|\,\apost_{\smash{\varphi,0}}^y\big) + \mathcal D_0\big(\apost_{\smash{\varphi,0}}^y\,\|\,\apost_\varphi^y\big),
% \]
and thus disintegrating the prior gives
\begin{align*}
\mathcal D_0\big(\mu^y\,\|\,\apost_\varphi^y\big)
%& = \int_{\mathcal X}\frac{\alike^y\circ\varphi}{\rho_\varphi(y)}\,\log\frac{\alike^y\circ\varphi}{\rho_\varphi(y)} \,\d\mu_{0}
%
%- \int_{\mathcal X}\frac{\alike^y\circ\varphi}{\rho_\varphi(y)}\,\log \frac{\rho_{Y|X}(y\mid \cdot)}{\rho_Y(y)}\,\d\mu_0\\
%
& =\int_{\varphi(\mathcal X)}\frac{\alike^y}{\rho_\varphi(y)}\,\log\bigg(\frac{\rho_{\varphi,0}(y)}{\rho_\varphi(y)}\frac{\alike^y}{\alike^y_{0}}\bigg)\,\d\mu_{0,\tau} - \log\frac{\rho_{\varphi,0}(y)}{\rho_Y(y)} \\
& =\mathcal D_0\big(\apost_{\smash{\varphi,0}}^y\,\|\,\apost_\varphi^y\big)+\mathcal D_0\big(\mu^y\,\|\,\apost_{\smash{\varphi,0}}^y\big),
\end{align*}
which gives~\eqref{eq:alpha_pythagoras} since $(\rho_{\varphi,0}(y)/\rho_Y(y))^0=1$ and \eqref{eq:normalizing_constant_error} by taking $\alike^y=\alike_0^y$.
\end{proof}

\begin{remark}\label{rem:evidence_order}
By Jensen's inequality, the map $\alpha \mapsto \rho_{\varphi,\alpha}(y)$ is nondecreasing.
For $0< \alpha < 1$, positivity and finiteness of $\rho_Y(y)$ are sufficient to ensure that $\rho_{\varphi,\alpha}(y)$ is finite and positive.
For $\alpha>1$, it is finite if $\rho_{Y|X}(y\mid\cdot\,)\in L^\alpha(\mu_0)$.
For $\alpha\leq0$, it is positive if $\rho_{Y|X}(y\mid X)^\alpha$ for $\alpha<0$, or $\log\rho_{Y|X}(y\mid X)$ for $\alpha=0$, is integrable under the prior.
Whenever $\rho_{\varphi,\alpha}(y)$ is well defined and strictly positive, it satisfies $0<\rho_{\varphi,\alpha}(y)\leq\rho_Y(y)$ for $\alpha\leq1$, and $\rho_{\varphi,\alpha}(y)\geq\rho_Y(y)$ for $\alpha>1$.
Similar conditions hold for the map $\alpha \mapsto \alike_\alpha^y(\theta_\tau)$ as well.
\end{remark}

\begin{corollary}\label{cor:KL_quasi_optimal}
Consider $\alpha \in (0,1)$. The approximate posterior induced by the marginal likelihood profile is \emph{quasi-optimal} in the sense that it satisfies
\begin{equation}\label{eq:marginal_quasi}
\mathcal D_\alpha\big(\mu^y\,\|\,\apost_{\varphi,\alpha}^y\big)
\leq\mathcal D_\alpha\big(\mu^y\,\|\,\apostkl{\varphi}^y\big)
\leq\frac1\alpha\,\mathcal D_\alpha\big(\mu^y\,\|\,\apost_{\varphi,\alpha}^y\big).
\end{equation}
\end{corollary}

\begin{proof}
Applying~\eqref{eq:dalpha} with $\alike^y=\alikekl^y$ gives
\begin{align}\label{eq:marginal_error3}
\mathcal D_\alpha\big(\mu^y\,\|\,\apostkl{\varphi}^y\big)
& = \frac{1}{\alpha(1-\alpha)}\bigg(\! 1-\frac{1}{\rho_Y(y)}\int_{\varphi(\mathcal X)}\big(\alike_\alpha^y\big)^{\alpha}\big(\alikekl^y\big)^{1-\alpha}\,\d\mu_{0,\tau}\!\bigg) \nonumber \\
& \leq \frac{1}{\alpha(1-\alpha)}\bigg(1-\frac{1}{\rho_Y(y)}\int_{\varphi(\mathcal X)} \alike_\alpha^y\,\d\mu_{0,\tau}\bigg)  = \frac{1 - R_{\varphi,\alpha}}{\alpha(1-\alpha)},
\end{align}
where the inequality follows from  $0 < \alike_\alpha^y \leq \alikekl^y$ by the monotonicity of $\alpha\mapsto\alike_\alpha^y(\theta_\tau)$ (cf.~Remark~\ref{rem:evidence_order}).
For $\alpha \in (0,1)$, the map $t \to t^\alpha$ is bounded from above by its tangent line at $t = 1$, so that $( R_{\varphi,\alpha} )^\alpha \leq 1 + \alpha ( R_{\varphi,\alpha} - 1)$. Thus, the above $\alpha$-divergence can be further bounded as
\[
\mathcal D_\alpha\big(\mu^y\,\|\,\apostkl{\varphi}^y\big) \leq \frac{1}{\alpha^2(1-\alpha)} \Big( 1 -  (R_{\varphi,\alpha})^\alpha\Big)  = \frac1\alpha\,\mathcal D_\alpha\big(\mu^y\,\|\,\apost_{\varphi,\alpha}^y\big),
\]
which gives the upper bound in~\eqref{eq:marginal_quasi}. The lower bound in~\eqref{eq:marginal_quasi} follows from the optimality of $\apost_{\varphi,\alpha}^y$ in Lemma~\ref{lem:alpha_pythagoras}.
\end{proof}

Although the $\alpha$-optimal approximation extends to every $\alpha \in \mathbb R$ under suitable assumptions on the likelihood, constructing error certificates under general assumptions on the prior and the likelihood is, to the best of our knowledge, an open problem.
Instead, we provide error certificates for $\alpha \in (0,1]$. The case $\alpha=1$ has been covered above, and, as shown in the following, the remaining cases $\alpha \in (0,1)$ can be certified via the squared Hellinger divergence.

%For $\alpha \in (0, \frac12)$.
%

We also want to highlight that, except for the case $\alpha=1$, the error of the approximate posterior induced by the power likelihood profile is determined by the evidence ratio $R_{\varphi,\alpha}=\rho_{\varphi,\alpha}(y)/\rho_Y(y)$, and for $\alpha\in(0,1)$, the error of the approximate posterior induced by the marginal likelihood profile is bounded by it. This result is used in multiple places in the remainder of this part.
By Remark~\ref{rem:evidence_order}, the evidence ratio satisfies $R_{\varphi,\alpha} \leq 1$ for $\alpha\leq1$ and $R_{\varphi,\alpha} \geq 1$ for $\alpha>1$.

\begin{proposition}\label{prop:Bhattacharyya}
Let $\mu_1 \ll \mu_0$ and $\mu_2 \ll \mu_0$ be probability measures. For every $\alpha\in(0,1)$, the $\alpha$-divergence satisfies the two-sided bound,
\begin{equation}\label{eq:alpha_Bhattacharyya_bound}
\frac{1 - \big(1 - \dhs(\mu_1, \mu_2)\big)^{2C^-_\alpha} \! }{\alpha (1-\alpha)} \leq \mathcal D_\alpha(\mu_1 \,\|\,\mu_2) \leq \frac{1 - \big(1 - \dhs(\mu_1, \mu_2)\big)^{2C^+_\alpha}\!}{\alpha (1-\alpha)} ,
\end{equation}
where $C^-_\alpha = \min\{\alpha,1-\alpha\}$ and $C^+_\alpha = \max\{\alpha,1-\alpha\}$.
\end{proposition}

\begin{proof}
Let $g_1$ and $g_2$ denote the densities ${\d \mu_1}/{\d \mu_0}$ and ${\d \mu_2}/{\d \mu_0} $, respectively. Then, the $\alpha$-divergence of $\mu_1$ from $\mu_2$ can be written as
\begin{equation}\label{eq:Bhattacharyya_alpha}
\mathcal D_\alpha(\mu_1 \,\|\,\mu_2) = \frac{1}{\alpha (1- \alpha)} \bigg(1 - \int_{\mathcal X}g_1^\alpha \, g_2^{1-\alpha}\, \d\mu_0\bigg),
\end{equation}
and the squared Hellinger divergence can be written as
\[
\dhs(\mu_1, \mu_2) = 1 - B(\mu_1, \mu_2) ,
\qquad B(\mu_1, \mu_2) = \int_{\mathcal X} \sqrt{g_1\, g_2} \, \d \mu_0,
\]
where $ B(\mu_1, \mu_2)$ is the Bhattacharyya coefficient.
For $\alpha = \frac12$, equality is attained. We then consider $\alpha \in (0,\frac12)$.
Writing $g_1^\alpha \, g_2^{1-\alpha}=(g_1^{}\,g_2^{})^{\alpha}\, g_2^{1-2\alpha}$, H\"older's inequality with the exponents $\frac1{2\alpha} > 1$ and $\frac1{1-2\alpha} > 1$ gives
\[
 \int_{\mathcal X}g_1^\alpha \, g_2^{1-\alpha}\, \d\mu_0 \leq  B(\mu_1, \mu_2)^{2 \alpha}.
\]
Writing $\sqrt{g_1\,g_2}=(g_1^\alpha \, g_2^{1-\alpha})^{\beta}\, (g_1^{})^{1-\beta}$ with $\beta = \frac1{2(1-\alpha)} \in (\frac12,1)$, H\"older's inequality with the exponents $\frac1\beta > 1$ and $\frac1{1-\beta} > 2$ gives
\[
 \int_{\mathcal X}g_1^\alpha \, g_2^{1-\alpha}\, \d\mu_0 \geq  B(\mu_1, \mu_2)^{2 (1-\alpha)}.
\]
Combining the above inequalities with~\eqref{eq:Bhattacharyya_alpha}, we obtain~\eqref{eq:alpha_Bhattacharyya_bound} for $\alpha \in (0,\frac12]$.
The case $\alpha \in (\frac12, 1)$ can be obtained similarly.
\end{proof}

When $\alpha=\frac12$, the corresponding Hellinger-optimal likelihood profile
\begin{equation*}%\label{eq:hellinger_optimal_profile}
\alikeh^y(\theta_\tau)
= \E_{X\sim\mu_0}\big[\sqrt{\smash{\rho_{Y|X}(y\mid X)}\vphantom{X}} \,\big|\,  \varphi(X)=\theta_\tau \big]^2
\end{equation*}
%is constructed using the $L^2(\mu_0)$-projection of $\sqrt{\rho_{Y|X}}$. It
differs from the marginal likelihood profile by the \emph{conditional variance}
\begin{equation}\label{eq:hellinger_KL_profile_difference}
\alikekl^y(\theta_\tau) - \alikeh^y(\theta_\tau) = \Var_{X\sim\mu_0}\Big(\sqrt{\smash{\rho_{Y|X}(y\mid X)}\vphantom{X}}\,\Big|\,\varphi(X)=\theta_\tau\Big),
\end{equation}
which measures the likelihood variation that is not resolved by the features. As shown by \citet{cui2022unified}, averaging this conditional variance over the features gives bounds on the squared Hellinger error. We combine it with Proposition~\ref{prop:Bhattacharyya} to establish two-sided bounds on $\alpha$-divergence errors for every $\alpha\in(0,1)$.

\begin{lemma}[Conditional variance bounds]\label{lem:conditional_variance}\!\!\!
For a feature map $\varphi$, the Hellinger-optimal approximation has the error
\begin{equation*}
\dhs\big(\mu^y\,,\,\aposth{\varphi}^y\big) = 1 - \sqrt{1-e_\mathrm{var}(\varphi;y)},
\end{equation*}
where $e_\mathrm{var}(\varphi;y)$ is the expected conditional variance defined in~\eqref{eq:cond_var}. Furthermore, for every $\alpha\in(0,1)$, the $\alpha$-optimal approximation satisfies
\begin{equation}\label{eq:alpha_opt_var_bounds}
\frac{1\!-\!\big(1\!-\!e_\mathrm{var}(\varphi; y)\big)^{C^-_\alpha}}{\alpha(1-\alpha)}
\leq\mathcal D_\alpha\big(\mu^y\,\|\,\apost_{\varphi,\alpha}^y\big)
\leq\frac{1\!-\!\big(1\!-\!e_\mathrm{var}(\varphi; y)\big)^{C^+_\alpha}}{\alpha(1-\alpha)},
\end{equation}
where $C^-_\alpha = \min\{\alpha,1-\alpha\}$ and $C^+_\alpha = \max\{\alpha,1-\alpha\}$, with equality attained for $\alpha = \frac12$.  In addition, the approximate posterior  $\apostkl{\varphi}^y$ induced by the marginal likelihood profile satisfies
\begin{equation}\label{eq:marginal_error}
\mathcal D_\alpha\big(\mu^y\,\|\,\apost_{\varphi,\alpha}^y\big) \leq \mathcal D_\alpha\big(\mu^y\,\|\,\apostkl{\varphi}^y\big) \leq \frac{e_\mathrm{var}(\varphi; y)}{\alpha(1-\alpha)}.
\end{equation}
\end{lemma}

\begin{proof}
Integrating the conditional variance~\eqref{eq:hellinger_KL_profile_difference} over the marginal feature prior $\mu_{0,\tau}$ and normalizing by $\rho_Y(y)$, we have
\begin{equation}\label{eq:conditional_var_eq}
1 - R_{\varphi,1/2} = \frac{\rho_Y(y) - \rho_{\varphi,1/2}(y)}{\rho_Y(y)}  = \frac1{\rho_Y(y)} \int_{\varphi(\mathcal X)} \big(\alikekl^y - \alikeh^y \big) \d\mu_{0,\tau} = e_\mathrm{var}(\varphi; y).
\end{equation}
Then, applying the $\alpha$-divergence error identity~\eqref{eq:normalizing_constant_error} gives
\[
\dhs\big(\mu^y\,,\,\aposth{\varphi}^y\big) = \frac14 \mathcal D_{1/2}\big(\mu^y\,\|\,\aposth{\varphi}^y\big) = 1 - \sqrt{1-e_\mathrm{var}(\varphi;y)}.
\]
%This also gives the Bhattacharyya coefficient $B(\mu^y,\aposth{\varphi}^y) = \sqrt{1-e_\mathrm{var}(\varphi;y)}$.
%
By the optimality argument of Lemma~\ref{lem:alpha_pythagoras} and the upper bound of Proposition~\ref{prop:Bhattacharyya}, we obtain
\[
\mathcal D_\alpha\big(\mu^y\,\|\,\apost_{\smash{\varphi,\alpha}}^y\big) \leq \mathcal D_\alpha\big(\mu^y\,\|\,\aposth{\varphi}^y\big) \leq \frac{1 \!-\! \big(1 \!-\! \dhs\big(\mu^y\,,\,\aposth{\varphi}^y\big)\big)^{2C^+_\alpha} }{\alpha (1-\alpha)} ,
\]
and thus the upper bound in~\eqref{eq:alpha_opt_var_bounds}.
Applying the lower bound of Proposition~\ref{prop:Bhattacharyya} followed by the optimality of $\aposth{\varphi}^y$ under the squared Hellinger divergence, we obtain
\[
\mathcal D_\alpha\big(\mu^y\,\|\,\apost_{\smash{\varphi,\alpha}}^y\big) \geq \frac{1 \!-\! \big(1 \!-\! \dhs(\mu^y\,,\,\apost_{\smash{\varphi,\alpha}}^y)\big)^{2C^-_\alpha}\!\!}{\alpha(1-\alpha)} \geq \frac{1 \!-\! \big(1 \!-\! \dhs(\mu^y\,,\,\aposth{\varphi}^y)\big)^{2C^-_\alpha}\!\!}{\alpha(1-\alpha)},
\]
and thus the lower bound in~\eqref{eq:alpha_opt_var_bounds}.

Since the marginal likelihood approximation preserves the exact marginal posterior on the feature space, its error can be written as
\[
\mathcal D_\alpha \big(\mu^y\,\|\,\apostkl{\varphi}^y\big)
= \int_{\varphi(\mathcal X)} \mathcal D_\alpha\big(\mu^y(\cdot\mid\theta_\tau)\,\|\,\mu_0(\cdot\mid\theta_\tau) \big) \,\mu_\tau^y(\d\theta_\tau).
\]
On each fiber, the squared Hellinger divergence is
\[
\dhs\big(\mu^y(\cdot\mid\theta_\tau)\,,\,\mu_0(\cdot\mid\theta_\tau) \big) = 1 - \big(\alikeh^y(\theta_\tau)\big/\alikekl^y(\theta_\tau)\big)^{1/2}.
\]
Then, applying Proposition~\ref{prop:Bhattacharyya} gives
\[
\mathcal D_\alpha\big( \mu^y(\cdot\mid\theta_\tau) \,\|\, \mu_0(\cdot\mid\theta_\tau)\big)
\leq \frac{1-\big(\alikeh^y(\theta_\tau) \big/ \alikekl^y(\theta_\tau)\big)^{C^+_\alpha}\!}{\alpha(1-\alpha)}
\leq \frac{\alikekl^y(\theta_\tau)-\alikeh^y(\theta_\tau)}{\alpha(1-\alpha)\,\alikekl^y(\theta_\tau)},
\]
where the last inequality uses $t^{C^+_\alpha} \geq t$ for $t\in[0,1]$. Integrating the above inequality with respect to the marginal posterior $\mu_\tau^y$ then gives
\[
\mathcal D_\alpha \big(\mu^y\,\|\,\apostkl{\varphi}^y\big) \leq \frac{1}{\alpha(1-\alpha)}\frac1{\rho_Y(y)} \int_{\varphi(\mathcal X)} \big(\alikekl^y - \alikeh^y \big) \d\mu_{0,\tau} = \frac{ e_\mathrm{var}(\varphi; y)}{\alpha(1-\alpha)},
\]
which proves~\eqref{eq:marginal_error}.
\end{proof}

Lemma~\ref{lem:conditional_variance} bounds the $\alpha$-divergence errors by increasing functions of the expected conditional variance $e_\mathrm{var}(\varphi; y)$. We can therefore interpret feature selection for inverse problems as a sensitivity analysis task for the function
\(
f(x)=\sqrt{\smash{\rho_{Y|X}(y\mid x)/\rho_Y(y)}\vphantom{X}},
\)
with respect to the prior, for which the approximation error~\eqref{eq:residual_intro} is exactly the relative conditional variance. We then use the Poincar\'e inequality to bound $e_\mathrm{var}(\varphi; y)$ and hence to guide the feature selection.

\begin{assumption}[Subspace Poincar\'e inequality]\label{ass:subspace_exponential_dominance}
Suppose the prior $\mu_0$ is supported on a convex set $\mathcal X$ and has the Lebesgue density $\mu_0(\d x) \propto \e^{-V(x)}\,\d x$.
Let $\mathcal V_m\subset\mathbb R^{d\times m}$ be a class of feature matrices. For each $\matV_m\in\mathcal V_m$, let $\matU_\perp$ be a basis of $\ker(\matV_m^\top)$.
We assume that
\begin{enumerate}
\item[(i)] $V$ is convex along every direction $v\in\bigcup_{\matV_m\in\mathcal V_m}\ker(\matV_m^\top)$, so that the conditional measures $\mu_0(\cdot\mid\theta_\tau)$ on the fibers of each feature map $\varphi(x)=\matV_m^\top x$ are log-concave and have sub-exponential tails;
\item[(ii)] there exist a symmetric positive definite matrix $\precmat_{\smash{0}}\in\mathbb R^{d\times d}$ and a constant $\Cp^{\mathrm{sub}}(\mu_0,\mathcal V_m)<\infty$ such that, for every $\matV_m\in\mathcal V_m$ and every $\theta_\tau$, the conditional measure $\mu_0(\cdot\mid\theta_\tau)$ satisfies the Poincar\'e inequality
\begin{equation}\label{eq:subspace_poincare}
\Var_{\mu_0(\cdot\mid\theta_\tau)}(f)\leq \Cp^{\mathrm{sub}}(\mu_0,\mathcal V_m)\int\big\|\matU_\perp^\top\nabla f\big\|_{(\matU_\perp^\top\precmat_{\smash{0}}\matU_\perp^{})^{-1}}^2\,\d\mu_0(\cdot\mid\theta_\tau)
\end{equation}
for all sufficiently smooth functions $f$.
\end{enumerate}
\end{assumption}

The constant $\Cp^{\mathrm{sub}}(\mu_0,\mathcal V_m)$ is a restricted version of the subspace Poincar\'e constant $\Cp^{\mathrm{sub}}(\mu,\Sigma)$ of Remark~\ref{rmk:subspace_Poincare}. The latter takes the supremum of the conditional Poincar\'e constants over the fibers of all rank-$m$ feature matrices and all dimensions $0\leq m<d$, whereas the former only takes it over the fibers of the feature matrices in $\mathcal V_m$ for a fixed $m$.
As a consequence, $\Cp^{\mathrm{sub}}(\mu_0,\mathcal V_m)\leq\Cp^{\mathrm{sub}}(\mu_0,\precmat_{\smash{0}}^{-1})$ for every class $\mathcal V_m$. 
Restricting the class can make the constant finite even when the unrestricted counterpart is infinite, as in Example~\ref{ex:banana}, where the prior satisfies neither the full-space logarithmic Sobolev nor the Poincar\'e inequality.

\begin{example}[Subspace Poincar\'e constants of random field priors]\label{ex:poincare_constants} \;\;
Here we show the subspace Poincar\'e constants for the random field priors in Section~\ref{sec:examples}.

\textbullet\;\;\emph{Gaussian prior $\mu_0 = \mathcal N(0,\precmat_{\smash{0}}^{-1})$.} Every conditional measure on the fiber $F_\varphi(\theta_\tau)$ is Gaussian with precision $\matU_\perp^\top\precmat_{\smash{0}}\matU_\perp$ in the coordinates associated with $\matU_\perp$. This gives a Poincar\'e constant $1$ for each fiber, and thus $\Cp^{\mathrm{sub}}(\mu_0,\mathcal V_m) = 1$.

\textbullet\;\;\emph{Karhunen--Lo\`eve expansion~\eqref{eq:kl_expansion_uniform}.} With uniformly distributed coefficients, we have $\mu_0 = \bigotimes_{i=1}^d \operatorname{uniform}[-L,L]$ with $L = \sqrt3$.
Let $\precmat_{\smash{0}}=\matI_d$, and let $\mathcal V_m$ be the class of coordinate selection matrices in Example~\ref{ex:coordinate_selection}.
Every conditional measure is a product of the remaining uniform measures, so that $\Cp^{\mathrm{sub}}(\mu_0,\mathcal V_m) = (2L)^2/\pi^2$ by the tensorization principle (cf. Proposition~\ref{prop:tensorization}).

\textbullet\;\;\emph{Besov prior~\eqref{eq:besov}}. The Lebesgue density of the Besov prior is proportional to $\prod_{i=1}^d \exp(-|x_i|^a / a)$.
Let $\precmat_{\smash{0}}=\matI_d$, and let $\mathcal V_m$ be the class of coordinate selection matrices.
Then, tensorization gives $\Cp^{\mathrm{sub}}(\mu_0,\mathcal V_m) = 1$ for $a=2$, as the coefficients are standard Gaussian, and $\Cp^{\mathrm{sub}}(\mu_0,\mathcal V_m) = 4$ for $a=1$, as the coefficients follow the Laplace distribution (cf.~Remark~\ref{rem:laplace_poincare}).
\end{example}

\begin{remark}
The conditional Poincar\'e inequality in Assumption~\ref{ass:subspace_exponential_dominance} is stable under bounded perturbations (cf. Proposition~\ref{prop:Phi_perturbation}). Thus, the results also apply to priors with density proportional to $\e^{-V-\Psi}$, provided that the reference measure with density proportional to $\e^{-V}$ satisfies the assumption
and $\Psi$ has uniformly bounded essential oscillation on the fibers.
\end{remark}

\begin{corollary}[Conditional variance certificate]\label{cor:variance_certificate}
Suppose the prior $\mu_0$ satisfies Assumption~\ref{ass:subspace_exponential_dominance}. Suppose further the negative log-likelihood $\psi(\cdot\,;y)$ is sufficiently smooth and the diagnostic matrix $\diagnostic(y)$ is finite. Then, for every feature map $\varphi(x)=\matV_m^\top x$ with $\matV_m\in\mathcal V_m$, the expected conditional variance satisfies 
\begin{equation}\label{eq:variance_certificate}
%\dhs\big(\mu^y\,\|\,\aposth{\varphi}^y\big)\leq
%\dhs\big(\mu^y\,\|\,\apostkl{\varphi}^y\big) \leq
e_\mathrm{var}(\varphi; y) \leq \min \Big\{1, \,\frac14\, \Cp^{\mathrm{sub}}(\mu_0,\mathcal V_m)\,\mathcal R_{\precmat_{\smash{0}}^{-1}}\big(\matV_m,\diagnostic(y)\big)\Big\},
\end{equation}
where $\mathcal R_{\precmat_{\smash{0}}^{-1}}(\matV_m,\diagnostic(y)) = \trace\big((\matU_\perp^\top\precmat_{\smash{0}}\matU_\perp^{})^{-1}\matU_\perp^\top\diagnostic(y) \matU_\perp^{}\big)$.
% where the residual $\mathcal R(\varphi,\diagnostic(y)) = \trace\big((\matU_\perp^\top\precmat_{\smash{0}}\matU_\perp^{})^{-1}\matU_\perp^\top\diagnostic(y) \matU_\perp^{}\big)$ is the same as that of Theorem~\ref{thm:nonlinear_KL_bound}.
\end{corollary}

\begin{proof}
Let $f=\sqrt{\smash{\rho_{Y|X}/\rho_Y}\vphantom{X}}$, so that $\nabla f = - \frac12 \sqrt{\rho_{Y|X}/\rho_Y}\,\nabla\psi$. Disintegrating the prior and applying the subspace Poincar\'e inequality to $f$ on each fiber, we obtain
\begin{align*}
e_\mathrm{var}(\varphi; y)
& = \frac{1}{\rho_Y(y)}\,\E_{X\sim\mu_0}\Big[ \Var_{X\sim\mu_0}\Big( \sqrt{\smash{\rho_{Y|X}(y\mid X)}\vphantom{X}} \,\Big|\, \varphi(X) \Big) \Big] \\
& \leq \frac14 \,\Cp^{\mathrm{sub}}(\mu_0,\mathcal V_m) \int_{\mathcal X} \frac{\rho_{Y|X}(y\mid x)}{\rho_Y(y)} \, \big\|\matU_\perp^\top \nabla\psi(x;y)\big\|_{(\matU_\perp^\top \precmat_{\smash{0}} \matU_\perp^{})^{-1}}^2\,\mu_0(\d x) \\
& =\frac14\, \Cp^{\mathrm{sub}}(\mu_0,\mathcal V_m)\,\mathcal R_{\precmat_{\smash{0}}^{-1}}\big(\matV_m,\diagnostic(y)\big).
\end{align*}
Together with $e_\mathrm{var}(\varphi; y)\leq 1$, this proves the result.
\end{proof}

Substituting the resulting variance certificate~\eqref{eq:variance_certificate} into the upper bounds of Lemma~\ref{lem:conditional_variance}, we obtain error certificates for the $\alpha$-divergences for every $\alpha\in(0,1)$. Before showing the combined error certificate, we discuss a further refinement for the case $\alpha \in (\frac12, 1)$.

\begin{remark}[Weighted Poincar\'e inequality]\label{rem:weighted_poincare}
The subspace Poincar\'e constant $\Cp^{\mathrm{sub}}(\mu_0,\mathcal V_m)$ in Corollary~\ref{cor:variance_certificate} measures the worst case over all fibers and all directions in $\ker(\matV_m^\top)$. It can be replaced by the weighted Poincar\'e inequality of Proposition~\ref{prop:W_linear} on each fiber. 
In the feature coordinates $(\theta_\tau, \theta_\perp)$ as in Definition~\ref{def:feature_coordinates}, let $\matW_{\theta_\tau}(\theta_\perp)$ denote the matrix field~\eqref{eq:W_linear} of the conditional prior of $\Theta_\perp$ given $\Theta_\tau=\theta_\tau$, which has convex support as $\mathcal X$ is convex. 
Applying the weighted Poincar\'e inequality~\eqref{eq:Poincare_W} to $f=\sqrt{\smash{\rho_{Y|X}/\rho_Y}\vphantom{X}}$ on each fiber gives
\[
e_\mathrm{var}(\varphi;y)\leq\frac14\,\E_{X\sim\mu^y}\Big[\nabla\psi(X;y)^\top\matU_\perp\,\matW_{\Theta_\tau}(\Theta_\perp)\,\matU_\perp^\top\nabla\psi(X;y)\Big].
\]
The bound does not involve the Poincar\'e constant. Furthermore, by Remark~\ref{rmk:Optimal_W_linear}, the metric is optimal on each fiber, so that the bound adapts to the local variability of the prior instead of using its worst case.
This comes at the cost that the weight depends on the feature map through the fibers, so that the right-hand side is no longer of the form $\mathcal R_{\precmat_{\smash{0}}^{-1}}(\matV_m,\cdot)$ for a fixed diagnostic matrix. As a result, its minimization is not an eigenvalue problem in general. 
The bound is therefore most practical for product-form priors and coordinate selection. 
Applying Proposition~\ref{prop:W_linear} to each prior marginal $\mu_{0,k}$ gives scalar weights $\matW_k(x_k)$ for each unselected coordinate $k\in\tau^c$, which depend only on the prior and can be computed offline. Tensorizing over the unselected coordinates, we obtain
\[
e_\mathrm{var}(\varphi;y)\leq\frac14\sum_{k\in\tau^c}\E_{X\sim\mu^y}\Big[\matW_k(X_k)\,\big(\partial_k\psi(X;y)\big)^2\Big].
\]
In this case, the bound is minimized by choosing the coordinate set $\tau$ corresponding to the $m$ largest terms $\E_{X\sim\mu^y}[\matW_k(X_k)\,(\partial_k\psi(X;y))^2]$, as in Example~\ref{ex:coordinate_selection}.
\end{remark}

\subsubsection{Refinement for $\alpha \in (\frac12, 1)$}
The conditional variance-based upper bounds of Lemma~\ref{lem:conditional_variance} degenerate as $\alpha \to 0$. As a result, they do not yield a meaningful reverse-KL error certificate in the current form. Additional assumptions on the likelihood may be needed.
The upper bounds also degenerate as $\alpha \to 1$, which is consistent with the fact that the Poincar\'e inequality alone cannot control the KL divergence.
In this case, the error certificate can be further sharpened for $\alpha \in (\frac12, 1)$ using the $\Phi$-Sobolev inequality.

\begin{proposition}[Subspace $\alpha$-Sobolev inequality]\label{prop:subspace_alpha_sobolev}
Suppose that the prior $\mu_0$ satisfies the subspace Poincar\'e inequality (Assumption~\ref{ass:subspace_exponential_dominance}), and let $\alpha\in(\frac12,1)$. Then, for every feature map $\varphi(x)=\matV_m^\top x$ with $\matV_m\in\mathcal V_m$, every $\theta_\tau$, and every positive, sufficiently smooth function $g$,
\begin{equation}\label{eq:alpha_sobolev}
\begin{aligned}
& \frac{\alpha^2}{1-\alpha} \Big(\E_{\mu_0}\big[g^{1/\alpha}\mid\theta_\tau\big]-\E_{\mu_0}\big[g\mid\theta_\tau\big]^{1/\alpha}\Big) \\
& \hspace{0.14\textwidth} \leq\frac{C_\alpha^{\mathrm{sub}}(\mu_0,\mathcal V_m)}{2}\,\E_{\mu_0}\Big[g^{1/\alpha}\,\big\|\matU_\perp^\top\nabla\log g\big\|_{(\matU_\perp^\top\precmat_{\smash{0}}\matU_\perp^{})^{-1}}^2\,\Big|\,\theta_\tau\Big],
\end{aligned}
\end{equation}
where $\E_{\mu_0}[\,\cdot\mid\theta_\tau]$ is the conditional expectation given $\varphi(X)=\theta_\tau$, and $C_\alpha^{\mathrm{sub}}(\mu_0,\mathcal V_m)$ denotes the smallest constant for which this inequality holds, which satisfies $C_\alpha^{\mathrm{sub}}(\mu_0,\mathcal V_m)\leq \Cp^{\mathrm{sub}}(\mu_0,\mathcal V_m)/(2(1-\alpha))$.
\end{proposition}

\begin{proof}
The inequality~\eqref{eq:alpha_sobolev} is the $\Phi$-Sobolev inequality (cf.~Theorem~\ref{thm:Phi_ineq}) on each fiber with the generator $\Phi_{1/\alpha}$ of the Amari $\frac1\alpha$-divergence.
To establish~\eqref{eq:alpha_sobolev} under Assumption~\ref{ass:subspace_exponential_dominance}, let $g=h^{2\alpha}$. Since $2\alpha>1$, Jensen's inequality gives
\begin{align*}
\E_{\mu_0}[g^{1/\alpha} \mid \theta_\tau]-\E_{\mu_0}[g \mid \theta_\tau]^{1/\alpha} & =  \E_{\mu_0}[h^2 \mid \theta_\tau] -  \E_{\mu_0}[h^{2\alpha}\mid\theta_\tau]^{1/\alpha} \\
& \leq \E_{\mu_0}[h^2 \mid \theta_\tau] - \E_{\mu_0}[h\mid\theta_\tau]^2 = \Var_{\mu_0} ( h \mid \theta_\tau).
\end{align*}
Applying $g^{1/\alpha}\|\matU_\perp^\top\nabla\log g\|^2=4\alpha^2\|\matU_\perp^\top\nabla h\|^2$ and the subspace Poincar\'e inequality~\eqref{eq:subspace_poincare}, we obtain
\[
\Var_{\mu_0} ( h \mid \theta_\tau) \leq \frac{\Cp^{\mathrm{sub}}(\mu_0,\mathcal V_m)}{4 \alpha^2}\,\E_{\mu_0}\big[g^{1/\alpha} \, \|\matU_\perp^\top\nabla\log g\|^2_{(\matU_\perp^\top\precmat_{\smash{0}}\matU_\perp^{})^{-1}}\,\big|\,\theta_\tau\big],
\]
which gives~\eqref{eq:alpha_sobolev} with the constant $\Cp^{\mathrm{sub}}(\mu_0,\mathcal V_m)/(2(1-\alpha))$. This gives an upper bound on the best constant $C_\alpha^{\mathrm{sub}}(\mu_0,\mathcal V_m)$ and shows that Assumption~\ref{ass:subspace_exponential_dominance} is sufficient for~\eqref{eq:alpha_sobolev} to hold.
\end{proof}

The following gives the $\alpha$-divergence certificates that combine the variance-based certificate for $\alpha \in(0,\frac12]$ and its refinement under the subspace $\alpha$-Sobolev inequality for $\alpha \in(\frac12,1)$.

\begin{theorem}[$\alpha$-divergence certificates]\label{thm:alpha_certificate}
Suppose the prior $\mu_0$ satisfies Assumption~\ref{ass:subspace_exponential_dominance}, and the negative log-likelihood $\psi(\cdot\,;y)$ is sufficiently smooth with a finite diagnostic matrix $\diagnostic(y)$. For a feature map $\varphi(x)=\matV_m^\top x$ with $\matV_m\in\mathcal V_m$ and $\alpha\in(0,1)$, define
\[
s_\alpha(t)=
\begin{cases}
\min\big\{1,\tfrac{1}{4}\,\Cp^{\mathrm{sub}}(\mu_0,\mathcal V_m)\,t \big\}, & \alpha\in(0,\tfrac12],\\[5pt]
\min\big\{1,\tfrac{1}{2}\,(1-\alpha)\,C_\alpha^{\mathrm{sub}}(\mu_0,\mathcal V_m)\,t \big\}, & \alpha\in(\tfrac12,1),
\end{cases}
\]
%Then the relative evidence gap satisfies $\Delta_{\varphi,\alpha}(y)\leq s_\alpha(\varphi)$, and
Then, the $\alpha$-optimal approximation satisfies
\[
\mathcal D_\alpha\big(\mu^y\,\|\,\apost_{\varphi,\alpha}^y\big) \leq \frac{1-\big(1-s_\alpha\big(\mathcal R_{\precmat_{\smash{0}}^{-1}}(\matV_m,\diagnostic(y))\big)\big)^{\max\{\alpha,1-\alpha\}}}{\alpha(1-\alpha)},
\]
and the marginal likelihood approximation satisfies
\[
\mathcal D_\alpha\big(\mu^y\,\|\,\apostkl{\varphi}^y\big) \leq \frac{s_\alpha\big(\mathcal R_{\precmat_{\smash{0}}^{-1}}(\matV_m,\diagnostic(y))\big)}{\alpha(1-\alpha)}.
\]

\end{theorem}

\begin{proof}
For $\alpha\in(0,\frac12]$, the bounds follow from Lemma~\ref{lem:conditional_variance} and Corollary~\ref{cor:variance_certificate}.
For $\alpha\in(\frac12,1)$, applying Proposition~\ref{prop:subspace_alpha_sobolev} to $g=\rho_{Y|X}(y\mid\cdot\,)^\alpha$ on each fiber yields
\[
\frac{\alpha^2}{1-\alpha}\big(\alikekl^y(\theta_\tau)-\alike_\alpha^y(\theta_\tau)\big)
\]
on the left-hand side of~\eqref{eq:alpha_sobolev}, and
\[
\frac12 \, \alpha^2\,C_\alpha^{\mathrm{sub}}(\mu_0,\mathcal V_m) \,\E_{X\sim\mu_0}\Big[\rho_{Y|X}(y\mid X)\,\big\|\matU_\perp^\top\nabla\psi(X;y)\big\|_{(\matU_\perp^\top\precmat_{\smash{0}}\matU_\perp^{})^{-1}}^2\,\Big|\,\varphi(X)=\theta_\tau\Big]
\]
on the right-hand side. Integrating with respect to $\mu_{0,\tau}$ and dividing both sides by $\alpha^{2}\rho_Y(y)/(1-\alpha)$ gives
\[
%1 - \frac{\rho_{\varphi,\alpha}(y)}{\rho_Y(y)}
1 - R_{\varphi,\alpha} = \frac{\rho_Y(y) - \rho_{\varphi,\alpha}(y)}{\rho_Y(y)}  \leq \frac12 (1-\alpha) \,C_\alpha^{\mathrm{sub}}(\mu_0,\mathcal V_m)\,\mathcal R_{\precmat_{\smash{0}}^{-1}}\big(\matV_m,\diagnostic(y)\big) .
\]
Together with $0 < R_{\varphi,\alpha} \leq 1$ for $\alpha \in (\frac12, 1)$, this gives
\[
1 - R_{\varphi,\alpha} \leq s_\alpha(\mathcal R_{\precmat_{\smash{0}}^{-1}}(\matV_m,\diagnostic(y))).
\]
The rest of the error bound for the $\alpha$-optimal approximation follows from~\eqref{eq:normalizing_constant_error} in Lemma~\ref{lem:alpha_pythagoras}.
The bound of the marginal likelihood approximation follows from~\eqref{eq:marginal_error3} in the proof of Corollary~\ref{cor:KL_quasi_optimal}.
\end{proof}

The result of Theorem~\ref{thm:alpha_certificate} improves upon that of~\citet{li2024principal} for $\alpha\in(0,\frac12)$, mainly due to the Hellinger control in Proposition~\ref{prop:Bhattacharyya}, recovers the bounds of~\citet{cui2022unified} for $\alpha = \frac12$, and coincides with that of~\citet{li2024principal} for $\alpha\in(\frac12, 1)$.
For the case $\alpha\in(\frac12,1)$, the bound on the $\alpha$-Sobolev constant, $C_\alpha^{\mathrm{sub}}(\mu_0,\mathcal V_m)\leq \Cp^{\mathrm{sub}}(\mu_0,\mathcal V_m)/(2(1-\alpha))$, in Proposition~\ref{prop:subspace_alpha_sobolev} gives
\[
s_\alpha\big(\mathcal R_{\precmat_{\smash{0}}^{-1}}(\matV_m,\diagnostic(y))\big) \leq \min\Big\{1,\frac14\Cp^{\mathrm{sub}}(\mu_0,\mathcal V_m)\,\mathcal R_{\precmat_{\smash{0}}^{-1}}(\matV_m,\diagnostic(y))\Big\},
\]
which recovers the upper bounds of Lemma~\ref{lem:conditional_variance} combined with Corollary~\ref{cor:variance_certificate}.
Theorem~\ref{thm:alpha_certificate} improves these bounds whenever $C_\alpha^{\mathrm{sub}}(\mu_0,\mathcal V_m) < \Cp^{\mathrm{sub}}(\mu_0,\mathcal V_m)/(2(1-\alpha))$.
For instance, under Gaussian dominance (Assumption~\ref{ass:gaussian_dominance}), applying the corresponding $\Phi$-Sobolev inequality (Theorem~\ref{thm:Phi_ineq}) with the preconditioned Langevin semigroup on each fiber (Remark~\ref{rem:preconditioned_Langevin}), together with the stability under bounded perturbation (Proposition~\ref{prop:Phi_perturbation}), gives $C_\alpha^{\mathrm{sub}}(\mu_0,\mathcal V_m)\leq\e^{\operatorname{osc}(\Psi)}$ for all $\alpha\in(\frac12,1)$. 
In this case, the bounds of Theorem~\ref{thm:alpha_certificate} remain finite as $\alpha\to1$ and converge to the forward-KL certificate.
In fact, under Gaussian dominance, the refinement of~\citet{bolley2010phi} can be applied to the $\Phi$-Sobolev inequality to further tighten the bounds of Theorem~\ref{thm:alpha_certificate}; see~\citet{li2024principal} for further details.
In summary, all these error certificates are nondecreasing functions of $\mathcal R_{\precmat_{\smash{0}}^{-1}}(\matV_m,\diagnostic(y))$. Thus, the feature selection problem remains the same as that discussed in the forward KL case.

\subsubsection{Score moments under heavy-tailed priors}\label{sec:moment_PI}

So far, using the Poincar\'e inequality seems to extend the applicability of our certified dimension reduction framework to priors beyond Gaussian tails. However, controlling the score moments, and hence the behavior of $\diagnostic(y)$,  may require additional restrictions on either the growth of the parameter-to-observable map or the prior variability.

As shown by~\eqref{eq:fourth_moment_bound} in Lemma~\ref{lem:score_moments_LSI}, the key for bounding the fourth moments of the score is to bound $\E_{X\sim\mu_0}[\e^{4M(X)}]$. 
Recall that $M$ is Lipschitz with respect to the norm $\|\cdot\|_{\precmat_{\smash{0}}}$ with constant $L_M$. Under the corresponding Poincar\'e inequality, applying the exponential integrability criterion (cf.~Proposition~\ref{prop:PI_exp_integrability}) to the rescaled function $M/L_M$ gives
\[
\E_{X\sim\mu_0}\big[\e^{t(M(X)-\mu_0(M))}\big]\leq\frac{2+tL_M\sqrt{\Cp(\mu_0)}}{2-tL_M\sqrt{\Cp(\mu_0)}}
\]
for $ tL_M\sqrt{\Cp(\mu_0)}<2$, so the fourth moment is finite if $ 2 L_M\sqrt{\Cp(\mu_0)} < 1$, and the diagnostic matrix $\diagnostic(y)$ is finite if $L_M\sqrt{\Cp(\mu_0)}<1$.

These thresholds are sharp for the integrability criterion under exponential tails.
Consider the latent field $\omega(x)=\sum_{j=1}^d x_j\phi_j$, where $\{\phi_j\}$ are nodal piecewise linear finite element basis functions and the coefficients $X_j$ are independent and identically distributed Laplace variables with zero mean and standard deviation $\sigma$, that is,
\[
\mu_0(\d x) = \prod_{j = 1}^d \frac{1}{\sqrt2\,\sigma}\exp\bigg(-\frac{\sqrt2\,|x_j|}{\sigma}\bigg)\,\d x_j.
\]
The prior satisfies the Poincar\'e inequality with $\Cp(\mu_0)=2$ for $\precmat_{\smash{0}}=\sigma^{-2}\matI_d$, and by Remark~\ref{rem:prior_discretization}, $M(x)=\|\omega(\cdot\,;x)\|_{L^\infty}$ has the Lipschitz constant $L_M=C_\phi=\sigma$, so that the criterion above guarantees finite fourth and second score moments for $\sigma<\sqrt2/4$ and $\sigma<\sqrt2/2$, respectively.
Conversely, since the nodal basis gives $M(x)\geq|x_j|$ for every $j$, and $\E_{X\sim\mu_0}[\e^{t|X_j|}]$ diverges for $t\sigma \geq\sqrt2$, the expectation $\E_{X\sim\mu_0}[\e^{4M(X)}]$ is infinite for $\sigma\geq\sqrt2/4$. Thus, the threshold of the integrability criterion for the fourth moments cannot be improved.

The restriction can be relaxed if the parameter-to-observable map has a slower growth condition.  For example, with the link function $\kappa=\kappa_\diamond+\e^{\omega}$ for some $\kappa_\diamond>0$, the parameter-to-observable map and its derivatives in Lemma~\ref{lem:darcy_growth} have uniform bounds, and thus condition~(M1) of Assumption~\ref{ass:observation_assumption} holds with a constant function $M$. In this case,  the fourth score moment is finite under the Laplace prior without any restriction on its variance.
Alternatively, we can strengthen the tail decay of the prior. For product priors with coordinate-wise densities proportional to $\exp(- |x_i|^a/a)$ with $a \in (1,2)$, which have tails between exponential and Gaussian, the results of~\citet{latala2000between} (Remark~\ref{rem:exp_integrability_tail}) imply that $\E_{X\sim\mu_0}[\e^{4M(X)}]$ is finite for every Lipschitz function $M$, regardless of its Lipschitz constant $L_M$.

\subsubsection{Other divergences}\label{sec:other_div}

Here we briefly discuss the implications of the forward KL error certificate (Theorem~\ref{thm:nonlinear_KL_bound}) and the conditional variance certificate (Corollary~\ref{cor:variance_certificate}) for several other commonly used divergences, including the Wasserstein-2 distance, the total variation distance, and the $\chi^2$-divergence.

\paragraph{Wasserstein distance.}
Suppose the prior $\mu_0$ satisfies Assumption~\ref{ass:gaussian_dominance}, and define the Wasserstein-2 distance between probability measures $\mu_1$ and $\mu_2$ on $\mathcal X$ by
\[
W_2(\mu_1,\mu_2) = \Big(\inf_{\gamma\in\mathcal C(\mu_1,\mu_2)} \int_{\mathcal X\times\mathcal X}\| x - x'\|_{\precmat_{\smash{0}}}^2\,\gamma(\d x,\d x') \Big)^{1/2},
\]
where $\precmat_{\smash{0}}$ is the symmetric positive definite matrix in Assumption~\ref{ass:gaussian_dominance} and $\mathcal C(\mu_1,\mu_2)$ denotes the set of couplings of $\mu_1$ and $\mu_2$.
Consider a feature map $\varphi(x) = \matV_m^\top x$, and parametrize each fiber $F_\varphi(\theta_\tau)$ by the feature coordinates~\eqref{eq:feature_coordinates}, as in the proof of Theorem~\ref{thm:nonlinear_KL_bound}.
Since two points on the same fiber differ by $\matU_\perp(\theta_\perp^{}-\theta_\perp')$, the cost restricted to the fiber is $\|x-x'\|_{\smash{\precmat_{\smash{0}}}}^2=\|\theta_\perp^{}-\theta_\perp'\|_{\smash{\precmat_\perp}}^2$ with $\precmat_\perp=\matU_\perp^\top\precmat_{\smash{0}}\matU_\perp^{}$, which is dual to the gradient norm $\|\cdot\|_{\smash{\precmat_\perp^{-1}}}$ used in the fiber-wise LSI~\eqref{eq:fiber_lsi}.
By the result of~\citet{otto2000generalization}, the fiber-wise LSI with constant $\e^{\operatorname{osc}_\varphi(\Psi)} \leq \e^{\operatorname{osc}(\Psi)}$ implies the quadratic transport inequality
\(
W_2^2 (\nu,\mu_0(\cdot\mid\theta_\tau))
\leq
2\,\e^{\operatorname{osc}(\Psi)}\,\dkl(\nu\,\|\,\mu_0(\cdot\mid\theta_\tau))
\)
for every probability measure $\nu\ll\mu_0(\cdot\mid\theta_\tau)$ on the fiber $F_\varphi(\theta_\tau)$.
Applying this fiber-wise transport inequality together with the KL error certificate, one can show that the marginal likelihood approximation also has the Wasserstein-2 certificate
\[
W_2\big(\mu^y,\apostkl{\varphi}^y\big) \leq \Big( 2\,\e^{\operatorname{osc}(\Psi)}\,\dkl\big(\mu^y\,\|\,\apostkl{\varphi}^y\big) \Big)^{1/2} \leq \e^{\operatorname{osc}(\Psi)}\sqrt{\mathcal R_{\precmat_{\smash{0}}^{-1}}(\matV_m,\diagnostic(y))}.
\]

\paragraph{Total variation distance.}
The total variation distance between $\mu_1 \ll \mu_0$ and $\mu_2 \ll \mu_0$ can be controlled by the squared Hellinger divergence via the Cauchy--Schwarz inequality, which gives Le Cam's inequality:
\begin{equation}\label{eq:lecam}
\mathcal D_\mathrm{TV}(\mu_1\,,\, \mu_2) \leq \sqrt{ \big(2 - \dhs(\mu_1\,,\, \mu_2)\big) \dhs(\mu_1\,,\, \mu_2)}.
\end{equation}
Recall that the Hellinger-optimal approximation satisfies $\dhs(\mu^y,\aposth{\varphi}^y)= 1 - \sqrt{1-e_\mathrm{var}(\varphi;y)}$. Applying the  Le Cam's inequality, we also have the total variation error certificate $\mathcal D_\mathrm{TV}(\mu^y\,,\, \aposth{\varphi}^y) \leq \sqrt{e_\mathrm{var}(\varphi;y)}$.
The marginal likelihood approximation preserves the exact marginal posterior on the feature space and has the fiber-wise Hellinger error
\[
\dhs(\mu^y(\cdot\mid\theta_\tau)\,,\,\mu_0(\cdot\mid\theta_\tau)) = 1 - (\alikeh^y(\theta_\tau)/\alikekl^y(\theta_\tau))^{1/2}.
\]
Thus, applying Le Cam's inequality on each fiber, followed by Jensen's inequality and $\mu^y_\tau(\d\theta_\tau) = \frac1{\rho_Y(y)} \alikekl^y(\theta_\tau)\,\mu_{0,\tau}(\d\theta_\tau)$, we obtain
\[
\begin{aligned}
\mathcal D_\mathrm{TV}\big(\mu^y,\apostkl{\varphi}^y\big)
& = \int_{\varphi(\mathcal X)} \mathcal D_\mathrm{TV}\big(\mu^y(\cdot \mid \theta_\tau),\mu_0(\cdot \mid \theta_\tau)\big)\, \mu_\tau^y(\d\theta_\tau) \\
& \leq \int_{\varphi(\mathcal X)} \big(1 - \alikeh^y(\theta_\tau)\big/\alikekl^y(\theta_\tau)\big)^{1/2} \,\mu_\tau^y(\d\theta_\tau) \\
& \leq \bigg( \frac1{\rho_Y(y)} \int_{\varphi(\mathcal X)} \big(\alikekl^y(\theta_\tau) - \alikeh^y(\theta_\tau)\big) \,\mu_{0,\tau}(\d\theta_\tau) \bigg)^{1/2} \\
& = \sqrt{e_\mathrm{var}(\varphi;y)}.
\end{aligned}
\]
Note that neither profile is optimal under the total variation distance---the optimal one should be a conditional quantile of the likelihood on each fiber, as the total variation distance penalizes the absolute deviation. Nevertheless, using Corollary~\ref{cor:variance_certificate}, the total variation errors of both approximate posteriors admit the same upper bound
\[
 \min\Big\{1,\frac12 \sqrt{ \Cp^{\mathrm{sub}}(\mu_0,\mathcal V_m)\,\mathcal R_{\precmat_{\smash{0}}^{-1}}(\matV_m,\diagnostic(y))}\Big\}.
\]

\paragraph{$\chi^2$-divergence.}
Finally, we turn to the $\chi^2$-divergence, which coincides with the $\alpha$-divergence for $\alpha = 2$ up to a multiplicative factor of $2$. Lemma~\ref{lem:alpha_pythagoras} shows that the $\chi^2$-optimal likelihood profile is
\[
\alike_2^y(\theta_\tau) = \E_{X\sim\mu_0}\big[ \rho_{Y|X}(y \mid X)^2\,\big|\, \varphi(X) = \theta_\tau \big]^{1/2} ,
\]
for which the induced posterior approximation satisfies
\[
\mathcal D_{\chi^2}\big(\mu^y\,\|\,\apost_{\varphi,2}^y\big) = 2\, \mathcal D_{2}\big(\mu^y\,\|\,\apost_{\varphi,2}^y\big)  = (R_{\varphi,2})^2 - 1.
%\bigg(\frac{\rho_{\varphi,2}(y)}{\rho_Y(y)}\bigg)^2-1.
\]
Since $\alike_2^y(\theta_\tau)^2 = \alikekl^y(\theta_\tau)^2 + \Var_{X\sim\mu_0}[ \rho_{Y|X}(y \mid X)\mid \varphi(X) = \theta_\tau ]$, integrating over the marginal prior $\mu_{0,\tau}$ and applying Jensen's inequality gives
\[
%\frac{\rho_{\varphi,2}(y)}{\rho_Y(y)}
R_{\varphi,2} \leq 1 + \sqrt{e_{\mathrm{var}, 2}(\varphi;y)},
\quad
e_{\mathrm{var}, 2}(\varphi;y) = \!\!\int_{\varphi(\mathcal X)}\!\!\!\!\! \Var_{\!X\sim\mu_0}\!\bigg[ \frac{\rho_{Y|X}(y \mid X)}{\rho_Y(y)} \,\bigg|\, \varphi(X) \bigg] \,\d\mu_{0,\tau},
\]
% \[
% \frac{\rho_{\varphi,2}(y)}{\rho_Y(y)} \leq 1 + \sqrt{e_{\mathrm{var}, 2}(\varphi;y)},
% \]
% with
% \[
% e_{\mathrm{var}, 2}(\varphi;y) = \int_{\varphi(\mathcal X)} \Var_{\mu_0}\bigg[ \frac{\rho_{Y|X}(y \mid X)}{\rho_Y(y)} \,\bigg|\, \varphi(X) = \theta_\tau \bigg] \,\mu_{0,\tau}(\d\theta_\tau),
% \]
so that
\[
\mathcal D_{\chi^2}\big(\mu^y\,\|\,\apost_{\varphi,2}^y\big) \leq \big( 1 + \sqrt{e_{\mathrm{var}, 2}(\varphi;y)}\big)^2 - 1.
\]
Unlike $e_\mathrm{var}(\varphi;y)$, the quantity $e_{\mathrm{var}, 2}(\varphi;y)$ involves the conditional variance of the likelihood itself rather than of its square root, so that Corollary~\ref{cor:variance_certificate} does not apply. Instead, we consider the tempered posterior
\[
\mu_2^y(\d x) = \frac{1}{\rho_{Y,2}(y)}\, \rho_{Y|X}(y \mid x)^2\, \mu_0(\d x),
\qquad
\rho_{Y,2}(y) = \int_{\mathcal X} \rho_{Y|X}(y \mid x)^2\, \mu_0(\d x),
\]
and the associated tempered diagnostic matrix $\diagnostic_2(y) = \E_{\smash{X\sim\mu_2^y}}[\nabla \psi(X; y)^{\otimes 2}]$.
Applying the subspace Poincar\'e inequality fiber-wise to $\rho_{Y|X}/\rho_Y$, we obtain
\[
e_{\mathrm{var}, 2}(\varphi;y) \leq \Cp^{\mathrm{sub}}(\mu_0,\mathcal V_m)\,r_2(y)\,\mathcal R_{\precmat_{\smash{0}}^{-1}}\big(\matV_m,\diagnostic_2(y)\big), \qquad r_2(y)=\frac{\rho_{Y,2}(y)}{\rho_Y(y)^2} \geq 1,
\]
which gives the $\chi^2$ certificate
\[
\mathcal D_{\chi^2}\big(\mu^y\,\|\,\apost_{\varphi,2}^y\big) \leq
\Big(1+\sqrt{\Cp^{\mathrm{sub}}(\mu_0,\mathcal V_m)\,r_2(y)\,\mathcal R_{\precmat_{\smash{0}}^{-1}}\big(\matV_m,\diagnostic_2(y)\big)}\,\Big)^2-1 .
\]
The above argument extends to other $\alpha$-optimal approximations for $\alpha>1$, where diagnostic matrices of tempered posteriors can be used to bound $R_{\varphi,\alpha}$, and hence to certify those approximate posteriors.

\subsection{Amortized data-free feature identification}\label{sec:data_free}

The diagnostic matrix $\diagnostic(y)$ is a posterior expectation, which requires posterior sampling before a feature map can be identified. Alternatively, the feature map can be chosen before any data are observed by controlling the approximation error averaged over the prior predictive distribution $\mu_Y$ of the data. 
The resulting feature map is \emph{amortized} as it is computed offline once and used for all data sets during the inference stage. 
Since the joint law of $(X,Y)$ can be expressed as $\mathbb P_{X,Y}(\d x, \d y) = \mu_0(\d x)\,\rho_{Y|X}(y\mid x)\,\d y$, averaging the diagnostic matrix over the data gives the \emph{data-free diagnostic matrix}:
\begin{equation}\label{eq:data_free_diagnostic}
\diagnostic_\mathrm{df} = \E_{Y\sim\mu_Y}\!\!\big[\diagnostic(Y)\big]
= \E_{X\sim\mu_0}\!\!\Big[\E_{Y\sim\rho_{Y|X}(\cdot\mid X)}\!\big[\nabla \psi(X; Y)^{\otimes2}\big]\!\Big]
=  \E_{X\sim\mu_0}[\likefisher(X)],
\end{equation}
where $\likefisher(x)$ is the likelihood Fisher information at $x$. % (see Section~\ref{sec:examples} for further details and examples). 
In this way, we can solve feature selection problems analogous to those in Example~\ref{ex:coordinate_selection} and Proposition~\ref{prop:optimal_feature_map}, using $\diagnostic_\mathrm{df}$ in place of the data-dependent counterpart $\diagnostic(y)$.

\begin{proposition}[Data-free KL certificates]\label{prop:data_free}
For every feature map $\varphi(x)=\matV_m^\top x$, the approximate posterior induced by the marginal likelihood satisfies 
\begin{equation}\label{eq:data_free_mutual_information}
\E_{Y\sim\mu_Y}\Big[\dkl\big(\mu^Y\,\|\,\apostkl{\varphi}^Y\big)\Big]
= \info \big(X;Y\mid\varphi(X)\big) = \info (X;Y) - \info \big(\varphi(X);Y\big),
\end{equation}
where $\info$ denotes the (conditional) mutual information under the joint distribution of $(X,Y)$. If the approximation has a KL error certificate (cf. Theorem~\ref{thm:nonlinear_KL_bound}), then 
\begin{equation}\label{eq:data_free_lsi}
\E_{Y\sim\mu_Y}\Big[\dkl\big(\mu^Y\,\|\,\apostkl{\varphi}^Y\big)\Big]
\leq\frac12\,\e^{\operatorname{osc}(\Psi)}\,\mathcal R_{\precmat_{\smash{0}}^{-1}}(\matV_m,\diagnostic_\mathrm{df}),
\end{equation}
where the residual $\mathcal R_{\precmat_{\smash{0}}^{-1}}(\matV_m,\cdot)$ is the same as in Theorem~\ref{thm:nonlinear_KL_bound}.
\end{proposition}

\begin{proof}
Recall that the mutual information of $X$ and $Y$ is the forward KL divergence of their joint distribution from the product of their marginals, which can be written as the expected KL divergence of the posterior from the prior,
\[
\info(X;Y)
=\dkl\big(\mathbb P_{X,Y}\,\|\,\mu_0 \otimes \mu_Y \big)
=\E_{Y\sim\mu_Y}\big[\dkl(\mu^Y\,\|\,\mu_0)\big].
\]
For the features $\Theta_\tau=\varphi(X)$, the joint law of $(\Theta_\tau, Y)$ is $\mu_\tau^Y(\d \theta_\tau) \,\mu_Y(\d y)$, where $\mu_\tau^Y(\d \theta_\tau)$ is the marginal posterior on the feature space. 
The conditional mutual information of $X$ and $Y$ given $\Theta_\tau$ is the expected KL divergence of the conditional law $X\mid\Theta_\tau,Y$ from $X \mid \Theta_\tau$, which can be expressed as
\[
\info(X;Y\mid\Theta_\tau)
=\E_{Y \sim \mu_Y}\Big[ \E_{\Theta_\tau \sim \mu_\tau^Y}\big[\dkl\big(\mu^Y (\cdot \mid \Theta_\tau)\,\|\,\mu_0 (\cdot \mid \Theta_\tau)\big)\big]\Big].
\]
This is exactly the expectation of the KL error of the marginal posterior approximation~\eqref{eq:kl_error_factor} over $Y\sim\mu_Y$, which gives the first equality in~\eqref{eq:data_free_mutual_information}. Since $\Theta_\tau$ is a function of $X$, we have $\info(X;Y)=\info\big((X,\Theta_\tau);Y\big)$, and the chain rule of mutual information, $\info\big((X,\Theta_\tau);Y\big)=\info(\Theta_\tau;Y)+\info(X;Y\mid\Theta_\tau)$, gives the second equality.
The bound follows by taking expectations over $\mu_Y$ in Theorem~\ref{thm:nonlinear_KL_bound}.
\end{proof}

The identity~\eqref{eq:data_free_mutual_information} shows that minimizing the expected KL error is equivalent to maximizing the mutual information between the features and the data, and that the data-free certificate~\eqref{eq:data_free_lsi} bounds the information lost by discarding the complement.
By taking the expectation over $\mu_Y$ on the conditional variance certificate (Corollary~\ref{cor:variance_certificate}), we can also obtain its data-free version
\begin{equation}\label{eq:data_free_pi}
\E_{Y\sim\mu_Y}\big[e_\mathrm{var}(\varphi;Y)\big]
\leq\min\Big\{1,\;\frac14\,\Cp^{\mathrm{sub}}(\mu_0,\mathcal V_m)\,\mathcal R_{\precmat_{\smash{0}}^{-1}}(\matV_m,\diagnostic_\mathrm{df})\Big\},
\end{equation}
so that the expected $\alpha$-divergence errors can be bounded through Lemma~\ref{lem:conditional_variance}. For instance, the expected squared Hellinger errors of the Hellinger-optimal and the KL-optimal approximations satisfy
\[
\E_{Y\sim\mu_Y}\Big[\dhs\big(\mu^Y,\aposth{\varphi}^Y\big)\Big]
\leq\E_{Y\sim\mu_Y}\Big[\dhs\big(\mu^Y,\apostkl{\varphi}^Y\big)\Big]
\leq\E_{Y\sim\mu_Y}\big[e_\mathrm{var}(\varphi;Y)\big].
\]

More interestingly, because the likelihood depends on the parameter only through the predicted observable $\eta=\pto(x)$, the expected KL certificate~\eqref{eq:data_free_lsi} and the expected conditional variance certificate~\eqref{eq:data_free_pi} can be directly connected to the forward dimension reduction of the parameter-to-observable map. 

\begin{lemma}\label{lem:data_free_forward}
With predicted observables $\eta=\pto(x)$, write the likelihood as $\rho_{Y|X}(y\mid x)=\exp(-\psi(\eta;y))=\rho_{Y|\pto}(y\mid \eta)$ and let $\vecg_\psi$, $\matD_\psi$ and $\matLambda_\psi$ be as in Definition~\ref{def:like_derivatives}. 
Let $\matM_{\mathrm{obs}}$ be a symmetric positive definite matrix. Then the following hold for all pairs of points $\eta$ and $\eta'$ in the convex hull of the range of $\pto$, for instance, a pair of predicted observables $\eta=\pto(x)$ and $\eta'=\pto(x')$.
\begin{enumerate}
\item[(i)] If $\matLambda_\psi\preceq\matM_{\mathrm{obs}}$ holds on the convex hull of the range of $\pto$, then
\[
\dhs\big(\rho_{Y|\pto}(\cdot\mid\eta)\,,\,\rho_{Y|\pto}(\cdot\mid\eta')\big)\leq\frac18\,\|\eta-\eta'\|_{\matM_{\mathrm{obs}}}^2.
\]
\item[(ii)] If $\E_{Y\mid\eta}[\vecg_\psi(\eta;Y)]=0$ and $\matD_\psi(\cdot\,;y)\preceq\matM_{\mathrm{obs}}$ on the convex hull of the range of $\pto$, then
\[
\dkl\big(\rho_{Y|\pto}(\cdot\mid\eta)\,\|\,\rho_{Y|\pto}(\cdot\mid\eta')\big)\leq\frac12\,\|\eta-\eta'\|_{\matM_{\mathrm{obs}}}^2.
\]
\end{enumerate}
\end{lemma}

\begin{proof}
Consider the segment $\eta_t=\eta+t(\eta'-\eta)$, $t\in[0,1]$.
For (i), the square root of the corresponding likelihood, denoted by $s_t(y)=\exp(-\frac12\psi(\eta_t;y))$, along the segment satisfies
\(
\partial_t s_t(y)=-\frac12\,s_t(y)\,(\eta'-\eta)^\top\nabla_\eta\psi(\eta_t;y).
\)
Thus, applying the fundamental theorem of calculus and Jensen's inequality gives
% \[
% 1-B(x,x') = \frac12\int_{\mathcal Y}\big(s_1(y)-s_0(y)\big)^2\,\d y  =\frac12\int_{\mathcal Y}\bigg(\int_0^1 \partial_t s_t\, \d t \bigg)^2\,\d y  \leq \frac12\int_0^1\!\!\int_{\mathcal Y}(\partial_t s_t)^2\,\d y\,\d t
% \]
\[
\begin{aligned}
\dhs\big(\rho_{Y|\pto}(\cdot\mid\eta)\,,\,\rho_{Y|\pto}(\cdot\mid\eta')\big) & = \frac12\int_{\mathcal Y}\big(s_1(y)-s_0(y)\big)^2\,\d y \\
& =\frac12\int_{\mathcal Y}\bigg(\int_0^1 \partial_t s_t\, \d t \bigg)^2\,\d y \\
& \leq \frac12\int_0^1\!\!\int_{\mathcal Y}(\partial_t s_t)^2\,\d y\,\d t \\
& = \frac18\int_0^1(\eta'-\eta)^\top\matLambda_\psi(\eta_t)\,(\eta'-\eta)\,\d t \\
%& \leq \frac18\,\|\pto(x')-\pto(x)\|^2_{\matM_{\mathrm{obs}}}.
& \leq \frac18\,\|\eta'-\eta \|^2_{\matM_{\mathrm{obs}}}.
\end{aligned}
\]
For (ii), applying Taylor's theorem to $\psi(\cdot;y)$ along $\eta_t$ gives
\[
\begin{aligned}
\psi(\eta';y)-\psi(\eta;y)
& = (\eta'-\eta)^\top \vecg_\psi(\eta;y)+\int_0^1(1-t)\,(\eta'-\eta)^\top\matD_\psi(\eta_t;y)\,(\eta'-\eta)\,\d t \\
&\leq (\eta'-\eta)^\top\vecg_\psi(\eta;y)+\frac12\,\|\eta'-\eta\|_{\matM_{\mathrm{obs}}}^2.
\end{aligned}
\]
Taking the expectation under $Y\mid\eta$, the left-hand side becomes the KL divergence $\dkl(\rho_{Y|\pto}(\cdot\mid\eta)\,\|\,\rho_{Y|\pto}(\cdot\mid\eta'))$ and the first term on the right-hand side vanishes by assumption.
\end{proof}

\begin{corollary}\label{cor:data_free_forward}
Suppose that the assumptions of Lemma~\ref{lem:data_free_forward}(i) hold. Then, for every feature map $\varphi$, we have
\begin{equation}\label{eq:data_free_forward}
\E_{Y\sim\mu_Y}\big[e_\mathrm{var}(\varphi;Y)\big]\leq\frac14\,e_{\matM_{\mathrm{obs}}}(\varphi,\pto),
\end{equation}
where
\(
e_{\matM_{\mathrm{obs}}}(\varphi,\pto)=\trace( \E_{X\sim\mu_0}[\matM_{\mathrm{obs}}\Cov_{X\sim\mu_0}(\pto(X)\mid\varphi(X))])
\) 
% \[
% e_{\matM_{\mathrm{obs}}}(\varphi,\pto)=\trace\Big( \E_{X\sim\mu_0}\Big[\matM_{\mathrm{obs}}\Cov_{X\sim\mu_0}\big(\pto(X)\mid\varphi(X)\big)\Big]\Big)
% \]
is the approximation error of $\matM_{\mathrm{obs}}^{1/2}\pto$ in Section~\ref{sec:forward}, which reduces to $e_{\matM_{\mathrm{obs}}}(\matV_m,\pto)$ in Corollary~\ref{cor:AS_vector_valued} for linear features $\varphi(x)=\matV_m^\top x$.
\end{corollary}

\begin{proof}
Let $\Theta_\tau=\varphi(X)$. Since the evidence $\rho_Y(y)$ cancels against the density of $\mu_Y$, we have
\begin{align*}
& \hspace{-2.5em}\E_{Y\sim\mu_Y}\big[e_\mathrm{var}(\varphi;Y)\big] \\
& = \int_{\mathcal Y} \E_{X\sim\mu_0}\Big[\Var_{X\sim\mu_0}\Big(\sqrt{\smash{\rho_{Y|X}(y\mid X)}\vphantom{X}}\,\Big|\,\Theta_\tau\Big)\Big]\d y \\
& = \E_{\Theta_\tau \sim \mu_{0,\tau}} \bigg[ \E_{X,X'\sim\mu_0(\cdot\mid\Theta_\tau)}\Big[1-\int_{\mathcal Y}\sqrt{\rho_{Y|X}(y\mid X)\,\rho_{Y|X}(y\mid X')}\,\d y\Big]\bigg]\\
&= \E_{\Theta_\tau \sim \mu_{0,\tau}} \Big[ \E_{X,X'\sim\mu_0(\cdot\mid\Theta_\tau)}\big[\dhs\big(\rho_{Y|\pto}(\cdot\mid\pto(X))\,,\,\rho_{Y|\pto}(\cdot\mid\pto(X'))\big)\big]\Big] \\
& \leq \frac18\, \E_{\Theta_\tau \sim \mu_{0,\tau}} \Big[ \E_{X,X'\sim\mu_0(\cdot\mid\Theta_\tau)}\big[\|\pto(X')-\pto(X) \|^2_{\matM_{\mathrm{obs}}}\big]\Big],
\end{align*}
where $X$ and $X'$ are independent given $\Theta_\tau$, and the inequality follows from Lemma~\ref{lem:data_free_forward}(i).
Since $\E\|Z-Z'\|^2=2\trace\Cov(Z)$ for independent and identically distributed $Z$ and $Z'$, applying this with $Z=\matM_{\mathrm{obs}}^{1/2}\pto(X)$ gives the result.
\end{proof}

\begin{corollary}\label{cor:data_free_forward_kl}
Suppose that the assumptions of Lemma~\ref{lem:data_free_forward}(ii) hold. Then, for every feature map $\varphi$, we have
\begin{equation}\label{eq:data_free_forward_kl}
\E_{Y\sim\mu_Y}\Big[\dkl\big(\mu^Y\,\|\,\apostkl{\varphi}^Y\big)\Big]\leq\frac12\,e_{\matM_{\mathrm{obs}}}(\varphi,\pto).
\end{equation}
\end{corollary}

\begin{proof}
Let $\Theta_\tau=\varphi(X)$. Define $\rho_{Y|\Theta_\tau}(y\mid\theta_\tau)=\alikekl^y(\theta_\tau)$ so that the marginal likelihood profile can be treated as a density of data. Since $\mu^y$ and $\apostkl{\varphi}^y$ have the same normalizing constant $\rho_Y(y)$, we have
\[
\E_{Y\sim\mu_Y}\Big[\dkl\big(\mu^Y\,\|\,\apostkl{\varphi}^Y\big)\Big]
=\E_{X\sim\mu_0}\bigg[ \E_{Y\sim\rho_{Y|X}(\cdot\mid X)}\bigg[\log\frac{\rho_{Y|X}(Y\mid X)}{\rho_{Y|\Theta_\tau}(Y\mid\varphi(X))}\bigg]\bigg].
\]
For each $\theta_\tau$, we choose the reference point as $\overline\eta(\theta_\tau)=\E_{X\sim \mu_0}[\pto(X)\mid\varphi(X)=\theta_\tau]$, which lies in the convex hull of the range of $\pto$. Splitting the log-density ratio as
\[
\log\frac{\rho_{Y|X}(Y\mid X)}{\rho_{Y|\Theta_\tau}(Y\mid\varphi(X))}=
\log\frac{\rho_{Y|\pto}(Y\mid \pto(X))}{\rho_{Y|\pto}(Y\mid\overline\eta(\varphi(X)))} - 
\log\frac{\rho_{Y|\Theta_\tau}(Y\mid\varphi(X))}{\rho_{Y|\pto}(Y\mid\overline\eta(\varphi(X)))}
\]
and taking the expectation under the joint law of $(X,Y)$, the right-hand side of above identity becomes
\[
\begin{aligned}
& \E_{X\sim\mu_0}\Big[\dkl\big(\rho_{Y|\pto}(\cdot\mid \pto(X))\,\|\,\rho_{Y|\pto}(\cdot\mid\overline\eta(\varphi(X)))\big)\Big] \\
& \qquad - \E_{\Theta_\tau\sim\mu_{0,\tau}}\Big[\dkl\big(\rho_{Y|\Theta_\tau}(\cdot\mid\Theta_\tau)\,\|\,\rho_{Y|\pto}(\cdot\mid\overline\eta(\Theta_\tau))\big)\Big] .
\end{aligned}
\]
Dropping the nonnegative second term and applying Lemma~\ref{lem:data_free_forward}(ii) with $\eta=\pto(X)$ and $\eta'=\overline\eta(\varphi(X)) = \E_{X\sim \mu_0}[\pto(X)\mid\varphi(X)]$ to the first term, we obtain 
\[
\begin{aligned}
\E_{Y\sim\mu_Y}\Big[\dkl\big(\mu^Y\,\|\,\apostkl{\varphi}^Y\big)\Big] 
& \leq \frac12\,\E_{X\sim \mu_0}\Big[\big\|\pto(X)-\E_{X\sim \mu_0}[\pto(X)\mid\varphi(X)]\big\|_{\matM_{\mathrm{obs}}}^2\Big] \\
& = \frac12\,e_{\matM_{\mathrm{obs}}}(\varphi,\pto),
\end{aligned}
\]
which concludes the results. 
\end{proof}

\begin{remark}
The Fisher information bound $\matLambda_\psi\preceq\matM_{\mathrm{obs}}$ in Lemma~\ref{lem:data_free_forward}(i) is essentially equivalent to condition~(F1) of Assumption~\ref{ass:observation_assumption}. The Hessian bound $\matD_\psi\preceq\matM_{\mathrm{obs}}$ in Lemma~\ref{lem:data_free_forward}(ii) is stronger. As shown by the identity $\matLambda_\psi(\eta)=\E_{Y\mid\eta}[\matD_\psi(\eta;Y)]$, it implies the Fisher information bound. Both bounds hold for many observation models. We further elaborate this for two classes:

\textbullet\;\;\emph{Additive noise.} If $Y=\pto(X)+\xi_\mathrm{obs}$, where the noise $\xi_\mathrm{obs}$ has a density $\rho_\mathrm{obs}$, then $\psi(\eta;y)=-\log \rho_\mathrm{obs}(y-\eta)$. In this case, the Fisher information $\matLambda_\psi$ is constant. It is finite, for instance, for the Gaussian model in Example~\ref{ex:gaussian_model}, for the Student's $t$ model in Example~\ref{ex:t_model}, and for Laplace noise. 
The Hessian $\matD_\psi(\eta;y)=-\nabla^2\log\rho_\mathrm{obs}(y-\eta)$ is bounded from above uniformly in $y$ for the Student's $t$ model, but not for the Laplace case, whose log-density is not differentiable at the origin. 
For the Gaussian noise $\xi_\mathrm{obs}\sim\mathcal N(0,\obscov)$, we have $\matLambda_\psi=\matD_\psi=\obscov^{-1}$, so that both parts of Lemma~\ref{lem:data_free_forward} hold with $\matM_{\mathrm{obs}}=\obscov^{-1}$, and equality is attained in the bound~(ii). Applying the subspace Poincar\'e inequality to the right-hand side of~\eqref{eq:data_free_forward} then recovers the certificate~\eqref{eq:data_free_pi}.

\textbullet\;\;\emph{Exponential families.} Suppose that $\psi(\eta;y)=a(\eta)-\eta^\top T(y)-\log h(y)$ with the sufficient statistic $T$, the log-partition function $a$, and $\eta = \pto(x)$ as the natural parameter. 
Then $\matD_\psi(\eta;y)=\nabla^2a(\eta)$ does not depend on $y$ and is the same as the Fisher information $\matLambda_\psi(\eta)=\Cov_{Y\mid\eta}(T(Y))$. 
Thus, the two parts of Lemma~\ref{lem:data_free_forward} require the same condition: $\nabla^2a\preceq\matM_{\mathrm{obs}}$ on the convex hull of the range of $\pto$. 
This holds under either of the following conditions. First, if the sufficient statistic is bounded, then its covariance is bounded for every natural parameter, as for the binomial model in Example~\ref{ex:bino_model}. Second, if the range of $\pto$ is contained in a compact subset of the natural parameter space, then $\nabla^2a$ is bounded on it by continuity. For the Poisson model in Example~\ref{ex:poisson_model}, we have $\matLambda_\psi(\eta)=\e^\eta$, for which an upper bound on $\pto$ is needed.

We also note that the zero-mean condition on $\vecg_\psi$ in Lemma~\ref{lem:data_free_forward}(ii) is a mild one, as $\E_{Y\mid\eta}[\vecg_\psi(\eta;Y)]=-\nabla_\eta\int_{\mathcal Y}\rho_{Y|\pto}(y\mid\eta)\,\d y=0$ whenever the Leibniz integral rule applies. It may fail when the support of the likelihood depends on $\eta$.
\end{remark}

The data-free diagnostic matrix $\diagnostic_\mathrm{df}$ can be directly estimated from prior samples,
\begin{equation}\label{eq:data_free_mc}
\widehat\diagnostic_{\mathrm{df}, N}=\frac1N\sum_{i=1}^N\likefisher(X^{(i)}) ,
\qquad X^{(1)},\ldots,X^{(N)}\overset{\mathrm{iid}}{\sim}\mu_0.
\end{equation}
The estimator is unbiased, and its mean-square error in the prior-weighted Frobenius norm satisfies
\[
\E\Big[\big\|\precmat_0^{-1/2}\big(\widehat\diagnostic_{\mathrm{df},N}-\diagnostic_\mathrm{df}\big)\precmat_0^{-1/2}\big\|_\mathrm F^2\Big]
\leq\frac1N\,\E_{X\sim\mu_0}\Big[\big\|\precmat_0^{-1/2}\,\likefisher(X)\precmat_0^{-1/2}\big\|_\mathrm F^2\Big],
\]
which also bounds the error in the prior-induced operator norm (Definition~\ref{def:prior_metrics}), so that the estimator converges at the Monte Carlo rate whenever the likelihood Fisher information has a finite second moment under the prior.
Similar to the results of Lemma~\ref{lem:score_moments_LSI} and Section~\ref{sec:moment_PI}, conditions~(M1) and~(F1) are sufficient to ensure this for prior distributions with tails lighter than exponential. For priors with exponential tails, either reducing the prior variability or controlling the growth rate of the parameter-to-observable map is needed (cf.\ Section~\ref{sec:moment_PI}).
Furthermore, the feature matrix $\widehat\matV_{m}$, computed from the sample-based diagnostic matrix $\widehat\diagnostic_{\mathrm{df},N}$, has an error certificate $\mathcal R_{\precmat_{\smash{0}}^{-1}}(\widehat\matV_{m},\diagnostic_{\mathrm{df}})$ that is quasi-optimal compared to the exact counterpart, as shown in Lemma~\ref{lem:QuasiOptimality_hatH}.

\begin{remark}
The data-free certificates should be used with caution, as they control the approximation error only on average over the data. Using the certificate~\eqref{eq:data_free_pi} as an example, Markov's inequality bounds the probability that the squared Hellinger error exceeds a threshold $t>0$ as
\[
\Pr\Big(\dhs\big(\mu^Y,\aposth{\varphi}^Y\big)>t\Big)
\leq \Pr \big(e_\mathrm{var}(\varphi;Y)>t\big)
\leq \frac{\Cp^{\mathrm{sub}}(\mu_0,\mathcal V_m)}{4t}\,\mathcal R_{\precmat_{\smash{0}}^{-1}}\big(\matV_m,\diagnostic_\mathrm{df}\big).
\]
Thus, the data-free feature map is accurate for most, but not all, data sets. 
\end{remark}

\subsection{Posterior sampling with feature-based approximations}\label{sec:sampling}

The preceding analysis identifies directions along which the likelihood varies most strongly relative to the prior, and bounds the posterior approximation errors caused by approximating the likelihood along selected features.  
As outlined at the beginning of this section, the factorized approximation~\eqref{eq:posterior_decoding} allows the sampling effort to concentrate on the low-dimensional feature posterior.

This structure has been exploited in several ways to accelerate posterior inference.
For example, \citet{cui2014likelihood} develop subspace MCMC methods that sample the feature posterior and use Rao--Blackwellization in the complementary space to reduce the variance of posterior estimators; \citet{cui2016dimension} combine proposals in the feature space with prior-preserving preconditioned Crank--Nicolson (pCN) proposals~\citep{beskos2008mcmc,cotter2013mcmc} in the complement to obtain dimension-independent MCMC, and such proposals have been embedded in multilevel SMC~\citep{beskos2018multilevel} and multilevel MCMC~\citep{cui2024multilevel} for further variance reduction; \citet{constantine2016accelerating} design subspace MCMC algorithms using the active subspace of the log-likelihood, that is, the leading eigenvectors of the diagnostic matrix~\eqref{eq:diag_prior_score}; and \citet{lan2019adaptive} use such subspaces to reduce the computational cost of manifold Langevin and Hamiltonian samplers.
This decomposition principle also underpins other high-dimensional sampling methods. For example, \citet{beskos2017geometric} combine geometric proposals in a truncated Karhunen--Lo\`eve subspace with pCN-like proposals in its complement; \citet{hu2017adaptive,zhou2017hybrid} adapt proposals within leading Karhunen--Lo\`eve modes while using standard pCN proposals in the complement; \citet{coullon2021ensemble} combine affine-invariant ensemble updates in the leading modes with complementary pCN updates; and the Hessian-preconditioned stochastic Newton MCMC \cite{petra2014computational} also exploits a similar subspace structure through low-rank Hessian approximations evaluated at the MAP estimate.

The low-dimensional feature space also makes it feasible to build surrogate models of the parameter-to-observable map that reduce the cost of evaluating the feature posterior. This strategy is widely adopted in the literature. For example, \citet{cui2016scalable} use projection-based reduced-order models~\cite{benner2015survey} to achieve joint state and parameter reduction; \citet{cao2025derivative} use derivative-informed neural surrogates to accelerate delayed-acceptance geometric MCMC; and \citet{cao2026lazydino} combine such surrogates with low-dimensional lazy transport maps for amortized posterior inference.

Beyond MCMC and SMC methods, the low-dimensional structure has also been exploited in measure transport and importance sampling: \citet{detommaso2018stein} use the diagnostic matrix~\eqref{eq:diag_post_fisher} to define scalable kernels in the Stein variational Newton method; \citet{chen2019projected} accelerate Stein variational sampling methods by projecting them onto the feature space; \citet{wang2022projected} apply Wasserstein gradient descent in the feature space; \citet{brennan2020greedy} build low-dimensional transport maps greedily, using the diagnostic matrix~\eqref{eq:diagnostic_score} of the current pushforward measure to select the subspace at each step; \citet{cui2023scalable} construct tensor-train-based deep inverse Rosenblatt transports in the feature space; and \citet{ehre2023certified} fit cross-entropy importance distributions in the feature space to accelerate rare event estimation. 
Such low-rank structure is also exploited by ensemble Kalman methods for inverse problems~\citep{iglesias2013ensemble}, where the subspace spanned by the ensemble can be selected using data and model information~\citep{harris2025accuracy} or built from the spectrum of the Jacobian of the forward model~\citep{leprovost2022low}.
Related approaches also appear in Bayesian deep learning, for instance, \citet{izmailov2020subspace} perform elliptical slice sampling and variational inference in low-dimensional feature spaces constructed from stochastic gradient descent trajectories.

Here we discuss selected aspects of subspace-accelerated sampling algorithms based on this factorization.
We first discuss the computation of the posterior approximation itself.
We then introduce several MCMC transition kernels that have the exact posterior as the invariant measure. Combined with either adaptive MCMC or SMC, these kernels enable sampling from the exact posterior while adaptively building the diagnostic matrix that identifies the feature map.
The algorithms presented here bring together several lines of earlier work, namely likelihood-informed dimension-independent transition kernels~\citep{cui2016dimension}, delayed acceptance~\citep{cui2021data,cui2022unified}, pseudo-marginal sampling~\citep{cui2021data,cui2022prior}, and adaptive subspace construction~\citep{cui2014likelihood,cui2016dimension,cui2016scalable,cui2022unified}.
Whenever possible, we relate the approximation errors and selected measures of sampling performance to the expected conditional variance $e_\mathrm{var}(\varphi; y)$ defined in~\eqref{eq:cond_var}.
This keeps the sampling analysis separate from the functional inequalities used to certify the feature maps, so that the results apply to any feature map with a controlled $e_\mathrm{var}(\varphi; y)$.
For simplicity, we write $e_\mathrm{var}$ for $e_\mathrm{var}(\varphi; y)$ in this part.

%MC for $H$ (skip here)

\subsubsection{Computation of posterior approximations}

We first analyze the squared Hellinger error of the Monte Carlo approximation for computing the conditional expectations for the likelihood profiles (cf. Lemma~\ref{lem:alpha_pythagoras}) with a fixed feature map $\varphi$. 
We particularly focus on the Hellinger-optimal likelihood profile $\alikeh^y$ and the marginal likelihood profile $\alikekl^y$.
For each value $\theta_\tau$ of the feature coordinates, we draw independent samples $X^{(1)}(\theta_\tau),\ldots,X^{(\complementN)}(\theta_\tau)$ from the conditional prior $\mu_0(\cdot\mid\theta_\tau)$ and compute the sample-averaged likelihood profile approximations
\begin{align}
\mcalikeh^{\,y}(\theta_\tau) \;\, &= \Big(\frac1{\complementN}\sum_{i=1}^{\complementN} \sqrt{\rho_{Y|X}(y\mid X^{(i)}(\theta_\tau))}\Big)^2, \label{eq:sampling_mc_hellinger} \\
\mcalikekl^{\,y}(\theta_\tau) &=\frac1{\complementN}\sum_{i=1}^{\complementN} \rho_{Y|X}\big(y\mid X^{(i)}(\theta_\tau)\big).\label{eq:sampling_mc_marginal} 
\end{align}
This, in turn, gives the corresponding full-space posterior approximation
\begin{equation}\label{eq:sampling_mc_posterior}
\mcapost{\varphi}{\beta}^y(\d x) = \frac{1}{\mcevidence{\varphi}{\beta}(y) } \, \mcalike{\beta}^{\, y}(\varphi(x))\,\mu_0(\d x),
\quad
\mcevidence{\varphi}{\beta}(y) = \int \mcalike{\beta}^{\, y} \,\d\mu_{0,\tau},
\end{equation}
with $\beta\in\{\frac12,\mathrm{marg}\}$.
As a consequence of~\eqref{eq:alpha_pythagoras} in Lemma~\ref{lem:alpha_pythagoras} and the squared Hellinger error identity of Lemma~\ref{lem:conditional_variance}, we have the following useful identity
\begin{equation}\label{eq:total_dhs_error}
\begin{aligned}
\dhs\big(\mu^y \,,\, \mcapost{\varphi}{\beta}^y\big) & = \dhs\big(\mu^y \,,\,\aposth{\varphi}^y\big) + \sqrt{1 - e_\mathrm{var}} \, \dhs\big(\aposth{\varphi}^y \,,\, \mcapost{\varphi}{\beta}^y\big) \\
& = \big( 1 - \sqrt{1 - e_\mathrm{var}} \big) + \sqrt{1 - e_\mathrm{var}} \, \dhs\big(\aposth{\tau}^y \,,\, \mcapost{\tau}{\beta}^y\big) ,
\end{aligned}
\end{equation}
where $\aposth{\tau}^y$ is the Hellinger-optimal feature posterior without Monte Carlo approximation and $\mcapost{\tau}{\beta}^y$ is the sample-averaged feature posterior. This way, the analysis of the total posterior approximation error reduces to the analysis of the squared Hellinger divergence between the Hellinger-optimal feature posterior $\aposth{\tau}^y$ and the sample-averaged feature posterior $\mcapost{\tau}{\beta}^y$ for $\beta\in\{\frac12,\mathrm{marg}\}$.

\begin{proposition}\label{prop:sampling_mc_profiles}
The sample-averaged Hellinger-optimal feature posterior and its corresponding full-space posterior approximation satisfy
\begin{align}
\E \Big[\dhs\big(\aposth{\tau}^y \,,\, \mcapost{\tau}{1/2}^y\big)\Big]  & \leq \frac{e_\mathrm{var}}{\complementN(1-e_\mathrm{var}) + e_\mathrm{var}}, \label{eq:sampling_mc_h_error} \\
\E \Big[\dhs\big(\mu^y \,,\, \mcapost{\varphi}{1/2}^y\big) \Big] & \leq \big( 1 - \sqrt{1 - e_\mathrm{var}} \big) + \frac{e_\mathrm{var} \,\sqrt{1 - e_\mathrm{var}} }{\complementN (1-e_\mathrm{var}) + e_\mathrm{var}}, 
\end{align}
which can be reduced by either choosing a feature map with a smaller expected conditional variance $e_\mathrm{var}$ or increasing the sample size $\complementN$.
\end{proposition}

\begin{proof}
Let $f(x)=\sqrt{\rho_{Y|X}(y\mid x)/\rho_Y(y)}$ and define 
\[
h(\theta_\tau) = \E_{X\sim\mu_0}[f(X)\mid\varphi(X)=\theta_\tau], 
\qquad 
\hat h(\theta_\tau) = \frac1{\complementN} \sum_{i=1}^{\complementN} f\big(X^{(i)}(\theta_\tau)\big),
\]
so that  $\alikeh^y/\rho_Y(y)=h^2$ and $\mcalikeh^{\,y}/\rho_Y(y)=\hat h^2$.
The corresponding feature posteriors $\aposth{\tau}^y$ and $\mcapost{\tau}{1/2}^y$ have the densities $h^2/(1-e_\mathrm{var})$ and $\hat h^2 / \hat A$ with respect to the feature prior $\mu_{0,\tau}$, where $\mu_{0,\tau}(h^2)=1-e_\mathrm{var}$ by~\eqref{eq:conditional_var_eq} and $\hat A=\mu_{0,\tau}(\hat h^2)$.
The divergence of the sample-averaged feature posterior from the Hellinger-optimal one satisfies
\begin{align}
1 - \dhs\big(\aposth{\tau}^y \,,\, \mcapost{\tau}{1/2}^y\big) & = \frac{1}{\sqrt{1-e_\mathrm{var}}}\,\frac{\mu_{0,\tau}(h\,\hat h)}{\sqrt{\hat A}}. \label{eq:dhs_h_mc}
\end{align}
We aim to lower bound the expectation of the right-hand side, which is a ratio of random variables.
For each value $\theta_\tau$ of the feature coordinates, $\hat h(\theta_\tau)$ is an unbiased estimator of $h(\theta_\tau)$. Applying Fubini's theorem and the definition of $e_\mathrm{var}$, we have
\begin{align*}
\E\big[\hat A\big] = \mu_{0,\tau}\big(\E[\hat h^2]\big)
& = \mu_{0,\tau}\big(h^2\big) \!+\! \frac1{\complementN}\! \int_{\varphi(\mathcal X)} \!\!\!\! \Var_{X\sim\mu_0}\!\!\big(f(X)\mid\varphi(X)=\theta_\tau\big) \, \mu_{0,\tau}(\d \theta_\tau) \\
& = 1-e_\mathrm{var}+\frac {e_\mathrm{var}}{\complementN}, 
\end{align*}
and $\E[\mu_{0,\tau}(h\,\hat h)]=1-e_\mathrm{var}$.
The Cauchy--Schwarz inequality gives
\[
\mu_{0,\tau}(h\,\hat h)^2 \leq \mu_{0,\tau}(h^2)\,\mu_{0,\tau}(\hat h^2) = (1-e_\mathrm{var})\,\hat A,
\]
so that $0 < \hat A^{-1/2} \mu_{0,\tau}(h\,\hat h) \leq \sqrt{1-e_\mathrm{var}}$, and hence
\[
\frac{\mu_{0,\tau}(h\,\hat h)}{\sqrt{\hat A}} \geq \frac{\mu_{0,\tau}(h\,\hat h)^2}{ \hat A \sqrt{1-e_\mathrm{var}}}.
\]
Again, by the Cauchy--Schwarz inequality,
\[
(1-e_\mathrm{var})^2 = \E[\mu_{0,\tau}(h\,\hat h)]^2 \leq \E[\mu_{0,\tau}(h\,\hat h)^2 / \hat A]\, \E[\hat A].
\]
Combining these bounds, we get
\begin{equation}\label{eq:A_lower_general}
\E\big[\hat A^{-1/2}\mu_{0,\tau}(h\,\hat h)\big] \geq \frac{\E\big[\mu_{0,\tau}(h\,\hat h)^2/\hat A\big]}{\sqrt{1-e_\mathrm{var}}} \geq \frac{(1-e_\mathrm{var})^{3/2}}{\E[\hat A]}.
\end{equation}
Substituting~\eqref{eq:A_lower_general} with $\E[\hat A]=1 - e_\mathrm{var} + e_\mathrm{var}/{\complementN}$ into~\eqref{eq:dhs_h_mc} gives the claimed bound in~\eqref{eq:sampling_mc_h_error} for the sample-averaged Hellinger-optimal feature posterior.
The identity~\eqref{eq:total_dhs_error} gives the bound on the total error.
\end{proof}

Using a similar argument, one can also show that the marginal feature posterior satisfies 
\[
\E \Big[ \dhs \big(\aposth{\tau}^y \,,\, \mcapost{\tau}{\mathrm{marg}}^y\big) \Big] \leq e_\mathrm{var},
\qquad 
\E \Big[ \dhs \big(\apostkl{\tau}^y \,,\, \mcapost{\tau}{\mathrm{marg}}^y\big) \Big] \leq e_\mathrm{var},
\]
where neither bound decreases with the sample size. This is because controlling the error of the marginal profile estimator requires additional control on the conditional variance of the likelihood itself.
We next show that, under such additional control, the error of the marginal profile estimator also decreases with the sample size.

\begin{proposition}\label{prop:sampling_mc_marg_chisq}
The sample-averaged marginal feature posterior satisfies
\[
\E \Big[ \dhs \big(\apostkl{\tau}^y \,,\, \mcapost{\tau}{\mathrm{marg}}^y\big) \Big] \leq \frac1{\complementN}\, \mathcal D_{\chi^2}(\mu^y\,\|\,\apostkl{\varphi}^y),
\]
and its corresponding full-space posterior approximation satisfies
\[
\begin{aligned}
\E \Big[\dhs\big(\mu^y \,,\, \mcapost{\varphi}{\mathrm{marg}}^y \big) \Big]
& \leq \big(1-\sqrt{1-e_\mathrm{var}}\big)\big(1 + 2\sqrt{1-e_\mathrm{var}}\big) \\
& \quad + \frac{2\sqrt{1-e_\mathrm{var}}}{\complementN}\, \mathcal D_{\chi^2}(\mu^y\,\|\,\apostkl{\varphi}^y).
\end{aligned}
\]
\end{proposition}

\begin{proof}
With the notation of the proof of Proposition~\ref{prop:sampling_mc_profiles}, we further introduce 
\[
g(\theta_\tau)  = \E_{X\sim\mu_0} \big[ f(X)^2 \mid \varphi(X)=\theta_\tau \big], \qquad 
\hat g(\theta_\tau)  = \frac1{\complementN} \sum_{i=1}^{\complementN} f\big(X^{(i)}(\theta_\tau)\big)^2,
\]
so that the feature posteriors $\apostkl{\tau}^y$ and $\mcapost{\tau}{\mathrm{marg}}^y$ have the densities $g$ and $\hat g/\hat B$ with respect to $\mu_{0,\tau}$, where $\mu_{0,\tau}(g)=1$ and $\mu_{0,\tau}(\hat g)= \hat B$. 
Applying Theorem~1 of~\citet{cui2022deep}, the squared Hellinger divergence between the marginal feature posterior and the sample-averaged one is bounded by 
\[
\dhs\big(\apostkl{\tau}^y\,,\,\mcapost{\tau}{\mathrm{marg}}^y\big) \leq \mu_{0,\tau}\big(\big(\sqrt g-\sqrt{\hat g}\big)^2\big) .
\]
Together with $(\sqrt g-\sqrt{\hat g})^2 = (\hat g-g)^2/(\sqrt g+\sqrt{\hat g})^2 \leq (\hat g-g)^2/g$ and Fubini's theorem, we have 
\[
\E\Big[ \dhs\big(\apostkl{\tau}^y\,,\,\mcapost{\tau}{\mathrm{marg}}^y\big)\Big] 
\leq \int_{\varphi(\mathcal X)} \E\bigg[\frac{(\hat g-g)^2}{g}\bigg] \, \d \mu_{0,\tau} 
= \int_{\varphi(\mathcal X)} \frac{\Var(\hat g)}{g} \, \d \mu_{0,\tau} .
\]
By the definition of the function $g$, we have 
\begin{align*}
\int_{\varphi(\mathcal X)} \frac{\Var(\hat g)}{g} \, \d \mu_{0,\tau} & = \frac1{\complementN} \int_{\varphi(\mathcal X)} \frac{\Var_{\mu_0}\big[ \rho_{Y|X}(y\mid X) \big/ \rho_Y(y)\, \big|\, \varphi(X) = \theta_\tau \big]}{\alikekl^y(\theta_\tau) \big/ \rho_Y(y)} \, \d \mu_{0,\tau} \\
& = \frac1{\complementN} \, \mathcal D_{\chi^2}(\mu^y\,\|\,\apostkl{\varphi}^y),
\end{align*}
which gives the first bound.
For the second bound, using $\sqrt g\geq h$ and $\mu_{0,\tau}(h^2) = 1-e_\mathrm{var}$ gives 
\[
\dhs\big(\aposth{\tau}^y\,,\,\apostkl{\tau}^y\big) = 1 - \frac{\mu_{0,\tau}(h\sqrt g)}{\sqrt{1-e_\mathrm{var}}} \leq 1-\sqrt{1-e_\mathrm{var}}.
\]
The triangle inequality for the Hellinger distance and Jensen's inequality then give
\begin{align*}
\E\Big[\dhs\big(\aposth{\tau}^y,\mcapost{\tau}{\mathrm{marg}}^y\big)\Big]
& \leq \Big(\!\big(1-\sqrt{1-e_\mathrm{var}}\big)^{1/2}\!\!+\E\Big[\dhs\big(\apostkl{\tau}^y,\mcapost{\tau}{\mathrm{marg}}^y\big)\!\Big]^{1/2}\Big)^2 .
\end{align*}
Together with the first bound and~\eqref{eq:total_dhs_error}, it shows the result. 
\end{proof}

\begin{remark}
If the likelihood is upper bounded, $\rho_{Y|X}(y\mid x)\leq C_{\psi,y}$ for all $x\in\mathcal X$, as implied by condition~(L1) of Assumption~\ref{ass:observation_assumption}, then the $\chi^2$-divergence is bounded as
\begin{equation}\label{eq:sampling_chisq_envelope}
\mathcal D_{\chi^2}\big(\mu^y\,\|\,\apostkl{\varphi}^y\big) \leq \frac{C_{\psi,y}}{\rho_Y(y)}-1.
\end{equation}
Although this bound is conservative, it guarantees that the posterior approximation induced by the marginal profile has a finite $\chi^2$-divergence, so that the error of the sample-averaged marginal approximation decays with the sample size. 
This corresponds to the canonical Monte Carlo rate $\complementN^{-1/2}$ on the Hellinger distance.
However, to the best of our knowledge, a decay rate on the order of $e_\mathrm{var} /\complementN$ cannot be established without further assumptions, such as a uniform bound on the conditional likelihood as in~\citet{cui2022unified}. Alternatively, one can use the tempered diagnostic matrix of Section~\ref{sec:other_div} to establish rates of this type.
\end{remark}

\begin{remark}
We can either redraw the conditional prior samples at different feature coordinates, or fix the random seeds for generating them. The latter results in a deterministic likelihood profile, which may improve its regularity and can be useful for building measure transport or surrogates of the feature posterior; see~\citet{cui2023scalable} for an example.  
\end{remark}

One can use the posterior approximations in~\eqref{eq:sampling_mc_posterior} to carry out approximate inference. Before this, however, we still need to construct the diagnostic matrix $\diagnostic(y)$ to identify the feature map. Unless we are in the data-free setting of Section~\ref{sec:data_free}, the construction of $\diagnostic(y)$ requires samplers to explore the posterior. We next discuss several MCMC transition kernels, accelerated by the above approximations, for sampling the exact posterior, and the adaptive construction of feature maps within MCMC and SMC sampling. The accuracy of these posterior approximations controls the quality of the acceleration schemes, and the approximations themselves can also be used to reduce the variance of estimators of posterior expectations.

\subsubsection{Single-particle MCMC kernels}\label{sec:sampling_single}

For simplicity of the presentation, we consider a prior-separating feature map $\varphi(x)=\matV_m^\top x$ with the feature coordinates $x = x(\theta_\tau,\theta_\perp) = \matU_m\theta_\tau+\matU_\perp\theta_\perp$ of Definition~\ref{def:feature_coordinates}, so that the prior factorizes as $\mu_0(\d\theta_\tau,\d\theta_\perp)=\mu_{0,\tau}(\d\theta_\tau)\,\mu_{0,\perp}(\d\theta_\perp)$, and the posterior can be expressed as
\[
\mu^y(\d\theta_\tau,\d\theta_\perp)=\frac{\rho_{Y|X}(y\mid x(\theta_\tau,\theta_\perp))}{\rho_Y(y)}\,\mu_{0,\tau}(\d\theta_\tau)\,\mu_{0,\perp}(\d\theta_\perp).
\]
For the feature space, we denote by $\rho_{0,\tau}$ the Lebesgue density of the feature prior $\mu_{0,\tau}$ and by $Q_\tau^{}(\theta_\tau'\mid\theta_\tau^{})$ the density of the feature proposal. 
Since the feature space is of low to moderate dimension, the feature proposal $Q_\tau$ can be chosen from the rich literature on efficient MCMC methods for such dimensions, for instance, adaptive random-walk Metropolis~\citep{haario2001adaptive}, Langevin-type proposals~\citep{roberts1996exponential}, Hamiltonian Monte Carlo~\citep{duane1987hybrid,neal2011mcmc,hoffman2014no}, and proposals preconditioned by measure transport maps~\citep{parno2018transport,dolgov2020approximation,cui2023scalable,brofos2022adaptation}.
In the complementary space, the conditional posterior is close to the conditional prior when the expected conditional variance $e_\mathrm{var}$ is small. We therefore use the following generalized pCN proposal $Q_\perp^{}(\theta_\perp'\mid\theta_\perp^{})$, which is reversible with respect to the complementary prior and can yield acceptance probabilities close to one.

\begin{definition}[Generalized pCN proposal]\label{def:generalized_pcn}
Let $\mathcal P:\mathbb R^{d-m}\to\mathbb R^{d-m}$ be an invertible map that pushes the standard Gaussian measure forward to the complementary prior, $\mathcal P_\sharp\,\mathcal N(0,\matI_{d-m})=\mu_{0,\perp}$. For a correlation parameter $c\in(-1,1)$, the \emph{generalized pCN proposal} $Q_\perp^{}(\theta_\perp'\mid\theta_\perp^{})$ draws
\begin{equation}\label{eq:sampling_pcn}
\theta_\perp'=\mathcal P\big(c\,\mathcal P^{-1}(\theta_\perp)+\sqrt{1-c^2}\,\xi_\perp\big),
\qquad
\xi_\perp\sim\mathcal N(0,\matI_{d-m}).
\end{equation}
\end{definition}

For a product-form prior, one can take the componentwise map 
\[
\mathcal P(z)_i=\mathrm{cdf}_i^{-1}\big(\mathrm{cdf}_{\mathcal N}(z_i)\big),
\]
where $\mathrm{cdf}_i$ denotes the componentwise distribution function of the complementary prior and $\mathrm{cdf}_{\mathcal N}$ denotes the distribution function of the standard Gaussian. 
The proposal~\eqref{eq:sampling_pcn} is reversible with respect to $\mu_{0,\perp}$ and reduces to the original pCN proposal~\citep{beskos2008mcmc,cotter2013mcmc} for a Gaussian complementary prior.
For $c=0$, it draws independently from the complementary prior. For $c>0$, the proposed complement is positively correlated with the current one, while for $c<0$, it is negatively correlated, which gives antithetic proposals, as in overrelaxation methods~\citep{adler1981over,neal1998suppressing,fox2018accelerated}.

\begin{remark}
With the projector $\Pi = \matU_m^{} \matV_m^\top$ of Remark~\ref{rem:projector}, the generalized pCN proposal~\eqref{eq:sampling_pcn} for a Gaussian prior becomes $x_\perp'=c\,x_\perp+\sqrt{1-c^2}\,(\matI_d-\Pi)Z$ with $Z\sim\mu_0$, which requires only prior samples and multiplications with the rank-$m$ matrices $\matV_m$ and $\matU_m$. For coordinate selection with product priors, the proposal acts on the unselected coordinates through the componentwise map $\mathcal P$.
\end{remark}

\paragraph{Joint proposal.}
The basic MCMC transition kernel, in the spirit of the all-at-once likelihood-informed proposal of~\citet{cui2016dimension}, is outlined in Algorithm~\ref{alg:sampling_joint}.
It proposes the features and the complement together, and then corrects the joint proposal with a single Metropolis--Hastings test.
Since $Q_\perp$ is reversible with respect to $\mu_{0,\perp}$, it cancels the complementary prior in the Metropolis--Hastings ratio (step~4 of Algorithm~\ref{alg:sampling_joint}).
%
%As shown in~\citet{cui2016dimension}, 
This kernel inherits the dimension robustness of the pCN proposal in the complementary space, while allowing efficient proposals to be designed within the low-dimensional feature space to fit the structure of the likelihood. 
In the infinite-dimensional setting, \citet{rudolf2018generalization} extend the analysis of~\citet{hairer2014spectral} for the original pCN to show that the spectral gap of such accelerated Metropolis kernels is bounded from below independently of the dimension.

\begin{algorithm}[tbp]
%\SetKwInput{KwInOut}{Input/Output}
\SetKwFunction{JointUpdate}{JointUpdate}
\small
\caption{One-block likelihood-informed MCMC update}\label{alg:sampling_joint}
%\KwInOut{Current state $x=x(\theta_\tau,\theta_\perp)$ $\mapsto$ new state $x_\mathrm{new}$.}
%\KwIn{Current state $x=x(\theta_\tau,\theta_\perp)$.}%
%\KwOut{The new state $x_\mathrm{new}$.}
\Fn(\tcp*[h]{input state $x=x(\theta_\tau,\theta_\perp)$}){\JointUpdate{$x$}}{
Propose $\theta_\tau'\sim Q_\tau(\cdot\mid\theta_\tau)$ and $\theta_\perp'\sim Q_\perp(\cdot\mid\theta_\perp)$, and set $x'=x(\theta_\tau',\theta_\perp')$\;
Evaluate $\rho_{Y|X}(y\mid x')$\;
Compute
$\displaystyle
A_\mathrm{joint}(x,x') = \min\bigg\{1, \frac{\rho_{Y|X}(y\mid x')\,\rho_{0,\tau}(\theta_\tau')\,Q_\tau(\theta_\tau\mid\theta_\tau')}{\rho_{Y|X}(y\mid x)\,\rho_{0,\tau}(\theta_\tau)\,Q_\tau(\theta_\tau'\mid\theta_\tau)}\bigg\}$\;
Draw $u\sim\mathrm{uniform}(0,1)$\;
\leIf{$u\leq A_\mathrm{joint}(x,x')$}{\KwRet{$x'$}}{\KwRet{$x$}}
}
\end{algorithm}

\paragraph{Delayed acceptance.}

In addition to the sampling efficiency per MCMC step, another bottleneck is the cost of evaluating the parameter-to-observable map in the likelihood function.
The reduced-dimensional likelihood profile also offers an opportunity for building state- and parameter-reduced surrogate models that significantly accelerate each likelihood evaluation. See \citet{lieberman2010parameter,cui2016scalable,yan2019adaptive,cao2025derivative,chen2021stein,luo2026dimension,lie2026error} and \citet{scheffels2026likelihood} for some examples and applications.
We embed such surrogate models in the sample-averaged Hellinger-optimal likelihood profile $\mcalikeh^{\,y}$.

\begin{definition}[Surrogate likelihood profile]\label{def:surrogate_profile}\,
Consider the sample-averaged Hellinger-optimal likelihood profile with frozen conditional prior random draws, and replace the parameter-to-observable map in it with a surrogate model. This gives a positive surrogate likelihood profile $\sualike^y$ on the feature space. 
It defines the feature posterior $\suapost{\tau}^y(\d \theta_\tau) \propto\sualike^y(\theta_\tau) \,\mu_{0,\tau}(\d \theta_\tau) $ and the corresponding full-space approximation $\suapost{\varphi}^y(\d \theta_\tau, \d \theta_\perp) = \suapost{\tau}^y(\d \theta_\tau)\,\mu_{0,\perp}(\d \theta_\perp)$.
We say that the surrogate is \emph{$\kappa$-accurate} if
\begin{equation}\label{eq:sampling_surrogate_budget}
\E\Big[\dhs\big(\aposth{\tau}^y,\suapost{\tau}^y\big)\Big]\leq\kappa\,e_\mathrm{var},
\end{equation}
where the expectation is over the frozen conditional prior draws.
\end{definition}

The condition~\eqref{eq:sampling_surrogate_budget} requires the surrogate error to be of the same order as the dimension reduction error. 
Without a surrogate model, the sample-averaged Hellinger-optimal profile is $\kappa$-accurate with $\kappa\leq1/(\complementN(1-e_\mathrm{var}))$ by Proposition~\ref{prop:sampling_mc_profiles}. A surrogate model that is accurate in the regions where the posterior concentrates adds only a small error to this profile, so that $\kappa$ remains of order one.
Applying the identity~\eqref{eq:total_dhs_error} then gives
\begin{equation}\label{eq:sampling_surrogate_total}
\E\Big[\dhs\big(\mu^y,\suapost{\varphi}^y\big)\Big]\leq(1+\kappa)\,e_\mathrm{var}.
\end{equation}
In this way, the error of the surrogate posterior $\suapost{\varphi}^y$ can also be controlled by the expected conditional variance.

\begin{algorithm}[tbp]
%\SetKwInput{KwInOut}{Input/Output}
\SetKwFunction{DelayedAcceptance}{DelayedAcceptance}
\SetKwFunction{SurrogateChain}{SurrogateChain}
\small
\caption{Likelihood-informed delayed acceptance}\label{alg:sampling_da}
\Fn(\tcp*[h]{input state $x=x(\theta_\tau,\theta_\perp)$}){\DelayedAcceptance{$x$}}{
$(\theta_\tau',b)\leftarrow$ \SurrogateChain{$\theta_\tau$}\;
\lIf(\tcp*[h]{surrogate chain does not move}){$b=0$}{\KwRet{$x$}}
Propose $\theta_\perp'\sim Q_\perp(\cdot\mid\theta_\perp)$, set $x'=x(\theta_\tau',\theta_\perp')$\; 
Evaluate $\rho_{Y|X}(y\mid x')$\;
Compute
$\displaystyle
A_{\mathrm{DA}}(x,x')= \min\bigg\{ 1, \frac{\rho_{Y|X}(y\mid x')\,\sualike^y(\theta_\tau)}{\rho_{Y|X}(y\mid x)\,\sualike^y(\theta_\tau')}\bigg\}$\;
Draw $u\sim\mathrm{uniform}(0,1)$\;
\leIf{$u\leq A_\mathrm{DA}(x,x')$}{\KwRet{$x'$}}{\KwRet{$x$}}
}

\BlankLine

\Fn{\SurrogateChain{$\theta_\tau$}}{
Set $\theta_\tau'\leftarrow\theta_\tau$ and $b\leftarrow 0 $\;
\For{$s=1,\ldots,S$}{
Propose $\vartheta\sim Q_\tau(\cdot\mid\theta_\tau')$ and draw $u\sim\mathrm{uniform}(0,1)$\;
Compute $A_\mathrm{sur}(\theta_\tau',\vartheta)$ from~\eqref{eq:sampling_feature_approx_accept}\;
\lIf{$u\leq A_\mathrm{sur}(\theta_\tau',\vartheta)$}{$\theta_\tau'\leftarrow\vartheta$ and $b\leftarrow b + 1$}}
\KwRet{$(\theta_\tau',b)$}\;
}

\end{algorithm}

Instead of sampling the surrogate posterior directly, we can use it within the delayed acceptance method~\citep{christen2005markov}---also known as the surrogate transition method~\citep{liu1998sequential,liu2001monte} for a state-independent surrogate---to accelerate the sampling of the original posterior.
In the first stage, it performs Metropolis--Hastings steps targeting the surrogate feature posterior $\suapost{\tau}^y$, with the acceptance probability
\begin{equation}\label{eq:sampling_feature_approx_accept}
A_\mathrm{sur}(\theta_\tau,\theta_\tau')
= \min\bigg\{1 , 
\frac{\sualike^y(\theta_\tau')\,\rho_{0,\tau}(\theta_\tau')\,Q_\tau(\theta_\tau\mid\theta_\tau')}
     {\sualike^y(\theta_\tau)\,\rho_{0,\tau}(\theta_\tau)\,Q_\tau(\theta_\tau'\mid\theta_\tau)} \bigg\}.
\end{equation}
A second-stage Metropolis--Hastings test based on full likelihood evaluations is performed only when the first-stage feature proposal is accepted. In this way, the first stage filters out poor feature proposals without evaluating the expensive likelihood, while the second stage keeps the exact posterior invariant.
We summarize one step of this procedure in Algorithm~\ref{alg:sampling_da}, where the first stage runs for $S\geq1$ steps to make larger feature moves, so that up to $S$ inexpensive surrogate steps are taken for each evaluation of the likelihood.

For a given first-stage feature proposal $Q_\tau$, the goal is to control the second-stage rejection rate, so that the full likelihood evaluations at proposed states are not wasted. The following lemma bounds this rejection rate in terms of the expected conditional variance $e_\mathrm{var}$, which leads to a simplified analysis with tighter bounds than that of~\citet{cui2022unified}.

\begin{lemma}[Metropolis rejection rate]\label{lem:sampling_mh_correction}
Let $\nu$ and $\mu$ be probability measures with $\mu\ll\nu$ and a positive density $r=\d\mu/\d\nu$, and let $Q$ be a Markov kernel that is reversible with respect to $\nu$. Proposing $x'\sim Q(\cdot\mid x)$ and accepting with probability $A(x,x') = \min\{1,  r(x')/r(x)\}$ gives a Markov kernel that is reversible with respect to $\mu$. Furthermore, the rejection rate at stationarity satisfies
\begin{equation}\label{eq:sampling_mh_rejection}
\E_{X\sim\mu,\,X'\sim Q(\cdot\mid X)}\big[1-A(X,X')\big]
\leq2\sqrt{\dhs(\mu,\nu)\big(2-\dhs(\mu,\nu)\big)}.
\end{equation}
\end{lemma}

\begin{proof}
The reversibility of the transition kernel follows from~\citet{tierney1998note}. Since $\mu(\d x)=r(x)\,\nu(\d x)$, the rejection rate can be expressed as 
\begin{align*}
\E_{X\sim\mu,\,X'\sim Q(\cdot\mid X)}\!\big[1-A(X,X')\big] & = \E_{X\sim\nu,\,X'\sim Q(\cdot\mid X)}\!\Big[ \big(r(X)-\min\{r(X),r(X')\}\big)\!\Big]  \\
& = \E_{X\sim\nu,\,X'\sim Q(\cdot\mid X)}\!\Big[ \frac12\big(r(X)\!-\!r(X')\!+\!|r(X)\!-\!r(X')|\big)\!\Big]. 
\end{align*}
The symmetry $\nu(\d x)Q(\d x'\mid x) = \nu(\d x')Q(\d x\mid x')$ cancels the expectation over $r(x)-r(x')$. Then, using $|r(x)-r(x')| \leq |r(x)-1| + |r(x')-1|$ and the symmetry again, we have 
\begin{equation}\label{eq:tv_mh_correction}
\E_{X\sim\mu,\,X'\sim Q(\cdot\mid X)}\!\big[1-A(X,X')\big] \leq \E_{X\sim\nu}\big[ |r(X)-1|\big] = 2\,\mathcal D_{\mathrm{TV}}(\mu,\nu).
\end{equation}
Le Cam's inequality~\eqref{eq:lecam} gives the final bound~\eqref{eq:sampling_mh_rejection}.
\end{proof}

\begin{corollary}\label{cor:sampling_da}
For every number $S$ of surrogate steps, Algorithm~\ref{alg:sampling_da} is reversible with respect to $\mu^y$.
Suppose the surrogate is $\kappa$-accurate and set $A_\mathrm{DA}=1$ whenever the surrogate chain does not move.
Then, the second-stage rejection rate of Algorithm~\ref{alg:sampling_da} at stationarity satisfies
\[
\E\big[1-A_\mathrm{DA}\big]\leq2\sqrt{D\,(2-D)}, \qquad D=\min\big\{1,(1+\kappa)\,e_\mathrm{var}\big\},
\]
in expectation over the stationary Markov chain and the frozen conditional prior draws.
\end{corollary}

\begin{proof}
The surrogate steps form the $S$-th power of a Markov transition kernel that is reversible with respect to $\suapost{\tau}^y$.
Since $Q_\perp$ is reversible with respect to $\mu_{0,\perp}$ and acts independently of the surrogate chain, the joint proposal is reversible with respect to the full-space approximation $\suapost{\tau}^y\otimes\mu_{0,\perp}=\suapost{\varphi}^y$.
The density of $\mu^y$ with respect to $\suapost{\varphi}^y$ is proportional to $\rho_{Y|X}(y\mid x)/\sualike^y(\varphi(x))$, so that $A_\mathrm{DA}$ is the acceptance probability of Lemma~\ref{lem:sampling_mh_correction}, which proves the reversibility and bounds the second-stage rejection rate of Algorithm~\ref{alg:sampling_da} at stationarity as
\[
\E\big[1-A_\mathrm{DA}\big]
\leq2\sqrt{\dhs\big(\mu^y,\suapost{\varphi}^y\big)\big(2-\dhs\big(\mu^y,\suapost{\varphi}^y\big)\big)}.
\]
Since $t\mapsto\sqrt{t(2-t)}$ is concave and nondecreasing on $[0,1]$, Jensen's inequality over the frozen draws for approximating the likelihood profile and~\eqref{eq:sampling_surrogate_total} give the claimed bound.
\end{proof}

When the feature map is accurate with a small expected conditional variance $e_\mathrm{var}$ and the surrogate is $\kappa$-accurate with $\kappa$ of order one, the second-stage rejection rate of Algorithm~\ref{alg:sampling_da} remains of the order $\sqrt {e_\mathrm{var}}$ for every number of surrogate steps $S$. Larger values of $S$ therefore produce larger feature moves per evaluation of the likelihood, while the second-stage rejection rate stays small.

\paragraph{Metropolis-within-Gibbs update.}

Instead of accepting the features and the complement together, they can be updated alternately within Gibbs~\citep{cui2016dimension}. This way, a rejected complement update does not discard an accepted feature update, and vice versa. 
Algorithm~\ref{alg:sampling_gibbs} combines this with the delayed acceptance: the feature update uses the surrogate chain of Algorithm~\ref{alg:sampling_da} conditioned on the current complement, and the complement update uses the generalized pCN proposal with the current feature fixed. 

\begin{algorithm}[tbp]
\SetKwFunction{GibbsUpdate}{GibbsUpdate}
\small
\caption{Likelihood-informed delayed acceptance within Gibbs}\label{alg:sampling_gibbs}
\Fn(\tcp*[h]{input state $x=x(\theta_\tau,\theta_\perp)$}){\GibbsUpdate{$x$}}{
\tcp{feature update}
$(\theta_\tau',b)\leftarrow$ \SurrogateChain{$\theta_\tau$}\;
\If{$b>0$}{
Set $x'=x(\theta_\tau',\theta_\perp)$ and evaluate $\rho_{Y|X}(y\mid x')$\;
Compute
$\displaystyle
A_\tau(x,x')=\min \bigg\{1, \frac{\rho_{Y|X}(y\mid x')\,\sualike^y(\theta_\tau)}{\rho_{Y|X}(y\mid x)\,\sualike^y(\theta_\tau')}\bigg\}$\;
Draw $u\sim\mathrm{uniform}(0,1)$\;
\lIf{$u\leq A_\tau(x,x')$}{$x\leftarrow x'$}
}
\tcp{complement update}
Propose $\theta_\perp'\sim Q_\perp(\cdot\mid\theta_\perp)$, set $x'=x(\theta_\tau,\theta_\perp')$, and evaluate $\rho_{Y|X}(y\mid x')$\;
Compute
$\displaystyle
A_\perp(x,x')=\min\bigg\{1,\frac{\rho_{Y|X}(y\mid x')}{\rho_{Y|X}(y\mid x)}\bigg\}$\;
Draw $u\sim\mathrm{uniform}(0,1)$\;
\leIf{$u\leq A_\perp(x,x')$}{\KwRet{$x'$}}{\KwRet{$x$}}
}
\end{algorithm}

It is not a surprise that the rejection rates of both updates are controlled by the expected conditional variance $e_\mathrm{var}$.
The feature update has the same proposal structure as Algorithm~\ref{alg:sampling_da}, with the complement kept fixed, so that its rejection rate follows the same bound of the order $\sqrt{e_\mathrm{var}}$.
The complement update compares the likelihood at two complement variables on the same fiber, so that its rejection rate is bounded by twice the total variation distance between the conditional posterior and the conditional prior on the fiber; see Lemma~\ref{lem:sampling_mh_correction} and~\eqref{eq:tv_mh_correction}. Following the discussion on TV distance in Section~\ref{sec:other_div}, averaging over the stationary chain (and hence the marginal posterior $\mu_\tau^y$) again gives a bound of the order $\sqrt{e_\mathrm{var}}$ on the rejection rate of the complement update.
These bounds are not tight and further analysis is needed to compare the performance of the Gibbs update with others. In practice, the main benefit of the alternating updates is that the rejection rates of the two blocks can be monitored separately, which makes the algorithm easier to tune and adapt.

\subsubsection{Pseudo-marginal MCMC kernels}\label{sec:sampling_pm}

When the expected conditional variance $e_\mathrm{var}$ of a selected feature map is large, the single-particle kernels with joint updates (Algorithms~\ref{alg:sampling_joint} and~\ref{alg:sampling_da}) may suffer from a poor acceptance rate. In this case, even a good feature proposal move can be rejected because of a poor complementary proposal move. To maintain a reasonable acceptance probability, one has to increase the correlation parameter $c$ in the generalized pCN proposal (Definition~\ref{def:generalized_pcn}) to limit the jump size of the complementary proposal, at the cost of a poorly mixing chain. This effect can also be observed in the Gibbs updates, as both acceptance rates decrease with increasing $e_\mathrm{var}$.
To alleviate this issue, we apply the pseudo-marginal principle~\citep{beaumont2003estimation,andrieu2009pseudo} to construct Markov chains with the exact marginal posterior of the features, $\mu_\tau^y(\d\theta_\tau)\propto\alikekl^y(\theta_\tau)\,\mu_{0,\tau}(\d\theta_\tau)$, as the invariant distribution. We can then recover exact full-space posterior samples from the marginal chain.

\paragraph{Marginal posterior sampler.}

An ideal Metropolis--Hastings transition kernel targeting the marginal feature posterior $\mu_\tau^y(\d\theta_\tau)$ would accept a feature proposal $\theta_\tau'\sim Q_\tau(\cdot\mid\theta_\tau)$ with probability
\begin{equation}\label{eq:sampling_ideal_accept}
A_\star(\theta_\tau^{},\theta_\tau')
= \min \bigg\{1, 
\frac{\alikekl^y(\theta_\tau')\,\rho_{0,\tau}(\theta_\tau')\,Q_\tau^{}(\theta_\tau^{}\mid\theta_\tau')}
     {\alikekl^y(\theta_\tau)\,\rho_{0,\tau}(\theta_\tau)\,Q_\tau^{}(\theta_\tau'\mid\theta_\tau)}
\bigg\}.
\end{equation}
However, the marginal likelihood profile $\alikekl^y$ is a conditional expectation and cannot be evaluated exactly.
The pseudo-marginal principle replaces $\alikekl^{\,y}$ in the acceptance probability~\eqref{eq:sampling_ideal_accept} by the sample-averaged profile $\mcalikekl^y$, while keeping the marginal feature posterior invariant.

\begin{proposition}[Pseudo-marginal invariance]\label{prop:sampling_pm_invariance}
Let $\nullstates{1:\complementN}=(\nullstates{1},\ldots,\nullstates{\complementN})$ be an ensemble of complement variables on the fiber of $\theta_\tau$, with the sample-averaged profile
\[
\mcalikekl^{\,y}\big(\theta_\tau;\nullstates{1:\complementN}\big)=\frac1{\complementN}\sum_{i=1}^{\complementN}\rho_{Y|X}\big(y\mid x(\theta_\tau,\nullstates{i})\big).
\]
Consider the extended state $(\theta_\tau,\nullstates{1:\complementN})$ and the joint proposal
\[
Q\big(\theta_\tau',\nullstatesp{1:\complementN} \mid \theta_\tau^{},\nullstates{1:\complementN}\big)
=Q_\tau^{}(\theta_\tau'\mid\theta_\tau^{})\prod_{i=1}^{\complementN} Q_\perp^{}\big(\nullstatesp{i}\mid\nullstates{i}\big),
\]
where $Q_\perp$ is the generalized pCN proposal of Definition~\ref{def:generalized_pcn}. Accepting the proposed state $(\theta_\tau',\nullstatesp{1:\complementN})$ with probability
\begin{equation}\label{eq:sampling_pm_accept}
A_{\mathrm{PM}}
=\min\bigg\{1,
\frac{\mcalikekl^{\,y}\big(\theta_\tau';\nullstatesp{1:\complementN}\big)\,\rho_{0,\tau}(\theta_\tau')\,Q_\tau(\theta_\tau\mid\theta_\tau')}{\mcalikekl^{\,y}\big(\theta_\tau;\nullstates{1:\complementN}\big)\,\rho_{0,\tau}(\theta_\tau)\,Q_\tau(\theta_\tau'\mid\theta_\tau)}
\bigg\}
\end{equation}
gives a Markov chain that is reversible with respect to the \emph{ensemble distribution}
\begin{equation}\label{eq:sampling_pm_target}
\pi_{\complementN}^y\big(\d\theta_\tau,\d\nullstates{1:\complementN}\big)
= \frac{\mcalikekl^{\,y}\big(\theta_\tau;\nullstates{1:\complementN}\big)}{\rho_Y(y)}\,\mu_{0,\tau}(\d\theta_\tau)\prod_{j=1}^{\complementN}\mu_{0,\perp}\big(\d\nullstates{j}\big).
\end{equation}
The marginal of $\pi_{\complementN}^y$ on the feature space is the marginal feature posterior $\mu_\tau^y$.
\end{proposition}

\begin{proof}
Proposing on the extended state space with $Q$ and applying the Metropolis--Hastings test to the ensemble distribution yield the acceptance probability
% \[
% \min\bigg\{1, \frac{\pi_N^y\big(\d\theta_\tau',\d\nullstatesp{1:N}\big)\,Q\big(\theta_\tau^{},\nullstates{1:N}\mid \theta_\tau',\nullstatesp{1:N} \big)}{\pi_N^y\big(\d\theta_\tau,\d\nullstates{1:N}\big)\,Q\big(\theta_\tau',\nullstatesp{1:N} \mid \theta_\tau^{},\nullstates{1:N}\big)}\bigg\}.
% \]
\[
\min\bigg\{1, \frac{\mcalikekl^{\,y}\big(\theta_\tau';\nullstatesp{1:\complementN}\big)\,\rho_{0,\tau}(\theta_\tau')\,Q_\tau(\theta_\tau\mid\theta_\tau')}{\mcalikekl^{\,y}\big(\theta_\tau;\nullstates{1:\complementN}\big)\,\rho_{0,\tau}(\theta_\tau)\,Q_\tau(\theta_\tau'\mid\theta_\tau)} 
\prod_{i=1}^{\complementN} \frac{ \mu_{0,\perp}(\d \nullstatesp{i})\,Q_\perp(\d \nullstates{i} \mid \nullstatesp{i})}{ \mu_{0,\perp}(\d \nullstates{i})\,Q_\perp(\d \nullstatesp{i} \mid \nullstates{i}) }
\bigg\}.
\]
Since each $Q_\perp$ is reversible with respect to $\mu_{0,\perp}$, all the terms involving $Q_\perp$ and $\mu_{0,\perp}$ are cancelled in the above acceptance probability, which gives the one in~\eqref{eq:sampling_pm_accept}. This shows reversibility. 
Since the sample-averaged profile is an unbiased estimator of $\alikekl^y(\theta_\tau)$ under the complementary prior, integrating the ensemble distribution~\eqref{eq:sampling_pm_target} over $\nullstates{1:\complementN}$ recovers the marginal feature posterior $\mu_\tau^y(\d\theta_\tau)$. This also shows that~\eqref{eq:sampling_pm_target} is indeed a probability distribution.
\end{proof}

\begin{algorithm}[tbp]
\SetKwFunction{PseudoMarginal}{PseudoMarginal}
\small
\caption{Pseudo-marginal update, with optional delayed acceptance}\label{alg:sampling_pm}
\Fn(\tcp*[h]{invariant for $\pi_{\complementN}^y$}){\PseudoMarginal{$\theta_\tau,\nullstates{1:\complementN}$}}{
\eIf{a surrogate is used}{
$(\theta_\tau',b)\leftarrow$ \SurrogateChain{$\theta_\tau$}\;
\lIf(\tcp*[f]{surrogate chain did not move}){$b=0$}{\KwRet{$(\theta_\tau,\nullstates{1:\complementN})$}}
}{
Propose $\theta_\tau'\sim Q_\tau(\cdot\mid\theta_\tau)$\;
}
Propose $\nullstatesp{i}\sim Q_\perp^{}(\cdot\mid\nullstates{i})$ independently for $i=1,\ldots,\complementN$, and evaluate the $\complementN$ likelihoods at $x(\theta_\tau',\theta_\perp^{\prime(i)})$ in parallel\;
Compute
$\displaystyle
A_\mathrm{PM}=
\begin{cases}
\min\bigg\{1,\dfrac{\mcalikekl^{\,y}\big(\theta_\tau';\nullstatesp{1:\complementN}\big)\,\rho_{0,\tau}(\theta_\tau')\,Q_\tau(\theta_\tau\mid\theta_\tau')}{\mcalikekl^{\,y}\big(\theta_\tau;\nullstates{1:\complementN}\big)\,\rho_{0,\tau}(\theta_\tau)\,Q_\tau(\theta_\tau'\mid\theta_\tau)}\bigg\}, & \text{without surrogate},\\[14pt]
\min\bigg\{1,\dfrac{\mcalikekl^{\,y}\big(\theta_\tau';\nullstatesp{1:\complementN}\big)\,\sualike^y(\theta_\tau)}{\mcalikekl^{\,y}\big(\theta_\tau;\nullstates{1:\complementN}\big)\,\sualike^y(\theta_\tau')}\bigg\}, & \text{with surrogate}
\end{cases}$\;
Draw $u\sim\mathrm{uniform}(0,1)$\;
\leIf{$u\leq A_\mathrm{PM}$}{\KwRet{$(\theta_\tau',\nullstatesp{1:\complementN})$}}{\KwRet{$(\theta_\tau,\nullstates{1:\complementN})$}}
}
\end{algorithm}

Using the generalized pCN proposal $Q_\perp$ to update the complement ensemble correlates the current and proposed ensembles, which can reduce the fluctuations of the acceptance ratio. Delayed acceptance can also be used here to further improve the computational efficiency. Algorithm~\ref{alg:sampling_pm} summarizes one step of this procedure. 
Its acceptance rate approaches that of the ideal chain~\eqref{eq:sampling_ideal_accept} as $\complementN$ increases, with an efficiency loss controlled by $e_\mathrm{var}$, as shown in Theorem~\ref{thm:sampling_pm_performance} below. For $\complementN=1$, it reduces to Algorithm~\ref{alg:sampling_joint}, or to Algorithm~\ref{alg:sampling_da} with the surrogate.

\paragraph{Recovering the full posterior.}

\SetKwFunction{Project}{Project}
\SetKwFunction{EnsembleUpdate}{EnsembleUpdate}
\SetKwFunction{Lift}{Lift}
\SetKwFunction{LiftedUpdate}{LiftedUpdate}

Each extended state of Algorithm~\ref{alg:sampling_pm} contains the complement ensemble $\nullstates{1:\complementN}$, and each update evaluates the likelihood $\rho_{Y|X}(y\mid x(\theta_\tau,\nullstates{i}))$ at the parameter corresponding to each member of the complement ensemble.
As shown next, selecting one member of the ensemble with probabilities proportional to these likelihoods yields a full-space posterior sample without extra computation.

\begin{proposition}\label{prop:sampling_index_target}
Augmenting the extended state $(\theta_\tau^{}, \nullstates{1:\complementN})$ with a selection index $I\in\{1,\ldots,\complementN\}$, we define the \emph{indexed ensemble distribution}
\begin{equation}\label{eq:sampling_pm_index_target}
\overline\pi_{\complementN}^y\big(\d\theta_\tau^{},\d\nullstates{1:\complementN},I=i\big)
=\frac{\rho_{Y|X}\big(y\mid x(\theta_\tau,\nullstates{i})\big)}{\complementN\,\rho_Y(y)}\,\mu_{0,\tau}(\d\theta_\tau)\prod_{j=1}^{\complementN}\mu_{0,\perp}\big(\d\nullstates{j}\big).
\end{equation}
Its marginal on the extended state $(\theta_\tau, \nullstates{1:\complementN})$ is the ensemble distribution~\eqref{eq:sampling_pm_target}. Under~\eqref{eq:sampling_pm_index_target}, the index $I$ is uniformly distributed on $\{1,\ldots,\complementN\}$. Given $I=i$, the selected parameter $x(\theta_\tau,\nullstates{i})$ follows the posterior $\mu^y$, and the other complement variables are independent of each other and of $(\theta_\tau,\nullstates{i})$, and follow the complementary prior $\mu_{0,\perp}$. Given the extended state $(\theta_\tau, \nullstates{1:\complementN})$, the index has the conditional probabilities
\begin{equation}\label{eq:sampling_particle_weights}
\Pr\big(I=i\mid\theta_\tau,\nullstates{1:\complementN}\big)
=\frac{\rho_{Y|X}\big(y\mid x(\theta_\tau,\nullstates{i})\big)}{\sum_{j=1}^{\complementN}\rho_{Y|X}\big(y\mid x(\theta_\tau,\nullstates{j})\big)}.
\end{equation}
\end{proposition}

\begin{proof}
Summing~\eqref{eq:sampling_pm_index_target} over $i\in\{1,\ldots,\complementN\}$ turns the term $\frac1{\complementN}\rho_{Y|X}(y\mid x(\theta_\tau,\nullstates{i}))$ into the sample-averaged profile $\mcalikekl^{\,y}(\theta_\tau;\nullstates{1:\complementN})$, which gives the ensemble distribution~\eqref{eq:sampling_pm_target}.
For a fixed index $i$, the density~\eqref{eq:sampling_pm_index_target} factorizes as
\[
\overline\pi_{\complementN}^y\big(\d\theta_\tau^{},\d\nullstates{1:\complementN},I=i\big)
=\frac1{\complementN}\,\mu^y\big(\d\theta_\tau^{},\d\nullstates{i}\big)\prod_{j\neq i}\mu_{0,\perp}\big(\d\nullstates{j}\big).
\]
Thus, integrating over the extended state $(\theta_\tau^{}, \nullstates{1:\complementN})$ gives $\Pr(I=i)=\frac1{\complementN}$, so that the index is uniformly distributed. Dividing by $\Pr(I=i)$, the law of the conditional random variable $\Theta_\tau, \Theta_\perp^{\smash{\scriptscriptstyle(1:\complementN)}} \mid I=i$ is the product of the posterior of $(\theta_\tau,\nullstates{i})$ and the complementary prior for each of the other complement variables. 
Finally, by Bayes' rule, the conditional probabilities of the index given the extended state $(\theta_\tau, \nullstates{1:\complementN})$ are the ratio of~\eqref{eq:sampling_pm_index_target} to its sum over the index, in which all the prior factors are cancelled, which gives~\eqref{eq:sampling_particle_weights}.
\end{proof}

By Proposition~\ref{prop:sampling_index_target}, if the extended state $(\Theta_\tau, \Theta_\perp^{\smash{\scriptscriptstyle(1:\complementN)}})$ follows $\pi_{\complementN}^y$, drawing an index with the probabilities~\eqref{eq:sampling_particle_weights} and returning the selected parameter gives a sample from $\mu^y$. Thus, iterating Algorithm~\ref{alg:sampling_pm} on the extended state space and selecting a member from each ensemble accordingly gives an MCMC method whose outputs follow $\mu^y$. The computational cost per iteration is $\complementN$ likelihood evaluations. This is the original pseudo-marginal construction, with the particle selection of~\citet{cui2021data}. The selection and the overall iteration are summarized by the functions \Project and  \EnsembleUpdate in Algorithm~\ref{alg:sampling_lift_project}, respectively.

\begin{algorithm}[tbp]
\small
\caption{Two pseudo-marginal iterations on the full state}\label{alg:sampling_lift_project}
\Fn(\tcp*[h]{from an ensemble to a state}){\Project{$\theta_\tau,\nullstates{1:\complementN}$}}{
Draw $I\in\{1,\ldots,\complementN\}$ with the probabilities~\eqref{eq:sampling_particle_weights}\;
\KwRet{$x(\theta_\tau^{},\nullstates{I})$}\;
}
\BlankLine
\Fn(\tcp*[h]{invariant for $\pi_{\complementN}^y$}){\EnsembleUpdate{$\theta_\tau^{},\nullstates{1:\complementN}$}}{
$(\theta_\tau,\nullstates{1:\complementN})\leftarrow$ \PseudoMarginal{$\theta_\tau,\nullstates{1:\complementN}$}\;
$x\leftarrow$ \Project{$\theta_\tau,\nullstates{1:\complementN}$}\;%\tcp*[f]{output only}\;
\KwRet{$(\theta_\tau^{},\nullstates{1:\complementN})$ and $x$}\;
}
\BlankLine
\Fn(\tcp*[h]{from a state to an indexed ensemble}){\Lift{$x$}}{
Draw $I$ uniformly from $\{1,\ldots,\complementN\}$, and set $\nullstates{I}=\theta_\perp$\;
\For{$j\in\{1,\ldots,\complementN\}\setminus\{I\}$}{
Draw $\nullstates{j}\sim\mu_{0,\perp}$ independently, and evaluate $\rho_{Y|X}\big(y\mid x(\theta_\tau,\nullstates{j})\big)$\;
}
\KwRet{$(\theta_\tau^{},\nullstates{1:\complementN},I)$}\;
}
\BlankLine
\Fn(\tcp*[h]{invariant for $\mu^y$}){\LiftedUpdate{$x$}}{
$(\theta_\tau^{},\nullstates{1:\complementN},I)\leftarrow$ \Lift{$x$}\;
$(\theta_\tau^{},\nullstates{1:\complementN})\leftarrow$ \PseudoMarginal{$\theta_\tau,\nullstates{1:\complementN}$}\tcp*[f]{the index is discarded}\;
\KwRet{\Project{$\theta_\tau^{},\nullstates{1:\complementN}$}}\;
}
\end{algorithm}

Proposition~\ref{prop:sampling_index_target} also shows how to generate an indexed ensemble from a single posterior sample. Given a current state $x=x(\theta_\tau,\theta_\perp)$ that follows the posterior $\mu^y$, we can place its complement variable $\theta_\perp$ at a uniformly drawn index of the ensemble $\nullstates{1:\complementN}$ and fill the other members with independent complementary prior draws. This gives an indexed extended state $(\theta_\tau^{},\nullstates{1:\complementN},i)$ that follows the indexed ensemble distribution $\overline\pi_{\complementN}^y$ in~\eqref{eq:sampling_pm_index_target}. 
Keeping the current state among fresh draws in this way follows the underlying principle of particle Gibbs~\citep{andrieu2010particle}. 
Discarding the index (which is a marginalization operation) leaves the extended state following the ensemble distribution $\pi_{\complementN}^y$ in~\eqref{eq:sampling_pm_target}. One step of Algorithm~\ref{alg:sampling_pm} thus maps the ensemble to a new one that still follows $\pi_{\complementN}^y$,
so that selecting a member randomly according to~\eqref{eq:sampling_particle_weights} gives a new posterior sample (cf. \Project in Algorithm~\ref{alg:sampling_lift_project}). This is summarized by the functions \Lift and \LiftedUpdate in Algorithm~\ref{alg:sampling_lift_project}. The function \LiftedUpdate maps a state to a state and preserves $\mu^y$. It requires $2\complementN-1$ likelihood evaluations per step, all of which can be performed in parallel, as the complement variables of the lift can be drawn before any likelihood is evaluated.
Compared with \EnsembleUpdate, it refreshes the current sample-averaged profile at every step, which reduces the risk of the chain getting stuck at an unusually large value of the sample-averaged profile.
Moreover, the feature map can be changed between steps as the algorithm acts on single states. This makes it useful for the adaptive algorithms of Section~\ref{sec:sampling_adaptive}.

\paragraph{Comparison with the ideal marginal chain.}
We compare the pseudo-marginal update of Algorithm~\ref{alg:sampling_pm} with the ideal Metropolis--Hastings chain targeting the marginal feature posterior.
Here we consider the pseudo-marginal update without the surrogate and let both MCMC kernels use the same feature proposal $Q_\tau$. 
Recall that the ideal marginal chain has the acceptance probability $A_\star$ defined in~\eqref{eq:sampling_ideal_accept}. We aim to compare the acceptance rate of the pseudo-marginal update, $\E[A_\mathrm{PM}]$, with the ideal one, $\E[A_\star]$.

\begin{theorem}[Pseudo-marginal comparisons]\label{thm:sampling_pm_performance}
Suppose the feature proposal $Q_\tau$ does not depend on the complement variables, and $Q_\perp$ is reversible with respect to $\mu_{0,\perp}$. Then, at stationarity, the acceptance rates of Algorithm~\ref{alg:sampling_pm} (without the surrogate) and of the ideal chain satisfy
\begin{equation}\label{eq:sampling_pm_accept_bound}
0\leq\E\big[A_\star\big]-\E\big[A_\mathrm{PM}\big] \leq 2\sqrt{e_\mathrm{var}}.
\end{equation}
If the likelihood is bounded, $\rho_{Y|X}(y\mid x)\leq C_{\psi,y}$, as implied by condition~(L1) of Assumption~\ref{ass:observation_assumption}, the gap between the acceptance rates also satisfies
\begin{equation}\label{eq:sampling_pm_accept_N}
\E\big[A_\star\big]-\E\big[A_\mathrm{PM}\big]\leq2\sqrt{\frac{C_{\psi,y}\,e_\mathrm{var}}{\complementN\rho_Y(y)}}.
\end{equation}
\end{theorem}

\begin{proof}
When the current feature state follows $\mu_\tau^y$, denote the joint density of a pair of current and proposed states $(\theta_\tau,\theta_\tau')$ of the ideal chain by
\[
k_\star(\theta_\tau,\theta_\tau')=\frac{\alikekl^y(\theta_\tau)\,\rho_{0,\tau}(\theta_\tau)}{\rho_Y(y)}\,Q_\tau(\theta_\tau'\mid\theta_\tau),
\]
and its reverse by $k_\star(\theta_\tau',\theta_\tau)$. For brevity, we use the shorthand notation $k = k_\star(\theta_\tau,\theta_\tau')$ and $k' = k_\star(\theta_\tau',\theta_\tau)$. 
The ideal chain accepts the proposal with probability $A_\star=\min\{k, k'\} / k$,
% \[
% A_\star(\theta_\tau,\theta_\tau')=\frac{\min\{k_\star(\theta_\tau,\theta_\tau'), k_\star(\theta_\tau',\theta_\tau) \}}{k_\star(\theta_\tau,\theta_\tau')},
% \]
so that its acceptance rate at stationarity is
\[
\E\big[A_\star\big]=\int\min\{k, k'\}\,\d\theta_\tau^{}\,\d\theta_\tau'.
\]
% \[
% \E\big[A_\star\big]=\int\min\{k_\star (\theta_\tau,\theta_\tau'), k_\star(\theta_\tau',\theta_\tau) \}\,\d\theta_\tau^{}\,\d\theta_\tau'.
% \]
For the pseudo-marginal update, we introduce the normalized sample-averaged profiles of the current and the proposed extended states,
\[
W_{\complementN} = \frac{\mcalikekl^{\,y}\big(\theta_\tau;\nullstates{1:\complementN}\big)}{\alikekl^y(\theta_\tau)},
\qquad 
W_{\smash{\complementN}}' = \frac{\mcalikekl^{\,y}\big(\theta_\tau';\nullstatesp{1:\complementN}\big)}{\alikekl^y(\theta_\tau')}.
\]
We also introduce the joint distribution of a pair of current and proposed complement ensembles $(\nullstates{1:\complementN},\nullstatesp{1:\complementN})$, in which the current ensemble follows the product of complementary priors and each member is proposed by $Q_\perp$,
\[
\Gamma\big(\d\nullstates{1:\complementN},\d\nullstatesp{1:\complementN}\big)=\prod_{i=1}^{\complementN}\mu_{0,\perp}\big(\d\nullstates{i}\big)\,Q_\perp\big(\d\nullstatesp{i}\mid\nullstates{i}\big).
\]
Since $Q_\perp$ is reversible with respect to $\mu_{0,\perp}$, the distribution $\Gamma$ is symmetric and both of its marginals are the product of complementary priors. Thus, we have $\E_\Gamma[W_{\complementN}]=\E_\Gamma[W_{\smash{\complementN}}']=1$ by the unbiasedness of the sample-averaged profile.
By the definition of the ensemble distribution~\eqref{eq:sampling_pm_target}, a pair of current and proposed extended states at stationarity has the law
\[
\big(k\,W_{\complementN}\,\d\theta_\tau\,\d\theta_\tau'\big)\,\Gamma\big(\d\nullstates{1:\complementN},\d\nullstatesp{1:\complementN}\big),
\]
and, by the symmetry of $\Gamma$, its reverse has the law 
\[
\big(k'\,W_{\smash{\complementN}}'\,\d\theta_\tau\,\d\theta_\tau'\big)\,\Gamma\big(\d\nullstates{1:\complementN},\d\nullstatesp{1:\complementN}\big).
\] 
The acceptance rate of Algorithm~\ref{alg:sampling_pm} at stationarity is therefore
\begin{align*}
\E\!\big[A_\mathrm{PM}\big] & = \int\!\!\E_\Gamma\!\!\big[\min\{kW_{\complementN}^{},k'W_{\smash{\complementN}}'\}\big]\,\d\theta_\tau\d\theta_\tau' 
 \leq \int\!\! \min\{k,k'\}\,\d\theta_\tau\d\theta_\tau' = \E\!\big[A_\star\big],
\end{align*}
where the inequality follows from $\E_\Gamma[W_{\complementN}]=\E_\Gamma[W_{\smash{\complementN}}']=1$ and Jensen's inequality for the minimum. 
Since
\(
\min\{kW_{\complementN},\,k'W_{\smash{\complementN}}'\}\ \ge\ \min\{k,k'\}\,\min\{W_{\complementN},W_{\smash{\complementN}}'\}
\)
and $\min\{s,t\}=\frac12(s+t-|s-t|)$, we have 
\begin{align}
\min\{k,k'\} - \E_\Gamma\!\big[\min\{kW_{\complementN}^{},k'W_{\smash{\complementN}}'\}\big] \hspace{-0.325\textwidth} & \nonumber \\
& \leq  \min\{k,k'\}\Big( 1 - \frac12\E_\Gamma\!\big[W_{\complementN} + W_{\smash{\complementN}}' - |W_{\complementN} - W_{\smash{\complementN}}'|\big]\Big) \nonumber \\
& = \min\{k,k'\} \,\frac12\E_\Gamma\!\big[|W_{\complementN} - W_{\smash{\complementN}}'|\big].\label{eq:proposal_corr}
\end{align}
Applying the triangle inequality $|W_{\complementN}-W_{\smash{\complementN}}'|\leq|W_{\complementN}-1|+|W_{\smash{\complementN}}'-1|$, together with $\min\{k,k'\}(a + b)\leq k a + k' b$, gives
\begin{align*}
\E\big[A_\star\big]-\E\big[A_\mathrm{PM}\big]
& \leq\frac12\int\Big(k\E_\Gamma\big[|W_{\complementN}-1|\big]+k'\E_\Gamma\big[|W_{\smash{\complementN}}'-1|\big]\Big)\,\d\theta_\tau\,\d\theta_\tau' \\
& = \int\E_{\mu_{0,\perp}^{\otimes \complementN}}\big[|W_{\complementN}-1|\big]\,\mu_\tau^y(\d\theta_\tau),
\end{align*}
where the equality follows from the fact that $W_{\complementN}$ and $W_{\smash{\complementN}}'$ depend only on their own features and complement ensembles.

To prove~\eqref{eq:sampling_pm_accept_bound}, we recall that the density of the conditional posterior with respect to the conditional prior is
\[
R^y(x;\theta_\tau) = \rho_{Y|X}(y\mid x) \big/ \alikekl^y(\theta_\tau).
\]
Note that $W_{\complementN}$ is the sample average of  $R^y$ over $\complementN$ independent conditional prior draws. The triangle inequality then gives 
\[
\E_{\mu_{0,\perp}^{\otimes \complementN}}\big[|W_{\complementN}-1|\big]\leq\int\!\!|R^y(\cdot;\theta_\tau)-1|\,\d\mu_0(\cdot\mid\theta_\tau) = 2 \mathcal D_{\mathrm{TV}}(\mu^y(\cdot \mid\theta_\tau) , \mu_0(\cdot \mid\theta_\tau) ).
\]
Applying  Le Cam's inequality~\eqref{eq:lecam} and the conditional variance identity~\eqref{eq:hellinger_KL_profile_difference}, we have
\[
\E_{\mu_{0,\perp}^{\otimes \complementN}}\big[|W_{\complementN}-1|\big] \leq 2\sqrt{1- \alikeh^y(\theta_\tau) / \alikekl^y(\theta_\tau)}.
\]
Integrating over $\mu_\tau^y$ and applying Jensen's inequality and the definition of the expected conditional variance $e_\mathrm{var}$, we obtain~\eqref{eq:sampling_pm_accept_bound}.
To prove~\eqref{eq:sampling_pm_accept_N}, the independence of the draws within a complement ensemble gives
\[
\E_{\mu_{0,\perp}^{\otimes \complementN}}\big[|W_{\complementN}-1|\big]
\leq\Var\big(W_{\complementN}\big)^{1/2}
=\frac{\Var_{X\sim\mu_0}\big(\rho_{Y|X}(y\mid X)\mid\varphi(X)=\theta_\tau\big)^{1/2}}{\sqrt{\complementN}\,\alikekl^y(\theta_\tau)},
\]
and thus
\[
\int\E_{\mu_{0,\perp}^{\otimes \complementN}}\big[|W_{\complementN}-1|\big]\,\mu_\tau^y(\d\theta_\tau)\leq \frac{\int\Var_{X\sim\mu_0}\big(\rho_{Y|X}(y\mid X)\mid\varphi(X)=\theta_\tau\big)^{1/2}\,\mu_{0,\tau}(\d\theta_\tau)}{\rho_Y(y)\sqrt{\complementN}}.
\]
%Writing $Z=\rho_{Y|X}(y\mid X)^{1/2}$ and $\bar Z = \E_{\mu_0}[Z\mid\theta_\tau]$, we have
Writing $z(x)=\rho_{Y|X}(y\mid x)^{1/2}$ and $\bar z = \E_{\mu_0}[z\mid\theta_\tau]$, we have
\begin{align*}
\Var_{\mu_0}\big(Z^2\mid\theta_\tau\big)
& \leq\E_{\mu_0}\big[\big(Z^2-\bar Z{}^2\big)^2\,\big|\,\theta_\tau\big] \\
& = \E_{\mu_0}\big[\big(Z-\bar Z\big)^2\big(Z+\bar Z\big)^2\,\big|\,\theta_\tau\big] 
 \leq 4 \,C_{\psi,y}\Var_{\mu_0}\big(Z\mid\theta_\tau\big),
\end{align*}
where the last inequality follows from $(Z+\bar Z)^2 \leq 4\,C_{\psi,y}$. Applying Jensen's inequality and the definition of $e_\mathrm{var}$, we obtain~\eqref{eq:sampling_pm_accept_N}.
\end{proof}

The comparison of the acceptance rates in the proof of Theorem~\ref{thm:sampling_pm_performance} follows the analysis of~\citet[Proposition~4.4]{cui2022prior}, which is based on~\citet{andrieu2015convergence}. Its upper bound compares $W_{\complementN}$ and $W_{\smash{\complementN}}'$ with their mean separately, and thus ignores the correlation between the current and the proposed ensembles. It is possible to use the inequality~\eqref{eq:proposal_corr} directly, so that a positive correlation between $W_{\complementN}$ and $W_{\smash{\complementN}}'$ (induced by the generalized pCN proposal) may further reduce the gap between the acceptance rates.

\subsubsection{Adaptive construction of the feature map}\label{sec:sampling_adaptive}

\SetKwFunction{AdaptiveMCMC}{AdaptiveMCMC}
\SetKwFunction{SMC}{SMC}
\SetKwFunction{Update}{Update}

The MCMC transition kernels introduced above use a fixed feature map and a fixed surrogate. In practice, the diagnostic matrix $\diagnostic(y)$ is a posterior expectation, so that the feature map has to be built adaptively during posterior sampling. To accomplish this, we discuss two strategies: adaptive MCMC, which refines the feature map along a single Markov chain, and SMC, which refines it along a sequence of tempered posteriors.
Both strategies need an MCMC kernel to update the states. We encapsulate any of the kernels \JointUpdate, \DelayedAcceptance, \GibbsUpdate, and \LiftedUpdate in a generic function \Update.
Since these kernels operate on the original parameter space $\mathcal X$, the feature map and the surrogate can be changed between iterations without converting the state.
The kernel \EnsembleUpdate can also be included in this encapsulation. However, the extended state of \EnsembleUpdate depends on the fibers of the current feature map, so that it has to be projected and lifted again whenever the feature map changes.

\paragraph{Adaptive MCMC.}
Algorithm~\ref{alg:sampling_adaptive} updates the feature map at the end of each adaptation window. Within a window, the feature map and the surrogate are fixed, so that the chain is a standard MCMC chain with one of the kernels introduced above. 
At the end of each window, the gradients of the negative log-likelihood $\psi$ collected along the chain update the estimate of the diagnostic matrix $\diagnostic(y)$, from which a new feature map is obtained and the surrogate is rebuilt. 

For very high-dimensional problems, storing the full diagnostic matrix $\widehat\diagnostic(y)$ is often infeasible. Its leading generalized eigenvectors with respect to $\precmat_{\smash{0}}$ can, however, be computed without forming the $d\times d$ matrix.
Writing $\widehat\diagnostic(y)=\frac1N\matG\matG^\top$ with the gradient matrix $\matG=[\nabla\psi(X^{(1)};y),\ldots,\nabla\psi(X^{(N)};y)]\in\mathbb R^{d\times N}$, the generalized eigenvectors are given by $u_k=\precmat_{\smash{0}}^{-1/2}v_k$, where $v_k$ are the left singular vectors of the thin singular value decomposition of $\precmat_{\smash{0}}^{-1/2}\matG$. Alternatively, they can be computed by a Lanczos or randomized eigensolver that only applies $\matG$ and $\matG^\top$ and solves linear systems with $\precmat_{\smash{0}}$~\citep{halko2011finding,martinsson2020randomized}.
When the gradients arrive sequentially, as in Algorithm~\ref{alg:sampling_adaptive}, the decomposition can be updated incrementally with a low-rank truncation~\citep{cui2016dimension}, so that the memory cost scales linearly in $d$ and linearly in the number of stored eigenvectors.

\begin{algorithm}[tbp]
\small
\caption{Adaptive MCMC with likelihood-informed kernels}\label{alg:sampling_adaptive}
\Fn(\tcp*[h]{$L$ windows of length $J$}){\AdaptiveMCMC{$x,\varphi$}}{
Set $\widehat\diagnostic(y)\leftarrow0$ and $N\leftarrow0$\;
\For{$w=1,\ldots,L$}{
\For{$j=1,\ldots,J$}{
$x\leftarrow$ \Update{$x$}\tcp*[f]{run MCMC with current $\varphi$ and surrogate}\;
Record the state $x$\;
Update $\widehat\diagnostic(y)\leftarrow\frac{N}{N+1}\,\widehat\diagnostic(y)+\frac1{N+1}\,\nabla\psi(x;y)^{\otimes2}$ and $N\leftarrow N+1$\;
}
Recompute the feature map $\varphi$ from $\widehat\diagnostic(y)$, and rebuild the surrogate $\sualike^y$\;
}
\KwRet{the recorded chain and $\varphi$}\;
}
\end{algorithm}

Within each adaptation window, the feature map is fixed, so that the chain evolves by an MCMC kernel that preserves the posterior $\mu^y$. If the adaptation is stopped after finitely many windows, the chain after the last adaptation is a standard MCMC chain, and its samples can be used for estimation with the usual MCMC convergence guarantees. If the adaptation continues indefinitely, the overall chain is no longer a time-homogeneous Markov chain, and its convergence requires additional conditions such as diminishing adaptation~\citep{haario2001adaptive,atchade2005adaptive,andrieu2006ergodicity,roberts2007coupling,andrieu2008tutorial}.
Although the changes of the running estimate $\widehat\diagnostic(y)$ between adaptation windows decrease as $O(J/N)$, diminishing adaptation additionally requires the resulting transition kernels to depend continuously on the feature map and the surrogate, which requires further analysis. In practice, stopping the adaptation after finitely many adaptation windows avoids these complications.

\paragraph{Sequential Monte Carlo.}
Instead of running a single chain with a possibly large number of burn-in steps, we can also move a sample set $\fullstates{1:N}$ from the prior to the posterior through a sequence of tempered posteriors
\[
\mu_\beta^y(\d x)\propto\rho_{Y|X}(y\mid x)^\beta\,\mu_0(\d x),\qquad 0=\beta_0<\beta_1<\cdots<\beta_L=1,
\]
using SMC~\citep{delmoral2006sequential}. Starting from a sample set that follows the current tempered posterior $\mu_{\beta_{\ell}}^y$, each SMC iteration consists of two steps.
In the \emph{reweighting step}, each member of the sample set $\fullstates{1:N}$ receives the normalized weight
\[
w_j\propto\rho_{Y|X}\big(y\mid\fullstates{j}\big)^{\beta_{\ell+1}-\beta_{\ell}},
\]
so that the weighted sample set $(\fullstates{1:N},w_{1:N})$ approximates the next tempered posterior $\mu_{\beta_{\ell+1}}^y$. The next temperature $\beta_{\ell+1}$ is chosen adaptively such that the effective sample size
\[
\operatorname{ESS}=\frac{\big(\sum_{j=1}^N w_j\big)^2}{\sum_{j=1}^N w_j^2}=\frac1{\sum_{j=1}^N w_j^2}
\]
equals a prescribed threshold, or $\beta_{\ell+1}=1$ if the threshold is not reached. The sample set is then resampled according to the weights, which gives an unweighted sample set that approximately follows the next tempered posterior $\mu_{\beta_{\ell+1}}^y$.

In the \emph{mutation step}, each member of the resampled set $\fullstates{1:N}$ is moved by $J$ steps of an MCMC transition kernel that preserves $\mu_{\beta_{\ell+1}}^y$, which restores the sample diversity lost in the resampling step. Any of the transition kernels introduced above can be used, by replacing the likelihood $\rho_{Y|X}(y\mid x)$ with its tempered version $\rho_{Y|X}(y\mid x)^{\beta_{\ell+1}}$.
The MCMC updates of different members can be performed in parallel.
The analysis of the feature maps and the MCMC kernels discussed so far applies directly to each tempered posterior. In particular, the feature map at temperature $\beta_{\ell+1}$ is identified from the tempered diagnostic matrix
\[
\diagnostic_{\beta}(y)=\E_{X\sim\mu^y_\beta}\big[\nabla\psi(X;y)^{\otimes2}\big],
\]
which can be estimated from the weighted sample set before resampling, at no additional cost in likelihood evaluations. The resulting procedure is summarized in Algorithm~\ref{alg:sampling_smc}.

\begin{algorithm}[tbp]
\small
\caption{Sequential Monte Carlo with likelihood-informed kernels}\label{alg:sampling_smc}
\Fn(\tcp*[h]{sample set $\fullstates{1:N}$ drawn from $\mu_0$}){\SMC{$\fullstates{1:N}$}}{
Set $\ell\leftarrow0$ and $\beta_0\leftarrow0$\;
\While{$\beta_{\ell}<1$}{
\tcp{reweighting}
Choose $\beta_{\ell+1}\in(\beta_{\ell},1]$ such that $\operatorname{ESS}$ of the normalized weights $w_j \propto$ $\rho_{Y|X}(y\mid\fullstates{j})^{\beta_{\ell+1}-\beta_{\ell}}$ equals the threshold, or $\beta_{\ell+1}\!=\!1$ if it is not reached\;
Estimate $\diagnostic_{\beta_{\ell+1}}(y)$ by $\sum_{j=1}^N w_j\,\nabla\psi(\fullstates{j};y)^{\otimes2}$, recompute the feature map $\varphi$, and rebuild the surrogate $\sualike^y$ for the tempered likelihood $\rho_{Y|X}^{\beta_{\ell+1}}$\;
Resample $\fullstates{1:N}$ according to the weights $w_{1:N}$\;
\tcp{mutation}
\For{$i=1,\ldots,N$, in parallel}{
Apply $J$ steps of $\fullstates{i}\leftarrow$ \Update{$\fullstates{i}$} targeting $\mu_{\beta_{\ell+1}}^y$\;
}
Set $\ell\leftarrow \ell+1$\;
}
\KwRet{$\fullstates{1:N}$ and $\varphi$}\;
}
\end{algorithm}

\paragraph{Multilevel and multi-fidelity methods.}
The delayed acceptance in Algorithm~\ref{alg:sampling_da} is a direct use of a single surrogate. It reduces the number of full likelihood evaluations, but it is not designed to reduce the variance of posterior estimators, including the estimator of the diagnostic matrix $\diagnostic(y)$.
More sophisticated samplers can exploit a hierarchy of discretizations or models to accelerate both the sampling and the estimation of the feature maps.
The multilevel MCMC of~\citet{dodwell2015hierarchical} defines feature maps on each level by truncated Karhunen--Lo\`eve expansions, with more modes on finer levels. The proposal on each level takes the coarse modes from the coarser-level chain and updates only the additional fine modes.
\citet{beskos2018multilevel} and~\citet{cui2024multilevel} replace these prior-based feature maps by likelihood-informed ones.
Within multilevel sequential Monte Carlo, \citet{beskos2018multilevel} identify the feature maps from the leading eigenvectors of the estimated posterior covariance preconditioned by the prior precision, so that no gradients are needed.
In~\citet{cui2024multilevel}, the subspace computed on a coarse level is lifted to the next finer level and enriched only by fine-scale directions. Since the data-informed directions are often well resolved on coarse discretizations, most directions are computed with inexpensive coarse models. The proposal on each level then takes the coarse-scale feature coordinates from the coarser level and draws the fine-scale ones conditionally.
These hierarchies can be further combined with multilevel delayed acceptance~\citep{lykkegaard2023multilevel}, which nests delayed-acceptance proposals over the levels and yields multilevel Monte Carlo estimators with reduced variance.
Hierarchies of tempered posteriors can be exploited similarly. \citet{bouillon2026likelihood} integrate the tempered diagnostic matrices of Section~\ref{sec:sampling_adaptive} over the tempering sequence, so that all model evaluations along the sequence contribute to the estimate. They also train an emulator in the feature coordinates for sampling.

\subsection{Dimensional improvement for Gaussian priors}\label{sec:dimensional}

For nonlinear inverse problems equipped with a Gaussian prior $\mu_0=\mathcal N(0,\precmat_{\smash{0}}^{-1})$, we can sharpen the bound in Theorem~\ref{thm:nonlinear_KL_bound} using the dimensional improvement of the LSI \cite{Dembo_1990,Bakry_Ledoux_2006}.

\begin{proposition}[Gaussian dimensional LSI]\label{prop:dimLSI_sec4}
Let $\mu=\mathcal N(0,\matI_d)$ be the standard Gaussian measure on $\mathbb R^d$. Consider a probability measure $\mu'\ll\mu$ with sufficiently smooth density $g=\d\mu'/\d\mu$. Denote the mean, second moment and covariance of $\mu'$ by
\[
\vecm(\mu') = \E_{X\sim\mu'}[X],
\qquad  \matS(\mu') = \int_{\mathbb R^d}x^{\otimes2}\,\d\mu',
\qquad  \covmat(\mu') = \matS(\mu') - \vecm(\mu')^{\otimes 2},
\]
and denote the Fisher information of the measure $\mu'$, that is, the second moment of the gradient $\nabla \log g - x$ of its log-Lebesgue density, by
\[
\fisher(\mu') = \int_{\mathbb R^d} (\nabla \log g - x)^{\otimes 2} \mu'(\d x).
\]
Then the KL divergence of $\mu'$ from $\mu$ satisfies
\begin{align}
\dkl(\mu' \,\|\, \mu ) & \leq \frac12 \Big( \trace\big( \matS(\mu') - \matI_d \big) + \log\det \fisher(\mu') \Big), \label{eq:dimLSI_original_ub}\\
\dkl(\mu' \,\|\, \mu ) & \geq \frac12\Big( \trace\big( \matS(\mu') - \matI_d \big) -  \log\det \covmat(\mu') \Big). \label{eq:dimLSI_original_lb}
\end{align}
Equality in both bounds is attained if $\mu'$ is a nondegenerate Gaussian measure.
\end{proposition}

Since $\dkl(\mu' \,\|\, \mu ) = \Ent_{\mu}(g)$ for a normalized density function $g$, the above proposition can be shown using the original dimensional Gaussian LSI; see Proposition~\ref{prop:dimLSI} for details.
\citet{li2024sharp} applied the above inequality to sharpen the bound on the dimension reduction error and to derive feature selection methods beyond the generalized eigendecomposition of the score-based diagnostic matrix $\diagnostic(y)$. 
However, identifying the bound-optimal feature map then relies on an accurate estimate of the posterior second moment, which is a full-rank matrix that includes the prior variability and is difficult to estimate in high dimensions. 
We therefore express the bound in an alternative form that involves only posterior expectations of the gradient and the Hessian of the negative log-likelihood. This sharpens the error estimate of Theorem~\ref{thm:nonlinear_KL_bound}, and also leads to other forms of approximate posteriors.

\subsubsection{Stein's identities and Hessian-based feature selection}

\begin{lemma}[Stein's identities]\label{lem:stein_identities}
Let $\mu=\mathcal N(0,\matI_d)$ and $\mu'\ll\mu$ be as in Proposition~\ref{prop:dimLSI_sec4}, and suppose that $g=\d\mu'/\d\mu$ is positive, twice continuously differentiable, and has vanishing boundary terms under Gaussian integration by parts. Suppose further that the matrices
\[
\matH(\mu')=\int_{\mathbb R^d}(\nabla\log g)^{\otimes2}\,\d\mu',
\qquad
\matK(\mu')=-\int_{\mathbb R^d}\nabla^2\log g\,\d\mu'
\]
are finite, and let $\covmat_{g}(\mu') = \matH(\mu') - \big(\E_{\mu'}[\nabla \log g]\big)^{\otimes 2}$ be the covariance of $\nabla \log g$ under $\mu'$. We then have
\begin{equation}\label{eq:stein_identities_std}
\begin{aligned}
\vecm(\mu') & = \E_{\mu'}[\nabla\log g],
& \fisher(\mu') & =\matI_d + \matK(\mu'), \\
\matS(\mu') & = \matI_d + \matH(\mu')-\matK(\mu'), \qquad
& \covmat(\mu')& =\matI_d + \covmat_g(\mu')-\matK(\mu'),
\end{aligned}
\end{equation}
and the matrix $\matI_d+\matK(\mu')$ is positive definite.
\end{lemma}

\begin{proof}
We use Stein's lemma~\cite{stein1981estimation}, $\E_{X \sim \mu}[X h(X) ] = \E_{X\sim\mu}[\nabla h(X)]$, which holds for any sufficiently smooth $h$ with vanishing boundary terms under Gaussian integration by parts.
With the test function $g(x)$, it gives
\[
\vecm(\mu')= \E_{X\sim\mu}[ X g(X) ] = \E_{X\sim\mu}[\nabla g(X)]=\E_{X\sim\mu'}[\nabla\log g (X)].
\]
With the test function $g(x) x_j$ for $j = 1, \ldots, d$, Stein's lemma gives
\begin{equation*}
\matS(\mu')= \E_{X\sim\mu} \left[ X \otimes \big(g(X) X\big) \right] = \E_{X\sim\mu} \left[ \nabla g (X) \otimes X \right] + \matI_d.
\end{equation*}
Using the test function $[\nabla g]_j$ and the identity $\nabla g = g\,\nabla \log g$, we then obtain
\[
\E_{X\sim\mu} \left[ \nabla g (X) \otimes X \right]  = \matH(\mu') - \matK(\mu'),
\]
and therefore $\matS(\mu')-\matI_d=\matH(\mu')-\matK(\mu')$.
As a consequence,
\begin{align*}
\fisher(\mu') & = \matH(\mu')-2\big(\matS(\mu')-\matI_d\big)+\matS(\mu')=\matI_d+\matK(\mu'),\\
\covmat(\mu') & = \matS(\mu')-\vecm(\mu')^{\otimes2}=\matI_d+\covmat_g(\mu')-\matK(\mu').
\end{align*}
The matrix $\matI_d + \matK(\mu')=\fisher(\mu')$ is positive definite, since $\nabla \log g - x$ is the gradient of the log-Lebesgue density of $\mu'$. If its second moment vanishes along any direction, the density would be constant along that direction, which is a contradiction to its integrability.
\end{proof}

\begin{remark}\label{rem:dimLSI_hessian}
Under the assumptions of Lemma~\ref{lem:stein_identities}, substituting those Stein identities into Proposition~\ref{prop:dimLSI_sec4} gives the equivalent form of the dimensional LSI
\begin{align*}
\!\!\! \dkl(\mu' \,\|\, \mu )
&\leq \frac12 \Big[\! \trace\big(\matH(\mu')-\matK(\mu')\big) + \log\det\big(\matI_d + \matK(\mu') \big) \!\Big], \\
\!\!\! \dkl(\mu' \,\|\, \mu )
&\geq \frac12 \Big[\! \trace\big(\matH(\mu')-\matK(\mu')\big) - \log\det\big(\matI_d + \covmat_{g}(\mu') -\matK(\mu') \big) \!\Big]. 
\end{align*}
In comparison, the classical LSI~\eqref{eq:LSI_convex} bounds the KL divergence by
\(
\dkl(\mu' \,\|\, \mu ) \leq \frac12\trace\matH(\mu').
\)
The above dimensional upper bound reduces the classical bound by
\[
\frac12\big[\trace\matK(\mu')-\log\det\big(\matI_d + \matK(\mu') \big)\big] =\frac12\sum_{k=1}^d\big( z_k-\log(1+ z_k)\big)\geq0,
\]
where $ z_k>-1$ are the eigenvalues of $\matK(\mu')$.
\end{remark}

\begin{corollary}\label{cor:dimLSI_decomposition}\!\!\!\!\!\!
Under the assumptions of Lemma~\ref{lem:stein_identities}, let $\refmm'=\mathcal N(\vecm(\mu'),\covmat(\mu'))$ be the Gaussian measure that matches the first two moments of $\mu'$. Then every nondegenerate Gaussian measure $\nu$ on $\mathbb R^d$ satisfies
\begin{equation}\label{eq:dimLSI_decomposition}
\dkl(\mu'\,\|\,\nu)=\dkl(\mu'\,\|\,\refmm')+\dkl(\refmm'\,\|\,\nu),
\end{equation}
so that the moment-matching Gaussian $\refmm'$ is the KL-optimal Gaussian approximation of $\mu'$. 
For $\nu=\mu$, we have
\[
\dkl(\mu'\,\|\,\mu)=\dkl(\mu'\,\|\,\refmm')+\dkl(\refmm'\,\|\,\mu),
\]
where the divergence $\dkl(\refmm'\,\|\,\mu)$ equals the lower bound in Proposition~\ref{prop:dimLSI_sec4}, and the KL divergence of $\mu'$ from $\refmm'$ satisfies
\begin{equation}\label{eq:non_gaussianity}
\dkl(\mu'\,\|\,\refmm')\leq\frac12\log\det\Big(\big(\matI_d+\covmat_g(\mu')-\matK(\mu')\big)\big(\matI_d+\matK(\mu')\big)\Big).
\end{equation}
Equality is attained if $\mu'$ is Gaussian.
\end{corollary}

\begin{proof}
For a nondegenerate Gaussian measure $\nu$, we have
\[
\dkl(\mu'\,\|\,\nu)-\dkl(\mu'\,\|\,\refmm')
=\E_{X\sim\mu'}\Big[\log\frac{\d\refmm'}{\d\nu}(X)\Big].
\]
Since $\refmm'$ and $\nu$ are Gaussian, the log-density ratio $\log(\d\refmm'/\d\nu)$ is a quadratic function, so that its expectation depends on the underlying measure only through its first two moments. Thus, the expectation over $\mu'$ can be replaced by the expectation over $\refmm'$, which gives $\dkl(\refmm'\,\|\,\nu)$ and hence the decomposition~\eqref{eq:dimLSI_decomposition}.
For $\nu=\mu$, the KL divergence between Gaussian measures gives
\[
\dkl(\refmm'\,\|\,\mu)=\frac12\Big[\trace\big(\matS(\mu')-\matI_d\big)-\log\det\covmat(\mu')\Big],
\]
which is the lower bound~\eqref{eq:dimLSI_original_lb} of the dimensional LSI. 
Since $\dkl(\mu'\,\|\,\refmm')$ is the difference between $\dkl(\mu'\,\|\,\mu)$ and $\dkl(\refmm'\,\|\,\mu)$, subtracting $\dkl(\refmm'\,\|\,\mu)$ from the upper bound~\eqref{eq:dimLSI_original_ub} and using $\covmat(\mu')=\matI_d+\covmat_g(\mu')-\matK(\mu')$ and $\fisher(\mu')=\matI_d+\matK(\mu')$ gives~\eqref{eq:non_gaussianity}. If $\mu'$ is Gaussian, both sides of~\eqref{eq:non_gaussianity} vanish, so that equality is attained.
\end{proof}

For inverse problems with a Gaussian prior, Stein's identities express the posterior mean and covariance through posterior expectations of the gradient and the Hessian of the negative log-likelihood, without requiring posterior moments of the parameter itself.

\begin{corollary}\label{cor:posterior_moments}
Suppose that the prior $\mu_0=\mathcal N(0,\precmat_{\smash{0}}^{-1})$ is Gaussian and that the negative log-likelihood $\psi(\cdot\,;y)$ is sufficiently smooth so that
\[
\diagnostic(y) = \E_{X\sim\mu^y}\big[(\nabla \psi(X; y))^{\otimes 2}\big],
\qquad
\matK(y) = \E_{X\sim\mu^y}\big[\nabla^2 \psi(X; y)\big],
\]
are finite. Denote by $\overline{\nabla \psi}(y) = \E_{X\sim\mu^y}[\nabla \psi(X; y)]$ the posterior expectation of the score function. Then the posterior mean $\vecm(y)$ and covariance $\covmat(y)$ satisfy
\begin{equation}\label{eq:posterior_moments}
\vecm(y)=-\precmat_{\smash{0}}^{-1}\,\overline{\nabla \psi}(y),
\qquad
\covmat(y)=\precmat_{\smash{0}}^{-1}\big(\precmat_{\smash{0}}+\diagnostic(y)-\matK(y)-\overline{\nabla \psi}(y)^{\otimes2}\big)\precmat_{\smash{0}}^{-1}.
\end{equation}
Furthermore, the Fisher information of the posterior satisfies
\begin{equation}\label{eq:stein_identities}
\fisher(\mu^y)=\E_{X\sim\mu^y}\big[\big(\nabla\psi(X;y)+\precmat_{\smash{0}} X\big)^{\otimes 2}\big]=\precmat_{\smash{0}}+\matK(y)\succeq\covmat(y)^{-1}.
\end{equation}
\end{corollary}

\begin{proof}
The posterior mean and covariance, as well as the equality part of~\eqref{eq:stein_identities}, follow from the Stein identities~\eqref{eq:stein_identities_std} together with the change of variables $z=\precmat_{\smash{0}}^{1/2}x$.
Denote by $p^y$ the Lebesgue density of $\mu^y$, so that its log-gradient is $\nabla\log p^y(x)=-(\nabla\psi(x;y)+\precmat_{\smash{0}}x)$. Integration by parts gives
\[
\begin{aligned}
\E_{X\sim\mu^y}\big[(X-\vecm(y))\big(\nabla\psi(X;y)+\precmat_{\smash{0}}X\big)^\top\big]
& = -\int_{\mathbb R^d}(x-\vecm(y))\,\nabla p^y(x)^\top\,\d x\\
& = \int_{\mathbb R^d}\matI_d\,p^y(x)\,\d x
=\matI_d,
\end{aligned}
\]
so that the Cauchy--Schwarz inequality gives $\precmat_{\smash{0}}+\matK(y)\succeq\covmat(y)^{-1}$.
\end{proof}

\begin{theorem} \label{thm:nonlinear_KL_bound_dim}
Suppose that the assumptions of Corollary~\ref{cor:posterior_moments} hold, and consider a linear feature map $\varphi(x) = \matV_m^\top x$ defined by a rank-$m$ matrix $\matV_m \in \mathbb R^{d\times m}$.
For a $\precmat_{\smash{0}}$-orthonormal basis $\matU_\perp$ of $\ker(\matV_m^\top)$, we denote the posterior mean and covariance of the complement coordinates $\matU_\perp^\top\precmat_{\smash{0}}X$, and the corresponding block of the Fisher information of the posterior, by
\begin{equation}\label{eq:complement_moments}
\vecm_\perp=-\matU_\perp^\top\overline{\nabla \psi}(y),
\quad
\covmat_\perp=\matU_\perp^\top\precmat_{\smash{0}}\covmat(y)\precmat_{\smash{0}}\matU_\perp,
\quad
\fisher_\perp=\matU_\perp^\top\big(\precmat_{\smash{0}}+\matK(y)\big)\matU_\perp.
\end{equation}
Then the approximate posterior $\apostkl{\varphi}^y$ satisfies
\begin{equation}\label{eq:nonlinear_KL_bound_dim}
\mathcal R_-(\varphi)
\leq \dkl\big(\mu^y\,\big\|\,\apostkl{\varphi}^y\big)
\leq \mathcal R_+(\varphi),
\end{equation}
where
\[
\mathcal R_-(\varphi)=\dkl\big(\mathcal N(\vecm_\perp,\covmat_\perp)\,\big\|\,\mathcal N(0,\matI_{d-m})\big),
\quad
\mathcal R_+(\varphi)=\mathcal R_-(\varphi)+\frac12\log\det\big(\covmat_\perp\fisher_\perp\big).
\]
Equality holds in the upper bound if each conditional posterior $\mu^y(\cdot\mid\theta_\tau)$ is Gaussian with a covariance independent of $\theta_\tau$, and in the lower bound if, in addition, its conditional mean is independent of $\theta_\tau$.
\end{theorem}

As in Corollary~\ref{cor:dimLSI_decomposition}, the lower bound $\mathcal R_-(\varphi)$ is the KL divergence of the moment-matching Gaussian approximation of the posterior marginal of the complement coordinates from their prior, and the difference $\mathcal R_+(\varphi)-\mathcal R_-(\varphi)$ bounds the remaining error beyond the moment-matching Gaussian approximation.

\begin{proof}
The expression of the posterior mean and covariance of $\matU_\perp^\top\precmat_{\smash{0}}X$ in~\eqref{eq:complement_moments} follows from Corollary~\ref{cor:posterior_moments}.
We use the feature coordinates of Example~\ref{ex:separating_gaussian}, so that $\Theta_\tau=\matV_m^\top X$, $\Theta_\perp=\matU_\perp^\top\precmat_{\smash{0}}X$, and $X=\matU_m\Theta_\tau+\matU_\perp\Theta_\perp$. In these coordinates, the conditional prior on each fiber is $\mathcal N(0,\matI_{d-m})$ and is independent of $\Theta_\tau$. 
Denote by $\mu^y(\cdot\mid\theta_\tau)$ the conditional posterior of $\Theta_\perp$ given $\Theta_\tau=\theta_\tau$.
By Lemma~\ref{lem:KL_optimal_profile}, the KL-optimal approximate posterior satisfies
\begin{equation}\label{eq:conditional_kl}
\dkl\big(\mu^y\,\big\|\,\apostkl{\varphi}^y\big)
= \int_{\varphi(\mathcal X)}
\dkl\big(\mu^y(\cdot\mid\theta_\tau)\,\big\|\,\mathcal N(0,\matI_{d-m})\big)
\,\mu_\tau^y(\d\theta_\tau).
\end{equation}

For each $\theta_\tau$, denote by $\matS_{\perp\mid\tau}(\theta_\tau)$, $\covmat_{\perp\mid\tau}(\theta_\tau)$ and $\fisher_{\perp\mid\tau}(\theta_\tau)$ the second moment, the covariance and the Fisher information of the conditional posterior $\mu^y(\cdot\mid\theta_\tau)$.
The law of total covariance gives
\[
\int_{\varphi(\mathcal X)}\!\!\!\!\covmat_{\perp\mid\tau}(\theta_\tau)\,\mu_\tau^y(\d\theta_\tau)
=\covmat_\perp-\Cov_{\mu_\tau^y}\big(\E_{X\sim\mu^y}[\Theta_\perp\mid\Theta_\tau]\big)
\preceq\covmat_\perp.
\]
The second moment and the Fisher information of $\mu^y(\cdot\mid\theta_\tau)$ satisfy
\[
\int_{\varphi(\mathcal X)}\!\!\!\!\matS_{\perp\mid\tau}(\theta_\tau)\,\mu_\tau^y(\d\theta_\tau)=\covmat_\perp+\vecm_\perp^{\otimes2},
\quad
\int_{\varphi(\mathcal X)}\!\!\!\!\fisher_{\perp\mid\tau}(\theta_\tau)\,\mu_\tau^y(\d\theta_\tau)=\matU_\perp^\top\fisher(\mu^y)\,\matU_\perp^{} =\fisher_\perp,
\]
where the latter follows from the fact that the log-Lebesgue density of $\mu^y(\cdot\mid\theta_\tau)$ has the gradient $-\matU_\perp^\top(\nabla\psi(x;y)+\precmat_{\smash{0}}x)$ at $x=\matU_m\theta_\tau+\matU_\perp\theta_\perp$.
Applying Proposition~\ref{prop:dimLSI_sec4} on each fiber and averaging over $\mu_\tau^y$, the trace terms give $\frac12[\trace\covmat_\perp+\|\vecm_\perp\|^2-(d-m)]$.

For the upper bound, the concavity of $\log\det$ and Jensen's inequality give 
\[
\int_{\varphi(\mathcal X)} \log\det\fisher_{\perp\mid\tau}(\theta_\tau)\,\mu_\tau^y(\d\theta_\tau)\leq\log\det\fisher_\perp, 
\]
so that, by the definition of $\mathcal R_+(\varphi)$, we have
\[
\dkl\big(\mu^y\,\big\|\,\apostkl{\varphi}^y\big)
\leq\frac12\Big[\trace\covmat_\perp+\|\vecm_\perp\|^2-(d-m)+\log\det\fisher_\perp\Big]
=\mathcal R_+(\varphi).
\]
Applying a similar argument to $\covmat_{\perp\mid\tau}(\theta_\tau)$, followed by the law of total covariance above and the monotonicity of $\log\det$ on positive definite matrices, we have 
\[
\int_{\varphi(\mathcal X)}\!\!\!\!\log\det\covmat_{\perp\mid\tau}(\theta_\tau)\,\mu_\tau^y(\d\theta_\tau)
\leq\log\det\bigg(\int_{\varphi(\mathcal X)}\!\!\!\!\covmat_{\perp\mid\tau}(\theta_\tau)\,\mu_\tau^y(\d\theta_\tau)\bigg)
\leq\log\det\covmat_\perp.
\]
This gives the lower bound 
\begin{equation}\label{eq:nonlinear_KL_bound_dim_lb}
\dkl\big(\mu^y\,\big\|\,\apostkl{\varphi}^y\big)
\geq\frac12\Big[\trace\covmat_\perp+\|\vecm_\perp\|^2-(d-m)-\log\det\covmat_\perp\Big]
=\mathcal R_-(\varphi),
\end{equation}
which is also the KL divergence $\dkl\big(\mathcal N(\vecm_\perp,\covmat_\perp)\,\big\|\,\mathcal N(0,\matI_{d-m})\big)$. 

If each conditional posterior is Gaussian with a covariance independent of $\theta_\tau$, then Proposition~\ref{prop:dimLSI_sec4} holds with equality on each fiber, and $\fisher_{\perp\mid\tau}(\theta_\tau)=\covmat_{\perp\mid\tau}(\theta_\tau)^{-1}$ is constant in $\theta_\tau$, so that Jensen's inequality also holds with equality in the upper bound. If, in addition, the conditional mean is independent of $\theta_\tau$, then $\covmat_{\perp\mid\tau}(\theta_\tau)=\covmat_\perp$ for every $\theta_\tau$, which gives equality in the lower bound.
\end{proof}

For linear-Gaussian inverse problems, each conditional posterior is Gaussian with a covariance independent of $\theta_\tau$, so the upper bound $\mathcal R_+(\varphi)$ equals the KL error for every linear feature map.
For the likelihood-informed feature map of Proposition~\ref{prop:post_approx}, the complement coordinates are, in addition, independent of the features under the posterior (cf.~Remark~\ref{rem:separation}), and both bounds coincide with the closed-form error~\eqref{eq:linear_KL_error}.
In contrast, the certificate of Theorem~\ref{thm:nonlinear_KL_bound} is not attained in this case unless the discarded eigenvalues vanish.

Using the expressions of the posterior moments and the Fisher information in Corollary~\ref{cor:posterior_moments}, the bounds of Theorem~\ref{thm:nonlinear_KL_bound_dim} can be expressed only through posterior expectations of the gradient and the Hessian of the negative log-likelihood.

\begin{corollary}[Hessian-form bounds]\label{cor:Rpm_diagnostic}\!\!\!\!
Under the assumptions of Theorem~\ref{thm:nonlinear_KL_bound_dim}, the bounds in~\eqref{eq:nonlinear_KL_bound_dim} can be expressed as
\begin{align}
\mathcal R_-(\varphi) & = \frac12\Big[ \trace\big(\matU_\perp^\top (\diagnostic(y) - \matK(y)) \matU_\perp^{} \big) \nonumber \\
& \qquad \qquad \;\;\, - \log\det\Big(\matI_{d-m} + \matU_\perp^\top \big(\diagnostic(y) - \overline{\nabla \psi}(y)^{\otimes 2}-  \matK(y) \big) \matU_\perp^{}\Big)\Big], \label{eq:Rm_diagnostic}\\
\mathcal R_+(\varphi) & = \frac12\Big[ \trace\big(\matU_\perp^\top (\diagnostic(y) - \matK(y)) \matU_\perp^{} \big) + \log\det\big( \matI_{d-m}  + \matU_\perp^\top \matK(y) \matU_\perp^{}\big)\Big].\label{eq:Rp_diagnostic}
\end{align}
\end{corollary}

\begin{remark}[Feature identification]
Unlike the residual $\mathcal R_{\precmat_{\smash{0}}^{-1}}(\matV_m,\diagnostic(y))$ of Theorem~\ref{thm:nonlinear_KL_bound}, the upper bound $\mathcal R_+(\varphi)$ combines a trace term and a log-determinant term, and its minimizer over feature maps is in general not given by an eigenvalue problem.
Let the feature matrix $\matV_m$ be normalized such that $\matV_m^\top\precmat_{\smash{0}}^{-1}\matV_m^{}=\matI_m$. Using the dual basis $\matU_m=\precmat_{\smash{0}}^{-1}\matV_m$, the upper bound can be split as
\[
\mathcal R_+(\varphi) = \frac12\Big[\trace\big(\precmat_{\smash{0}}^{-1}(\diagnostic(y)-\matK(y))\big)+\log\det\big(\matI_d+\precmat_{\smash{0}}^{-1}\matK(y)\big)\Big] - J_+(\matU_m),
\]
where 
\[
J_+(\matU_m) = \frac12\Big[\trace\big(\matU_m^\top(\diagnostic(y)-\matK(y))\matU_m\big)-\log\det\big(\matU_m^\top\precmat_{\smash{0}}\big(\precmat_{\smash{0}}+\matK(y)\big)^{-1}\precmat_{\smash{0}}\matU_m\big)\Big].
\]
Thus, identifying the bound-optimal feature map requires solving a nonconvex optimization problem 
\[
\max_{\matU_m^\top \precmat_{\smash{0}} \matU_m = \matI_m} J_+(\matU_m)
\]
by methods such as Riemannian optimization~\citep{absil2008optimization}. The leading generalized eigenspaces of either $\diagnostic(y)$ or $\matK(y)$ with respect to $\precmat_{\smash{0}}$ provide natural initializations.
\end{remark}

Previously, Lemma~\ref{lem:score_moments_LSI} shows that the fourth moment of the score $\nabla \psi$ under the posterior $\mu^y$ is finite, which ensures that $\diagnostic(y)$ is finite and is necessary for its Monte Carlo estimator to satisfy a central limit theorem.
The following lemma shows that the integrand of $\matK(y)$ also has finite second moments.

\begin{lemma}\label{lem:hessian_moments_LSI}
Suppose that conditions (M1), (M2), (L1) and (L2) of Assumption~\ref{ass:observation_assumption} hold and the prior $\mu_0$ is Gaussian. Then there exists a constant $C'$ such that
\begin{align*}
\E_{X\sim\mu^y}\Big[\big\|\nabla^2\psi(X;y)\big\|_{\precmat_{\smash{0}}\to\precmat_{\smash{0}}^{-1}}^2\Big] 
& = \E_{X\sim\mu^y}\Big[\big\|\precmat_{\smash{0}}^{-1/2}\nabla^2\psi(X;y)\,\precmat_{\smash{0}}^{-1/2}\big\|_{\mathrm{sp}}^2\Big]\\
& \leq \frac{C'}{\rho_Y(y)} \,\exp\Big(4\,\mu_0(M)+8\,L_M^2\Big)<\infty.
\end{align*}
As a consequence, the Hessian diagnostic matrix $\matK(y)$ is finite and $\nabla^2 \psi$ has finite second moments.
\end{lemma}

\begin{proof}
The result follows by an argument similar to the proof of Lemma~\ref{lem:score_moments_LSI}, with $\Cls(\mu_0) = 1$ for Gaussian measures.
\end{proof}

\subsubsection{Posterior approximation using a moment-matching reference}

By Theorem~\ref{thm:nonlinear_KL_bound_dim}, the error of $\apostkl{\varphi}^y$ is at least $\mathcal R_-(\varphi)$, which measures the departure of the moment-matching Gaussian approximation of the posterior marginal of the complement coordinates from their prior.
This part of the error can be removed by replacing the conditional prior by the conditional of the moment-matching Gaussian approximation of the posterior, $\refmm^y=\mathcal N(\vecm(y),\covmat(y))$.
%
%, with the mean and covariance given by Corollary~\ref{cor:posterior_moments}. 
%
This leads to the approximate posterior
\begin{equation}\label{eq:new_post_approx}
\apostmm{\varphi}^y(\d x)=\refmm^y(\d x\mid\theta_\tau)\,\mu_\tau^y(\d\theta_\tau),
\end{equation}
which retains the marginal posterior on the feature space.
The following proposition shows that this approximation is never worse than $\apostkl{\varphi}^y$.

\begin{proposition}\label{prop:moment_matching}
For every linear feature map $\varphi(x)=\matV_m^\top x$, the approximation~\eqref{eq:new_post_approx} improves the approximation $\apostkl{\varphi}^y$ by
\begin{equation}\label{eq:moment_matching_gap}
\begin{aligned}
\dkl\big(\mu^y\,\big\|\,\apostkl{\varphi}^y\big) & - \dkl\big(\mu^y\,\big\|\,\apostmm{\varphi}^y\big)  \\
 & = \int_{\varphi(\mathcal X)} \dkl\big(\refmm^y(\cdot\mid\theta_\tau)\,\big\|\,\mu_0(\cdot\mid\theta_\tau)\big)\,\refmmsub{\tau}^y(\d\theta_\tau),
\end{aligned}
\end{equation}
where $\refmmsub{\tau}^y$ is the marginal of $\refmm^y$ on the feature space.
\end{proposition}

\begin{proof}
Since $\apostkl{\varphi}^y$ and $\apostmm{\varphi}^y$ have the same marginal on the feature space, we have
\[
\dkl\big(\mu^y\,\big\|\,\apostkl{\varphi}^y\big)-\dkl\big(\mu^y\,\big\|\,\apostmm{\varphi}^y\big)
=\E_{X\sim\mu^y}\Big[\log\frac{\d\refmm^y(\cdot\mid\Theta_\tau)}{\d\mu_0(\cdot\mid\Theta_\tau)}(X)\Big].
\]
The log-density ratio of the two Gaussian conditionals is a quadratic function of $X$, so that the expectation over $\mu^y$ can be replaced by the expectation over $\refmm^y$, which gives the claimed result.
\end{proof}

Evaluating the improvement~\eqref{eq:moment_matching_gap} in closed form and combining it with the upper bound of Theorem~\ref{thm:nonlinear_KL_bound_dim} gives a certificate for the new approximation~\eqref{eq:new_post_approx}.

\begin{theorem}\label{thm:gaussian_update}
Suppose that the assumptions of Corollary~\ref{cor:posterior_moments} hold. For a linear feature map $\varphi(x)=\matV_m^\top x$, let $\matU_\perp\in\mathbb R^{d\times(d-m)}$ be any basis of $\ker(\matV_m^\top)$. The approximation $\apostmm{\varphi}^y$ in~\eqref{eq:new_post_approx} satisfies
\begin{equation}\label{eq:mm_residual}
\dkl\big(\mu^y\,\big\|\,\apostmm{\varphi}^y \big)
\leq\mathcal R_{\mathrm{mm}}(\varphi)
=\frac12\log\det\Big(\big(\matU_\perp^\top\covmat(y)^{-1}\matU_\perp^{}\big)^{-1}\,\matU_\perp^\top\big(\precmat_{\smash{0}}+\matK(y)\big)\matU_\perp^{}\Big),
\end{equation}
where $\mathcal R_{\mathrm{mm}}(\varphi)$ is invariant to the choice of the basis $\matU_\perp$. Equality is attained if each conditional posterior is Gaussian with a covariance independent of $\theta_\tau$.
\end{theorem}

\begin{proof}\!\!\!\!
Replacing $\matU_\perp$ by $\matU_\perp\matB$ with an invertible matrix $\matB$ leaves the log-determinant unchanged. 
We may therefore take $\matU_\perp$ to be the $\precmat_{\smash{0}}$-orthonormal basis of Theorem~\ref{thm:nonlinear_KL_bound_dim}, with the prior-separating coordinates $(\Theta_\tau,\Theta_\perp)$ as in its proof, in which the conditional prior on each fiber is $\mathcal N(0,\matI_{d-m})$. 

%, and with 

We use the notation defined in~\eqref{eq:complement_moments}. Under the moment-matching Gaussian $\refmm^y$, the complement variable $\Theta_\perp$ has the marginal distribution $\mathcal N(\vecm_\perp,\covmat_\perp)$, and its conditional distribution given $\Theta_\tau=\theta_\tau$ has the common conditional covariance
\[
\covmat^{\mathrm{mm}}_{\perp\mid\tau}=\big(\matU_\perp^\top\covmat(y)^{-1}\matU_\perp\big)^{-1},
\]
which is the inverse of the complementary block of the posterior precision $\covmat(y)^{-1}$ in these coordinates.
Denote by $\Delta(\varphi)$ the right-hand side of~\eqref{eq:moment_matching_gap}. Since Proposition~\ref{prop:dimLSI_sec4} holds with equality for Gaussian measures, on each fiber, the lower bound~\eqref{eq:dimLSI_original_lb} gives 
\[
\dkl\big(\refmm^y(\cdot\mid\theta_\tau)\,\big\|\,\mathcal N(0,\matI_{d-m})\big)
=\frac12\Big[\trace\big(\matS^{\mathrm{mm}}_{\perp\mid\tau}(\theta_\tau)-\matI_{d-m}\big)-\log\det\covmat^{\mathrm{mm}}_{\perp\mid\tau}\Big],
\]
where $\matS^{\mathrm{mm}}_{\perp\mid\tau}(\theta_\tau)$ is the conditional second moment of $\Theta_\perp$ given $\Theta_\tau=\theta_\tau$ under $\refmm^y$. By the tower property, its average over the marginal $\refmmsub{\tau}^y$ is the marginal second moment $\covmat_\perp^{}+\vecm_\perp^{\otimes2}$ of $\Theta_\perp$ under $\refmm^y$, so that
\[
\begin{aligned}
\Delta(\varphi)
& = \frac12\Big[\trace\covmat_\perp+\|\vecm_\perp\|^2-(d-m)-\log\det\covmat^{\mathrm{mm}}_{\perp\mid\tau}\Big] \\
& = \mathcal R_-(\varphi)+\frac12\log\det\big(\covmat_\perp^{}(\covmat^{\mathrm{mm}}_{\perp\mid\tau})^{\,-1}\big),
\end{aligned}
\]
where the second identity follows from $\mathcal R_-(\varphi)=\frac12[\trace\covmat_\perp+\|\vecm_\perp\|^2-(d-m)-\log\det\covmat_\perp]$ as on the right-hand side of~\eqref{eq:nonlinear_KL_bound_dim_lb}.

Since $\dkl\big(\mu^y\,\big\|\,\apostmm{\varphi}^y\big) = \dkl\big(\mu^y\,\big\|\,\apostkl{\varphi}^y\big)-\Delta(\varphi)$ by Proposition~\ref{prop:moment_matching}, applying the upper bound of Theorem~\ref{thm:nonlinear_KL_bound_dim} gives
\begin{align*}
\dkl\big(\mu^y\,\big\|\,\apostmm{\varphi}^y\big)
& \leq \mathcal R_+(\varphi)-\Delta(\varphi) \\
& = \frac12\log\det\big(\covmat_\perp\fisher_\perp\big)-\frac12\log\det\big(\covmat_\perp^{}(\covmat^{\mathrm{mm}}_{\perp\mid\tau})^{\,-1}\big) \\
& = \frac12\log\det\big(\covmat^{\mathrm{mm}}_{\perp\mid\tau}\,\fisher_\perp\big)
= \mathcal R_{\mathrm{mm}}(\varphi),
\end{align*}
and equality is attained if the upper bound of Theorem~\ref{thm:nonlinear_KL_bound_dim} holds with equality.
\end{proof}

The certificates of Theorems~\ref{thm:nonlinear_KL_bound_dim} and~\ref{thm:gaussian_update} share the same structure. The gap $\mathcal R_+(\varphi)-\mathcal R_-(\varphi)=\frac12\log\det(\covmat_\perp\fisher_\perp)$ between the bounds for the error of $\apostkl{\varphi}^y$ involves the marginal covariance $\covmat_\perp$ of the complement coordinates under $\mu^y$.
The approximation $\apostmm{\varphi}^y$ also uses the linear dependence of the complement coordinates on the features. Since the reference $\refmm^y$ matches the first two moments of the posterior, the counterpart of $\mathcal R_-(\varphi)$ for $\apostmm{\varphi}^y$ reduces to the trivial lower bound zero, and the gap between the bounds is $\mathcal R_{\mathrm{mm}}(\varphi)=\frac12\log\det(\covmat^{\mathrm{mm}}_{\perp\mid\tau}\fisher_\perp)$, which involves the conditional covariance $\covmat^{\mathrm{mm}}_{\perp\mid\tau}$ of the complement coordinates under $\refmm^y$.

\begin{corollary}\label{cor:gaussian_update_optimal}
Under the assumptions of Theorem~\ref{thm:gaussian_update}, let $(\lambda_k,u_k)$ be the generalized eigenpairs
\[
(\precmat_{\smash{0}}+\matK(y))\, u_k=\lambda_k\covmat(y)^{-1}u_k,
\qquad u_i^\top\covmat(y)^{-1}u_j=\delta_{ij},
\qquad \lambda_1\geq\cdots\geq\lambda_d\geq1.
\]
The residual $\mathcal R_{\mathrm{mm}}(\varphi)$ is minimized over all rank-$m$ linear feature maps by $\matV_m^\star=\covmat(y)^{-1}\matU_m$, where $\matU_m=[u_1,\ldots,u_m]$, and the resulting approximation satisfies
\[
\dkl\big(\mu^y\,\|\,\apostmm{\varphi_\star}^y\big)\leq\frac12\sum_{k=m+1}^d\log\lambda_k,
\qquad \varphi_\star (x) = (\matV_m^\star)^\top x.
\]
\end{corollary}

\begin{proof}
The inequality~\eqref{eq:stein_identities} gives $\lambda_k\geq1$. The rest follows from Theorem~\ref{thm:gaussian_update} and an analogous argument to Proposition~\ref{prop:optimal_feature_map}.
\end{proof}

In practice, the diagnostic matrices $\diagnostic(y)$ and $\matK(y)$, as well as the mean-score vector $\overline{\nabla \psi}(y)$, are estimated from posterior samples. The impact of the sampling errors in these estimates on the selected features remains an open question, and further investigation is needed to design numerically stable methods for identifying feature maps using this new approximation.

\subsubsection{Improved certificate for data-free feature identification}
The dimensional LSI also sharpens the data-free certificate of Section~\ref{sec:data_free} for Gaussian priors. The key observation is that, averaged over the data, the Hessian diagnostic matrix $\matK(y)$ coincides with the score-based one $\diagnostic(y)$.
That is 
\begin{equation}\label{eq:data_free_hessian}
\E_{Y\sim\mu_Y}[\matK(Y)] = \E_{Y\sim\mu_Y}[\diagnostic(Y)] =  \diagnostic_\mathrm{df} .
\end{equation}
Thus, the trace term in the upper bound~\eqref{eq:Rp_diagnostic} of Corollary~\ref{cor:Rpm_diagnostic} vanishes in expectation, and only the log-determinant term contributes to the data-free certificate.

\begin{corollary}[Data-free dimensional certificate]\label{cor:data_free_dim}\!\!\!\!
For every linear feature map $\varphi(x)=\matV_m^\top x$ and a $\precmat_{\smash{0}}$-orthonormal basis $\matU_\perp$ of $\ker(\matV_m^\top)$, the expected KL error of $\apostkl{\varphi}^Y$ satisfies
\begin{equation}\label{eq:data_free_dim}
\E_{Y\sim\mu_Y}\Big[\dkl\big(\mu^Y\,\big\|\,\apostkl{\varphi}^Y\big)\Big]
\leq\frac12\log\det\Big(\matI_{d-m}+\matU_\perp^\top\diagnostic_\mathrm{df}\,\matU_\perp^{}\Big).
\end{equation}
In particular, with the generalized eigenpairs $\diagnostic_\mathrm{df}\,u_k=\lambda_k\precmat_{\smash{0}}u_k$, $\lambda_1\geq\cdots\geq\lambda_d\geq0$, the feature matrix $\matV_m^\star=\precmat_{\smash{0}}[u_1,\ldots,u_m]$ minimizes the right-hand side of~\eqref{eq:data_free_dim}, and gives
\[
\E_{Y\sim\mu_Y}\Big[\dkl\big(\mu^Y\,\big\|\,\apostkl{\varphi}^Y\big)\Big]\leq\frac12\sum_{k=m+1}^d\log(1+\lambda_k).
\]
\end{corollary}

\begin{proof}
Taking the expectation of the upper bound~\eqref{eq:Rp_diagnostic} over $Y\sim\mu_Y$, the trace term $\trace(\matU_\perp^\top(\diagnostic(Y)-\matK(Y))\matU_\perp)$ has zero expectation by~\eqref{eq:data_free_hessian}, and Jensen's inequality gives
\[
\E_{Y\sim\mu_Y}\Big[\log\det\big(\matI_{d-m}+\matU_\perp^\top\matK(Y)\matU_\perp^{}\big)\Big]
\leq\log\det\big(\matI_{d-m}+\matU_\perp^\top\diagnostic_\mathrm{df}\,\matU_\perp^{}\big).
\]
The minimization follows from an analogous argument to Proposition~\ref{prop:optimal_feature_map}, since $t\mapsto\log(1+t)$ is an increasing map.
\end{proof}

For linear-Gaussian inverse problems, where $\diagnostic_\mathrm{df}=\likefisher$, equality is attained in the above certificate, and it equals the exact expected KL error~\eqref{eq:linear_KL_error_df}. For general nonlinear problems, the above data-free certificate leads to the same bound-optimal feature map as the one under the classical LSI.
For each discarded eigendirection, the classical data-free certificate contributes $\frac12\lambda_k$, whereas the dimensional certificate contributes $\frac12\log(1+\lambda_k)$. They are of the same order for small $\lambda_k$, as $\log(1+\lambda_k)\approx\lambda_k$.
The dimensional certificate makes a difference when the value of the bound matters. For instance, it bounds the conditional mutual information
\[
\info\big(X;Y\mid\varphi(X)\big)
=\E_{Y\sim\mu_Y}\Big[\dkl\big(\mu^Y\,\big\|\,\apostkl{\varphi}^Y\big)\Big],
\]
which in turn guides optimal experimental design~\citep{chen2025coupled,cui2026subspace,li2026expected}. In such settings, a tighter bound may lead to substantially better designs. We discuss this in further detail in Section~\ref{sec:mutual}.

\subsection{Discussion}\label{sec:inverse_discussion}

Many results of this section rely only on the disintegration of the prior along the fibers of the feature map $\varphi$, and therefore hold for any measurable feature map.
These include the optimality of the likelihood profiles in Lemmas~\ref{lem:KL_optimal_profile} and~\ref{lem:conditional_variance}, the error bounds given by the expected conditional variance $e_\mathrm{var}(\varphi;y)$, the performance estimates of the posterior samplers in Section~\ref{sec:sampling}, and the data-free certificates in Corollaries~\ref{cor:data_free_forward} and~\ref{cor:data_free_forward_kl}, which reduce feature identification to the forward approximation of the parameter-to-observable map.
However, bounding these quantities by gradients of the log-likelihood further requires the logarithmic Sobolev or Poincar\'e inequality for the conditional priors on the fibers.
In this section, these inequalities are established for linear feature maps.
For nonlinear feature maps, they must be verified separately, as discussed in Section~\ref{sec:AS_extensions}.
An exception is the class of nonlinear feature maps induced by prior transformations, for which all results of this section apply directly.

\paragraph{Nonlinear feature maps via prior transformation.}
This class of feature maps arises whenever the prior can be written as the pushforward of a reference measure, for instance, a Gaussian measure, under an invertible map.
Such transformations arise naturally in sequential inverse problems and in situations where priors are constructed from invertible maps such as normalizing flows.

%Taking the Gaussian reference $\nu_0=\mathcal N(0,\matI_d)$ as an example, let $\mathcal T:\mathbb R^d\to\mathcal X$ be a diffeomorphism with $\mathcal T_\sharp\,\nu_0=\mu_0$.
%
%Under the change of variables $X=\mathcal T(Z)$, the posterior can be pulled back to the reference coordinates $Z$ equipped with the prior $\nu_0$, which yields
%
Taking the standard Gaussian reference as an example, let $\mathcal T:\mathbb R^d\to\mathcal X$ be a diffeomorphism with $\mathcal T_\sharp\,\mathcal N(0,\matI_d)=\mu_0$. Under the change of variables $X=\mathcal T(Z)$, the posterior can be pulled back to the reference coordinates $Z\sim\mathcal N(0,\matI_d)$, which yields
\[
%\mu_{\mathcal T}^y(\d z)=\frac{\rho_{Y|X}\big(y\mid\mathcal T(z)\big)}{\rho_Y(y)}\,\nu_0(\d z),
\mu_{\mathcal T}^y(\d z)\propto\rho_{Y|X}\big(y\mid\mathcal T(z)\big)\,\e^{-\|z\|^2/2}\,\d z,
\qquad
\mu^y=\mathcal T_\sharp\,\mu_{\mathcal T}^y,
\]
with the negative log-likelihood $\psi(\mathcal T(z);y)$. Applying the linear feature maps of this section to the reference variable $Z$, with $\precmat_{\smash{0}}=\matI_d$, defines the nonlinear feature map of the original parameter
\[
\varphi(x)=\matV_m^\top\mathcal T^{-1}(x),
\]
and the corresponding approximate posterior
\[
\apost_\varphi^y(\d x)=\frac{\alike^y\big(\matV_m^\top\mathcal T^{-1}(x)\big)}{\rho_\tau(y)}\,\mu_0(\d x).
\]
Since applying the same invertible map to both arguments leaves every $\Phi$-divergence unchanged, the error of $\apost_\varphi^y$ is the same as the error of the corresponding linear-feature approximation of the transformed posterior $\mu_{\mathcal T}^y$. All results of this section for Gaussian priors therefore apply, with the diagnostic matrix in the reference coordinates,
\[
\diagnostic_{\mathcal T}(y)
=\E_{Z\sim\mu_{\mathcal T}^y}\Big[\nabla_z\psi\big(\mathcal T(Z);y\big)^{\otimes2}\Big]
=\E_{X\sim\mu^y}\Big[\big(\linear_{\mathcal T}(\mathcal T^{-1}(X))^\top\nabla\psi(X;y)\big)^{\otimes2}\Big].
\]
For instance, Theorem~\ref{thm:nonlinear_KL_bound} gives the KL error certificate $\frac12\mathcal R_{\matI_d}(\matV_m,\diagnostic_{\mathcal T}(y))$ for the marginal likelihood approximation, and the bound-optimal features are the leading eigenvectors of $\diagnostic_{\mathcal T}(y)$.

The transformation moves the difficulty from the prior to the likelihood, since the score in the reference coordinates is $\linear_{\mathcal T}(z)^\top\nabla\psi(\mathcal T(z);y)$.
Mapping a heavy-tailed prior to a light-tailed reference, for instance, a Student's $t$ prior to a Gaussian reference, requires a map $\mathcal T$ with superlinear growth in the tails. Thus, the score in the reference coordinates grows superlinearly; see Remark~\ref{rem:muckenhoupt_weight} for a one-dimensional example of this trade-off between heavier tails and stronger regularity requirements.
As a result, even when the growth function $M$ is Lipschitz in the original coordinates (Assumption~\ref{ass:qoi_assumption}), the composition $M\circ\mathcal T$ has an unbounded Lipschitz constant.
In addition, the Jacobian $\linear_{\mathcal T}(z)$ varies with $z$. This nonlinear transformation of the score may slow the eigenvalue decay of $\diagnostic_{\mathcal T}(y)$ and thus increase the number of features required.
As a consequence, controlling the moments of the score, as in Lemma~\ref{lem:score_moments_LSI}, requires additional restrictions on the growth of the parameter-to-observable map or on the prior variability, similar to the discussion in Section~\ref{sec:moment_PI}. We refer to~\citet{cui2022prior} for conditions under which certified dimension reduction remains valid after transforming priors to reference measures.

\paragraph{Localization.}
In problems such as image deblurring, data assimilation, or spatial statistics, each observation informs only the parameters in a neighborhood of its location, and the prior is often specified through local interactions as well.
In this case, the number of parameter directions informed by the data may grow with the size of the domain. As a result, the eigenvalues of the diagnostic matrix $\diagnostic(y)$ decay slowly, so that a global linear feature map may require a number of features $m$ that grows with the dimension $d$.
Instead of using global features, the locality can be exploited by identifying feature maps block by block, each from a small local diagnostic matrix that can be estimated in parallel.
Partitioning the parameter into blocks $x=(x_1,\ldots,x_K)$, with block-diagonal feature maps $\matV_m=\mathrm{diag}(\matV_{1,m_1},\ldots,\matV_{K,m_K})$ and a block-diagonal prior precision, the certificate of Theorem~\ref{thm:nonlinear_KL_bound} becomes the sum of the local residuals
\[
\mathcal R_{\precmat_{\smash{0}}^{-1}}\big(\matV_m,\diagnostic(y)\big) = \sum_{j=1}^K\mathcal R_{\precmat_{\smash{0},j}^{-1}}\big(\matV_{j,m_j},\diagnostic_j(y)\big),
\quad
\diagnostic_j(y)=\E_{X\sim\mu^y}\big[\nabla_{x_j}\psi(X;y)^{\otimes2}\big],
\]
where $\precmat_{\smash{0},j}$ and $\diagnostic_j(y)$ are the $j$th diagonal blocks of $\precmat_{\smash{0}}$ and $\diagnostic(y)$.
Each local feature map $\matV_{j,m_j}$ can then be identified by minimizing its own residual.
\citet{cui2024stein} show that the errors in the block marginals of the resulting approximation can be bounded by the largest local residual, with a constant independent of the domain size and the discretization dimension $d$.
The resulting local feature maps may also be used to accelerate localized MCMC methods~\citep{morzfeld2019localization,tong2020mala,flock2024local}, following the strategies discussed in Section~\ref{sec:sampling}.
Another related line of work approximates the data-misfit Hessian directly by exploiting the locality of its impulse responses, using product-convolution~\citep{alger2019scalable} or point spread function~\citep{alger2024point} approximations combined with hierarchical matrices~\citep{ambartsumyan2020hierarchical,hartland2023hierarchical}. This is particularly effective for problems with highly informative data and localized structure, where computing a global low-rank basis can be too costly.
Integrating these developments with the error certificates discussed here points to promising research directions, for instance, marginal certificates beyond log-concave posteriors, the joint identification of local and global features for problems with multiscale structure, and localized samplers that adapt their feature maps with certified error control.

\paragraph{Other target measures.} 

The feature identification and posterior approximation methods discussed here can be applied to other problems that share the structure of Bayesian inverse problems, in which a target distribution $\mu(\d x)\propto g(x)\,\mu_0(\d x)$ is defined by a reference measure $\mu_0$ and a nonnegative function $g$.

\begin{example}[Rare event estimation]\label{ex:rare_event}
Rare event estimation aims to compute the probability $p=\mathbb P[X\in\mathcal S]$ of a failure event, where
\[
\mathcal S=\{x\in\mathcal X: f(x)\geq0\},
\qquad X\sim\mu,
\]
and $\mu$ can be either an analytically tractable prior or a posterior. With the indicator function $\mathbf 1_{\mathcal S}$, the failure probability is $p=\mu(\mathbf 1_{\mathcal S})$. The Monte Carlo estimator requires $\mathcal O(1/p)$ evaluations of the limit-state function $f$ to estimate $p$ accurately, which is prohibitive in the rare event regime $p\ll1$~\citep{rubino2009rare}. Importance sampling reduces this cost. Considering the case $\mu = \mu_0$, the ideal importance distribution, which gives the zero-variance estimator, takes the form
\[
\mu^{\mathcal S}(\d x)=\frac{\mathbf 1_{\mathcal S}(x)}{p}\,\mu_0(\d x).
\]
This has the same structure as a posterior distribution. 
Thus, the feature-based approximations of this work can be applied. Dimension-reduced importance sampling methods of this type have been developed in both gradient-based~\citep{uribe2021cross,zhou2020structural} and gradient-free~\citep{ehre2022sequential,el2021improvement,zuniga2021structural} forms.
Beyond the computational aspects, identifying the feature map also enables a better understanding of the mechanisms that can lead to system failure.
\end{example}

\begin{example}[Statistical physics]\label{ex:statistical_physics}
In molecular dynamics~\citep{frenkel2023understanding}, the Boltzmann distribution of a molecular system with the potential energy $u$ has a Lebesgue density proportional to $\exp(-u(x))$. Sampling from it is challenging, not only because the dimension $d$ scales with the number of particles, but also because the distribution is multimodal, with each mode corresponding to a distinct physical conformation of the system. A common remedy is to identify a few \emph{reaction coordinates} $\theta_\tau=\varphi(x)\in\mathbb R^m$, $m\ll d$, that capture the multimodality: the marginal distribution of $\theta_\tau$ may be multimodal, while the conditional distribution on each fiber is mostly unimodal. Identifying such reaction coordinates is crucial for methods such as adaptive biasing force~\citep{comer2015adaptive}, and remains an active area of research~\citep{pillaud2020statistical,bittracher2018transition}.
With a Gaussian reference $\mu_0=\mathcal N(0,\precmat_{\smash{0}}^{-1})$, the Boltzmann distribution takes the form of a posterior distribution,
\[
\mu(\d x)\propto\exp\big(-\psi(x)\big)\,\mu_0(\d x),
\qquad
\psi(x)=u(x)-\frac12\,x^\top\precmat_{\smash{0}}\,x,
\]
where $\psi$ plays the role of the negative log-likelihood. If the resulting approximation is accurate, the conditional distributions on the fibers are close to those of the unimodal reference, so that the feature map provides suitable reaction coordinates. Unlike in inverse problems or rare event estimation, where the reference is part of the problem, the reference $\mu_0$ here is a modeling choice, which may itself be adapted together with the feature map, for instance by matching the mean and covariance of the Boltzmann distribution.
\end{example}

\newpage
\providecommand{\design}{\mathfrak d}
\providecommand{\gaussian}{\gamma_{\mathcal N}}
\providecommand{\vfield}{\matT}
\providecommand{\rfield}{\vecr}

\section{Mutual information bounds for experimental design}\label{sec:mutual}

In the preceding two sections, we considered dimension reduction for propagating uncertainty through a quantity of interest and for characterizing the posterior distribution of the uncertain parameters given observations.
We now consider the interplay between these two problems.
In particular, we extend the dimensional logarithmic Sobolev inequality to the joint space of the quantity of interest and the data, which leads to bounds on the mutual information between them.
These bounds can be used as computationally cheap surrogates for experimental design~\citep{alexanderian2021optimal,huan2024optimal}.
They guide the design towards more informative data for parameter inference and, in the goal-oriented setting, towards reduced posterior uncertainty in the quantity of interest.
Since compressing the data can also be viewed as a design problem, the same bounds guide the reduction of the data dimension when the measurements are redundant.
They also certify the joint reduction of the data and parameter dimensions.

We first develop bounds on mutual information and on the information loss incurred by dimension reduction, which lead to general data feature selection criteria.
We then apply these bounds to experimental design for parameter inference, including joint data and parameter reduction, and extend them to goal-oriented design for low-dimensional quantities of interest.

\subsection{Information bounds and data feature selection}\label{sec:mi_gain}

Let $\design\in\mathcal D$ denote a design variable that determines the data collection process, for example, sensor locations, measurement times, or the forcing terms of a PDE.
As in Section~\ref{sec:examples}, the design enters the observation model through the parameter-to-observable map $\pto(x;\design)$, so that the data $Y(\design)$ collected under the design $\design$ satisfy 
\[
Y(\design)\mid X=x\sim\rho_{Y|X}\big(\,\cdot\mid\pto(x;\design)\big).
\]
With $X\sim\mu_0$, the data $Y(\design)$ follow the prior predictive distribution $\mu_{Y(\design)}$ with density
\[
\rho_Y(y;\design)=\int_{\mathcal X}\rho_{Y|X}\big(y\mid\pto(x;\design)\big)\,\mu_0(\d x),
\]
which is the normalizing constant of the posterior $\mu^y$ for the design $\design$. 

Let $P=\vqoi(X)$ with $X\sim\mu_0$ be the prediction of the quantity of interest. We consider two scenarios: $\vqoi(X)=X$, so that the prediction is the parameter itself, and a low-dimensional quantity of interest $\vqoi:\mathcal X\to\R^p$ with $p\ll d$.
We denote the prior and posterior distributions of the prediction by
\[
\nu_0=\vqoi_\sharp\,\mu_0, \qquad \nu^y=\vqoi_\sharp\,\mu^y.
\]
For a given design $\design$, the joint law of the prediction and the data is $\mathbb P_{P,Y(\design)}(\d z,\d y)=\nu^y(\d z)\,\mu_{Y(\design)}(\d y)$, and the mutual information between $P$ and $Y(\design)$ is the KL divergence of this joint law from the product of its marginals.
Since the two laws have the same data marginal $\mu_{Y(\design)}$, we have
\begin{equation}\label{eq:mi_joint}
\info\big(P;Y(\design)\big)
=\dkl\big(\mathbb P_{P,Y(\design)}\,\big\|\,\nu_0\otimes\mu_{Y(\design)}\big)
=\E_{Y(\design)}\Big[\dkl\big(\nu^{Y(\design)}\,\|\,\nu_0\big)\Big],
\end{equation}
where the right-hand side is the expected information gain, which is a widely used criterion in optimal experimental design~\citep{lindley1956measure,alexanderian2021optimal,huan2024optimal}. This leads to the design problem
\[
\design_\star = \argmax_{\design\in\mathcal D}\,\info\big(P;Y(\design)\big).
\]
Here we only consider the batch design setting, in which all measurements are chosen before any data are observed. 
For a fixed design, we write $Y=Y(\design)$ to simplify notation.

\subsubsection{Mutual information bounds}

The dimensional logarithmic Sobolev inequality of Section~\ref{sec:dimensional} bounds the KL divergence of a distribution from the standard Gaussian.
Following the argument of~\citet{doumbouya2026certified}, it can be turned into bounds on the mutual information. To support the subsequent development of this section, we first state general results in terms of random variables $A$, $B$ and $C$, and then derive two-sided bounds on the mutual information.

\begin{definition}[Moments and averaged moments]\label{def:mi_moments}
For a random vector $A$ and a random variable $B$, let $\mu_{A|b}$ denote the conditional law of $A$ given $B=b$, with Lebesgue density $\rho_{A|B}(\cdot\mid b)$ and log-density gradient 
\[ 
\vecs_{A|B}(a\mid b)=\nabla_a\log\rho_{A|B}(a\mid b), 
\]
taken with respect to the first argument. As in Proposition~\ref{prop:dimLSI_sec4}, we denote its covariance and Fisher information by
\[
\begin{aligned}
\covmat_{A|B}(b)&=\covmat(\mu_{A|b})=\E_{A\sim\mu_{A|b}}\Big[\big(A-\E_{A\sim\mu_{A|b}}[A]\big)^{\otimes2}\Big],\\
\fisher_{A|B}(b)&=\fisher(\mu_{A|b})=\E_{A\sim\mu_{A|b}}\Big[\vecs_{A|B}(A\mid b)^{\otimes2}\Big].
\end{aligned}
\]
Without conditioning, we denote by $\mu_A$ the law of $A$, with Lebesgue density $\rho_A$ and log-density gradient $\vecs_A(a)=\nabla\log\rho_A(a)$, and by $\covmat_A=\covmat(\mu_A)$ and $\fisher_A=\fisher(\mu_A)$ its covariance and Fisher information, respectively.
We use an overline to denote averaging over the conditioning variable,
\[
\overline{\covmat}_{A|B}=\E_{B\sim\mu_B}\big[\covmat_{A|B}(B)\big],\qquad
\overline{\fisher}_{A|B}=\E_{B\sim\mu_B}\big[\fisher_{A|B}(B)\big].
\]
The same notation is used for any conditioning variable, for instance, $\overline{\covmat}_{A|B,C}$ for the conditioning on $(B,C)$.
\end{definition}

\begin{lemma}\label{lem:mi_properties}
Let $A$, $B$ and $C$ be random variables with $A$ taking values in $\R^k$, and let $\gaussian$ be a nondegenerate Gaussian measure on $\R^k$ such that the expected KL divergence of $\mu_{A|B,C}$ from $\gaussian$ is finite, that is, $\E_{B,C}[\dkl(\mu_{A|B,C}\,\|\,\gaussian)]<\infty$. We then have
\begin{equation}\label{eq:mi_conditional_reference}
\info(A;B\mid C)
=\E_{B,C}\big[\dkl\big(\mu_{A|B,C}\,\|\,\gaussian\big)\big]
-\E_C\big[\dkl\big(\mu_{A|C}\,\|\,\gaussian\big)\big].
\end{equation}
Suppose further that $A$ has finite second moments and that the expected KL divergence of $\mu_{A|B}$ from $\mathcal N(0,\matI_k)$ is finite. Then
\begin{equation}\label{eq:mi_averaged_kl}
-\log\det\overline{\covmat}_{A|B}
\leq 2\,\E_B\big[\dkl\big(\mu_{A|B}\,\|\,\mathcal N(0,\matI_k)\big)\big]-\E\|A\|_2^2+k
\leq\log\det\overline{\fisher}_{A|B},
\end{equation}
where the upper bound requires that $\mu_{A|B}$ has a sufficiently smooth density almost surely and that $\overline{\fisher}_{A|B}$ is finite.
\end{lemma}

\begin{proof}
For the first part, the joint law $\mu_{A,B|c}(\d a,\d b)=\mu_{A|b,c}(\d a)\,\mu_{B|c}(\d b)$ has the density $\frac{\d\mu_{A|b,c}}{\d\mu_{A|c}}(a)$ with respect to $\mu_{A|c}\otimes\mu_{B|c}$ for fixed $C=c$. Integrating its logarithm with respect to $\mu_{A|b,c}$ gives $\dkl(\mu_{A|b,c}\,\|\,\mu_{A|c})$, and averaging over $B$ and $C$, we can express the conditional mutual information as
\begin{equation}\label{eq:mi_ekl}
\info(A;B\mid C)=\E_{B,C}\big[\dkl\big(\mu_{A|B,C}\,\|\,\mu_{A|C}\big)\big].
\end{equation}
We then write the integrand in~\eqref{eq:mi_ekl} relative to $\gaussian$. For each $(b,c)$,
\[
\dkl\big(\mu_{A|b,c}\,\|\,\mu_{A|c}\big)
=\dkl\big(\mu_{A|b,c}\,\|\,\gaussian\big)-\int_{\R^k}\log\frac{\d\mu_{A|c}}{\d\gaussian}\,\d\mu_{A|b,c}.
\]
Averaging over $B\mid C=c$ turns the last integral into $\dkl(\mu_{A|c}\,\|\,\gaussian)$. Averaging over $C$ and substituting into~\eqref{eq:mi_ekl} gives~\eqref{eq:mi_conditional_reference}. %All terms are finite as $\E_C\big[\dkl(\mu_{A|C}\,\|\,\gaussian)\big]\leq\E_{B,C}\big[\dkl(\mu_{A|B,C}\,\|\,\gaussian)\big]$ by the convexity of the KL divergence in its first argument.

For the second part, fixing $B=b$ and applying both bounds of the dimensional LSI in Proposition~\ref{prop:dimLSI_sec4} to $\mu'=\mu_{A|b}$ gives
\[
-\log\det\covmat(\mu')
\leq2\,\dkl\big(\mu'\,\|\,\mathcal N(0,\matI_k)\big)-\trace\matS(\mu')+k
\leq\log\det\fisher(\mu'),
\]
where $\matS(\mu')$ denotes the second moment of $\mu'$. Since $\E_B[\matS(\mu_{A|B})]=\E[A^{\otimes2}]$ by the tower property, averaging over $B$ replaces $\trace\matS(\mu')$ by $\E\|A\|_2^2$. Thus, \eqref{eq:mi_averaged_kl} follows from Jensen's inequality for the concave function $\log\det$.
\end{proof}

\begin{proposition}\label{prop:mi_conditional}
Let $A$, $B$ and $C$ be random variables with $A$ taking values in $\R^k$ and having finite second moments. Suppose that the expected KL divergence of $\mu_{A|B,C}$ from $\mathcal N(0,\matI_k)$ is finite. Then
\begin{equation}\label{eq:mi_conditional}
%\frac12\log\frac{\det\big(\overline{\fisher}_{A|C}^{-1}\big)}{\det\overline{\covmat}_{A|B,C}}
- \frac12\log\det\big(\overline{\covmat}_{A|B,C}\,\overline{\fisher}_{A|C}\big)
\leq\info(A;B\mid C)\leq
\frac12\log\det\big(\overline{\fisher}_{A|B,C} \, \overline{\covmat}_{A|C}\big),
\end{equation}
where the lower bound requires that $\mu_{A|C}$ has a sufficiently smooth density and $\overline{\fisher}_{A|C}$ is finite, and the upper bound requires the same of $\mu_{A|B,C}$ and $\overline{\fisher}_{A|B,C}$.
\end{proposition}

\begin{proof}%
The first part of Lemma~\ref{lem:mi_properties} with $\gaussian=\mathcal N(0,\matI_k)$ gives $\info(A;B\mid C)$ as the difference of two averaged KL divergences. For the upper bound, we apply the upper bound in~\eqref{eq:mi_averaged_kl}, with $B$ replaced by $(B,C)$, to the first term, and the lower bound, with $B$ replaced by $C$, to the second term. The common term $(\E\|A\|_2^2-k)/2$ cancels. Exchanging the roles of the two bounds gives the lower bound.
\end{proof}

The averaged covariance and the averaged Fisher information in Proposition~\ref{prop:mi_conditional} are rarely available in closed form. The following lemmas bound them by Schur complements, through linear estimators of the conditional mean and linear transformations of the log-density gradient, respectively. They are used throughout this section.

\begin{lemma}\label{lem:mi_linear_cov}
Let $A$ and $B$ be random variables with $A$ taking values in $\R^k$ and having finite second moments.
\begin{enumerate}
\item[(i)] For every measurable function $g$ with $\E\|g(B)\|_2^2<\infty$, we have $\overline{\covmat}_{A|B}\preceq\E\big[(A-g(B))^{\otimes2}\big]$, with equality if $g(B)=\E[A\mid B]$.
\item[(ii)] Partition $A=(A_1,A_2)$ and, accordingly,
\[
\overline{\covmat}_{A|B}=\begin{bmatrix}\overline{\covmat}_{11} & \overline{\covmat}_{12}\\ \overline{\covmat}_{21} & \overline{\covmat}_{22}\end{bmatrix},
\]
with $\overline{\covmat}_{11}$ positive definite. Then, we have
\(
\overline{\covmat}_{A_2|A_1,B}\preceq\overline{\covmat}_{22}-\overline{\covmat}_{21}\,\overline{\covmat}_{11}^{-1}\,\overline{\covmat}_{12}.
\)
The same holds without conditioning on $B$, with $\covmat_A$ in place of $\overline{\covmat}_{A|B}$.
\end{enumerate}
\end{lemma}

\begin{proof}
For (i), splitting $A-g(B)=(A-\E[A\mid B])+(\E[A\mid B]-g(B))$, the cross term vanishes under expectation, so that $\E[(A-g(B))^{\otimes2}]=\overline{\covmat}_{A|B}+\E[(\E[A\mid B]-g(B))^{\otimes2}]$.
For (ii), we consider the linear estimator of $A_2$ given $(A_1,B)$,
\[
g(a_1,b)=\E[A_2\mid B=b]+\matM\big(a_1-\E[A_1\mid B=b]\big),
\qquad
\matM=\overline{\covmat}_{21}^{}\overline{\covmat}_{11}^{-1}.
\]
The conditional second moment of the residual $A_2-g(A_1,B)$ given $B=b$ is
\[
\covmat_{22}(b)-\matM\,\covmat_{12}(b)-\covmat_{21}(b)\,\matM^\top+\matM\,\covmat_{11}(b)\,\matM^\top,
\]
where $\covmat_{ij}(b)$ are the blocks of $\covmat_{A|B}(b)$. Since $\matM$ does not depend on $b$, averaging over $B$ gives
\[
\E\big[(A_2-g(A_1,B))^{\otimes2}\big]
=\overline{\covmat}_{22}-\matM\,\overline{\covmat}_{12}-\overline{\covmat}_{21}\,\matM^\top+\matM\,\overline{\covmat}_{11}\,\matM^\top
=\overline{\covmat}_{22}-\overline{\covmat}_{21}\,\overline{\covmat}_{11}^{-1}\,\overline{\covmat}_{12}.
\]
Applying (i) with the conditioning variable $(A_1,B)$ to this estimator gives (ii).
\end{proof}

\begin{remark}[Best linear estimator]\label{rem:mi_best_linear}
Given random vectors $A_1$ and $A_2$ with finite second moments, denote by $\covmat_{ij}$ the blocks of the covariance $\covmat_A$ of $A=(A_1,A_2)$. Recall that the best linear estimator of $A_2$ given $A_1$, $\E[A_2]+\covmat_{21}\covmat_{11}^{-1}(A_1-\E[A_1])$, has the residual covariance $\covmat_{22}-\covmat_{21}\covmat_{11}^{-1}\covmat_{12}$. 
The unconditional case of condition~(ii) of Lemma~\ref{lem:mi_linear_cov} shows that this residual covariance bounds the averaged conditional covariance,
\(
\overline{\covmat}_{A_2|A_1}=\E_{A_1}\big[\covmat_{A_2|A_1}(A_1)\big]\preceq\covmat_{22}-\covmat_{21}\covmat_{11}^{-1}\covmat_{12}.
\)
\end{remark}

\begin{lemma}\label{lem:mi_linear_fisher}
Let $A$ and $B$ be random variables with $A$ taking values in $\R^k$. Suppose that $\mu_{A|B}$ has a sufficiently smooth density and $\overline{\fisher}_{A|B}$ is finite. For every $\matO_t\in\R^{k\times t}$ with full column rank, the averaged Fisher information of the linear feature $\matO_t^\top A$ given $B$ satisfies
\[
\overline{\fisher}_{\matO_t^\top A|B}\preceq\big(\matO_t^\top\overline{\fisher}_{A|B}^{-1}\matO_t^{}\big)^{-1},
\]
where equality is attained when $\matO_t$ is invertible. The same holds without conditioning on $B$, with $\fisher_A$ in place of $\overline{\fisher}_{A|B}$.
\end{lemma}

\begin{proof}
If $\matO_t$ is invertible, equality follows directly from the chain rule, so we focus on the case $t<k$.
Let $C=\matO_t^\top A$, which has a Lebesgue density since $\matO_t$ has full column rank, and abbreviate the log-density gradients of Definition~\ref{def:mi_moments} as $\vecs_{A|B}(a)=\vecs_{A|B}(a\mid B)$ and $\vecs_{C|B}(c)=\vecs_{C|B}(c\mid B)$.
For every bounded test function $g(c,B)$ that is smooth in $c$, applying integration by parts and the chain rule $\nabla_a g(\matO_t^\top a,B)=\matO_t\,\nabla_c g(\matO_t^\top a,B)$ gives
\[
\E\big[\vecs_{A|B}(A)\,g(C,B)\mid B\big]=-\matO_t\,\E\big[\nabla_c g(C,B)\mid B\big]=\matO_t\,\E\big[\vecs_{C|B}(C)\,g(C,B)\mid B\big].
\]
Since this holds for every such $g$, we obtain $\E[\vecs_{A|B}(A)\mid C,B]=\matO_t\,\vecs_{C|B}(C)$.
Taking second moments and applying Jensen's inequality, we then obtain
\[
\matO_t\,\overline{\fisher}_{C|B}\,\matO_t^\top
=\E\Big[\E\big[\vecs_{A|B}(A)\mid C,B\big]^{\otimes2}\Big]
\preceq\E\big[\vecs_{A|B}(A)^{\otimes2}\big]=\overline{\fisher}_{A|B}.
\]
Thus, both $\overline{\fisher}_{C|B}$ and $\overline{\fisher}_{A|B}$ are finite, and hence positive definite. Taking Schur complements of the two diagonal blocks of the positive semidefinite matrix
\[
\begin{bmatrix}
\overline{\fisher}_{A|B} & \matO_t\\
\matO_t^\top & \overline{\fisher}_{C|B}^{-1}
\end{bmatrix}
\]
shows that this is equivalent to the claim.
\end{proof}

\subsubsection{Experimental design criteria and data feature selection}

%\paragraph{Notation.}
We use the following instances of Definition~\ref{def:mi_moments} for the parameter $X$, the prediction $P$ and the data $Y$.
We denote the Lebesgue densities of the prior, the likelihood, the prior predictive distribution of data and the posterior by $\rho_0$, $\rho_{Y|X}$, $\rho_Y$ and $\rho_{X|Y}=\rho_{Y|X}\,\rho_0/\rho_Y$, respectively. 
The Lebesgue densities of the prior and posterior distributions of the prediction are denoted by $\rho_P$ and $\rho_{P|Y}$, respectively. 
We use $\rho_{Y|P}$ to denote the Lebesgue density of the data given the prediction.
Recall the likelihood score $\nabla\psi(x;y) = -\nabla_x\log\rho_{Y|X}(y\mid x)$ defined in Section~\ref{sec:examples}. The parameter and data gradients of the joint law $\mathbb P_{X,Y}$ are
\begin{equation}\label{eq:mi_gradients}
\vecs_{X|Y}(x\mid y)=\vecs_X(x)-\nabla\psi(x;y),
\qquad
\vecs_{Y|X}(y\mid x)=-\nabla_y\psi\big(\pto(x);y\big),
\end{equation}
where $\vecs_X=\nabla\log\rho_0$. Note that $\vecs_{Y|X}$ is the gradient in the data, whereas Section~\ref{sec:inverse} uses the gradient $\nabla\psi$ in the parameter.
Table~\ref{tab:mi_moments} collects the log-density gradients, covariances and Fisher information matrices used throughout this section.
We also recall the likelihood Fisher information $\likefisher(x)$ of Section~\ref{sec:examples} and the data-free diagnostic matrix $\diagnostic_{\mathrm{df}}=\E_{X\sim\mu_0}[\likefisher(X)]$ of Section~\ref{sec:data_free}. These should not be confused with the Fisher information matrices introduced in Table~\ref{tab:mi_moments}.

\begin{table}[ht]
\centering\footnotesize
\begin{tabular}{lccc}
\toprule
 & parameter space & prediction space & data space\\
\midrule
marginal law & $\mu_0$ & $\nu_0$ & $\mu_Y$\\
%density & $\rho_0$ & $\rho_P$ & $\rho_Y$\\
log-density gradient & $\vecs_X$ & $\vecs_P$ & $\vecs_Y$\\
covariance & $\covmat_X=\covmat(\mu_0)=\covmat_0$ & $\covmat_P=\covmat(\nu_0)$ & $\covmat_Y=\covmat(\mu_Y)$\\
Fisher information & $\fisher_X=\fisher(\mu_0)$ & $\fisher_P=\fisher(\nu_0)$ & $\fisher_Y=\fisher(\mu_Y)$\\
\midrule
conditional law & $\mu^Y$ given $Y$ & $\nu^Y$ given $Y$ & $\mu_{Y|P}$ given $P$\\
%density & $\rho_{X|Y}$ & $\rho_{P|Y}$ & $\rho_{Y|P}$\\
log-density gradient & $\vecs_{X|Y}$ & $\vecs_{P|Y}$ & $\vecs_{Y|P}$\\
covariance & $\overline{\covmat}_{X|Y}=\E_Y\big[\covmat(\mu^Y)\big]$ & $\overline{\covmat}_{P|Y}=\E_Y\big[\covmat(\nu^Y)\big]$ & $\overline{\covmat}_{Y|P}=\E_P\big[\covmat(\mu_{Y|P})\big]$\\
Fisher information & $\overline{\fisher}_{X|Y}=\E_Y\big[\fisher(\mu^Y)\big]$ & $\overline{\fisher}_{P|Y}=\E_Y\big[\fisher(\nu^Y)\big]$ & $\overline{\fisher}_{Y|P}=\E_P\big[\fisher(\mu_{Y|P})\big]$\\
\bottomrule
\end{tabular}
\caption{Parameter-space, prediction-space and data-space quantities. For $P=X$, the data-space column gives $\vecs_{Y|X}$, $\overline{\covmat}_{Y|X}$ and $\overline{\fisher}_{Y|X}$. Data-space gradients are taken with respect to the data.}\label{tab:mi_moments}
\end{table}

\paragraph{Standing assumptions.}

Throughout this section, the prior density, the likelihood and the quantity of interest are assumed to be sufficiently smooth.
The laws in Table~\ref{tab:mi_moments} are assumed to have positive and sufficiently smooth Lebesgue densities, so that gradients and expectations can be exchanged.
These densities are also assumed to have sufficient tail decay, so that all integrations by parts below have vanishing boundary terms.
In addition, $X$, $P$, $Y$ and the log-density gradients in Table~\ref{tab:mi_moments} are assumed to have finite second moments, so the corresponding Fisher information matrices are finite, and hence positive definite (cf.~the proof of Lemma~\ref{lem:stein_identities}).

\paragraph{Surrogate design criteria.}

For the prediction $P$ and the data $Y$, applying the first part of Lemma~\ref{lem:mi_properties} without the random variable $C$ gives
\begin{equation}\label{eq:mi_reference}
\E_Y\big[\dkl\big(\nu^Y\,\|\,\gaussian\big)\big] = \info(P;Y) + \dkl\big(\nu_0\,\|\,\gaussian\big)
\end{equation}
for every nondegenerate Gaussian measure $\gaussian$ on $\R^p$.
Applying Proposition~\ref{prop:mi_conditional} without the random variable $C$ gives the following bounds for a fixed design, in terms of the quantities introduced in Table~\ref{tab:mi_moments}.

\begin{corollary}[Prediction-space and data-space bounds]\label{cor:mi_bounds}\,\,
For the prediction $P\in\R^p$ and the data $Y\in\R^q$, we have the \emph{prediction-space} bounds
\begin{equation}\label{eq:mi_input_bounds}
\frac12\log\frac{\det\big(\fisher_P^{-1}\big)}{\det\overline{\covmat}_{P|Y}}
\leq\info(P;Y)\leq
\frac12\log\frac{\det\covmat_P}{\det\big(\overline{\fisher}_{P|Y}^{-1}\big)},
\end{equation}
and the \emph{data-space} bounds
\begin{equation}\label{eq:mi_output_bounds}
\frac12\log\frac{\det\big(\fisher_Y^{-1}\big)}{\det\overline{\covmat}_{Y|P}}
\leq\info(P;Y)\leq
\frac12\log\frac{\det\covmat_Y}{\det\big(\overline{\fisher}_{Y|P}^{-1}\big)}.
\end{equation}
\end{corollary}

The Fisher information can be interpreted as a measure of the concentration of a random variable. In this way, each upper bound in Corollary~\ref{cor:mi_bounds} can be viewed as a comparison of the variability of a marginal law with the averaged concentration of the conditional law, whereas each lower bound compares the concentration of the marginal law with the averaged variability of the conditional law.
Furthermore, the gap between each pair of upper and lower bounds measures the departure of the marginal and conditional laws from Gaussianity and vanishes in the jointly Gaussian case.

The bounds in Corollary~\ref{cor:mi_bounds} can serve as surrogates for the design problem. 
The lower bound is a natural choice, as maximizing it guarantees an informative experiment. 
In comparison, the upper bound may not be a reliable surrogate in general---it can only rule out designs with a small gain, but a design with a large upper bound may still be uninformative. 
However, as shown next, the upper bound becomes more useful in sensor selection and data compression, where the design selects data features from a candidate set. In this case, the upper bound can be used to certify the information lost by keeping only the selected data features.

\paragraph{Data feature selection.}

Suppose that $Y\in\R^q$ collects the measurements at all candidate sensors. The experimental design can then be viewed as identifying a data feature
\[
Y_\iota=\matO_s^\top Y,\qquad
\matO_s\in\R^{q\times s},\quad \rank(\matO_s)=s.
\]
For sensor selection, the columns of $\matO_s$ are the canonical basis vectors indexed by $\iota\subseteq\{1,\ldots,q\}$. 
For data compression, $\matO_s$ can be any matrix of full column rank.
Selecting the data feature yields the \emph{information loss}
\begin{equation}\label{eq:mi_data_loss}
\info(P;Y)-\info(P;Y_\iota)
= \info(P;Y\mid Y_\iota)
= \E_Y\big[\dkl(\nu^Y\,\|\,\nu^{Y_\iota})\big],
\end{equation}
where $\nu^{y_\iota}$ is the law of the prediction $P$ given the data feature $Y_\iota=y_\iota$.
Here the first equality is the chain rule of the mutual information as in the proof of Proposition~\ref{prop:data_free}, and the second equality follows from~\eqref{eq:mi_ekl} as conditioning on both $Y$ and $Y_\iota$ gives the law $\nu^Y$.
Since $\info(P;Y)$ does not depend on the selection, maximizing the information gain $\info(P;Y_\iota)$ of the selected data feature is equivalent to minimizing the information loss $\info(P;Y\mid Y_\iota)$. Thus, a bound on the information loss certifies the error incurred by using only the selected data features. 

To apply Corollary~\ref{cor:mi_bounds} to $Y_\iota$, it requires the covariance and the Fisher information of every candidate data feature. The covariance can be obtained directly by linear transformation, but the Fisher information of a data feature can only be bounded by that of the full data using Lemma~\ref{lem:mi_linear_fisher}.

\begin{proposition}[Information gain]\label{prop:mi_batch}
Consider a data feature matrix $\matO_s\in\R^{q\times s}$ with $\rank(\matO_s)=s$. Let $Y_\iota=\matO_s^\top Y$ and define the design objectives
\begin{equation}\label{eq:mi_design_objectives}
J_+(\matO_s)=\frac12\log
\frac{\det(\matO_s^\top\covmat_Y\matO_s^{})}
{\det(\matO_s^\top\overline{\fisher}_{Y|P}^{-1}\matO_s^{})},
\qquad
J_-(\matO_s)=\frac12\log
\frac{\det(\matO_s^\top\fisher_Y^{-1}\matO_s^{})}
{\det(\matO_s^\top\overline{\covmat}_{Y|P}\matO_s^{})}.
\end{equation}
Then, the information gain of the selected data feature satisfies
\begin{equation}\label{eq:mi_projected_gain}
J_-(\matO_s)\leq\info(P;Y_\iota)\leq J_+(\matO_s).
\end{equation}
\end{proposition}

\begin{proof}
The covariances of $Y_\iota$ are $\covmat_{Y_\iota}=\matO_s^\top\covmat_Y\matO_s^{}$ and $\overline{\covmat}_{Y_\iota|P}=\matO_s^\top\overline{\covmat}_{Y|P}\matO_s^{}$.
By Lemma~\ref{lem:mi_linear_fisher}, the Fisher information matrices of $Y_\iota$ satisfy 
\[
\fisher_{Y_\iota}\preceq(\matO_s^\top\fisher_Y^{-1}\matO_s^{})^{-1},
\qquad 
\overline{\fisher}_{Y_\iota|P}\preceq(\matO_s^\top\overline{\fisher}_{Y|P}^{-1}\matO_s^{})^{-1}.
\]
Since $\log\det$ is nondecreasing in the Loewner order, substituting these into the data-space bounds~\eqref{eq:mi_output_bounds} gives the result.
\end{proof}

The bounds in Proposition~\ref{prop:mi_batch} allow us to compare the information gain of different data features. For dimension reduction, we are also interested in quantifying
the information discarded by selecting a given data feature.
\begin{theorem}[Information loss]\label{thm:mi_nested}
Let $\matO_s$ and $Y_\iota$ be as in Proposition~\ref{prop:mi_batch}, and let $\matO_\perp$ complete $\matO_s$ to an invertible matrix $\matO=[\matO_s,\matO_\perp]$. Then the information loss~\eqref{eq:mi_data_loss} of the data feature $Y_\iota$ satisfies
\begin{equation}\label{eq:mi_loss_certificate}
J_-(\matI_q)-J_-(\matO_s)
%
%\leq\E_Y\big[\dkl(\nu^Y\,\|\,\nu^{Y_\iota})\big]
\leq\info(P;Y\mid Y_\iota)
\leq J_+(\matI_q)-J_+(\matO_s).
\end{equation}
\end{theorem}

\begin{proof}
Let $Y_\perp=\matO_\perp^\top Y$ be the complement data feature so that $\matO^\top Y=(Y_\iota,Y_\perp)$. 
Since $(Y_\iota,Y_\perp)$ determines $Y$, the information loss can be expressed as $\info(P;Y\mid Y_\iota)=\info(P;Y_\perp\mid Y_\iota)$. So we can apply Proposition~\ref{prop:mi_conditional} with $A=Y_\perp$, $B=P$ and $C=Y_\iota$ to bound $\info(P;Y_\perp\mid Y_\iota)$.
For a positive definite matrix $\matA \in \R^{q \times q}$, we denote by
\[
\mathcal S_{\perp\mid s}(\matO^\top \matA \matO)=\matO_\perp^\top\matA\matO_\perp^{}-\matO_\perp^\top\matA\matO_s^{}\big(\matO_s^\top\matA\matO_s^{}\big)^{-1}\matO_s^\top\matA\matO_\perp^{}
\]
the Schur complement of the block $\matO_s^\top\matA\matO_s^{}$ in $\matO^\top\matA\matO$. 
In the coordinates $(Y_\iota,Y_\perp)=\matO^\top Y$, the linear transformation gives the averaged covariance $\matO^\top\overline{\covmat}_{Y|P}\matO$ and the averaged Fisher information $\matO^{-1}\overline{\fisher}_{Y|P}\matO^{-\top}=
\smash{(\matO^\top\overline{\fisher}_{Y|P}^{\smash{-1}}\matO)^{-1}}$ given $P$.
For the covariance, applying Lemma~\ref{lem:mi_linear_cov}(ii) with $A=(Y_\iota,Y_\perp)$ and $B=P$ gives
\begin{equation}\label{eq:conditional_cov}
\overline{\covmat}_{Y_\perp|Y_\iota,P}\preceq\mathcal S_{\perp\mid s}\big(\matO^\top\overline{\covmat}_{Y|P}\matO\big).
\end{equation}
For the Fisher information, the log-density of $(Y_\iota,Y_\perp)$ given $P$ and the log-density of $Y_\perp$ given $(Y_\iota,P)$ differ by a function of $(Y_\iota,P)$ only, so $\overline{\fisher}_{Y_\perp|Y_\iota,P}$ is the lower-right block of $(\matO^\top\overline{\fisher}_{Y|P}^{-1}\matO)^{-1}$. By block inversion, this gives
\begin{equation}\label{eq:conditional_fisher}
\overline{\fisher}_{Y_\perp|Y_\iota,P}=\mathcal S_{\perp\mid s}\big(\matO^\top\overline{\fisher}_{Y|P}^{-1}\matO\big)^{-1}.
\end{equation}
The same arguments without conditioning on $P$ give
\begin{equation}\label{eq:cov_fisher}
\overline{\covmat}_{Y_\perp|Y_\iota}\preceq\mathcal S_{\perp\mid s}(\matO^\top \covmat_Y \matO),
\qquad 
\overline{\fisher}_{Y_\perp|Y_\iota}=\mathcal S_{\perp\mid s}\big(\matO^\top \fisher_Y^{-1} \matO\big)^{-1}.
\end{equation}
Substituting~\eqref{eq:conditional_cov}--\eqref{eq:cov_fisher} into Proposition~\ref{prop:mi_conditional} and using the monotonicity of $\log\det$ in the Loewner order gives
\[
\frac12\log \frac{\det\mathcal S_{\perp\mid s}(\matO^\top \fisher_Y^{-1} \matO)}
{\det\mathcal S_{\perp\mid s}(\matO^\top \overline{\covmat}_{Y|P} \matO)}
\leq\info(P;Y_\perp\mid Y_\iota)
\leq\frac12\log \frac{\det\mathcal S_{\perp\mid s}(\matO^\top\covmat_Y\matO)}
{\det\mathcal S_{\perp\mid s}(\matO^\top \overline{\fisher}_{Y|P}^{-1}\matO)}.
\]
% Applying
% \(
% \det\mathcal S_{\perp\mid s}(\matO^\top \matA \matO)= \det(\matO^\top\matA\matO) / \det(\matO_s^\top\matA\matO_s^{})
% \)
% to both determinant ratios gives~\eqref{eq:mi_loss_certificate} with $J_\pm(\matO)$ in place of $J_\pm(\matI_q)$. 
% %
% Finally, $J_\pm(\matO)=J_\pm(\matI_q)$, since $\det(\matO^\top\matA\matO)=\det(\matO)^2\det\matA$ and the factor $\det(\matO)^2$ cancels in both ratios.
Applying \(\det\mathcal S_{\perp\mid s}(\matO^\top\matA\matO)=\det(\matO)^2\det\matA/\det(\matO_s^\top\matA\matO_s^{})\) to both determinant ratios, where the factor $\det(\matO)^2$ cancels, gives the claimed result.
\end{proof}

\begin{remark}[Bound-optimal data feature selection]\label{rem:mi_eigen}
Both bounds on the information gain in Proposition~\ref{prop:mi_batch} take the form
\[
J_\pm(\matO_s)=\frac12\log
\frac{\det(\matO_s^\top\matA\matO_s^{})}{\det(\matO_s^\top\matB\matO_s^{})},
\]
with the pairs $(\matA,\matB)=(\covmat_Y,\overline{\fisher}_{Y|P}^{-1})$ for $J_+$ and $(\matA,\matB)=(\fisher_Y^{-1},\overline{\covmat}_{Y|P})$ for $J_-$. 
They can be used as surrogate objective functions for identifying data features, and they can be maximized in closed form. 
Let $\lambda_1\geq\cdots\geq\lambda_q>0$ be the generalized eigenvalues of $\matA u_j=\lambda_j\matB u_j$. Then
\begin{equation}\label{eq:mi_eigen}
\max_{\rank(\matO_s)=s}\frac12\log
\frac{\det(\matO_s^\top\matA\matO_s^{})}{\det(\matO_s^\top\matB\matO_s^{})}
=\frac12\sum_{j=1}^s\log\lambda_j,
\end{equation}
and the maximum is attained by the leading $s$ generalized eigenvectors.
\end{remark}

For sensor selection, the columns of $\matO_s$ are canonical basis vectors indexed by $\iota$, so the generalized eigenvectors in~\eqref{eq:mi_eigen} are not admissible in general. The objective functions become log-determinant ratios of submatrices,
\[
J_\pm(\matO_s)=\frac12\log\frac{\det[\matA]_\iota}{\det[\matB]_\iota},
\]
with the pairs $(\matA,\matB)$ of Remark~\ref{rem:mi_eigen}. 
Maximizing $J_+$ minimizes the certified information loss $J_+(\matI_q)-J_+(\matO_s)$ of Theorem~\ref{thm:mi_nested}, which holds for every selection, whereas maximizing $J_-$ maximizes the guaranteed information gain of Proposition~\ref{prop:mi_batch}. 
Maximizing these objective functions is a combinatorial problem. One way to approach this is to use a greedy procedure by adding one sensor at a time.

\begin{remark}[Greedy selection]\label{rem:mi_greedy}
Consider a set $\iota$ of selected sensors and a candidate $j\notin\iota$. For a positive definite matrix $\matA$, let
\[
[\matA]_{j|\iota}=[\matA]_{jj}-[\matA]_{j,\iota}[\matA]_\iota^{-1}[\matA]_{j,\iota}^\top
\]
be the Schur complement of $[\matA]_\iota$ in $[\matA]_{\iota\cup\{j\}}$. Define $[\matB]_{j|\iota}$ in the same way.
For the pair $(\matA,\matB)$ of either objective function $J_\pm$, adding sensor $j$ changes the objective function by
\begin{equation}\label{eq:mi_greedy_step}
\frac12\log\frac{\det[\matA]_{\iota\cup\{j\}}}{\det[\matB]_{\iota\cup\{j\}}}
-\frac12\log\frac{\det[\matA]_\iota}{\det[\matB]_\iota}
=\frac12\log\frac{[\matA]_{j|\iota}}{[\matB]_{j|\iota}},
\end{equation}
so each greedy step selects the candidate with the largest ratio $[\matA]_{j|\iota}/[\matB]_{j|\iota}$. 
Computing these Schur complements requires solving linear systems with $[\matA]_\iota$ and $[\matB]_\iota$. This cost is rather mild: the Cholesky factors of $[\matA]_\iota$ and $[\matB]_\iota$ are shared by all candidates, and they only need to be extended by one row and one column after adding each new sensor.
\end{remark}

The greedy selection~\eqref{eq:mi_greedy_step} is closely related to subset selection methods in numerical linear algebra, such as pivoted Cholesky and QR factorizations~\citep{businger1965linear} and the maxvol algorithm~\citep{goreinov2010find}. These methods have also been used for Bayesian D-optimal design~\citep{eswar2024bayesian}. 
The performance of greedy selection is supported by submodularity, that is, a diminishing return of adding sensors. When $\matB$ is diagonal, for instance for parameter inference with uncorrelated measurement noise, the objective function $J_+$ is submodular and the greedy selection is near-optimal~\citep{nemhauser1978analysis,krause2008near}.
Submodularity may not hold for non-diagonal $\matB$, for instance with correlated measurement noise, but Theorem~\ref{thm:mi_nested} still gives a computable bound on the information lost by discarding the remaining sensors.

The results above assume that the covariance and Fisher information matrices are available. In practice, they can be difficult to compute for different reasons. 
The marginal covariances $\covmat_P$ and $\covmat_Y$ can be estimated from samples, but the averaged conditional covariances $\overline{\covmat}_{P|Y}$ and $\overline{\covmat}_{Y|P}$ require conditioning on the data or on the prediction. 
The Fisher information matrices require the log-density gradients in Table~\ref{tab:mi_moments}. Apart from $\vecs_X$, $\vecs_{X|Y}$ and $\vecs_{Y|X}$, these gradients are only defined implicitly.
Since $\log\det$ is nondecreasing in the Loewner order, every bound in Corollary~\ref{cor:mi_bounds} remains valid if these matrices are replaced by positive definite upper bounds. 
The same holds for Proposition~\ref{prop:mi_batch} and Theorem~\ref{thm:mi_nested}.
The estimation of these matrices, or their computable upper bounds, is discussed in Sections~\ref{sec:mi_param} and~\ref{sec:mi_prediction} for parameter inference and prediction, respectively.

\subsection{Design for parameter inference}\label{sec:mi_param}

We first consider the design problem for $P=X$, so that $\nu_0=\mu_0$ and $\nu^y=\mu^y$.
Using the parameter-space and data-space bounds of Corollary~\ref{cor:mi_bounds} separately, we develop two complementary approaches to guide the experimental design. As a natural extension, we also discuss their implications for joint data and parameter reduction.

\paragraph{A parameter-space approach.}

For every parameter $x$, the likelihood score has zero mean, $\E_{Y\sim\rho_{Y|X}(\cdot\mid x)}[\nabla\psi(x;Y)]=0$, and covariance $\likefisher(x)$. Thus, under the joint law of $(X,Y)$, the cross terms in the second moment of $\vecs_{X|Y}=\vecs_X-\nabla\psi$ vanish, which gives the averaged posterior Fisher information
\begin{equation}\label{eq:mi_input_fisher}
\overline{\fisher}_{X|Y}=\fisher_X+\diagnostic_{\mathrm{df}}.
\end{equation}
%The averaged posterior Fisher information thus splits into a prior contribution and an experimental contribution.
%
In this way, the prediction-space bounds~\eqref{eq:mi_input_bounds} of Corollary~\ref{cor:mi_bounds} give
\begin{equation}\label{eq:mi_parameter_bounds}
\frac12\log\frac{\det\big(\fisher_X^{-1}\big)}{\det\overline{\covmat}_{X|Y}}
\leq\info(X;Y)\leq
\frac12\log\det\big(\covmat_{\smash{0}}(\fisher_X+\diagnostic_{\mathrm{df}})\big),
\end{equation}
where the upper bound can be evaluated from prior samples.
For the lower bound, $\fisher_X$ can be evaluated from the prior, but the averaged posterior covariance $\overline{\covmat}_{X|Y}$ requires the posterior for each observation. We therefore apply Remark~\ref{rem:mi_best_linear} with $(A_1, A_2) = (Y,X)$ to bound it as
\begin{equation}\label{eq:mi_linear_estimator}
\overline{\covmat}_{X|Y}\preceq\covmat_{\smash{0}}^{}-\covmat_{XY}^{}\covmat_Y^{-1}\covmat_{XY}^\top,
\end{equation}
where $\covmat_{XY}=\Cov(X,Y)$ under the joint law of $(X,Y)$.
Substituting the estimate~\eqref{eq:mi_linear_estimator} into the original parameter-space bounds~\eqref{eq:mi_parameter_bounds} gives 
\begin{equation}\label{eq:mi_parameter_bounds_comput}
\frac12\log\frac{\det\big(\fisher_X^{-1}\big)}{\det\big(\covmat_{\smash{0}}-\covmat_{XY}^{}\covmat_Y^{-1}\covmat_{XY}^\top\big)}
\leq\info(X;Y)\leq
\frac12\log\det\big(\covmat_{\smash{0}}(\fisher_X+\diagnostic_{\mathrm{df}})\big).
\end{equation}    
For a Gaussian prior, the bounds further reduce to
\begin{equation}\label{eq:mi_parameter_bounds_gaussian}
\frac12\log\frac{\det\covmat_Y}{\det\big(\covmat_Y-\covmat_{XY}^\top\covmat_{\smash{0}}^{-1}\covmat_{XY}^{}\big)}
\leq\info(X;Y)\leq
\frac12\log\det\big(\matI_d+\covmat_{\smash{0}}^{1/2}\diagnostic_{\mathrm{df}}\covmat_{\smash{0}}^{1/2}\big).
\end{equation}
%\end{corollary}
%
The covariance $\covmat_{\smash{0}}^{}-\covmat_{XY}^{}\covmat_Y^{-1}\covmat_{XY}^\top$ in these computable bounds is the posterior covariance of the Kalman update, which uses only the joint covariance of $(X,Y)$. 

\paragraph{A data-space approach.}
Applying the data-space bounds~\eqref{eq:mi_output_bounds} of Corollary~\ref{cor:mi_bounds} with $P=X$ gives
\begin{equation}\label{eq:mi_data_bounds}
\frac12\log\frac{\det\big(\fisher_Y^{-1}\big)}{\det\overline{\covmat}_{Y|X}}
\leq\info(X;Y)\leq
\frac12\log\frac{\det\covmat_Y}{\det\big(\overline{\fisher}_{Y|X}^{-1}\big)},
\end{equation}
where the averaged conditional Fisher information and averaged covariance of the data $Y$ given $X$ are
\[
\overline{\fisher}_{Y|X}
=\E_{(X,Y)\sim\mathbb P_{X,Y}}\big[\vecs_{Y|X}(Y\mid X)^{\otimes2}\big],
\qquad
\overline{\covmat}_{Y|X}
=\E_{X\sim\mu_0}\big[\covmat_{Y|X}(X)\big],
\]
with the data gradient $\vecs_{Y|X}$ defined in~\eqref{eq:mi_gradients}.
By the law of total covariance, the prior predictive covariance splits into two contributions,
\begin{equation}\label{eq:mi_data_cov}
\covmat_Y=\overline{\covmat}_{Y|X}+\Cov_{X\sim\mu_0}\big(\E[Y\mid X]\big).
\end{equation}
The first term quantifies the averaged variability of the data for a given parameter, whereas the second term quantifies the variability in the conditional mean of the data induced by the uncertain parameter.
Thus, all terms in the upper bound can be evaluated using the prior and the observation model.
For the lower bound, $\overline{\covmat}_{Y|X}$ can also be constructed from the prior and the observation model, but the Fisher information $\fisher_Y$ can be intractable to compute, as it requires the log-density gradient $\vecs_Y$ of the prior predictive distribution $\mu_Y$.
We therefore bound $\fisher_Y$ from above using Lemma~\ref{lem:mi_linear_fisher}, treating $Y$ as a linear feature of $(X,Y)$.

\begin{proposition}[Fisher information of the data]\label{prop:mi_predictive_fisher}\!\!
With the parameter and data gradients $\vecs_{X|Y}$ and $\vecs_{Y|X}$ in~\eqref{eq:mi_gradients}, the Fisher information of $\mathbb P_{X,Y}$ takes the form
\[
\fisher_{X,Y}=
\begin{bmatrix}
\overline{\fisher}_{X|Y} & \matB_{XY}^{}\\
\matB_{XY}^\top & \overline{\fisher}_{Y|X}
\end{bmatrix},
\qquad
\matB_{XY} = \E_{(X,Y)\sim\mathbb P_{X,Y}}\big[ \vecs_{X|Y}(X\mid Y)\,\vecs_{Y|X}(Y\mid X)^\top\big].
\]
Then, we can bound the Fisher information of the data as   
\begin{equation}\label{eq:mi_predictive_fisher}
\fisher_Y\preceq\widetilde\fisher_Y:=\overline{\fisher}_{Y|X} -\matB_{XY}^\top\,\overline{\fisher}_{X|Y}^{-1}\,\matB_{XY}^{}.
\end{equation}
\end{proposition}

\begin{proof}
The diagonal blocks of $\fisher_{X,Y}$ are finite by the standing assumptions, so $\matB_{XY}$ is finite by the Cauchy--Schwarz inequality. In addition, $\fisher_{X,Y}$ is positive definite as it is the Fisher information of a probability density (cf.~the proof of Lemma~\ref{lem:stein_identities}).
Applying Lemma~\ref{lem:mi_linear_fisher} to $Y$ as a linear feature of $(X,Y)$ bounds $\fisher_Y$ by the inverse of the lower-right block of $\fisher_{X,Y}^{-1}$, which is $\widetilde\fisher_Y$ by block inversion.
\end{proof}

Proposition~\ref{prop:mi_predictive_fisher} leads to the computable bounds
\begin{equation}\label{eq:mi_data_bounds_comput}
\frac12\log\frac{\det\big(\widetilde\fisher_Y^{-1}\big)}{\det\overline{\covmat}_{Y|X}}
%\frac12\log\frac{\det\big(\big(\overline{\fisher}_{Y|X}-\matB_{XY}^\top\overline{\fisher}_{X|Y}^{-1}\matB_{XY}^{}\big)^{-1}\big)}{\det\overline{\covmat}_{Y|X}}
\leq\info(X;Y)\leq
\frac12\log\frac{\det\covmat_Y}{\det\big(\overline{\fisher}_{Y|X}^{-1}\big)},
\end{equation}
which can be further simplified for additive Gaussian observation models.

\begin{proposition}[Additive Gaussian noise]\label{prop:mi_data_gaussian}\!\!\!\!
Suppose that the observation model $Y=\pto(X)+\xi_{\mathrm{obs}}$ has additive Gaussian noise $\xi_{\mathrm{obs}}\sim\mathcal N(0,\obscov)$.
Suppose further that the parameter-to-observable map $\pto$, with Jacobian $\linear_\pto$, satisfies condition~(M1) of Assumption~\ref{ass:observation_assumption}.
Define
\[
\overline{\linear}_{\!\pto}=\E_{X\sim\mu_0}[\linear_\pto(X)],
\qquad
\matR_{\pto}=\E_{X\sim\mu_0}\Big[
(\linear_\pto(X)-\overline{\linear}_{\!\pto})^\top\obscov^{-1}
(\linear_\pto(X)-\overline{\linear}_{\!\pto})\Big].
\]
Then the computable data-space bounds~\eqref{eq:mi_data_bounds_comput} reduce to
\begin{equation}\label{eq:mi_data_bounds_gaussian}
\frac12\log\frac{\det\big(\obscov+\overline{\linear}_{\!\pto}(\fisher_X+\matR_{\pto})^{-1}\overline{\linear}_{\!\pto}^{\top}\big)}
{\det\obscov}
\leq\info(X;Y)\leq
\frac12\log\frac{\det\covmat_Y}{\det\obscov},
\end{equation}
where $\covmat_Y=\obscov+\Cov_{X\sim\mu_0}(\pto(X))$.
\end{proposition}

\begin{proof}
By condition~(M1) of Assumption~\ref{ass:observation_assumption}, we have $\|\nabla\pto_i(x)\|_{\precmat_0^{-1}}\leq C\e^{M(x)}$ for $i=1,\ldots,q$, so that the Jacobian $\linear_\pto(X)$ is square-integrable under suitable integrability of $\e^{M(X)}$, and thus $\overline{\linear}_{\!\pto}$ and $\matR_{\pto}$ are finite. See Section~\ref{sec:moment_PI} for the exact conditions.
For additive Gaussian noise, we have $\overline{\covmat}_{Y|X}=\obscov$, $\overline{\fisher}_{Y|X}=\obscov^{-1}$ and $\E[Y\mid X]=\pto(X)$. Thus, the claimed upper bound directly follows.
For the lower bound, we first derive the joint Fisher information $\fisher_{X,Y}$. 
Since the parameter and data gradients $\vecs_{X|Y}$ and $\vecs_{Y|X}$ can be expressed as
\[
\vecs_{X|Y}(X\mid Y)=\vecs_X(X)+\linear_\pto(X)^\top\obscov^{-1}\,\xi_{\mathrm{obs}},
\qquad
\vecs_{Y|X}(Y\mid X)=-\obscov^{-1}\,\xi_{\mathrm{obs}},
\]
the cross moment of $\fisher_{X,Y}$ takes the form $\matB_{XY}=-\overline{\linear}_{\!\pto}^{\top}\obscov^{-1}$.
For additive Gaussian noise, $\diagnostic_{\mathrm{df}}=\E_{X\sim\mu_0}[\linear_\pto(X)^\top\obscov^{-1}\linear_\pto(X)]$, so that the averaged posterior Fisher information becomes
\[
\overline{\fisher}_{X|Y}=\fisher_X+\diagnostic_{\mathrm{df}}
=\fisher_X+\matR_{\pto}+\overline{\linear}_{\!\pto}^{\top}\obscov^{-1}\overline{\linear}_{\!\pto}.
\]
Substituting $\overline{\fisher}_{Y|X}=\obscov^{-1}$, $\matB_{XY}=-\overline{\linear}_{\!\pto}^{\top}\obscov^{-1}$ and the above expression of $\overline{\fisher}_{X|Y}$ into~\eqref{eq:mi_predictive_fisher}, we obtain
\[
\widetilde\fisher_Y
=\obscov^{-1}-\obscov^{-1}\overline{\linear}_{\!\pto}\big(\fisher_X+\matR_{\pto}+\overline{\linear}_{\!\pto}^{\top}\obscov^{-1}\overline{\linear}_{\!\pto}\big)^{-1}\overline{\linear}_{\!\pto}^{\top}\obscov^{-1}.
\]
Applying the Woodbury identity, we then get
\(
\widetilde\fisher_Y^{-1}=\obscov+\overline{\linear}_{\!\pto}(\fisher_X+\matR_{\pto})^{-1}\overline{\linear}_{\!\pto}^{\top},
\)
which concludes the proof.
\end{proof}

\begin{remark}[General additive noise]
For observation models with general additive noise that is independent of $X$ with a sufficiently smooth density $\rho_{\mathrm{obs}}$, we have $\overline{\covmat}_{Y|X}=\obscov=\covmat(\rho_{\mathrm{obs}})$ and $\overline{\fisher}_{Y|X}=\fisher(\rho_{\mathrm{obs}})$. The same argument as in the proof of Proposition~\ref{prop:mi_data_gaussian} then gives
\[
\frac12\log\frac{\det\big(\fisher(\rho_{\mathrm{obs}})^{-1}+\overline{\linear}_{\!\pto}(\fisher_X+\matR_{\pto})^{-1}\overline{\linear}_{\!\pto}^{\top}\big)}{\det\obscov}
\leq\info(X;Y)\leq
\frac12\log\frac{\det\covmat_Y}{\det\big(\fisher(\rho_{\mathrm{obs}})^{-1}\big)},
\]
where
\(
\matR_{\pto}=\E_{X\sim\mu_0}\big[
(\linear_\pto(X)-\overline{\linear}_{\!\pto})^\top\fisher(\rho_{\mathrm{obs}})
(\linear_\pto(X)-\overline{\linear}_{\!\pto})\big].
\)
\end{remark}

\paragraph{Historical and practical remarks.}

Several of the bounds in both the parameter-space approach~\eqref{eq:mi_parameter_bounds_comput} and the data-space approach~\eqref{eq:mi_data_bounds_comput} have appeared in the literature.
For a Gaussian prior, the parameter-space upper bound is the information-based design criterion of~\citet{cui2026subspace}, obtained there from the data-free dimensional certificate (cf.~Corollary~\ref{cor:data_free_dim}).
For Gaussian observation models and general priors, the data-space upper bound is the covariance-based criterion of~\citet{cui2026subspace}, whereas the parameter-space lower bound was obtained by~\citet{maio2026multi} using the Bayesian approximation error approach~\citep[Chapter~7]{kaipio2006statistical} and by~\citet{gruhlke2026gradient} using an ensemble Kalman update.
The data-space lower bound follows from the bound on $\fisher_Y^{-1}$ of~\citet[Proposition~4]{doumbouya2026certified}.
Following~\citet{doumbouya2026certified}, all these bounds naturally fit into the framework set up in Corollary~\ref{cor:mi_bounds}.

In applying Corollary~\ref{cor:mi_bounds} to derive these computable bounds, both upper bounds follow directly, whereas both lower bounds require further relaxations. In the parameter-space approach, the relaxation is on the averaged posterior covariance $\overline{\covmat}_{X|Y}$ as in the estimate~\eqref{eq:mi_linear_estimator}, and in the data-space approach, it is on the Fisher information $\fisher_Y$ of the data (cf.~Proposition~\ref{prop:mi_predictive_fisher}).
Both relaxations only capture the linear dependence of the data on the parameter, through either the cross-covariance $\covmat_{XY}$ or the mean Jacobian $\overline{\linear}_{\!\pto}$, so the lower bounds can be loose for strongly nonlinear parameter-to-observable maps.
For example, consider the scalar observation model $Y=X^2+\xi_{\mathrm{obs}}$ with additive Gaussian noise and Gaussian prior $X\sim\mathcal N(0,\sigma^2)$. By the symmetry of the prior, we have $\covmat_{XY}=\E[X^3]=0$ and $\overline{\linear}_{\!\pto}=\E[2X]=0$, so both lower bounds vanish, although the data inform the magnitude of $X$.

Those bounds also come with different requirements. Under Assumption~\ref{ass:observation_assumption}, both upper bounds are available for a differentiable parameter-to-observable map, but they rely on different information. The data-space upper bound uses only the covariance of $\pto(X)$ and the averaged Fisher information $\overline{\fisher}_{Y|X}$ of the observation model with respect to the data, which is constant for additive noise. 
It does not require the gradient of $\pto$, so it remains valid for nondifferentiable parameter-to-observable maps and for any prior under which $\pto(X)$ has finite second moments.
The parameter-space upper bound instead accommodates general observation models through the data-free diagnostic matrix $\diagnostic_{\mathrm{df}}=\E_{X\sim\mu_0}[\likefisher(X)]$, at the cost of requiring gradients of $\pto$ and a finite Fisher information $\fisher_X$ of the prior.

For data feature selection, these bounds depend on the data feature $Y_\iota=\matO_s^\top Y$ in different ways.
The data-space bounds depend on the selection explicitly, through projections of fixed matrices.
They give the objective functions $J_\pm$ of Proposition~\ref{prop:mi_batch}, with $\fisher_Y$ replaced by its upper bound $\widetilde\fisher_Y$ in $J_-$.
Thus, the bound-optimal data features of Remark~\ref{rem:mi_eigen}, the greedy sensor selection of Remark~\ref{rem:mi_greedy}, and the information loss certificate of Theorem~\ref{thm:mi_nested} apply directly.
The parameter-space bounds depend on the selection implicitly. The lower bound involves $\covmat_{\smash{0}}^{}-\covmat_{XY}^{}\matO_s^{}(\matO_s^\top\covmat_Y^{}\matO_s^{})^{-1}\matO_s^\top\covmat_{XY}^\top$, while the upper bound involves the diagnostic matrix of the selected experiment, for instance $\E_{X\sim\mu_0}[\linear_\pto(X)^\top\matO_s(\matO_s^\top\obscov\matO_s)^{-1}\matO_s^\top\linear_\pto(X)]$ for additive Gaussian noise.
Optimizing the parameter-space bounds over the feature matrices therefore requires alternative matrix factorization techniques.

\paragraph{Joint data and parameter reduction.}

It is also natural to consider the joint effect of selecting data and parameter features.
Let $Y_\iota=\phi(Y)=\matO_s^\top Y$ be the data feature and $\Theta_\tau=\varphi(X)=\matV_m^\top X$ the parameter feature. Suppose that both feature matrices have full column rank.
By~\eqref{eq:mi_data_loss} with $P=X$, the information lost by reducing the data to $Y_\iota$ is
\[
\info(X;Y)-\info(X;Y_\iota)
=\info(X;Y\mid Y_\iota)
=\E_Y\big[\dkl(\mu^Y\,\|\,\mu^{Y_\iota})\big].
\]
For the experiment that observes only $Y_\iota$, we further reduce the parameter to $\Theta_\tau$.
By~\eqref{eq:data_free_mutual_information} of Proposition~\ref{prop:data_free}, the additional information loss is
\[
\info(X;Y_\iota)-\info(\Theta_\tau;Y_\iota)
=\info(X;Y_\iota\mid\Theta_\tau)
=\E_{Y_\iota}\big[\dkl(\mu^{Y_\iota}\,\|\,\apostkl{\varphi}^{Y_\iota})\big].
\]
Adding these two identities gives the total information loss $\info(X;Y)-\info(\Theta_\tau;Y_\iota)$, which can also be expressed as the expected KL divergence of $\mu^Y$ from its approximation $\apostkl{\varphi}^{Y_\iota}$ using both features. This gives
\begin{equation}\label{eq:mi_joint_split}
\E_Y\big[\dkl(\mu^Y\,\|\,\apostkl{\varphi}^{Y_\iota})\big]
=\info(X;Y\mid Y_\iota)+\info(X;Y_\iota\mid\Theta_\tau).
\end{equation}
The first term on the right-hand side of~\eqref{eq:mi_joint_split} quantifies the information loss due to data reduction. We can directly apply the preceding results to bound this term and guide the selection of data features. In particular, Theorem~\ref{thm:mi_nested} gives
\[
\info(X;Y\mid Y_\iota) \leq J_+(\matI_q)-J_+(\matO_s),
\]
so that minimizing this bound is equivalent to maximizing the design objective $J_+(\matO_s)$.
We thus focus on parameter reduction for a fixed data feature $Y_\iota$, for which the corresponding information loss is quantified by $\info(X;Y_\iota\mid\Theta_\tau)$ as in~\eqref{eq:mi_joint_split}.
As in the preceding discussion of $\info(X;Y)$, we can bound this quantity from either the parameter-space or the data-space perspective.

In the \emph{parameter-space} view, the data-free dimension reduction results of Section~\ref{sec:data_free} apply directly to $\info(X;Y_\iota\mid\Theta_\tau)$.
Let $\diagnostic_{\mathrm{df}}(\phi)$ denote the data-free diagnostic matrix~\eqref{eq:data_free_diagnostic} for the selected data feature $Y_\iota$ and consider the case with Gaussian priors.
For a $\precmat_0$-orthonormal basis $\matU_\perp$ of $\ker(\matV_m^\top)$, Corollary~\ref{cor:data_free_dim} gives
\begin{equation}\label{eq:mi_parameter_loss}
\info(X;Y_\iota\mid\Theta_\tau)
\leq\frac12\log\det\big(\matI_{d-m}
+\matU_\perp^\top\diagnostic_{\mathrm{df}}(\phi)\matU_\perp^{}\big),
\end{equation}
in which $\log\det$ can be replaced by a trace for more general priors up to a constant (cf. Proposition~\ref{prop:data_free}).

For an observation model with additive noise, $Y=\pto(X)+\xi_{\mathrm{obs}}$, the selected data feature corresponds to a reduced observation model 
\[
Y_\iota^{}=\pto_\iota^{}(X)+\xi_\iota^{},
\qquad 
\pto_\iota^{}(x)=\matO_s^\top\pto(x),
\qquad 
\xi_\iota^{}=\matO_s^\top\xi_{\mathrm{obs}}.
\]
Then Corollary~\ref{cor:data_free_forward_kl} gives an explicit bound in terms of the output-reduced parameter-to-observable map,
\begin{equation}\label{eq:mi_parameter_loss_forward}
\info(X;Y_\iota\mid\Theta_\tau)
\leq\frac12\,e_{\matM_\iota}(\varphi,\pto_\iota)
=\frac12\,\trace\big(\matM_\iota\,\overline{\covmat}_{\pto_\iota(X)|\Theta_\tau}\big),
\end{equation}
where $e_{\matM_\iota}(\varphi,\pto_\iota)$ is the approximation error of $\matM_\iota^{1/2}\pto_\iota$ in Section~\ref{sec:forward} and
\(
\overline{\covmat}_{\pto_\iota(X)|\Theta_\tau}
=\E_{\Theta_\tau\sim\mu_{0,\tau}}\big[\Cov_{X\sim\mu_0(\cdot\mid\Theta_\tau)}\big(\pto_\iota(X)\big)\big].
\)
% \[
% \overline{\covmat}_{\pto_\iota(X)|\Theta_\tau}
% =\E_{X\sim\mu_0}\Big[\big(\pto_\iota(X)-\E_{X\sim\mu_0}[\pto_\iota(X)\mid\varphi(X)]\big)^{\otimes2}\Big].
% \]
Here $\matM_\iota$ is an upper bound on the Hessian of the negative log-density of $\xi_\iota$, for instance $\matM_\iota^{} = (\matO_s^\top\obscov\matO_s^{})^{-1}$ for Gaussian noise $\xi_{\mathrm{obs}}\sim\mathcal N(0,\obscov)$.

The \emph{data-space} perspective offers a complementary bound to~\eqref{eq:mi_parameter_loss_forward}, similar to the dimensional refinement of the parameter reduction certificate in Corollary~\ref{cor:data_free_dim}, without requiring a Gaussian prior.
We consider additive noise observation models where $\xi_\mathrm{obs}$ has a sufficiently smooth Lebesgue density $\rho_{\mathrm{obs}}$. The reduced noise $\xi_\iota$ has a density $\rho_\iota$ with covariance $\covmat(\rho_\iota)=\matO_s^\top\obscov\matO_s^{}$.
Since the law of $Y_\iota$ conditioned on $(\Theta_\tau,X)$ is the same as that conditioned on $X$ alone, applying Proposition~\ref{prop:mi_conditional} with $A=Y_\iota$, $B=X$ and $C=\Theta_\tau$ gives
\begin{equation}\label{eq:mi_parameter_loss_data}
\info(X;Y_\iota\mid\Theta_\tau)
\leq\frac12\log\det\big(
\overline{\fisher}_{Y_\iota|X}\,\overline{\covmat}_{Y_\iota|\Theta_\tau}\big),
\end{equation}
where $\overline{\fisher}_{Y_\iota|X}=\fisher(\rho_\iota)$ and $\overline{\covmat}_{Y_\iota|\Theta_\tau} =\covmat(\rho_\iota)+\overline{\covmat}_{\pto_\iota(X)|\Theta_\tau}$.
Since $\overline{\fisher}_{Y_\iota|X}\,\overline{\covmat}_{Y_\iota|\Theta_\tau}=\fisher(\rho_\iota)\covmat(\rho_\iota)\big(\matI_s+\covmat(\rho_\iota)^{-1}\overline{\covmat}_{\pto_\iota(X)|\Theta_\tau}\big)$, the bound~\eqref{eq:mi_parameter_loss_data} splits into
\begin{equation}\label{eq:mi_joint_forward}
\info(X;Y_\iota\mid\Theta_\tau)
\leq\frac12\log\det\big(\fisher(\rho_\iota)\covmat(\rho_\iota)\big)
+\frac12\log\det\big(\matI_s+\covmat(\rho_\iota)^{-1}\overline{\covmat}_{\pto_\iota(X)|\Theta_\tau}\big),
\end{equation}
where the first term is nonnegative by the Cram\'er--Rao bound.
Compared with the trace bound~\eqref{eq:mi_parameter_loss_forward}, for Gaussian observation noise we have $\fisher(\rho_\iota)\covmat(\rho_\iota)=\matI_s$ and $\covmat(\rho_\iota)^{-1}=\matM_\iota$, so that the log-determinant bound~\eqref{eq:mi_joint_forward} sharpens~\eqref{eq:mi_parameter_loss_forward}.

\begin{remark}[Connection with active subspace]\label{rmk:mi_AS}\!\!\!\!
Both bounds~\eqref{eq:mi_parameter_loss_forward} and~\eqref{eq:mi_joint_forward} on the parameter reduction term involve the averaged conditional covariance $\overline{\covmat}_{\pto_\iota(X)|\Theta_\tau}$, which, similar to global sensitivity analysis, can be difficult to construct.
Instead, we can bound it from above when the prior satisfies the subspace Poincar\'e inequality~\eqref{eq:subspace_poincare}. With a $\precmat_0$-orthonormal basis $\matU_\perp$ of $\ker(\matV_m^\top)$, we have
\begin{equation}\label{eq:mi_cond_cov_AS}
\matM_\iota^{1/2}\overline{\covmat}_{\pto_\iota(X)|\Theta_\tau}\matM_\iota^{1/2}
\preceq\Cp^{\mathrm{sub}}(\mu_0,\mathcal V_m) \, \E_{X\sim\mu_0}\big[\linear_{\iota,\perp}(X)\linear_{\iota,\perp}(X)^\top\big],
\end{equation}
where $\linear_{\iota,\perp}(x)=\matM_\iota^{1/2}\matO_s^\top\linear_\pto(x)\matU_\perp^{}$ is the whitened Jacobian of $\pto_\iota$ restricted to $\ker(\matV_m^\top)$.
Taking the trace of the above matrix inequality recovers the active subspace certificate for the output-reduced map,
\[
e_{\matM_\iota}(\matV_m,\pto_\iota)\leq\Cp^{\mathrm{sub}}(\mu_0,\mathcal V_m)\,\mathcal R_{\precmat_0^{-1}}\big(\matV_m,\matH_{\matM_\iota}(\pto_\iota)\big),
\]
where 
\[
\matH_{\matM_\iota}(\pto_\iota) =\E_{X\sim\mu_0}[\linear_\pto(X)^\top\matO_s^{}\matM_\iota^{}\matO_s^\top\linear_\pto(X)], 
\qquad
\mathcal R_{\precmat_0^{-1}}(\matV_m,\matH )=\trace(\matU_\perp^\top\matH\matU_\perp^{})
\]
are the active subspace matrix and the reconstruction error of Corollary~\ref{cor:AS_vector_valued}.
The above certificate also corresponds to the input term of $\mathcal R_{\Sigma,\matM}(\matV_m,\matU_s,\pto)$ in the coupled input--output reduction (cf.~Corollary~\ref{cor:AS_input_output}), with $\Sigma=\precmat_0^{-1}$, $\matU_s=\matM^{-1}\matO_s$, and $\matM$ such that $\matO_s^\top\matM^{-1}\matO_s^{}=\matM_\iota^{-1}$.
In this case, the data reduction term $\info(X;Y\mid Y_\iota)$ in~\eqref{eq:mi_joint_split} plays the role of its output truncation term.
Trace bounds of this type on the total information loss were derived in~\citet{baptista2022gradient} and~\citet{chen2025coupled} using the Jacobian of the parameter-to-observable map.
\end{remark}

\begin{remark}[Comparing parameter- and data-space bounds]\!\!
For Gaussian observation noise, the data-free diagnostic matrix coincides with the active subspace matrix, $\diagnostic_{\mathrm{df}}(\phi)=\matH_{\matM_\iota}(\pto_\iota)$, so that $\matU_\perp^\top\diagnostic_{\mathrm{df}}(\phi)\matU_\perp^{}=\E_{X\sim\mu_0}[\linear_{\iota,\perp}(X)^\top\linear_{\iota,\perp}(X)]$.
If the prior is also Gaussian, we have $\Cp^{\mathrm{sub}}(\mu_0,\mathcal V_m)=1$.
Thus, the parameter-space bound~\eqref{eq:mi_parameter_loss} and the data-space bound~\eqref{eq:mi_joint_forward}, combined with the matrix inequality~\eqref{eq:mi_cond_cov_AS}, give
\[
\begin{aligned}
\info(X;Y_\iota\mid\Theta_\tau)
\leq\frac12\min\Big\{
& \log\det\big(\matI_{d-m}+\E_{X\sim\mu_0}[\linear_{\iota,\perp}(X)^\top\linear_{\iota,\perp}(X)]\big),\\
& \log\det\big(\matI_s+\E_{X\sim\mu_0}[\linear_{\iota,\perp}(X)\linear_{\iota,\perp}(X)^\top]\big)
\Big\}.
\end{aligned}
\]
Although these bounds coincide for a linear parameter-to-observable map by Sylvester's determinant identity, there is no strict order between them for a nonlinear $\pto$---the parameter-space bound averages the inner products of the columns of $\linear_{\iota,\perp}(X)$, and the data-space bound averages those of its rows.
In addition, the parameter-space bound~\eqref{eq:mi_parameter_loss} requires a Gaussian prior but applies to general observation models, whereas the data-space bound~\eqref{eq:mi_joint_forward} requires additive noise and needs the subspace Poincar\'e inequality to bound $\overline{\covmat}_{\pto_\iota(X)|\Theta_\tau}$.
\end{remark}

Joint data and parameter reduction has also been approached from several related perspectives.
\citet{cui2023scalable} controlled the joint reduction error using the Hellinger distance, which results in a covariance-based data reduction, similar to the data-space upper bound of Proposition~\ref{prop:mi_data_gaussian}, followed by a parameter reduction guided by the data-free conditional variance certificate~\eqref{eq:data_free_pi}.
This principle has also been explored in various applications. For example, \citet{aigner2025stochastic} combine principal component and canonical correlation analyses for electromagnetic inversion, and \citet{cui2016scalable} combine likelihood-informed parameter reduction with a reduced basis for the model outputs in atmospheric remote sensing. In seismic inversion, \citet{grana2019uncertainty} use principal component analysis for both the parameter and the data, and \citet{aleardi2021gradient} use discrete cosine transforms to accelerate posterior sampling. % 
In these applications, reducing the data lowers the cost of evaluating the likelihood and can improve the accuracy of surrogate models of the parameter-to-observable map, which complements the computational savings from parameter reduction.

\subsection{Goal-oriented design}\label{sec:mi_prediction}

When the goal of inference is a quantity of interest $P=\vqoi(X)\in\R^p$, with $p\ll d$, rather than the entire parameter $X$, data collection should be steered towards this goal.
To see this, note that since $P$ is a function of $X$, the mutual information factorizes as
\begin{equation}\label{eq:mi_goal_chain}
\info(X;Y)=\info(P;Y)+\info(X;Y\mid P),
\end{equation}
where the gap $\info(X;Y\mid P)$ is the information the data provide about parameters that give the same prediction. In this way, maximizing $\info(X;Y)$ can lead to a different design from maximizing $\info(P;Y)$.
For example, in the advection--diffusion problem of Section~\ref{sec:adv_example_soln}, each Fourier coefficient of the data, $\hat Y_k=a_kX_k+\hat\xi_k$, independently informs the corresponding parameter coefficient $X_k$. However, the quantity of interest, which is the average exposure $P=b^\top X$, only depends on the constant mode and the odd-frequency sine modes, as $b_k=0$ for all other modes. Thus, the data coefficients $\hat Y_k$ with $b_k=0$ can be discarded in the goal-oriented setting, as they contribute to $\info(X;Y)$ only through the gap $\info(X;Y\mid P)$.
Such goal-oriented design has been investigated for linear-Gaussian inverse problems with linear predictions~\citep{attia2018goal,wu2023offline}, building on goal-oriented inference and posterior approximations of~\citet{lieberman2013goal} and~\citet{spantini2017goal}.

Corollary~\ref{cor:mi_bounds} offers a more general treatment that can be applied to nonlinear parameter-to-observable maps and nonlinear predictions.
Here we restate its bounds on $\info(P;Y)$. From the \emph{prediction-space} perspective, we have
\[
\frac12\log\frac{\det\big(\fisher_P^{-1}\big)}{\det\overline{\covmat}_{P|Y}}
\leq\info(P;Y)\leq
\frac12\log\frac{\det\covmat_P}{\det\big(\overline{\fisher}_{P|Y}^{-1}\big)},
\]
and, from the \emph{data-space} perspective, we have
\[
\frac12\log\frac{\det\big(\fisher_Y^{-1}\big)}{\det\overline{\covmat}_{Y|P}}
\leq\info(P;Y)\leq
\frac12\log\frac{\det\covmat_Y}{\det\big(\overline{\fisher}_{Y|P}^{-1}\big)}.
\]
Several terms are already computable.
The covariances $\covmat_P$ and $\covmat_Y$ can be estimated from prior samples of $P$ and $Y$.
By Remark~\ref{rem:mi_best_linear}, the averaged conditional covariances are bounded as
\begin{equation}\label{eq:mi_prediction_cov}
\overline{\covmat}_{P|Y}\preceq\covmat_P-\covmat_{PY}^{}\covmat_Y^{-1}\covmat_{PY}^\top,
\qquad
\overline{\covmat}_{Y|P}\preceq\covmat_Y-\covmat_{PY}^\top\covmat_P^{-1}\covmat_{PY}^{},
\end{equation}
where $\covmat_{PY}=\Cov(P,Y)$ can be estimated from joint samples of $(P,Y)$.
The Fisher information  $\fisher_Y$ of the data does not depend on the prediction, so it can be bounded as $\fisher_Y\preceq\widetilde\fisher_Y$ using Proposition~\ref{prop:mi_predictive_fisher}.
In addition, the Fisher information $\fisher_P$ of the prediction is independent of the design, so even if it is intractable, the prediction-space lower bound can still be used to compare designs.

The remaining task is to find computationally tractable estimates of the averaged conditional Fisher information matrices $\overline{\fisher}_{P|Y}$ and $\overline{\fisher}_{Y|P}$ in the upper bounds.
The former involves the log-density gradient $\vecs_{P|Y}$ of the posterior distribution $\nu^y$ of the prediction, which is only defined implicitly as the pushforward of $\mu^y$ under $\vqoi$.
Similarly, the latter involves the log-density gradient $\vecs_{Y|P}$ of the data given the prediction, which is also only defined implicitly by averaging the likelihood over the level sets of $\vqoi$.
For general nonlinear predictions, evaluating the corresponding densities requires exploiting the geometry of these level sets, so that their log-density gradients typically involve second derivatives of $\vqoi$.
We therefore discuss two special settings in which this difficulty can be avoided, and a linear surrogate for nonlinear predictions based on the active subspace.
Along the way, we also provide estimates of $\fisher_P$, so that the prediction-space lower bound can be evaluated.

\providecommand{\noisyP}{P_{\!\!\varepsilon}}

\paragraph{Noisy predictions.}
\citet{doumbouya2026certified} consider noisy quantities of interest, $\noisyP=\vqoi(X)+\varepsilon Z$ with $Z\sim\mathcal N(0,\matI_p)$ independent of $(X,Y)$.
In this way, $\noisyP$ has a smooth density and can be interpreted as an additional observation, conditionally independent of $Y$ given $X$.
The joint law of $(X,\noisyP,Y)$ has the Lebesgue density
\[
\rho_{X,\noisyP,Y}(x,z,y) \propto \rho_0(x)\,\rho_{Y|X}(y\mid x)\,\exp\Big(-\frac{\|z-\vqoi(x)\|_2^2}{2\varepsilon^2}\Big).
\]
Its log-density gradients with respect to $x$, $z$ and $y$ are
\[
\vecs_{X|Y}(x\mid y)+\varepsilon^{-2}\linear_{\!\vqoi}(x)^\top\big(z-\vqoi(x)\big),
\qquad
-\varepsilon^{-2}\big(z-\vqoi(x)\big),
\qquad
\vecs_{Y|X}(y\mid x),
\]
respectively. Thus, the joint Fisher information is
\[
\fisher_{X,\noisyP,Y}=
\begin{bmatrix}
\overline{\fisher}_{X|Y}+\varepsilon^{-2}\E\big[\linear_{\!\vqoi}(X)^\top\linear_{\!\vqoi}(X)\big] & -\varepsilon^{-2}\,\overline{\linear}_{\!\!\vqoi}^\top & \matB_{XY}\\
-\varepsilon^{-2}\,\overline{\linear}_{\!\!\vqoi} & \varepsilon^{-2}\,\matI_p & 0\\
\matB_{XY}^\top & 0 & \overline{\fisher}_{Y|X}
\end{bmatrix},
\]
where $\matB_{XY} = \E_{(X,Y)\sim\mathbb P_{X,Y}}[ \vecs_{X|Y}(X\mid Y)\,\vecs_{Y|X}(Y\mid X)^\top]$ as in Proposition~\ref{prop:mi_predictive_fisher} and $\overline{\linear}_{\!\!\vqoi}=\E_{X\sim\mu_0}[\linear_{\!\vqoi}(X)]$.
Applying Lemma~\ref{lem:mi_linear_fisher} to $\noisyP$ as a linear feature of $(X,\noisyP)$ and to $Y$ as a linear feature of $(X,Y)$, together with the Woodbury identity, we obtain
\begin{equation}\label{eq:mi_noisy_fisher}
\begin{alignedat}{2}
\fisher_{\noisyP}&\preceq\widetilde\fisher_{\noisyP}
&&{}:=\Big(\varepsilon^2\matI_p+\overline{\linear}_{\!\!\vqoi}\big(\fisher_X+\varepsilon^{-2}\matR_{\vqoi}\big)^{-1}\overline{\linear}_{\!\!\vqoi}^\top\Big)^{-1},\\
\overline{\fisher}_{\noisyP|Y}&\preceq\widetilde\fisher_{\noisyP|Y}
&&{}:=\Big(\varepsilon^2\matI_p+\overline{\linear}_{\!\!\vqoi}\big(\overline{\fisher}_{X|Y}+\varepsilon^{-2}\matR_{\vqoi}\big)^{-1}\overline{\linear}_{\!\!\vqoi}^\top\Big)^{-1},\\
\overline{\fisher}_{Y|\noisyP}&\preceq\widetilde\fisher_{Y|\noisyP}
&&{}:=\overline{\fisher}_{Y|X}-\matB_{XY}^\top\big(\overline{\fisher}_{X|Y}+\varepsilon^{-2}\E\big[\linear_{\!\vqoi}(X)^\top\linear_{\!\vqoi}(X)\big]\big)^{-1}\matB_{XY}^{},
\end{alignedat}
\end{equation}
where $\matR_{\vqoi}=\E_{X\sim\mu_0}\big[(\linear_{\!\vqoi}(X)-\overline{\linear}_{\!\!\vqoi})^\top(\linear_{\!\vqoi}(X)-\overline{\linear}_{\!\!\vqoi})\big]$. 
Note that $\matR_{\vqoi}$ is finite under condition~(Q1) of Assumption~\ref{ass:qoi_assumption} if, for instance, $\mu_0$ satisfies the Poincar\'e inequality (cf.~Section~\ref{sec:moment_PI}).
Together with the covariances $\covmat_{\noisyP}=\covmat_P+\varepsilon^2\matI_p$ and $\covmat_{\noisyP Y}=\covmat_{PY}$, Corollary~\ref{cor:mi_bounds} and~\eqref{eq:mi_prediction_cov} give the computable prediction-space bounds on $\info(\noisyP;Y)$,
\begin{equation}\label{eq:mi_noisy_prediction_bounds}
\frac12\log\frac{\det\big(\widetilde\fisher_{\noisyP}^{-1}\big)}{\det\big(\covmat_{\noisyP}-\covmat_{PY}^{}\covmat_Y^{-1}\covmat_{PY}^\top\big)}
\leq\info(\noisyP;Y)\leq
\frac12\log\frac{\det\covmat_{\noisyP}}{\det\big(\widetilde{\fisher}_{\noisyP|Y}^{-1}\big)},
%\frac12\log\det\big(\covmat_{\noisyP}\,\widetilde\fisher_{\noisyP|Y}\big),
\end{equation}
and the computable data-space bounds
\begin{equation}\label{eq:mi_noisy_data_bounds}
\frac12\log\frac{\det\big(\widetilde\fisher_Y^{-1}\big)}{\det\big(\covmat_Y-\covmat_{PY}^\top\covmat_{\noisyP}^{-1}\covmat_{PY}^{}\big)}
\leq\info(\noisyP;Y)\leq
\frac12\log\frac{\det\covmat_Y}{\det\big(\widetilde\fisher_{Y|\noisyP}^{-1}\big)}.
%\frac12\log\det\big(\covmat_Y\,\widetilde\fisher_{Y|\noisyP}\big).
\end{equation}
Since $\noisyP$ is a noisy version of $P$, the data-processing inequality (cf.~Lemma~\ref{lem:data_processing}) gives $\info(\noisyP;Y)\leq\info(P;Y)$, with $\info(\noisyP;Y)\to\info(P;Y)$ as $\varepsilon\to0$.
Thus, the lower bounds on $\info(\noisyP;Y)$ also bound $\info(P;Y)$ from below, but the upper bounds on $\info(\noisyP;Y)$ do not bound $\info(P;Y)$ from above.
Moreover, as $\varepsilon\to0$, the terms scaled by $\varepsilon^{-2}$ may make the bounds degenerate for nonlinear predictions.

\paragraph{Linear predictions.}
For a linear prediction $P=\vqoi X$ with $\vqoi\in\R^{p\times d}$ of rank $p$, the Fisher information matrices $\fisher_P$, $\overline{\fisher}_{P|Y}$ and $\overline{\fisher}_{Y|P}$ can be bounded using Lemma~\ref{lem:mi_linear_fisher}.
In the prediction space, this gives
\begin{equation}\label{eq:mi_linear_prediction_fisher}
\fisher_P\preceq(\vqoi\fisher_X^{-1}\vqoi^\top)^{-1},
\qquad
\overline{\fisher}_{P|Y}\preceq(\vqoi\,\overline{\fisher}_{X|Y}^{-1}\vqoi^\top)^{-1},
\end{equation}
so that the prediction-space bounds become
\begin{equation}\label{eq:mi_linear_goal}
\frac12\log\frac{\det(\vqoi\fisher_X^{-1}\vqoi^\top)}{\det\big(\covmat_P-\covmat_{PY}^{}\covmat_Y^{-1}\covmat_{PY}^\top\big)}
\leq\info(P;Y)\leq
\frac12\log\frac{\det \covmat_P}{\det(\vqoi\,\overline{\fisher}_{X|Y}^{-1}\vqoi^\top)}.
\end{equation}
The denominator of the upper bound in~\eqref{eq:mi_linear_goal} involves $\range(\overline{\fisher}_{X|Y}^{-1}\vqoi^\top)$, which, in the linear-Gaussian case, coincides with the goal-oriented inference-for-prediction subspace of~\citet{lieberman2013goal}.

In the data space, let $\matU\in\R^{d\times(d-p)}$ be a basis of $\ker(\vqoi)$ and write $X=\vqoi^\dagger P+\matU X_\perp$.
With this linear change of variables, the gradients of the log-density of $(X_\perp,Y)$ given $P$ with respect to $x_\perp$ and $y$ are $\matU^\top\vecs_{X|Y}$ and $\vecs_{Y|X}$, so that the averaged Fisher information of $(X_\perp,Y)$ given $P$ is
\[
\begin{bmatrix}
\matU^\top\overline{\fisher}_{X|Y}\matU & \matU^\top\matB_{XY}^{}\\
\matB_{XY}^\top\matU & \overline{\fisher}_{Y|X}
\end{bmatrix}.
\]
Applying Lemma~\ref{lem:mi_linear_fisher} to $Y$ as a linear feature of $(X_\perp,Y)$ given $P$ then gives
\[
\overline{\fisher}_{Y|P}\preceq\overline{\fisher}_{Y|X}-\matB_{XY}^\top\matU\big(\matU^\top\overline{\fisher}_{X|Y}\matU\big)^{-1}\matU^\top\matB_{XY}^{}.
\]
Since $\overline{\fisher}_{X|Y}^{1/2}\matU$ and $\overline{\fisher}_{X|Y}^{-1/2}\vqoi^\top$ span complementary orthogonal subspaces, using the projection identity 
% \[
% \matU(\matU^\top\matM\matU)^{-1}\matU^\top=\matM^{-1}-\matM^{-1}\vqoi^\top(\vqoi\matM^{-1}\vqoi^\top)^{-1}\vqoi\matM^{-1}, 
% \qquad 
% \matM=\overline{\fisher}_{X|Y},
% \]
\[
\matU(\matU^\top\overline{\fisher}_{X|Y}\matU)^{-1}\matU^\top=\overline{\fisher}_{X|Y}^{-1}-\overline{\fisher}_{X|Y}^{-1}\vqoi^\top(\vqoi\overline{\fisher}_{X|Y}^{-1}\vqoi^\top)^{-1}\vqoi\overline{\fisher}_{X|Y}^{-1}, 
\]
the bound can be expressed without $\matU$ as
\begin{equation}\label{eq:mi_linear_data_fisher}
\overline{\fisher}_{Y|P}\preceq\widetilde\fisher_{Y|P}:=\widetilde\fisher_Y+\matB_{XY}^\top\,\overline{\fisher}_{X|Y}^{-1}\vqoi^\top\big(\vqoi\,\overline{\fisher}_{X|Y}^{-1}\vqoi^\top\big)^{-1}\vqoi\,\overline{\fisher}_{X|Y}^{-1}\matB_{XY}^{}.
\end{equation}
Thus, conditioning on a linear prediction increases the Fisher information estimate $\widetilde\fisher_Y$ of the data by a positive semidefinite correction, along the goal-oriented directions $\overline{\fisher}_{X|Y}^{-1}\vqoi^\top$ that also appear in the prediction-space bounds.
Together with $\fisher_Y\preceq\widetilde\fisher_Y$, the estimate~\eqref{eq:mi_linear_data_fisher} gives the computable data-space bounds
\begin{equation}\label{eq:mi_prediction_data_bounds}
\frac12\log\frac{\det\big(\widetilde\fisher_Y^{-1}\big)}{\det\big(\covmat_Y-\covmat_{PY}^\top\covmat_P^{-1}\covmat_{PY}^{}\big)}
\leq\info(P;Y)\leq
\frac12\log\frac{\det\covmat_Y}{\det\big(\widetilde\fisher_{Y|P}^{-1}\big)},
\end{equation}
where the lower bound also holds for nonlinear predictions.
For a linear prediction, the Jacobian $\linear_{\!\vqoi}=\vqoi$ is constant, so $\matR_{\vqoi}=0$ in the noisy-prediction estimates~\eqref{eq:mi_noisy_fisher}. In this case, the linear-prediction estimates~\eqref{eq:mi_linear_prediction_fisher} and~\eqref{eq:mi_linear_data_fisher} are the limits of~\eqref{eq:mi_noisy_fisher} as $\varepsilon\to0$.

\begin{remark}[Active subspace surrogate]\label{rem:mi_as_surrogate}
For nonlinear quantities of interest, the active subspace offers a linear surrogate to guide the design. 
Weighting the prediction by $\covmat_P^{-1}$, Corollary~\ref{cor:AS_vector_valued} shows that a linear feature $\Theta=\matV_{\!\vqoi}^\top X$, with $\matV_{\!\vqoi}\in\R^{d\times m}$ of rank $m$, approximates $P$ with error
\begin{equation}\label{eq:mi_as_surrogate_error}
\E\big[\|P-\E[P\mid\Theta]\|_{\covmat_P^{-1}}^2\big]\leq c\,\mathcal R_{\precmat_{\smash{0}}^{-1}}\big(\matV_{\!\vqoi},\matH_{\covmat_P^{-1}}(\vqoi)\big),
\end{equation}
where $\matH_{\covmat_P^{-1}}(\vqoi)=\E[\linear_{\!\vqoi}(X)^\top\covmat_P^{-1}\linear_{\!\vqoi}(X)]$ is the active subspace matrix of the prediction, and $c$ is a prior-dependent constant.  
Since the linear feature captures the nonlinear variation of the prediction, $\Theta=\matV_{\!\vqoi}^\top X$ can be used as a linear surrogate of $P$, although its output dimension $m$ may exceed $p$.
In this way, the linear-prediction bounds~\eqref{eq:mi_linear_goal} and~\eqref{eq:mi_prediction_data_bounds}, with $\vqoi$ replaced by $\matV_{\!\vqoi}^\top$, can be used to guide the design.
In particular, if the left-hand side of~\eqref{eq:mi_as_surrogate_error} vanishes, then $P=\E[P\mid\Theta]$ is a function of $\Theta$, and the data-processing inequality (cf.~Lemma~\ref{lem:data_processing}) gives $\info(P;Y)\leq\info(\Theta;Y)$, so that the upper bounds on $\info(\Theta;Y)$ also bound $\info(P;Y)$ from above.
\end{remark}

\paragraph{Summary of goal-oriented design criteria.}
For general nonlinear quantities of interest, the data-space lower bound only requires $\widetilde\fisher_Y$ and the covariance bound~\eqref{eq:mi_prediction_cov}, and the prediction-space lower bound can be used to compare designs without evaluating $\fisher_P$.
Thus, these lower bounds can be used directly for guiding the design without further assumptions on the quantity of interest.
For noisy predictions, both the lower and upper bounds in~\eqref{eq:mi_noisy_prediction_bounds} and~\eqref{eq:mi_noisy_data_bounds} are computable, and the same holds for linear predictions with~\eqref{eq:mi_linear_goal} and~\eqref{eq:mi_prediction_data_bounds}.
For nonlinear predictions without noise, the active subspace surrogate of Remark~\ref{rem:mi_as_surrogate} provides computable surrogates of the upper bounds.
Using the data-space estimates in the design objectives $J_\pm$, Proposition~\ref{prop:mi_batch} and Theorem~\ref{thm:mi_nested} can then extend data feature selection, such as sensor selection and data compression, to the goal-oriented setting.

\paragraph{Nonlinear regression and data compression.}

The covariance and Fisher information estimates used here both take the form of Schur complements. They are obtained from linear estimators of the conditional means and linear transformations of the log-density gradients, respectively.
They can be sharpened by nonlinear estimates.
For the covariances, condition~(i) of Lemma~\ref{lem:mi_linear_cov} allows us to improve on the best linear estimator of $P$ by fitting a regression function $\phi:\R^q\to\R^p$ to joint samples of $(P,Y)$.
Since the prediction dimension $p$ is often much smaller than the data dimension $q$, the regression estimate $\phi(Y)$ can also serve as a nonlinear data feature, and it is natural to ask how much information is lost by compressing the data in this way.

\begin{proposition}[Data compression by regression]\label{prop:mi_regression}
Let $Y_\iota=\phi(Y)\in\R^p$ be a square-integrable estimator of $P$ and define the residual second moment
\[
\matS_\phi=\E\big[(P-\phi(Y))^{\otimes2}\big].
\]
Under the assumptions of Proposition~\ref{prop:mi_conditional} on the prediction and its conditional laws, the information gain and the information loss of the data feature $Y_\iota$ satisfy
\begin{equation}\label{eq:mi_regression_gain_loss}
\frac12\log\frac{\det(\fisher_P^{-1})}{\det\matS_\phi} \leq\info(P;Y_\iota)\leq\info(P;Y),
\qquad
\info(P;Y\mid Y_\iota) \leq\frac12\log\det\big(\overline{\fisher}_{P|Y}\,\matS_\phi\big).
\end{equation}
The conditional mean $\phi_\star(Y)=\E[P\mid Y]$ maximizes the lower bound of the information gain $\info(P;Y_\iota)$ and minimizes the upper bound of the information loss $\info(P;Y\mid Y_\iota)$.
\end{proposition}

\begin{proof}
Applying Lemma~\ref{lem:mi_linear_cov}(i) with $A=P$, $B=Y_\iota$ and the function $g(y_\iota) = y_\iota$ gives
\(
\overline{\covmat}_{P|Y_\iota}\preceq\E\big[(P-Y_\iota)^{\otimes2}\big]=\matS_\phi.
\)
For the information gain, applying the lower bound of Proposition~\ref{prop:mi_conditional} with $A=P$, $B=Y_\iota$ and without the variable $C$ gives
\[
\info(P;Y_\iota)\geq-\frac12\log\det\big(\fisher_P\,\overline{\covmat}_{P|Y_\iota}\big)\geq\frac12\log\frac{\det(\fisher_P^{-1})}{\det\matS_\phi},
\]
and, since $Y_\iota$ is a function of $Y$, the data-processing inequality (cf.~Lemma~\ref{lem:data_processing}) gives $\info(P;Y_\iota)\leq\info(P;Y)$.
For the information loss, conditioning on $(Y,Y_\iota)$ is equivalent to conditioning on $Y$. Thus, the upper bound of Proposition~\ref{prop:mi_conditional} with $A=P$, $B=Y$ and $C=Y_\iota$ gives
\[
\info(P;Y\mid Y_\iota)
\leq\frac12\log\det\big(\overline{\fisher}_{P|Y}\,\overline{\covmat}_{P|Y_\iota}\big)
\leq\frac12\log\det\big(\overline{\fisher}_{P|Y}\,\matS_\phi\big).
\]
Finally, Lemma~\ref{lem:mi_linear_cov}(i) (with $A=P$, $B=Y$ and $g=\phi$) gives $\matS_\phi\succeq\overline{\covmat}_{P|Y}=\matS_{\phi_\star}$. As $\log\det$ is nondecreasing in the Loewner order, $\phi_\star$ maximizes the lower bound of the information gain and minimizes the upper bound of the information loss.
\end{proof}

Since $\fisher_P$ is independent of the design, minimizing $\log\det\matS_\phi$ over designs, with a regression function fitted for each design, maximizes the lower bound on the information gain in~\eqref{eq:mi_regression_gain_loss} without derivatives of the underlying models. 
For a given design, evaluating the upper bound on the information loss in~\eqref{eq:mi_regression_gain_loss} further requires an upper bound on $\overline{\fisher}_{P|Y}$, for instance, the Fisher information estimate~\eqref{eq:mi_linear_prediction_fisher} for a linear prediction.

The same nonlinear regression can also be applied to the data space. For any estimator $\widehat{\vecm}_{Y|P}:\R^p\to\R^q$ with square-integrable outputs, condition~(i) of Lemma~\ref{lem:mi_linear_cov} gives $\overline{\covmat}_{Y|P}\preceq\E[(Y-\widehat{\vecm}_{Y|P}(P))^{\otimes2}]$, so that
\[
\frac12\log\frac{\det\big(\widetilde\fisher_Y^{-1}\big)}{\det\E\big[(Y-\widehat{\vecm}_{Y|P}(P))^{\otimes2}\big]}\leq\info(P;Y),
\]
which can improve the data-space lower bound in~\eqref{eq:mi_prediction_data_bounds} whenever the residual is smaller than that of the best linear estimator.
The same applies to the Fisher information estimates, which can be improved by nonlinear transformations of the log-density gradients.
These regression techniques are particularly attractive for low-dimensional predictions, or for low-dimensional data features as in the greedy selection setting (cf.~Remark~\ref{rem:mi_greedy}).
These covariance-based lower bounds can be further sharpened using either the variational bound of~\citet{barber2003im} or non-Gaussian density estimates as in~\citet{li2026expected}.

\paragraph{Goal-oriented joint reduction.}
Data compression towards the quantity of interest also benefits the joint reduction of Section~\ref{sec:mi_param}.
Having selected a data feature $Y_\iota=\phi(Y)$, we can reduce the parameter to $\Theta_\tau=\varphi(X)=\matV_m^\top X$. Propagating the resulting posterior approximation $\apostkl{\varphi}^{y_\iota}$ through the quantity of interest $\vqoi$, we obtain the approximate posterior distribution of the prediction, $\widetilde\nu_\varphi^{y_\iota}=\vqoi_\sharp\,\apostkl{\varphi}^{y_\iota}$.
The expected approximation error can be decomposed as
\begin{equation}\label{eq:mi_prediction_split}
\E_Y\big[\dkl(\nu^Y\,\|\,\widetilde\nu_\varphi^{Y_\iota})\big]
=\info(P;Y\mid Y_\iota)+\E_{Y_\iota}\big[\dkl(\nu^{Y_\iota}\,\|\,\widetilde\nu_\varphi^{Y_\iota})\big],
\end{equation}
which follows from the density-ratio splitting argument in the proof of Lemma~\ref{lem:mi_properties}.
The first term of~\eqref{eq:mi_prediction_split} is the information about $P$ lost by the data reduction, whereas the second term is the error induced by the parameter reduction based on the selected data feature.
Applying the data-processing inequality, the second term can be further bounded as
\begin{equation}\label{eq:mi_prediction_joint}
\E_{Y_\iota}\big[\dkl(\nu^{Y_\iota}\,\|\,\widetilde\nu_\varphi^{Y_\iota})\big]
\leq\E_{Y_\iota}\big[\dkl(\mu^{Y_\iota}\,\|\,\apostkl{\varphi}^{Y_\iota})\big]
=\info(X;Y_\iota\mid\Theta_\tau).
\end{equation}

In this way, we obtain a goal-oriented certificate jointly in the data space and the parameter space.
The information loss $\info(P;Y\mid Y_\iota)$ due to data feature selection is bounded by Theorem~\ref{thm:mi_nested} for linear data features, or by the upper bound on the information loss as in Proposition~\ref{prop:mi_regression} for nonlinear regression estimates.
For linear data features, the parameter reduction error $\info(X;Y_\iota\mid\Theta_\tau)$ is bounded as in Section~\ref{sec:mi_param}, by either the parameter-space bound~\eqref{eq:mi_parameter_loss} or the data-space bound~\eqref{eq:mi_joint_forward}.
For nonlinear data features, the parameter-space bound still applies, whereas the data-space bound requires additional development, since the reduced experiment no longer has additive noise.

\newpage
\section{Functional inequalities via Markov semigroups}\label{sec:func_ineq}

Most results of this article are based on the Poincar\'e and logarithmic Sobolev inequalities.
As shown by the path-integral argument in the proof of Proposition~\ref{prop:W_linear}, these inequalities use gradient information to control dispersion measures of a function under a probability measure, such as its entropy and variance.
An important observation made in the seminal work of \citet{bakry2006diffusions} is that such relations can be systematically obtained via the diffusion of probability measures. 
Following this route, we first offer an overview of the necessary background of Markov diffusion semigroups, and then apply these tools to derive some examples of such inequalities.
Unless stated otherwise, the material in this section follows the monograph of~\citet{bakry2014analysis}, to which we refer for further details and references.

\subsection{Markov diffusion semigroups}\label{sec:diffusion}

Consider a Markov process $\{X_t^x:t\geq 0\}$, indexed by the initial state $x$, that satisfies a stochastic differential equation on $\mathbb{R}^d$,
\begin{equation}
\d X_t^x = b (X_t^x)\,\d t + \sqrt{2}\, \matB (X_t^x)\,\d \mathcal W_t,\qquad X_0^x = x,
\label{eq:sde}
\end{equation}
where $(\mathcal W_t)_{t\geq 0}$ is a standard Brownian motion on $\mathbb{R}^d$, $b: \mathbb{R}^d \to \mathbb R^d$ is the drift function, and $\matB: \mathbb{R}^d \to \mathbb R^{d\times d}$ is the diffusion coefficient. Both the drift $b$ and the diffusion coefficient $\matB$ are smooth functions with bounded derivatives. 
The law of the Markov process $\{X_t^x:t\geq 0\}$ can be naturally described by a family of operators $(P_t)_{t\geq 0}$, the so-called Markov semigroup. The action of each $P_t$ on a suitable measurable function $f:\mathbb{R}^d\to\mathbb R$ is defined by %the expected value of $f(X_t^x)$. That is, 
\begin{equation}\label{eq:semigroup_process_definition}
P_t f(x) = \E\left[f(X_t^x)\mid X^x_0=x\right].
\end{equation}
From this definition, each $P_t$ is a linear operator on bounded measurable functions with $P_0=\mathrm{Id}$, and it preserves positivity (as $f\geq0$ implies $P_tf\geq0$) and constants (as $P_t\mathbf 1=\mathbf 1$). The Markov property gives the \emph{semigroup property} $P_{t+s}=P_t\circ P_s$ for all $t,s\geq0$. Moreover, since $X_t^x\to x$ almost surely as $t\to0^+$, dominated convergence gives the \emph{continuity property} $\lim_{t\to0^+}P_tf(x)=f(x)$ for every bounded continuous $f$.

For a given function $f\in \mathcal{C}^2(\mathbb R^d;\mathbb R)$, It\^o's formula gives
\[
f(X_t^x) - f(x) = \sqrt{2}  M_t^f + \int_0^t \diffusion f( X_s^x)\,\d s, \qquad t\geq 0,
\]
where $M_t^f = \int_{0}^t \nabla f(X_s^x)^\top  \matB(X_s^x) \d \mathcal W_s$ is a local martingale and
\begin{align}
\diffusion f (x) & =  \matW(x) \mathbin{:} \nabla^2 f (x) +  b (x) \cdot \nabla f(x),\quad \matW(x) = \matB(x) \matB(x)^\top.
%L f (X_t^x) = K(X_t^x) : \nabla_x^2 f (X_t^x) +  a (X_t^x) \cdot \nabla f(X_t^x),\quad K(X_t^x) = B(X_t^x) B(X_t^x)^\top,
%\frac12 \sum_{i,j=1}^n \sum_{k=1}^n \sigma_k^i\sigma_k^j\,\partial_{ij}^2 f + \sum_{i=1}^n b^i\partial_i f .
\label{eq:diffusion_generator}
\end{align}
Here $\matW\mathbin{:}\matA = \sum_{i,j} \matW_{ij} \matA_{ij}$ denotes the Frobenius inner product. As soon as $f$ and $\diffusion f$ are bounded functions, $(M_t^f)_{t\geq 0}$ becomes a true martingale such that $\E[M_t^f] = 0$ for all $t\geq0$. Therefore, we can express the action of the semigroup as 
\begin{equation}
P_t f(x) = f(x) + \int_0^t P_s \diffusion f(x)\,\d s, \qquad t\geq 0,\ x\in \mathbb{R}^d .\label{eq:diffusion_expectation}
\end{equation}
Following from \eqref{eq:diffusion_expectation} and the continuity property, we have $\lim_{t \to 0}\frac1t (P_t f- f) = \diffusion f$, and hence the operator $\diffusion$ defined in \eqref{eq:diffusion_generator} naturally describes the time evolution of the semigroup. We refer to $\diffusion$ as the \emph{infinitesimal generator} of the semigroup. 
This way, combining the definition of the generator and properties of the semigroup gives the evolution equation
\begin{equation}\label{eq:evolution_semigroup}
\partial_t P_t f = P_t \diffusion f = \diffusion P_t f,
\end{equation}
for sufficiently regular $f$. 

\begin{definition}[Invariant measure]
A positive $\sigma$-finite measure $\mu$ on $\mathbb R^d$ is said to be \emph{invariant} for a Markov semigroup $(P_t)_{t\geq 0}$ if $\mu(P_t f) = \mu(f)$ for every bounded positive measurable function $f:\mathbb{R}^d\to\mathbb R$ and every $t\geq 0$. In terms of the generator, for every function $f:\mathbb{R}^d\to\mathbb R$ in the domain of $\diffusion$, invariance gives $\mu(\diffusion f)=0$. 
We restrict our attention to invariant probability measures.
\end{definition}

Most of our analysis is based on a subclass of diffusion semigroups that are symmetric with respect to the invariant measure. 

\begin{definition}[Symmetric Markov semigroup]
%Let $(P_t)_{t\geq 0}$ be a Markov semigroup with invariant measure $\mu$. 
We say a Markov semigroup $(P_t)_{t\geq 0}$ is \emph{symmetric} with respect to a measure $\mu$, or $\mu$ is \emph{reversible} for $(P_t)_{t\geq 0}$, if
\[
\int_{\mathbb R^d} f\,P_t g\,\d\mu = \int_{\mathbb R^d} g\,P_t f\,\d\mu
\]
for all $f,g\in L^2(\mu)$ and all $t\geq 0$.
Differentiating the above symmetry relation at $t=0$, it can be equivalently expressed in terms of the symmetry of the generator:
\[
\int_{\mathbb R^d} f\,\diffusion g\,\d\mu = \int_{\mathbb R^d} g\,\diffusion f\,\d\mu, \qquad f,g\in\dom(\diffusion). 
\]
If a measure $\mu$ is reversible for $(P_t)_{t\geq 0}$, then taking $g=\mathbf 1$ gives $\mu(f) = \mu(P_t f)$, and hence $\mu$ is invariant. The converse is not true in general. 
\end{definition}

The symmetry allows us to describe the connection between a diffusion operator as in \eqref{eq:diffusion_generator} and a reversible (probability) measure $\mu$ that admits a smooth, positive density with respect to the Lebesgue measure $\d x$, i.e., $\d \mu = \frac1Z \e^{-V}\d x$ where $Z = \int_{\mathbb R^d} \e^{-V} \d x$. Applying integration by parts, one can show that the operator
\begin{equation}\label{eq:diffusion_symmetric}
\diffusion f = \e^{V} \operatorname{div} \bigl(\e^{-V} \matW \, \nabla f\bigr) ,
\end{equation}
is symmetric in $L^2(\mu)$. In the form of \eqref{eq:diffusion_generator}, this defines the drift function
\[
b = \operatorname{div} \matW - \matW \nabla V, \qquad (\operatorname{div} \matW)_j = \sum_{i=1}^d \partial_i \matW_{ij}.
\]

\begin{remark}[Ergodicity]\label{rem:ergodicity}
The semigroup arguments below require ergodicity, meaning that $P_t f$ converges to $\mu(f)$ in $L^2(\mu)$ as $t\to\infty$ for every $f\in L^2(\mu)$. In our setting, this follows from symmetry and the mass conservation property of the semigroup, connectedness of the state space $\mathbb R^d$, strict positivity of the invariant density, and positive definiteness of $\matW(x)$. 
As the kernel of the diffusion generator $\diffusion$ only consists of constant functions, the spectral theorem gives $P_t f\to\mu(f)$ in $L^2(\mu)$. See Section~1.8 of \citet{bakry2014analysis} for details.  
\end{remark}

\begin{definition}[Carr\'e du champ]\label{def:Carre_du_champ}
Let $\diffusion$ be the generator of a semigroup and let $\mathcal A \subset\dom(\diffusion)$ be a class of functions such that, for every pair $(f,g)$ of functions in $\mathcal A$, the product $fg$ also belongs to $\dom(\diffusion)$ (so $\mathcal A$ is an algebra). The \emph{carr\'e du champ} operator of $\diffusion$ is a bilinear form 
\[
\Gamma(f,g) = \frac12\left( \diffusion(fg)-f\,\diffusion g-g\,\diffusion f \right)
\]
defined for every $(f,g) \in \mathcal A \times \mathcal A$. 
%It  measures how far an infinitesimal generator $L$ is from being a derivation on $\mathcal A$. 
For the diffusion generator $\diffusion f = \matW:\nabla^2 f+b\cdot\nabla f$ defined in \eqref{eq:diffusion_generator}, its carr\'e du champ  reduces to a bilinear form:
\begin{equation}
\label{eq:diffusion_carre_du_champ}
\Gamma(f, g) = \nabla f^\top  \matW \nabla g,
\end{equation}
We introduce the shorthand $\Gamma(f):=\Gamma(f,f)$. The carr\'e du champ \eqref{eq:diffusion_carre_du_champ} also satisfies the non-negativity property: $\Gamma(f) = \nabla f^\top \matW\nabla f\geq0.$
\end{definition}

\begin{remark}\label{def:diffusion}
The diffusion generator satisfies the change-of-variables formula
\begin{equation*}
\diffusion\chi(f) = \chi'(f)\diffusion f+\chi''(f)\Gamma(f)
\end{equation*}
for every $\chi \in \mathcal{C}^2(\mathbb R;\mathbb R)$ and every
sufficiently smooth function $f$. Equivalently, the carr\'e du champ satisfies the chain rule
\begin{equation*}
\Gamma(\chi(f),g) = \chi'(f)\Gamma(f,g),
\end{equation*}
and the product rule
\[
\Gamma(fg,h) = f\,\Gamma(g,h)+g\,\Gamma(f,h),
\]
in each argument for sufficiently smooth functions $f$, $g$, and $h$.
\end{remark}

\begin{definition}[Dirichlet form]\label{def:dirichlet}
Suppose $(P_t)_{t\geq0}$ is symmetric with respect to an invariant probability measure $\mu$. Using the definition of $\Gamma$, together with the invariance of $\mu$ and the symmetry of $\diffusion$, we obtain an \emph{integration-by-parts} formula:
\begin{equation}\label{eq:carre_du_champ_ibp}
\mathcal E_\mu(f,g) := \int_{\mathbb R^d}\Gamma(f,g)\,\d\mu = -\int_{\mathbb R^d} f\,\diffusion g\,\d\mu, \qquad f,g\in\mathcal A.
\end{equation}
The bilinear form $\mathcal E_\mu$ is called the Dirichlet form of the symmetric diffusion semigroup. We define the \emph{Dirichlet energy} of a function $f$ as $\mathcal E_\mu(f) := \mathcal E_\mu(f,f)$. 
\end{definition}

%\subsubsection{Curvature-dimension condition}
\label{sec:curvature_dimension}

\begin{definition}[Iterated carr\'{e} du champ]
We can repeat the construction of the carr\'{e} du champ, replacing the product $fg$ by $\Gamma(f,g)$. This leads to the \emph{iterated carr\'{e} du champ} operator:
\begin{equation}\label{eq:gamma2_definition}
\Gamma_2(f,g)= \frac12\big( \diffusion\Gamma(f,g) - \Gamma(f, \diffusion g) - \Gamma( \diffusion f,g) \big).
\end{equation}
For a symmetric diffusion semigroup with invariant probability measure $\mu$, applying the integration-by-parts identity \eqref{eq:carre_du_champ_ibp} of the carr\'{e} du champ,  $\Gamma_2$ satisfies
\begin{equation}\label{eq:gamma2_ibp}
\int_{\mathbb R^d} \Gamma_2(f,g)\,\d\mu = \int_{\mathbb R^d} ( \diffusion f)( \diffusion g)\,\d\mu,
\end{equation}
whenever the expressions are well defined. We use the shorthand $\Gamma_2(f):=\Gamma_2(f,f)$. For a diffusion generator, the iterated carr\'e du champ satisfies the chain rule
\[
\Gamma_2(\chi(f))
=
\chi'(f)^2\Gamma_2(f)
+\chi'(f)\chi''(f)\Gamma(f,\Gamma(f))
+\chi''(f)^2\Gamma(f)^2,
\]
for sufficiently smooth functions $\chi$ and $f$.
\end{definition}

Along a symmetric diffusion semigroup with invariant probability measure $\mu$, the Dirichlet energy decays at a rate given by the iterated carr\'e du champ.
Indeed, the bilinearity of $\Gamma$, the evolution equation~\eqref{eq:evolution_semigroup}, the integration-by-parts formula~\eqref{eq:carre_du_champ_ibp} and~\eqref{eq:gamma2_ibp} together give
\begin{equation}\label{eq:change_dirichlet}
\frac12 \partial_t\,\mathcal E_\mu(P_t f) = \int_{\mathbb R^d} \Gamma(P_t f,\diffusion P_t f) \,\d\mu = - \int_{\mathbb R^d} (\diffusion P_t f )^2 \,\d\mu = - \int_{\mathbb R^d} \Gamma_2(P_t f)\,\d\mu.
\end{equation}
Dispersion measures of a function, such as variance and entropy, can be expressed as (weighted) Dirichlet energies integrated along the semigroup, and hence depend on its rate of decay. Thus, lower bounds on $\Gamma_2$, as described by the curvature-dimension condition, play an important role in controlling such decay rates. 

\begin{definition}[Curvature-dimension condition]
Let $\gamma\in\mathbb R$ and $n\in[1,\infty]$. The generator $\diffusion$ is said to satisfy the curvature-dimension condition $\mathrm{CD}(\gamma,n)$ if
\begin{equation}\label{eq:cd_rho_n}
\Gamma_2(f) \geq \gamma\,\Gamma(f) + \frac1n(\diffusion f)^2
\end{equation}
for every suitable test function $f\in\mathcal A$. Here $\gamma$ is the curvature lower bound and $n$ is the
dimension parameter.
\end{definition}

%\subsubsection{Examples}

We conclude this part by providing several examples of diffusion semigroups.

\begin{example}[Overdamped Langevin semigroup]\label{example:Langevin}
Taking a constant diffusion coefficient $\matB(x) = \matI_d$ and considering the drift $b(x) = - \nabla V(x)$ for some potential function $V \in \mathcal{C}^2(\mathbb R^d;\mathbb R)$ with sufficient tail growth, we obtain the overdamped Langevin equation
\[
\d X_t^x = - \nabla V (X_t^x)\,\d t + \sqrt{2}\,\d \mathcal W_t,\qquad X_0^x = x.
\]
The overdamped Langevin equation has the invariant probability measure $\mu(\d x) = \frac{1}{Z} \e^{-V(x)}\,\d x$, where $Z = \int_{\mathbb R^d} \e^{-V(x)} \d x$. Its generator takes the form
\[
\diffusion f = \Delta f - \nabla V \cdot \nabla f.
\] 
The corresponding carr\'e du champ is $\Gamma(f) = \|\nabla f \|^2$ and the iterated carr\'e du champ is 
\[ 
\Gamma_2(f) =  \nabla^2f : \nabla^2f + \nabla f^\top\nabla^2V\,\nabla f,
\] 
where $\nabla^2f : \nabla^2f = \|\nabla^2 f\|_{\mathrm F}^2$ gives the squared Frobenius norm. 
In this case, the iterated carr\'e du champ $\Gamma_2(f)$ introduces an effective curvature through the Hessian of the potential function $V$.
If the potential function $V\in \mathcal{C}^2(\mathbb R^d;\mathbb R)$ is strongly $\gamma$-convex, i.e., $\nabla^2V\succeq \gamma \matI_d$, then the overdamped Langevin generator $\diffusion$ satisfies the curvature-dimension condition 
\[
\mathrm{CD}(\gamma,\infty): \qquad \Gamma_2(f) \geq \gamma\,\Gamma(f).
\]
\end{example}

\begin{remark}\label{rem:preconditioned_Langevin}
For a constant symmetric positive definite matrix $\matW$, the preconditioned Langevin equation $\d X_t^x = -\matW\nabla V(X_t^x)\,\d t+\sqrt2\,\matW^{1/2}\,\d\mathcal W_t$ has the same invariant measure as in Example~\ref{example:Langevin}. Its carr\'e du champ is $\Gamma(f)=\|\nabla f\|_{\matW}^2$, and the iterated carr\'e du champ satisfies $\Gamma_2(f)\geq\nabla f^\top\matW\,\nabla^2V\,\matW\,\nabla f$. Thus, if $\nabla^2V\succeq\matW^{-1}$, the generator satisfies $\mathrm{CD}(1,\infty)$. 
\end{remark}

\begin{example}[Ornstein--Uhlenbeck semigroup]\label{example:OU}
By setting the potential function to $V(x) = \frac12\|x\|^2$ in the overdamped Langevin equation, we obtain the Ornstein--Uhlenbeck (OU) process:
\begin{equation}\label{eq:ou_sde}
\d X_t^x = -X_t^x\,\d t + \sqrt2\,\d \mathcal W_t, \qquad X_0^x = x,
\end{equation}
in which the invariant measure is the standard Gaussian on  $\mathbb R^d$, so that $\mu = \mathcal N(0,\matI_d)$. Since $X_t^x$ has the same law as $\e^{-t}x+\sqrt{1-\e^{-2t}}\,Z$, where $Z$ is a standard Gaussian random vector in $\mathbb R^d$, the OU semigroup is given by
\[
P_tf(x) = \int_{\mathbb R^d} f\left(\e^{-t}x+\sqrt{1-\e^{-2t}}\,z\right)\,\d\mu(z).
\]
The generator of the OU semigroup is $\diffusion f = \Delta f-x\cdot\nabla f$. 
The carr\'e du champ is $\Gamma(f)=\|\nabla f\|^2$ and the iterated carr\'e du champ is $\Gamma_{2}(f) = \|\nabla^2 f\|_{\mathrm F}^2+\|\nabla f\|^2$. Therefore, the OU semigroup also satisfies the curvature-dimension condition
\[ 
\mathrm{CD}(1,\infty): \qquad  \Gamma_{2}(f) \geq \Gamma(f).
\]
\end{example}

The functional inequalities discussed next are stated for a generic probability measure $\mu$ and carr\'e du champ $\Gamma$, and their constants depend on the choice of the diffusion tensor $\matW$.
In Section~\ref{sec:forward}, the Poincar\'e inequality is applied to the input measure with the Euclidean metric $\matW=\matI_d$ (Definition~\ref{def:PI}, Proposition~\ref{prop:Poincare_Bound_basic} and Table~\ref{tab:PoincareConstants}), and with the constant metrics $\matW=\covmat$ in Proposition~\ref{prop:ASBound_Gaussian} and $\matW=\Sigma$ in Proposition~\ref{prop:ASBound}.
Section~\ref{sec:forward} also derives a weighted Poincar\'e inequality using the Stein kernel $\matW_\mu$ (cf.~Proposition~\ref{prop:W_linear}), which can be viewed as a Poincar\'e inequality with constant one for the position-dependent diffusion tensor $\matW=\matW_\mu$.
In Section~\ref{sec:inverse}, the logarithmic Sobolev inequality is applied to the prior $\mu_0$ with $\matW=\precmat_{\smash{0}}^{-1}$ in Proposition~\ref{prop:LSI_sec4}, and the subspace Poincar\'e inequality in Assumption~\ref{ass:subspace_exponential_dominance} is also stated in terms of $\precmat_{\smash{0}}$.

\subsection{Variance inequalities}\label{sec:poincare_ineq}

Suppose $\mu$ is the invariant probability measure of a symmetric diffusion semigroup on a state space $\mathcal X$, for example, $\mathcal X = \mathbb R^d$. Let $\diffusion$ denote the generator of the semigroup. For sufficiently smooth functions satisfying $\mu(f) = 0$, the Poincar\'e inequality can be expressed as
\[
\Var_\mu(f) = \int_{\mathcal X} f^2 \d \mu \leq \Cp(\mu) \mathcal E_\mu(f)  = \Cp(\mu)  \int_{\mathcal X} - f \diffusion f \d \mu.
\]
The optimal constant can therefore be characterized by
\[
\frac{1}{\Cp(\mu)} = \inf_{\substack{f\neq0\\ \mu(f)=0}} \frac{\int_{\mathcal X} f(-\diffusion f)\,\d\mu} {\int_{\mathcal X} f^2\,\d\mu}.
\]
When the infimum is attained by an eigenfunction, the optimal constant is the reciprocal of the smallest non-zero eigenvalue of $-\diffusion$. There are several ways to estimate the Poincar\'e constant. The diffusion semigroup provides one natural approach. 
In this part, we first show the Poincar\'e inequality under the curvature-dimension condition $\mathrm{CD}(\gamma,\infty)$, known as the Bakry--\'Emery criterion~\citep{bakry2006diffusions}, and then discuss related extensions.

\begin{theorem}[Poincar\'e inequality under $\mathrm{CD}(\gamma,\infty)$ ]\label{thm:poincare}
Consider the diffusion semigroup $(P_t)_{t \geq 0}$ with the generator $\diffusion$ as defined in \eqref{eq:diffusion_generator}. Suppose $(P_t)_{t \geq 0}$ is symmetric with respect to an invariant probability measure $\mu$ and $\diffusion$ satisfies the curvature-dimension condition $\mathrm{CD}(\gamma,\infty)$ for some $\gamma > 0$. Then,
\[
\Var_{\mu}(f)\leq \frac{1}{\gamma} \mathcal E_\mu(f). %, \qquad \Cp(\mu) \leq \frac{1}{\rho}.
\]
\end{theorem}

\begin{proof}
Define the time-varying $L^2(\mu)$ energy of $P_t f$ as
\[
\Psi(t) = \int_{\mathbb R^d} (P_t f )^2 \,\d\mu.
\]
The change of $\Psi(t)$ along the semigroup is characterized by the Dirichlet energy: 
\begin{equation}\label{eq:chaneg_semigroup}
\Psi'(t) =  2 \int_{\mathbb R^d} P_t f \diffusion P_t f \,\d\mu = - 2 \int_{\mathbb R^d} \Gamma(P_t f)\,\d\mu = - 2\mathcal E_\mu(P_t f),
\end{equation}
from which we can see that $\Psi(t)$ is non-increasing along the semigroup. Since $P_t f\to \mu(f)$ as $t\to\infty$ (cf. Remark~\ref{rem:ergodicity}), the variance of $f$ with respect to $\mu$ can be expressed as
\[
\Var_{\mu}(f) = \Psi(0) - \Psi(\infty) = 2 \int_0^\infty \mathcal E_\mu(P_t f) \d t. % = 2 \int_0^\infty \int_{\mathbb R^d} \Gamma(P_t f,LP_t f) \,\d\mu \, \d t 
\]
Under the curvature-dimension condition $\mathrm{CD}(\gamma, \infty)$, the change of Dirichlet energy in \eqref{eq:change_dirichlet} satisfies
\[
\partial_t\, \mathcal E_\mu(P_t f) = -2\int_{\mathbb R^d} \Gamma_2(P_t f)\,\d\mu \leq -2\,\gamma\int_{\mathbb R^d} \Gamma(P_t f)\,\d\mu = -2 \,\gamma\, \mathcal E_\mu(P_t f)
\]
Applying Gr\"onwall's inequality, one can show that the Dirichlet energy has an exponential decay:
\[
\mathcal E_\mu(P_t f) \leq \e^{-2\gamma t} \mathcal E_\mu(f).
\]
Plugging this into the variance formula, we get 
\[
\Var_{\mu}(f) \leq 2 \int_0^\infty  \e^{-2\gamma t} \d t \mathcal E_\mu(f) = \frac{1}{\gamma} \mathcal E_\mu(f) .
\]
This proves the result. 
\end{proof}

\begin{remark}[Gaussian Poincar\'e inequality]
Consider the OU semigroup (cf. Example~\ref{example:OU}) where the invariant measure is $\mu=\mathcal N(0,\matI_d)$. Since it is a $\mathrm{CD}(1, \infty)$ model, we have the Poincar\'e inequality
\begin{equation}\label{eq:gaussian_PI}
\Var_{\mu}(f)\leq \int_{\mathbb R^d} \| \nabla f\|^2\,\d\mu.
\end{equation}
Consider a general Gaussian invariant measure $\mu=\mathcal N(\vecm,\covmat)$ with positive definite covariance $\covmat$. Under the change of variable $x= \vecm + \covmat^{1/2}y$, we have
\begin{equation}\label{eq:anisotropic_gaussian_PI}
\Var_\mu(f)\leq \int_{\mathbb R^d} \|\nabla f\|_{\covmat}^2\,\d\mu, \qquad \|\nabla f\|_{\covmat}^2 = \nabla f^\top\covmat\nabla f.%^\leq \lambda_{\max}(\Sigma)\int_{\mathbb R^d} \|\nabla f\|^2\,\d\mu.
\end{equation}
Note that in both cases, equality is attained for linear test functions $f(x) = a^\top x$ with $a \neq 0$. Thus, the Poincar\'e constant $\Cp(\mu)$ is $1$ for a Gaussian measure $\mu$ with respect to the gradient norm $\|\nabla f\|_{\covmat}$. 
\end{remark}

The following Brascamp--Lieb inequality~\citep{brascamp1976extensions} gives a matrix-weighted, position-dependent generalization of the Poincar\'e inequality. 

\begin{theorem}[Brascamp--Lieb inequality]\label{thm:BL}
Let $\mu$ be a probability measure on $\mathbb R^d$ with a density function
\[
\d \mu(x) = \frac1Z \e^{-V(x)}\d x,\qquad Z = \int_{\mathbb R^d} \e^{-V(x)}\,\d x,
\]
where $V\in \mathcal{C}^2(\mathbb R^d;\mathbb R)$ is strongly $\gamma$-convex for some $\gamma> 0$ such that $\nabla^2V(x)\succeq \gamma \matI_d$ for all $x$. Then for every sufficiently smooth $f:\mathbb R^d\to\mathbb R$,
\begin{equation}\label{eq:BL}
\Var_\mu(f)
\leq \int \nabla f^\top \big( \nabla^2V\big)^{-1}\nabla f\,\d\mu.
\end{equation}
\end{theorem}

\begin{proof}

Consider the overdamped Langevin semigroup, in which the generator, $\diffusion f=\Delta f-\nabla V \cdot \nabla f$, is symmetric with respect to $\mu$ and satisfies 
\begin{equation}\label{eq:poisson_ibp}
\int g(-\diffusion f)\,\d\mu=\int \nabla g \cdot \nabla f\,\d\mu =: \mathcal E_\mu (f,g).
\end{equation}
Since the bilinear term $\nabla g \cdot \nabla f$ satisfies the Cauchy--Schwarz inequality pointwise, the Dirichlet form $\mathcal E_\mu (f,g)$ is bounded with respect to the energy norm. By the Poincar\'e inequality, the Dirichlet form is also coercive on the subspace of zero-mean functions. Thus, the Lax--Milgram theorem implies that the PDE 
\begin{equation*}%\label{eq:poisson_BL}
-\diffusion u=f-\mu(f)
\end{equation*}
admits a unique zero-mean solution $u$. Applying the identity \eqref{eq:gamma2_ibp}, the variance can be expressed as
\begin{equation*}%\label{eq:variance_expre}
\Var_\mu(f) = \int(\diffusion u)^2\,\d\mu = \int \Gamma_2(u) \, \d\mu= \int\|\nabla^2u\|_{\mathrm F}^2\,\d\mu + \int\nabla u^\top(\nabla^2V)\nabla u\,\d\mu,
\end{equation*}
which in turn gives a variance lower bound,
\begin{equation}\label{eq:variance_lb}
\Var_\mu(f) \geq \int\nabla u^\top(\nabla^2V)\nabla u\,\d\mu.
\end{equation}
Applying \eqref{eq:poisson_ibp}, we can also express the variance as 
\[
\Var_\mu(f)=\int\big(f-\mu(f)\big)\big(-\diffusion u\big)\,\d\mu = \int \nabla f\cdot \nabla u\,\d\mu.
\]
Then, applying the Cauchy--Schwarz inequality pointwise at every $x$, we have 
\begin{align*}%\label{eq:pointwise_CS_BL}
\nabla f \cdot \nabla u & =  \Big( (\nabla^2V)^{-1/2} \nabla f \Big)^\top \Big( (\nabla^2V)^{1/2} \nabla u \Big) \\
& \leq \| (\nabla^2V)^{-1/2} \nabla f  \| \, \|(\nabla^2V)^{1/2} \nabla u \|\\
& \leq \frac12\nabla f^\top(\nabla^2V)^{-1}\nabla f + \frac12\nabla u^\top(\nabla^2V)\nabla u,
\end{align*}
where the last inequality is a result of $2ab \leq a^2 + b^2$. This way, 
\[
\Var_\mu(f) \leq \frac12\int \nabla f^\top(\nabla^2V)^{-1}\nabla f \d\mu + \frac12 \int \nabla u^\top(\nabla^2V)\nabla u \d\mu.
\]
Plugging in the variance lower bound \eqref{eq:variance_lb}, we prove the result. 
% \[
% \Var_\mu(f) \leq \frac12\int \nabla f^\top(\nabla^2V)^{-1}\nabla f \d\mu + \frac12 \Big( \Var_\mu(f)  - \int\|\nabla^2u\|_{\mathrm F}^2\,\d\mu \Big)
% \]
%$\Var_\mu(f) \leq \int \nabla f^\top(\nabla^2V)^{-1}\nabla f \d\mu $, which proves the result. 
\end{proof}

\subsection{Entropy inequalities}\label{sec:entropy_ineq}

In this part, we first extend the Poincar\'e inequality to a broader class of $\Phi$-entropy inequalities under the curvature-dimension condition $\mathrm{CD}(\gamma,\infty)$. This class includes the logarithmic Sobolev inequality, which we then discuss in detail, including several extensions for Gaussian measures. In particular, we review a dimensional refinement of the Gaussian logarithmic Sobolev inequality, which provides a foundation for applying dimension reduction to mutual information.

\subsubsection{$\Phi$-Sobolev inequalities}

\begin{definition}[$\Phi$-entropy]
Let $\mu$ be a probability measure on $\mathbb R^d$ and let $\Phi$ be a convex function on an interval $\dom(\Phi)\subseteq\mathbb R$. For every $\mu$-integrable function $g:\mathbb R^d\to\dom(\Phi)$ with $\mu(g)\in\dom(\Phi)$, the \emph{$\Phi$-entropy} of $g$ is
\[
\Ent_\mu^\Phi(g) = \mu\big(\Phi(g)\big)-\Phi\big(\mu(g)\big).
\]
\end{definition}

Taking $\Phi(g)=g^2$ recovers the variance, and taking $\Phi(g)=g\log g$ for positive functions $g$ recovers the entropy used in the logarithmic Sobolev inequality.
\citet{chafai2004entropies} and \citet{bolley2010phi} established bounds on $\Phi$-entropies in terms of weighted Dirichlet energies, often referred to as \emph{$\Phi$-Sobolev inequalities}. Here, we follow the argument of \citet{chafai2004entropies}, which requires the following assumptions on $\Phi$.

\begin{assumption}\label{assum:convexity}
We assume that $\Phi$ is a fourth order differentiable function on $\dom(\Phi) \subset \mathbb R$, with $\Phi''>0$ and $1/\Phi''$ concave.
Equivalently, $\Phi''\Phi^{(4)}\geq2(\Phi^{(3)})^2$, 
%
%since $(1/\Phi'')''=-(\Phi''\Phi^{(4)}-2(\Phi^{(3)})^2)/(\Phi'')^3$, 
%
or the map $(u,v)\mapsto\Phi''(u)v^2$ is jointly convex on $\dom(\Phi)\times\mathbb R$.
\end{assumption}

Under Assumption~\ref{assum:convexity}, the functional $g\mapsto\Ent_\mu^\Phi(g)$ is convex for every probability measure $\mu$~\citep{chafai2004entropies}.
The assumption holds for $\Phi(g)=g^p$ with $p\in(1,2]$ on $(0,\infty)$, since $1/\Phi''$ is proportional to $g^{2-p}$, and for $\Phi(g)=g\log g$, since $1/\Phi''(g)=g$. These include the variance ($p=2$), the entropy, and the generators of the Amari divergences used in Section~\ref{sec:inverse}.

\begin{theorem}[$\Phi$-Sobolev inequality under $\mathrm{CD}(\gamma,\infty)$ ]\label{thm:Phi_ineq}
Consider a diffusion semigroup $(P_t)_{t\geq0}$ with generator $\diffusion$, symmetric with respect to an invariant probability measure $\mu$. Suppose that $\diffusion$ satisfies the curvature-dimension condition $\mathrm{CD}(\gamma,\infty)$ for some $\gamma>0$. Let $\Phi$ be a convex function, defined on $\dom(\Phi) \subseteq \mathbb R$, satisfying Assumption~\ref{assum:convexity}. Then, the $\Phi$-entropy of every sufficiently smooth function $g:\mathbb R^d\to\dom(\Phi)$ satisfies
\begin{equation}\label{eq:phi_sobolev}
\Ent_\mu^\Phi(g) \leq \frac{1}{2\gamma} \mathcal E_\mu^\Phi(g), \qquad \mathcal E_\mu^\Phi(g) =  \int_{\mathbb R^d} \Phi''(g)\,\Gamma(g)\,\d\mu.
\end{equation}
\end{theorem}
%For a probability measure $\mu$ on $\mathbb R^d$, let $C_\phi(\mu)$ denote the optimal constant in the $\phi$-Sobolev inequality
%C_\Phi(\mu)
\begin{proof}
Define $g_t = P_t g$. By invariance, $\Phi(\mu(g_t)) = \Phi(\mu(g))$, so that $\Phi(\mu(g_t))$ is time-invariant, and thus the change of $\Ent_\mu^\Phi(g_t)$ along the semigroup is
\[
    \partial_t  \Ent_\mu^\Phi(g_t) = \int_{\mathbb R^d} \partial_t \Phi(g_t) \, \d \mu = \int_{\mathbb R^d} \Phi'(g_t) \diffusion g_t \, \d \mu .
\]
By the change-of-variables formula of the diffusion generator (cf. Remark~\ref{def:diffusion}), $\diffusion \Phi(h) = \Phi'(h) \diffusion h + \Phi''(h) \Gamma(h)$, together with the invariance, $\mu(\diffusion h) = 0$, we have 
\[
\partial_t  \Ent_\mu^\Phi(g_t) = -  \int_{\mathbb R^d} \Phi''(g_t)\Gamma(g_t) \, \d \mu.
\] 
As a consequence of the convexity of $\Phi$ and non-negativity of $\Gamma(g_t)$, the $\Phi$-entropy is non-increasing along the semigroup.  

As $t\to\infty$, we have $\Phi(g_t)$ tends to $\Phi(\mu(g))$ by ergodicity (cf. Remark~\ref{rem:ergodicity}), and therefore $\Ent_\mu^\Phi(g_t)\to 0$. We can then express the $\Phi$-entropy as the integral of a weighted Dirichlet energy along the semigroup: 
% \begin{equation}\label{eq:entropy_debruijn}
% \Ent^\Phi_\mu(g) =  \int_0^{\infty} \Lambda(t)  \,\d t, \qquad \Lambda(t) = \int_{\mathbb R^d} \Phi''(g_t)\Gamma(g_t) \, \d \mu.
% \end{equation}
\begin{equation}\label{eq:entropy_debruijn}
\Ent^\Phi_\mu(g) =  \int_0^{\infty} \mathcal E_\mu^\Phi(g_t) \,\d t, \qquad \mathcal E_\mu^\Phi(g_t) = \int_{\mathbb R^d} \Phi''(g_t)\Gamma(g_t) \, \d \mu.
\end{equation}
Differentiating the weighted Dirichlet energy, we have
\[
\partial_t \mathcal E_\mu^\Phi(g_t) = \int_{\mathbb R^d}\!\!\Phi^{(3)}(g_t)\diffusion g_t\,\Gamma(g_t)\,\d \mu +2\int_{\mathbb R^d}\!\!\Phi''(g_t)\Gamma(g_t,\diffusion g_t)\,\d\mu.
\]
Applying integration by parts to the first term, followed by the product rule and the chain rule, the first term can be written as
\begin{align*}
\int_{\mathbb R^d}\!\!\Phi^{(3)}(g_t)\diffusion g_t\,\Gamma(g_t)\,\d \mu 
%& = - \int\Gamma\big( \Phi'''(g_t) \Gamma(g_t), g_t \big) \,\d \mu \\
%& = - \int  \Phi'''(g_t) \Gamma\big( \Gamma(g_t), g_t \big) \,\d \mu  - \int \Gamma(g_t)\Gamma\big( \Phi'''(g_t) , g_t \big) \,\d \mu\\
& = - \int_{\mathbb R^d}\!\!  \Phi^{(3)}(g_t) \Gamma\big( g_t, \Gamma(g_t) \big) \,\d \mu  - \int_{\mathbb R^d}\!\! \Phi^{(4)}(g_t) \Gamma(g_t)^2 \,\d \mu.
\end{align*}
Applying the definition of the iterated carr\'e du champ, $2\Gamma(g_t,\diffusion g_t)=\diffusion\Gamma(g_t)-2\Gamma_2(g_t)$, and the chain rule, the second term can be written as 
\begin{align*}
2\!\int_{\mathbb R^d}\!\!\Phi''(g_t)\Gamma(g_t,\diffusion g_t)\,\d\mu & = \int_{\mathbb R^d}\!\!\Phi''(g_t)\diffusion\Gamma(g_t)\,\d\mu \!-\! 2 \!\int_{\mathbb R^d}\!\!\Phi''(g_t)\Gamma_2(g_t)\,\d\mu \\
& = - \!\int_{\mathbb R^d}\!\!\Phi^{(3)}(g_t)\Gamma\big( g_t, \Gamma(g_t)\big)\,\d\mu \!-\! 2 \!\int_{\mathbb R^d}\!\!\Phi''(g_t)\Gamma_2(g_t)\,\d\mu.
\end{align*}
Collecting terms and applying the chain rule of the iterated carr\'e du champ, the derivative of the weighted Dirichlet energy can be expressed as 
\begin{equation}\label{eq:lamba_prime}
\partial_t \mathcal E_\mu^\Phi(g_t) = -2 \int_{\mathbb R^d}\!\! \frac{\Gamma_2(\Phi'(g_t))}{\Phi''(g_t)}\,\d\mu - \int_{\mathbb R^d}\!\!\left(\Phi^{(4)}(g_t) - \frac{2\Phi^{(3)}(g_t)^2}{\Phi''(g_t)}\right)\Gamma(g_t)^2\,\d\mu.
\end{equation}
% \[
% \Lambda'(t) = -2\int\Phi''(g_t)\Gamma_2(g_t)\,\mathrm d\mu -2\int\Phi^{(3)}(g_t)\Gamma(g_t,\Gamma(g_t))\,\mathrm d\mu -\int\Phi^{(4)}(g_t)\Gamma(g_t)^2\,\mathrm d\mu.
% \]
% Differentiating the function $1/\Phi''$ twice and multiplying by $(\Phi'')^2$, we have 
% \[
% %\left(\frac1{\Phi''}\right)' =-\frac{\Phi^{(3)}}{(\Phi'')^2}, 
% %\qquad 
% (\Phi'')^2 \left(\frac1{\Phi''}\right)'' = - \left(\Phi^{(4)}-\frac{2(\Phi^{(3)})^2}{\Phi''}\right).
% \]
% Since $\Phi'' \geq 0$ by the convexity of $\Phi$, concavity of $1/\Phi''$ leads to 
% \[
% \left(\Phi^{(4)}-\frac{2(\Phi^{(3)})^2}{\Phi''}\right) \geq 0,
% \]
By Assumption~\ref{assum:convexity}, the second integral in \eqref{eq:lamba_prime} is non-positive after the minus sign. The first integral in \eqref{eq:lamba_prime} can be bounded by the $\mathrm{CD}(\gamma, \infty)$ condition,
\[
\Gamma_2(\Phi'(g_t)) \geq\gamma\,\Gamma(\Phi'(g_t)) = \gamma\,\Phi''(g_t)^2\Gamma(g_t).
\]
Therefore, we obtain $\partial_t \mathcal E_\mu^\Phi(g_t) \leq -2 \gamma \mathcal E_\mu^\Phi(g_t)$. Applying Gr\"onwall's inequality, one can show that $\mathcal E_\mu^\Phi(g_t)$ has an exponential decay: $\mathcal E_\mu^\Phi(g_t) \leq \e^{-2\gamma t} \mathcal E_\mu^\Phi(g)$. Substituting this into \eqref{eq:entropy_debruijn}, we obtain 
\[
\Ent^\Phi_\mu(g) \leq \int_0^{\infty}\e^{-2\gamma t} \,\d t \, \mathcal E_\mu^\Phi(g) = \frac{1}{2\gamma}\mathcal E_\mu^\Phi(g),
\]
which concludes the result. 
\end{proof}

For $\Phi(g)=g^2$, we have $\mathcal E_\mu^\Phi=2\mathcal E_\mu$, so that Theorem~\ref{thm:Phi_ineq} recovers the Poincar\'e inequality.
The following proposition states the tensorization property of the $\Phi$-entropy inequality, which is important for establishing stability under products.

\begin{proposition}[Tensorization]\label{prop:tensorization}
Let $\Phi$ be a convex function, defined on $\dom(\Phi) \subseteq \mathbb R$, satisfying Assumption~\ref{assum:convexity}. Let $\mu_1,\ldots,\mu_k$ be probability measures on state spaces $\mathcal X_1,\ldots,\mathcal X_k$, respectively, and set $\mu=\bigotimes_{i=1}^k\mu_i$ and $\mu_{-i}=\bigotimes_{j\neq i}\mu_j$. Then, for every sufficiently smooth function $g:\mathcal X_1\times\cdots\times \mathcal X_k\to\dom(\Phi)$ for which the entropies are well defined, we have
\[
\Ent_\mu^\Phi(g) \leq \sum_{i=1}^k \int_{\mathcal X_{-i}}\Ent_{\mu_i}^\Phi(g)\,\d\mu_{-i},
\]
where $\mathcal X_{-i}=\prod_{j\neq i}\mathcal X_j$ and $\Ent_{\mu_i}^\Phi(g)$ denotes the entropy with respect to the $i$th coordinate, with all other coordinates fixed.

Furthermore, if each $\mu_i$ satisfies the $\Phi$-Sobolev inequality
\[
\Ent_{\mu_i}^\Phi(h) \leq \frac{C_\Phi(\mu_i)}{2} \int_{\mathcal X_i}\Phi''(h)\Gamma_i(h)\,\d\mu_i
\]
for every sufficiently smooth $h: \mathcal X_i \to \dom(\Phi)$, with optimal constant $C_\Phi(\mu_i)$, then the product measure $\mu$ satisfies
\[
\Ent_\mu^\Phi(g) \leq \frac{C_\Phi(\mu)}{2} \int \Phi''(g)\Gamma(g)\,\d\mu,
\qquad
\Gamma(g)=\sum_{i=1}^k\Gamma_i(g),
\]
with optimal constant $C_\Phi(\mu)=\max_{1\leq i\leq k}C_\Phi(\mu_i)$.
\end{proposition}

\begin{proof}
We first consider two factors and define the conditional mean
\[
\bar g(x_2)=\int_{\mathcal X_1}g(x_1,x_2)\,\d\mu_1(x_1).
\]
Adding and subtracting $\mu_2\big(\Phi(\bar g)\big)$ yields the decomposition
\[
\Ent_{\mu_1\otimes\mu_2}^\Phi(g)
=
\int_{\mathcal X_2}\Ent_{\mu_1}^\Phi(g)\,\d\mu_2 + \Ent_{\mu_2}^\Phi(\bar g),
\]
where $\Ent_{\mu_2}^\Phi(\bar g) \leq \int_{\mathcal X_1}\Ent_{\mu_2}^\Phi(g)\,\d\mu_1$ by convexity of the entropy functional (cf. Assumption~\ref{assum:convexity}) and Jensen's inequality; we have the tensorization inequality for two factors. Applying the two-factor result and induction, we can obtain the result for $k$ factors. 

Applying the $\Phi$-Sobolev inequality in each coordinate gives
\[
\Ent_\mu^\Phi(g) 
\leq \frac12\sum_{i=1}^k C_\Phi(\mu_i) \int_{\mathcal X} \Phi''(g)\Gamma_i(g)\,\d\mu 
\leq \frac{\max_i C_\Phi(\mu_i)}{2}\int_{\mathcal X} \Phi''(g)\Gamma(g)\,\d\mu.
\]
Hence, $C_\Phi(\mu)\leq\max_i C_\Phi(\mu_i)$. Conversely, testing the product inequality with functions depending only on the $i$-th coordinate gives $C_\Phi(\mu)\geq C_\Phi(\mu_i)$ for every $i$. This proves the asserted equality of optimal constants.
\end{proof}

Obviously, the above tensorization argument applies to the variance and standard entropy functionals, which leads to the tensorization of the Poincar\'e and logarithmic Sobolev inequalities. 

The following proposition describes another useful stability property of $\Phi$-Sobolev inequalities under bounded perturbations of the underlying measure. 

\begin{proposition}[Bounded perturbation]\label{prop:Phi_perturbation}
Let $\Phi$ be a convex function, defined on $\dom(\Phi) \subseteq \mathbb R$, satisfying Assumption~\ref{assum:convexity}. Suppose that a probability measure $\mu$ on $\mathbb R^d$ satisfies
\[
\Ent_\mu^\Phi(g)
\leq \frac{C_\Phi(\mu)}{2}
\int_{\mathbb R^d}\Phi''(g)\Gamma(g)\,\d\mu
\]
for every sufficiently smooth function $g:\mathbb R^d\to\dom(\Phi)$. Let $\nu$ be a probability measure with density $h=\d\nu/\d\mu$ satisfying $0<h_-\leq h\leq h_+<\infty$ almost everywhere. Then, with the same carr\'e du champ $\Gamma$, we have 
\begin{equation}\label{eq:Phi_perturbation}
\Ent_\nu^\Phi(g)
\leq
\frac{h_+}{h_-}\frac{C_\Phi(\mu)}{2}
\int_{\mathbb R^d}\Phi''(g)\Gamma(g)\,\d\nu, \qquad C_\Phi(\nu)\leq\frac{h_+}{h_-}C_\Phi(\mu).
\end{equation}
\end{proposition}

\begin{proof}
We apply the variational argument of \citet{HolleyStroock1987}, which was originally developed for logarithmic Sobolev inequalities. For any $v\in\dom(\Phi)$, define
\[
D_\Phi(u,v)=\Phi(u)-\Phi(v)-\Phi'(v)(u-v).
\]
Convexity of $\Phi$ gives $D_\Phi(u,v)\geq0$. For any probability measure $\eta$ and every suitable function $g$, we have the identity
\[
\int D_\Phi(g,v)\,\d\eta = \Ent_\eta^\Phi(g)+D_\Phi(\eta(g),v) \geq \Ent_\eta^\Phi(g),
\]
where the equality is attained when $v=\eta(g)$.
%
% Since $B(u,a)\geq0$ by convexity of $\Phi$, we can express the $\Phi$-entropy as
% \[
% \Ent_\eta^\Phi(g) = \inf_{a\in\dom(\Phi)}\int B(g,a)\,\d\eta.
% \]
%
Choosing $v = \mu(g)$, we have
\[
\Ent_\nu^\Phi(g) \leq \int D_\Phi(g,\mu(g))\,\d\nu = \int h\, D_\Phi(g,\mu(g))\,\d\mu \leq h_+ \Ent_\mu^\Phi(g).
\]
Applying the $\Phi$-Sobolev inequality, we obtain 
\[
\Ent_\nu^\Phi(g) \leq h_+\frac{C_\Phi(\mu)}{2} \int\Phi''(g)\Gamma(g)\,\d\mu.
\]
Since $\d\mu=h^{-1}\d\nu$ and $h\geq h_-$, the weighted Dirichlet energy satisfies
\[
\int\Phi''(g)\Gamma(g)\,\d\mu \leq\frac1{h_-} \int\Phi''(g)\Gamma(g)\,\d\nu.
\]
Combining these inequalities proves the result.
\end{proof}

\subsubsection{Logarithmic Sobolev inequalities}\label{sec:LSI}

Setting $\Phi(g) = g \log g$ for sufficiently smooth positive functions $g:\mathbb R^d\to\mathbb R_{>0}$ recovers the standard entropy. One can verify that such a $\Phi$ satisfies Assumption~\ref{assum:convexity} and gives the weighted Dirichlet energy 
\[
\mathcal E_\mu^\Phi(g) = \int_{\mathbb R^d}\Phi''(g)\Gamma(g)\,\d\mu = \int_{\mathbb R^d} \Gamma(\log g)\,g \,\d\mu. 
\]
%Then, applying Theorem~\ref{thm:Phi_ineq}, we can obtain the following logarithmic Sobolev inequality under the curvature-dimension condition $\mathrm{CD}(\gamma, \infty)$. 
%
Then, applying Theorem~\ref{thm:Phi_ineq}, we obtain the following logarithmic Sobolev inequality under the curvature-dimension condition $\mathrm{CD}(\gamma, \infty)$, which is the entropy version of the Bakry--\'Emery criterion~\citep{bakry2006diffusions}.

\begin{theorem}[Logarithmic Sobolev inequality under $\mathrm{CD}(\gamma,\infty)$]\label{thm:LSI}
Consider a diffusion semigroup $(P_t)_{t\geq0}$ with generator $\diffusion$, symmetric with respect to an invariant probability measure $\mu$. Suppose that $\diffusion$ satisfies the curvature-dimension condition $\mathrm{CD}(\gamma,\infty)$ for some $\gamma>0$. Then, for every sufficiently smooth positive function $g:\mathbb R^d\to\mathbb R$, we have
\begin{equation}\label{eq:LSI_CD_rho_infty_g}
\Ent_\mu(g) \leq \frac{1}{2\gamma} \int_{\mathbb R^d} \Gamma(\log g) \, g\, \d\mu.
\end{equation}
\end{theorem}

\begin{remark}\label{rem:LSI}
Theorem \ref{thm:LSI} can also be applied to a general sufficiently smooth function $f:\mathbb R^d\to\mathbb R$. By taking $g = f^2$, the logarithmic Sobolev inequality yields 
\begin{equation}\label{eq:LSI_CD_rho_infty}
\Ent_\mu(f^2) \leq   \frac{2}{\gamma} \, \mathcal E_\mu (f).
\end{equation}
\end{remark}

\begin{proposition}[Gaussian LSI]\label{prop:gaussian_LSI}
Consider the OU semigroup where the invariant measure is the standard Gaussian, $\mu = \mathcal N(0,\matI_d)$. The entropy of every sufficiently smooth positive function $g:\mathbb R^d\to\mathbb R_{>0}$ satisfies
\begin{equation}\label{eq:isotropic_gaussian_LSI}
\frac{1}{2\mu(g)} \left\| \int_{\mathbb R^d}\nabla g\,\d\mu \right\|^2  \leq \Ent_{\mu}(g) \leq \frac12 \int_{\mathbb R^d} \|\nabla\log g\|^2 \, g \,\d\mu.
\end{equation}
\end{proposition}

\begin{proof}
Since the OU semigroup is a $\mathrm{CD}(1, \infty)$ model, the upper bound 
\[
\Ent_{\mu}(g) \leq \frac12 \int_{\mathbb R^d} \|\nabla\log g\|^2 \, g \,\d\mu
\]
directly follows from Theorem~\ref{thm:LSI}.

Now, we show the lower bound. Define $g_t = P_t g$. We have $\mu(g_t)=\mu(g)$. Applying \eqref{eq:entropy_debruijn} to the standard entropy functional, we have
\[
\Ent_\mu(g) =  \int_0^{\infty} \Lambda(t) \,\d t, \qquad  \Lambda(t) = \int_{\mathbb R^d} \frac{\|\nabla g_t \|^2}{g_t} \, \d \mu.
\]
By the Cauchy--Schwarz inequality, we have
\[
\left\| \int_{\mathbb R^d} \nabla  g_t  \,\d\mu \right\|^2 = \left\| \int_{\mathbb R^d} \sqrt{ g_t} \frac{\nabla  g_t}{\sqrt{ g_t}} \,\d\mu \right\|^2 \leq \int_{\mathbb R^d}  g_t\,\d\mu \, \int_{\mathbb R^d} \frac{\|\nabla  g_t  \|^2}{ g_t}\,\d\mu,
\]
so that $ \Lambda(t)$ satisfies $\Lambda(t) \geq \mu(g)^{-1} \| \mu(\nabla g_t)\|^2$. Recall the definition of the OU semigroup
\[
P_tg(x) = \int_{\mathbb R^d} g\left(\e^{-t}x+\sqrt{1-\e^{-2t}}\,z\right)\,\d\mu(z),
\]
we have the gradient commutation relation $\nabla g_t = \nabla P_t g = \e^{-t}P_t(\nabla g)$. Plugging this into the lower bound on $\Lambda(t)$ and applying invariance, we obtain
\[
\Lambda(t)  \geq  \e^{-2t} \mu(g)^{-1} \left\| \mu\big(\nabla g\big) \right\|^2.
\]
Since $g_t \to \mu(g)$ as $t\to\infty$, we have $\Ent_{\mu}(g _t)\to0$. Then, integrating $\Lambda(t)$ from $0$ to $\infty$ gives $\Ent_{\mu}(g) \geq \big(2\mu(g) \big){}^{-1}\| \mu(\nabla g)\|^2$.
\end{proof}

\begin{remark}
Both inequalities in~\eqref{eq:isotropic_gaussian_LSI} are attained by $g(x)=\exp(a^\top x)$ with $a\in\mathbb R^d$. For a general Gaussian measure $\mu=\mathcal N(\vecm,\covmat)$, the change of variables $x=\vecm+\covmat^{1/2}z$ gives the same inequalities with the norm $\|\cdot\|_{\covmat}$ in place of $\|\cdot\|$.
\end{remark}

For Gaussian measures, it is possible to obtain a dimension-dependent improvement to Proposition \ref{prop:gaussian_LSI}. This dimensional improvement provides us with the tools for the dimensional certificates in Section~\ref{sec:dimensional}. 

\begin{proposition}[Dimensional Gaussian LSI]\label{prop:dimLSI}
Let $\mu=\mathcal N(0,\matI_d)$ be the standard Gaussian measure on $\mathbb R^d$. For every smooth positive function $g:\mathbb R^d\to\mathbb R_{>0}$ satisfying $\mu(g) = 1$, we have the \emph{dimensional logarithmic Sobolev inequality}
\begin{equation}\label{eq:dimLSI}
\Ent_{\mu}(g) \leq \frac12\int_{\mathbb R^d}\|x\|^2\, g\,\d\mu -\frac d2 + \frac12 \log\det\left(\int_{\mathbb R^d} (\nabla\log g-x)^{\otimes2}g\,\d\mu \right),
\end{equation}
and the \emph{reverse dimensional logarithmic Sobolev inequality}
\begin{equation}\label{eq:revdimLSI}
\Ent_{\mu}(g) \geq \frac12\int_{\mathbb R^d}\|x\|^2 \, g\,\d\mu -\frac d2 - \frac12 \log\det\covmat(g\mu),
\end{equation}
where
\(
\covmat(g\mu) = \int_{\mathbb R^d}x^{\otimes2}g\,\d\mu - \big(\int_{\mathbb R^d}xg\,\d\mu\big){}^{\otimes2}
\)
is the covariance matrix of the probability measure $g(x) \mu(\d x)$.
\end{proposition}

\begin{proof}
Here we follow the approach of \cite{Bakry_Ledoux_2006} and \cite{Dembo_1990}. We first derive dimensional refinements of the logarithmic Sobolev inequalities with respect to the Lebesgue measure and then transform them back to Gaussian form. 

Denote the Lebesgue density of the standard Gaussian measure $\mu$ by $\rho_d$. Let $q$ be a strictly positive, normalized probability density function on $\mathbb R^d$. Suppose $q$ decays sufficiently fast so that integration by parts holds. The density $q$ has Fisher information matrix
\[
\fisher(q) =  \int_{\mathbb R^d} (\nabla\log q)^{\otimes2}q\,\d x,
\]
and its entropy takes the form 
\[
\Ent_{\d x}(q) := \int_{\mathbb R^d}q(x)\log q(x)\,\d x.
\]
Define the ratio $h(x)= q(x) / \rho_d(x)$, so that $\mu(h) = 1$. Applying the Gaussian logarithmic Sobolev inequality to $h$ and using $\nabla\log h = \nabla\log q+x$, together with integration by parts, we obtain the logarithmic Sobolev inequality
\begin{equation}\label{eq:euclideanLSI}
\Ent_{\d x}(q) \leq \frac12 \trace \fisher(q) - \frac d2\log(2\pi) -d.
\end{equation}
with respect to the Lebesgue measure. Similarly, applying the lower bound in~\eqref{eq:isotropic_gaussian_LSI} to $h$ and using $\int_{\mathbb R^d}\nabla h\,\d\mu=\int_{\mathbb R^d}x\,h\,\d\mu$, which follows from Gaussian integration by parts, yields
\begin{equation}\label{eq:reveuclideanLSI}
%\Ent_{\d x}(q) \geq \frac12 \left\| \int_{\mathbb R^d}xq(x)\,\d x \right\|_2^2 - \frac d2\log(2\pi) - \frac12 \int_{\mathbb R^d} \|x\|_2^2 \,q(x)\,\d x,
\Ent_{\d x}(q) \geq - \frac d2\log(2\pi) - \frac12 \trace \covmat(q) , %\int_{\mathbb R^d} \|x\|_2^2 \,q(x)\,\d x,
\end{equation}
with respect to the Lebesgue measure, where 
\[
\covmat(q) = \int_{\mathbb R^d}x^{\otimes2}\,q(x)\,\d x - \left(\int_{\mathbb R^d}xq(x)\,\d x\right)^{\otimes2},
\]
is the covariance matrix of $q$.

We now optimize these inequalities with respect to the Lebesgue measure over linear changes of variables. Let $\matA$ be a symmetric, positive definite matrix and define the change of variable $x = \matA y$. The push-forward of $q$ under $x\mapsto \matA^{-1}x$ defines the density
\[
q_{\matA}(y) = \det(\matA)\,q(\matA y).
\]
Its entropy can be expressed as
\[
\Ent_{\d y} (q_{\matA}) = \Ent_{\d x} (q) + \log\det \matA, \qquad \det (\matA) \d y = \d x.
\]
Furthermore, the Fisher information matrix of $q_{\matA}$ satisfies  
\[
\fisher(q_{\matA}) =  \matA \left( \int \nabla (\log q)^{\otimes 2} \, q(x) \,\d x \right) \matA = \matA \, \fisher(q)\, \matA.
\]
Therefore, applying \eqref{eq:euclideanLSI} to $q_{\matA}$ yields
\[
\Ent_{\d x}(q) \leq \frac12 \trace\left( \matA^2 \, \fisher(q) \right) - \frac d2\log(2\pi) -d - \frac12\log\det(\matA^2).
\]
Minimizing the right-hand side over $\matA\succ0$ gives $\matA^{-2}= \fisher(q)$. At this choice,
\begin{equation}\label{eq:dimEuclLSI}
\Ent_{\d x}(q) \leq \frac12\log\det  \fisher(q) - \frac d2\log(2\pi) - \frac{d}2.
\end{equation}
We proceed similarly for the reverse inequality. Applying
\eqref{eq:reveuclideanLSI} to $q_{\matA}$ gives
\[
\Ent_{\d x}(q) \geq - \frac12 \trace\big(\matA^{-2} \covmat(q) \big) - \frac d2\log(2\pi) - \log\det \matA.
\]
The $\matA$-dependent part of the right-hand side is maximized when $\matA^2=\covmat(q)$. Substitution gives the dimensional reverse Euclidean LSI
\begin{equation}\label{eq:revdimEuclLSI}
\Ent_{\d x}(q)  \geq -\frac12\log\det\covmat(q) - \frac d2\log(2\pi) - \frac{d}2.
\end{equation}

It remains to transform those inequalities with respect to the Lebesgue measure back to Gaussian form. Let $g$ be as in the statement of the proposition; the function 
\[
q(x) = g(x)\rho_d(x),
\]
is a normalized probability density function, and 
\[
\Ent_{\d x}(q) = \Ent_{\mu}(g) - \frac d2\log(2\pi) -\frac12 \int_{\mathbb R^d}\|x\|^2 \, g\,\d\mu.
\]
Moreover, we have $\nabla\log q = \nabla\log g-x$, so that
\[
 \fisher(q) = \int_{\mathbb R^d} (\nabla\log g-x)^{\otimes2} \,g\,\d\mu.
\]
Substituting these expressions into \eqref{eq:dimEuclLSI} yields \eqref{eq:dimLSI}. Likewise, $\covmat(q) = \covmat(g\mu)$ in this case, and substituting into \eqref{eq:revdimEuclLSI} yields \eqref{eq:revdimLSI}.
Both inequalities in Proposition~\ref{prop:dimLSI} hold with equality if and only if $g\mu$ is a Gaussian measure.
\end{proof}

A general treatment of dimensional logarithmic Sobolev inequalities for Markov diffusion processes satisfying curvature-dimension conditions can be found in \citet[Theorem~6.7.3]{bakry2014analysis}. For Brownian motion, this framework recovers the dimensional Gaussian logarithmic Sobolev inequality of~\cite{Bakry_Ledoux_2006}. The Gaussian dimensional LSI was discovered independently by \citet{Dembo_1990} and \citet{Bakry_Ledoux_2006}, though the former provided a stronger proof technique which results in Proposition~\ref{prop:dimLSI}. These results can also be obtained using the more general ``local intrinsic dimensional logarithmic Sobolev inequalities'' given by~\citet{Eskenazis_Shenfeld_2023}.

\subsection{Comparisons and remarks}\label{sec:comparison}

By a perturbation argument (see Proposition~5.1.3 of \citet{bakry2014analysis} for details), one can show that, if a probability measure $\mu$ satisfies the logarithmic Sobolev inequality
\[
\Ent_\mu(f^2) \leq 2\, \Cls(\mu)\, \mathcal{E}_\mu(f),
\]
for every sufficiently smooth function $f$, then it also satisfies the Poincar\'e inequality
\[
\Var_\mu(f) \leq \Cp(\mu) \mathcal{E}_\mu(f) ,
\]
with $\Cp(\mu) \leq \Cls(\mu)$. 
In particular, the logarithmic Sobolev inequality imposes a stronger requirement on the tail decay of the underlying measure than the Poincar\'e inequality. We first illustrate this difference using the exponential integrability of Lipschitz functions, as outlined in the following propositions. 

\begin{proposition}[Exponential integrability under Poincar\'e]\label{prop:PI_exp_integrability}
Suppose that a probability measure $\mu$ on $\mathbb R^d$ satisfies the Poincar\'e inequality,
\[
\Var_\mu(f) \leq \Cp(\mu)\,\mathcal E_\mu(f),
\]
for every sufficiently smooth function $f$. Then, for every Lipschitz function $F$ such that $\Gamma(F)\leq 1$ and every $t \in \big(0, 2 \big/ \sqrt{\Cp(\mu)}\big)$, we have $F \in L^1(\mu)$ and
\[
\int_{\mathbb R^d} \e^{t(F-\mu(F))}\,\d\mu
\;\leq\;
\frac{2+t\sqrt{\Cp(\mu)}}{2-t\sqrt{\Cp(\mu)}}<\infty.
\]
\end{proposition}

\begin{proposition}[Exponential integrability under LSI]
\label{prop:LSI_exp_integrability}
Suppose that a probability measure $\mu$ on $\mathbb R^d$ satisfies the logarithmic Sobolev inequality 
\[ 
\Ent_\mu(g) \leq \frac{\Cls(\mu)}2\int_{\mathbb R^d}\Gamma(\log g)\,g\,\d\mu, 
\] 
for every positive, sufficiently smooth function $g$. Then, for every Lipschitz function $F$ such that $\Gamma(F)\leq1$, every $\sigma^2<\Cls(\mu)^{-1}$, and every $t \in \mathbb R$, we have $F\in L^1(\mu)$,
\[
\int_{\mathbb R^d} \e^{\sigma^2 F^2 / 2}\,\d\mu <\infty,
\qquad
\int_{\mathbb R^d}\e^{tF}\,\d\mu\leq \exp\left(t\,\mu(F)+\frac{\Cls(\mu)\,t^2}{2}\right).
\]
\end{proposition}

Both propositions are obtained by bounding the moment generating function of $F$ using the corresponding inequality together with $\Gamma(F)\leq1$; see Sections~4.4.2 and~5.4.1 of~\citet{bakry2014analysis}. For the Poincar\'e inequality, this integrability condition goes back to~\citet{gromov1983topological}; see also~\citet{bobkov1997poincare}. For the logarithmic Sobolev inequality, the Gaussian bound follows from an argument of Herbst, which was made rigorous by~\citet{aida1994logarithmic}; see~\citet[Chapter~5]{ledoux2001concentration}.
Applied to $F(x)=\|x\|$ with $\Gamma(F)=\|\nabla F\|^2$, the propositions show that a Poincar\'e inequality requires the underlying measure to have at least exponentially decaying tails, whereas a logarithmic Sobolev inequality requires Gaussian tails. Thus, the logarithmic Sobolev inequality excludes many heavier-tailed measures that may still satisfy the Poincar\'e inequality.

\begin{remark}[Constant metrics]\label{rem:exp_integrability_metric}
For a constant diffusion tensor $\matW$, the condition $\Gamma(F)=\|\nabla F\|_{\matW}^2\leq1$ means that $F$ is $1$-Lipschitz with respect to the dual norm $\|\cdot\|_{\matW^{-1}}$. 
Consider a Gaussian measure $\mathcal N(\vecm,\covmat)$ with $\matW=\covmat$, or a prior satisfying Assumption~\ref{ass:gaussian_dominance} with $\matW=\precmat_{\smash{0}}^{-1}$. 
Then Propositions~\ref{prop:PI_exp_integrability} and~\ref{prop:LSI_exp_integrability} apply to functions that are $1$-Lipschitz with respect to $\|\cdot\|_{\covmat^{-1}}$ or $\|\cdot\|_{\precmat_{\smash{0}}}$, respectively, with the constants $\Cp(\mu)$ and $\Cls(\mu)$ defined through the corresponding gradient norms $\|\nabla f\|_{\covmat}$ or $\|\nabla f\|_{\smash{\precmat_{\smash{0}}^{-1}}}$.
An $L$-Lipschitz function $F$ can be handled by rescaling it to $F/L$.
These constants do not depend on the dimension $d$, for instance, $\Cp(\mu)=\Cls(\mu)=1$ for the Gaussian measure, so that the resulting bounds on the exponential moments of $F-\mu(F)$ are dimension-free.
\end{remark}

\begin{remark}[Intermediate tails]\label{rem:exp_integrability_tail}
\citet{latala2000between} introduced the family of inequalities
\[
\sup_{\theta\in(1,2)}\frac{\int f^2\,\d\mu-\big(\int|f|^\theta\,\d\mu\big)^{2/\theta}}{(2-\theta)^{2(1-1/a)}}\leq C\int\|\nabla f\|^2\,\d\mu,\qquad a\in[1,2],
\]
which interpolates between the Poincar\'e inequality for $a=1$ and, up to constants, the logarithmic Sobolev inequality for $a=2$.
They showed that the product measure with density proportional to $\exp\big(-\sum_{i=1}^d|x_i|^a\big)$ satisfies this inequality with a constant $C$ independent of $d$, and that every function $F$ that is $1$-Lipschitz with respect to the Euclidean norm satisfies
\[
\mu\big(\{F-\mu(F)>\sqrt C\,t\}\big)\leq\e^{-Kt^a},\qquad t\geq1,
\]
for a universal constant $K>0$.
In particular, for $a\in(1,2)$, we have $\int\e^{tF}\,\d\mu<\infty$ for every $t\in\mathbb R$. This follows neither from Proposition~\ref{prop:PI_exp_integrability}, which only covers $t<2/\sqrt{\Cp(\mu)}$, nor from Proposition~\ref{prop:LSI_exp_integrability}, since these measures do not satisfy the logarithmic Sobolev inequality (cf. Muckenhoupt's criterion below).
\end{remark}

To complement the observations from the exponential integrability results, we now discuss Muckenhoupt's criteria~\citep{muckenhoupt1972hardy,bobkov1999exponential}, which provide useful necessary and sufficient conditions for these inequalities to hold.
Here, we consider a diffusion semigroup on $\mathbb R$ with invariant probability measure $\mu$. We assume that $\mu$ admits a density $\rho$ with respect to the Lebesgue measure, and that the associated diffusion carr\'e du champ (cf. Definition~\ref{def:Carre_du_champ}) is of the form 
\[  
\Gamma(f)(x) = w(x) |f'(x)|^2, \qquad w(x) > 0.
\]
Let $\bar x$ denote a median of $\mu$, so that $\mu([\bar x,+\infty))\geq \frac12$ and  $\mu((-\infty,\bar x])\geq \frac12$. We define the upper and lower tail probabilities
\[
U_{+}(x) =\mu([x,\infty)) = \int_x^\infty \rho(t)\,\d t,
\qquad
U_{-}(x) =\mu((-\infty, x]) = \int_{-\infty}^x \rho(t)\,\d t,
\]
as well as 
\[
H_+(x) =  \int_{\bar x}^x \frac{1}{w(t)\rho(t)}\,\d t, \qquad H_-(x) =  \int_x^{\bar x} \frac{1}{w(t)\rho(t)}\,\d t,
\]
for $x \geq \bar x$ and $x \leq \bar x$, respectively. The quantities $H_+(x)$ and $H_-(x)$ measure the growth of the reciprocal Dirichlet weight away from the median and will be combined with the corresponding tail probabilities in the Muckenhoupt criteria below.

\begin{theorem}[Muckenhoupt's criterion for Poincar\'e]\label{thm:Muckenhoupt_poincare}
Let $\mu$ be a probability measure on $\mathbb R$ with density $\rho$ with respect to the Lebesgue measure, and suppose that the associated carr\'e du champ is $\Gamma(f)(x) = w(x) |f'(x)|^2$. Set 
\[ 
B^{\mathrm P}_+ = \sup_{x>\bar x} U_{+}(x)\,  H_+(x),\qquad B^{\mathrm P}_- = \sup_{x<\bar x} U_{-}(x) \, H_{-}(x).
\]
Then, $B^{\mathrm P}=\max(B^{\mathrm P}_+,B^{\mathrm P}_-)<\infty$ is a necessary and sufficient condition for $\mu$ to satisfy a Poincar\'e inequality
\[
\Var_\mu(f) \leq \Cp(\mu) \int_{\mathbb R}\Gamma(f)(x)\,\rho(x)\,\d x.
\]
Moreover, the Poincar\'e constant satisfies $\frac12 B^{\mathrm P}\leq \Cp(\mu)\leq 4B^{\mathrm P}$.
\end{theorem}

Muckenhoupt's criterion for the Poincar\'e inequality above is governed by the balance between the tail probabilities $U_\pm$ and the reciprocal Dirichlet weights $H_\pm$. Since the logarithmic Sobolev inequality imposes a stronger tail requirement, the corresponding criterion contains an additional logarithmic penalty on the tail probabilities, as shown below.

\begin{theorem}[Muckenhoupt's criterion for logarithmic Sobolev inequalities]   
\label{thm:Muckenhoupt_LSI} 
Let $\mu$ be a probability measure on $\mathbb R$ with density $\rho$ with respect to the Lebesgue measure, and suppose that the associated carr\'e du champ is $\Gamma(f)(x) = w(x) |f'(x)|^2$. Set
\[
B_+^{\mathrm{LS}} = \sup_{x>\bar x} U_+(x) \log\left(\frac{1}{U_+(x)}\right) H_+(x), 
\quad 
B_-^{\mathrm{LS}} = \sup_{x<\bar x} U_-(x) \log\left(\frac{1}{U_-(x)}\right) H_-(x).
\]
Then, $B^{\mathrm{LS}}:=\max(B_+^{\mathrm{LS}},B_-^{\mathrm{LS}})<\infty$ is a necessary and sufficient condition for $\mu$ to satisfy a logarithmic Sobolev inequality
\[
\Ent_\mu(f^2) \leq 2\Cls(\mu) \int_{\mathbb R}\Gamma(f)(x)\,\rho(x)\,\d x.
\]
Moreover, there exist constants $c,c'>0$ such that $cB^{\mathrm{LS}} \leq \Cls(\mu)\leq c'B^{\mathrm{LS}}$.
\end{theorem}

\begin{remark}\label{rem:muckenhoupt_weight}
The Poincar\'e and logarithmic Sobolev inequalities may still hold for heavy-tailed measures with suitably weighted carr\'e du champ operators; see \citet{bobkov2009weighted} and \citet{saumard2019weighted}.
For example, choosing $w(x)=\rho(x)^{-1}$ gives $\Gamma(f)(x)=|f'(x)|^2\,\rho(x)^{-1}$ and changes the Dirichlet energy to
\[
\mathcal E_\mu(f) = \int_{\mathbb R}\Gamma(f)\,\d\mu = \int_{\mathbb R}|f'(x)|^2\,\d x.
\]
In this case, Muckenhoupt's criteria (for both inequalities) may still hold for measures with much heavier tails than in the canonical $w = 1$ setting. The trade-off is that the carr\'e du champ places a stronger penalty on variations of the test function in regions where $\rho(x)$ is small. This is also reflected in the corresponding exponential-integrability results. The condition $\Gamma(F)\leq1$ becomes $|F'(x)|^2\leq \rho(x)$, so the derivative of an admissible test function must decay in the tails as the density $\rho(x)$ becomes small. Thus, modifying $w(x)$ can accommodate heavier-tailed reference measures by simultaneously restricting the class of functions whose fluctuations are controlled by the functional inequality.
\end{remark}

\begin{example}\label{ex:power_dist}
We demonstrate Muckenhoupt's criteria using the probability measure $\mu_a $ on $\mathbb R$ with Lebesgue density
\[
%\rho_a (x)=\frac1{Z_a }\e^{-|x|^a }, \qquad Z_a  = \int \e^{-|x|^a } \, \d x, \qquad a >0,
\rho_a (x)\propto\e^{-|x|^a }, \qquad a >0,
\]
and the canonical carré du champ $\Gamma(f)=|f'|^2$. By symmetry, $\mu_a $ has the median $\bar x = 0$, and it is sufficient to check the upper-tail quantities with $x > 0$. 
For large $x$, elementary estimates, based on integration by parts for $U_+$ and on bounding the integral near its upper limit for $H_+$, show that the tail probability and the reciprocal Dirichlet weight satisfy
\begin{equation}\label{eq:power_tails}
U_+(x)\asymp x^{1-a}\e^{-x^a},
\qquad
H_+(x)\asymp x^{1-a}\e^{x^a},
\end{equation}
where $f\asymp g$ means $c_-\,g\leq f\leq c_+\,g$ for some constants $c_-,c_+>0$ depending only on $a$.
As a consequence, we have $U_+(x)H_+(x)\asymp x^{2-2a}$ and, since $\log(1/U_+(x))=x^a+O(\log x)$, we have $U_+(x)\log(1/U_+(x))H_+(x)\asymp x^{2-a}$.
The first product is bounded if and only if $a\geq1$, and the second if and only if $a\geq2$. By symmetry, the same holds for the lower tail. Thus, Muckenhoupt's criteria show that $\mu_a$ satisfies the Poincar\'e inequality if and only if $a\geq1$, and the logarithmic Sobolev inequality if and only if $a\geq2$.
\end{example}

\begin{remark}\label{rem:laplace_poincare}
For $a=1$, $\mu_a$ is the standard Laplace distribution, for which $U_\pm(x)H_\pm(x)=1-\e^{-|x|}$. Hence, $B_+^{\mathrm P}=B_-^{\mathrm P}=1$, and Muckenhoupt's criterion gives $\frac12\leq \Cp(\mu_1)\le4$. 
To show the optimal constant, we consider test functions $f_s = \e^{sx}$ with $|s| < \frac12$. The variance and the Dirichlet energy of $f_s$ with respect to $\mu_1$ are 
\[
\Var_{\mu_1}(f_s) = \frac1{1-4s^2}-\frac1{(1-s^2)^2} \quad \text{and}  \quad
\mathcal E_{\mu_1}(f_s) =\int |f_s'|^2 \d \mu_1 = \frac{s^2}{1-4s^2},
\]
respectively. This way, we have
\[
\frac1{\Cp(\mu_1)} \leq \inf_{|s| < \frac12} \frac{\mathcal E_{\mu_1}(f_s)}{\Var_{\mu_1}(f_s)} = \inf_{|s| < \frac12} \frac{(1-s^2)^2}{2 + s^2} = \frac14,
\]
where the infimum is approached as $s\to\pm\frac12$. Thus, $\Cp(\mu_1)\ge4$. Together with the upper bound from Muckenhoupt's criterion, we have $\Cp(\mu_1)=4$.
\end{remark}

\label{lastpage}

\end{document}